\documentclass[10pt]{amsart}
\usepackage{amssymb,amsmath,amsfonts,amsthm,graphics,mathrsfs,amscd,hyperref}
\usepackage[makeroom]{cancel}
\usepackage[hmargin=1in,vmargin=1in]{geometry}
\usepackage[all,cmtip]{xy}
\usepackage{cmap}
\usepackage[T1]{fontenc}
\usepackage[utf8]{inputenc}

\theoremstyle{plain}

\newtheorem{definition}[equation]{Definition}
\newtheorem{corollary}[equation]{Corollary}
\newtheorem{lemma}[equation]{Lemma}
\newtheorem{proposition}[equation]{Proposition}
\newtheorem{theorem}[equation]{Theorem}

\newtheorem{notation}{Notation}
\newtheorem{remark}[equation]{Remark}

\numberwithin{equation}{subsection}
\newtheorem{conjecture}{Conjecture}

\title[Deformations of compact invariant complex submanifolds]{On deformations of foliated complex analytic structures VI: Deformations of compact invariant complex submanifolds}
\author{Chunghoon Kim}

\begin{document}

\maketitle
\begin{abstract}
We study deformations of a special kind of compact invariant complex submanifolds (which we call non-degenerate) of foliated complex manifolds defined by locally free subsheaves of tangent sheaves which extend Kodaira's series of papers on semi-regularity (deformations of compact complex submanifolds of codimension $1$), deformations of compact complex submanifolds of arbitrary codimensions, and stability of compact complex submanifolds in the context of deformations of foliated complex analytic structures defined by locally free subsheaves of tangent sheaves. We also study simultaneous deformations of foliated complex analytic structures defined by locally free subsheaves of tangent sheaves and non-degenerate invariant complex submanifolds on fixed underlying compact complex manifolds. In appendices, we present deformations of non-degenerate invariant closed nonsingular subvarieties of foliated nonsingular varieties defined by locally free subsheaves of tangent sheaves in the language of functors of Artin rings which is the algebraic version of deformations of non-degenerate invariant complex submanifolds. We identity first-order deformations and obstructions.
\end{abstract}

\tableofcontents

\section{Deformations of non-degenerate invariant complex submanifolds of codimension $1$ of foliated complex manifolds and foliated semi-regularity}

We shall study deformations of a special kind of compact invariant complex submanifold $V$ of a foliated complex manifold $\left(W, \Theta_{\mathcal{F}_0 }\right)$ such that $\Theta_{\mathcal{F}_0}$ is a locally free subsheaf of the tangent sheaf $\Theta_W$, and the restriction $\Theta_{\mathcal{F}_0 } |_V \to \Theta_W|_V$ is injective, so that the restriction $\Theta_{\mathcal{F}_0}|_V$ is a locally free subsheaf of the tangent sheaf $\Theta_V$ of same dimension with $\Theta_{\mathcal{F}_0}$. We will call $V$ a non-degenerate invariant complex submanifold of $\left( W, \Theta_{\mathcal{F}_0} \right)$.

\begin{definition}\label{a1}
Let $\left(W, \Theta_{\mathcal{F}_0} \right)$ be a foliated complex manifold with $\Theta_{\mathcal{F}_0}$ locally free. We denote a point in $W$ by $w$ and a local coordinate of $w$ by $\left(w^1,...,w^{n+1}\right)$. By a foliated complex analytic family of compact non-degenerate invariant complex submanifolds of codimension $1$ of $\left(W, \Theta_{\mathcal{F}_0}\right)$, we mean an invariant complex submanifold $\mathcal{V}\subset \left(W\times M, \pi^*\Theta_{\mathcal{F}_0}\right)$ of codimension $1$ where $M$ is a complex manifold and $\pi^*\Theta_{\mathcal{F}_0}$ makes $W\times M$ a trivial foliated analytic family in the sense of \textnormal{Part I}, where  $\pi: W\times M \to W$ is the canonical projection, such that $\frac{\Theta_{W\times M / M }}{\pi^* \Theta_{\mathcal{F}_0}}|_{\mathcal{V}}$ is flat over $M$, and the exact sequence $0\to \pi^*\Theta_{\mathcal{F}_0}|_\mathcal{V} \to \Theta_{W\times M/M}|_{\mathcal{V}} \to \frac{\Theta_{M\times W/M}}{\pi^* \Theta_{\mathcal{F}_0}}|_\mathcal{V} \to 0 $ induced from $0\to \pi^*\Theta_{\mathcal{F}_0}\to \Theta_{W\times M/M} \to \frac{\Theta_{W\times M/M}}{ \pi^* \Theta_{\mathcal{F}_0}}\to 0 $ $($this implies that  $\Theta_{\mathcal{F}_{\mathcal{V}}}:=\pi^* \Theta_{\mathcal{F}_0}|_\mathcal{V}$ is a locally free subsheaf of $\Theta_{\mathcal{V}/M}$  of same rank with $\Theta_{\mathcal{F}_0}$$)$, and $V_t:=\omega^{-1}(t)=\mathcal{V}\cap \pi^{-1}(t)$ for each $t\in M$ is a connected compact non-degenerate invariant complex submanifold of $\left(W\times t, \Theta_{\mathcal{F}_0}\right)$ with $\Theta_{\mathcal{F}_0}|_{V_t}=\pi^*\Theta_{\mathcal{F}_0}|_{\mathcal{V}}|_{V_t}=\Theta_{\mathcal{F}_{\mathcal{V}}}|_{V_t}$, where $\omega:\mathcal{V}\to M$ is the map induced from the canonical projection $\pi:W\times M\to M$, and for each $p\in \mathcal{V}$, there is a holomorphic function $S(w,t)$ on a neighborhood $\mathcal{U}_p$ of $p$ in $W\times M$ such that $\sum_{\alpha=1}^{n+1}\left|\frac{\partial S(w,t)}{\partial w^\alpha } \right|^2\ne 0$ at each point in $\mathcal{U}_p\cap \mathcal{V}$, and $\mathcal{U}_p\cap \mathcal{V}$ is defined by $S(w,t)=0$.
\end{definition}

\begin{remark}
The flatness of $\frac{\Theta_{W\times M}}{\pi^*\Theta_{\mathcal{F}_0}}|_{\mathcal{V}}$ implies that $\Theta_{\mathcal{F}_{\mathcal{V}}}$ is flat over $M$, and for each $t \in M$, we have the exact sequence $0 \to \Theta_{\mathcal{F}_{\mathcal{V}}}|_{V_t} \to \Theta_{W\times M/M }|_{\mathcal{V}}|_{V_t}\to \frac{\Theta_{W\times M}}{\pi^* \Theta_{\mathcal{F}_0}}|_{\mathcal{V}}|_{V_t}\to 0$ $($i.e. $0 \to \Theta_{\mathcal{F}_{\mathcal{V}}}|_{V_t} \to \Theta_W|_{V_t}\to \frac{\Theta_W}{\Theta_{\mathcal{F}_0}}|_{V_t}\to 0$$)$.  Since  $\Theta_{\mathcal{F}_{\mathcal{V} }} |_{V_t} \to \Theta_{W\times M /M}|_{\mathcal{V}}|_{V_t} $ factor through $\Theta_{\mathcal{V} / M  }|_{V_t}$ for each $t\in M$, in other words,  $\Theta_{\mathcal{F}_{\mathcal{V}}}|_{V_t}\to \Theta_{\mathcal{V}/M}|_{V_t} \hookrightarrow \Theta_{W\times M/M}|_{\mathcal{V}}|_{V_t}$, we have the injection $\Theta_{\mathcal{F}_{\mathcal{V}}}|_{V_t}\to  \Theta_{\mathcal{V}/M } |_{V_t}$ for each $t\in M$, so that $\frac{\Theta_{\mathcal{V}/M}}{\Theta_{\mathcal{F}_\mathcal{V}}}$ is flat over $M$ and we have the exact sequence $0\to \Theta_{\mathcal{F}_{V_t}} :=  \Theta_{\mathcal{F}_\mathcal{V}}|_{V_t}\to \Theta_{\mathcal{V}/M} |_{V_t}\to \frac{\Theta_{\mathcal{V}/M}}{\Theta_{\mathcal{F}_\mathcal{V}}}|_{V_t}\to 0$.
\end{remark}

\begin{remark}
We do not assume that $V \cap \textnormal{Sing}\left( \mathcal{F}_0\right)$ has the codimension $\geq 2$ in $V$, where $\textnormal{Sing}\left( \mathcal{F}_0 \right)$ is the singular locus of $\Theta_{\mathcal{F}_0}$.
\end{remark}

\subsection{Infinitesimal deformations}\

Let $\left( W,  \Theta_{\mathcal{F}_0} \right)$ be a foliated complex manifold with $\Theta_{\mathcal{F}_0}$ locally free. We denote by $w$ a point on $W$ and by $\left( w^1,..., w^{n+1} \right)$ the local coordinates (not specified) of $w$. Consider a small spherical neighborhood $N$ of a point on $M$ and let $\left\{ U_i \right\}$ be a locally finite covering of $W$ by sufficiently small coordinate neighborhoods $U_i$.

Consider a foliated analytic family $\mathcal{V}\subset \left( W\times M, \pi^* \Theta_{\mathcal{F}_0}\right)$ of compact non-degenerate invariant complex submnifolds of codimension $1$ as in Definition \ref{a1}. Let $N$ be a small spherical neighborhood of a point on $M$. Then the invariant complex submanifold $\mathcal{V}$ of $\left( W\times M, \pi^* \Theta_{\mathcal{F}_0} \right)$ is defined in each neighborhood $U_i\times N$ by a holomorphic equation $S_i(w,t)=0$ where $S_i\left( w, t \right)$ is a holomorphic function on $U_i\times N$ such that $\sum_{\alpha=1}^{n+1}\left| \frac{\partial S_i(w,t)}{\partial w^\alpha} \right|^2 \ne 0$ at each point $(w,t)$ of $\mathcal{V} \cap\left( U_i \times N \right)$ (if $V\cap \left( U_i \times N \right)$ is empty, we set $S_i(w,t)=1$). By letting
\begin{align}\label{a7}
S_i(w,t)=f_{ik}(w,t)S_k(w,t),\,\,\,\,\,w\in U_i\cap U_k,
\end{align}
we get a system $\left\{ f_{jk}(w,t)\right\}$ of non-vanishing holomorphic functions $f_{jk}(w,t)$ defined, respectively, on $\left(U_i\times N\right) \cap \left( U_k \times N \right)$ satisfying
\begin{align}\label{a2}
f_{ik}(w,t)= f_{ij}(w,t)f_{jk}(w,t),\,\,\,\,\,\,\,\,w\in U_i \cap U_j \cap U_k.
\end{align}
On the other hand, since $S_i(w,t)=0$ defines an invariant complex submanifold, we have \footnote{By abuse of notation, we denote $\pi^* \Theta_{\mathcal{F}_0}$ by $\Theta_{\mathcal{F}_0}$.}
\begin{align}\label{a6}
\left[T, S_i(w,t) \right]=h_i^T(w,t)S_i(w_,t) \,\,\,\,\,\,\,\,\text{for $T\in \Gamma\left(U_i\times N, \Theta_{\mathcal{F}_0} \right)$}
\end{align}
for some holomorphic function $h_i^T(w,t)$ on $U_i\times N$. Then
\begin{align*}
h_i^T(w,t)S_i(w,t)&= \left[T, S_i(w,t)\right]=\left[ T, f_{ik}(w,t)S_k(w,t)\right]= \left[T,f_{ik}(w,t)\right]S_k(w,t) +f_{ik}(w,t) \left[T, S_k(w,t) \right] \\
                          &=\left[T, f_{ik}(w,t)\right] S_k(w,t)+f_{ik}(w,t) h_k^T(w,t)S_k(w,t)
\end{align*}
This implies that
\begin{align}\label{a3}
h_i^T(w,t)-h_k^T(w,t)= \left[T,\log f_{ik}(w,t)\right]\,\,\,\,\,\,\,w\in U_i \cap U_k
\end{align}
Let us define $h_i:\Gamma \left(U_i\times N, \Theta_{\mathcal{F}_0} \right)\to \Gamma \left(U_i\times M, \mathcal{O}_W\right)$ by $T\mapsto h_i(T):= h_i^T(w,t)$. Then for $T_1,T_2\in \Gamma\left(U_i\times N, \Theta_{\mathcal{F}_0} \right)$, we have
\begin{align*}
&h_i^{\left[T_1,T_2\right]}(w,t)S_i(w,t)=\left[\left[T_1,T_2\right], S_i(w,t)\right]=\left[T_1, \left[T_2,S_i(w,t)\right] \right]- \left[T_2, \left[T_1,S_i(w,t)\right] \right] \\
                         &=\left[T_1, h_i^{T_2}(w,t) S_i(w,t)\right] - \left[T_2, h_i^{T_1}(w,t) S_i(w,t)\right]\\
                         &=\left[T_1, h_i^{T_2}(w,t)\right] S_i(w,t) + \left[T_1, S_i(w,t)\right] h_i^{T_2}(w,t)- \left[T_2, h_i^{T_1}(w,t)\right]S_i(w,t)- \left[T_2, S_i(w,t)\right] h_i^{T_1}(w,t)\\
                         &= \left[T_1, h_i^{T_2}(w,t)\right] S_i(w,t)+ h_i^{T_1}(w,t) h_i^{T_2}(w,t) S_i(w,t) - h_i^{T_2}(w,t) h_i^{T_1}(w,t) S_i(w,t)- \left[T_2, h_i^{T_1}(w,t)\right]S_i(w,t)\\
                         &= \left[T_1, h_i^{T_2}(w,t)\right] S_i(w,t) - \left[T_2,  h_i^{T_1}(w,t)  \right] S_i(w,t)
\end{align*}
so that we have
\begin{align*}
h_i^{\left[T_1,T_2\right]}(w,t)= \left[T_1, h_i^{T_2}(w,t)\right]- \left[T_2, h_i^{T_1}(w,t)\right]
\end{align*}
We note that 
\begin{align} \label{a5}
\nabla_0^1\left(h_i\right)\left(T_1,T_2\right)&= - \nabla_0^1\left(h_i\right)\left(T_1\right)\left(T_2\right)+ \nabla_0^1 \left(h_i\right)\left(T_2\right)\left(T_1\right)      - \nabla_0^1 \left(h_i\right)\left( \left[T_1,T_2\right] \right)\\
                                 &=  - \left[T_2, h_i^{T_1}(w,t) \right] + \left[ T_1, h_i^{T_2}(w,t) \right]     -     h_i^{\left[T_1,T_2\right]}(w,t) =0 \notag
\end{align}
where we recall the complex of sheaves from Part V
\begin{align*}
\mathcal{O}_W^{*\bullet}: \mathcal{O}_W^* \xrightarrow{ \nabla_0^0\circ \log } \mathscr{H}om_{\mathcal{O}_W}\left( \Theta_{\mathcal{F}_0}, \mathcal{O}_W \right)\xrightarrow{\nabla_0^1} \mathscr{H}om_{\mathcal{O}_W}\left(  \bigwedge^2 \Theta_{\mathcal{F}_0}, \mathcal{O}_W \right)\xrightarrow{\nabla_0^2} \cdots
\end{align*}
 Then the condition (\ref{a2}), (\ref{a3}), (\ref{a5}) show that $\left( \left\{f_{ik}(w,t) \right\}, \left\{h_i\right\} \right) \in C^1\left(\mathcal{U}, \mathcal{O}_W^*\right)\bigoplus C^0 \left(\mathcal{U}, \mathscr{H}om_{\mathcal{O}_W}\left( \Theta_{\mathcal{F}_0}, \mathcal{O}_W \right) \right)$ defines the foliated line bundle over $\left(W, \Theta_{\mathcal{F}_0} \right)$ for each $t\in N$ (see Part V). Let us denote by $\left(\mathcal{N}_t, \nabla_{\mathcal{N}_t}\right)$ the associated foliated line bundle. Then we have the complex of sheaves (see Part V)

\begin{align*}
\mathcal{N}_t^\bullet: \mathcal{N}_t \xrightarrow{\nabla_{\mathcal{N}_t}^0} \mathscr{H}om_{\mathcal{O}_W}\left( \Theta_{\mathcal{F}_0}, \mathcal{N}_t \right) \xrightarrow{\nabla_{\mathcal{N}_t}^1} \mathscr{H}om_{\mathcal{O}_W}\left( \bigwedge^2 \Theta_{\mathcal{F}_0} , \mathcal{N}_t \right) \xrightarrow{\nabla_{\mathcal{N}_t}^2} \cdots
\end{align*}
We will denote the $i$-th cohomology group by $\mathbb{H}^i(W, \mathcal{N}_t^{\bullet})$. We note that $\mathcal{N}_t^\bullet$ induces, by restriction on $V_t$, the complex of sheaves on $V_t$
\begin{align} \label{ins1}
\mathcal{N}_t^\bullet |_{V_t}: \mathcal{N}_t|_{V_t} \xrightarrow{\nabla_{\mathcal{N}_t}^0 |_{V_t} }  \mathscr{H}om_{\mathcal{O}_W}\left( \Theta_{\mathcal{F}_0}, \mathcal{N}_t \right)|_{V_t} \xrightarrow{\nabla_{\mathcal{N}_t}^1|_{V_t}} \mathscr{H}om_{\mathcal{O}_W}\left(  \bigwedge ^2 \Theta_{\mathcal{F}_0} , \mathcal{N}_t \right)|_{V_t} \xrightarrow{\nabla_{\mathcal{N}_t}^2|_{V_t}} \cdots
\end{align}
Equivalently
\begin{align*}
\mathcal{N}_t^\bullet |_{V_t}: \mathcal{N}_t|_{V_t} \xrightarrow{ \nabla_t^0:=\nabla_{\mathcal{N}_t}^0|_{V_t}} \mathscr{H}om_{\mathcal{O}_{V_t}}\left( \Theta_{\mathcal{F}_{V_t}}, \mathcal{N}_t|_{V_t} \right) \xrightarrow{ \nabla_t^1:=\nabla_{\mathcal{N}_t}^1|_{V_t}} \mathscr{H}om_{\mathcal{O}_{V_t}}\left(  \bigwedge ^2 \Theta_{\mathcal{F}_{V_t}}, \mathcal{N}_t|_{V_t} \right) \xrightarrow{\nabla_t^2:=\nabla_{\mathcal{N}_t}^2|_{V_t} } \cdots
\end{align*}
where $\Theta_{\mathcal{F}_{V_t}}:= \Theta_{\mathcal{F}_0}|_{V_t}$. We will denote the $i$-th cohomology group by $\mathbb{H}^i \left(V_t, \mathcal{N}_t^\bullet |_{V_t} \right)$.

Denote by $\left(t_1,...,t_m\right)$ a system of holomorphic coordinates on $N$. For any tangent vector $\frac{\partial}{\partial t}= \sum_{r=1}^m v_r\frac{\partial}{\partial t_r}$ of $M$ at $t\in N$, we set $\psi_i(w,t)=-\sum_{r=1}^m v_r \frac{\partial S_i(w,t)}{\partial t_r}$. Since $S_i(w,t)=0$ for $w\in V_t$, by taking the derivative of $(\ref{a7})$ and $(\ref{a6})$ with respect to $t$, we obtain
\begin{align*}
\frac{\partial S_i(w,t)}{\partial t}&=\frac{\partial f_{jk}(w,t)}{\partial t} S_k(w,t) + f_{jk}(w,t)\frac{\partial S_k(w,t)}{\partial t} \\
\left[T, \frac{\partial S_i(w,t)}{\partial t} \right]&=\frac{\partial h_i^T(w,t)}{\partial t} S_i(w,t)+ h_i^T(w,t)\frac{\partial S_i(w,t)}{\partial t}\,\,\,\,\,\,\,\textnormal{for}\,\,\, T\in \Gamma\left( U_i\times N, \Theta_{\mathcal{F}_0} \right)
\end{align*}
By setting $S_i(w,t)=0$, we have
\begin{align}
\psi_i(w,t)&=f_{ik}(w,t) \psi_k(w,t),\,\,\,\,\,\,\,w\in V_t\cap U_i\cap U_k  \label{a8}\\
\left[T|_{V_t}, \psi_i(w,t)\right]&=h_i^T(w,t)|_{V_t}\cdot \psi_i(w,t) := h_i^{T|_{V_t}}\cdot \psi(w,t),\,\,\,\,\,\,\, w\in V_t \cap U_i \notag
\end{align}
We note that
\begin{align}
\nabla_t^0 \left(\psi_i(w,t)\right)\left(T \right)&= \left[T, \psi_i(w,t) \right] - h_i^T(w,t)\psi_i(w,t)=0,\,\,\,\,\,\,\,T\in \Gamma\left( U_i \cap V_t, \Theta_{\mathcal{F}_{V_t}} \right),\,\,\, w\in V_t\cap U_i \label{a9}
\end{align}

Then from $(\ref{a8})$ and $(\ref{a9})$ $\left\{ \psi_i(w,t) \right\}$ defines an element in $\mathbb{H}^0 \left(V_t, \mathcal{N}_t^\bullet|_{V_t}\right)$, so that we have a linear map
\begin{align*}
\rho_{d,t}:T_t M &\to \mathbb{H}^0\left(V_t, \mathcal{N}_t^\bullet|_{V_t}\right)\\
              \frac{\partial}{\partial t} &\mapsto \frac{\partial V_t}{\partial t}:= \left\{\psi_i(w,t) \right\}
\end{align*}
We call $\rho_{d,t}$ the characteristic map.

\begin{definition}
Let $V_0$ be a compact non-degenerate invariant complex submanifold of a foliated complex manifold $\left(W, \Theta_{\mathcal{F}_0}\right)$ of codimesion $1$ with $\Theta_{\mathcal{F}_0}$ locally free and let $(\mathcal{N}_0, \nabla_0)$ be the foliated line bundle over $\left(W, \Theta_{\mathcal{F}_0}\right)$ determined by $V_0$. We denote by $r_0:\mathcal{N}_0^\bullet \to \mathcal{N}_0^\bullet |_{V_0}$ the restriction map of the following complex of sheaves
\begin{center}
$\begin{CD}
\mathcal{N}_0^\bullet: @. \mathcal{N}_0 @>\nabla_{\mathcal{N}_0}^0>>   \mathscr{H}om_{\mathcal{O}_W}\left( \Theta_{\mathcal{F}_0}, \mathcal{N}_0 \right) @>\nabla_{\mathcal{N}_0}^1>> \mathscr{H}om_{\mathcal{O}_W}\left(  \bigwedge^2 \Theta_{\mathcal{F}_0} , \mathcal{N}_0 \right) @>\nabla_{\mathcal{N}_0}^2 >> \cdots \\
@. @VVV @VVV @VVV \\
\mathcal{N}_0^\bullet |_{V_0}: @. \,\,\,\mathcal{N}_0|_{V_0} @>\nabla_{\mathcal{N}_0}^0|_{V_0}>> \mathscr{H}om_{\mathcal{O}_{V_t}}\left( \Theta_{\mathcal{F}_{V_0}}, \mathcal{N}_0|_{V_0} \right)  @>\nabla_{\mathcal{N}_0}^1|_{V_0} >> \mathscr{H}om_{\mathcal{O}_{V_t}}\left( \bigwedge^2 \Theta_{\mathcal{F}_{V_0}} , \mathcal{N}_0|_{V_0} \right) @> \nabla_{\mathcal{N}_0}^2|_{V_0}>> \cdots 
\end{CD}$
\end{center}
which induces a homomorphism $r_0^*:\mathbb{H}^1\left(W, \mathcal{N}_0^\bullet\right) \to \mathbb{H}^1\left( V_0, \mathcal{N}_0^\bullet |_{V_0}\right)$. We say that $V_0$ is foliated semi-regular if the image $r_0^*\mathbb{H}^1\left(W, \mathcal{N}_0^\bullet\right)=0$.
\end{definition}

\subsection{Theorem of existence}\label{ia30}\

We extend the argument in \cite{Kod59} in the context of foliated deformations (see \cite{Kod59} p.484-493). We tried to maintain notional consistency with \cite{Kod59}. Let $\left(W, \Theta_{\mathcal{F}_0}\right)$ be a foliated complex manifold of dimension $n+1\geq 2$ with $\Theta_{\mathcal{F}_0}$ locally free and let $V_0$ be a compact non-degenerate invariant complex submanifold of $\left(W, \Theta_{\mathcal{F}_0} \right)$ of dimension $n$. In what follows we denote by $p$ a point on $W$ and by $\left( w^1(p),..., w^{n+1}(p) \right)$ the coordinate of $p$ with respect to a system of local holomorphic coordinate $\left(w^1,...w^{n+1} \right)$ on $W$. We choose a locally finite covering $\mathcal{U}=\left\{ U_i \right\}$ of $W$ such that
\begin{enumerate}
\item each neighborhood $U_i$ is a polycylinder: $U_i =\left\{ p | \left| w_i^1(p) \right|<1,..., \left| w_i^{n+1}(p) \right|<1 \right\}$ where $\left(w_i^1,..., w_i^{n+1} \right)$ is a system of local holomorphic coordinates which covers the closure of $U_i$.
\item $V_0 \cap U_i$ coincides with the coordinate plane $w_i^{n+1}=0$ if $V_0\cap U_i$ is not empty.
\item $V_0\cap U_i\cap U_k$ is not empty if $V_0\cap U_i, V_0\cap U_k$ and $U_i\cap U_k$ are not empty.
\item if $V_0 \cap U_i$ is not empty, we write $w_i= w_i^{n+1}, z_i= w_i^1,..., z_i^n= w_i^n$.
\item $\Gamma\left( U_i, \Theta_{\mathcal{F}_0} \right)$ is generated by $T_{0i}^1,..., T_{0i}^p\in \Gamma\left( U_i, \Theta_W \right)$ with $T_{0i}^\alpha= \sum_{\beta=1}^p r_{0ij}^{\alpha\beta}T_{0j}^\beta$ for $r_{0ij}^{\alpha\beta}\in \Gamma\left( U_i\cap U_j, \mathcal{O}_W\right)$, and $\left[ T_{0i}^\alpha, T_{0i}^\beta \right] = \sum_{\gamma=1}^p g_{0i\alpha\beta}^\gamma T_{0i}^\gamma$ for $g_{0i\alpha\beta}^\gamma \in \Gamma\left( U_i, \mathcal{O}_W \right)$.
\item We denote the restriction of $T_{0i}^\alpha$ to $U_i\cap V_0$ by $V_{0i}^\alpha$. Then $\Gamma\left(U_i\cap V_0, \Theta_{\mathcal{F}_{V_0}}\right)$ is generated by $V_{0i}^1,..., V_{0i}^p\in \Gamma\left( U_i\cap V_0, \Theta_{V_0}\right)$ with $V_{0i}^\alpha = \sum_{\beta=1}^p r_{0ij}^{\alpha\beta}(p) V_{0j}^\beta$ for $p\in V_0 \cap U_i\cap U_j$.
\end{enumerate}

Let $S_{i|0}(p)= w_i(p)$ if $V_0 \cap U_i\ne \emptyset$ and $S_{i|0}=1$ if $V_0\cap U_i=\emptyset$. If we let
\begin{align*}
f_{ik|0}(p)&:= \frac{S_{i|0}(p)}{S_{k|0}(p)}, \,\,\,\,\,\textnormal{for}\,\,\, p\in U_i\cap U_k\\
h_{i|0}^\alpha(p)&:= \left[ T_{0i}^\alpha, \log S_{i|0}(p) \right],\,\,\,\,\,\textnormal{for}\,\,\,p\in U_i
\end{align*}
and define $h_{i|0}\in \Gamma\left( U_i, \mathscr{H}om_{\mathcal{O}_W}\left( \Theta_{\mathcal{F}_0},  \mathcal{O}_W \right) \right)$ by $T_{0i}^\alpha \mapsto h_{i|0}^\alpha(p),\alpha=1,...,p$, then the system $\left( \left\{ f_{ik|0}(p)\right\}, \left\{ h_{i|0}\right\} \right)$ defines the foliated line bundle $\left(\mathcal{N}_0, \nabla_{\mathcal{N}_0}\right)$ on $\left( W, \Theta_{\mathcal{F}_0} \right)$. Let $\left\{ \beta_1,..., \beta_m \right\}$ be a basis of $\mathbb{H}^0\left( V_0, \mathcal{N}_0^\bullet|_{V_0} \right)$. Each $\beta_r$ is a holomorphic section of $\mathcal{N}_0$ over $V_0$ and $\beta_r$ is written in the form via the identification $\mathcal{N}_0|_{U_i}\cong U_i\times \mathbb{C}$,
\begin{align*}
\beta_r: p\to \left( p, \beta_{ri}(p) \right)
\end{align*}
where $\beta_{ri}(p)$ are holomorphic functions on $V_0\cap U_i$ satisfying
\begin{align}
\beta_{ri}(p)&= f_{ik|0}(p)\beta_{rk}(p),\,\,\,\,\,\textnormal{for}\,\,\,p\in V_0 \cap U_i\cap U_k\\
\left[ V_{0i}^\alpha, \beta_{ri}(p)\right]&= h_{i|0}^\alpha(p) \beta_{ri}(p), \,\,\,\alpha=1,...,p,\,\,\,\,\,\,\textnormal{for}\,\,\,p\in V_0 \cap U_i \label{ia3}
\end{align}
With this preparation, we prove

\begin{theorem}[Theorem of existence]\label{a10}
If $V_0$ is foliated semi-regular, then there exists a foliated analytic family $\mathcal{V} \subset (W\times M, \pi^*\Theta_{\mathcal{F}_0})\xrightarrow{\omega} M$ of compact non-degenerate invariant complex submanifolds of $\left(W, \Theta_{\mathcal{F}_0}\right)$ containing $V_0$ as the fibre $\omega^{-1}(0)$ over $0 \in M$ such that the characteristic map
\begin{align*}
\rho_{d,0}:T_0 \left(M\right) &\to \mathbb{H}^0\left( V_0, \mathcal{N}_0^\bullet |_{V_0} \right) \\
             \frac{\partial}{\partial t} & \mapsto \left(\frac{\partial V_t}{\partial t} \right)_{t=0}
\end{align*}
is an isomorphism.
\end{theorem}

\begin{proof}
Let $N$ be a spherical neighborhood of $0$ on the space of $m$ complex variables $t_1,..., t_m$, where $m=\dim \mathbb{H}^0\left( V_0, \mathcal{N}_0^\bullet|_{V_0} \right)$. In order to prove Theorem \ref{a10}, it suffices to construct a system $\{S_i(p,t)\}$ of holomorphic functions $S_i(p,t)$ defined on $U_i\times N$ and a system $\{f_{ik}(p,t)\}$ of non-vanishing holomorphic functions $f_{ik}(p,t)$ defined on $\left(U_i\cap U_k\right)\times N$ and a system $\left\{ h_i^\alpha(p,t)\right\}$, $\alpha=1,..., p$ of holomorphic functions $h_i^\alpha(p,t)$ defined on $U_i\times N$ such that
\begin{align}
&S_i(p,t)=f_{ik}(p,t)S_k(p,t),\,\,\,\text{for}\,\,\,p\in U_i\cap U_k \label{a13}\\
&\left[ T_{0i}^\alpha, S_i(p,t) \right]= h_i^\alpha(p,t) S_i(p,t),\,\,\,\,\,\text{for}\,\,\,p\in U_i,\alpha=1,..., p, \label{a14}\\
&S_i(p,0)=S_{i|0}(p), \,\,\,f_{ik}(p,0)=f_{ik|0}(p), \,\,\, h_i^\alpha(p,0)=h_{i|0}^\alpha(p) \label{ia24} \\
&S_i(p,t)\ne 0,\,\,\,\,\,\text{if}\,\,\,V_0\cap U_i=\emptyset \label{ia25} \\
&\frac{\partial S_i(p,t)}{\partial t_r}|_{t=0}=\beta_{ri}(p),\,\,\,r=1,...,m. \label{ia26}
\end{align}
We write $S_i(p,t),f_{ik}(p,t)$ and $h_i^\alpha(p,t),\alpha=1,...,p$ in the forms
\begin{align*}
S_i(p,t)=S_{i|0}(p)+ \sum_{\mu=1}^\infty S_{i|\mu}(p,t),\,\,\,\,\,\,\,f_{ik}(p,t)= f_{ik|0}(p)+\sum_{\mu=1}^\infty f_{ik|\mu}(p,t),\,\,\,\,\,\,\,\,\,h_i^\alpha(p,t)= h_{i|0}^\alpha(p)+ \sum_{\mu=1}^\infty h_{i\mu}^\alpha(p,t)
\end{align*}
where $S_{i|\mu}(p,t), f_{ik|\mu}(p,t)$ and $h_{i|\mu}^\alpha(p,t),\alpha=1,...,p$ are homogeneous polynomials in $t= \left( t_1,..., t_m \right)$ of degree $\mu$ whose coefficients are holomorphic functions on $U_i$, on $U_i\cap U_k$, and on $U_i$, respectively. Let
\begin{align}
S_i^\mu(p,t)&= S_{i|0}(p) + \sum_{\lambda=1}^\mu S_{i |\lambda}(p,t) \label{ia2}\\
f_{ik}^\mu(p,t)&= f_{ik|0}(p) + \sum_{\lambda=1}^\mu f_{ik|\lambda}(p,t) \label{ia12} \\
h_i^{\alpha \mu}(p,t)&= h_{i|0}^\alpha(p) + \sum_{\lambda=1}^\mu h_{i|\lambda}^\alpha (p,t),\,\,\,\,\,\,\,\alpha=1,...,p
\end{align}

\begin{notation}\label{a12}
We write the power series expansion of a holomorphic function $P(t)$ in $t_1,...,t_m$ defined on a neighborhood of the origin $0$ in the form$:$ $P(t)= P(0)+ P_1(t) + \cdots + P_\mu(t) + \cdots$, where $P_\mu(t)$ denotes a homogeneous polynomial of degree $\mu$ in $t_1,...,t_m$. We set $P^\mu(t):= P(0)+ P_1(t) + \cdots + P_\mu(t)$. We write $\left[ P(t)\right]_\mu$ for $P_\mu(t)$ when we substitute a complicated expression for $P(t)$. For any power series $P(t)$ and $Q(t)$ in $t=\left( t_1,..., t_m \right)$, we indicate $P(t)\equiv_\mu Q(t)$ that $P(t)- Q(t)$ contains no terms of degree $\leq \mu$ in $t$.
\end{notation}

By Notation \ref{a12}, $(\ref{a13})$ and $(\ref{a14})$ are equivalent to the system of congruences
\begin{align}
S_i^\mu(p,t) &\equiv_\mu f_{ik}^\mu(p,t)S_k^\mu(p,t) \label{a15} \\
\left[ T_{0i}^\alpha, S_i^\mu(p,t)\right] &\equiv_\mu h_i^{\alpha \mu}(p,t)S_i^\mu(p,t),\,\,\,\,\,\alpha=1,...,p,\,\,\,\,\,\mu=1,2,3, \cdots \label{a16}
\end{align}
We will construct $S_{i|\mu}(p,t), f_{ik|\mu}(p,t)$ and $h_{i|\mu}^\alpha(p,t),\alpha=1,...,p$ by induction on $\mu$ satisfying $(\ref{a15})$ and $(\ref{a16})$. We assume the following special forms for $S_{i|\mu}(p,t),\mu\geq 1$:
\begin{align}\label{ia1}
S_{i|\mu}(p,t):=\begin{cases} \psi_{i|\mu}\left(z_i(p),t) \right) & \textnormal{if}\,\,\, V_0\cap U_i\ne \emptyset \\
 0 & \textnormal{if}\,\,\, V_0 \cap U_i = \emptyset
\end{cases}
\end{align}
where $z_i(p)=\left( z_i^1(p),..., z_i^n(p) \right)$ and $\psi_{i|\mu} (z_i,t)$ is a homogeneous polynomial of degree $\mu$ in $t$ whose coefficients are holomorphic functions of $z_i=\left( z_i^1,..., z_i^n \right)$ defined on the polycylinder $\left| z_i^1\right|<1,..., \left| z_i^n\right|<1$.

We define $\psi_{i|1}\left(z_i,t \right)$ by
\begin{align}\label{iaa9}
\psi_{i|1}\left(z_i(p), t \right)= \sum_{r=1}^m t_r \beta_{ri}(p), \,\,\, p\in V_0\cap U_i.
\end{align}
and determine $S_{i|0}(p,t), S_i^1(p,t)$ by $(\ref{ia1})$ and $(\ref{ia2})$. By letting $f_{ik|1}(p,t)= \frac{S_{i|1}(p,t)- f_{ik|0}(p)S_{k|1}(p,t)}{S_{k|0}(p)}$, $f_{ik}^1(p,t)=f_{ik|0}(p) + f_{ik|1}(p,t)$ is holomorphic in $p$ and satisfies $(\ref{a15})_1$ (for the detail, see \cite{Kod59} p.486).

On the other hand, we note that $\left[ T_{0i}^\alpha, S_i^1(p,t)\right]\equiv_1 h_i^{\alpha 1} (p,t) S_i^1(p,t)$ is equivalent to $\left[T_{0i}^\alpha, S_{i|1}(p,t)\right]= h_{i|0}^\alpha(p) S_{i|1}(p,t)+ h_{i|1}^\alpha(p,t) S_{i|0}(p)$. By letting
\begin{align*}
h_{i|1}^\alpha(p,t)= \frac{\left[ T_{0i}^\alpha, S_{i|1}(p,t) \right] - h_{i|0}^\alpha(p) S_{i|1}(p,t) }{S_{i|0}(p)} 
\end{align*}
$h_i^{\alpha 1}(p,t)= h_{i|0}^\alpha(p)+ h_{i|1}^\alpha(p,t)$ is holomorphic in $p$ by $(\ref{ia3})$ and satisfies $(\ref{a16})_1$.

Now we suppose that we have already constructed $S_i^\mu(p,t), f_{ik}^\mu(p,r), h_i^{\alpha\mu}(p,t),\alpha=1,...,p$ satisfying $(\ref{a15})_\mu$ and $(\ref{a16})_\mu$. Then we note that
\begin{align*}
\left[ T_{0i}^\alpha, \left[ T_{0i}^\beta, S_i^\mu\right]\right]&\equiv_\mu \left[ T_{0i}^\alpha, h_i^{\beta \mu} S_i^\mu\right] \equiv_\mu \left[ T_{0i}^\alpha,  h_i^{\beta \mu}\right] S_i^\mu + h_i^{\beta \mu}\left[ T_{0i}^\alpha, S_i^\mu\right] \equiv_\mu   \left[ T_{0i}^\alpha,  h_i^{\beta \mu}\right] S_i^\mu  + h_i^{\beta \mu} h_i^{\alpha \mu} S_i^\mu\\
\left[ T_{0i}^\alpha, \left[ T_{0i}^\beta, S_i^\mu\right]\right]&\equiv_\mu \left[ T_{0i}^\beta, \left[ T_{0i}^\alpha, S_i^\mu\right] \right]+ \left[\left[ T_{0i}^\alpha, T_{0i}^\beta\right], S_i^\mu  \right] \equiv_{\mu} \left[ T_{0i}^\beta, h_i^{\alpha \mu} S_i^\mu \right] + \sum_{\gamma=1}^p g_{0i\alpha\beta}^\gamma \left[ T_{0i}^\gamma , S_i^\mu \right] \\
                        &\equiv_\mu \left[ T_{0i}^\beta, h_i^{\alpha \mu}\right] S_i^\mu + h_i^{\alpha \mu} h_i^{\beta \mu}S_i^\mu + \sum_{\gamma=1}^p g_{0i\alpha\beta}^\gamma h_i^{\gamma \mu} S_i^\mu
\end{align*}
This implies that $\left( \left[ T_{0i}^\alpha, h_i^{\beta \mu}\right]- \left[ T_{0i}^\beta, h_i^{\alpha \mu} \right] - \sum_{\gamma=1}^p g_{0i\alpha\beta}^\gamma h_i^{\gamma \mu}      \right) S_i^\mu \equiv_\mu 0$, so that we obtain
\begin{align}\label{ia11}
 \left[ T_{0i}^\alpha, h_i^{\beta \mu}\right]- \left[ T_{0i}^\beta, h_i^{\alpha \mu} \right] - \sum_{\gamma=1}^p g_{0i\alpha\beta}^\gamma h_i^{\gamma \mu}      \equiv_\mu 0 \Longrightarrow  \left[ T_{0i}^\alpha, h_i^{\beta \mu}\right]- \left[ T_{0i}^\beta, h_i^{\alpha \mu} \right] - \sum_{\gamma=1}^p g_{0i\alpha\beta}^\gamma h_i^{\gamma \mu}   = 0 
\end{align}
We also note that since $S_i^\mu \equiv_\mu f_{ik}^\mu S_k^\mu$, we have
\begin{align*}
& h_i^{\alpha \mu} f_{ik}^\mu S_k^\mu \equiv_\mu h_i^{\alpha \mu} S_i^\mu \equiv_\mu \left[ T_{0i}^\alpha, S_i^\mu \right] \equiv_\mu \left[ T_{0i}^\alpha, f_{ik}^\mu \right] S_k^\mu + f_{ik}^\mu \left[ T_{0i}^\alpha, S_k^\mu \right] \equiv_\mu \left[ T_{0i}^\alpha, f_{ik}^\mu \right] S_k^\mu + f_{ik}^\mu \sum_{\beta=1}^p r_{0ik}^{\alpha\beta} h_k^{\beta \mu} S_k^\mu\\
&  \iff \left( \left[ T_{0i}^\alpha, f_{ik}^\mu \right] + f_{ik}^\mu \left( \sum_{\beta=1}^p r_{0ik}^{\alpha\beta} h_k^{\beta \mu} - h_i^{\alpha \mu}\right) \right) S_k^\mu \equiv_\mu 0
\end{align*}
so that we obtain
\begin{align} \label{ia10}
\left[ T_{0i}^\alpha, f_{ik}^\mu \right] + f_{ik}^\mu \left( \sum_{\beta=1}^p r_{0ik}^{\alpha\beta} h_k^{\beta \mu} - h_i^{\alpha \mu}\right)\equiv_\mu 0
\end{align}

We define homogeneous polynomials $\psi_{ik|\mu+1}(p,t)$ in $t$ of degree $\mu+1$ whose coefficients are in $\Gamma(V_0\cap U_i\cap U_k, \mathcal{O}_{V_0})$ and homogenous polynomials $W_{i|\mu+1}^\alpha(p,t),\alpha=1,...,p$ of degree $\mu+1$, whose coefficient are in $\Gamma( U_i \cap V_0, \mathcal{O}_{V_0})$ by
\begin{align}
\psi_{ik|\mu+1}(p,t)&\equiv_{\mu+1} f_{ik}^\mu(p,t)S_k^\mu(p,t) - S_i^\mu(p,t)\,\,\,\,\,\textnormal{for}\,\,\,p\in V_0 \cap U_i \cap U_k\\
W_{i|\mu+1}^\alpha (p,t)&\equiv_{\mu+1}\left[ V_{0i}^\alpha, S_i^\mu(p,t)\right]- h_i^{\alpha\mu}(p,t) S_i^\mu(p,t)\,\,\,\,\,\,\textnormal{for}\,\,\, p \in V_0 \cap U_i \label{ia14}
\end{align}
Then we have (for the detail, see \cite{Kod59} p.487)
\begin{align}\label{ia7}
\psi_{ik|\mu+1}(p,t)= \psi_{ij|\mu+1}(p,t) + f_{ij|0}(p)\psi_{jk|\mu+1}(p,t)\,\,\,\,\,\textnormal{for}\,\,\,p\in V_0\cap U_i\cap U_j\cap U_k
\end{align}

On the other hand, let $\tilde{W}_{i|\mu+1}^\beta \equiv_{\mu+1} \left[T_{0i}^\beta, S_i^\mu(p,t)   \right] - h_i^{\beta \mu}(p,t) S_i^\mu(p,t)$ for $p\in U_i$. Then from $(\ref{ia11})$, we obtain
{\small{\begin{align}\label{ia6}
\left[ T_{0i}^\alpha, \tilde{W}_{i|\mu+1}^\beta  \right]& \equiv_{\mu+1} \left[ T_{0i}^\alpha, \left[ T_{0i}^\beta, S_i^\mu\right] \right] - \left[ T_{0i}^\alpha, h_i^{\beta \mu}\right] S_i^\mu - h_i^{\beta \mu} \left[ T_{0i}^\alpha, S_i^\mu \right] \\
 &\equiv_{\mu+1} \left[ T_{0i}^\beta, \left[ T_{0i}^\alpha, S_i^\mu\right] \right] +\left[\left[T_{0i}^\alpha, T_{0i}^\beta \right], S_i^\mu \right] - \left[ T_{0i}^\alpha, h_i^{\beta \mu}\right] S_i^\mu- h_i^{\beta \mu}\tilde{W}_{i|\mu+1}^\alpha - h_i^{\beta \mu} h_i^{\alpha \mu} S_i^\mu \notag \\
 &\equiv_{\mu+1} \left[ T_{0i}^\beta, \tilde{W}_{i|\mu+1}^\alpha \right] + \left[ T_{0i}^\beta, h_i^{\alpha \mu} S_i^\mu \right] + \sum_{\gamma=1}^p g_{0i\alpha\beta}^\gamma \left[ T_{0i}^\gamma, S_i^\mu\right] - \left[ T_{0i}^\alpha, h_i^{\beta \mu}\right] S_i^\mu - h_i^{\beta \mu}\tilde{W}_{i|\mu+1}^\alpha - h_i^{\beta \mu} h_i^{\alpha \mu }  S_i^\mu \notag  \\
 &\equiv_{\mu+1} \left[ T_{0i}^\beta, \tilde{W}_{i|\mu+1}^\alpha \right] +\left[ T_{0i}^\beta, h_i^{\alpha \mu} \right] S_i^\mu  + h_i^{\alpha \mu} \tilde{W}_{i|\mu+1}^\beta + \sum_{\gamma=1}^p g_{0i\alpha\beta}^\gamma \tilde{W}_{i|\mu+1}^\gamma + \sum_{\gamma=1}^p g_{0i\alpha\beta}^\gamma h_i^{\gamma \mu} S_i^\mu - \left[ T_{0i}^\alpha, h_i^{\beta\mu}\right] S_i^\mu- h_i^{\beta\mu}\tilde{W}_{i|\mu+1}^\alpha \notag \\
 &\equiv_{\mu+1} \left[ T_{0i}^\beta, \tilde{W}_{i|\mu+1}^\alpha \right] + \sum_{\gamma=1}^p g_{0i\alpha\beta}^\gamma \tilde{W}_{i|\mu+1}^\gamma + h_{i|0}^\alpha \tilde{W}_{i|\mu+1}^\beta - h_{i|0}^\beta \tilde{W}_{i|\mu+1}^\alpha \notag 
\end{align}}}
Then by restricting $(\ref{ia6})$ to $V_0$, we obtain
\begin{align}\label{ia8}
\left[ V_{0i}^\alpha, W_{i|\mu+1}^\beta \right] - h_{i|0}^\alpha W_{i|\mu+1}^\beta - \left( \left[ V_{0i}^\beta, W_{i|\mu+1}^\alpha \right] - h_{i|0}^\beta W_{i|\mu+1}^\alpha \right) - \sum_{\gamma=1}^p g_{0i\alpha\beta}^\gamma W_{i|\mu+1}^\gamma = 0
\end{align}

We note that $\left[ V_{0i}^\alpha, \psi_{ik|\mu+1}\right]\equiv_{\mu+1} \left[ T_{0i}^\alpha, f_{ik}^\mu S_k^\mu\right] |_{V_0}- \left[ T_{0i}^\alpha, S_i^\mu \right]|_{V_0}$. Then from $(\ref{ia10})$ we have
\begin{align}\label{ia5}
\left[ T_{0i}^\alpha, f_{ik}^\mu S_k^\mu\right] - \left[ T_{0i}^\alpha, S_i^\mu \right]& \equiv_{\mu+1}\left[ T_{0i}^\alpha, f_{ik}^\mu \right] S_k^\mu + f_{ik}^\mu \left[ T_{0i}^\alpha, S_k^\mu \right]  - \tilde{W}_{i|\mu+1}^\alpha -  h_i^{\alpha \mu} S_i^\mu\\
&\equiv_{\mu+1} \left[ T_{0i}^\alpha, f_{ik}^\mu \right]S_k^\mu + \sum_{\beta=1}^p r_{0ik}^{\alpha\beta} f_{ik}^\mu \left[ T_{0k}^\beta,  S_k^\mu \right] - \tilde{W}_{i|\mu+1}^\alpha - h_i^{\alpha \mu} \left(f_{ik}^\mu S_k^\mu - \psi_{ik|\mu+1} \right) \notag \\
&\equiv_{\mu+1} \left[ T_{0i}^\alpha, f_{ik}^\mu \right] S_k^\mu + f_{ik|0} \sum_{\beta=1}^p r_{0ik}^{\alpha\beta} \tilde{W}_{k|\mu+1}^\beta + f_{ik}^\mu \sum_{\beta=1}^p r_{ik}^{\alpha\beta} h_k^{\beta\mu} S_k^\mu - \tilde{W}_{i|\mu+1}^\alpha - h_i^{\alpha \mu} f_{ik}^\mu S_k^\mu + h_{i|0}^{\alpha } \psi_{ik|\mu+1} \notag \\
&\equiv_{\mu +1} f_{ik|0}\sum_{\beta=1}^p r_{0ij}^{\alpha\beta} \tilde{W}_{k|\mu+1}^\beta - \tilde{W}_{i|\mu+1}^\alpha + h_{i|0}^\alpha \psi_{ik|\mu+1}^\alpha \notag
\end{align}
Then by restricting $(\ref{ia5})$ to $V_0$, we obtain
\begin{align}\label{ia9}
W_{i|\mu+1}^\alpha- f_{ik|0}\sum_{\beta=1}^p r_{0ij}^{\alpha\beta} W_{k|\mu+1}^\beta + \left[ V_{0i}^\alpha, \psi_{ik|\mu+1}\right] - h_{i|0}^\alpha \psi_{ik|\mu+1}^\alpha =0
\end{align}

Now we define $W_{i|\mu+1}\in \Gamma\left( V\cap U_i, \mathscr{H}om_{\mathcal{O}_{V_0}}\left( \Theta_{\mathcal{F}_{V_0}}, \mathcal{N}_0|_{V_0} \right) \right)$ in the following way:
\begin{align*}
W_{i|\mu+1}: \Gamma\left( V_0\cap U_i, \Theta_{\mathcal{F}_{V_0}} \right) &\to \Gamma\left( V\cap  U_i, \mathcal{N}_0|_{V_0}\right)\cong \Gamma\left(V_0 \cap U_i, \mathcal{O}_{V_0} \right) \\
                                     V_{0i}^\alpha &\mapsto  W_{i|\mu+1}^\alpha
\end{align*}
and then linearly extends to $\Gamma\left( V_0\cap U_i, \Theta_{\mathcal{F}_{V_0}} \right)$. Then $(\ref{ia7}),(\ref{ia8})$ and $(\ref{ia9})$, $\left( \psi_{\mu+1}(t), W_{\mu+1}(t)\right):=\left(\left\{\psi_{ik|\mu+1}(p,t) \right\}, \left\{ W_{i|\mu+1}(p,t) \right\} \right)\in C^1\left( \mathcal{U}\cap V_0, \mathcal{N}_0|_{V_0} \right) \bigoplus C^0\left(\mathcal{U}\cap V_0, \mathscr{H}om_{\mathcal{O}_{V_0}}\left( \Theta_{\mathcal{F}_{V_0}}, \mathcal{N}_0|_{V_0} \right) \right)$ defines a $1$-cocycle in the following \v Cech resolution of $\mathcal{N}_0^\bullet |_{V_0}$:
{\small{\begin{center}
$\begin{CD}
\cdots \\
@A\nabla_{\mathcal{N}_0}^2|_{V_0}AA \\
C^0\left( \mathcal{U}\cap V_0, \mathscr{H}om_{\mathcal{O}_{V_0}}\left( \bigwedge^2 \Theta_{\mathcal{F}_{V_0}}, \mathcal{N}_0|_{V_0} \right) \right) @>\delta >> \cdots\\ 
@A\nabla_{\mathcal{N}_0}^1|_{V_0}AA @A\nabla_{\mathcal{N}_0}^1|_{V_0}AA \\
C^0\left(\mathcal{U}\cap V_0, \mathscr{H}om_{\mathcal{O}_{V_0}}\left(  \Theta_{\mathcal{F}_{V_0}}, \mathcal{N}_0|_{V_0} \right) \right) @>-\delta>> C^1\left( \mathcal{U}\cap V_0, \mathscr{H}om_{\mathcal{O}_{V_0}}\left(  \Theta_{\mathcal{F}_{V_0}}, \mathcal{N}_0|_{V_0} \right)\right) @>\delta>> \\
@A \nabla_{\mathcal{N}_0}^0|_{V_0}AA @A\nabla_{\mathcal{N}_0}^0|_{V_0}AA @A\nabla_{\mathcal{N}_0}^0|_{V_0}AA \\
C^0\left(\mathcal{U}\cap V_0, \mathcal{N}_0|_{V_0} \right) @>\delta>> C^1\left( \mathcal{U}\cap V_0, \mathcal{N}_0|_{V_0} \right) @>-\delta>> C^2\left( \mathcal{U}\cap V_0, \mathcal{N}_0|_{V_0} \right) @>\delta>> \cdots
\end{CD}$
\end{center}}}

Next we show that if $\left( \psi_{\mu+1}(t), W_{\mu+1}(t)\right)$ vanishes identically, we can construct $S_i^{\mu+1}(p,t), f_{ik}^{\mu+1}(p,t)$ and $h_i^{\alpha (\mu+1)}(p,t),\alpha=1,...,p$, satisfying $(\ref{a15})_{\mu+1}$ and $(\ref{a16})_{\mu+1}$. Indeed, let us assume that $\left(\psi_{\mu+1}(t), W_{\mu+1}(t) \right)$ vanishes identically. Then there exists homogeneous polynomials $\phi_{i|\mu+1}(p,t)$ in $t$ of degree $\mu+1$ whose coefficient are holomorphic functions on $V_0\cap U_i$ such that
\begin{align}
\psi_{ik|\mu+1}(p,t)&=\phi_{i|\mu+1}(p,t)- f_{ik|0}(p)\phi_{k|\mu+1}(p,t)\,\,\,\,\,\,\textnormal{for}\,\,\, p\in V_0 \cap U_i\cap U_k \label{iaa10}\\
W_{i|\mu+1}^\alpha(p,t)&= - \left[ V_{0i}^\alpha, \phi_{i|\mu+1}(p,t)\right]  + h_{i|0}^\alpha(p) \phi_{i|\mu+1}(p,t)\,\,\,\,\,\textnormal{for}\,\,\, p\in V_0 \cap U_i \label{ia13}
\end{align}

We define $\psi_{i|\mu+1}(z_i,t):=\psi_{i|\mu+1}\left(z_i(p),t\right)= \phi_{i|\mu+1}(p,t),p\in V_0\cap U_i$ and determine $S_{i|\mu+1}(p,t)$ by $(\ref{ia1})$ and $S_i^{\mu+1}(p,t)$ by $(\ref{ia2})$. We define $f_{ik|\mu+1}(p,t)\equiv_{\mu+1}\frac{S_i^\mu(p,t)- f_{ik}^\mu(p,t) S_k^\mu(p,t)+ S_{i|\mu+1}(p,t) - f_{ik|0}(p)S_{k|\mu+1}(p,t)}{S_{k|0}(p)}$ and determine $f_{ik}^{\mu+1}(p,t)$ by $(\ref{ia12})$. Then $S_i^{\mu+1}(p,t)$ and $f_{ik}^{\mu+1}(p,t)$ satisfy $(\ref{a15})_{\mu+1}$ (for the detail, see \cite{Kod59} p.488).

On the other hand, we note that from $(\ref{ia13})$, we have
\begin{align} \label{ia15}
W_{i|\mu+1}^\alpha(p,t)= - \left[ T_{0i}^\alpha, S_{i|\mu+1}(p,t)\right]|_{V_0} + h_{i|0}^\alpha(p) S_{i|\mu+1}(p,t) \,\,\,\,\,\textnormal{for}\,\,\, p\in V_0\cap U_i
\end{align}
We set
\begin{align} \label{ia16}
h_{i|\mu+1}^\alpha(p,t):\equiv_{\mu+1} \frac{\Phi_i^{\alpha \mu}(p,t)}{S_{i|0}(p)} = \frac{ \left[ T_{0i}^\alpha, S_i^\mu(p,t)\right] - h_i^{\alpha \mu}(p,t) S_i^\mu(p,t)  +\left[ T_{0i}^\alpha, S_{i|\mu+1}(p,t)\right] - h_{i|0}^\alpha (p) S_{i|\mu+1}(p,t)}{S_{i|0}(p)} 
\end{align}
Since $\Phi_i^{\alpha\mu}(p,t)\equiv_{\mu+1} 0$ for $p\in V_0\cap U_i$ from $(\ref{ia14})$ and $(\ref{ia15})$, we see that $h_{i|\mu+1}^\alpha(p,t)$ are holomorphic in $p$ and we have from $(\ref{ia16})$
\begin{align*}
\left[ T_{0i}^\alpha, S_i^\mu(p,t) + S_{i|\mu+1}(p,t) \right] & \equiv_{\mu+1} h_i^{\alpha \mu}(p,t) S_i^\mu(p,t)+h_{i|0}^\alpha(p) S_{i|\mu+1}(p,t) + h_{i|\mu+1}^\alpha(p,t) S_{i|0}(p) \\
 & \equiv_{\mu+1} \left( h_i^{\alpha \mu}(p,t) + h_{i|\mu+1}^\alpha(p,t) \right) \left( S_i^\mu(p,t)+ S_{i|\mu+1}(p,t)\right),
\end{align*}
so that $S_i^{\mu+1}(p,t)$ and $h_i^{\alpha(\mu+1)}(p,t)$ satisfies $(\ref{a16})_{\mu+1}$.

Now we prove that $\left( \psi_{\mu+1}(t), W_{\mu+1}(t) \right)$ vanishes identically if $V_0$ is foliated semi-regular. For this purposes it suffices to construct a polynomial $\left( \left\{\eta_{ik}(p,t) \right\}, \left\{ \omega_i(p,t) \right\} \right)$ in $t$ of degree $\mu+1$ with coefficients in $\mathbb{H}^1\left( W, \mathcal{N}_0^\bullet \right)$ such that 
\begin{align}
\psi_{ik|\mu+1}(p,t)&=\eta_{ik}(p,t),\,\,\,\,\,\text{for}\,\,\,p\in V_0\cap U_i\cap U_k \label{ia17}\\
W_{i|\mu+1}(p,t)&=\omega_i(p,t),\,\,\,\,\,\,\,\text{for}\,\,\, p\in V_0\cap U_i \label{ia18}
\end{align}
In fact, $\left( \left\{ \eta_{ik}(p,t)\right\}, \left\{ \omega_i(t) \right\} \right)$ represents a polynomial  $\left(\eta(t), \omega(t) \right)$ in $t$ with coefficients in $\mathbb{H}^1\left( W, \mathcal{N}_0^\bullet \right)$, and $(\ref{ia17})$ and $(\ref{ia18})$ imply that $\left( \psi_{\mu+1}(t), W_{\mu+1}(t) \right)= r_0^* \left( \eta(t), \omega(t) \right)$. Hence $\left(\psi_{\mu+1}(t), W_{\mu+1}(t) \right)$ vanishes if $V_0$ is foliated semi-regular.

\begin{lemma}[see \cite{Kod59} Lemma 1 p.488]
For each integer $\lambda \leq \mu$, there exist polynomials $g_{ik}:= g_{ik}^\lambda(p,t)$ in $t$ of degree $\lambda$ whose coefficients are holomorphic functions in $p$ defined on $U_i\cap U_k$ such that
\begin{align}\label{ia19}
f_{ik|0}(p)\exp g_{ik}^\lambda(p,t)\equiv_\lambda f_{ik}^\lambda (p,t)
\end{align}
\end{lemma}
We define polynomials $\hat{f}_{ik}^{\mu+1}:=\hat{f}_{ik}^{\mu+1}(p,t)\equiv_{\mu+1} f_{ik|0}(p)\exp g_{ik}^\mu(p,t)$ in $t$ of degree $\mu+1$. Then $\hat{f}_{ik}^{\mu+1}(p,t)\equiv_\mu f_{ik}^\mu(p,t)$ and $S_i^\mu(p,t)\equiv_\mu \hat{f}_{ik}^{\mu+1}(p,t) S_k^\mu(p,t)$. By letting $\eta_{ik}(p,t)\equiv_{\mu+1} \hat{f}_{ik}^{\mu+1}(p,t) S_k^\mu(p,t) - S_i^\mu(p,t)$, we get (for the detail, see \cite{Kod59} p.489)
\begin{align}\label{ia22}
\eta_{ik}(p,t)= \eta_{ij}(p,t)+ f_{ij|0}(p)\eta_{jk}(p,t)
\end{align}

On the other hand, writing $f_{ik}^\mu:=f_{ik}^\mu (p,t)$ and $h_i^{\alpha\mu}:=h_i^{\alpha \mu}(p,t)$, we note that from $(\ref{ia10})$, we have $\left[ T_{0i}^\alpha, f_{ik}^\mu \right] + f_{ik}^\mu \left( \sum_{\beta=1}^p r_{0ik}^{\alpha\beta} h_k^{\beta \mu} - h_i^{\alpha \mu}\right)\equiv_\mu 0$. Since $f_{ik|0}\exp\left( g_{ik}^\mu\right)\equiv_\mu f_{ik}^\mu$ by (\ref{ia19}), we have
\begin{align}
&\left[ T_{0i}^\alpha, f_{ik|0}\exp\left( g_{ik}^\mu\right) \right] + f_{ik|0}\exp\left( g_{ik}^\mu\right)\left( \sum_{\beta=1}^p r_{0ik}^{\alpha\beta} h_k^{\beta \mu} - h_i^{\alpha \mu}\right) \equiv_\mu 0 \notag \\
&\iff \left[ T_{0i}^\alpha, \log \left( f_{ik|0} \exp\left( g_{ik}^\mu \right) \right) \right] +\sum_{\beta=1}^p r_{0ik}^{\alpha\beta} h_k^{\beta \mu} - h_i^{\alpha \mu} \equiv_\mu 0 \notag \\
&\iff \left[ T_{0i}^\alpha, \log f_{ik|0}\right] + \left[ T_{0i}^\alpha, g_{ik}^\mu \right] +\sum_{\beta=1}^p r_{0ik}^{\alpha\beta} h_k^{\beta \mu} - h_i^{\alpha \mu} = 0 \notag \\
&\iff \left[ T_{0i}^\alpha, \hat{f}_{ik}^{\mu+1}\right] + \hat{f}_{ik}^{\mu+1}\left( \sum_{\beta=1}^p r_{0ik}^{\alpha\beta} h_k^{\beta \mu} - h_i^{\alpha \mu} \right) = 0 \label{ia20}
\end{align}
From $(\ref{a16})$, we have $\left[ T_{0i}^\alpha, S_i^\mu(p,t)\right]\equiv_\mu h_i^{\alpha\mu}(p,t) S_i^\mu(p,t)$. We define $\omega_i^\alpha:=\omega_i^\alpha(p,t)\equiv_{\mu+1} \left[ T_{0i}^\alpha, S_i^\mu(p,t)\right] - h_i^{\alpha\mu}(p,t) S_i^\mu(p,t)$. Then we have from $(\ref{ia20})$
\begin{align*}
\left[ T_{0i}^\alpha, \eta_{ik}\right] & \equiv_{\mu+1} \left[ T_{0i}^\alpha, \hat{f}_{ik}^{\mu+1} S_k^\mu \right] - \left[ T_{0i}^\alpha, S_i^\mu\right] \equiv_{\mu+1} \left[ T_{0i}^\alpha, \hat{f}_{ik}^{\mu+1}\right] S_k^\mu + \hat{f}_{ik}^{\mu+1}\left[ T_{0i}^\alpha, S_k^\mu \right] - \left[ T_{0i}^\alpha, S_i^\mu \right]\\
& \equiv_{\mu+1} \left[ T_{0i}^\alpha, \hat{f}_{ik}^{\mu+1} \right] S_k^\mu + \hat{f}_{ik}^{\mu+1} \sum_{\beta=1}^p r_{0ik}^{\alpha\beta} \left[ T_{0k}^\beta, S_k^\mu \right] - \omega_i^\alpha - h_i^{\alpha \mu} S_i^\mu \\
&\equiv_{\mu+1} \left[ T_{0i}^\alpha, \hat{f}_{ik}^{\mu+1}\right] S_k^\mu + f_{ik|0 }\sum_{\beta=1}^p r_{0ik}^{\alpha\beta}\omega_k^\beta + \hat{f}_{ik}^{\mu+1} \sum_{\beta=1}^p r_{0ik}^{\alpha\beta}h_k^{\beta \mu} S_k^\mu - \omega_i^\alpha - h_i^{\alpha \mu}\left(\hat{f}_{ik}^{\mu+1}S_k^\mu - \eta_{ik} \right)\\
&\equiv_{\mu+1} \left( \left[ T_{0i}^\alpha, \hat{f}_{ik}^{\mu+1} \right] + \hat{f}_{ik}^{\mu+1} \sum_{\beta=1}^p r_{0ik}^{\alpha\beta} h_k^{\beta \mu}  - h_i^{\alpha \mu} \hat{f}_{ik}^{\mu+1} \right) S_k^\mu + f_{ik| 0}\sum_{\beta=1}^p r_{0ik}^{\alpha\beta} \omega_k^\beta - \omega_i^\alpha + h_{i|0}^\alpha \eta_{ik} \\
&\equiv_{\mu+1}  f_{ik| 0}\sum_{\beta=1}^p r_{0ik}^{\alpha\beta} \omega_k^\beta - \omega_i^\alpha + h_{i|0}^\alpha \eta_{ik}
\end{align*}
so that we obtain
\begin{align}\label{ia23}
\omega_i^\alpha- f_{ik|0}\sum_{\beta=1}^p r_{0ik}^{\alpha\beta} \omega_k^\beta + \left[ T_{0i}^\alpha, \eta_{ik}\right]- h_{i|0}^\alpha \eta_{ik} = 0
\end{align}

We have from $(\ref{ia11})$
\begin{align*}
&\left[ T_{0i}^\alpha, \omega_i^\beta \right] \equiv_{\mu+1} \left[ T_{0i}^\alpha,  \left[ T_{0i}^\beta, S_i^\mu \right] \right] - \left[ T_{0i}^\alpha,  h_i^{\beta \mu} S_i^\mu \right] \equiv_{\mu+1} \left[ T_{0i}^\beta, \left[  T_{0i}^\alpha, S_i^\mu \right] \right] +\left[ \left[ T_{0i}^\alpha, T_{0i}^\beta \right], S_i^\mu \right] - \left[ T_{0i}^\alpha, h_i^{\beta \mu} \right] S_i^\mu - h_i^{\beta \mu} \left[ T_{0i}^\alpha,  S_i^\mu \right]\\
&\equiv_{\mu+1} \left[ T_{0i}^\beta, \omega_i^\alpha \right]+ \left[ T_{0i}^\beta, h_i^{\alpha \mu} S_i^\mu \right] + \sum_{\gamma=1}^p g_{0i\alpha\beta}^\gamma \left[ T_{0i}^\gamma, S_i^\mu \right] - \left[ T_{0i}^\alpha, h_i^{\beta \mu} \right] S_i^\mu - h_{i|0}^{\beta }\omega_i^\alpha - h_i^{\beta \mu} h_i^{\alpha \mu} S_i^\mu \\
&\equiv_{\mu+1} \left[ T_{0i}^\beta, \omega_i^\alpha \right] +\left[ T_{0i}^\beta, h_i^{\alpha \mu} \right] S_i^\mu + h_i^{\alpha \mu} \left[T_{0i}^\beta, S_i^\mu \right] + \sum_{\gamma=1}^p g_{0i\alpha\beta}^\gamma \omega_i^\gamma + \sum_{\gamma=1}^p g_{0i\alpha\beta}^\gamma h_i^{\gamma \mu} S_i^\mu -\left[ T_{0i}^\alpha , h_i^{\beta\mu}\right] S_i^\mu - h_{i|0}^\beta \omega_i^\alpha - h_i^{\beta \mu} h_i^{\alpha \mu} S_i^\mu\\
&\equiv_{\mu+1} \left[ T_{0i}^\beta, \omega_i^\alpha \right] - h_{i|0}^\beta \omega_i^\alpha + h_{i|0}^\alpha \omega_i^\beta + \sum_{\gamma=1}^p g_{0i\alpha\beta}^\gamma \omega_i^\gamma
\end{align*}
so that we obtain
\begin{align} \label{ia21}
\left[ T_{0i}^\alpha, \omega_i^\beta \right]- h_{i|0}^\alpha \omega_i^\beta - \left( \left[ T_{0i}^\beta, \omega_i^\alpha\right] - h_{i|0}^\beta \omega_i^\alpha \right)- \sum_{\gamma=1}^p g_{0i\alpha\beta}^\gamma \omega_i^\gamma = 0
\end{align}
We define $\omega_i(t) \in \Gamma\left( U_i, \mathscr{H}om_{\mathcal{O}_W}\left( \Theta_{\mathcal{F}_0}, \mathcal{N}_0 \right) \right)$ by
\begin{align*}
\omega_i(t): \Gamma\left( U_i, \Theta_{\mathcal{F}_0} \right) &\to \Gamma\left(  U_i, \mathcal{N}_0\right) \cong \Gamma\left( U_i, \mathcal{O}_W \right)\\
 T_{0i}^\alpha &\mapsto \omega_i^\alpha= \omega_i^\alpha(p,t)
\end{align*}
and then linearly extends to $\Gamma\left( U_i, \Theta_{\mathcal{F}_0} \right)$. Then from $(\ref{ia22}), (\ref{ia23})$ and $(\ref{ia21})$, $\left(\left\{\eta_{ik}(t) \right\}, \left\{ \omega_i(t)\right\} \right)$ is a polynomial in $t$ whose coefficients in $\mathbb{H}^1\left( W, \mathcal{N}_0^\bullet \right)$. Then since $S_k^\mu(p,t)\equiv_0 0$ for $p\in V_0\cap U_k$, and $\hat{f}_{ik}^{\mu}(p,t)\equiv_\mu f_{ik}^\mu(p,t)$, we obtain
\begin{align*}
\eta_{ik}(p,t)&\equiv_{\mu+1} f_{ik}^\mu(p,t) S_k^\mu (p,t)- S_i^\mu (p,t) \equiv_{\mu+1} \psi_{ik|\mu+1}(p,t),\,\,\,p\in V_0\cap U_i \cap U_k \\
\omega_i^\alpha (p,t) &\equiv_{\mu+1}  \left[ V_{0i}^\alpha, S_i^\mu(p,t)\right] - h_i^{\alpha \mu}(p,t) S_i^\mu(p,t)\equiv_{\mu+1} W_{i|\mu+1}^\alpha, \,\,\,p \in V_0\cap U_i
\end{align*}
Hence when $V_0$ is foliated semi-regular, we can construct $S_i^\mu(p,t), f_{ik}^\mu(p,t)$ and $h_i^{\alpha\mu}(p,t),\alpha=1,...,p$, satisfying $(\ref{a15})_{\mu}$ and $(\ref{a16})_{\mu}$ by induction on $\mu$, and therefore we obtain formal power series $S_i(p,t), f_{ik}(p,t)$ and $h_i^\alpha(p,t),\alpha=1,...,p$, satisfying $(\ref{a13}),(\ref{a14}),(\ref{ia24}),(\ref{ia25})$ and $(\ref{ia26})$.

\subsection{Proof of convergence}\

\begin{notation}\label{iaa8}
Consider a formal power series $f(t)=f(p,t)= \sum f_{h_1h_2\cdots h_m}(p)\left(t_1\right)^{h_1}\cdots \left(t_m\right)^{h_m}$ whose coefficients $f_{h_1h_2\cdots h_m}(p)$ are vector-valued holomorphic functions in $p$ defined on a domain and a power series $a(t)=\sum a_{h_1h_2\cdots h_m}\left(t_1\right)^{h_1} \cdots \left(t_m\right)^{h_m}, a_{h_1h_2\cdots h_m}\geq 0$. We indicate by $f(p,t)\ll a(t)$ that $\left| f_{h_1\cdots h_m}(p)\right| < a_{h_1\cdots h_m}$. Let
\begin{align*}
A(t)= \frac{b}{64c}\sum_{\mu=1}^\infty \frac{c^\mu\left( t_1 + \cdots + t_m \right)^\mu}{\mu^2}
\end{align*}
where $b,c$ are positive constants. Then we have
\begin{align}
A(t)^v \ll \left(\frac{b}{c} \right)^{v-1} A(t),\,\,\,v=2,3,\cdots
\end{align}

\end{notation}

\begin{remark}
We can find an open covering $\left\{ U_i^\delta \right\}$ of $W$ such that $U_i^\delta= U_i$ if $U_i\cap V_0= \emptyset$, and $U_i^\delta=\left\{ p | \left|w_i^1(p)\right| <1- \delta,..., \left| w_i^{n+1}(p) \right| < 1- \delta \right\}\subset U_i$ for a sufficiently small $\delta >0$ if $U_i\cap V_0\ne \emptyset$.
\end{remark}

We will show that the formal power series $S_i(t):=S_i(p,t), f_{ik}(t):= f_{ik}(p,t)$ and $h_i^\alpha(t)= h_i^\alpha(p,t),\alpha=1,...,p$ constructed in the previous subsection satisfy
\begin{align}
S_i(t)- S_{i|0}&\ll A(t),\,\,\,\,\,\,\,\,\,\,p\in U_i  \label{iaa27}\\
f_{ik}(t)- f_{ik|0}&\ll c_1 A(t),\,\,\,\,\,p\in U_i\cap U_k \label{iaa28} \\
h_i^\alpha(t)- h_{i|0}^\alpha &\ll d A(t),\,\,\,\,\,\,\,\, p \in U_i^\delta \label{iaa29}
\end{align}
for some constants $b,c, c_1,d$ from Notation \ref{iaa8}. We may assume that $\left| f_{ik}(p)\right| < c_2$, $p\in U_i\cap U_k$ for some constant $c_2$.\footnote{Since $V$ is compact, we have finite $i$ with $V \cap U_i \ne \emptyset$ and by our construction $\left| S_{i|0}(p)\right| =\left| w_i(p)\right|<1 $ if $V_0\cap U_i \ne \emptyset$ and $S_{i|0}=1$ if $V_0\cap U_i=\emptyset$ and $\mathcal{U}= \left\{ U_i \right\}$ is a locally finite covering of $W$.} Then from $(\ref{iaa9})$, $S_i^1(t)- S_{i|0}\ll A(t)$ if $b$ is sufficiently large.

Suppose that 
\begin{align}
f_{ik}^{\mu-1}(t)- f_{ik|0}&\ll c_1 A(t),\,\,\,\,\,p\in U_i\cap U_k\\
S_i^\mu(t)- S_{i|0} &\ll A(t),\,\,\,\,\,\,\,\,\,\, p\in U_i \label{iaa19}\\
h_i^{\alpha(\mu-1)}(t) - h_{i|0}^\alpha &\ll d A(t),\,\,\,\,\, \,\,\, p\in U_i^\delta \label{iaa18}
\end{align}
First we show that $f_{ik}^\mu (t)- f_{ik|0}\ll c_1 A(t), p\in U_i\cap U_k$, and $h_i^\mu(t)- h_{i|0}\ll d A(t), p\in U_i^\delta$, and then show that $\phi_{i|\mu+1}(p,t)$ in $(\ref{iaa10})$ and $(\ref{ia13})$ can be chosen in such a way that $S_i^{\mu+1}- S_{i|0}\ll A(t), p \in U_i$.  We briefly summarize Kodaira's result in the following (see \cite{Kod59} p.491-492): by setting $c_1=\frac{2\left(c_2+2 \right)\left(c_2+ c_2^3\right)}{\epsilon}$ for some sufficiently small $0<\epsilon <1$, and assuming
\begin{align}\label{iaa25}
c> 2bc_1\left( 1 + c_2^2 \right)
\end{align}
we obtain $f_{ik}^\mu(t)- f_{ik|0}\ll c_1 A(t), p\in U_i \cap U_k$.

Next we show that
\begin{align}\label{iaa17}
h_i^{\alpha \mu}(t) - h_{i|0}^\alpha \ll d A(t)
\end{align}
For $i$ with $V_0\cap U_i\ne \emptyset$, we may assume $\left| T_{0i}^{\alpha\beta}(z_i,w_i) \right| < M$ for some constant $M>0$ where $T_{0i}^\alpha = \sum_{\beta=1}^{n} T_{0i}^{\alpha\beta} \left(z_i, w_i \right)\frac{\partial}{\partial z_i^\beta} + T_{0i}^{\alpha(n+1)}\left( z_i, w_i \right)\frac{\partial}{\partial w_i}$, and we may assume that $\left| h_{i|0}^\alpha \right| < d_1,\alpha=1,...,p$ for some constant $d_1>0$. 

It follows from $\left( \ref{a16}\right)_\mu$ that for $\alpha=1,...,p$
\begin{align} \label{iaa14}
h_{i|\mu}^\alpha \equiv_\mu \frac{\left[ T_{0i}^\alpha, S_i^\mu(p,t)\right]- h_i^{\alpha(\mu-1)}(p,t) S_i^{\mu}(p,t)}{S_{i|0}}
\end{align}
We have
\begin{align}\label{iaa11}
\left[ T_{0i}^\alpha, S_i^\mu\right] - h_i^{\alpha(\mu-1)} S_i^\mu = \left[ T_{0i}^\alpha, S_i^\mu - S_{i|0}\right] - \left( h_{i}^{\alpha(\mu-1)} - h_{i|0}^\alpha \right) \left( S_i^\mu - S_{i|0} \right) - h_{i|0}^\alpha \left( S_i^\mu - S_{i|0} \right) - \left( h_i^{\alpha(\mu-1)}- h_{i|0}^\alpha \right) S_{i|0}
\end{align}
while $\left[ T_{0i}^\alpha, S_i^\mu\right]- h_i^{\alpha(\mu-1)} S_i^\mu \equiv_{\mu-1} 0$, and so the term $\left( h_i^{\alpha(\mu-1)}- h_{i|0}^\alpha \right) S_{i|0}$ contributes nothing to $\left[ T_{0i}^\alpha, S_i^\mu\right] - h_i^{\alpha(\mu-1)} S_i^\mu$. Let us consider the case in which $U_i\cap V_0\ne \emptyset$. Set $B_i^\mu(z_i, w_i):= S_i^\mu- S_{i|0}$. Then we have $\frac{\partial B_i^\mu\left( z_i, w_i\right)}{\partial z_i^\beta} = \frac{1}{2\pi i}\int_{\left|\xi - z_i^\beta \right|=\delta } \frac{B_i^\mu\left(z_i^1,...,  \overset{\beta- \textnormal{th}}{\xi}, ..., z_i^{n}, w_i \right)}{\left( \xi- z_i^\beta\right)^2}d\xi \ll \frac{A(t)}{\delta}$ for $p=\left( z_i^1...., z_i^n, w_i\right)\in U_i^\delta$. Then we obtain
\begin{align}\label{iaa12}
\left[ T_{0i}^\alpha, S_i^\mu - S_{i|0} \right] = \sum_{\beta=1}^{n}T_{0i}^{\alpha\beta}(z_i, w_i) \frac{\partial B_i^\mu (z_i,w_i)}{\partial z_i^\beta} \ll n  M \frac{A(t)}{\delta},\,\,\,\,\,p\in U_i^\delta
\end{align}

Hence we have from $(\ref{iaa11})$ and $(\ref{iaa12})$
\begin{align} \label{iaa13}
\left[ T_{0i}^\alpha , S_i^\mu \right] - h_i^{\alpha(\mu-1)} S_i^\mu \ll n M \frac{A(t)}{\delta} + dA(t)^2 + d_1 A(t) = d_2 A(t),\,\,\,\,\,p\in U_i^\delta
\end{align}
where
\begin{align} \label{iaa16}
d_2=  \frac{nM}{\delta} +\frac{db}{c}+ d_1= d_3 + \frac{d b}{c},\,\,\,\,\,\textnormal{where}\,\,\, d_3= \frac{ nM }{\delta} + d_1
\end{align}

We claim that 
\begin{align}\label{iaa15}
h_{i|\mu}^\alpha \ll \frac{d_2}{\epsilon} A(t),\,\,\,\,\,\,p\in U_i^\delta
\end{align}
In fact, from $S_{i|0}(p)= w_i(p)$ and $(\ref{iaa14})$ and $(\ref{iaa13})$, if $\left| w_i(p)\right|\geq \epsilon$, we see that we have $h_{i|\mu}^\alpha \ll \frac{d_2}{\epsilon} A(t)$, and if $\left| w_i(p)\right| < \epsilon$, we get $h_{i|\mu}^\alpha \ll \frac{d_2}{\epsilon} A(t)$ by the maximum principle. In case of $V_0 \cap U_i = \emptyset$, we have $h_{i|\mu}^\alpha=0$, so that $(\ref{iaa15})$ is valid for $U_i= U_i^\delta$ with $U_i\cap V_0 = \emptyset$.

On the other hand, we note that from $(\ref{iaa16})$, we have $\frac{d_2}{\epsilon}=\frac{d_3}{\epsilon} + \frac{d b}{ \epsilon c} $. We set $d = \frac{2d_3}{\epsilon}$. If we take
\begin{align}\label{iaa26}
c > \frac{2b}{\epsilon}
\end{align}
then we get $\frac{d_2}{\epsilon} < \frac{d_3}{\epsilon} + \frac{d_3}{\epsilon} = d$, so that we obtain $(\ref{iaa17})$ from $(\ref{iaa18})$ and $(\ref{iaa15})$.

We show that 
\begin{align}\label{iaa24}
S_i^{\mu+1}(t)- S_{i|0} \ll A(t),\,\,\,\,\, p\in U_i
\end{align}

We note that (for the detail, see \cite{Kod59} p.493)
\begin{align*}
\psi_{ik|\mu+1}(t) \ll \frac{bc_1}{c} A(t),\,\,\,\,\, p\in V_0\cap U_i\cap U_k
\end{align*}
On the other hand, from $(\ref{ia14})$, we have $W_{i|\mu+1}^\alpha (p,t)\equiv_{\mu+1} \left[ V_{0i}^\alpha, S_i^\mu(p,t) \right]- h_i^{\alpha\mu}(p,t)S_i^\mu(p,t)$.  We note that $\left[ T_{0i}^\alpha, S_i^\mu \right]- h_i^{\alpha\mu} S_i^\mu\equiv_{\mu+1} \left[ T_{0i}^\alpha, S_i^\mu \right] -\left( h_i^{\alpha\mu} - h_{i|0}^\alpha \right)\left( S_i^\mu - S_{i|0} \right) - h_{i|0}^\alpha S_i^\mu - \left( h_i^{\alpha \mu} - h_{i|0}^\alpha \right) S_{i|0} $.  Since $\left[ T_{0i}^\alpha, S_i^\mu\right] - h_i^{\alpha \mu} S_i^\mu\equiv_\mu 0$, we obtain from $(\ref{iaa19})$ and $(\ref{iaa17})$
\begin{align}
W_{i|\mu+1}^\alpha (p,t) \ll \frac{db}{c}A(t),\,\,\,\,\, p\in V_0 \cap U_i^\delta,\,\,\,\,\,p\in V_0 \cap U_i^\delta
\end{align}

\begin{lemma}[compare \cite{Kod59} p.499]\label{iaa23}
We can choose $\phi_{i|\mu+1}(p,t)$ satisfying
\begin{align*}
\psi_{ik|\mu+1}(p,t)& =\phi_{i|\mu+1}(p,t) - f_{ik|0}(p)\phi_{k|\mu+1}(p,t) \\
W_{i|\mu+1}^\alpha(p,t)&= - \left[ V_{0i}^\alpha, \phi_{i|\mu+1}(p,t) \right] + h_{i|0}^\alpha(p)\phi_{i|\mu+1}(p,t),\,\,\,\alpha=1,...,p
\end{align*}
such that $\phi_{i|\mu+1}\ll c_4 \left(  \frac{bc_1}{c} + \frac{db}{c} \right)$, where the constant $c_4$ is independent of $\mu$.
\end{lemma}

\begin{proof}
For simplicity, we write $U_i$ for $V_0\cap U_i$, $U_i^\delta$ for $V_0\cap U_i^\delta$, and let $\mathcal{U}=\left\{ U_i \right\}$ be the covering of $V_0$. For any $0$-cochain $\phi=\left\{ \phi_i(p)\right\}$, $1$-cochain $\left(\psi, W \right)=\left(\left\{\psi_{ik}(p)\right\},\left\{ W_i(p) \right\} \right)$ on $\mathcal{U}$, where $W_i(p)\in \Gamma\left( U_i, \mathscr{H}om_{\mathcal{O}_{V_0}}\left( \Theta_{\mathcal{F}_{V_0}}, \mathcal{N}_0|_{V_0} \right) \right)$ is described by $W_i(p)\left( V_{0i}^\alpha\right)= W_i^\alpha(p)\in \Gamma\left( U_i, \mathcal{N}_0|_{V_0} \right)\cong \Gamma\left( U_i, \mathcal{O}_V \right),\alpha=1,...,p$, we define the norms of $\phi,\left(\psi, W \right)$ by 
\begin{align*}
\left|\left| \phi \right|\right| &:=\max_i \sup_{p\in U_i} \left| \phi_i(p)\right|\\
\left|\left| \left(\psi, W \right) \right|\right| & : = \max_{i,k} \sup_{p\in U_i\cap U_k} \left| \psi_{ik}(p)\right| + \max_i \max_{\alpha} \sup_{p\in U_i^\delta} \left| W_i^\alpha(p) \right|
\end{align*}
The coboundary $\delta\left(\phi\right):= \left( \left\{\psi_{ik} (p)\right\}, \left\{ W_i(p) \right\} \right)$ of $\phi$ is defined by
\begin{align*}
\phi_{ik}(p)&=f_{ik|0}(p) \phi_k(p)- \phi_i(p),\,\,\,\,\,p\in U_i\cap U_k, \\
W_i(p)\left(V_{0i}^\alpha \right)&= \left[ V_{0i}^\alpha, \phi_i(p)\right] - h_{i|0}^\alpha(p) \phi_i(p),\,\,\,\,\,  p\in U_i
\end{align*}
For any $\left(\psi, W \right)$ which is the coboundary of $0$-cochain, we define
\begin{align*}
\iota\left(\psi, W \right)= \inf_{\delta\left(\phi\right)=\left( \psi, W \right)} \left| \left| \phi \right| \right|
\end{align*}
It suffices to prove the existence of constant $c$ such that $\iota\left( \psi, W \right)\leq c \left|\left| \left( \psi, W \right) \right|\right|$. Assume that such a constant $c$ does not exist. Then we can find a sequence $\left(\psi', W' \right),\left( \psi'', W'' \right), \cdots , \left(\psi^{(\mu)}, W^{(\mu)} \right).\cdots$ such that
\begin{align*}
\iota\left( \psi^{(\mu)}, W^{(\mu)} \right)=1,\,\,\,\,\,\,\,\left|\left|\left( \psi^{(\mu)}, W^{(\mu)} \right) \right|\right| < \frac{1}{\mu}
\end{align*}
The equality $\iota\left( \psi^{(\mu)}, W^{(\mu)} \right)=1$ implies that there exists $\phi^{(\mu)}=\left\{\phi_i^{(\mu)}(p) \right\}$ with $\delta\left( \phi^{(\mu)}\right) =\left( \psi^{(\mu)}, W^{(\mu)} \right)$ satisfying $\left|\left| \phi^{(\mu)}\right|\right| <2$. We take a covering $\left\{\overline{U_i^\delta} \right\}$ of $V_0$. Since $\left| \phi_k^{(\mu)}(p) \right| <2$ for $p\in U_k$, there exists a subsequence $\phi^{(\mu_1)}, \phi^{(\mu_2)},\cdots,  \phi^{(\mu_v)},\cdots$ of $\phi',\phi'', \cdots$ such that $\phi_k^{(\mu_v)}(p)$ converges absolutely and uniformly on $\overline{U_k^\delta}$ for each $k$. On the other hand, since $\left|\left| \left( \psi^{(\mu)}, W^{(\mu)} \right) \right|\right| <\frac{1}{\mu}$, we have
\begin{align}\label{iaa21}
\left|f_{ik|0}(p)\phi_k^{(\mu)}(p)- \phi_i^{(\mu)}(p)\right| < \frac{1}{\mu},\,\,\,p\in U_i\cap U_k,\,\,\,\,\,\,\,\left| \left[ V_{0i}^\alpha, \phi_i^{(\mu)}(p)\right] - h_{i|0}^\alpha(p) \phi_i^{(\mu)}(p) \right| < \frac{1}{\mu},\,\,\,p\in U_i^\delta
\end{align}
Then we see that $\phi_i^{(\mu_v)}$ converges absolutely and uniformly on the whole $U_i$. Let $\phi_i(p)=\lim_v \phi_i^{(\mu_v)}(p)$ and let $\phi=\left\{ \phi_i(p)\right\}$. Then we have $\left|\left| \phi^{(\mu_v)}- \phi\right|\right| \to 0$ as $v\to \infty $. On the other hand, from $(\ref{iaa21})$, we have $\delta\phi=\left( 0, W_\phi=\left\{ W_{i\phi}\right\} \right)$, where $W_{i\phi}(p)\left(V_{0i}^\alpha \right)=\left[ V_{0i}^\alpha, \phi_i(p)\right] - h_{i|0}^\alpha(p)\phi_i(p)=0$ for $p\in U_i^\delta$. By identity theorem, $W_\phi=0$ on $U_i$. Hence we have $\delta\left( \phi^{(\mu_v)} - \phi \right)=\left( \psi^{(\mu_v)}, W^{(\mu_v)} \right)$ which contradicts to $\iota\left( \psi^{(\mu_v)}, W^{(\mu_v)} \right)=1$.

\end{proof}

By Lemma \ref{iaa23}, we can choose $S_{i|\mu+1}(t)\ll c_4\left( \frac{bc_1}{c} + \frac{db}{c} \right)A(t)$. We recall $(\ref{iaa25})$ and $(\ref{iaa26})$. By setting $c>\max\left\{ 2bc_1\left(1+ c_2^2 \right) , \frac{2b}{\epsilon}, c_4\left( bc_1 + bd \right)\right\}$, we get $(\ref{iaa24})$. Since the constants $b,c, c_1, d$ are independent of $\mu$, we have $(\ref{iaa27}),(\ref{iaa28})$ and $(\ref{iaa29})$. By letting $N=\left\{ t | \sum_{r=1}^m \left| t_r \right|^2 < \frac{c^2}{m} \right\}$, the power series $S_i(p,t), f_{ik}(p,t)$ and $h_i^\alpha(p,t)$ converges absolutely and uniformly for $t\in N$, so that $S_i(p,t), h_i^\alpha(p,t),\alpha=1,...,p$ and $f_{ik}^\alpha(p,t)$ are holomorphic functions on $U_i^\delta \times N$ and $\left(U_i^\delta \cap U_k^\delta \right)\times N$, respectively, and satisfy $(\ref{a13}),(\ref{a14}),(\ref{ia24}), (\ref{ia25})$ and $(\ref{ia26})$ by replacing $U_i$ by $U_i^\delta$. This completes the proof of Theorem \ref{a10}.

\end{proof}

\subsection{Maximal families: Theorem of completeness}\

\begin{definition}\label{iaa7}
Let $\mathcal{V}\subset \left( W\times M,\pi^* \Theta_{\mathcal{F}_0} \right)\xrightarrow{\omega} M$ be a foliated analytic family of compact non-degenerate invariant complex submanifolds of $\left( W, \Theta_{\mathcal{F}_0} \right)$ of codimension $1$ with $\Theta_{\mathcal{F}_0}$ locally free and let $t_0$ be a point on $M$. We say that $\left( \mathcal{V}, \Theta_{\mathcal{F}_\mathcal{V}}:= \pi^* \Theta_{\mathcal{F}_0}|_{\mathcal{V}} \right)\xrightarrow{\omega} M$ is maximal at $t_0$ if, for any foliated analytic family $\mathcal{V}' \subset \left( W\times M', \pi'^* \Theta_{\mathcal{F}_0} \right)\xrightarrow{\omega'} M'$ of compact non-degenerate invariant complex submanifolds of $\left( W , \Theta_{\mathcal{F}_0} \right)$ of codimension $1$ such that $\omega^{-1}(t_0)= \omega'^{-1}(t_0'),t_0'\in M'$, there exists a holomorphic map $h$ of a neighborhood $N'$ of $t'$ on $M'$ into $M$ which maps $t_0'$ into $t_0$ such that $\omega'^{-1}(t')= \omega^{-1}(h(t'))$ for $t'\in N'$, where we indicate by $\omega'^{-1}(t')= \omega^{-1}(t)$ that $\omega'^{-1}(t')$ and $\omega^{-1}(t)$ are the same non-degenerate invariant complex submanifold of $\left(W, \Theta_{\mathcal{F}_0 }  \right)$. We note that if we set a holomorphic map $\hat{h}:\left( W\times N' , \pi'^* \Theta_{\mathcal{F}_0}|_{N'} \right)\to \left( W\times M, \pi^* \Theta_{\mathcal{F}_0} \right)$ defined by $(w,t')\mapsto \left(w, h(t')\right)$, then $\left( \mathcal{V}', \Theta_{\mathcal{F}_{\mathcal{V}'}} \right)|_{N'}$ is the family induced from the family $\left( \mathcal{V}, \Theta_{\mathcal{F}_{\mathcal{V}}} \right)$ by $\hat{h}|_{\mathcal{V}'|_{N'}}$ in the sense of \textnormal{Part I}, which means $\left( \mathcal{V}, \Theta_{\mathcal{F}_\mathcal{V}} \right)\xrightarrow{\omega} M$ is complete relative to $\left( W, \Theta_{\mathcal{F}_0} \right)$ at $t_0$.
\end{definition}

\begin{theorem}[Theorem of completeness] \label{ia31}
Let $\mathcal{V} \subset \left(W\times M, \Theta_{\mathcal{F}_0}\right)\xrightarrow{\omega} M$ be a foliated analytic family of compact non-degenerate invariant complex submanifolds of $\left(W, \Theta_{\mathcal{F}_0}\right)$ of codimension $1$ with $\Theta_{\mathcal{F}_0}$ locally free. If the characteristic map 
\begin{align*}
\rho_{d,0}:T_0(M) \to \mathbb{H}^0\left( V_0, \mathcal{N}_0^\bullet |_{V_0} \right)
\end{align*}
is an isomorphism, then the family $\mathcal{V} \xrightarrow{\omega} M$ is maximal at the point $t=0$.
\end{theorem}

\begin{proof}
We extend the arguments in \cite{Kod59} p.494-496 in the context of foliated deformations. We tried to maintain notational consistency with \cite{Kod59}.

Suppose that $M=\left\{t| \sum_{r=1}^m |t_r|^2 <1 \right\}$ and that $\rho_{d,0}:T_0(M)\to \mathbb{H}^0\left(V_0, \mathcal{N}_0^\bullet |_{V_0} \right)$ is an isomorphism. Let $\mathcal{V}'\subset \left( W\times M', \Theta_{\mathcal{F}_0} \right) \xrightarrow{\omega'} M'$ be an arbitrary foliated analytic family of compact non-degenerate invariant complex submanifolds of $(W, \Theta_{\mathcal{F}_0})$ of codimension $1$ such that $\omega'^{-1}(0)=V_0$, where $M'=\left\{s| \sum_{r=1}^l |s_r|^2 <1 \right\}$. We will construct a holomorphic map $g:s\to t=g(s)$ of $N'$ into $M$ with $g(0)=0$ such that $\omega'^{-1}(s)=\omega^{-1}(g(s))$ where $N'=\left\{ s| \sum_{r=1}^l |s_r|^2 <\delta \right\} \subset M'$ for a sufficiently small $\delta >0$.

We keep the notations in subsection \ref{ia30}, so that $\left\{S_i(p,t)\right\}, \left\{f_{ik}(p,t)\right\}$ and $\left\{ h_i^\alpha(p,t)\right\},\alpha=1,...,p$ determine the foliated analytic family $\mathcal{V}$ over $N$. Let $\left\{ R_i(p,s)\right\}, \left\{e_{ik}(p,s)\right\}$ and $\left\{k_i^\alpha (p,s)\right\},\alpha=1,..,,p$ be the corresponding system defining $\mathcal{V}' \subset \left( W\times M', \Theta_{\mathcal{F}_0} \right)$ over a sufficiently small neighborhood $N'$ of $0$, so that we have
\begin{align}
S_i(p,t)&=f_{ik}(p,t)S_k(p,t),\,\,\,\,\,\,\,\left[ T_{0i}^\alpha, S_i(p,t)\right]= h_i^\alpha(p,t)S_i(p,t)\\
R_i(p,s)&=e_{ik}(p,s)R_k(p,s),\,\,\,\,\,\left[T_{0i}^\alpha, R_i(p,s) \right]= k_i^\alpha (p,s) R_i(p,s ) 
\end{align}
We may assume that
\begin{align}\label{ia35}
S_i(p,0)=R_i(p,0)=w_i(p),\,\,\,\,\,f_{ik}(p,0)=e_{ik}(p,0)=f_{ik|0}(p),\,\,\,\,\,h_i^\alpha(p,0)= k_i^\alpha(p,0)= h_{i|0}^\alpha(p)
\end{align}
We expand $S_i(p,t)= w_i(p)+ S_{i|1}(p,t)+ S_{i|2}(p,t) + \cdots$ and let $S_{i|1}(p,t)= \sum_{r=1}^m B_{ir}(p)t_r$. Then the restriction $\beta_{ir}(t)$ of $B_{r}(p)$ to $V_0$ satisfy
\begin{align*}
\beta_{ir}(p)= &f_{ik|0}(p)\beta_{kr}(p),\,\,\,\,\,p\in V_0\cap U_i\cap U_k\\
\left[ V_{0i}^\alpha, \beta_{ir}(p)\right]& - h_{i|0}^\alpha(p) \beta_{ir}(p)=0, \,\,\,\,\,p\in V_0 \cap U_i
\end{align*}
and $\left\{ \beta_1,..., \beta_m \right\}$ forms a basis of $\mathbb{H}^0\left( V_0, \mathcal{N}_0^\bullet|_{V_0} \right)$ by the hypothesis.

If there exist non-vanishing holomorphic functions $f_i(p,s)$ on $U_i\times N'$ satisfying
\begin{align}\label{ia32}
f_i(p,s) R_i(p,s)= S_i\left( p, g(s) \right),
\end{align}
we get $\omega'^{-1}(s)= \omega^{-1}\left(g(s) \right)$. Recall Notation \ref{a12} and let us write $g(s)$ and $f_i(p,s)$ in the following form:
\begin{align*}
g(s)=\left(g_1(s)= \sum_{\mu=1}^\infty g_{1|\mu}(s), \cdots , g_m(s)= \sum_{\mu=1}^\infty g_{m|\mu}(s) \right),\,\,\,\,\,\,\,\,\,f_i(p,s)= 1 + \sum_{\mu=1}^\infty f_{i|\mu}(p,s)
\end{align*}
We will construct such $f_i(p,s)$ and $g(s)$ satisfying $(\ref{ia32})$ by solving the system of congruences by induction on $\mu$
\begin{align}\label{ia34}
f_i^\mu(p,s)R_i(p,s)\equiv_\mu S_i\left( p, g^\mu(s) \right),\,\,\,\,\,\,\mu=0, 1,2,\cdots.
\end{align}
$(\ref{ia34})_0$ follows from $(\ref{ia35})$. Now assume that $g^{\mu-1}(s)$ and $f_i^{\mu-1}(p,s)$ satisfying $(\ref{ia34})_{\mu-1}$ are already determined. We will find $g_\mu(s)$ and $f_{i|\mu}(p,s)$ such that $g^\mu(s):= g^{\mu-1}(s) + g_\mu(s)$ and $f_i^\mu(p,s):= f_i^{\mu-1}(p,s) + f_{i|\mu}(p,s)$ satisfy $(\ref{ia34})_\mu$. We define homogeneous polynomials $\Gamma_{i|\mu}(p,s)$ of degree $\mu$ in $s$ by
\begin{align}
\Gamma_{i|\mu}(p,s)\equiv_\mu f_i^{\mu-1}(p,s)R_i(p,s)- S_i\left(p, g^{\mu-1}(s)  \right),\,\,\,p\in U_i
\end{align}
We claim that
\begin{align}
&\Gamma_{i|\mu}(p,s)=f_{ik|0}(p)\Gamma_{k|\mu}(p,s),\,\,\,p\in V_0\cap U_i\cap U_k \label{ia36}\\
&\left[ V_{0i}^\alpha, \Gamma_{i|\mu}(p,s)\right]= h_{i|0}^\alpha(p) \Gamma_{i|\mu}(p,s),\,\,\,p\in V_0\cap U_i \label{ia37}
\end{align}
In fact, $(\ref{ia36})$ follows from \cite{Kod59} p.496. Next we show $(\ref{ia37})$. First we note that by applying $\left[ T_{0i}^\alpha, -\right]$ on $f_i^{\mu-1}(p,s)R_i(p,s)\equiv_{\mu-1} S_i\left(p,g^{\mu-1} (s)\right)$ in $(\ref{ia34})_{\mu-1}$, we get
\begin{align*}
&\left[ T_{0i}^\alpha, f_i^{\mu-1}(p,s)\right] R_i(p,s)+ f_i^{\mu-1}k_i^\alpha(p,s) R_i(p,s)\equiv_{\mu-1} h_i^\alpha\left(p, g^{\mu-1}(s) \right) S_i\left(p, g^{\mu-1}(s) \right)\equiv_{\mu-1} h_i^\alpha\left( p, g^{\mu-1}(s)\right) f_i^{\mu-1}(p,s) R_i(p,s)\\
&\iff \left( \left[ T_{0i}^\alpha, f_i^{\mu-1}(p,s)\right]+ f_i^{\mu-1}(p,s) k_i^\alpha(p,s) - h_i^\alpha\left(p, g^{\mu-1}(s) \right) f_i^{\mu-1}(p,s) \right) R_i(p,s)\equiv_{\mu-1}=0
\end{align*}
This implies that
\begin{align}\label{ia38}
\left[ T_{0i}^\alpha, f_i^{\mu-1}(p,s)\right]+ f_i^{\mu-1}(p,s) k_i^\alpha(p,s) - h_i^\alpha\left(p, g^{\mu-1}(s) \right) f_i^{\mu-1}(p,s) \equiv_{\mu-1} 0\,\,\,\,\,p\in U_i
\end{align}
Then from $(\ref{ia38})$ we have
\begin{align*}
&\left[ T_{0i}^\alpha, \Gamma_{i|\mu}(p,s)\right]\equiv_\mu \left[ T_{0i}^\alpha, f_i^{\mu-1} (p,s) R_i(p,s) \right]- \left[ T_{0i}^\alpha, S_i\left(p, g^{\mu-1}(s)) \right)\right]\\
&\equiv_\mu \left[ T_{0i}^\alpha, f_i^{\mu-1}(p,s)\right] R_i(p,s) + f_i^{\mu-1}(p,s) \left[T_{0i}^\alpha, R_i(p,s) \right]- h_i^\alpha\left( p, g^{\mu-1}(s) \right) S_i\left(p, g^{\mu-1}(s) \right)\\
&\equiv_\mu  \left[ T_{0i}^\alpha, f_i^{\mu-1}(p,s)\right] R_i(p,s) + f_i^{\mu-1}(p,s)k_i^\alpha (p,s) R_i(p,s) +h_{i|0}^\alpha(p) \Gamma_{i|\mu}(p,s) - h_i^\alpha \left( p, g^{\mu-1}(s) \right)f_i^{\mu-1}(p,s) R_i(p,s)\\
&\equiv_{\mu} \left( \left[ T_{0i}^\alpha, f_i^{\mu-1}(p,s)\right]+ f_i^{\mu-1}(p,s) k_i^\alpha(p,s) - h_i^\alpha\left(p, g^{\mu-1}(s) \right) f_i^{\mu-1}(p,s)   \right) R_i(p,0) + h_{i|0}^\alpha(p)\Gamma_{i|\mu}(p,s)
\end{align*}
Then by restricting to $V_0$, i.e setting $w_i(p)=R_i(p,0)=0$, we obtain $(\ref{ia37})$. 

From $(\ref{ia36})$ and $(\ref{ia37})$ there exists homogeneous polynomials $g_{r|\mu}$ of degree $\mu$ in $s$ such that
\begin{align}
\sum_{r=1}^m \beta_{ir}(p) g_{r|\mu}(s)= \Gamma_{i|\mu}(p,s),\,\,\,\,\,p\in V_0 \cap U_i
\end{align}
From $g_r^\mu (s) = g_r^{\mu-1}(s) + g_{r|\mu}(s)$, the congruence $(\ref{ia34})_\mu$ is equivalent to (for the detail, see \cite{Kod59} p.496)
\begin{align} \label{iaa1}
\sum_{r=1}^m B_{ir}(p) g_{r|\mu}(s)= w_i(p) f_{i|\mu}(p,s) + \Gamma_{i|\mu}(p,s)
\end{align}
By setting $f_{i|\mu}(p,s):= \frac{\sum_{r=1}^m B_{ir}(p) g_{r|\mu}(s) - \Gamma_{i|\mu}(p,s)}{w_i(p)}$, we get $(\ref{iaa1})$ which completes the inductive construction of $g_r^\mu(s)$ and $f_i^\mu(p,s)$ satisfying $(\ref{ia34})_\mu$.

\subsection{Proof of convergence}\

The convergence of $g_r(s), f_i(p,s)$ follows from the same arguments in \cite{Kod59} p.497-498, which completes Theorem \ref{ia31}.

\end{proof}

\section{Deformations of compact non-degenerate invariant complex submanifolds of foliated complex manifolds defined by locally free subsheaves of tangent sheaves}

In this section we study deformations of a compact non-degenerate invariant complex submanifold $V$ of arbitrary codimension of a foliated complex manifold $\left(W,\Theta_{\mathcal{F}_0}\right)$ with $\Theta_\mathcal{F}$ locally free. We will study deformations of a compact non-degenerate invariant submanifold $V\subset \left( W, \Theta_{\mathcal{F}_0} \right)$ by defining a complex of sheaves associated with the normal bundle $\mathcal{N}_{V/W}$ which is the generalization of the complex of sheaves $(\ref{ins1})$ of a compact non-degenerate complex submanifold of codimension $1$.

\begin{definition}[compare \cite{Kod62}]\label{n1}
Let $\left(W, \Theta_{\mathcal{F}_0}\right)$ be a compact foliated complex manifold of dimension $d+r$ with $\Theta_{\mathcal{F}_0}$ a locally free subsheaf of rank $p$ of $\Theta_W$. We denote a point in $W$ by $w$ and a local coordinate of $w$ by $\left(w^1,..., w^{r+d}\right)$. By a foliated analytic family of compact non-degenerate invariant complex submanifolds of dimension $d$ of $(W, \Theta_\mathcal{F})$, we mean an invariant complex submanifold $\mathcal{V}\subset \left(W\times M, \Theta_{\mathcal{F}_0}\right)$\footnote{By abuse of notation we write $\left(W \times M , \Theta_{\mathcal{F}_0} \right)$ instead of $\left( W \times M,  \pi_1^* \Theta_{\mathcal{F}_0} \right)$ where $\pi_1:W\times M\to W$ is the natural projection.} of codimension $r$ such that
\begin{enumerate}
\item the canonical projection $\pi: \left(W\times M, \Theta_{\mathcal{F}_0}\right)\to M$ is the trivial foliated complex analytic family in the sense of \textnormal{Part I}.
\item for each point $t\in M$, $V_t\times t:= \mathcal{V} \cap \pi^{-1}(t)$ is a connected compact non-degenerate invariant complex submanifold of $\left(W, \Theta_{\mathcal{F}_0}\right)$.
\item The exact sequence $0 \to \Theta_{\mathcal{F}_0} \to \Theta_{W\times M/M}\to \frac{\Theta_{W\times M/M}}{\Theta_{\mathcal{F}_0}}\to 0$ induces the exact sequence $0 \to \Theta_{\mathcal{F}_0}|_{\mathcal{V}}\to \Theta_{W\times M/M}|_{\mathcal{V}}\to \frac{\Theta_{W\times M/M}}{\Theta_{\mathcal{F}_0}} |_{\mathcal{V}} \to 0 $.
\item $\frac{\Theta_{W\times M/M}}{\Theta_{\mathcal{F}_0}}|_{\mathcal{V}}$ is flat over $M$. 
\item for each point $p \in \mathcal{V}$, there exist $r$ holomorphic functions $f_\alpha(w,t),\alpha=1,...,r$ defined on a neighborhood $\mathcal{U}_p$ in $W\times M$ such that $\textnormal{rank} \frac{\partial \left(f_1,...,f_r \right)}{\partial \left(w^1,...,w^{r+d} \right)}=r$, and $\mathcal{U}_p\cap \mathcal{V}$ is defined by the simultaneous equations $f_\alpha(w,t)=0,\alpha=1,...,r$.
\end{enumerate}
\end{definition}

\begin{remark}
Since $\mathcal{V}$ is an invariant complex submanifold of $\left(W\times M, \Theta_{\mathcal{F}_0}\right)$, $(2)$ and $(3)$ imply that $ \Theta_{\mathcal{F}_0}|_\mathcal{V} \to \Theta_{\mathcal{V}/M}$ is injective, so that we have an exact sequence $0 \to \Theta_{\mathcal{F}_0}|_{\mathcal{V}}\to \Theta_{\mathcal{V}/M}\to \frac{\Theta_{\mathcal{V}/M}}{\Theta_{\mathcal{F}_0}|_\mathcal{V}}\to 0 $.
$(3)$ and $(4)$ implies that for each $t\in M$, we have the exact sequence $0 \to \Theta_{\mathcal{F}_0}|_{V_t} \to \Theta_W|_{V_t} \to \frac{\Theta_W}{\Theta_{\mathcal{F}_0}}|_{V_t}\to 0$. Then $\Theta_{\mathcal{F}_0}|_{V_t}\to \Theta_{V_t}$ is injective, so that $ \frac{\Theta_{\mathcal{V}/M}}{\Theta_{\mathcal{F}_0 } |_\mathcal{V}}$ is flat over $M$. This implies that $\left(\mathcal{V}, \Theta_{\mathcal{F}_0}|_\mathcal{V}, \pi |_{\mathcal{V}}, M\right)$ defines a foliated complex analytic family of $\{(V_t, \Theta_{\mathcal{F}_0}|_{V_t})|t\in M\}$ if codimension of $\textnormal{Sing}\left(\mathcal{F}_0|_{V_t}\right)$ is at least $2$.
\end{remark}

\subsection{Foliated module structure on the normal bundle $\mathcal{N}_{V/W}$}\label{iv1}\

Let $\left( W, \Theta_{\mathcal{F}_0} \right)$ be a foliated complex manifold with $\Theta_{\mathcal{F}_0}$ locally free and $V$ be a compact non-degenerate invariant complex submanifold of $\left(W, \Theta_{\mathcal{F}_0} \right)$. Let $\mathcal{U}=\left\{ W_i \right\}$ be an open covering such that $W_i$ is a polycylinder with a local coordinate $(w_i,z_i)=\left(w_i^1,..., w_i^r, z_i^1,..., z_i^d \right)$ such that $W_i=\left\{(w_i,z_i)| |w_i|<1, |z_i|<1 \right\}$, where $|w_i| =\max_\lambda \left| w_i^\lambda \right|,|z_i|=\max_\alpha\left| z_i^\alpha \right|$, the local coordinate $(w_i,z_i)$ can be extended to a domain containing the closure of $W_i$ and on each neighborhood $W_i$, $V\cap W_i$ coincides with the subspace of $W_i$ determined by $w_i^1=\cdots = w_i^r=0$.. On the intersection $W_i\cap W_k$, the coordinates $w_i^1,..., w_i^r, z_i^1,..., z_i^d$ are holomorphic functions of $w_k$ and $z_k$: $w_i^\alpha= f_{ik}^\alpha(w_k,z_k),\alpha=1,...,r$, $z_i^\lambda= g_{ik}^\lambda(w_k,z_k),\lambda=1,...,d$. We set $f_{ik}(w_k,z_k):=\left( f_{ik}^1(w_k,z_k),..., f_{ik}^r(w_k,z_k) \right)$ and $g_{ik}(w_k,z_k)=\left( g_{ik}^1(w_k,z_k),..., g_{ik}^d(w_k,z_k) \right)$, so that we write the formula in the form $w_i=f_{ik}(w_k,z_k),z_i=g_{ik}(w_k,z_k)$. Then we have $f_{ik}(0,z_k)=0$ and so $w_i^\alpha= f_{ik}^\alpha(w_k,z_k)$ has the following form:
\begin{align}\label{ins8}
w_i^\alpha= f_{ik}^\alpha(w_k,z_k)= \sum_{\beta=1}^r w_k^\beta F_{ik\beta}^\alpha(w_k,z_k)
\end{align}
We set $U_i=V\cap W_i=\left\{ (0,z_i)||z_i|<1 \right\}$. We denote a point $V$ by $z$ and if $z=(0,z_i)\in U_i$, we consider $z_i=\left( z_i^1,..., z_i^d \right)$ as the coordinate of $z$ on $U_i$. We indicate by writing $z=(0,z_k)\in U_k\cap U_i$ that $z$ is a point in $U_k\cap  U_i$ whose coordinate on $U_k$ is $z_k$. We note that
\begin{align}\label{dn1}
F_{ik\beta}^\alpha(0,z_k)=\frac{\partial f_{ik}^\alpha(w_k,z_k)}{\partial w_k^\beta}|_{w_k=0},\,\,\,\,\,\,\,\,z=(0,z_k)\in U_i\cap U_k
\end{align}
and let $F_{ik}(z):=\left( F_{ik\beta}^\alpha(0,z) \right)_{\alpha,\beta=1,...,r}$. Then the matrix valued functions $F_{ik}(z)$ satisfy $F_{ik}(z)= F_{ij}(z) F_{jk}(z)$ for $z\in U_i\cap U_j\cap U_k$, so that they define the normal bundle $\mathcal{N}_{V/W}$.

On the other hand, let $\Gamma\left(W_i, \Theta_{\mathcal{F}_0}\right)$ be generated by vector fields of the form
\begin{align}\label{ins5}
T_i^\alpha(w_i,z_i)=\sum_{\beta=1}^r T_i^{\alpha\beta}(w_i,z_i)\frac{\partial}{\partial w_i^\beta} + \sum_{\gamma=1}^d V_i^{\alpha \gamma}(w_i,z_i)\frac{\partial}{\partial z_i^\gamma},\,\,\,\,\,\,\,\,\alpha=1,..., p.
\end{align}
for $T_i^{\alpha\beta}(w_i,z_i),  V_i^{\alpha \gamma}(w_i,z_i) \in \Gamma\left( W_i, \mathcal{O}_W \right)$, which satisfy the integrability condition
\begin{align}
\left[T_i^{\alpha}(w_i,z_i),  T_i^{\beta}(w_i,z_i)  \right]= \sum_{\gamma=1}^p g_{i\alpha\beta}^\gamma(w_i,z_i) T_i^\gamma(w_i,z_i),\,\,\,\,\,\,\,\alpha,\beta=1,...,p.
\end{align}
for $g_{i\alpha\beta}^\gamma(w_i,z_i)\in \Gamma\left(W_i, \mathcal{O}_W \right)$, and on $W_i\cap W_k$, we have have 
\begin{align}\label{ins7}
T_i^\alpha(w_i,z_i)=\sum_{\beta=1}^p r_{ik}^{\alpha\beta} (w_k,z_k) T_k^\beta(w_k,z_k),\,\,\,\,\,\,\,\alpha=1,...,p.
\end{align}
for some $r_{ik}^{\alpha\beta}(w_k,z_k)\in \Gamma\left( W_i\cap W_k, \mathcal{O}_W \right)$.

Since $\Theta_{\mathcal{F}_0}|_V \subset \Theta_V$, we have $T_i^{\alpha\beta}(0,z_i)=0$ for $\beta=1,...,r$, so that $T_i^{\alpha\beta}(w_i,z_i)$ is of the form
\begin{align}\label{nd7}
T_i^{\alpha\beta}(w_i,z_i)=\sum_{\eta=1}^r w_i^\eta S_{i\eta}^{\alpha\beta}(w_i,z_i).
\end{align}
We note that 
\begin{align}
\frac{\partial T_i^{\alpha\beta}(w_i,z_i)}{\partial w_i^\eta}|_{w_i=0}= S_{i\eta}^{\alpha\beta}(0,z_i)
\end{align}
Then $T_i^\alpha(w_i,z_i)$ from $(\ref{ins5})$ is of the form
\begin{align}\label{ins6}
T_i^\alpha(w_i,z_i)=\sum_{\beta, \eta=1}^r w_i^\eta S_{i\eta}^{\alpha\beta}(w_i,z_i)\frac{\partial}{\partial w_i^\beta} + \sum_{\gamma=1}^d V_i^{\alpha \gamma}(w_i,z_i)\frac{\partial}{\partial z_i^\gamma},\,\,\,\,\,\,\,\,\alpha=1,...,r.
\end{align}

On $W_i\cap W_k$, from $(\ref{ins7})$ and $(\ref{ins6})$ we have
\begin{align}\label{n2}
\sum_{\beta, \eta=1}^r w_i^\eta S_{i\eta}^{\alpha\beta}(w_i,z_i)\frac{\partial}{\partial w_i^\beta} + \sum_{\gamma=1}^d V_i^{\alpha \gamma}(w_i,z_i)\frac{\partial}{\partial z_i^\gamma} = \sum_{\beta=1}^p r_{ik}^{\alpha\beta}(w_k,z_k)\left( \sum_{\eta,\xi=1}^r w_k^\eta S_{k\eta}^{\beta \xi} (w_k,z_k)\frac{\partial}{\partial w_k^\xi} + \sum_{\gamma=1}^d  V_k^{\beta \gamma}(w_k,z_k)\frac{\partial}{\partial z_k^\gamma}    \right)
\end{align}

By setting $w_k=0$ in $(\ref{n2})$, we obtain
\begin{align*}
\sum_{\gamma=1}^d V_i^{\alpha \gamma}(0,z_i)\frac{\partial}{\partial z_i^\gamma} = \sum_{\beta=1}^p \sum_{\gamma=1}^d r_{ik}^{\alpha\beta}(0,z_k) V_k^{\beta \gamma}(0,z_k)\frac{\partial}{\partial z_k^\gamma}
\end{align*}
By setting $V_i^\alpha(0,z_i)=\sum_{\gamma=1}^d V_i^{\alpha \gamma}(0,z_i)\frac{\partial}{\partial z_i^\gamma}$, we can write
\begin{align*}
V_i^\alpha(0,z_i)=\sum_{\beta=1}^p r_{ik}^{\alpha\beta}(0,z_k) V_k^\beta(0,z_k)
\end{align*}

We note that $\Gamma\left(V_i, \Theta_{\mathcal{F}_0}|_V \right)$ is generated by $V_i^1(0,z_i),..., V_i^p(0,z_i)$, and since $V$ is a non-degenerate invariant complex submanifold of $\left(W, \Theta_{\mathcal{F}_0}\right)$, we have $\det\left( r_{ik}^{\alpha\beta}(0,z_k) \right)_{\alpha,\beta=1,...,p}\ne 0$. Moreover from $(\ref{n2})$ we see that
\begin{align*}
&\left[\sum_{\xi, \eta=1}^r w_i^\eta S_{i\eta}^{\alpha\xi}(w_i,z_i)\frac{\partial}{\partial w_i^\xi} + \sum_{\gamma=1}^d V_i^{\alpha \gamma}(w_i,z_i)\frac{\partial}{\partial z_i^\gamma}, \sum_{\xi, \eta=1}^r w_i^\eta S_{i\eta}^{\beta\xi}(w_i,z_i)\frac{\partial}{\partial w_i^\xi} + \sum_{\gamma=1}^d V_i^{\beta \gamma}(w_i,z_i)\frac{\partial}{\partial z_i^\gamma}    \right]|_{w_i=0}\\
&=\left[\sum_{\gamma=1}^d V_i^{\alpha\gamma}(w_i,z_i)\frac{\partial}{\partial z_i^\gamma}, \sum_{\gamma=1}^d V_i^{\beta\gamma}(w_i,z_i)\frac{\partial}{\partial z_i^\gamma} \right]|_{w_i=0} =\left[ V_i^{\alpha}(0,z_i), V_i^{\beta}(0,z_i) \right]= \sum_{\gamma=1}^p g_{i\alpha\beta}^\gamma(0,z_i) V_i^\gamma(0,z_i)
\end{align*}
In the following we will simply write $V_i^\alpha$ instead of $V_i^\alpha(0,z_i)$.

We shall define a foliated module structure on $\mathcal{N}_{V/W}$ with the bracket
\begin{align*}
\{-,-\}_{\mathcal{N}}: \Theta_{\mathcal{F}_{V_0}}\times \mathcal{N}_{V/W} \to \mathcal{N}_{V/W}
\end{align*}

We note that we have the isomorphism $\Gamma\left(U_i, \mathcal{N}_{V/W}\right)\cong \bigoplus^r \Gamma\left(U_i, \mathcal{O}_V\right)$. Using these isomorphisms, the bracket $\{-,-\}_{\mathcal{N}}$ is defined locally on $U_i$ in the following way:
\begin{align*}
\{-,-\}_{\mathcal{N}}:\Gamma\left(U_i, \Theta_{\mathcal{F}_{V_0}}\right)\times \bigoplus^r \Gamma \left(U_i, \mathcal{O}_V \right) &\to \bigoplus^r \Gamma\left(U_i, \mathcal{O}_V \right)\\
\left(V_i^\alpha,\sum_{\beta=1}^r g_i^\beta e_i^\beta \right) &\mapsto \sum_{\beta=1}^r \left(\left[V_i^\alpha, g_i^\beta \right] - \sum_{\gamma=1}^r g_i^\gamma S_{i\gamma}^{\alpha\beta}(0,z_i)       \right) e_i^\beta
\end{align*}
where $e_i^\beta=\left(0,...,\overbrace{1}^{\beta-\textnormal{th}},....,0 \right)$. Then we linearly extend to $\Gamma\left( U_i, \Theta_{\mathcal{F}_{V_0}}\right)$. In other words, for $V_i= \sum_{\alpha=1}^p a_i^\alpha V_i^\alpha$, we define
{\small{\begin{align*}
\left\{V_i, \sum_{\beta=1}^r g_i^\beta e_i^\beta \right\}_{\mathcal{N}} &=\sum_{\alpha=1}^p a_i^\alpha \left\{ V_i^\alpha, \sum_{\beta=1}^r g_i^\beta e_i^\beta  \right\}_{\mathcal{N}}= \sum_{\alpha=1}^p \sum_{\beta=1}^r \left( a_i^\alpha \left[ V_i^\alpha, g_i^\beta  \right]   - \sum_{\gamma=1}^r a_i^\alpha g_i^\gamma S_{i\gamma}^{\alpha \beta}(0,z_i)   \right) e_i^\beta \\
&= \sum_{\beta=1}^r \left(\left[ V_i, g_i^\beta\right]- \sum_{\alpha=1}^p \sum_{\gamma=1}^r a_i^\alpha g_i^\gamma S_{i\gamma}^{\alpha\beta}(0,z_i) \right) e_i^\beta
\end{align*}}}

We show that $\{-,-\}_\mathcal{N}$ is well-defined. In other words, on $U_i\cap U_k$, the following diagram commutes:
\begin{center}
$\begin{CD}
\Gamma\left(U_k, \Theta_{\mathcal{F}_{V_0}}\right) \times \bigoplus^r \Gamma\left(U_k, \mathcal{O}_V\right) @>\{-,-\}_{\mathcal{N}}>> \bigoplus^r \Gamma\left(U_k, \mathcal{O}_V\right)\\
@VVV @VVV\\
\Gamma\left(U_i, \Theta_{\mathcal{F}_{V_0}}\right) \times \bigoplus^r \Gamma\left(U_i, \mathcal{O}_V\right) @>\{-,-\}_\mathcal{N}>>  \bigoplus^r \Gamma\left(U_i, \mathcal{O}_V\right)
\end{CD}$
\end{center}
We note that $\sum_{\alpha=1}^r g_k^\alpha e_k^\alpha \in \bigoplus^r \Gamma\left(U_k, \mathcal{O}_V\right)$ is identified on $U_i\cap U_k$ with $\sum_{\alpha, \gamma=1}^r \left(F_{ik\alpha}^\gamma(0,z_k)g_k^\alpha\right)e_i^\gamma \in \bigoplus^r \Gamma\left(U_i, \mathcal{O}_V\right)$. Then we have
\begin{align*}
\left\{V_i^\alpha, \sum_{\beta=1}^r g_k^\beta e_k^\beta   \right\}_\mathcal{N} &=\left\{\sum_{\eta=1}^p r_{ik}^{\alpha\eta}(0,z_k) V_k^\eta, \sum_{\beta=1}^r g_k^\beta e_k^\beta   \right\}_\mathcal{N}= \sum_{\beta=1}^r \left( \left[V_i^\alpha, g_k^\beta \right] - \sum_{\eta=1}^p \sum_{\gamma=1}^r r_{ik}^{\alpha \eta}(0,z_k)g_k^\gamma S_{k\gamma}^{\eta\beta}(0,z_k)       \right) e_k^\beta\\
&= \sum_{\gamma, \beta=1}^r \left(F_{ik\beta}^\gamma(0,z_k) \left[V_i^\alpha, g_k^\beta \right]  - \sum_{\eta=1}^p \sum_{\xi=1}^r F_{ik\beta}^\gamma(0,z_k) r_{ik}^{\alpha\eta}(0,z_k) g_k^\xi S_{k\xi}^{\eta \beta}(0,z_k)     \right) e_i^\gamma
\end{align*}
and we have
\begin{align*}
&\left\{ V_i^\alpha, \sum_{\beta, \gamma=1}^r \left(F_{ik\beta}^\gamma(0,z_k)  g_k^\beta\right)e_i^\gamma \right\}_\mathcal{N} =\sum_{\gamma=1}^r \left( \left[ V_i^\alpha, \sum_{\beta=1}^r F_{ik\beta}^\gamma(0,z_k)g_k^\beta  \right]  - \sum_{\xi=1}^r\left(\sum_{\beta=1}^r F_{ik\beta}^\xi(0,z_k)g_k^\beta\right) S_{i\xi}^{\alpha\gamma}(0,z_i)   \right) e_i^\gamma
\end{align*}

In order to show that the above diagram commutes, we have to show that 
\begin{align}
&- \sum_{\beta, \xi=1}^r \sum_{\eta=1}^p g_k^\xi F_{ik\beta}^\gamma(0,z_k) r_{ik}^{\alpha\eta}(0,z_k) S_{k\xi}^{\eta \beta}(0,z_k) = \sum_{\xi=1}^r g_k^\xi\left[ V_i^\alpha, F_{ik\xi}^\gamma(0,z_k)\right] - \sum_{\beta, \xi=1}^r g_k^\xi F_{ik\xi}^\beta (0,z_k) S_{i\beta}^{\alpha \gamma}(0,z_i)=0 \notag \\
&\iff \sum_{\xi=1}^r g_k^\xi \left( \sum_{\beta=1}^r \sum_{\eta=1}^p F_{ik\beta}^\gamma(0,z_k) r_{ik}^{\alpha \eta}(0,z_k) S_{k\xi}^{\eta \beta}(0,z_k) +\left[ V_i^\alpha, F_{ik\xi}^\gamma(0,z_k)\right] - \sum_{\beta=1}^r F_{ik\xi}^\beta(0,z_k) S_{i\beta}^{\alpha \gamma}(0,z_i) \right)=0 \label{ins9}
\end{align}

By applying $w_i^\gamma= f_{ik}^\gamma(w_k,z_k)=\sum_{\xi=1}^r w_k^\xi F_{ik\xi}^\gamma(w_k,z_k)$ to $(\ref{n2})$, we have
\begin{align*}
\sum_{\beta=1}^r w_i^\beta S_{i\beta}^{\alpha\gamma}(w_i,z_i) = \sum_{\eta=1}^p \sum_{\beta,\xi=1}^r r_{ik}^{\alpha\eta}(w_k,z_k) w_k^\xi S_{k\xi}^{\eta \beta}(w_k,z_k) \frac{\partial f_{ik}^\gamma(w_k,z_k)}{\partial w_k^\beta} + \sum_{\eta=1}^p \sum_{\beta=1}^r r_{ik}^{\alpha\eta}(w_k,z_k) V_k^{\eta \beta}(w_k,z_k)\frac{\partial f_{ik}^\gamma( w_k, z_k)}{\partial z_k^\beta}
\end{align*}
Equivalently we have from $(\ref{ins8})$
{\small{\begin{align*}
\sum_{\beta, \xi=1}^r w_k^\xi F_{ik\xi}^\beta(w_k,z_k) S_{i\beta}^{\alpha\gamma}(w_i, z_i)= \sum_{\beta, \xi=1}^r \sum_{\eta=1 }^p w_k^\xi r_{ik}^{\alpha\eta}(w_k,z_k) S_{k\xi}^{\eta \beta}(w_k,z_k)\frac{\partial f_{ik}^\gamma( w_k, z_k)}{\partial w_k^\beta} - \sum_{\beta, \xi=1}^r \sum_{\eta=1}^p w_k^\xi r_{ik}^{\alpha\eta}(w_k,z_k)V_k^{\eta \beta}(w_k,z_k)\frac{\partial F_{ik\xi}^\gamma(w_k,z_k)}{\partial z_k^\beta}
\end{align*}}}

Then we have
\begin{align*}
\sum_{\beta=1}^r F_{ik\xi}^\beta(0,z_k) S_{i\beta}^{\alpha\gamma}(0,z_i)=\sum_{\beta=1}^r \sum_{\eta=1}^p r_{ik}^{\alpha \eta}(0,z_k) S_{k\xi}^{\eta \beta}(0,z_k) F_{ik\beta}^\gamma(0,z_k) - \left[ V_i^\alpha, F_{ik\xi}^\gamma(0,z_k) \right].
\end{align*}
which implies $(\ref{ins9})$.

Next we show that jacobi identity holds: in fact, we compute
\begin{align} \label{ins10}
\left\{\left[ V_i^\alpha, V_i^\eta \right], \sum_{\beta=1}^r h_i^\beta e_i^\beta  \right\}_{\mathcal{N}} = \sum_{\beta=1}^r \left( \left[ \left[ V_i^\alpha, V_i^\eta \right], h_i^\beta \right]  - \sum_{\xi=1}^p\sum_{\gamma=1}^r g_{i\alpha \eta}^\xi (0,z_i) h_i^\gamma S_{i\gamma}^{\xi \beta} (0,z_i)    \right)e_i^\beta
\end{align}
and we compute
\begin{align} \label{ins11}
&\left\{ V_i^\alpha, \left\{ V_i^\eta, \sum_{\beta=1}^r h_i^\beta e_i^\beta \right\}_{\mathcal{N}}  \right\}_{\mathcal{N}}=\left\{ V_i^\alpha, \sum_{\beta=1}^r \left( \left[ V_i^\eta, h_i^\beta \right]- \sum_{\gamma=1}^r h_i^\gamma S_{i\gamma}^{\eta \beta}(0,z_i)  \right) e_i^\beta  \right\}_\mathcal{N}\\
&= \sum_{\beta=1}^r\left( \left[ V_i^\alpha, \left[V_i^\eta, h_i^\beta \right]- \sum_{\gamma=1}^r h_i^\gamma S_{i\gamma}^{\eta \beta}(0,z_i) \right] - \sum_{\xi=1}^r \left( \left[V_i^\eta, h_i^\xi\right] - \sum_{\gamma=1}^r h_i^\gamma S_{i\gamma}^{\eta \xi}(0,z_i)  \right) S_{i\xi}^{\alpha \beta} (0,z_i) \right)e_i^\beta \notag\\
&=\sum_{\beta=1}^r \left[  V_i^\alpha, \left[ V_i^\eta, h_i^\beta \right] \right] e_i^\beta - \sum_{\beta, \gamma=1}^r \left[ V_i^\alpha, h_i^\gamma S_{i\gamma}^{\eta \beta}(0,z_i) \right] e_i^\beta - \sum_{\xi=1}^r \left[ V_i^\eta, h_i^\xi \right] S_{i\xi}^{\alpha\beta}(0,z_i) e_i^\beta + \sum_{\xi, \gamma=1}^r h_i^\gamma S_{i\gamma}^{\eta \xi}(0,z_i) S_{i\xi}^{\alpha\beta}(0,z_i) e_i^\beta \notag
\end{align}
and we compute
\begin{align} \label{ins12}
&\left\{ V_i^\eta, \left\{ V_i^\alpha, \sum_{\beta=1}^r h_i^\beta e_i^\beta \right\}_{\mathcal{N}}  \right\}_{\mathcal{N}} \\
&= \sum_{\beta=1}^r \left[  V_i^\eta, \left[ V_i^\alpha, h_i^\beta \right] \right] e_i^\beta - \sum_{\beta, \gamma=1}^r \left[ V_i^\eta, h_i^\gamma S_{i\gamma}^{\alpha \beta}(0,z_i) \right] e_i^\beta - \sum_{\xi=1}^r \left[ V_i^\alpha, h_i^\xi \right] S_{i\xi}^{\eta\beta}(0,z_i) e_i^\beta + \sum_{\xi, \gamma=1}^r h_i^\gamma S_{i\gamma}^{\alpha \xi}(0,z_i) S_{i\xi}^{\eta\beta}(0,z_i) e_i^\beta \notag
\end{align}

Then from $(\ref{ins10})$ and $(\ref{ins11})$ and $(\ref{ins12})$ we have
{\small{\begin{align*}
&\left\{ \left[ V_i^\alpha,  V_i^\eta  \right], \sum_{\beta=1}^r h_i^\beta e_i^\beta \right\}_\mathcal{N} - \left\{ V_i^\alpha, \left\{ V_i^\eta, \sum_{\beta=1}^r h_i^\beta e_i^\beta \right\}_{\mathcal{N}}  \right\}_{\mathcal{N}} + \left\{ V_i^\eta, \left\{ V_i^\alpha, \sum_{\beta=1}^r h_i^\beta e_i^\beta \right\}_{\mathcal{N}}  \right\}_{\mathcal{N}}\\
&= - \sum_{\beta,\gamma=1}^r \sum_{\xi=1}^p g_{i\alpha \eta}^\xi (0,z_i) h_i^\gamma S_{i\gamma}^{\xi \beta}(0,z_i) e_i^\beta + \sum_{\beta,\gamma=1}^r h_i^\gamma \left[ V_i^\alpha, S_{i\gamma}^{\eta\beta}(0,z_i)\right] e_i^\beta - \sum_{\beta,\gamma=1}^r h_i^\gamma\left[ V_i^\eta, S_{i\gamma}^{\alpha \beta}\right] e_i^\beta \\
&- \sum_{\xi, \gamma=1}^r h_i^\gamma S_{i\gamma}^{\eta \xi}(0,z_i) S_{i\xi}^{\alpha\beta}(0,z_i) e_i^\beta + \sum_{\xi, \gamma=1}^r h_i^\gamma S_{i\gamma}^{\alpha \xi}(0,z_i) S_{i\xi}^{\eta\beta}(0,z_i) e_i^\beta\\
&=  \sum_{\beta, \gamma=1}^r h_i^\gamma \left( - \sum_{\xi=1}^p g_{i\alpha \eta}^\xi (0,z_i) S_{i\gamma}^{\xi \beta}(0,z_i) +\left[ V_i^\alpha, S_{i\gamma}^{\eta \beta}(0,z_i) \right]  - \left[ V_i^\eta, S_{i\gamma}^{\alpha\beta} ( 0,z_i) \right] -\sum_{\xi=1}^r S_{i\gamma}^{\eta \xi}(0,z_i) S_{i\xi}^{\alpha\beta}(0,z_i) + \sum_{\xi=1}^r S_{i\gamma}^{\alpha\xi}(0,z_i) S_{i\xi}^{\eta \beta}(0,z_i)    \right) e_i^\beta \\
&= 0
\end{align*}}}
by the following equality
{\Small{\begin{align*}
0&=\left[ \left[T_i^\alpha, T_i^\eta \right], w_i^\beta \right] -\left[ T_i^\alpha, \left[ T_i^\eta, w_i^\beta \right] \right] +\left[ T_i^\eta, \left[ T_i^\alpha, w_i^\beta \right]    \right]\\
 &= \sum_{\xi=1}^p g_{i\alpha \eta}^\xi(w_i,z_i) T_i^{\xi \beta}(w_i,z_i) - \left[ T_i^\alpha, T_i^{\eta \beta}(w_i,z_i)    \right] -\left[ T_i^\eta, T_i^{\alpha \beta}(w_i,z_i)   \right]\\
 &=\sum_{\xi=1}^p \sum_{\gamma=1}^r g_{i\alpha\eta}^\xi(w_i,z_i) w_i^\gamma S_{i\gamma}^{\xi \beta}(w_i,z_i) - \sum_{\xi=1}^r \left[T_i^\alpha, w_i^\xi S_{i\xi}^{\eta \beta}(w_i,z_i)    \right] + \sum_{\xi=1}^r \left[ T_i^\eta, w_i^\xi S_{i\xi}^{\alpha \beta}(w_i,z_i) \right]\\
 &= \sum_{\gamma=1}^r w_i^\gamma  \left( \sum_{\xi=1}^p g_{i\alpha \eta}^\xi (w_i,z_i) S_{i\gamma}^{\xi \beta}(w_i,z_i) - \left[ T_i^\alpha,  S_{i\gamma}^{\eta \beta}(w_i,z_i) \right] - \sum_{\xi=1}^r S_{i\gamma}^{\alpha \xi}(w_i,z_i) S_{i\xi}^{\eta \beta}(w_i,z_i) + \left[ T_i^\eta, S_{i\gamma}^{\alpha\beta}(w_i,z_i) \right] +\sum_{\xi=1}^r  S_{i\gamma}^{\eta \xi}(w_i,z_i) S_{i\xi}^{\alpha\beta}(w_i, z_i)         \right)
\end{align*}}}

Then we have the complex of sheaves associated to the foliated module $\left(\mathcal{N}_{V/W}, \{-,-\}_{\mathcal{N}}\right)$ on $\left(V, \Theta_{\mathcal{F}_{V_0}}\right)$ (see Part V):
\begin{align} \label{ins13}
\mathcal{N}_{V/W}^\bullet : \mathcal{N}_{V/W} \xrightarrow{\nabla_\mathcal{N}^0}  \mathscr{H}om_{\mathcal{O}_V}\left( \Theta_{\mathcal{F}_{V_0}}, \mathcal{N}_{V/W} \right) \xrightarrow{\nabla_\mathcal{N}^1}  \mathscr{H}om_{\mathcal{O}_V} \left( \bigwedge^2 \Theta_{\mathcal{F}_{V_0}}, \mathcal{N}_{V/W} \right) \xrightarrow{\nabla_\mathcal{N}^2}  \cdots
\end{align}
We will denote the $i$-th cohomology group of $\mathcal{N}_{V/W}^\bullet$ by $\mathbb{H}^i\left( V, \mathcal{N}_{V/W}^\bullet \right)$.

We note that we have the leaf complex for $\left(V, \Theta_{\mathcal{F}_{V_0}} \right)$:
\begin{align*}
\Theta_{\mathcal{F}_{V_0}}^\bullet:  \Theta_V \xrightarrow{D_{V_0}} \mathscr{H}om_{\mathcal{O}_V}\left( \Theta_{\mathcal{F}_{V_0}}, \frac{\Theta_V}{\Theta_{\mathcal{F}_{V_0}}}\right) \xrightarrow{D_{V_1}}  \mathscr{H}om_{\mathcal{O}_V} \left( \bigwedge^2 \Theta_{\mathcal{F}_{V_0}}, \frac{\Theta_V}{\Theta_{\mathcal{F}_{V_0}}} \right) \xrightarrow{D_{V_2}}\cdots
\end{align*}
and we have the leaf complex for $\left(W, \Theta_{\mathcal{F}_0} \right)$:
\begin{align*}
\Theta_{\mathcal{F}_0}^\bullet : \Theta_W \xrightarrow{D_0} \mathscr{H}om_{\mathcal{O}_W}\left( \Theta_{\mathcal{F}_0}, \frac{\Theta_W}{\Theta_{\mathcal{F}_0}} \right) \xrightarrow{D_1} \mathscr{H}om_{\mathcal{O}_W}\left( \bigwedge^2 \Theta_{\mathcal{F}_0}, \frac{\Theta_W}{\Theta_{\mathcal{F}_0} } \right)  \xrightarrow{D_2} \cdots
\end{align*}

By restricting $\Theta_{\mathcal{F}_0}^\bullet$ to $V$, we have the complex of sheaves
\begin{align*}
\Theta_{\mathcal{F}_0}^\bullet |_V : \Theta_W|_V \xrightarrow{D_0|_V} \mathscr{H}om_{\mathcal{O}_V}\left( \Theta_{\mathcal{F}_{V_0}}, \frac{\Theta_W|_V}{\Theta_{\mathcal{F}_{V_0}}} \right) \xrightarrow{D_1|_V} \mathscr{H}om_{\mathcal{O}_V}\left( \bigwedge^2 \Theta_{\mathcal{F}_{V_0}}, \frac{\Theta_W|_V}{\Theta_{\mathcal{F}_{V_0}} } \right)  \xrightarrow{D_2|_V} \cdots
\end{align*}
We show that $\Theta_{\mathcal{F}_0}^\bullet |_V$  is well-defined. We recall that $D_r$ is defined in the following way: for $X_1,...,X_{r+1}\in \Theta_{\mathcal{F}_0}$, and $\phi\in \mathscr{H}om_{\mathcal{O}_W}\left( \bigwedge^r \Theta_{\mathcal{F}_0}, \frac{\Theta_W}{ \Theta_{\mathcal{F}_0}} \right)$, we have
\begin{align*}
D_r\left(\phi\right)\left(X_1,...,X_{r+1}\right)= \sum_{i=1}^{r+1} (-1)^{i+1}\left[X_i, \phi\left(X_i,..., \hat{X}_i,...,X_{r+1}\right)\right] +\sum_{i<j}  (-1)^{i+j}  \phi\left(\left[X_i,X_j\right],X_1,...,\hat{X}_i,...,\hat{X}_j,..., X_{r+1}\right)
\end{align*} 
For $\phi\in \mathscr{H}om_{\mathcal{O}_V}\left( \bigwedge^r \Theta_{\mathcal{F}_{V_0}}, \frac{\Theta_W|_V}{\Theta_{\mathcal{F}_{V_0}}} \right)$, $D_p|_V\left(\phi\right)$ is defined in the following way: we choose a local lifting $\tilde{\phi}\in \mathscr{H}om_{\mathcal{O}_W}\left( \bigwedge^r \Theta_{\mathcal{F}_0}, \frac{\Theta_W}{\Theta_{\mathcal{F}_0}} \right)$ of $\phi$ and then apply $D_p\left(\tilde{\phi}\right)$ and then restrict $D_p\left(\tilde{\phi} \right)$ to $V$. This is well-defined. In fact, for other local lifting $\tilde{\phi}'$ of $\phi$, we let $\tilde{\phi}\left(T_i^{\alpha_1}\wedge \cdots \wedge T_i^{\alpha_r}\right)=\overline{W}_i^{\alpha_1\cdots \alpha_r}$ for some $W_i^{\alpha_1\cdots \alpha_r}\in \Theta_W$, and $\tilde{\phi}'\left(T_i^{\alpha_1}\wedge \cdots \wedge T_i^{\alpha_r}\right)=\overline{W}_i'^{\alpha_1\cdots \alpha_r}$ for some $W_i'^{\alpha_1 \cdots \alpha_r}\in \Theta_W$. Then $W_i^{\alpha_1\cdots \alpha_r} |_V-W_i'^{\alpha_1\cdots \alpha_r} |_V \in \Theta_{\mathcal{F}_{V_0} }\subset \Theta_V$. Then $\left[ T_i^\beta, \left(\tilde{\phi}-\tilde{\phi}' \right)\left( T_i^{\alpha_1},..., T_i^{\alpha_r} \right)\right]|_V = \left[ T_i^\beta, \overline{W}_i^{\alpha_1\cdots \alpha_r} - \overline{W}_i'^{\alpha_1\cdots \alpha_r} \right]|_V=0$ since $\left[ T_i^\alpha, W_i^{\alpha_1\cdots \alpha_r} - W_i'^{\alpha_1\cdots \alpha_r} \right]|_V \in \Theta_{\mathcal{F}_{V_0}}$ and clearly $\left( \tilde{\phi}-\tilde{\phi}' \right)\left(\left[ T_i^{\beta_1}, T_i^{\beta_2}\right],  T_i^{\alpha_1},..., T_i^{\alpha_{r-1}} \right) |_V=0$. This shows that $D_p|_V(\phi)$ is well-defined. Then we have the exact sequence of complexes of sheaves $0\to \Theta_{\mathcal{F}_{V_0}}^\bullet \to \Theta_{\mathcal{F}_0}|_V^\bullet \to \textnormal{coker}\left(\Theta_{\mathcal{F}_{V_0}}^\bullet \to \Theta_{\mathcal{F}_0}^\bullet |_V \right) \to 0$ which extends $0\to \Theta_V \to \Theta_W|_V \to \mathcal{N}_{V/W}\to 0$ as follows:
{\Small{\begin{center}
$\begin{CD}
@. \cdots @. \cdots @. \cdots \\
@. @AD_{V_2}AA @AD_2|_VAA @A \bar{D}_2AA \\
0@>>> \mathscr{H}om_{\mathcal{O}_V}\left( \bigwedge^2 \Theta_{\mathcal{F}_{V_0}}, \frac{\Theta_V}{\Theta_{\mathcal{F}_V}} \right) @>>> \mathscr{H}om_{\mathcal{O}_V}\left(\bigwedge^2 \Theta_{\mathcal{F}_{V_0}}, \frac{\Theta_W|_V}{\Theta_{\mathcal{F}_{V_0}}} \right) @>>> \frac{\mathscr{H}om_{\mathcal{O}_V}\left( \bigwedge^2 \Theta_{\mathcal{F}_{V_0}}, \frac{\Theta_W|_V}{\Theta_{\mathcal{F}_V}} \right)}{\mathscr{H}om_{\mathcal{O}_V}\left( \bigwedge^2 \Theta_{\mathcal{F}_{V_0}}, \frac{\Theta_V}{\Theta_{\mathcal{F}_{V_0}} } \right)} @>>> 0 \\
@. @AD_{V_1}AA @AD_1|_VAA @A\bar{D}_1 AA \\
0@>>> \mathscr{H}om_{\mathcal{O}_V}\left( \Theta_{\mathcal{F}_V}, \frac{\Theta_V}{\Theta_{\mathcal{F}_{V_0}}} \right) @>>>  \mathscr{H}om_{\mathcal{O}_V}\left( \Theta_{\mathcal{F}_{V_0}}, \frac{\Theta_W|_V}{\Theta_{\mathcal{F}_{V_0}}}\right)  @>>>  \frac{ \mathscr{H}om_{\mathcal{O}_V}\left( \Theta_{\mathcal{F}_{V_0}} , \frac{\Theta_W|_V}{\Theta_{\mathcal{F}_V}} \right)}{\mathscr{H}om_{\mathcal{O}_V}\left( \Theta_{\mathcal{F}_{V_0}}, \frac{\Theta_V}{\Theta_{\mathcal{F}_{V_0}}} \right)} @>>> 0   \\
@. @AD_{V_0}AA @AD_0|_V AA @A \bar{D}_0 AA \\
0@>>> \Theta_V @>>> \Theta_W|_V @>>> \mathcal{N}_{V/W} @>>> 0
\end{CD}$ 
\end{center}}}
Let us consider the right complex of sheaves defined by $\textnormal{coker}\left( \Theta_{\mathcal{F}_{V_0}}^\bullet \to \Theta_{\mathcal{F}_0}^\bullet |_V \right)$
\begin{align*}
\mathcal{N}_{V/W} \xrightarrow{\bar{D}_0} \frac{\mathscr{H}om_{\mathcal{O}_W}\left(\Theta_{\mathcal{F}_0}, \frac{\Theta_W}{\Theta_{\mathcal{F}_0}}\right)|_V}{\mathscr{H}om_{\mathcal{O}_V}\left( \Theta_{\mathcal{F}_{V_0}}, \frac{\Theta_V}{\Theta_{\mathcal{F}_{V_0}}} \right)} \xrightarrow{\bar{D}_1} \frac{\mathscr{H}om_{\mathcal{O}_W}\left( \bigwedge^2 \Theta_W, \frac{\Theta_W}{\Theta_{\mathcal{F}_0} } \right)|_V}{\mathscr{H}om_{\mathcal{O}_V}\left( \bigwedge^2 \Theta_{\mathcal{F}_{V_0} },  \Theta_V / \Theta_{\mathcal{F}_{V_0} }  \right)} \xrightarrow{\bar{D}_2} \cdots
\end{align*}
Since $\Theta_{\mathcal{F}_{V_0}}\subset \Theta_V$, we have the exact sequence $0\to \frac{\Theta_V}{\Theta_{\mathcal{F}_{V_0}}}\to \frac{\Theta_W|_V}{\Theta_{\mathcal{F}_{V_0} }}\to \mathcal{N}_{V/W}\to 0$ which induces the exact sequence
\begin{align*}
0\to \mathscr{H}om_{\mathcal{O}_V}\left(\bigwedge^r \Theta_{\mathcal{F}_{V_0}}, \frac{\Theta_V}{\Theta_{\mathcal{F}_{V_0}}}  \right) \to \mathscr{H}om_{\mathcal{O}_V}\left( \bigwedge^r \Theta_{\mathcal{F}_{V_0}}, \frac{\Theta_W|_V}{ \Theta_{\mathcal{F}_{V_0}}} \right) \to \mathscr{H}om_{\mathcal{O}_V}\left( \bigwedge^r \Theta_{\mathcal{F}_{V_0}}, \mathcal{N}_{V/W} \right) \to 0
\end{align*}
This implies that
\begin{align*}
\mathscr{H}om_{\mathcal{O}_V}\left( \bigwedge^r \Theta_{\mathcal{F}_{V_0}}, \mathcal{N}_{V/W} \right) \cong \frac{ \mathscr{H}om_{\mathcal{O}_V}\left( \bigwedge^r \Theta_{\mathcal{F}_{V_0}}, \frac{\Theta_W|_V}{\Theta_{\mathcal{F}_{V_0}}} \right)}{\mathscr{H}om_{\mathcal{O}_V}\left( \bigwedge^r \Theta_{\mathcal{F}_{V_0}}, \frac{\Theta_V}{\Theta_{\mathcal{F}_{V_0}}} \right) }
\end{align*}

Then we claim that there exists an isomorphism 
\begin{center}
$\begin{CD}
 @.\mathcal{N}_{V/W} @>\bar{D}_0>> \frac{\mathscr{H}om_{\mathcal{O}_V}\left( \Theta_{\mathcal{F}_{V_0}},  \frac{\Theta_W|_V}{ \Theta_{\mathcal{F}_{V_0}}} \right)}{\mathscr{H}om_{\mathcal{O}_V}\left( \Theta_{\mathcal{F}_{V_0}} , \frac{ \Theta_V}{\Theta_{\mathcal{F}_{V_0}}} \right)} @> \bar{D}_1 >> \frac{\mathscr{H}om_{\mathcal{O}_V}\left(\bigwedge^2 \Theta_{\mathcal{F}_{V_0} }, \frac{\Theta_W|_V}{ \Theta_{\mathcal{F}_{V_0}}} \right)}{\mathscr{H}om_{\mathcal{O}_V} \left( \bigwedge^2 \Theta_{\mathcal{F}_{V_0}}, \frac{\Theta_V}{\Theta_{\mathcal{F}_{V_0}}} \right)} @>\bar{D}_2>> \cdots  \\
@. @V(-1)\cdot V V @V\cong VV  @V\cong VV\\
\mathcal{N}_{V/W}^\bullet:\,\,\, @. \mathcal{N}_{V/W} @> \nabla_\mathcal{N}^0 >> \mathscr{H}om_{\mathcal{O}_V}\left( \Theta_{\mathcal{F}_{V_0}}, \mathcal{N}_{V/W} \right)  @> \nabla_\mathcal{N}^1 >> \mathscr{H}om_{\mathcal{O}_V}\left( \bigwedge^2 \Theta_{\mathcal{F}_{V_0}} , \mathcal{N}_{V/W}  \right) @>\nabla_\mathcal{N}^2>> \cdots
\end{CD}$
\end{center}
It is sufficient to show that the following diagram commutes
\begin{equation}\label{ivs10}
\begin{CD}
\Theta_{\mathcal{F}_0}^\bullet |_V :\,\,\, @. \Theta_W|_V @>D_0|_V >> \mathscr{H}om_{\mathcal{O}_V}\left( \Theta_{\mathcal{F}_{V_0}},  \frac{\Theta_W|_V}{ \Theta_{\mathcal{F}_{V_0}}} \right) @> D_1|_V >> \mathscr{H}om_{\mathcal{O}_V}\left(\bigwedge^2 \Theta_{\mathcal{F}_{V_0} }, \frac{\Theta_W|_V}{ \Theta_{\mathcal{F}_{V_0}}} \right)  @> D_2|_V >> \cdots  \\
@. @V(-1)\cdot VV @V VV  @V VV\\
\mathcal{N}_{V/W}^\bullet:\,\,\, @. \mathcal{N}_{V/W} @> \nabla_\mathcal{N}^0 >> \mathscr{H}om_{\mathcal{O}_V}\left( \Theta_{\mathcal{F}_{V_0}}, \mathcal{N}_{V/W} \right)  @> \nabla_\mathcal{N}^1 >> \mathscr{H}om_{\mathcal{O}_V}\left( \bigwedge^2 \Theta_{\mathcal{F}_{V_0}} , \mathcal{N}_{V/W}  \right) @>\nabla_\mathcal{N}^2>> \cdots
\end{CD}
\end{equation}
First we show that the first diagram commutes. In fact, let $A=\sum_{\beta=1}^r A_i^\beta (z_i)\frac{\partial}{\partial w_i^\beta}+ \sum_{\gamma=1}^d B_i^\gamma(z_i)\frac{\partial}{\partial z_i^\gamma} \in \Gamma\left( W_i \cap V,  \Theta_W|_V \right)$. Then $A\mapsto \left( -A_i^1(z_i),..., -A_i^d(z_i) \right) \in \bigoplus^d \Gamma\left( W_i \cap V, \mathcal{O}_V \right) \cong \Gamma\left(W_i\cap V, \mathcal{N}_{V/W} \right)$ under $\Theta_W|_V \xrightarrow{(-1)\cdot} \mathcal{N}_{V/W}$. Then we have
\begin{align*}
\nabla_\mathcal{N}^0\left( \sum_{\beta=1}^r  \left( - A_i^\beta \right)  e_i^\beta \right)\left( V_i^\alpha \right) = \sum_{\beta=1}^r \left(\left[ V_i^\alpha, -A_i^\beta(z_i) \right] - \sum_{\gamma=1}^r \left( - A_i^\gamma(z_i) \right) S_{i\gamma}^{\alpha\beta} (0,z_i) \right) e_i^\beta
\end{align*}
On the other hand,
\begin{align*}
\left[ A, T_i^\alpha \right]&= \sum_{\beta=1}^r \left[ A_i^\beta(z_i)\frac{\partial}{\partial w_i^\beta} + \sum_{\gamma=1}^d B_i^\gamma(z_i)\frac{\partial}{\partial z_i^\gamma} , \sum_{\delta=1}^r T_i^{\alpha\delta}(w_i,z_i)\frac{\partial}{\partial w_i^\delta}+ \sum_{\eta=1}^d V_i^{\alpha \eta}(w_i,z_i)\frac{\partial}{\partial z_i^\eta} \right] \\
&= \sum_{\beta,\delta=1}^r A_i^\beta (z_i)\frac{\partial T_i^{\alpha \delta}(w_i, z_i)}{\partial w_i^\beta} \frac{\partial}{\partial w_i^\delta} - \sum_{\beta=1}^r \sum_{\eta=1}^d V_i^{\alpha \eta}(w_i,z_i)\frac{\partial A_i^\beta(z_i)}{\partial z_i^\eta} \frac{\partial}{\partial w_i^\beta} + \cdots 
\end{align*}
By restricting to $V$, i.e. setting $w_i=0$, we have
\begin{align*}
\left[ A, T_i^\alpha \right]|_V= \sum_{\beta=1}^r \left(  - \left[ V_i^\alpha, A_i^\beta(z_i)\right] + \sum_{\delta=1}^r A_i^\delta(z_i) S_{i \delta}^{\alpha\beta} (0, z_i) \right) \frac{\partial}{\partial w_i^\beta} + \cdots
\end{align*}
This shows the first diagram commutes. Next we show that the other diagrams commute, i.e. the following diagram commutes for $q\geq 1$
\begin{equation}\label{ivs11}
\begin{CD}
\mathscr{H}om_{\mathcal{O}_V}\left( \bigwedge^q \Theta_{\mathcal{F}_{V_0}},  \frac{\Theta_W|_V}{\Theta_{\mathcal{F}_{V_0}}} \right) @> D_q|_V>> \mathscr{H}om_{\mathcal{O}_V}\left( \bigwedge^{q+1}\Theta_{\mathcal{F}_{V_0}}, \frac{\Theta_W|_V}{\Theta_{\mathcal{F}_{V_0}}} \right)\\
@VVV @VVV \\
\mathscr{H}om_{\mathcal{O}_V}\left( \bigwedge^q \Theta_{\mathcal{F}_{V_0}}, \mathcal{N}_{V/W} \right) @>\nabla_\mathcal{N}^q >> \mathscr{H}om_{\mathcal{O}_V}\left( \bigwedge^{q+1} \Theta_{\mathcal{F}_{V_0}}, \mathcal{N}_{V/W}\right)
\end{CD}
\end{equation}
Let $\phi \in \Gamma\left(W_i\cap V, \mathscr{H}om_{\mathcal{O}_V}\left( \bigwedge^q \Theta_{\mathcal{F}_{V_0}},  \frac{\Theta_W|_V}{\Theta_{\mathcal{F}_{V_0}}}  \right) \right)$. Let $\phi\left( V_i^{\alpha_1},..., V_i^{\alpha_q} \right)=\overline{\sum_{\beta=1}^r A_{\alpha_1...\alpha_q}^\beta(z_i)\frac{\partial}{\partial w_i^\beta} + \sum_{\gamma=1}^d B_{\alpha_1..., \alpha_q}^\gamma (z_i)\frac{\partial}{\partial z_i^d}  }$. Let $\psi$ be the image of $\phi$ under $\mathscr{H}om_{\mathcal{O}_V}\left( \bigwedge^q \Theta_{\mathcal{F}_{V_0}},  \frac{\Theta_W|_V}{\Theta_{\mathcal{F}_{V_0}}} \right)\to \mathscr{H}om_{\mathcal{O}_V}\left( \bigwedge^q \Theta_{\mathcal{F}_{V_0}},  \mathcal{N}_{V/W} \right)$. Then $\psi\left( V_i^{\alpha_1},..., V_i^{\alpha_q} \right)=\sum_{\beta=1}^r A_{\alpha_1...\alpha_q}^\beta  (z_i) e_i^\beta$. Then we note that
{\Small{\begin{align*}
&D_q\left( \tilde{\phi} \right)\left( T_i^{\alpha_1}, ..., T_i^{\alpha_{q+1}} \right) \\
&=\sum_{s=1}^{q+1}(-1)^{s+1}\left[ T_i^{\alpha_s} , \sum_{\beta=1}^r A_{\alpha_1\cdots \widehat{\alpha}_s\cdots \alpha_{q+1}}^\beta(z_i)\frac{\partial}{\partial w_i^\beta} + \sum_{\gamma=1}^d B_{\alpha_1\cdots \widehat{\alpha}_s\cdots \alpha_{q+1}}^\gamma (z_i) \frac{\partial}{\partial z_i^\gamma} \right] + \sum_{j < k} (-1)^{j+k} \phi\left(\left[ T_i^{\alpha_j}, T_i^{\alpha_k}\right], T_i^{\alpha_1},..., \widehat{T}_i^{\alpha_j},..., \widehat{T}_i^{\alpha_k},..., T_i^{\alpha_{q+1}} \right)\\
&=\sum_{s=1}^{q+1}(-1)^{s+1}\left[ \sum_{\delta=1}^r T_i^{\alpha_s \delta}(w_i,z_i)\frac{\partial}{\partial w_i^\delta} + \sum_{\eta=1}^d V_i^{\alpha_s \eta}(w_i,z_i)\frac{\partial}{\partial z_i^\eta} , \sum_{\beta=1}^r A_{\alpha_1\cdots \widehat{\alpha}_s\cdots \alpha_{q+1}}^\beta(z_i)\frac{\partial}{\partial w_i^\beta} + \sum_{\gamma=1}^d B_{\alpha_1\cdots \widehat{\alpha}_s\cdots \alpha_{q+1}}^\gamma (z_i) \frac{\partial}{\partial z_i^\gamma} \right]\\
& +  \sum_{j < k} (-1)^{j+k} \phi\left(\left[ T_i^{\alpha_j}, T_i^{\alpha_k}\right], T_i^{\alpha_1},..., \widehat{T}_i^{\alpha_j},..., \widehat{T}_i^{\alpha_k},..., T_i^{\alpha_{q+1}} \right)\\
&=\sum_{s=1}^{q+1} (-1)^{s+1}\left(\sum_{\beta=1}^r \sum_{\eta=1}^d V_i^{\alpha_s \eta}(w_i,z_i)\frac{\partial A_{\alpha_1\cdots \widehat{\alpha}_s\cdots \alpha_{q+1}}^\beta(z_i)}{\partial z_i^\eta} -\sum_{\beta,\delta=1}^r A_{\alpha_1\cdots \widehat{\alpha}_s\cdots \alpha_{q+1}}^\beta(z_i) \frac{\partial T_i^{\alpha_s \delta}(w_i, z_i)}{\partial w_i^\beta}\frac{\partial}{\partial w_i^\delta}     + \cdots  \right)\\
& +  \sum_{j < k} (-1)^{j+k} \phi\left(\left[ T_i^{\alpha_j}, T_i^{\alpha_k}\right], T_i^{\alpha_1},..., \widehat{T}_i^{\alpha_j},..., \widehat{T}_i^{\alpha_k},..., T_i^{\alpha_{q+1}} \right)
\end{align*}}}
By restricting to $V$, i.e. setting $w_i=0$, we have
\begin{align*}
D_q |_V(\phi)\left(V_i^{\alpha_1},..., V_i^{\alpha_{q+1}} \right) &= \sum_{s=1}^{q+1} (-1)^{s+1}\left( \sum_{\beta=1}^r \left( \left[ V_i^{\alpha_s}, A_{\alpha_1\cdots \widehat{\alpha}_s\cdots \alpha_{q+1}}^\beta (z_i) \right] - \sum_{\delta=1}^r A_{\alpha_1\cdots \widehat{\alpha}_s\cdots \alpha_{q+1}}^\delta (z_i) S_{i\delta}^{\alpha_s \beta}(0,z_i) \right)\frac{\partial}{\partial w_i^\beta} + \cdots \right)    \\
& + \sum_{j< k} (-1)^{j+k} \phi\left(\left[ V_i^{\alpha_j}, V_i^{\alpha_k}\right], V_i^{\alpha_1},..., \widehat{V}_i^{\alpha_j} , ..., \widehat{V}_i^{\alpha_k},..., V_i^{\alpha_{q+1}}  \right)
\end{align*}

On the other hand, we note that
{\Small{\begin{align*}
\nabla_\mathcal{N}^q\left(\psi\right)\left(V_i^{\alpha_1},..., V_i^{\alpha_{q+1}} \right)= \sum_{s=1}^{q+1} (-1)^{s+1}\left\{ V_i^{\alpha_s}, \sum_{\beta=1}^r A_{\alpha_1\cdots \widehat{\alpha}_s \cdots \alpha_{q+1}}^\beta (z_i) e_i^\beta \right\}_\mathcal{N} + \sum (-1)^{j+k} \psi\left(\left[V_i^{\alpha_j}, V_i^{\alpha_k} \right], V_i^{\alpha_1},...,\widehat{V}_i^{\alpha_j},...,\widehat{V}_i^{\alpha_k},...,  V_i^{\alpha_{q+1}} \right)
\end{align*}}}
This shows that $(\ref{ivs11})$ commutes, and so $(\ref{ivs10})$ commutes. Hence we have the exact sequence of complexes of sheaves
{\Small{\begin{center}
$\begin{CD}
@. \cdots @. \cdots @. \cdots \\
@. @AD_{V_2}AA @AD_2|_VAA @A \nabla_\mathcal{N}^2 AA \\
0@>>> \mathscr{H}om_{\mathcal{O}_V}\left( \bigwedge^2 \Theta_{\mathcal{F}_{V_0}}, \frac{\Theta_V}{\Theta_{\mathcal{F}_V}} \right) @>>> \mathscr{H}om_{\mathcal{O}_V}\left(\bigwedge^2 \Theta_{\mathcal{F}_{V_0}}, \frac{\Theta_W|_V}{\Theta_{\mathcal{F}_{V_0}}} \right) @>>>  \mathscr{H}om_{\mathcal{O}_V}\left( \bigwedge^2 \Theta_{\mathcal{F}_{V_0}},  \mathcal{N}_{V/W}   \right) @>>> 0 \\
@. @AD_{V_1}AA @AD_1|_VAA @A \nabla_\mathcal{N}^1 AA \\
0@>>> \mathscr{H}om_{\mathcal{O}_V}\left( \Theta_{\mathcal{F}_V}, \frac{\Theta_V}{\Theta_{\mathcal{F}_{V_0}}} \right) @>>>  \mathscr{H}om_{\mathcal{O}_V}\left( \Theta_{\mathcal{F}_{V_0}}, \frac{\Theta_W|_V}{\Theta_{\mathcal{F}_{V_0}}}\right)  @>>>   \mathscr{H}om_{\mathcal{O}_V}\left( \Theta_{\mathcal{F}_{V_0}} , \mathcal{N}_{V/W} \right) @>>> 0   \\
@. @AD_{V_0}AA @AD_0|_V AA @A \nabla_\mathcal{N}^0 AA \\
0@>>> \Theta_V @>>> \Theta_W|_V @>(-1)\cdot >> \mathcal{N}_{V/W} @>>> 0
\end{CD}$ 
\end{center}}}

In practice, we may compute $\nabla_\mathcal{N}^q(\phi)$  for $\phi\in \mathscr{H}om_{\mathcal{O}_V} \left(  \bigwedge^q \Theta_{\mathcal{F}_{V_0}}, \mathcal{N}_{V/W} \right)$ in the following way: take a local lifting $\tilde{\phi} \in \mathscr{H}om_{\mathcal{O}_W}\left( \bigwedge^q \Theta_{\mathcal{F}_0},  \frac{\Theta_W}{\Theta_{\mathcal{F}_0}} \right)$ of $\phi$ and compute $D_q\left(\tilde{\phi}\right)$. Then take the restriction $D_q\left(\tilde{\phi}\right)|_V$ followed by $\frac{\Theta_W}{\Theta_{\mathcal{F}_0}}|_V\to \mathcal{N}_{V/W}$. Then it is well-defined.

\subsection{Infinitesimal deformations}\label{nd17}\

Let $M_1= \left\{t= \left(t_1,..., t_l\right)\in \mathbb{C}^l ||t|<1 \right\}$. Consider a foliated analytic family $\mathcal{V}\subset \left(W \times M_1, \Theta_{\mathcal{F}_0}\right)$ of compact non-degenerate invariant complex submanifolds $\left(V_t, \Theta_{\mathcal{F}_0}|_{V_t} \right),t\in M_1$ of $\left(W, \Theta_{\mathcal{F}_0} \right)$ with $\Theta_{\mathcal{F}_0}$ locally free and let $V=V_0$ as in Definition $\ref{n1}$. We keep the notations in subsection $\ref{iv1}$. Let $\epsilon$ be a sufficiently small positive number. Then for $|t|<\epsilon$, the invariant complex submanifold $V_t$ of $\left(W, \Theta_{\mathcal{F}_0}\right)$ is defined in each neighborhood $W_i$ by simultaneous equations of the form $w_i^\lambda=\varphi_i^\lambda(z_i,t),\lambda=1,...,r$ where the $\varphi_i^\lambda(z_i,t)$ are holomorphic functions of $z_i, |z_i|<1$, depending holomorphically on $t$, $|t|<\epsilon$, and satisfying the boundary conditions $\varphi_i^\lambda(z_i,0)=0,\lambda=1,...,r$. By setting $\varphi_i(z_i,t)= \left(\varphi_i^1(z_i,t),..., \varphi_i^r(z_i,t)\right)$, we write the simultaneous equation as $w_i=\varphi_i(z_i,t)$. Then we have $\varphi_i \left(g_{ik}(\varphi_k(z_k,t),z_k),t \right)=f_{ik}\left(\varphi_k(z_k,t),z_k \right)$. For each $t$, $|t|< \epsilon$, we set $w_{ti}^\lambda= w_i^\lambda- \varphi_i^\lambda(z_i,t),\lambda=1,...,r$, so that $\left( w_{ti}^1,..., w_{ti}^r, z_i^1,..., z_i^d  \right)$ forms a local coordinate defined on $W_i$. We define $F_{tik}(z_t)=\left( \frac{\partial w_{ti}^\lambda}{\partial w_{ik}^\mu} (z_t) \right)_{\lambda, \mu=1,...,r}$ for $z_t\in V_t \cap W_i \cap W_k$, where we denote by $\left( \frac{\partial w_{ti}^\lambda}{\partial w_{ik}^\mu} \right)(z_t)$ the value of the partial derivative at a point $z_t$ on $V_t$. Then the collection $\left\{ F_{tik}(z_t)\right\}$ of $F_{tik}(z_t)$ forms a system of transition matrices defining the normal bundle $\mathcal{N}_{V_t/W}$. Note that $F_{0ik}(z)= F_{ik}(z)$ for $z\in U_i\cap U_k$ from $(\ref{dn1})$.

Take an arbitrary tangent vector $\frac{\partial}{\partial t}=\sum_{\rho=1}^l \gamma_\rho \frac{\partial}{\partial t_\rho}$ of $M_1$ at $t$, $|t|<\epsilon$, and let $\psi_i(z_t,t)=\psi_i(z_t, t)= \frac{\partial \varphi_i(z_i,t)}{\partial t}$ for $z_t=\left(\varphi_i(z_i,t),z_i \right)$. Then we obtain the equality
\begin{align}\label{nd3}
\psi_i(z_t,t)= F_{tik}(z_t) \cdot \psi_k\left( z_t, t\right),\,\,\,\,\,\,\textnormal{for}\,\,\,z_t\in V_t \cap W_i \cap W_k.
\end{align}

On the other hand, $w_i-\varphi_i(z_i,t)$ defines an invariant complex submanifold of $\left( W , \Theta_{\mathcal{F}_0}\right)$, we have
\begin{align*}
\left[ T_i^\alpha(w_i,z_i), w_i^\lambda - \varphi_i^\lambda(z_i,t)   \right]=  \sum_{\mu=1}^r \left(w_i^\mu- \varphi_i^\mu(z_i,t) \right) S_{i\mu}^{\alpha \lambda}(w_i,z_i,t),\,\,\,\,\,\,\,\,\,\alpha=1,...,p
\end{align*}
for some holomorphic functions $S_{i\mu}^{\alpha \lambda}(w_i,z_i,t)$. By taking the derivative with respect to $t$, we get 
\begin{align*}
\left[ T_i^\alpha(w_i,z_i), - \frac{\partial \varphi_i^\lambda(z_i,t)}{\partial t} \right]=  \sum_{\mu=1}^r -\frac{\partial \varphi_i^\mu(z_i,t)}{\partial t} S_{i\mu}^{\alpha \lambda}(w_i,z_i,t) + \sum_{\mu=1}^r \left( w_i^\mu - \varphi_i^\mu(z_i,t) \right)\frac{\partial S_{i\mu}^{\alpha \lambda}(w_i,z_i,t)}{\partial t}
\end{align*}
By restricting to $V_t$, equivalently setting $w_i-\varphi_i(z_i,t)=0$, we get 
\begin{align}
&\left[ T_i^\alpha(w_i,z_i),  \frac{\partial \varphi_i^\lambda(z_i,t)}{\partial t}     \right]|_{V_t} - \sum_{\mu=1}^r \frac{\partial \varphi_i^\mu(z_i,t)}{\partial t} S_{i\mu}^{\alpha \lambda} (\varphi_i(z_i,t), z_i,t)=0 \notag \\
&\iff  \left[ V_{ti}^\alpha, \psi_i^\lambda (z_i,t)\right] - \sum_{\mu=1}^r \psi_i^\mu (z_i,t)  S_{i\mu}^{\alpha \lambda} (\varphi_i(z_i,t), z_i,t) =0 \label{nd2}
\end{align}
where $V_{ti}^\alpha\in \Gamma\left( W_i\cap V_t, \Theta_{\mathcal{F}_0}|_{V_t} \right)=\Gamma\left( W_i\cap V_t, \Theta_{\mathcal{F}_{V_t}}\right)$ is the restriction of $T_i^\alpha(w_i,z_i)$ to $V_t$. From $(\ref{nd3})$ and $(\ref{nd2})$, $\{\psi_i(z_i,t)\}$ defines an element in $\mathbb{H}^0\left( V_t, \mathcal{N}_{V_t/W}^\bullet \right)$, so that we have a linear map
\begin{align*}
\sigma_t:T_t(M_1) &\to \mathbb{H}^0\left(V_t, \mathcal{N}_{V_t/W}^\bullet \right) \\
                \frac{\partial}{\partial t} &\mapsto \frac{\partial V_t}{\partial t}:=\{\psi_i(z_i,t)\}
\end{align*}
We call $\sigma_t$ the characteristic map.

\subsection{Theorem existence for deformations of a non-degenerate compact invariant complex submanifold $V$ of a foliated complex manifold $\left( W, \Theta_{\mathcal{F}_0} \right)$ with $\Theta_{\mathcal{F}_0}$ locally free}\

\begin{theorem}[Theorem of existence]\label{nd6}
Let $V$ be a compact non-degenerate invariant complex submanifold of a foliated complex manifold $(W, \Theta_{\mathcal{F}_0})$ with $\Theta_{\mathcal{F}_0}$ locally free. If $\mathbb{H}^1\left(V, \mathcal{N}_{V/W}^\bullet \right)=0$, then there exists a foliated analytic family $\mathcal{V}$ of compact non-degenerate invariant complex submanifolds $V_t, t\in M_1$ of $\left(W, \Theta_{\mathcal{F}_0}\right)$ and the characteristic map
\begin{align*}
\sigma_0: T_0\left(M_1\right)&\to \mathbb{H}^0\left( V, \mathcal{N}_{V/W}^\bullet \right)\\
         \frac{\partial}{\partial t} &\mapsto \left(\frac{\partial V_t}{\partial t} \right)_{t=0}
\end{align*}
is an isomorphism.
\end{theorem}

\begin{proof}
We extend the arguments in \cite{Kod62} p.150-158 in the context of foliated deformations. We tried to keep notational consistency with \cite{Kod62}. We also keep the notations in subsection \ref{iv1}

Let $\left\{\gamma_1,...,\gamma_\rho,..., \gamma_l \right\}$ be a basis of $\mathbb{H}^0\left(V, \mathcal{N}_{V/W}^\bullet \right)$, where $l=\dim \mathbb{H}^0\left( V, \mathcal{N}_{V/W}^{\bullet}\right)$. On each neighborhood $U_i=V\cap W_i$, $\gamma_\rho$ is represented as a vector-valued holomorphic function
\begin{align*}
\gamma_{\rho i}=\left( \gamma_{\rho i}^1(z_i),..., \gamma_{\rho i}^\alpha(z_i), ..., \gamma_{\rho i}^r(z_i) \right) \in \bigoplus^r \Gamma\left(U_i, \mathcal{O}_V\right)
\end{align*}
such that
\begin{align}
\gamma_{\rho i}(z)=F_{ik}(z)\cdot \gamma_{\rho k}(z),\,\,\,z\in U_i\cap U_k  \label{fs5}\\
                       \left[ V_{0i}^\alpha, \gamma_{\rho i}^\lambda (z_i) \right]- \sum_{\mu=1}^r \gamma_{\rho  i}^\mu (z_i)  S_{i \mu}^{\alpha \lambda} (0,z_i) =0                ,\,\,\, z_i\in U_i \label{fs6}
\end{align}
Let $\epsilon$ be a small positive number. In order to prove Theorem \ref{nd6}, it suffices to construct vector-valued holomorphic functions
\begin{align}
\varphi_i(z_i,t)=\left(\varphi_i^1(z_i,t),..., \varphi_i^r(z_i,t) \right)
\end{align}
in $z_i$ and $t$ with $|z_1|<1, |t|<\epsilon$ with $\left|\varphi_i(z_i,t)\right|<1$ satisfying the boundary condition
\begin{align*}
\varphi_i(z_i, t)=0,\,\,\,\,\,\,\,\,\,\frac{\partial \varphi_i(z_i,t)}{\partial t_\rho}|_{t=0}=\gamma_{\rho i}(z)
\end{align*}
such that
\begin{align}
\varphi_i \left(g_{ik}(\varphi_k(z_k,t),z_k),t\right)=f_{ik}\left(\varphi(z_k,t),z_k\right),&\,\,\,\,\,\left(\varphi_k(z_k,t),z_k\right)\in W_k\cap W_i, \label{fs1}\\
\left[T_i^\alpha(w_i,z_i),  w_i^\alpha- \varphi_i^\alpha (z_i,t)   \right]|_{w_i=\varphi_i(z_i,t)}&=0,\,\,\,\,\, \lambda=1,...,r \label{fs2}
\end{align}

Recall Notation \ref{a12}. Then the equalities (\ref{fs1}) and (\ref{fs2}) are equivalent to the system of congruences
\begin{align}
\varphi_i^m \left(g_{ik}\left(\varphi_k^m(z_k,t),z_k\right),t \right)&\equiv_m f_{ik}\left(\varphi^m(z_k,t),z_k\right),\,\,\,\,\,m=1,2,3,\cdots \label{fs3} \\
\left[T_i^\alpha(w_i,z_i),  w_i^\lambda- \varphi_i^{\lambda m}(z_i,t)    \right]&|_{w_i=\varphi_i^m(z_i,t)}\equiv_m 0,\,\,\,\,\,m=1,2,3,\cdots,\lambda=1,...,r,\,\,\,\,\,\alpha=1,...,p\label{fs4}
\end{align}

We will construct the formal power series $\varphi_i^m(z_i,t)$ satisfying $(\ref{fs3})_m$ and $(\ref{fs4})_m$ by induction on $m$.

We define $\varphi_{i|1}^\lambda(z_i,t)=\sum_{\rho=1}^l t_\rho \gamma_{\rho i}^\lambda(z_i), \lambda=1,...,r$. Then from $(\ref{fs5})_1$, $\varphi_{i|1}(z_i,t)$ satisfies $(\ref{fs3})_1$. On the other hand, $(\ref{fs6})$ implies that
\begin{align*}
\left[ T_i^\alpha(w_i, z_i), \varphi_{i|1}^\lambda(z_i,t)    \right] = \sum_{\mu=1}^r \varphi_{i|1}^\mu (z_i, t) S_{i \mu}^{\alpha \lambda}(w_i,z_i) + \sum_{\beta=1}^r w_i^\beta P_{i\alpha\gamma}^\beta(w_i, z_i, t)
\end{align*}
for some $P_{i\alpha\lambda}^\beta(w_i,z_i,t)$ which are homogeneous polynomials in $t_1,..., t_l$ of degree $1$ with coefficients in $\Gamma\left(W_i, \mathcal{O}_W\right)$. Then from $(\ref{nd7})$, we have
\begin{align*}
\left[T_i^\alpha(w_i,z_i), w_i^\lambda - \varphi_{i|1}^\lambda(z_i,t)   \right] = \sum_{\eta=1}^r  \left( w_i^\eta - \varphi_{i|1}^\eta(z_i,t) \right)S_{i\eta}^{\alpha \lambda}(w_i, z_i) + \sum_{\beta=1}^r w_i^\beta P_{i\alpha\lambda}^\beta(w_i,z_i, t),
\end{align*}
so that we obtain $\left[ T_i^\alpha(w_i,z_i), w_i^\lambda - \varphi_{i|1}^\lambda(z_i,t) \right]|_{w_i=\varphi_{i|1}(z_i,t)}\equiv_1 0$ and so $\varphi_{i|1}$ satisfies $(\ref{fs4})_1$.

Now assume that we have already constructed $\varphi_i^m(z_i,t)=\left(\varphi_i^{1m}(z_i,t),..., \varphi_i^{\lambda m}(z_i,t),..., \varphi_i^{rm}(z_i,t) \right)$ satisfying $(\ref{fs3})_m$ and $(\ref{fs4})_m$ such that $\left[T_i^{\alpha}(w_i,z_i), w_i^\lambda - \varphi_i^{\lambda m}(z_i,t)     \right]$ is of the form
\begin{align}
\left[T_i^{\alpha}(w_i,z_i), w_i^\lambda - \varphi_i^{\lambda m}(z_i,t)     \right]= \sum_{\eta=1}^r \left(w_i^\eta- \varphi_i^{\eta m}(z_i,t) \right) S_{i\eta}^{\alpha \lambda}(w_i,z_i) + Q_i^{\alpha \lambda m}(z_i,t) + \sum_{\beta=1}^r w_i^\beta P_{i\alpha \lambda}^\beta(w_i,z_i, t) \label{fs7}
\end{align}
such that the degree of $P_{i\alpha \lambda}^\beta(w_i,z_i,t)$ is at least $1$ in $t_1,..., t_l$. We note that we can rewrite  the right hand side of $(\ref{fs7})$ in the following way:
\begin{align}\label{ndd10}
 \sum_{\eta=1}^r \left(w_i^\eta- \varphi_i^{\eta m}(z_i,t) \right) S_{i\eta}^{\alpha \lambda}(w_i,z_i) + Q_i^{\alpha \lambda m}(z_i,t) + \sum_{\beta=1}^r \varphi_i^{\beta m}(z_i,t)P_{i\alpha \lambda}^\beta\left(\varphi_i^m(z_i,t), z_i,t\right) + \sum_{\beta=1}^r \left(w_i^\beta- \varphi_i^{\beta m}(z_i,t)\right)L_{i\alpha \lambda}^\beta(w_i,z_i,t)
\end{align}
such that the degree of $L_{i\alpha\lambda}^\beta(w_i,z_i,t)$ in $t_1,..., t_l$ is at least $1$, so that $(\ref{fs7})$ becomes the following form:
\begin{align}\label{nd9}
\left[T_i^{\alpha}(w_i,z_i), w_i^\lambda - \varphi_i^{\lambda m}(z_i,t)     \right]= \sum_{\eta=1}^r \left(w_i^\eta- \varphi_i^{\eta m}(z_i,t) \right) S_{i\eta}^{\alpha \lambda}(w_i,z_i) + K_i^{\alpha \lambda m}(z_i,t)  + \sum_{\beta=1}^r \left(w_i^\beta- \varphi_i^{\beta m}(z_i,t) \right)L_{i\alpha \lambda}^\beta(w_i,z_i,t)
\end{align}
where $K_i^{\alpha \lambda m}(z_i,t):=Q_i^{\alpha \lambda m}(z_i,t)+  \sum_{\beta=1}^r \varphi_i^{\beta m}(z_i,t)P_{i\alpha \lambda}^\beta \left(\varphi_i^m(z_i,t), z_i,t \right)$.

We set
\begin{align}
\psi_{ik}(z_k,t):&=\left[ \varphi_i^m\left(g_{ik}\left(\varphi_k^m(z_k,t),z_k\right),t\right)-f_{ik}\left(\varphi_k^m(z_k,t) , z_k\right)  \right]_{m+1} \label{nss2}\\
G_i^{\alpha \lambda}(z_i,t): &= \left[ \left[ T_i^\alpha(w_i,z_i), w_i^\lambda - \varphi_i^{\lambda m}(z_i,t)  \right]|_{w_i= \varphi_i^m(z_i,t)}  \right]_{m+1} ,\,\,\,\,\,\,\alpha=1,..., p,\,\,\,\,\, \lambda=1,...,r \label{nss3}
\end{align}
and we define $G_i\in \Gamma\left( U_i, \mathscr{H}om_{\mathcal{O}_V}\left( \Theta_{\mathcal{F}_{V_0}}, \mathcal{N}_{V/W} \right)\right)$ by
\begin{align*}
G_i: \Gamma\left(U_i, \Theta_{\mathcal{F}_{V_0}} \right) &\to \Gamma\left( U_i, \mathcal{N}_{V/W} \right) \cong \bigoplus^r  \Gamma\left(U_i, \mathcal{O}_V\right) \\
                                         V_{0i}^\alpha  & \mapsto \left( G_i^{\alpha 1}(z_i,t),..., G_i^{\alpha r}(z_i,t) \right)
\end{align*}
We claim that $\left\{\left(\psi_{ik}^1(z_k,t),..., \psi_{ik}^r(z_k,t) \right) \right\}\bigoplus \left\{ G_i \right\} $ defines a $1$-cocycle in the following \v Cech resolution of $\mathcal{N}_{V/W}^\bullet$:

\begin{center}
$\begin{CD}
\cdots \\
@A \nabla_\mathcal{N}^2 AA \\
C^0\left( \mathcal{U} \cap V, \mathscr{H}om_{\mathcal{O}_V}\left( \bigwedge^2 \Theta_{\mathcal{F}_{V_0}} , \mathcal{N}_{V/W}  \right) \right) @> \delta >> \cdots \\
@A\nabla_\mathcal{N}^1AA @A\nabla_\mathcal{N}^1 AA \\
C^0\left( \mathcal{U}\cap V, \mathscr{H}om_{\mathcal{O}_V}\left( \Theta_{\mathcal{F}_{V_0}}, \mathcal{N}_{V/W} \right) \right) @>-\delta>> C^1\left( \mathcal{U} \cap V , \mathscr{H}om_{\mathcal{O}_V}\left( \Theta_{\mathcal{F}_{V_0}}, \mathcal{N}_{V/W} \right) \right) @>\delta >> \cdots \\
@A\nabla_\mathcal{N}^0AA @A \nabla_\mathcal{N}^0 AA @A \nabla_\mathcal{N}^0 AA \\
C^0\left( \mathcal{U}\cap V, \mathcal{N}_{V/W} \right) @>\delta>> C^1\left(  \mathcal{U}\cap V , \mathcal{N}_{V/W} \right) @>-\delta >> C^2\left( \mathcal{U}\cap V , \mathcal{N}_{V/W}  \right) @>\delta >> \cdots
\end{CD}$
\end{center}

By defining $\psi_{ik}(z,t)=\psi_{ik}(z_k,t)$ for $(0,z_k)\in U_k\cap U_i$, we have the equality (see \cite{Kod62} p.152-153)
\begin{align}\label{nd11}
\psi_{ik}(z,t)=\psi_{ij}(z,t) + F_{ij}\cdot \psi_{jk}(z,t),\,\,\,\,\,\text{for}\,\,\, z\in U_i\cap U_j \cap U_k.
\end{align}
This implies that $-\delta\left(\{\psi_{ik}(z,t)\} \right)=0$. Next we show that $\nabla_{\mathcal{N}}\left( G_i\right)=0$, i.e.
\begin{align*}
\left\{ V_{0i}^\alpha,  \sum_{\lambda=1}^r  G_i^{\beta \lambda}e_i^\lambda \right\}_\mathcal{N}- \left\{ V_{0i}^\beta, \sum_{\lambda=1}^r G_i^{\alpha \lambda}e_i^\lambda   \right\}_\mathcal{N} - G_i\left(\sum_{\gamma=1}^p g_{i\alpha\beta}^\gamma V_{0i}^\gamma \right) = 0
\end{align*}
In fact, we note that
{\small{\begin{align} \label{nd8}
\left[ T_i^\alpha(w_i,z_i), \left[  T_i^\beta (w_i,z_i), w_i^\lambda - \varphi_i^{\lambda m}(z_i,t)  \right] \right] -\left[ T_i^\beta(w_i,z_i), \left[ T_i^\alpha(w_i,z_i), w_i^{\lambda}- \varphi_i^{\lambda m}(z_i,t)\right] \right] - \sum_{\gamma=1}^p g_{i\alpha\beta}^\gamma \left[T_i^\gamma(w_i,z_i), w_i^\lambda - \varphi_i^{\lambda m}(z_i,t) \right] =0
\end{align}}}
Let us consider the first terms of $(\ref{nd8})$. We have from $(\ref{nd9})$
{\small{\begin{align*}
&\left[ T_i^\alpha(w_i,z_i), \left[  T_i^\beta (w_i,z_i), w_i^\lambda - \varphi_i^{\lambda m}(z_i,t)  \right] \right] \\
&=\sum_{\eta=1}^r \left[ T_i^\alpha(w_i,z_i), w_i^\eta- \varphi_i^{\eta m}(z_i,t)\right] S_{i\eta}^{\beta \lambda}(w_i,z_i) + \sum_{\eta=1}^r \left( w_i^\eta- \varphi_i^{\eta m}(z_i,t) \right)\left[T_i^{\beta}(w_i,z_i), S_{i\eta}^{\alpha \lambda}(w_i,z_i) \right] \\
& + \left[ T_i^\alpha(w_i,z_i), K_i^{\beta \lambda m}(z_i,t)\right] + \sum_{\eta=1}^r\left[T_i^\alpha(w_i,z_i), w_i^\eta- \varphi_i^{\eta m}(z_i,t)  \right]  L_{i\alpha \lambda}^\eta(w_i,z_i,t) + \sum_{\eta=1}^r \left( w_i^\eta- \varphi_i^{\eta m}(z_i,t) \right)\left[ T_i^\alpha(w_i,z_i), L_{i\alpha\lambda}^\eta(w_i,z_i,t) \right]
\end{align*}}}
By restricting to $w_i=\varphi_i^m(z_i,t)$, we obtain
\begin{align*}
&\left[ T_i^\alpha(w_i,z_i), \left[  T_i^\beta (w_i,z_i), w_i^\lambda - \varphi_i^{\lambda m}(z_i,t)  \right] \right] |_{w_i=\varphi_i^m(z_i, t)}\equiv_{m+1} \sum_{\eta=1}^r G_i^{\alpha \eta} (z_i,t) S_{i\eta}^{\beta \lambda} (0,z_i) + \left[ V_{0i}^\alpha, G_i^{\beta \lambda} \right]
\end{align*}
Similarly we have
\begin{align*}
&\left[ T_i^\beta(w_i,z_i), \left[  T_i^\alpha (w_i,z_i), w_i^\lambda - \varphi_i^{\lambda m}(z_i,t)  \right] \right] |_{w_i=\varphi_i^m(z_i, t)}\equiv_{m+1} \sum_{\eta=1}^r G_i^{\beta \eta} (z_i,t) S_{i\eta}^{\alpha \lambda} (0,z_i) + \left[ V_{0i}^\beta, G_i^{\alpha \lambda} \right]
\end{align*}
Hence by restricting $(\ref{nd8})$ to $w_i=\varphi_i^m(z_i,t)$, we obtain
\begin{align}\label{nd12}
 \sum_{\eta=1}^r G_i^{\alpha \eta} (z_i,t) S_{i\eta}^{\beta \lambda} (0,z_i) + \left[ V_{0i}^\alpha, G_i^{\beta \lambda} \right] - \sum_{\eta=1}^r G_i^{\beta \eta} (z_i,t) S_{i\eta}^{\alpha \lambda} (0,z_i) - \left[ V_{0i}^\beta, G_i^{\alpha \lambda} \right] -\sum_{\gamma=1}^p g_{i\alpha\beta}^\gamma(0,z_i) G_i^{\gamma \lambda} = 0
\end{align}

We show that $-\delta \left( \left\{G_i\right\}\right)+ \nabla_\mathcal{N}\left(\left\{\psi_{ik}\right\} \right)=0$. In other words,
{\small{\begin{align*}
&-G_k\left(V_{0i}^\alpha\right)+G_i\left(V_{0i}^\alpha\right)+ \left\{ V_{0i}^\alpha, \sum_{\beta=1}^r \psi_{ik}^\beta(z_k, t) e_i^\beta   \right\}_\mathcal{N} = 0 \\
&\iff - \sum_{\beta=1}^p\sum_{\gamma=1}^r r_{ik}^{\alpha\beta}(0,z_k) G_k^{\beta \gamma}(z_k,t) e_k^\gamma + \sum_{\lambda=1}^r G_i^{\alpha \lambda}(z_i,t) e_i^\lambda + \sum_{\lambda=1}^r \left(\left[ V_{0i}^\alpha, \psi_{ik}^\lambda(z_k,t) \right] - \sum_{\eta=1}^r \psi_{ik}^\eta(z_k,t) S_{i\eta}^{\alpha \lambda}(0,z_i) \right)e_i^\lambda = 0\\
&\iff - \sum_{\beta=1}^p\sum_{\gamma,\lambda=1}^r r_{ik}^{\alpha\beta}(0,z_k) G_k^{\beta \gamma}(z_k,t) F_{ik\gamma}^\lambda(0,z_k)e_i^\lambda+ \sum_{\lambda=1}^r G_i^{\alpha \lambda}(z_i,t) e_i^\lambda + \sum_{\lambda=1}^r \left(\left[ V_{0i}^\alpha, \psi_{ik}^\lambda(z_k,t) \right] - \sum_{\eta=1}^r \psi_{ik}^\eta(z_k,t) S_{i\eta}^{\alpha \lambda}(0,z_i) \right)e_i^\lambda = 0\
\end{align*}}}

Since $f_{ik}^\lambda(w_k,z_k)-\varphi_i^{\lambda m}\left(g_{ik}(w_k, z_k), t\right)- \left[ f_{ik}^\lambda\left(\varphi_k^m(z_k,t), z_k\right)- \varphi_i^{\lambda m}\left(g_{ik}\left(\varphi_k^m(z_k,t),z_k\right),t\right) \right]= \sum_{\gamma=1}^r \left(w_k^\gamma- \varphi_k^{\gamma m}(z_k,t) \right)\cdot B_{k\lambda}^\gamma(w_k,z_k,t)$ for some $B_{k\lambda}^\beta(w_k,z_k,t)$, by setting $t=0$, we get $f_{ik}^{\lambda}(w_k, z_k)-f_{ik}^\lambda(0,z_k)=\sum_{\beta=1}^r w_k^\beta \cdot B_{k\lambda}^\beta(w_k,z_k, 0)$. Then by taking the derivative with respect to $w_k^\gamma$ and setting $w_k=0$, we obtain 
\begin{align}
F_{ik\gamma}^\lambda(0,z_k)=\frac{\partial f_{ik}^\lambda(w_k,z_k)}{\partial w_k^\gamma}|_{w_k=0}= B_{k\lambda}^\gamma(0,z_k, 0)
\end{align}
Then we have
\begin{align}\label{nd16}
&\left[ T_i^\alpha(w_i,z_i), f_{ik}^\lambda(w_k, z_k)- \varphi_i^{\lambda m}\left(g_{ik}(w_k, z_k),t \right) \right]|_{w_k=\varphi_k^m(z_k,t)} + \left[ T_i^\alpha(w_i,z_i), \psi_{ik}^{\lambda}(z_k,t)      \right]|_{w_k=0}\\
&\equiv_{m+1} \left[ T_i^\alpha(w_i,z_i), f_{ik}^\lambda(w_k, z_k)- \varphi_i^{\lambda m}\left(g_{ik}(w_k, z_k), t \right)   \right] |_{w_k=\varphi_k^m(z_k,t)} + \left[ T_i^\alpha(w_i, z_i), \psi_{ik}^{\alpha}(z_k, t) \right]|_{w_k=\varphi_k^m(z_k,t)} \notag \\
&\equiv_{m+1} \left[ T_i^\alpha(w_i,z_i), f_{ik}^\lambda(w_k, z_k)- \varphi_i^{\lambda m}\left(g_{ik}(w_k, z_k), t \right)  + \psi_{ik}^{\alpha}(z_k, t) \right]|_{w_k=\varphi_k^m(z_k,t)} \notag\\
&\equiv_{m+1} \sum_{\beta=1}^p r_{ik}^{\alpha\beta}(w_k, z_k)\left[ T_k^\beta(w_k, z_k), \sum_{\gamma=1}^r \left( w_k^\gamma - \varphi_k^{\gamma m}(z_k,t) \right) B_{k\lambda}^\gamma(w_k,z_k,t)    \right] |_{w_k=\varphi_k^m(z_k,t)} \notag\\
&\equiv_{m+1} \sum_{\beta=1}^p\sum_{\gamma=1}^r  r_{ik}^{\alpha\beta}(w_k,z_k) \left[ T_k^\beta(w_k,z_k ) , w_k^\gamma- \varphi_k^{\gamma m}(z_k,t)  \right]|_{w_k=\varphi_k^m(z_k,t)} \cdot B_{k\lambda}^\gamma \left(\varphi_k^m(z_k,t), z_k, t \right) \notag \\
&\equiv_{m+1} \sum_{\beta=1}^p\sum_{\gamma=1}^r r_{ik}^{\alpha\beta}(w_k,z_k) G_k^{\beta\gamma}(z_k,t)\cdot F_{ik\gamma}^\lambda(0,z_k) \notag
\end{align}

On the other hand, from $(\ref{nd9})$, we have
\begin{align*}
&\left[ T_i^\alpha(w_i,z_i), f_{ik}^\lambda(w_k, z_k)- \varphi_i^{\lambda m}\left(g_{ik}(w_k, z_k),t \right) \right]\\
&=\sum_{\eta=1}^r \left( f_{ik}^\eta(w_k, z_k) - \varphi_i^{\eta m}\left(g_{ik}(w_k,z_k), t \right) \right) S_{i\eta}^{\alpha \lambda}(w_i,z_i) + K_i^{\alpha \lambda m}(z_i,t)  + \sum_{\beta=1}^r \left( f_{ik}^\beta (w_k, z_k)  - \varphi_i^{\beta m}\left(g_{ik}(w_k, z_k),  t \right) \right)L_{i\alpha\lambda}^\beta(w_i,z_i,t)
\end{align*}
By restricting to $w_k=\varphi_k^m(z_k,t)$, we get
\begin{align}\label{nd15}
\left[ T_i^\alpha(w_i,z_i), f_{ik}^\lambda(w_k, z_k)- \varphi_i^{\lambda m}\left(g_{ik}(w_k, z_k),t \right) \right] |_{w_k=\varphi_k^m(z_k,t)} \equiv_{m+1}- \sum_{\eta=1}^r \psi_{ik}^\eta(z_k,t) S_{i\eta}^{\alpha \lambda}(0,z_i) + G_i^{\alpha \lambda}(z_i,t)
\end{align}

Then from $(\ref{nd16})$ and $(\ref{nd15})$ we obtain
\begin{align}\label{nd10}
- \sum_{\eta=1}^r \psi_{ik}^\eta(z_k,t) S_{i\eta}^{\alpha \lambda}(0,z_i) + G_i^{\alpha \lambda}(z_i,t) + \left[ V_{0i}^\alpha, \psi_{ik}^\lambda (z_k,t) \right]|_{w_k=0} =  \sum_{\beta=1}^p\sum_{\gamma=1}^r r_{ik}^{\alpha\beta}(w_k,z_k) G_k^{\beta\gamma}(z_k,t)\cdot F_{ik\gamma}^\lambda(0,z_k)
\end{align}
Hence from $(\ref{nd11}),(\ref{nd12})$ and $(\ref{nd10})$, $\left\{\left(\psi_{ik}^1(z_k,t),..., \psi_{ik}^r(z_k,t) \right) \right\}\bigoplus \left\{  G_i \right\} $ defines a $1$-cocycle in the above  complex, so that we get the claim. We call $\psi_{m+1}(t):=\left\{ \left(\psi_{ik}^1(z_k,t),..., \psi_{ik}^r (z_k,t) \right) \right\}$ and $G_{m+1}(t):=\left\{G_i \right\}$ the $m$-th obstruction. We see that the coefficient of $\left( \psi_{m+1}(t), G_{m+1}(t) \right)$ in $t_1,...t_l$ lies in $\mathbb{H}^1\left( V, \mathcal{N}_{V/W}^\bullet \right)$.

On the other hand, by hypothesis, the cohomology group $\mathbb{H}^1\left( V, \mathcal{N}_{V/W}^\bullet \right)$ vanishes. Therefore there exists $\varphi_{i|m+1}(z_i,t )$ such that $\psi_{ik}(z,t)=F_{ik}(z)\varphi_{k|m+1}(z,t)- \varphi_{i | m+1}(z,t)$, and $\nabla_\mathcal{N}(\varphi_{i|m+1} )=  G_i$, in other words,
\begin{align}\label{nd14}
 G_i^{\alpha \lambda}(z_i,t)= \left[V_{0i}^\alpha,  \varphi_{i|m+1}^\lambda   \right] - \sum_{\eta=1}^r \varphi_{i|m+1}^\eta (z_i,t ) S_{i\eta}^{\alpha \lambda}(0,z_i)
\end{align}
Then we can show $(\ref{fs3})_{m+1}$ (for the detail, see \cite{Kod62} p.154). On the other hand, from $(\ref{nd14})$ we can write
\begin{align*}
G_i^{\alpha \lambda}(z_i,t)= \left[ T_i^\alpha(w_i,z_i), \varphi_{i|m+1}^\lambda  \right] - \sum_{\eta=1}^r \varphi_{i|m+1}^\eta(z_i,t) S_{i\eta}^{\alpha\lambda}(w_i,z_i) + \sum_{\beta=1}^r w_i^\beta R_{i\alpha \lambda}^\beta (w_i,z_i,t)
\end{align*}
where the degree of $R_{i\alpha\lambda}^\beta (w_i,z_i,t)$ is $m+1$ in $t_1,..., t_l$.  Then from $(\ref{fs7})$
\begin{align*}
&\left[ T_i^\alpha(w_i,z_i), w_i^\lambda - \varphi_i^{\lambda m}(z_i,t)- \varphi_{i|m+1}^\lambda(z_i , t) \right]\\
&= \sum_{\eta=1}^r \left(w_i^\eta- \varphi_i^{\eta m}(z_i,t) - \varphi_{i|m+1}^\eta (z_i, t) \right) S_{i\eta}^{\alpha \lambda}(w_i,z_i) + Q_i^{\alpha \lambda m}(z_i,t)- G_i^{\alpha \lambda}(z_i,t) + \sum_{\beta=1}^r w_i^\beta \left( P_{i\alpha \lambda}^\beta(w_i,z_i, t) + R_{i\alpha \lambda}^\beta(w_i,z_i, t) \right)
\end{align*}
By setting $\varphi_i^{\eta(m+1)}(z_i,t):=\varphi_i^{\eta m}(z_i,t)+ \varphi_{i|m+1}^\eta(z_i,t)$, we see that
\begin{align*}
&\left[ T_i^\alpha(w_i, z_i), w_i^\lambda - \varphi_i^{\lambda(m+1)}(z_i,t)  \right] |_{w_i=\varphi^{m+1}(z_i,t)}\\
&\equiv_{m+1}  Q_i^{\alpha \lambda m}(z_i,t)- G_i^{\alpha \lambda}(z_i,t) + \sum_{\beta=1}^r \left(\varphi_i^{\beta m}(z_i,t)  + \varphi_{i|m+1}^{\beta}(z_i,t) \right) P_{i\alpha \lambda}^\beta\left( \varphi_i^{m}(z_i,t)+ \varphi_{i|m+1} (z_i,t) ,z_i, t\right) \\
&\equiv_{m+1} Q_i^{\alpha \lambda m}(z_i,t)- G_i^{\alpha \lambda}(z_i,t) + \sum_{\beta=1}^r \varphi_i^{\beta m}(z_i,t)   P_{i\alpha \lambda}^\beta\left( \varphi_i^{m}(z_i,t ) ,z_i, t\right) \equiv_{m+1} K_i^{\alpha \lambda m}(z_i,t) - G_i^{\alpha \lambda}(z_i,t) \equiv_{m+1} 0
\end{align*}
which shows $(\ref{fs4})_{m+1}$. This completes the inductive construction of the polynomials $\varphi_i^m(z_i,t),i\in I$.

\subsection{Proof of convergence} \label{nss1} \

We will show that we can choose $\varphi_{i|m}(z_i,t)$ in each inductive step so that the formal power series $\varphi_i(z_i,t),i\in I$ constructed in the previous subsection, converges absolutely for $|t|<\epsilon$ for a sufficiently small number $\epsilon >0$.

\begin{notation}
Recall \textnormal{Notation \ref{iaa8}}. We write
\begin{align}
A(t)= \frac{a}{16b}\sum_{n=1}^\infty \frac{b^n\left( t_1+ \cdots + t_l \right)^n}{n^2}
\end{align}
where $a$ and $b$ are positive constants, instead of $A(t)$ in \textnormal{Notation \ref{iaa8}} to keep the notional consistency with \cite{Kod62}. We also note that
\begin{align}
A(t)^v \ll \left( \frac{a}{b} \right)^{v-1} A(t) \,\,\,\,\,\textnormal{for}\,\,\,v=2,3,\cdots
\end{align}
\end{notation}
We may assume that $\left| F_{ik\mu}^\lambda( 0,z)\right|< c_0$ with $c_0>1$. Then $\varphi_{i|1}\ll A(t)$ if $b$ is sufficiently large.

We assume that
\begin{align}\label{nss5}
\varphi_i^m(z_i,t) \ll A(t)
\end{align}
 for an integer $m\geq 1$, we shall estimate the coefficients of the homogeneous polynomials $\psi_{ik}(z,t)$ and $G_i^{\alpha\lambda}(z,t)$ from $(\ref{nss2})$ and $(\ref{nss3})$.

Denote by $U_i^\delta$ the subdomain of $U_i$ consisting of all points $z= (0 , z_i), |z_i | < 1- \delta$. We fix a positive number $\delta$ such that $\left\{ U_i^\delta | i \in I \right\}$ forms a covering of $V$.  

First we estimate the coefficients of the homogeneous polynomials $\psi_{ik}(z,t)$. We briefly summarize Kodaira's result (see \cite{Kod62} p.155-157) in the following: we expand $f_{ik}(w_k)= f_{ik}(w_k, z_k)$ and $g_{ik}(w_k)= g_{ik}(w_k, z_k)$ into power series in $w_k^1,,..,w_k^r$ whose coefficients are vector-valued holomorphic functions of $z=(0,z_k)$ defined on $U_k\cap U_i$. We may assume that $f_{ik}(w_k)\ll \sum_{n=1}^\infty c_1^n\left( w_k^1+ \cdots + w_k^r \right)^n$ and $g_{ik}\ll \sum_{n=1}^\infty c_1^n\left( w_k^1 + \cdots + w_k^r \right)^n$. Then we can estimate
\begin{align}\label{nss11}
\psi_{ik}(z,t) \ll c_3 A(t),\,\,\,\,z_k\in U_k\cap U_i
\end{align}
where
\begin{align}\label{nss32}
c_3= 2 rc_0 \frac{4c_1 ra}{b}\left( \frac{2^d}{\delta} + r c_1 \right)\,\,\,\,\,\textnormal{with}\,\,\,\,\,b > \max \left\{ 2c_1r a, \frac{4c_1 ra }{\delta} \right\}
\end{align}

Next we estimate the coefficients of the homogeneous polynomials $G_i^{\alpha\lambda}(z_i,t),\alpha=1,...,p, \lambda=1,...r$ from $(\ref{nss3})$. We may assume that for $\eta, \lambda=1,...,r, \alpha=1,...,p, \xi=1,...,d$
\begin{align*}
S_{i\eta}^{\alpha \lambda}(w_i,z_i) &\ll \sum_{n=0}^\infty e_1^n \left( w_i^1 + \cdots + w_i^r \right)^n\\
V_i^{\alpha \xi}(w_i,z_i) &\ll \sum_{n=0}^\infty e_1^n \left( w_i^1 + \cdots + w_i^r \right)^n
\end{align*}

First we estimate the first term of $(\ref{nss3})$
\begin{align*}
\left[\left[ T_{i}^\alpha, w_i^\lambda \right]|_{w_i=\varphi_i^m(z_i,t)} \right]_{m+1}&= \left[\sum_{\eta=1}^r w_i^\eta S_{i\eta}^{\alpha \lambda}(w_i,z_i)|_{w_i= \varphi_i^m(z_i,t)} \right]_{m+1}= \left[\sum_{\eta=1}^r \phi_i^{\eta m}(z_i,t) S_{i\eta}^{\alpha \lambda}\left(\varphi_i^m(z_i,t), z_i \right) \right]_{m+1}\\
&\ll r A(t) \sum_{n=1}^\infty e_1^n r^n A(t)^n = r\sum_{n=1}^\infty e_1^n r^n \left(\frac{a}{b} \right)^{n} A(t) = \frac{r^2 e_1 a}{b} A(t)\sum_{n=0}^\infty \left(\frac{e_1ra}{b} \right)^n
\end{align*}
Assuming that
\begin{align}
b > 2e_1 r a
\end{align}
Then we have
\begin{align} \label{nss6}
\left[\left[ T_{i}^\alpha, w_i^\lambda \right]|_{w_i=\varphi_i^m(z_i,t)} \right]_{m+1} \ll \frac{2 r^2 e_1 a}{b} A(t)
\end{align}

Second we estimate the second term of $(\ref{nss3})$. We note that by Cauchy's integral formula and $(\ref{nss5})$ and for $\lambda=1,...,r, \gamma=1,...,d$, 
\begin{align}\label{na3}
\frac{\partial \varphi_i^{\lambda m}(z_i,t)}{\partial z_i^\gamma}=\frac{1}{2\pi i}\int_{\left| \xi - z_i^\gamma\right|=\delta} \frac{\varphi_i^{ \lambda m}\left( z_i^1,..., \overbrace{\xi}^{\gamma- \textnormal{th}}, ..., z_i^d, t \right)}{\left( \xi - z_i^\gamma \right)^2} d\xi \ll \frac{A(t)}{\delta}\,\,\,\,\,\textnormal{for}\,\,\, \left| z_i \right| < 1- \delta.
\end{align}
Then we have
\begin{align*}
&\left[\left[ T_i^\alpha(w_i,z_i), \varphi_i^{\lambda m}(z_i,t)\right] |_{w_i=\varphi_i^m(z_i,t)}\right]_{m+1} = \left[ \left( \sum_{\gamma=1}^d V_i^{\alpha \gamma}(w_i, z_i)\frac{\partial \varphi_i^{\lambda m}(z_i,t)}{\partial z_i^\gamma}\right) |_{w_i=\varphi_i^m(z_i,t)} \right]_{m+1}\\
&=\left[ \sum_{\gamma=1}^d V_i^{\alpha \gamma}\left( \varphi_i^m(z_i,t), z_i \right) \frac{\partial \varphi_i^{\lambda m}(z_i,t)}{\partial z_i^\gamma}\right]_{m+1} \ll r \frac{A(t)}{\delta} \sum_{n=1}^\infty e_1^n r^n A(t)^n \ll \frac{r}{\delta}\sum_{n=1}^\infty e_1^n r^n \left(  \frac{a}{b} \right)^n A(t)
\end{align*}
Then we see that
\begin{align} \label{nss7}
\left[\left[ T_i^\alpha(w_i,z_i), \varphi_i^{\lambda m}(z_i,t)\right] |_{w_i=\varphi_i^m(z_i,t)}\right]_{m+1} \ll \frac{2 r^2 e_1 a}{\delta b } A(t)
\end{align}
Hence from $(\ref{nss6})$ and $(\ref{nss7})$, we obtain
\begin{align}\label{nss20}
G_i^{\alpha \lambda}(z_i,t) \ll e_2 A(t), \,\,\,\,\, z_i\in U_i^\delta
\end{align}
where
\begin{align}\label{nss30}
e_2= \frac{2 r^2e_1a }{b}+ \frac{2r^2 e_1 a}{\delta b}
\end{align}

\begin{lemma} \label{nss8}
We can choose the homogeneous polynomials $\varphi_{i|m+1}(z_i,t),i\in I$ satisfying
\begin{align*}
\psi_{ik}(z,t)&= F_{ik}(z)\varphi_{k|m+1}(z,t) - \varphi_{i|m+1}(z,t)\\
G_i^{\alpha \lambda}(z_i,t)&= \left[ V_{0i}^\alpha, \varphi_{i|m+1}^\lambda \right] - \sum_{\eta=1}^r \varphi_{i|m+1}^\eta(z_i,t) S_{i\eta}^{\alpha \lambda}(0,z_i)
\end{align*}
in such a way that $\varphi_{i|m+1}(z,t) \ll c_4(e_2 + c_3) A(t) $, where $c_4$ is independent of $m$.
\end{lemma}

\begin{proof}
For any $0$-cochain $\varphi=\left\{ \varphi_i(z) \right\}$, $1$-cochain $\left( \psi, G \right)=\left( \left\{ \psi_{ik}(z)\right\}, \left\{ V_{0i}^\alpha \mapsto \left( G_i^{\alpha 1}(z_i),..., G_i^{\alpha r}(z_i) \right) \right\} \right),\alpha=1,...,p$, we dfine the norms of $\varphi$ and $\left(\psi, G \right)$ by
\begin{align*}
\left| \left| \varphi \right| \right| &:= \max_i \sup_{z\in U_i} \left| \varphi_i(z_i)\right|\\
\left|\left| \left( \psi,  G \right) \right| \right| &: = \max_{i,k} \sup_{z\in U_i\cap U_k} \left| \psi_{ik}(z) \right| + \max_{i,\alpha,\lambda} \sup_{z\in U_i^\delta} \left| G_i^{\alpha \lambda}(z_i) \right|
\end{align*}
The coboundary $\varphi$ is defined by
\begin{align*}
\delta\left( \varphi \right)=\left( \left\{ F_{ik}(z)\varphi_k(z,t) - \varphi_i(z) \right\}, \left\{ V_{0i}^\alpha \mapsto \sum_{\lambda=1}^r \left(\left[ V_{0i}^\alpha, \varphi_i^\lambda (z_i) \right] - \sum_{\eta=1}^r \varphi_i^\eta (z_i) S_{i\eta}^{\alpha \lambda} ( 0 , z_i)  \right)e_i^\lambda \right\} \right)
\end{align*}
For any coboundary $\left( \psi, G \right)$, we define
\begin{align*}
\iota\left( \psi, G \right) = \inf_{\delta\left( \varphi \right)= \left( \psi, G \right)} \left| \left| \varphi \right| \right|
\end{align*}
To prove Lemma \ref{nss8}, it suffices to show the existence of a constant $c$ such that $\iota\left( \psi, G \right) \leq c \left| \left| \left(\psi, G \right) \right| \right|$. Assume that such a constant $c$ does not exist. Then we can find a sequence $\left( \psi', G' \right),\left(\psi'', G'' \right), \cdots  , \left(\psi^{(\mu)}, G^{(\mu)} \right), \cdots$ such that 
\begin{align*}
\iota\left( \psi^{(\mu)}, G^{(\mu)} \right)=1,\,\,\,\,\,\,\,\,\, \left|\left| \left(\psi^{(\mu)}, G^{(\mu)} \right) \right|\right|< \frac{1}{\mu}
\end{align*}
Then there exists $\varphi^{(\mu)}$ with $\delta \varphi^{(\mu)}=\left( \psi^{(\mu)}, G^{(\mu)} \right)$ satisfying $\left| \left| \varphi^{(\mu)} \right| \right| < 2$. Then we can show that there is a subsequence $\varphi^{(\mu_1)},\varphi^{(\mu_2)},\cdots$ of $\varphi',\varphi'',...,\varphi^{(\mu)}, \cdots$ such that $\varphi_i^{(\mu_v)}(z_i)$ converges absolutely and uniformly on $U_i$ as in the same argument of the proof of Lemma \ref{iaa23}.  Let $\varphi_i(z_i)=\lim_v \varphi_i^{(\mu_v)}(z_i)$ and let $\varphi=\left\{\varphi_i(z_i)\right\}$. Then $\left|\left| \varphi^{(\mu_v)} - \varphi \right|\right|\to 0$. On the other hand, $\delta\left(\varphi\right)= (0,0)$ as in the same argument of the proof of Lemma \ref{iaa23}. Hence we have $\delta\left( \varphi^{(\mu_v)}- \varphi \right)=\left( \psi^{(\mu_v)}, G^{(\mu_v)} \right)$ which contradicts to $\iota\left( \psi^{(\mu_v)}, G^{(\mu_v)} \right)=1$.

\end{proof}

From $(\ref{nss32})$ and $(\ref{nss30})$ and Lemma \ref{nss8}, by taking $b$ sufficiently large, we can choose $\varphi_{i|m+1}(z_i,t) \ll A(t),i\in I$, and so $\varphi_i(z_i,t)\ll A(t),\in I$, so that $\varphi_i(z_i,t)$ converges for $|t|<\frac{1}{lb}$.

We denote by $W_i^\delta$ the subdomain of $W_i$ consisting of all points $(w_i,z_i), |w_i|<1, |z_i|<1-\delta$. Then $\left\{W_i^\delta \right\},i\in I$ cover $V$. Then by the argument of \cite{Kod62} p.158, we obtain the equality
\begin{align*}
\varphi_i\left( g_{ik}\left( \varphi_k(z_k,t), z_k \right), t \right)= f_{ik}\left( \varphi_k(z_k,t), z_k \right), \,\,\,\,\,\textnormal{for}\,\,\,|t|<\epsilon,\,\,\, \left( \varphi_k(z_k,t), z_k \right) \in W_i^\delta \cap W_k^\delta
\end{align*}
for a sufficiently small number $\epsilon >0$, which proves Theorem \ref{nd6}.
\end{proof}

In the case $\mathbb{H}^1\left( V, \mathcal{N}_{V/W}^\bullet \right)\ne 0$, our proof of Theorem \ref{nd6} proves the following.
\begin{theorem}
If the obstruction $\left( \psi_{m+1}(s), G_{m+1}(t) \right)$ vanishes for each integer $m\geq 1$, then there exists a foliated analytic family $\mathcal{V}$ of compact non-degenerate invariant complex submanifolds $V_t, t \in M_1$, of $\left( W, \Theta_{\mathcal{F}_0 } \right)$ with $\Theta_{\mathcal{F}_0}$ locally free such that $V_0=V$ and the characteristic map
\begin{align*}
\varphi_0: T_0\left( M_1 \right) &\to \mathbb{H}^0\left( V , \mathcal{N}_{V/W}^\bullet \right) \\
 \frac{\partial}{\partial t} &\mapsto \left(  \frac{\partial V_t}{\partial t } \right)_{t=0} 
\end{align*}
is an isomorphism.
\end{theorem}

\subsection{Maximal families: Theorem of completeness for deformations of a compact non-degenerate invariant complex submanifold $V$ of a foliated complex manifold $\left( W, \Theta_{\mathcal{F}_0} \right)$ with $\Theta_{\mathcal{F}_0}$ locally free}\

We note that Definition \ref{iaa7} can be extended to arbitrary codimensions.

\begin{theorem}[Theorem of completeness] \label{nd19}
Let $\mathcal{V}$ be a foliated analytic family of compact non-degenerate invariant complex  submanifolds $V_t, t\in M_1$, of $\left(W, \Theta_{\mathcal{F}_0}\right)$ with $\Theta_{\mathcal{F}_0}$ locally free. If the characteristic map
\begin{align*}
\sigma_0: T_0(M_1)&\to \mathbb{H}^0\left( V, \mathcal{N}_{V/W}^\bullet \right)\\
 \frac{\partial}{\partial t} &\mapsto \left( \frac{\partial V_t}{\partial t} \right)_{t=0}
\end{align*}
\end{theorem}
is an isomorphism, then the family $\mathcal{V}$ is maximal at $t=0$.

\begin{proof}
We extend the arguments in \cite{Kod62} p.158-160 in the context of foliated deformations. 

Consider an arbitrary foliated analytic family $\mathcal{V}'$ of compact non-degenerate invariant complex submanifolds $V_s',s\in M'$ of $(W, \Theta_{\mathcal{F}_0})$ such that $V_0'=V_0$, where $M'=\left\{ s= \left(s_1,..., s_q\right)\in \mathbb{C}^q ||s|<1 \right\}$. We shall construct a holomorphic map $h: s\to t=h(s)$ of a neighborhood $N'$ of $0$ into $M_1$ such that $h(0)=0$ and $V_s'=V_{h(s)}$.

We keep the notations in subsection \ref{nd17}, so that the invariant complex submanifold $V_t$ is defined in each domain $W_i, i\in I$ by $w_i=\varphi_i(z_i,t)$ and satisfy
\begin{align}
\left[ T_i^\alpha(w_i,z_i), w_i^\lambda - \varphi_i^{\lambda}(z_i,t)\right] = \sum_{\eta=1}^r \left(  w_i^\eta- \varphi_i^\eta(w_i, t) \right) S_{i\eta}^{\alpha \lambda}(w_i,z_i, t) \label{fs12}
\end{align}

We may assume that $V_s'$ is defined in each domain $W_i, i\in I$, by $w_i = \theta_i(z_i,s)$, where $\theta_i(z_i,s)$ is a vector-valued holomorphic function of $z_i, s$ with $|z_i|<1, |s|<1$, and satisfy
\begin{align}
\left[ T_i^\alpha(w_i,z_i), w_i^\lambda- \theta_i^\lambda(z_i,s)\right] = \sum_{\eta=1}^r \left( w_i^\eta- \theta_i^\eta(z_i,s) \right) P_{i\eta}^{\alpha\lambda}(w_i,z_i,s) \label{fs13}
\end{align}
for some $P_{i\eta}^{\alpha\lambda}(w_i,z_i,s)$ which are power series in $s$ with coefficients in $\Gamma\left( W_i,\mathcal{O}_W \right)$ and $P_{i\eta}^{\alpha\lambda}(0,z_i,0)= S_{i\eta}^{\alpha \lambda}(0,z_i)$. We note that $V_s'= V_{h(s)}$ is equivalent to
\begin{align}\label{ndi1}
\theta_i(z_i,s)= \varphi_i\left( z_i, h(s) \right)
\end{align}

Recall Notation \ref{a12} and let us write $h(s)=h_1(s)+ h_2(s)+ \cdots,\varphi_i(z_i,t)=\varphi_{i|1}(z_i,t) + \varphi_{i|2}(z_i,t) + \cdots$, and $\theta_i(z_i,s)=\theta_{i|1}(z_i,s)+ \theta_{i|2}(z_i,s)+ \cdots$. We will construct $h(s)$ satisfying $(\ref{ndi1})$ by solving the system of congruences by induction on $m$
\begin{align}\label{nd18}
\theta_i(z_i,s)\equiv_m \varphi_i\left( z_i, h^m(s)  \right),\,\,\,i\in I,\,\,\,m=1,2,3,\cdots
\end{align}
Since $\sigma_0 : T_0\left( M_1 \right)\to \mathbb{H}^0\left( V, \mathcal{N}_{V/W}^\bullet \right)$ is an isomorphism by hypothesis, $\left\{ \frac{\partial \varphi_i(z_i,t)}{\partial t_1}|_{t=0},..., \frac{\partial \varphi_i(z_i,t)}{\partial t_l}|_{t=0}\right\}$ is a basis of $\mathbb{H}^0\left( V, \mathcal{N}_{V/W}^\bullet \right)$. Since $\left\{ \theta_{i|1}(z_i,s) \right\}$ of $\theta_{i|1}(z_i,s),i\in I$, represents a linear form in $s$ whose coefficients are in $\mathbb{H}^0\left( V, \mathcal{N}_{V/W}^\bullet \right)$, there exists a linear vector-valued function $h^1(s)$ such that $\theta_{i|1}(z_i,s)= \varphi_{i|1}\left( z_i, h^1(s) \right)$ which proves $(\ref{nd18})_1$. Now assume that we have already constructed $h^m(s)$ satisfying $(\ref{nd18})_m$. We will find $h_{m+1}(s)$ such that $h^{m+1}(s)= h^m(s) + h_{m+1}(s)$ satisfying $(\ref{nd18})_{m+1}$. Let $\omega_i(z_i,s)=\left[\theta_i(z_i,s) - \varphi_i\left( z_i, h^m (s) \right) \right]_{m+1}$. We claim that
\begin{align}
&\omega_i(z_i,s)=F_{ik}(z)\cdot w_k(z_k,s),\,\,\,z \in U_i\cap U_k \label{fs10}\\
& \left[ V_{0i}^\alpha, \omega_i^\lambda(z_i,s) \right] - \sum_{\eta=1}^r \omega_i^\eta (z_i,s) S_{i\eta}^{\alpha \lambda}(0,z_i) = 0,\,\,\,z_i\in U_i \label{fs11}
\end{align}
For the proof of $(\ref{fs10})$, see \cite{Kod62} p.160. Let us show $(\ref{fs11})$. From $(\ref{fs12})$ and $(\ref{fs13})$, we have
\begin{align*}
&\left[ V_{0i}^\alpha, \omega_i^\lambda (z_i,s) \right] =\left[T_i^\alpha(w_i,z_i), \omega_i^\lambda(z_i,s)  \right]|_{w_i=0}\equiv_{m+1} \left[T_i^\alpha(w_i,z_i), \omega_i^\lambda(z_i,s) \right]|_{w_i=\theta_i(z_i,s)} \\
&\equiv_{m+1}\left[ T_i^\alpha(w_i,z_i), \theta_i^\lambda(z_i,s)- w_i^\lambda + w_i^\lambda - \varphi_i(z_i, h^m (s)) \right]_{w_i=\theta_i(z_i,s)} \\
& \equiv_{m+1} -\left[ T_i^\alpha(w_i,z_i), w_i^\lambda - \theta_i^\lambda(z_i,s)\right]|_{w_i=\theta_i(z_i,s)} + \left[ T_i^\alpha(w_i,z_i), w_i^\lambda - \varphi_i(z_i, h^m(s))   \right]|_{w_i=\theta_i(z_i,s)}\\
&\equiv_{m+1} \sum_{\eta=1}^r \left(\theta_i^\eta(z_i,s) - \varphi_i^\eta(z_i, h^m(s)) \right) S_{i\eta}^{\alpha \lambda}(\theta_i(z_i,s),z_i, h^m(s)) \equiv_{m+1} \sum_{\eta=1}^r \omega_i^\eta(z_i,s) S_{i\eta}^{\alpha \lambda}(0,z_i)
\end{align*}
This proves $(\ref{fs11})$. From $(\ref{fs10})$ and $(\ref{fs11})$, $\{\omega_i(z_i,s)\}$ is a homogeneous polynomial of degree $m+1$ in $s$ with coefficients in $\mathbb{H}^0\left( V , \mathcal{N}_{V/W}^\bullet \right)$, so that there exists a homogeneous polynomial $h_{m+1}(s)$ of degree $m+1$ in $s$ such that $\omega_i(z_i,s)=\varphi_{i|1}\left( z_i, h_{m+1}(s) \right)$. Therefore we have $\varphi_i\left(  z_i, h^{m+1}(s) \right)\equiv_{m+1} \varphi_i\left( z_i, h^m(s) \right) + \omega_i(z_i,s)\equiv_{m+1} \theta_i(z_i,s)$ which completes the inductive construction of $h^{m+1}(s)$ satisfying $(\ref{nd18})_{m+1}$.

\subsection{Proof of convergence}\

The convergence of the power series $h(s)$ follows from the same arguments in \cite{Kod62} p.160-161. This completes the proof of Theorem \ref{nd19}.

\end{proof}

\section{Simultaneous deformations of compact non-degenerate invariant complex submanifolds and foliated structures on fixed compact complex manifolds defined by locally free subsheaves of tangent sheaves}

We extend the definition of a foliated analytic family of compact invariant complex submanifolds in Definition \ref{n1} by deforming holomorphic foliations as well on a fixed compact complex manifold $W$.

\begin{definition}\label{nd26}
Let $W$ be a compact complex manifold of dimension $d+r$. We denote a point in $W$ by $w$ and a local coordinate of $w$ by $\left(w^1,..., w^{r+d}\right)$.  By an extended foliated analytic family of compact invariant complex submanifolds of dimension $d$ of $W$, we mean an invariant complex manifold $\mathcal{V}\subset \left(W\times M, \Theta_\mathcal{F} \right)$ of codimension $r$, where $M$ is a complex manifold and a locally free subsheaf $\Theta_{\mathcal{F}}\subset \Theta_{W\times M/M}$ on $W\times M$ such that
\begin{enumerate}
\item the canonical projection $\pi: \left(W\times M, \Theta_\mathcal{F}\right)\to M$ is a foliated analytic family as in the sense of \textnormal{Part I}, so that $\pi^{-1}(t)=(W, \Theta_{\mathcal{F}_t})$ is a compact foliated complex manifold for each point $t\in M$
\item for each point $t\in M$, $V_t\times t:=\omega^{-1}(t)=\mathcal{V}\cap \pi^{-1}(t)$ is a connected compact non-degenerate invariant complex  submanifold of $(W, \Theta_{\mathcal{F}_t})$ of dimension $d$, where $\omega:\mathcal{V}\to M$ is the map induced from $\pi$.
\item The exact sequence $0 \to \Theta_\mathcal{F}\to  \Theta_{W\times M/M} \to \frac{\Theta_{W\times M/M}}{\Theta_\mathcal{F}}\to 0 $ induces the exact sequence $0 \to \Theta_{\mathcal{F}}|_{\mathcal{V}} \to \Theta_{W\times M/M}|_\mathcal{V}\to \frac{\Theta_{W\times M/M}}{\Theta_\mathcal{F}}|_\mathcal{V}\to 0$.
\item $\frac{\Theta_{W\times M/M}}{\Theta_\mathcal{F}}|_\mathcal{V}$ is flat over $M$
\item for each point $p\in \mathcal{V}$, there exist $r$ holomorphic functions $f_\alpha(w,t), \alpha=1,...,r$ defined on a neighborhood $\mathcal{U}_p$ in $W\times M$ such that $\textnormal{rank} \frac{\partial(f_1,...,f_r)}{\partial(w^1,...,w^{r+d})}=r$, and $\mathcal{U}_p\cap \mathcal{V}$ is defined by the simultaneous equations $f_\alpha(w,t)=0,\alpha=1,...,r$.
\end{enumerate}
We call $\mathcal{V}\subset (W\times M, \Theta_\mathcal{F})$ an extended foliated analytic family of compact non-degenerate invariant complex submanifolds $V_t, t\in M$ of $(W, \Theta_{\mathcal{F}_t})$. We also call $\mathcal{V}\subset( W\times M, \Theta_\mathcal{F})$ an extended foliated analytic family of simultaneous deformations of a non-degenerate invariant complex submanifold $V_{t_0}$ of $(W, \Theta_{\mathcal{F}_{t_0}})$ for each fixed point $t_0\in M$.
\end{definition}

\begin{remark}
Since $\mathcal{V}$ is an invariant submanifold of $(W\times M, \Theta_\mathcal{F})$, $(2)$ and $(3)$ imply that $\Theta_\mathcal{F}|_\mathcal{V}\to \Theta_{\mathcal{V}/M}$ is injective, so that we have an exact sequence $0 \to \Theta_\mathcal{F}|_{\mathcal{V}}:=\Theta_{\mathcal{F}_\mathcal{V}} \to \Theta_{\mathcal{V}/M}\to \frac{\Theta_{\mathcal{V}/M}}{\Theta_{\mathcal{F}_\mathcal{V}}}\to 0$. $(3)$ and $(4)$ imply that for each $t\in M$, we have the exact sequence $0\to \Theta_\mathcal{F}|_{V_t}\to \Theta_{W\times M/M}|_{V_t}\to \frac{\Theta_{W\times M/M}}{\Theta_\mathcal{F}}|_{V_t}\to 0$. Then $\Theta_\mathcal{F}|_{V_t}\to \Theta_{V_t}$ is injective, so that $\frac{\Theta_{\mathcal{V}/M}}{\Theta_{\mathcal{F}_\mathcal{V}}}$ is flat over $M$. This implies that $\left( \mathcal{V}, \Theta_{\mathcal{F}_\mathcal{V}}, \omega , M \right)$ defines a foliated complex analytic family of $\left\{ \left( V_t, \Theta_{\mathcal{F}}|_{V_t} \right)|t\in M \right\}$ in the sense of \textnormal{Part I} if codimension of $\textnormal{Sing}\left(\mathcal{F}|_{V_t} \right)$ is at least $2$.
\end{remark}

\subsection{The extended complex associated with the normal bundle of a non-degenerate invariant complex submanifold of a compact foliated complex manifold $(W, \Theta_{\mathcal{F}_0})$ with $\Theta_{\mathcal{F}_0}$ locally free} \label{iv2} \

Let $V$ be a non-degenerate invariant complex submanifold of a compact foliated complex manifold $(W, \Theta_{\mathcal{F}_0})$ with $\Theta_{\mathcal{F}_0}$ locally free. We will describe a complex of sheaves to control simultaneous deformations of holomorphic foliations and non-degenerate invariant complex submanifolds.

We recall in Part II that the complex of sheaves 
\begin{align} \label{s1}
\mathscr{H}om_{\mathcal{O}_W}\left( \Theta_{\mathcal{F}_0}, \frac{\Theta_W}{\Theta_{\mathcal{F}_0}} \right) \xrightarrow{D_1} \mathscr{H}om_{\mathcal{O}_W}\left( \bigwedge^2 \Theta_{\mathcal{F}_0}, \frac{\Theta_W}{\Theta_{\mathcal{F}_0}} \right)  \xrightarrow{D_2} \mathscr{H}om_{\mathcal{O}_W}\left( \bigwedge^3 \Theta_{\mathcal{F}_0}, \frac{\Theta_W}{\Theta_{\mathcal{F}_0}} \right)  \xrightarrow{D_3} \cdots
\end{align}
controls deformations of $\Theta_{\mathcal{F}_0}$ on a fixed compact complex manifold $W$, and we have shown in the previous section that
\begin{align}\label{s2}
\mathcal{N}_{V/W}^\bullet \xrightarrow{\nabla_\mathcal{N}^0} \mathscr{H}om_{\mathcal{O}_V}\left( \Theta_{\mathcal{F}_{V_0}}, \mathcal{N}_{V/W} \right) \xrightarrow{\nabla_\mathcal{N}^1} \mathscr{H}om_{\mathcal{O}_V}\left( \bigwedge^2 \Theta_{\mathcal{F}_{V_0}}, \mathcal{N}_{V/W} \right) \xrightarrow{\nabla_\mathcal{N}^2} \cdots
\end{align}
controls deformations of a non-degenerate invariant complex submanifold $V$ in $(W, \Theta_{\mathcal{F}_0 })$. By combining $(\ref{s1})$ and $(\ref{s2})$, we shall define the following complex of sheaves
{\small{\begin{align} \label{nd24}
\left(V, \Theta_{\mathcal{F}_0} \right)^\bullet: &\mathscr{H}om_{\mathcal{O}_W}\left(\Theta_{\mathcal{F}_0}, \frac{\Theta_W}{\Theta_{\mathcal{F}_0}} \right)\bigoplus i_*\left(\mathcal{N}_{V/W} \right) \xrightarrow{E_1}  \mathscr{H}om_{\mathcal{O}_W}\left( \bigwedge^2 \Theta_W, \frac{\Theta_W}{\Theta_{\mathcal{F}_0}} \right) \bigoplus  i_* \left( \mathscr{H}om_{\mathcal{O}_V}\left(\Theta_{\mathcal{F}_{V_0}}, \mathcal{N}_{V/W}  \right) \right) \\
  &  \xrightarrow{E_2} \mathscr{H}om_{\mathcal{O}_W}\left( \bigwedge^3 \Theta_{\mathcal{F}_0}, \frac{\Theta_W}{\Theta_{\mathcal{F}_0}} \right) \bigoplus i_*\left( \bigwedge^2 \Theta_{\mathcal{F}_{V_0}}, \mathcal{N}_{V/W} \right) \xrightarrow{E_3} \cdots \notag
\end{align}}}
which controls simultaneous deformation of the holomorphic foliation $\Theta_{\mathcal{F}_0}$ and the non-degenerate invariant complex submanifold $V$ of  $(W, \Theta_{\mathcal{F}_0})$, where $i:V \hookrightarrow W$ is the embedding. We keep the notations in subsection \ref{iv1}.

We recall that we have a natural morphism $\Theta_{\mathcal{F}_0}^\bullet \to \Theta_{\mathcal{F}}^\bullet|_{V}$ of complexes of sheaves by restriction of the the leaf complex on $\left(W, \Theta_{\mathcal{F}_0} \right)$ to $V$:
\begin{equation}\label{nd21}
\begin{CD}
\Theta_{\mathcal{F}_0}^\bullet :\,\,\, @. \Theta_W @>D_0>> \mathscr{H}om_{\mathcal{O}_W}\left(\Theta_{\mathcal{F}_0}, \frac{\Theta_W}{\Theta_{\mathcal{F}_0}} \right) @>D_1>> \mathscr{H}om_{\mathcal{O}_W}\left( \bigwedge^2 \Theta_{\mathcal{F}_0}, \frac{\Theta_W}{\Theta_{\mathcal{F}_0}} \right) @>D_2>> \cdots \\
@. @VVV @VVV @VVV \\
\Theta_{\mathcal{F}_0}^\bullet |_V\,\,\, @. \Theta_W|_V @>D_0|_V>> \mathscr{H}om_{\mathcal{O}_V}\left(\Theta_{\mathcal{F}_{V_0}}, \frac{\Theta_W|_V}{\Theta_{\mathcal{F}_{V_0}}} \right) @>D_1>> \mathscr{H}om_{\mathcal{O}_V}\left( \bigwedge^2 \Theta_{\mathcal{F}_{V_0}}, \frac{\Theta_W|_V}{\Theta_{\mathcal{F}_{V_0}}} \right) @>D_2|_V>> \cdots
\end{CD}
\end{equation}
and from $(\ref{ivs10})$ we have a morphism of complex of sheaves $\Theta_{\mathcal{F}_0}^\bullet |_V \to \mathcal{N}_{V/W}^\bullet$:
\begin{equation}\label{nd22}
\begin{CD}
\Theta_{\mathcal{F}_0}^\bullet |_V :\,\,\, @. \Theta_W|_V @>D_0|_V >> \mathscr{H}om_{\mathcal{O}_V}\left( \Theta_{\mathcal{F}_{V_0}},  \frac{\Theta_W|_V}{ \Theta_{\mathcal{F}_{V_0}}} \right) @> D_1|_V >> \mathscr{H}om_{\mathcal{O}_V}\left(\bigwedge^2 \Theta_{\mathcal{F}_{V_0} }, \frac{\Theta_W|_V}{ \Theta_{\mathcal{F}_{V_0}}} \right)  @> D_2|_V >> \cdots  \\
@. @V(-1)\cdot VV @V VV  @V VV\\
\mathcal{N}_{V/W}^\bullet:\,\,\, @. \mathcal{N}_{V/W} @> \nabla_\mathcal{N}^0 >> \mathscr{H}om_{\mathcal{O}_V}\left( \Theta_{\mathcal{F}_{V_0}}, \mathcal{N}_{V/W} \right)  @> \nabla_\mathcal{N}^1 >> \mathscr{H}om_{\mathcal{O}_V}\left( \bigwedge^2 \Theta_{\mathcal{F}_{V_0}} , \mathcal{N}_{V/W}  \right) @>\nabla_\mathcal{N}^2>> \cdots
\end{CD}
\end{equation}
By composition of $(\ref{nd21})$ and $(\ref{nd22})$, we have a morphism of complexes of sheaves $\Theta_{\mathcal{F}_0}^\bullet \to \mathcal{N}_{V/W}^\bullet$
\begin{equation}\label{nd23}
\begin{CD}
\Theta_{\mathcal{F}_0}^\bullet :\,\,\, @. \Theta_W @>D_0>> \mathscr{H}om_{\mathcal{O}_W}\left(\Theta_{\mathcal{F}_0}, \frac{\Theta_W}{\Theta_{\mathcal{F}_0}} \right) @>D_1>> \mathscr{H}om_{\mathcal{O}_W}\left( \bigwedge^2 \Theta_{\mathcal{F}_0}, \frac{\Theta_W}{\Theta_{\mathcal{F}_0}} \right) @>D_2>> \cdots \\
@. @V(-1)\cdot VV @VVV @VVV \\
\mathcal{N}_{V/W}^\bullet:\,\,\, @. \mathcal{N}_{V/W} @> \nabla_\mathcal{N}^0 >> \mathscr{H}om_{\mathcal{O}_V}\left( \Theta_{\mathcal{F}_{V_0}}, \mathcal{N}_{V/W} \right)  @> \nabla_\mathcal{N}^1 >> \mathscr{H}om_{\mathcal{O}_V}\left( \bigwedge^2 \Theta_{\mathcal{F}_{V_0}} , \mathcal{N}_{V/W}  \right) @>\nabla_\mathcal{N}^2>> \cdots
\end{CD}
\end{equation}
Then $(\ref{nd23})$ induces the following complex of sheaves
{\small{\begin{align}\label{nd30}
\left(V, W, \Theta_{\mathcal{F}_0} \right)^\bullet: &\Theta_W \xrightarrow{E_0} \mathscr{H}om_{\mathcal{O}_W}\left(\Theta_{\mathcal{F}_0}, \frac{\Theta_W}{\Theta_{\mathcal{F}_0}} \right)\bigoplus i_*\left(\mathcal{N}_{V/W} \right) \xrightarrow{E_1}  \mathscr{H}om_{\mathcal{O}_W}\left( \bigwedge^2 \Theta_W, \frac{\Theta_W}{\Theta_{\mathcal{F}_0}} \right) \bigoplus  i_* \left( \mathscr{H}om_{\mathcal{O}_V}\left(\Theta_{\mathcal{F}_{V_0}}, \mathcal{N}_{V/W}  \right) \right) \\
  &  \xrightarrow{E_2} \mathscr{H}om_{\mathcal{O}_W}\left( \bigwedge^3 \Theta_{\mathcal{F}_0}, \frac{\Theta_W}{\Theta_{\mathcal{F}_0}} \right) \bigoplus i_*\left( \bigwedge^2 \Theta_{\mathcal{F}_{V_0}}, \mathcal{N}_{V/W} \right) \xrightarrow{E_3} \cdots \notag
\end{align}}}
which is locally described as follows: first we describe $E_0$ on $W_i$
{\small{\begin{align*}
\Gamma\left( W_i, \Theta_W \right)&\xrightarrow{E_0} \Gamma\left( W_i, \mathscr{H}om_{\mathcal{O}_W}\left(\Theta_{\mathcal{F}_0}, \frac{\Theta_W}{\Theta_{\mathcal{F}_0}} \right) \right) \bigoplus \Gamma\left( W_i\cap V, \mathcal{N}_{V/W} \right)\cong \Gamma\left(W_i, \mathscr{H}om_{\mathcal{O}_W}\left( \Theta_{\mathcal{F}_0}, \frac{\Theta_W}{\Theta_{\mathcal{F}_0}} \right) \right) \bigoplus \left( \bigoplus^r \Gamma\left( U_i, \mathcal{O}_V \right) \right)\\
 T &\mapsto \left(D_0\left( T\right), \left( \left[ T, w_i^1\right]|_{w_i=0},..., \left[ T, w_i^r \right]_{w_i=0}  \right) \right)
\end{align*}}}
and for $r\geq 1$, we describe $E_r$ on $W_i$
{\small{\begin{align*}
&\Gamma\left(W_i, \mathscr{H}om_{\mathcal{O}_W}\left( \bigwedge^r \Theta_{\mathcal{F}_0}, \frac{\Theta_W}{\Theta_{\mathcal{F}_0}} \right) \right) \bigoplus \Gamma\left(W_i\cap V, \mathscr{H}om_{\mathcal{O}_X} \left(\bigwedge^{r-1} \Theta_{\mathcal{F}_{V_0}}, \mathcal{N}_{V/W} \right)\right) \\
& \cong  \Gamma\left(U_i, \mathscr{H}om_{\mathcal{O}_W}\left( \bigwedge^r \Theta_{\mathcal{F}_0}, \frac{\Theta_W}{\Theta_{\mathcal{F}_0}} \right) \right) \bigoplus \Gamma\left(U_i , \bigoplus^r \mathscr{H}om_{\mathcal{O}_V} \left(\bigwedge^{r-1} \Theta_{\mathcal{F}_{V_0}}, \mathcal{O}_V \right)\right)\\
&\xrightarrow{E_r} \Gamma\left(W_i, \mathscr{H}om_{\mathcal{O}_W}\left( \bigwedge^{r+1} \Theta_{\mathcal{F}_0}, \frac{\Theta_W}{\Theta_{\mathcal{F}_0}} \right) \right) \bigoplus \Gamma\left(W_i \cap V , \mathscr{H}om_{\mathcal{O}_V} \left(\bigwedge^{r} \Theta_{\mathcal{F}_{V_0}}, \mathcal{N}_{V/W} \right)\right) \\
& \cong  \Gamma\left(W_i, \mathscr{H}om_{\mathcal{O}_W}\left( \bigwedge^{r+1} \Theta_{\mathcal{F}_0}, \frac{\Theta_W}{\Theta_{\mathcal{F}_0}} \right) \right) \bigoplus \Gamma\left(U_i , \bigoplus^r \mathscr{H}om_{\mathcal{O}_V} \left(\bigwedge^{r} \Theta_{\mathcal{F}_{V_0}}, \mathcal{O}_V \right)\right)\\
&  \left(\phi_i, \psi_i\right) \mapsto \left(D_r \left(\phi_i\right),  \left\{\overline{V_i}  \mapsto  \left( (-1)^{r-1} \left[\phi_i \left(V_i\right) , w_i^1\right]|_{w_i=0},..., (-1)^{r-1} \left[\phi_i \left(V_i \right), w_i^r\right]|_{w_i=0}   \right) + \nabla_\mathcal{N}^{r-1}\left(\psi_i\right)\left(\overline{V_i}\right) \right\} \right)
\end{align*}}}
We will denote the $i$-th cohomology group of $\left( V, W, \Theta_{\mathcal{F}_0} \right)^\bullet$ by $\mathbb{H}^i\left( W, \left( V, W, \Theta_{\mathcal{F}_0} \right)^\bullet \right)$. We will show that $\left( V, W, \Theta_{\mathcal{F}_0} \right)^\bullet$ controls simultaneous deformations of $V$ and $\left( W, \Theta_{\mathcal{F}_0} \right)$ by also deforming $W$ in the language of functors of Artin rings in Appendix \ref{ins3}. The complex of sheaves $\left( V, \Theta_{\mathcal{F}_0} \right)^\bullet$ in $(\ref{nd24})$ is defined by the truncation of $\left(V, W, \Theta_{\mathcal{F}_0} \right)^\bullet$. We will denote the $i$-th cohomology group of $\left( V , \Theta_{\mathcal{F}_0} \right)^\bullet$ by $\mathbb{H}^i\left( W, \left( V, \Theta_{\mathcal{F}_0} \right)^\bullet \right)$.

\subsection{Infinitesimal deformations}\label{iv30}\

Let $M_1=\left\{ t=\left(t_1,...,t_l \right) \in \mathbb{C}^l | |t|<1 \right\}$. Consider an extended foliated analytic family $\mathcal{V} \subset \left( W\times M_1, \Theta_\mathcal{F} \right)$ of compact non-degenerate invariant complex submanifolds $V_t, t\in M_1$ of $\left( W, \Theta_{\mathcal{F}_t} \right)$ as in Definition \ref{nd26}, and let $V=V_0$. We keep the notations in subsection \ref{nd17} and subsection \ref{iv2}, so that for $|t|<\epsilon$ for a sufficiently small number $\epsilon >0$, $V_t$ is defined by $w_i=\varphi_i(z_i,t)$ on each neighborhood $W_i$ and by setting $w_{ti}^\lambda=w_i^\lambda- \varphi_i^\lambda(z_i,t),\lambda=1,...,r$, $F_{tik}(z_t):=\left( \frac{\partial w_{ti}^\lambda}{\partial w_{ik}^\mu}(z_t) \right)_{\lambda, \mu=1,...,r}$ for $z_t\in  V_t \cap W_i \cap W_k$ defines the normal bumdle $\mathcal{N}_{V_t/W}$ of $V_t$ in $W$. For an arbitrary tangent vector $\frac{\partial}{\partial t}=\sum_{\rho=1}^l \gamma_\rho \frac{\partial}{\partial t_\rho}$ of $M_1$ at $t$, $\left| t \right|<\epsilon$, we let $\psi_i(z_i,t)=\frac{\partial \varphi_i(z_i,t)}{\partial t} $ for $z_t=\left( \varphi_i(z_i,t),z_i \right)$. Then we have the equality
\begin{align}\label{nd28}
\psi_j(z_t,t)=F_{tik}(z_t)\cdot \psi_k(z_t,t)\,\,\,\,\,\,\,\,\textnormal{for}\,\,\,z_t\in V_t \cap W_i\cap W_k
\end{align}

On the other hand, let $\Theta_{\mathcal{F}}$ on $W_i\times M_1$ be generated by $T_i^\alpha(w_i,z_i,t )\in \Gamma\left( W_i\times M_1, \Theta_{W\times M_1/M_1}\right),\alpha=1,...,p$, where $T_i^\alpha(w_i,z_i,t)$ is of the form
\begin{align*}
T_i^\alpha(w_i,z_i,t)=\sum_{\beta=1}^{r} T_i^{\alpha\beta}(w_i,z_i,t) \frac{\partial}{\partial w_i^\beta} + \sum_{\gamma=r+1}^{r+d}T_i^{\alpha \gamma}(w_i,z_i,t)\frac{\partial}{\partial z_i^\gamma}
\end{align*}
for $T_i^{\alpha\beta}(w_i,z_i,t)\in \Gamma\left(W_i\times M_1, \mathcal{O}_{W\times M_1} \right)$ and $T_i^{\alpha \gamma}(w_i,z_i,t)\in \Gamma\left(W\times M_1, \mathcal{O}_{W\times M_1} \right)$ such that $T_i^\alpha(w_i,z_i,t)= \sum_{\beta=1}^p r_{ij}^{\alpha\beta}(w_j,z_j,t)T_j^\beta(w_j,z_j,t)$ for $r_{ij}^{\alpha\beta}(w_j,z_j,t)\in \Gamma\left(W_i \times M_1, \mathcal{O}_{W\times M_1} \right)$, and $\left[ T_i^\alpha(w_i,z_i,t), T_i^\beta(w_i,z_i,t)\right]=\sum_{\gamma=1}^p g_{i\alpha\beta}^\gamma(w_i,z_i, t) T_i^\gamma(w_i,z_i,t)$ for $g_{i\alpha\beta}^\gamma(w_i,z_i, t)\in \Gamma\left( W_i \times M_1, \mathcal{O}_{W\times M_1} \right)$. Since $w_i-\varphi_i(z_i,t)=0$ defines an invariant complex submanifold of $\left(W\times M_1, \Theta_\mathcal{F} \right)$, we have
\begin{align}\label{nd27}
\left[ T_i^\alpha(w_i,z_i,t) , w_i^\lambda- \varphi_i^\lambda(z_i,t)   \right] = \sum_{\mu=1}^r \left( w_i^\mu - \varphi_i^\mu(z_i,t) \right) S_{i\mu}^{\alpha \lambda}(w_i,z_i,t),\,\,\,\,\,\,\,\,\,\alpha=1,..., p
\end{align}
for some $S_{i\mu}^{\alpha \lambda}(w_i,z_i,t)\in \Gamma\left(W_i\times M_1, \mathcal{O}_{W\times M_1} \right)$. By taking the derivative of $(\ref{nd27})$ with respect to $t$, we get
{\small{\begin{align*}
\left[ \frac{\partial T_i^\alpha(w_i,z_i,t)}{\partial t}, w_i^\lambda- \varphi_i^\lambda(z_i,t) \right] +\left[ T_i^\alpha(w_i,z_i,t) , -\frac{\partial \varphi_i^\lambda(z_i,t)}{\partial t}    \right] = \sum_{\mu=1}^r -\frac{\partial \varphi_i^\mu(z_i,t)}{\partial t} S_{i\mu}^{\alpha \lambda} (w_i,z_i,t)+ \sum_{\mu=1}^r \left( w_i^\mu - \varphi_i^\mu (z_i,t) \right) \frac{\partial S_{i\mu}^{\alpha \lambda}(w_i,z_i,t)}{\partial t}
\end{align*}}}
By restricting to $V_t$, equivalently by setting $w_i=\varphi_i(z_i,t)$, we get
\begin{align}\label{nd29}
\left[\frac{\partial T_i^\alpha(w_i,z_i,t)}{\partial t}, w_{ti}^\lambda \right]|_{V_t} +\left[ V_{it}^\alpha, - \psi_i^\lambda(z_i,t) \right] = \sum_{\mu=1}^r - \psi_i^\mu(z_i,t) S_{i\mu}^{\alpha \lambda} (\varphi_i(z_i,t),z_i,t)
\end{align}
where $V_{it}^\alpha\in \Gamma\left( V_t \cap W_i, \Theta_{\mathcal{F}}|_{V_t}\right)=\Gamma\left( V_t\cap W_i, \Theta_{\mathcal{F}_{V_t}}\right)$ is the restriction of $T_i^\alpha(w_i,z_i,t)$ to $V_t$. We define $T_i'^\alpha(t) \in \Gamma\left(W_i, \mathscr{H}om_{\mathcal{O}_W}\left( \Theta_{\mathcal{F}_t}, \frac{\Theta_W}{\Theta_{\mathcal{F}_t}} \right) \right)$ by
\begin{align*}
T_i'^\alpha(t):\Gamma\left(W_i, \Theta_{\mathcal{F}_t} \right)&\to \Gamma\left( W_i, \frac{\Theta_W}{\Theta_{\mathcal{F}_t} }\right) \\
 T_i^\alpha &\mapsto \overline{ \frac{\partial T_i^\alpha}{\partial t}}
\end{align*}
Then from $(\ref{nd28})$ and $(\ref{nd29})$, $\left(\left\{ - T_i'^\alpha(t) \right\}, \{\psi_i(z_i,t)\} \right)$ defines an element of $\mathbb{H}^0\left(W, \left(V_t, \Theta_{\mathcal{F}_t} \right)^\bullet \right)$, so that we have the linear map
\begin{align*}
\sigma_t: T_t\left( M_1 \right)&\to  \mathbb{H}^1\left( W, \left( V_t, \Theta_{\mathcal{F}_t} \right)^\bullet \right) \\
\frac{\partial}{\partial t} &\mapsto  \frac{\partial\left( V_t, \Theta_{\mathcal{F}_t} \right)}{\partial t} : =\left( \left\{ -T_i'^\alpha(t) \right\} , \left\{  \psi_{i}(z_i,t) \right\} \right)
\end{align*}
We call $\sigma_t$ the characteristic map.

\subsection{Theorem of existence for simultaneous deformations of non-degenerate invariant complex submanifolds and foliated analytic structures on a fixed compact complex manifold}

\begin{theorem}[Theorem of existence]\label{iv3}
Let $V$ be a non-degnerate invariant complex submanifold of a compact foliated complex manifold $\left(W, \Theta_{\mathcal{F}_0}\right)$ with $\Theta_{\mathcal{F}_0}$ locally free. If $\mathbb{H}^1\left(W, \left(V, \Theta_{\mathcal{F}_0} \right)^\bullet\right)=0$, then there exists an extended foliated analytic family $\mathcal{V} \subset \left(W\times M_1, \Theta_\mathcal{F}\right)$ such that $V=V_0\subset \left(W, \Theta_{\mathcal{F}_0}\right)$ and the characteristic map
\begin{align*}
\sigma_0: T_0 \left(M_1\right) \to \mathbb{H}^0\left( W, \left(V, \Theta_{\mathcal{F}_0}\right)^\bullet   \right)\\
 \frac{\partial}{\partial t} \mapsto \left(\frac{\partial \left(V_t, \Theta_{\mathcal{F}_t}\right)}{\partial t} \right)_{t=0}
\end{align*}
is an isomorphism.
\end{theorem}

\begin{proof}
We extend the arguments in the proof of Theorem \ref{nd6} in the context of simultaneous deformations. We keep the notations in subsection \ref{iv2}.

Let $\left\{\eta_1,..., \eta_\rho, ..., \eta_l \right\}$ be a basis of $\mathbb{H}^0\left( W, \left( V, \Theta_{\mathcal{F}_0} \right)^\bullet \right)$. On each neighborhood $W_i$ (we recall $U_i=W_i\cap V_i)$, $\eta_\rho$ is represented as
\begin{align*}
\eta_{\rho i} =\left( \lambda_i^\rho=\left\{ T_{0i}^\alpha \mapsto \overline{\lambda_i^{\rho\alpha}}  \right\}, \left(\gamma_{\rho i}^1(z_i),..., \gamma_{\rho i}^r(z_i) \right) \right) \in \Gamma\left(W_i, \mathscr{H}om_{\mathcal{O}_W}\left( \Theta_{\mathcal{F}_0}, \frac{\Theta_W}{\Theta_{\mathcal{F}_0} } \right) \right)\bigoplus \left( \bigoplus^r  \Gamma\left(U_i, \mathcal{O}_V \right)\right)
\end{align*}
such that for some $\eta_{ij}^{\alpha \xi}\in \Gamma\left(W_i\cap W_j, \mathcal{O}_W \right)$ and $\tau_i^{\alpha\beta\xi}\in \Gamma\left(W_i, \mathcal{O}_W \right)$
\begin{align}
&\lambda_i^{\rho \alpha}- \sum_{\beta=1}^p r_{0ij}^{\alpha\beta}(w_i,z_i) \lambda_j^{\rho \beta} = \sum_{\xi=1}^p \eta_{ij}^{\alpha \xi} T_{0j}^{\xi}  \in \Gamma\left( W_{ij}, \Theta_{\mathcal{F}_0} \right) \label{iv9}\\
\tilde{D}_1\left(\lambda_i^\rho\right)\left( T_{0i}^\alpha \wedge T_{0i}^\beta \right) &:= \left[ T_{0i}^\alpha, \lambda_i^{\rho\beta}\right] - \left[ T_{0i}^\beta, \lambda_i^{\rho \alpha}\right]- \sum_{\gamma=1}^p g_{0i\alpha\beta}^\gamma \lambda_i^{\rho \gamma} = \sum_{\xi=1}^p \tau_i^{\alpha\beta \xi} T_{0i}^\xi \in \Gamma\left(W_i, \Theta_{\mathcal{F}_0}\right) \label{vi10}\\
&\gamma_{\rho i}= F_{ik}(z)\cdot \gamma_{\rho k}(z),\,\,\,z\in U_i\cap U_j \label{iv11} \\
\left[ \lambda_i^{\rho \alpha} , w_i^\lambda \right]|_{w_i=0}+&\left[ V_{0i}^\alpha, \gamma_{\rho i}^\lambda(z_i) \right] - \sum_{\mu=1}^r \gamma_{\rho i}^\mu(z_i) S_{i\mu}^{\alpha \lambda}(0,z_i) = 0,\,\,\,z_i\in U_i , \,\,\,\,\,\alpha=1,...,p\label{iv12}
\end{align}

Let $\epsilon$ be a small positive number. In order to prove Theorem \ref{iv3}, it suffices to construct vector-valued holomorphic functions $\varphi_i(z_i,t)=\left(\varphi_i^1(z_i,t),..., \varphi_i^r(z_i,t) \right)$ in $z_i$ and $t$ with $|z_i|<1$, $|t|<\epsilon$ with $|\varphi_i(z_i,t) |<1$, and vector fields $T_i^\alpha(w_i, z_i,t)$ which are holomorphic in $t$ with coefficients in $\Gamma\left(W_i, \Theta_W\right)$ of the form
\begin{align*}
T_i^\alpha(w_i,z_i,t)= \sum_{\beta=1}^r T_i^{\alpha\beta}(w_i,z_i,t)\frac{\partial}{\partial w_i^\beta} + \sum_{\gamma=1}^d T_i^{\alpha (\gamma+r)}(w_i,z_i,t)\frac{\partial}{\partial z_i^\gamma}
\end{align*}
(we consider $T_i^\alpha(w_i,z_i,t)$ as a vector-valued holomorphic functions $\left(T_i^{\alpha 1}(w_i,z_i,t),..., T_i^{\alpha (r+d)}(w_i,z_i,t ) \right)$), and holomorphic functions $r_{ij}^{\alpha\beta}(w_i,z_i,t)$ in $w_i,z_i,$ and $t$, and holomorphic functions $g_{i\alpha\beta}^\gamma(w_i,z_i,t)$ in $w_i,z_i$ and $t$ satisfying the boundary condition
\begin{align*}
\varphi_i(z_i,0)&=0 \\
\frac{\partial \varphi_i(z_i,t)}{\partial t_\rho}|_{t=0}&=\gamma_{\rho i}(z)\\
T_{i}^{\alpha}(w_i,z_i,0)&= T_i^\alpha(w_i,z_i):=T_{0i}^\alpha \\
-\frac{\partial T_i^{\alpha}(t)}{\partial t_\rho}|_{t=0}&= \lambda_i^{\rho \alpha}\\
r_{ij}^{\alpha\beta}(w_i,z_i, 0)&= r_{0ij}^{\alpha\beta}(w_i,z_i)\\
g_{i\alpha\beta}^\gamma(w_i,z_i,0)&= g_{0i\alpha\beta}^\gamma(w_i,z_i)
\end{align*}
such that
\begin{align}
\varphi_i\left( g_{ik}(\varphi_k(z_k,t),z_k), t   \right)&= f_{ik}\left(\varphi_k(z_k,t),z_k) \right),\,\,\,\,\,(\varphi_k(z_k,t),z_k)\in W_k\cap W_i, \label{iv5}\\
&\left[ T_i^\alpha(t), w_i^\alpha- \varphi_i^\alpha(z_i,t)\right]|_{w_i=\varphi_i(z_i,t)}=0,\,\,\,\,\, \alpha=1,...,r \label{iv6}\\
& T_i^\alpha(t)= \sum_{\beta=1}^p r_{ij}^{\alpha\beta} (t)  T_j^\beta (t)  \label{iv7}\\
& \left[ T_i^\alpha(t), T_i^\beta(t)\right]  = \sum_{\gamma=1}^p g_{i\alpha\beta}^\gamma (t) T_i^\gamma(t) \label{iv8}\\
r_{ik}^{\alpha\gamma}(w_k,z_k,t)&=  \sum_{\beta=1}^p r_{ij}^{\alpha\beta}\left( f_{jk}(w_k,z_k), g_{ik}(w_k,z_k), t\right) r_{jk}^{\beta \gamma}(w_k,z_k,t) \label{ndd2}\\
\sum_{\eta, \gamma=1}^p r_{ij}^{\alpha \eta} r_{ij}^{\beta \gamma} g_{j \eta\gamma}^\xi  &+ T_i^{\alpha}\left( r_{ij}^{\beta \xi} \right) - T_i^\beta \left( r_{ij}^{\alpha\xi} \right) - \sum_{\gamma=1}^p g_{i\alpha\beta}^\gamma r_{ij}^{\gamma\xi} =0 \label{ndd3} \\
\sum_{\gamma=1}^p g_{i\alpha\delta}^\gamma g_{i\gamma\beta}^\xi - T_i^\beta\left( g_{i\alpha \delta}^\xi \right) &+ \sum_{\gamma=1}^p g_{i\beta \delta}^\gamma  g_{i\alpha \gamma}^\xi + T_i^\alpha\left( g_{i\beta \delta}^\xi \right) - \sum_{\gamma=1}^p g_{i\alpha\beta}^\gamma g_{i\gamma \delta}^\xi + T_i^\xi \left(  g_{i\alpha\beta}^\xi \right)=  0 \label{ndd5}
\end{align}
Recall Notation \ref{a12}. Then the equalities $(\ref{iv5}), (\ref{iv6}), (\ref{iv7}),(\ref{iv8}),(\ref{ndd2}),(\ref{ndd3})$ and $(\ref{ndd5})$ are equivalent to the system of congruences
\begin{align}
\varphi_i^m \left( g_{ik}\left( \varphi_k^m(z_k,t), z_k \right), t \right)&\equiv_m f_{ik}\left( \varphi_k^m(z_k, t), z_k \right),\,\,\,\,\,m=1,2,3,\cdots \label{iv13}\\
\left[T_i^{\alpha m}(t), w_i^\alpha - \varphi_i^{\alpha m}(z_i,t) \right]&|_{w_i= \varphi_i^m(z_i,t)}\equiv_m 0,\,\,\,\,\,m=1,2,3,\cdots \label{iv14} \\
T_i^{\alpha m} (t)&\equiv_m \sum_{\beta=1}^p r_{ij}^{\alpha\beta m } (t)  T_j^{\beta m} (t),\,\,\,\,\,m=1,2,3,\cdots \label{iv15} \\
 \left[ T_i^{\alpha m} (t), T_i^{\beta m} (t)\right] & \equiv_m \sum_{\gamma=1}^p g_{i\alpha\beta}^{\gamma m} (t) T_i^{\gamma m} (t), \,\,\,\,\,m=1,2,3,\cdots \label{iv16}\\
 r_{ik}^{\alpha \gamma m}(t) &\equiv_m \sum_{\beta=1}^p r_{ij}^{\alpha\beta m }(t) r_{jk}^{\beta \gamma m}(t),\,\,\,\,\,m=1,2,3, \cdots \label{iv17}
 \end{align}
 \begin{align}
 \sum_{\eta, \gamma=1}^p r_{ij}^{\alpha \eta m } r_{ij}^{\beta \gamma m } g_{j \eta\gamma}^{\xi m }  + T_i^{\alpha m }\left( r_{ij}^{\beta \xi m } \right) - T_i^{\beta m} \left( r_{ij}^{\alpha\xi m} \right) - \sum_{\gamma=1}^p g_{i\alpha\beta}^{\gamma m} r_{ij}^{\gamma\xi m} \equiv_m 0, \,\,\,\,\,m=1,2,3, \cdots \label{iv20}
 \end{align}
 \begin{align}
\sum_{\gamma=1}^p g_{i\alpha\delta}^{\gamma m} g_{i\gamma\beta}^{\xi m}  - T_i^{\beta m} \left( g_{i\alpha \delta}^{\xi m} \right) + \sum_{\gamma=1}^p g_{i\beta \delta}^{\gamma m}  g_{i\alpha \gamma}^{\xi m}  + T_i^{\alpha m } \left( g_{i\beta \delta}^{\xi m} \right) - \sum_{\gamma=1}^p g_{i\alpha\beta}^{\gamma m} g_{i\gamma \delta}^{\xi m} + T_i^{\xi m} \left(  g_{i\alpha\beta}^{\xi m} \right) \equiv_m 0, \,\,\,\,\, m=1,2,3,\cdots. \label{iv40}
\end{align}

We will construct the formal power series $\varphi_i^m(z_i,t)$, $T_i^{\alpha m}(w_i,z_i,t),\alpha=1,...,p, r_{ij}^{\alpha\beta m}(w_i,z_i,t),\alpha,\beta=1,...,p$ and $g_{i\alpha\beta}^{\gamma m}(w_i,z_i,t), \alpha, \beta, \gamma=1,...,p$ satisfying $(\ref{iv13})_m-(\ref{iv40})_m$ by induction on $m$.

We define $\varphi_{i|1}^\alpha(z_i,t)=\sum_{\rho=1}^l t_\rho \gamma_{\rho i}^\alpha(z_i)$, and $T_{i|1}^\alpha(t)= -\sum_{\rho=1}^l t_\rho \lambda_i^{\rho \alpha}$. Then from $(\ref{iv11})$, $\varphi_{i|1}(z_i, t)$ satisfies $(\ref{iv13})_1$. On the other hand, $(\ref{iv12})$ implies that
\begin{align*}
- \left[ T_{i | 1}^\alpha , w_i^\lambda \right]+ \left[ T_{0i}^\alpha, \varphi_{i|1}^\lambda(z_i,t)  \right] = \sum_{\mu=1}^r \varphi_{i|1}^\mu(z_i,t) S_{i\mu}^{\alpha \lambda}(w_i,z_i) - \sum_{\beta=1}^r w_i^\beta P_{i\alpha \lambda}^\beta(w_i , z_i , t)
\end{align*}
for some $P_{i\alpha\lambda}^\beta(w_i,z_i,t)$ which are homogeneous polynomials in $t_1,..., t_l$ of degree $1$ with coefficients in $\Gamma(W_i, \mathcal{O}_W)$. Then from $(\ref{nd7})$, we have
\begin{align*}
\left[ T_{0i}^\alpha + T_{i|1}^\alpha , w_i^\lambda- \varphi_{i|1}^\lambda(z_i,t) \right] =\sum_{\eta=1}^r \left(w_i^\eta- \varphi_{i|1}^\eta(z_i,t)   \right) S_{i\eta}^{\alpha \lambda}(w_i, z_i) - \left[ T_{i|1}^\alpha, \varphi_{i|1}^\lambda(z_i,t)\right] + \sum_{\beta=1}^r w_i^\beta P_{i\alpha\lambda}^\beta(w_i, z_i, t),
\end{align*}
so that we obtain $\left[ T_{0i}^\alpha + T_{i|1}^\alpha , w_i^\lambda- \varphi_{i|1}^\lambda(z_i,t) \right]|_{w_i=\varphi_{i|1}(z_i,t)}=0$ and so we have $(\ref{iv14})_1$. On the other hand, we note that from $(\ref{iv9})$ we have
\begin{align*}
T_{0i}^\alpha + T_{i|1}^\alpha &\equiv_1 \sum_{\beta=1}^p r_{0ij}^{\alpha\beta} T_{0j}^\beta - \sum_{\rho=1}^l t_\rho \lambda_i^{\rho \alpha} = \sum_{\beta=1}^p r_{0ij}^{\alpha\beta} T_{0j}^\beta- \sum_{\rho=1}^l t_\rho \left( \sum_{\beta=1}^p r_{0ij}^{\alpha\beta} \lambda_j^{\rho \beta} + \sum_{\beta=1}^p \eta_{ij}^{\alpha\beta} T_{0j}^\beta       \right) \\
&\equiv_1 \sum_{\beta=1}^p \left( r_{0ij}^{\alpha\beta}- \sum_{\rho=1}^l t_\rho \eta_{ij}^{\alpha\beta}   \right) \left(  T_{0j}^\beta - \sum_{\rho=1}^l t_\rho \lambda_j^{\rho \beta}  \right) \equiv_1  \sum_{\beta=1}^p \left( r_{0ij}^{\alpha\beta}- \sum_{\rho=1}^l t_\rho \eta_{ij}^{\alpha\beta}   \right) \left(  T_{0j}^\beta + T_{j|1}^\beta \right)
\end{align*}
and from $(\ref{vi10})$ we have
{\small{\begin{align*}
\left[ T_{0i}^\alpha + T_{i|1}^\alpha, T_{0i}^\beta + T_{i|1}^\beta      \right] & \equiv_1 \sum_{\gamma=1}^p g_{0i\alpha\beta}^\gamma T_{0i}^\gamma -\sum_{\rho=1}^l t_\rho \left(\left[ T_{0i}^\alpha, \lambda_i^{\rho \beta}\right] - \left[ T_{0i}^\beta, \lambda_i^{\rho \alpha}\right]\right)\equiv_1 \sum_{\gamma=1}^p g_{0i\alpha\beta}^\gamma T_{0i}^\gamma - \sum_{\rho=1}^lt_\rho \left( \sum_{\gamma=1}^p g_{0i\alpha\beta}^\gamma \lambda_i^{\rho \gamma} + \tau_{i\alpha\beta}^\gamma T_{0i}^\gamma     \right) \\
&\equiv_1 \sum_{\gamma=1}^p \left( g_{0i\alpha\beta}^\gamma  - \sum_{\rho=1}^l t_\rho \tau_{i\alpha\beta}^\gamma        \right)\left( T_{0i}^\gamma - \sum_{\rho=1}^l t_\rho \lambda_i^{\rho \gamma}   \right) \equiv_1  \sum_{\gamma=1}^p \left( g_{0i\alpha\beta}^\gamma  - \sum_{\rho=1}^l t_\rho \tau_{i\alpha\beta}^\gamma        \right)\left( T_{0i}^\gamma + T_{i|1}^\gamma \right)
\end{align*}}}
If we take $r_{ij|1}^{\alpha\beta}:= - \sum_{\rho=1}^l t_\rho \eta_{ij}^{\alpha\beta}$, and  $g_{i\alpha\beta|1}^\gamma:=- \sum_{\rho=1}^l t_\rho \tau_{i\alpha\beta}^\gamma$, then $(\ref{iv15})_1$ and $(\ref{iv16})_1$ holds. We check $(\ref{iv17})_1$. In fact,
\begin{align*}
\sum_{\gamma=1}^p r_{ik}^{\alpha \gamma 1} T_k^{ \gamma 1}  \equiv_1 T_i^{\alpha 1} \equiv_1 \sum_{\beta, \gamma=1}^p r_{ij}^{\alpha \beta 1} r_{jk}^{\beta \gamma 1} T_k^{\gamma 1} \Longrightarrow \sum_{\gamma=1}^p \left(r_{ik}^{\alpha \gamma 1} - \sum_{\beta=1}^p r_{ij}^{\alpha \beta 1} r_{jk}^{\beta \gamma 1} \right)\left( T_{0i}^\gamma + T_{i|1}^\gamma \right) \equiv_1 0\\
\Longrightarrow  \sum_{\gamma=1}^p \left(r_{ik}^{\alpha \gamma 1} - \sum_{\beta=1}^p r_{ij}^{\alpha \beta 1} r_{jk}^{\beta \gamma 1} \right)T_{0i}^\gamma \equiv_1 0 \Longrightarrow  r_{ik}^{\alpha \gamma 1} - \sum_{\beta=1}^p r_{ij}^{\alpha \beta 1} r_{jk}^{\beta \gamma 1}  \equiv_1 0
\end{align*}
We check $(\ref{iv20})_1$. In fact,
\begin{align*}
&\sum_{\gamma, \xi=1}^p g_{i\alpha\beta}^{\gamma 1} r_{ij}^{\gamma \xi 1} T_j^{\xi 1}\equiv_1 \sum_{\gamma=1}^p g_{i\alpha\beta}^{\gamma 1} T_i^{\gamma 1}\equiv_1 \left[ T_{i}^{\alpha 1} , T_{0i}^{\beta 1}   \right]\equiv_1 \left[ \sum_{\gamma=1}^p r_{ij}^{\alpha\gamma 1} T_j^{\gamma 1} , \sum_{\delta=1}^p r_{ij}^{\beta \delta 1} T_j^{\delta 1}      \right] \\
& \equiv_1 \sum_{\gamma, \delta=1}^p r_{ij}^{\alpha \gamma 1} T_j^{\gamma 1}\left( r_{ij}^{\beta \delta 1}  \right) T_j^{\delta 1} - \sum_{\gamma, \delta=1}^p r_{ij}^{\beta \delta 1} T_j^{\delta 1}\left( r_{ij}^{\alpha \gamma 1} \right) T_j^{\gamma 1} + \sum_{\gamma, \delta, \xi=1}^p r_{ij}^{\alpha \gamma1}r_{ij}^{\beta \delta 1} g_{i\gamma \delta }^{\xi 1} T_j^{\xi 1} \\
&\iff \sum_{\xi=1}^p \left( - \sum_{\gamma=1}^p g_{i\alpha\beta}^{\gamma 1} r_{ij}^{\gamma \xi 1} + \sum_{\gamma=1}^p   r_{ij}^{\alpha \gamma 1} T_i^{\gamma 1}\left( r_{ij}^{\beta \xi 1}  \right) - \sum_{ \delta=1}^p r_{ij}^{\beta \delta 1} T_i^{\delta 1}\left( r_{ij}^{\alpha \xi 1} \right)  + \sum_{\gamma, \delta=1}^p r_{ij}^{\alpha \gamma1}r_{ij}^{\beta \delta 1} g_{i\gamma \delta }^{\xi 1}   \right) \left( T_{0j}^{\xi } + T_{j|1}^\xi\right) \\
&\equiv_1  \sum_{\xi=1}^p \left( - \sum_{\gamma=1}^p g_{i\alpha\beta}^{\gamma 1} r_{ij}^{\gamma \xi 1} +   T_i^{\alpha 1} \left( r_{ij}^{\beta \xi 1}  \right) - T_i^{\beta 1}\left( r_{ij}^{\alpha \xi 1} \right)  + \sum_{\gamma, \delta=1}^p r_{ij}^{\alpha \gamma1}r_{ij}^{\beta \delta 1} g_{i\gamma \delta }^{\xi 1}   \right)  T_{0j}^{\xi } \\
&\iff - \sum_{\gamma=1}^p g_{i\alpha\beta}^{\gamma 1} r_{ij}^{\gamma \xi 1} +  T_i^{\alpha 1}\left( r_{ij}^{\beta \xi 1}  \right) - T_i^{\beta 1}\left( r_{ij}^{\alpha \xi 1} \right)  + \sum_{\gamma, \delta=1}^p r_{ij}^{\alpha \gamma1}r_{ij}^{\beta \delta 1} g_{i\gamma \delta }^{\xi 1} \equiv_1  0
\end{align*}
We check $(\ref{iv40})_1$. In fact,
{\small{\begin{align*}
0&=\left[ T_i^{\alpha 1}, \left[ T_i^{\beta 1}, T_i^{\gamma 1} \right] \right] - \left[ T_i^{\beta 1}, \left[ T_i^{\alpha 1}, T_i^{\gamma 1} \right] \right] + \left[ T_i^{\gamma1}, \left[ T_i^{\alpha 1} , T_i^{\beta 1}\right] \right] \\
&\equiv_1 \left[ T_i^{\alpha 1}, \sum_{\delta=1}^p g_{i\beta \gamma}^\delta T_i^{\delta 1}\right] - \left[ T_i^{\beta 1}, \sum_{\delta=1}^p g_{i\alpha \gamma}^{\delta 1} T_i^{\delta 1}\right] + \left[ T_i^{\gamma1}, \sum_{\delta=1}^p g_{i\alpha\beta}^{\delta 1} T_i^{\delta 1} \right] \\
&\equiv_1 \sum_{\delta=1}^p T_i^{\alpha 1}\left(g_{i\beta \gamma}^{\delta 1} \right) T_i^{\delta 1} + \sum_{\delta, \xi=1}^p g_{i\beta \gamma}^{\delta 1} g_{i\alpha \delta}^{\xi 1} T_i^{\xi 1} - \sum_{\delta=1}^p T_i^{\beta 1}\left(g_{i\alpha \gamma}^{\delta 1} \right) T_i^{\delta 1} - \sum_{\delta, \xi=1}^p g_{i\alpha \gamma}^{\delta 1} g_{i\beta \delta}^{\xi 1} T_i^{\xi 1} + \sum_{\delta=1}^p T_i^{\gamma 1}\left(g_{i\alpha \beta}^{\delta 1} \right) T_i^{\delta 1} + \sum_{\delta, \xi=1}^p g_{i\alpha \beta}^{\delta 1} g_{i\gamma \delta}^{\xi 1} T_i^{\xi 1} \\
&\equiv_1 \sum_{\delta=1}^p \left( T_i^{\alpha 1}\left( g_{i\beta \gamma}^{\delta 1} \right) + \sum_{\xi=1}^p g_{i\beta \gamma}^{\xi 1} g_{i\alpha \xi}^{\delta 1}  - T_i^{\beta 1}\left( g_{i\alpha \gamma}^{\delta 1} \right) - \sum_{\xi=1}^p g_{i\alpha \gamma}^{\xi 1} g_{i\beta \xi}^{\delta 1}  + T_i^{\gamma 1}\left( g_{i\alpha \beta}^{\delta 1} \right) - \sum_{\xi=1}^p g_{i\alpha \beta}^{\xi 1} g_{i\gamma \xi}^{\delta 1}   \right) \left( T_{0i}^{\delta}+ T_{i|1}^\delta \right) \\
&\equiv_1 \sum_{\delta=1}^p \left( T_i^{\alpha 1}\left( g_{i\beta \gamma}^{\delta 1} \right) + \sum_{\xi=1}^p g_{i\beta \gamma}^{\xi 1} g_{i\alpha \xi}^{\delta 1}  - T_i^{\beta 1}\left( g_{i\alpha \gamma}^{\delta 1} \right) - \sum_{\xi=1}^p g_{i\alpha \gamma}^{\xi 1} g_{i\beta \xi}^{\delta 1}  + T_i^{\gamma 1}\left( g_{i\alpha \beta}^{\delta 1} \right) - \sum_{\xi=1}^p g_{i\alpha \beta}^{\xi 1} g_{i\gamma \xi}^{\delta 1}   \right) \left( T_{0i}^{\delta} \right) \\
&\iff   T_i^{\alpha 1}\left( g_{i\beta \gamma}^{\delta 1} \right) + \sum_{\xi=1}^p g_{i\beta \gamma}^{\xi 1} g_{i\alpha \xi}^{\delta 1}  - T_i^{\beta 1}\left( g_{i\alpha \gamma}^{\delta 1} \right) - \sum_{\xi=1}^p g_{i\alpha \gamma}^{\xi 1} g_{i\beta \xi}^{\delta 1}  + T_i^{\gamma 1}\left( g_{i\alpha \beta}^{\delta 1} \right) - \sum_{\xi=1}^p g_{i\alpha \beta}^{\xi 1} g_{i\gamma \xi}^{\delta 1} \equiv_1 0
\end{align*}}}
 Hence the induction holds for $m=1$.
 
 Now we assume that we have already constructed $\varphi_i^m(z_i,t)=\left( \varphi_i^{1m}(z_i,t),... , \varphi_i^{\lambda m} (z_i,t) , ..., \varphi_i^{rm}(z_i,t) \right)$ and $T_i^{\alpha m}(w_i, z_i,t)$ of the form
\begin{align*}
T_i^{\alpha m}(w_i,z_i, t)= \sum_{\beta=1}^r T_i^{\alpha \beta m}(w_i,z_i,t)\frac{\partial}{\partial w_i^\beta} + \sum_{\gamma=1}^{d} T_i^{\alpha(r+\gamma)m}(w_i,z_i,t)\frac{\partial}{\partial z_i^\gamma}
\end{align*}
and $r_{ij}^{\alpha\beta m}(w_i,z_i,t)$ and $g_{i\alpha\beta}^{\gamma m}(w_i,z_i,t)$ satisfying $(\ref{iv13})_m-(\ref{iv40})_m$ such that $\left[ T_i^{\alpha m}(w_i,z_i,t), w_i^\lambda- \varphi_i^{\lambda m}(z_i,t)\right]$ is of the form
\begin{align}\label{ndd6}
\left[ T_i^{\alpha m}(w_i,z_i,t), w_i^\lambda - \varphi_i^{\lambda m}(z_i , t) \right] = \sum_{\eta=1}^r \left( w_i^\eta- \varphi_i^{\eta m}(z_i,t) \right) S_{i\eta}^{\alpha \lambda}(w_i,z_i) + Q_i^{\alpha\lambda m}(z_i,t) + \sum_{\beta=1}^r w_i^\beta P_{i\alpha\lambda}^\beta(w_i,z_i,t)
\end{align}
where the degree of $P_{i\alpha\lambda}^\beta(w_i,z_i,t)$ is at least $1$ in $t_1,..., t_l$. We note that we can rewrite the right hand side of $(\ref{ndd6})$ in the form $(\ref{ndd10})$. Then $(\ref{ndd6})$ becomes the following form:
\begin{align}
\left[T_i^{\alpha m}(w_i,z_i , t ), w_i^\lambda - \varphi_i^{\lambda m}(z_i,t)     \right]= \sum_{\eta=1}^r \left(w_i^\eta- \varphi_i^{\eta m}(z_i,t) \right) S_{i\eta}^{\alpha \lambda}(w_i,z_i) + K_i^{\alpha \lambda m}(z_i,t)  + \sum_{\beta=1}^r \left(w_i^\beta- \varphi_i^{\beta m}(z_i,t) \right)L_{i\alpha \lambda}^\beta(w_i,z_i,t)
\end{align}
where $K_i^{\alpha \lambda m}(z_i,t):=Q_i^{\alpha \lambda m}(z_i,t)+  \sum_{\beta=1}^r \varphi_i^{\beta m}(z_i,t)P_{i\alpha \lambda}^\beta \left(\varphi_i^m(z_i,t), z_i,t \right)$.

We set
\begin{align}
\psi_{ik}(z_k,t)&:\equiv_{m+1}  \varphi_i^m\left( g_{ik}\left( \varphi_k^m(z_k, t), z_k\right), t\right) - f_{ik}\left( \varphi_k^m(z_k,t), z_k \right) \label{nss9} \\
G_i^{\alpha \lambda}(z_i,t)&:\equiv_{m+1} \left[  T_i^\alpha(w_i,z_i,t), w_i^\lambda- \varphi_i^\lambda(z_i,t)            \right]|_{w_i=\varphi_i^m(z_i,t)}  ,\,\,\,\,\,\alpha=1,...,p,\,\,\,\lambda=1,...,r          \label{na2}       \\
\Gamma_{ij|m+1}^\alpha(t)           &:\equiv_{m+1} T_i^{\alpha m}(t)- \sum_{\beta=1}^p r_{ij}^{\alpha \beta m}(t) T_j^{\beta m}(t) \label{na8} \\
 \Pi_{i| m+1}^{\alpha \beta}(t)          &:\equiv_{m+1} \left[T_i^{\alpha m}(t), T_i^{\beta m}(t)\right]- \sum_{\gamma=1}^p g_{i\alpha\beta}^{\gamma m}(t) T_i^{\gamma m} (t) \label{na9} \\
 \lambda_{ijk|m+1}^{\alpha \gamma} &:\equiv_{m+1} r_{ik}^{\alpha\gamma m} - \sum_{\beta=1}^p r_{ij}^{\alpha\beta m} r_{jk}^{\beta m}  \label{nss10} \\
 \Psi_{ij|m+1}^{\alpha \beta \xi} &:\equiv_{m+1}  \sum_{\eta, \gamma=1}^p r_{ij}^{\alpha \eta m } r_{ij}^{\beta \gamma m } g_{j \eta\gamma}^{\xi m } + T_i^{\alpha m }\left( r_{ij}^{\beta \xi m } \right) - T_i^{\beta m} \left( r_{ij}^{\alpha\xi m} \right) - \sum_{\gamma=1}^p g_{i\alpha\beta}^{\gamma m} r_{ij}^{\gamma\xi m} 
 \end{align}
 \begin{align}
 N_{i| m+1}^{\alpha\beta \delta}  :\equiv_{m+1} \sum_{\gamma=1}^p g_{i\alpha\delta}^{\gamma m} g_{i\gamma\beta}^{\xi m}  - T_i^{\beta m} \left( g_{i\alpha \delta}^{\xi m} \right)  + \sum_{\gamma=1}^p g_{i\beta \delta}^{\gamma m}  g_{i\alpha \gamma}^{\xi m}  + T_i^{\alpha m } \left( g_{i\beta \delta}^{\xi m} \right) - \sum_{\gamma=1}^p g_{i\alpha\beta}^{\gamma m} g_{i\gamma \delta}^{\xi m} + T_i^{\xi m} \left(  g_{i\alpha\beta}^{\xi m} \right)
\end{align}
and we define $G_i\in \Gamma\left( U_i,  \mathscr{H}om_{\mathcal{O}_V}\left( \Theta_{\mathcal{F}_{V_0}}, \mathcal{N}_{V/W}  \right)  \right)$ by
\begin{align*}
G_i:\Gamma\left( U_i, \Theta_{\mathcal{F}_{V_0}}  \right) &\to \Gamma\left( U_i, \mathcal{N}_{V/W} \right) \\
                                                     V_{0i}^\alpha &\mapsto \left( G_i^{\alpha 1}(z_i,t),..., G_i^{\alpha r}(z_i,t)    \right)
\end{align*}
and we define $\Gamma_{ij}\in \Gamma\left( W_{ij}, \mathscr{H}om_{\mathcal{O}_W}\left( \Theta_{\mathcal{F}_0}, \frac{\Theta_W}{\Theta_{\mathcal{F}_0}}      \right)    \right)$ by
\begin{align*}
\Gamma_{ij}: \Gamma\left( W_{ij}, \Theta_{\mathcal{F}_0}   \right) &\to \Gamma\left( W_{ij}, \frac{\Theta_W}{\Theta_{\mathcal{F}_0}} \right) \\
                                     T_{0i}^\alpha &\mapsto  \overline{\Gamma_{ij|m+1}^{\alpha} }
\end{align*}
and we define $\Pi_{i}\in \Gamma\left( W_i, \mathscr{H}om_{\mathcal{O}_W}\left( \bigwedge^2 \Theta_{\mathcal{F}_0}, \frac{\Theta_W}{\Theta_{\mathcal{F}_0}}  \right)   \right)$ by
\begin{align*}
\Pi_{i}^{\alpha\beta}: \Gamma\left( W_i, \bigwedge^2 \Theta_{\mathcal{F}_0} \right) &\to \Gamma\left( W_i, \frac{\Theta_W}{\Theta_{\mathcal{F}_0}} \right)\\
                                             T_{0i}^\alpha \wedge T_{0i}^\beta &\mapsto  \overline{\Pi_{i|m+1}^{\alpha\beta}}
\end{align*}
We claim that $\left\{  \left( - \Gamma_{ik}   , \left( \psi_{ik}^1(z_k,t),..., \psi_{ik}^r ( z_k,t)       \right) \right) \right\} \bigoplus  \left\{  \left( \Pi_i , G_i \right)\right\}$ defines a $1$-cocycle in the following \v Cech resolution of $\left(V, \Theta_{\mathcal{F}_0}\right)^\bullet$:
{\tiny{\begin{center}
$\begin{CD}
\cdots \\
@AE_3AA \\
C^0\left(\mathcal{U},  \mathscr{H}om_{\mathcal{O}_W}\left(\bigwedge^3 \Theta_{\mathcal{F}_0}, \frac{\Theta_W}{\Theta_{\mathcal{F}_0}} \right)\bigoplus i_* \mathscr{H}om_{\mathcal{O}_V}\left( \bigwedge^2 \Theta_{\mathcal{F}_{V_0}}, \mathcal{N}_{V/W}  \right) \right) @> \delta>> \cdots \\
@AE_2AA @AE_2AA \\
C^0\left( \mathcal{U}, \mathscr{H}om_{\mathcal{O}_W} \left( \bigwedge^2 \Theta_{\mathcal{F}_0}, \frac{\Theta_W}{\Theta_{\mathcal{F}_0}} \right) \bigoplus i_*\mathscr{H}om_{\mathcal{O}_V}\left( \Theta_{\mathcal{F}_{V_0}}, \mathcal{N}_{V/W} \right) \right) @>-\delta>> C^0\left( \mathcal{U}, \mathscr{H}om_{\mathcal{O}_W} \left( \bigwedge^2 \Theta_{\mathcal{F}_0}, \frac{\Theta_W}{\Theta_{\mathcal{F}_0}} \right) \bigoplus i_*\mathscr{H}om_{\mathcal{O}_V}\left( \Theta_{\mathcal{F}_{V_0}}, \mathcal{N}_{V/W} \right) \right) @>\delta>>  \\
@A E_1 AA @AE_1AA  \\
C^0\left( \mathcal{U},  \mathscr{H}om_{\mathcal{O}_W} \left( \Theta_{\mathcal{F}_0}, \frac{\Theta_W}{\Theta_{\mathcal{F}_0}} \right) \bigoplus  i_* \mathcal{N}_{V/W}    \right) @>\delta>> C^1\left( \mathcal{U},  \mathscr{H}om_{\mathcal{O}_W} \left( \Theta_{\mathcal{F}_0}, \frac{\Theta_W}{\Theta_{\mathcal{F}_0}} \right) \bigoplus  i_* \mathcal{N}_{V/W}    \right) @>-\delta>> 
\end{CD}$
\end{center}}}
In fact, by defining $\psi_{ik}(z,t)=\psi_{ik}(z_k,t)$ for $(0,z_k)\in U_k\cap U_i$, we have the equality (see \cite{Kod62} p.152-153)
\begin{align}
\psi_{ik}(z,t)= \psi_{ik}(z,t) + F_{ij}\cdot \psi_{jk}(z,t) , \,\,\,\,\,\textnormal{for}\,\,\, z\in U_i\cap U_j \cap U_k.
\end{align}
We note that
\begin{align*}
\left(\Gamma_{ij}-\Gamma_{ik}+ \Gamma_{jk}\right)\left(T_{0i}^\alpha\right) & \equiv_{m+1} T_i^{\alpha m} - \sum_{\beta=1}^p r_{ij}^{\alpha\beta  m} T_j^{\beta m} - T_i^{\alpha m} + \sum_{\gamma=1}^p r_{ik}^{\alpha \gamma m} T_k^{\beta m}  + \sum_{\beta=1}^p r_{ij}^{\alpha\beta m}\left( T_j^{\beta m}- \sum_{\gamma=1}^p r_{jk}^{\beta \gamma m} T_k^{\gamma m}     \right) \\
&\equiv_{m+1} \sum_{\beta=1}^p\left( r_{ik}^{\alpha \gamma m}- \sum_{ \gamma=1}^p r_{ij}^{\alpha \beta m} r_{jk}^{\beta \gamma m}   \right) T_k^{\gamma m} \equiv_{m+1} \sum_{\gamma=1}^p \lambda_{ijk|m+1}^{\alpha \gamma} T_{0k}^\gamma \in \Gamma\left( W_{ijk}, \Theta_{\mathcal{F}_0} \right)
\end{align*}
This implies that $-\delta\left( \left\{ \left(- \Gamma_{ik}, \psi_{ik}(z,t) \right) \right\}\right)=0$. 

We note that 
\begin{align*}
&\left[ \Pi_{i|m+1}^{\alpha \beta}, w_i^\lambda \right] \equiv_{m+1} \left[ \Pi_{i|m+1}^{\alpha\beta}, w_i^\lambda- \varphi_i^{\lambda m}(z_i,t)\right] \\
&\equiv_{m+1}\left[ T_i^{\alpha m}, \left[ T_i^{\beta m}, w_i^\lambda - \varphi_i^{\lambda m}(z_i,t) \right] \right] - \left[ T_i^{\beta m}, \left[ T_i^{\alpha m}, w_i^\lambda- \varphi_i^{\lambda m}(z_i,t) \right] \right]  - \sum_{\gamma=1}^p g_{i\alpha\beta}^{\gamma m}\left[ T_i^{\gamma m} , w_i^\lambda - \varphi_i^{\lambda m}(z_i,t) \right]
\end{align*}
Then as in $(\ref{nd12})$ in the proof of Theorem \ref{nd6}, we have
\begin{align*}
-\left[ \Pi_{i|m+1}^{\alpha \beta}, w_i^\lambda \right] |_{w_i=0}  + \sum_{\eta=1}^r G_i^{\alpha \eta}(z_i,t) S_{i\eta}^{\beta \lambda}(0,z_i)+\left[ V_{0i}^\alpha, G_i^{\beta \lambda}\right] - \sum_{\eta=1}^r G_i^{\beta \eta}(z_i,t) S_{i\eta}^{\alpha \lambda}(0,z_i)- \left[ V_{0i}^\beta, G_i^{\alpha \lambda} \right] - \sum_{\gamma=1}^p g_{0i\alpha\beta}^{\gamma} G_i^{\gamma \lambda} =0
\end{align*}
and we recall from Part I that we have $D_2\left( \Pi_i \right)=0$, i.e.
\begin{align*}
\left[ T_{0i}^\alpha, \Pi_{i|m+1}^{\beta \gamma} \right] - \left[ T_{0i}^\beta, \Pi_{i|m+1}^{\alpha \gamma}\right] + \left[ T_{0i}^\gamma, \Pi_{i|m+1}^{\alpha\beta} \right] + \sum_{\delta=1}^p g_{0i\alpha \gamma}^\delta \Pi_{i|m+1}^{\gamma\beta} + \sum_{\delta=1}^p g_{0i\beta \gamma}^\delta \Pi_{i|m+1}^{\alpha \delta} - \sum_{\delta=1}^p g_{0i\alpha\beta}^\delta \Pi_{i|m+1}^{\delta \gamma} = - \sum_{\xi=1}^p N_{i|m+1}^{\alpha \beta \gamma \xi} T_{0i}^\xi
\end{align*}
This implies that $E_2\left(  \Pi_i, G_i \right)=0$. 

We note that as in $(\ref{nd16})$ in the proof of Theorem \ref{nd6} we have
{\small{\begin{align} \label{ndd7}
&\left[ T_i^{\alpha m}, f_{ik}^\lambda(w_k, z_k) - \varphi_i^{\lambda m}(g_{ik}(w_k,z_k),t)\right]|_{w_k=\varphi_k^m(z_k,t)} + \left[ T_i^{\alpha m}, \psi_{ik}^\lambda(z_k,t)\right]|_{w_k=0}\\
&\equiv_{m+1} \left[ T_i^{\alpha m}, \sum_{\gamma=1}^r \left( w_k^\gamma - \varphi_k^{\gamma m}(z_k,t)\right) B_{k\lambda}^\gamma(w_k,z_k,t)\right] |_{w_k=\varphi_k^m(z_k,t)}  \notag \\
&\equiv_{m+1}\sum_{\beta=1}^p r_{ik}^{\alpha\beta m}\left[ T_k^{\beta m}, \sum_{\gamma=1}^r\left( w_k^\gamma - \varphi_k^{\gamma m}(z_k,t) \right) B_{k\lambda}^\gamma(w_k, z_k, t) \right]|_{w_k=\varphi_k^m(z_k,t)} + \left[ \Gamma_{ik|m+1}^\alpha , \sum_{\gamma=1}^r \left( w_k^\gamma - \varphi_k^{\gamma m}(z_k,t) \right) B_{k\lambda}^\gamma(w_k,z_k,t)\right] |_{w_k=\varphi_k^m(z_k,t)} \notag \\
&\equiv_{m+1} \sum_{\beta=1}^p \sum_{\gamma=1}^r r_{0ik}^{\alpha\beta} G_k^{\beta \gamma}(z_k,t) \cdot F_{ik\gamma}^\lambda(0,z_k) + \sum_{\gamma=1}^r \left[ \Gamma_{ik|m+1}^\alpha,  w_k^\gamma \right]|_{w_k=0} \cdot F_{ik\gamma}^\lambda(0,z_k)\notag \\
&\equiv_{m+1}  \sum_{\beta=1}^p \sum_{\gamma=1}^r r_{0ik}^{\alpha\beta} G_k^{\beta \gamma}(z_k,t) \cdot F_{ik\gamma}^\lambda(0,z_k) + \left[ \Gamma_{ik|m+1}^\alpha,  w_i^\lambda \right]|_{w_i=0} \notag
\end{align}}}
and as in $(\ref{nd15})$ in the proof of Theorem \ref{nd6} we have
\begin{align} \label{ndd8}
&\left[ T_i^\alpha(w_i,z_i), f_{ik}^\lambda(w_k, z_k)- \varphi_i^{\lambda m}\left(g_{ik}(w_k, z_k),t \right) \right] |_{w_k=\varphi_k^m(z_k,t)} + \left[ T_i^{\alpha m}, \psi_{ik}^\lambda(z_k,t) \right] |_{w_k=0} \\
& \equiv_{m+1}- \sum_{\eta=1}^r \psi_{ik}^\eta(z_k,t) S_{i\eta}^{\alpha \lambda}(0,z_i) + G_i^{\alpha \lambda}(z_i,t) +  \left[ T_{0i}^\alpha, \psi_{ik}^\lambda(z_k,t) \right]|_{w_k=0}  \notag
\end{align}
Then from $(\ref{ndd7})$ and $(\ref{ndd8})$ we obtain
\begin{align*}
- \left[ \Gamma_{ik|m+1}^\alpha, w_i^\lambda \right]|_{w_i=0} + G_i^{\alpha\lambda}(z_i,t) - \sum_{\beta=1}^p \sum_{\gamma=1}^r r_{0ik}^{\alpha\beta} G_k^{\beta \gamma}(z_k,t)\cdot F_{ik\gamma}^\lambda(0, z_k) + \left[ V_{0i}^\alpha, \psi_{ik}^{\lambda}(z_k,t)\right] - \sum_{\eta=1}^r \psi_{ik}^\eta(z_k,t) S_{i\eta}^{\alpha \lambda}(0,z_i) = 0
\end{align*}

On the other hand, we recall from Part I that $D_1\left( \left\{ -\Gamma_{ik} \right\}\right) -\delta\left( \left\{\Pi_i \right\} \right)=0$, i.e.
{\Small{\begin{align*}
\Pi_{i|m+1}^{\alpha\beta} - \sum_{\eta, \xi=1}^p r_{0ij}^{\alpha \eta} r_{0ij}^{\beta \xi} \Pi_{j|m+1}^{\eta \xi} = \left[ \Gamma_{ij|m+1}^\alpha, T_{0i}^\beta \right] + \left[ T_{0i}^\alpha, \Gamma_{ij|m+1}^{\beta} \right] - \sum_{\gamma=1}^p g_{0i\alpha\beta}^\gamma \Gamma_{ij|m+1}^\gamma + \sum_{\xi=1}^p \left( \Psi_{ij|m+1}^{\alpha \beta \xi} - \Gamma_{ij|m+1}^\alpha\left( r_{0ij}^{\beta \xi} \right) + \Gamma_{ij|m+1}^\beta \left( r_{0ij}^{\alpha \xi}  \right)    \right) T_{0j}^\xi
\end{align*}}}
This implies that $-\delta\left(\left\{ \left( \Pi_i, G_i \right) \right\} \right) +E_1\left( \left\{\left( - \Gamma_{ik}, \psi_{ik}(z_k,t) \right) \right\}\right) =0$. This proves the claim. We call $\Pi_{m+1}(t):= \left\{ \Pi_i \right\}, G_{m+1}(t)=\left\{ G_i \right\}, \Gamma_{m+1}(t):= \left\{ - \Gamma_{ik} \right\}$ and $\psi_{m+1}(t):= \left\{\left( \psi_{ik}^1(z_k,t),..., \psi_{ik}^r(z_k,t) \right) \right\}$ the $m$-th obstruction. We see that the coefficient of $\left( \Pi_{m+1}(t), G_{m+1}(t), -\Gamma_{m+1}(t) , \psi_{m+1}(t) \right)$ in $t_1,...,t_l$ lies in $\mathbb{H}^1\left( W, \left( V , \Theta_{\mathcal{F}_0} \right)^\bullet \right)$.

By hypothesis the cohomology group $\mathbb{H}^1\left( W, \left( V , \Theta_{\mathcal{F}_0} \right)^\bullet \right)$ vanishes. Therefore there exist $\varphi_{i|m+1}(z_i,t)= \left(\varphi_{i|m+1}^1(z_i,t),..., \varphi_{i|m+1}^r(z_i, t) \right)\in \Gamma\left( U_i, \mathcal{N}_{V/W} \right)\cong \bigoplus^r \Gamma\left(U_i, \mathcal{O}_V \right)$ and $T_{i|m+1}\in \Gamma\left( W_i, \mathscr{H}om_{\mathcal{O}_W}\left( \Theta_{\mathcal{F}_0}, \frac{\Theta_W}{\Theta_{\mathcal{F}_0}} \right)    \right)$ defined by
\begin{align*}
T_{i|m+1}:\Gamma\left( W_i, \Theta_{\mathcal{F}_0} \right) &\to \Gamma\left(  W_i, \frac{\Theta_W}{\Theta_{\mathcal{F}_0}}   \right) \\
                                                    T_{0i}^\alpha &\mapsto \overline{T_{i|m+1}^\alpha  }
\end{align*}
with $T_{i|m+1}\in \Gamma \left(W_i, \Theta_W \right)$, and $A_{ik|m+1}^{\alpha\beta}\in \Gamma\left( W_{ij}, \mathcal{O}_W \right)$ and $B_{i\alpha\beta|m+1}^\gamma \in \Gamma\left(W_i, \mathcal{O}_W \right)$ such that
\begin{align*}
\psi_{ik}(z,t)= F_{ik}(z)\cdot \varphi_{k|m+1}(z,t)- \varphi_{i|m+1}(z,t)
\end{align*}
\begin{align*}
G_i^{\alpha \lambda}(z_i,t)= \left[ T_{i|m+1}^\alpha   , w_i^\lambda \right]|_{w_i=0} + \left[ V_{0i}^\alpha, \varphi_{i|m+1}^\lambda\right]- \sum_{\eta=1}^r \varphi_{i|m+1}^\eta(z_i,t) S_{i\eta}^{\alpha \lambda}(0,z_i)\\
\left[ T_{0i}^\alpha, T_{i|m+1}^\beta\right] - \left[ T_{0i}^\beta, T_{i|m+1}^\alpha\right]- \sum_{\gamma=1}^p g_{0i\alpha\beta}^\gamma T_{i|m+1}^\gamma= \Pi_{i|m+1}^{\alpha\beta}+\sum_{\gamma=1}^p B_{i\alpha\beta | m+1}^\gamma T_{0i}^\gamma
\end{align*}
\begin{align*}
\sum_{\beta=1}^p r_{0ik}^{\alpha\beta} T_{k|m+1}^\beta -  T_{i|m+1}^\alpha =  -\Gamma_{ik|m+1}+\sum_{\beta=1}^p A_{ik|m+1}^{\alpha\beta} T_{0k}^\beta
\end{align*}
We set $\varphi_i^{\lambda(m+1)}(z_i,t)=\varphi_i^{\lambda m}(z_i,t) + \varphi_{i|m+1}^\lambda(z_i,t)$ for $\lambda=1,...,r$. Then we can show $(\ref{iv13})_{m+1}$ (for the detail, see \cite{Kod62} p.154). On the other hand, we note that we can write
\begin{align*}
G_i^{\alpha \lambda}(z_i,t)= \left[ T_{i|m+1}^\alpha, w_i^\lambda \right] + \left[ T_{0i}^\alpha, \varphi_{i|m+1}^\lambda \right] - \sum_{\eta=1}^r \varphi_{i|m+1}^\eta(z_i,t) S_{i\eta}^{\alpha \lambda}(w_i,z_i) + \sum_{\beta=1}^r w_i^\beta R_{i\alpha \lambda}^\beta (w_i, z_i, t)
\end{align*}
where the degree of $R_{i\alpha \lambda}^\beta (w_i, z_i, t)$ is $m+1$ in $t_1,..., t_l$. Let $\left[ T_i^{\alpha m}- T_{0i}^\alpha, - \varphi_{i|m+1}^\lambda(z_i,t) \right] - \left[ T_{i|m+1}^\alpha, -\varphi_i^{\lambda m} - \varphi_{i|m+1}^{\lambda }   \right]= H_i^{\alpha \lambda m}(z_i,t) + \sum_{\beta=1}^r w_i^\beta M_{i\alpha \lambda}^\beta(w_i,z_i,t)$, where $H_i^{\alpha \lambda m}(z_i,t)$ and $M_{i\alpha\lambda }^\beta(w_i,z_i,t)$ are at least $m+2$ in $t_1,..., t_l$. Then from $(\ref{ndd6})$ we have
\begin{align*}
&\left[ T_i^{\alpha m} - T_{i|m+1}^\alpha, w_i^\lambda - \varphi_i^{\lambda m}(z_i,t)- \varphi_{i | m+1}^\lambda(z_i,t) \right]\\
&= \left[ T_i^{\alpha m}, w_i^\lambda - \varphi_i^{\lambda m}(z_i,t) \right] + \left[ T_i^{\alpha m} - T_{0i}^\alpha , -\varphi_{i|m+1}^\alpha\right] - \left[ T_{0i}^\alpha, \varphi_{i|m+1}^\alpha\right] - \left[ T_{i|m+1}^\alpha, w_i^\lambda \right] - \left[ T_{i|m+1}^\alpha,  - \varphi_i^{\lambda m} - \varphi_{i|m+1}^\lambda \right]  \\
&= \sum_{\eta=1}^r\left( w_i^\eta- \varphi_i^{\eta m}(z_i,t) - \varphi_{i|m+1}^\eta(z_i,t)     \right) S_{i\eta}^{\alpha \lambda}(w_i,z_i) + Q_i^{\alpha \lambda m}(z_i,t) - G_i^{\alpha\lambda} (z_i,t) + H_i^{\alpha \lambda m}(z_i,t) \\
&+ \sum_{\beta=1}^r w_i^\beta \left( P_{i\alpha\lambda}^\beta(w_i,z_i,t)  + R_{i\alpha\lambda}^\beta(w_i,z_i,t) + M_{i\alpha \lambda}^\beta ( w_i, z_i, t)    \right)
\end{align*}

We set $T_i^{\alpha(m+1)}:= T_i^{\alpha m} - T_{i|m+1}^\alpha$. Then we show $(\ref{iv14})_{m+1}$. In fact,
\begin{align*}
&\left[ T_i^{\alpha (m+1)}, w_i^{\lambda}- \varphi_i^{\lambda(m+1)}(z_i,t)\right]|_{w_i=\varphi_i^{m+1}(z_i,t)}\\
&\equiv_{m+1}   Q_i^{\alpha \lambda}(z_i,t) - G_i^{\alpha \lambda}(z_i,t)  + \sum_{\beta=1}^r \varphi_i^{\alpha m}(z_i,t) P_{i\alpha\lambda}^\beta\left( \varphi_i^m(z_i,t),z_i,t)  \right) \equiv_{m+1} K_i^{\alpha \lambda m}(z_i,t)- G_i^{\alpha \lambda}(z_i,t) \equiv_{m+1} 0
\end{align*}

We show $(\ref{iv15})_{m+1}$. In fact, if we set $r_{ik}^{\alpha\beta (m+1)}:= r_{ik}^{\alpha\beta m} + A_{ik|m+1}^{\alpha\beta}$, then we have
\begin{align*}
&T_i^{\alpha m } - \sum_{\beta=1}^p r_{ik}^{\alpha \beta m} T_k^{\beta m} \equiv_{m+1} \Gamma_{ik|m+1}^\alpha \equiv_{m+1} - \sum_{\beta=1}^p r_{ik}^{\alpha \beta m} T_{k|m+1}^\beta + T_{i|m+1}^\alpha + \sum_{\beta=1}^p A_{ik|m+1}^{\alpha\beta} T_k^{\beta m}\\
&\Longrightarrow T_i^{\alpha m} - T_{i|m+1}^\alpha  - \sum_{\beta=1}^p \left( r_{ik}^{\alpha \beta m}+ A_{ik|m+1}^{\alpha\beta}    \right)\left( T_k^{\beta m} - T_{k|m+1}^\beta    \right)\equiv_{m+1} 0 \Longrightarrow  T_i^{\alpha(m+1)}= \sum_{\beta=1}^p r_{ij}^{\alpha\beta(m+1)} T_j^{\beta(m+1)}
\end{align*}

We show $(\ref{iv16})_{m+1}$. In fact, if we set $g_{i\alpha\beta}^{\gamma (m+1)} = g_{i\alpha\beta}^{\gamma m} - B_{i\alpha\beta |m+1}^\gamma$, then we have
\begin{align*}
&\left[ T_i^{\alpha m}- T_{i|m+1}^\alpha, T_i^{\beta m} -  T_{i|m+1}^\beta \right]  \equiv_{m+1}  \Pi_{i|m+1}^{\alpha\beta} + \sum_{\gamma=1}^p g_{i\alpha\beta}^{\gamma m} T_i^{\gamma m} - \left[ T_{0i}^\alpha , T_{i|m+1}^\beta \right] + \left[ T_{0i}^\beta, T_{i|m+1}^{\alpha}   \right] \\
&\equiv_{m+1} \sum_{\gamma=1}^p \left( g_{i\alpha\beta}^{\gamma m} - B_{i\alpha\beta |m+1}^\gamma   \right)\left( T_i^{\gamma m} - T_{i|m+1}^\gamma  \right) \Longrightarrow \left[ T_i^{\alpha(m+1)}, T_i^{\beta(m+1)}\right]= \sum_{\gamma=1}^p g_{i\alpha\beta}^{\gamma(m+1)} T_i^{\gamma(m+1)}
\end{align*}

We check $(\ref{iv17})_{m+1}$. In fact, first we note that
\begin{align}
&r_{ik}^{\alpha\gamma (m+1)}\equiv_{m+1} \sum_{\beta=1}^p r_{ij}^{\alpha\beta (m+1)}  r_{jk}^{\beta \gamma (m+1)} \notag \\
&\iff r_{ik}^{\alpha \gamma m}+ A_{ik|m+1}^{\alpha \gamma} \equiv_{m+1} \sum_{\beta=1}^p \left( r_{ij}^{\alpha\beta m} + A_{ij|m+1}^{\alpha \beta}  \right) \left( r_{jk}^{\beta \gamma m} + A_{jk|m+1}^{\beta \gamma}    \right) \notag \\
&\iff \lambda_{ijk|m+1}^{\alpha\gamma} = - A_{ik|m+1}^{\alpha \gamma} + \sum_{\beta=1}^p r_{0ij}^{\alpha\beta} A_{jk|m+1}^{\beta \gamma} + \sum_{\beta=1}^p A_{ij|m+1}^{\alpha \beta} r_{0jk}^{\beta \gamma}, \label{ndd11}
\end{align}
so that we have to show $(\ref{ndd11})$ which follows from the following equality
\begin{align*}
&\sum_{\gamma=1}^p \lambda_{ijk|m+1}^{\alpha \gamma} T_{0k}^\gamma = \Gamma_{ij|m+1}^\alpha - \Gamma_{ik|m+1}^\alpha + \sum_{\beta=1}^p r_{0ij}^{\alpha\beta} \Gamma_{jk|m+1}^\beta\\
&= \sum_{\beta=1}^p A_{ij|m+1}^{\alpha \beta} T_{0j}^\beta + T_{i|m+1}^\alpha - \sum_{\beta=1}^p r_{0ij}^{\alpha\beta} T_{j|m+1}^\beta - \sum_{\gamma=1}^p A_{ik|m+1}^\alpha T_{0k}^\gamma - T_{i|m+1}^\alpha + \sum_{\gamma=1}^p r_{0ik}^{\alpha \gamma} T_{k|m+1}^\gamma \\
& + \sum_{\beta=1}^p r_{0ij}^{\alpha\beta}\left(\sum_{\gamma=1}^p A_{jk|m+1}^{\beta \gamma} T_{0k}^\gamma + T_{j|m+1}^\beta - \sum_{\gamma=1}^p r_{0jk}^{\beta \gamma} T_{k|m+1}^\gamma \right) \\
&= \sum_{\beta, \gamma=1}^p A_{ij|m+1}^{\alpha \beta} r_{0jk}^{\beta \gamma} T_{0k}^\gamma - \sum_{\gamma=1}^p A_{ik|m+1}^\alpha T_{0k}^\gamma +  \sum_{\beta , \gamma =1}^p r_{0ij}^{\alpha \beta} A_{jk|m+1}^{\beta \gamma} T_{0k}^\gamma
\end{align*}

We check $(\ref{iv20})_{m+1}$. In fact, first we note that
\begin{align}
 \sum_{\eta, \gamma=1}^p & \left( r_{ij}^{\alpha \eta m } + A_{ij|m+1}^{\alpha \eta} \right)\left( r_{ij}^{\beta \gamma m } + A_{ij|m+1}^{\beta \gamma} \right) \left(g_{j \eta\gamma}^{\xi m } - B_{j\eta \gamma |m+1}^\xi  \right)+ \left( T_i^{\alpha m } - T_{i|m+1}^\alpha  \right)\left( r_{ij}^{\beta \xi m } + A_{ij|m+1}^{\beta \xi} \right) \notag \\
 - &\left( T_i^{\beta m} - T_{i|m+1}^\beta \right) \left( r_{ij}^{\alpha\xi m} + A_{ij|m+1}^{\alpha \xi}\right) - \sum_{\gamma=1}^p \left( g_{i\alpha\beta}^{\gamma m}- B_{i\alpha\beta|m+1}^\gamma \right) \left( r_{ij}^{\gamma\xi m} + A_{ij|m+1}^{\gamma \xi} \right) \equiv_{m+1} 0 \notag\\
 \iff - \Psi_{ij}^{\alpha \beta \xi}&= \sum_{\eta, \gamma=1}^p r_{0ij}^{\alpha \eta} A_{ij|m+1}^{\beta \gamma} g_{0j\eta \gamma}^{\xi m} + \sum_{\eta, \gamma=1}^p  A_{ij|m+1}^{\alpha \eta} r_{0ij}^{\beta \gamma} g_{0j\eta \gamma}^\xi - \sum_{\eta, \gamma=1}^p r_{0ij}^{\alpha \eta} r_{0ij}^{\beta \gamma} B_{j\eta\gamma|m+1}^\xi + T_{0i}^\alpha\left( A_{ij|m+1}^{\beta \xi} \right) - T_{i|m+1}^\alpha \left( r_{0ij}^{\beta \xi} \right) \label{ndd12} \\
 &- T_{0i}^\beta \left( A_{ij|m+1}^{\alpha \xi} \right) + T_{i|m+1}^\beta\left( r_{0ij}^{\alpha \xi} \right) - \sum_{\gamma=1}^p g_{0i\alpha\beta}^\gamma A_{ij|m+1}^{\gamma \xi} + \sum_{\gamma=1}^p B_{i\alpha\beta |m+1}^{\gamma} r_{0ij}^{\gamma \xi}, \notag
 \end{align}
so that we have to show $(\ref{ndd12})$ which follows from the following equality
{\small{ \begin{align*}
 &- \sum_{\xi=1}^p \Psi_{ij|m+1}^{\alpha \beta \xi} T_{0j}^\xi\\
 &=-\Pi_{i|m+1}^{\alpha\beta} + \sum_{\eta, \xi=1}^p r_{0ij}^{\alpha \eta} r_{0ij}^{\beta \xi} \Pi_{j|m+1}^{\eta \xi} + \left[ \Gamma_{ij|m+1}^\alpha, T_{0i}^\beta \right] + \left[ T_{0i}^\alpha, \Gamma_{ij|m+1}^{\beta} \right] - \sum_{\gamma=1}^p g_{0i\alpha\beta}^\gamma \Gamma_{ij|m+1}^\gamma + \sum_{\xi=1}^p \left( - \Gamma_{ij|m+1}^\alpha\left( r_{0ij}^{\beta \xi} \right) + \Gamma_{ij|m+1}^\beta \left( r_{0ij}^{\alpha \xi}  \right)    \right) T_{0j}^\xi\\
 &= -\Pi_{i|m+1}^{\alpha\beta} + \sum_{\eta, \xi=1}^p r_{0ij}^{\alpha \eta} r_{0ij}^{\beta \xi} \Pi_{j|m+1}^{\eta \xi} + \sum_{\xi=1}^p r_{0ij}^{\beta \xi} \left[ \Gamma_{ij|m+1}^\alpha, T_{0j}^\xi \right] + \sum_{\xi=1}^p r_{0ij}^{\alpha \xi} \left[ T_{0j}^\xi, \Gamma_{ij|m+1}^{\beta} \right] - \sum_{\gamma=1}^p g_{0i\alpha\beta}^\gamma \Gamma_{ij|m+1}^\gamma \\
 &= - \left[ T_{0i}^\alpha, T_{i|m+1}^\beta \right] + \left[ T_{0i}^\beta, T_{i|m+1}^\alpha \right] + \sum_{\gamma=1}^p g_{0i\alpha \beta}^\gamma T_{i|m+1}^\gamma + \sum_{\gamma=1}^p B_{i\alpha\beta |m+1}^\gamma T_{0i}^\gamma\\
 &+ \sum_{\eta, \xi=1}^p r_{0ij}^{\alpha \eta} r_{0ij}^{\beta \xi} \left(  \left[ T_{0j}^\eta, T_{j|m+1}^\xi \right] - \left[ T_{0j}^\xi, T_{j|m+1}^\eta \right] - \sum_{\gamma=1}^p g_{0j\eta \xi}^\gamma T_{j|m+1}^\gamma-  \sum_{\gamma=1}^p B_{j\eta\xi |m+1}^\gamma T_{0j}^\gamma\right)\\
 &+ \sum_{\xi=1}^p r_{0ij}^{\beta \xi} \left[ T_{i|m+1}^\alpha - \sum_{\gamma=1}^p r_{0ij}^{\alpha \gamma} T_{j|m+1}^\gamma + \sum_{\gamma=1}^p A_{ij|m+1}^{\alpha \gamma} T_{0j}^\gamma     , T_{0j}^\xi  \right] + \sum_{\xi=1}^p r_{0ij}^{\alpha \xi} \left[ T_{0j}^\xi, T_{i|m+1}^\beta - \sum_{\gamma=1}^p r_{0ij}^{\beta \gamma} T_{j|m+1}^\gamma + \sum_{\gamma=1}^p A_{ij|m+1}^{\beta \gamma} T_{0j}^\gamma    \right]\\
 &- \sum_{\xi=1}^p g_{0i\alpha\beta}^\xi \left(T_{i|m+1}^\xi - \sum_{\gamma=1}^p r_{0ij}^{\xi \gamma} T_{j|m+1}^\gamma + \sum_{\gamma=1}^p A_{ij|m+1}^{\xi \gamma} T_{0j}^\gamma     \right)
 \end{align*}}}
 
We check $(\ref{iv40})_{m+1}$. In fact, first we note that
{\small{\begin{align}
\sum_{\gamma=1}^p \left(g_{i\alpha\delta}^{\gamma m} - B_{i\alpha\beta|m+1}^\gamma \right)&\left( g_{i\gamma\beta}^{\xi m} - B_{i\gamma \beta|m+1}^\xi\right)  - \left(T_i^{\beta m} - T_{i|m+1}^\beta   \right) \left( g_{i\alpha \delta}^{\xi m} - B_{i\alpha \delta |m+1}^{\xi} \right) + \sum_{\gamma=1}^p \left( g_{i\beta \delta}^{\gamma m}   - B_{i\beta \delta|m+1}^\gamma \right)\left( g_{i\alpha \gamma}^{\xi m} - B_{i\alpha \gamma|m+1}^\xi\right) \notag \\
+ \left( T_i^{\alpha m } - T_{i|m+1}^\alpha \right) &\left( g_{i\beta \delta}^{\xi m} - B_{i\beta \delta|m+1}^\xi \right) - \sum_{\gamma=1}^p \left( g_{i\alpha\beta}^{\gamma m} - B_{i\alpha\beta|m+1}^\gamma \right) \left(g_{i\gamma \delta}^{\xi m} - B_{i\gamma\delta|m+1}^\xi\right) + \left( T_i^{\delta m} - T_{i|m+1}^\delta \right) \left(  g_{i\alpha\beta}^{\xi m}  - B_{i\alpha \beta|m+1}^\xi \right) \equiv_{m+1} 0 \notag \\
\iff -N_{i|m+1}^{\alpha \beta \delta}&= -\sum_{\gamma=1}^p g_{0i\alpha \delta}^\gamma B_{i\gamma\beta|m+1}^\xi - \sum_{\gamma=1}^p B_{i\alpha\beta |m+1}^\gamma g_{0i\gamma \beta}^\xi + T_{0i}^\beta\left( B_{i\alpha \delta |m+1}^\xi\right) + T_{i|m+1}^\beta \left( g_{0i\alpha \delta}^\xi \right) \label{nd13} \\
& - \sum_{\gamma=1}^p g_{0i\beta \delta}^\gamma B_{i\alpha \gamma |m+1}^\xi - \sum_{\gamma=1}^p B_{i\beta \delta |m+1}^\gamma g_{0i\alpha \gamma}^\xi - T_{0i}^\alpha\left( B_{i\beta \delta|m+1}^\xi \right) - T_{i|m+1}^\alpha \left( g_{0i\beta \delta}^\xi  \right)  \notag \\
& + \sum_{\gamma=1}^p g_{0i\alpha \beta}^\gamma B_{i\gamma \delta |m+1}^\xi + \sum_{\gamma=1}^p B_{i\alpha\beta |m+1}^\gamma g_{0i\gamma \delta}^\xi - T_{0i}^\delta \left( B_{i\alpha\beta |m+1}^\xi \right) - T_{i|m+1}^\delta \left( g_{0i\alpha\beta}^\xi \right), \notag
\end{align}}}
so that we have to show $(\ref{nd13})$ which follows from the following equality
{\small{\begin{align*}
& - \sum_{\xi=1}^p N_{i|m+1}^{\alpha \beta \gamma \xi} T_{0i}^\xi \\
&=\left[ T_{0i}^\alpha, \Pi_{i|m+1}^{\beta \gamma} \right] - \left[ T_{0i}^\beta, \Pi_{i|m+1}^{\alpha \gamma}\right] + \left[ T_{0i}^\gamma, \Pi_{i|m+1}^{\alpha\beta} \right] + \sum_{\delta=1}^p g_{0i\alpha \gamma}^\delta \Pi_{i|m+1}^{\delta \beta} + \sum_{\delta=1}^p g_{0i\beta \gamma}^\delta \Pi_{i|m+1}^{\alpha \delta} - \sum_{\delta=1}^p g_{0i\alpha\beta}^\delta \Pi_{i|m+1}^{\delta \gamma} \\
&=\left[ T_{0i}^\alpha, \left[ T_{0i}^\beta, T_{i|m+1}^\gamma\right] - \left[ T_{0i}^\gamma, T_{i|m+1}^\beta \right] - \sum_{\delta=1}^p g_{0i\beta \gamma}^\delta T_{i|m+1}^\delta - \sum_{\delta=1}^p B_{i\beta\gamma |m+1}^\delta T_{0i}^\delta \right]\\
&- \left[ T_{0i}^\beta, \left[ T_{0i}^\alpha, T_{i|m+1}^\gamma\right] - \left[ T_{0i}^\gamma, T_{i|m+1}^\alpha \right] - \sum_{\delta=1}^p g_{0i\alpha \gamma}^\delta T_{i|m+1}^\delta - \sum_{\delta=1}^p B_{i\alpha\gamma |m+1}^\delta T_{0i}^\delta \right]\\
&+ \left[ T_{0i}^\gamma, \left[ T_{0i}^\alpha, T_{i|m+1}^\beta\right] - \left[ T_{0i}^\beta, T_{i|m+1}^\alpha \right] - \sum_{\delta=1}^p g_{0i\alpha \beta}^\delta T_{i|m+1}^\delta - \sum_{\delta=1}^p B_{i\alpha\beta |m+1}^\delta T_{0i}^\delta \right] \\\
&+ \sum_{\delta=1}^p g_{0i\alpha \gamma}^\delta\left( \left[ T_{0i}^\delta, T_{i|m+1}^\beta\right] - \left[ T_{0i}^\beta, T_{i|m+1}^\delta \right] - \sum_{\xi=1}^p g_{0i\delta \beta}^\xi T_{i|m+1}^\xi - \sum_{\xi=1}^p B_{i\delta\beta |m+1}^\xi T_{0i}^\xi     \right) \\
&- \sum_{\delta=1}^p g_{0i\beta \gamma}^\delta \left(  \left[ T_{0i}^\delta, T_{i|m+1}^\alpha\right] - \left[ T_{0i}^\alpha, T_{i|m+1}^\delta \right] - \sum_{\xi=1}^p g_{0i\delta \alpha}^\xi T_{i|m+1}^\xi - \sum_{\xi=1}^p B_{i\delta\alpha |m+1}^\xi T_{0i}^\xi     \right)\\
&- \sum_{\delta=1}^p g_{0i\alpha\beta}^\delta \left(\left[ T_{0i}^\delta, T_{i|m+1}^\gamma\right] - \left[ T_{0i}^\gamma, T_{i|m+1}^\delta \right] - \sum_{\xi=1}^p g_{0i\delta \gamma}^\xi T_{i|m+1}^\xi - \sum_{\xi=1}^p B_{i\delta\gamma |m+1}^\xi T_{0i}^\xi    \right)
\end{align*}}}
This completes the inductive constructions of $\varphi_i^m(z_i,t), T_i^{\alpha m} (w_i,z_i,t),r_{ij}^{\alpha\beta m}(w_i,z_i,t)$ and $g_{i\alpha\beta}^{\gamma m}(w_i,z_i,t)$ for $i\in I$ and $\alpha,\beta, \gamma=1,...,p$ satisfying $(\ref{iv13})_m-(\ref{iv40})_m$.

\subsection{Proof of convergence} \

We will show that we can choose $\varphi_{i|m}(z_i,t),T_{i|m}^\alpha(w_i,z_i,t), r_{ij|m}^{\alpha\beta}(w_i,z_i,t)$ and $g_{i\alpha \beta|m}^\gamma(w_i,z_i,t)$ in each inductive step so that the formal power series $\varphi_i(z_i,t), T_i^\alpha, r_{ij}^{\alpha\beta}, g_{i\alpha\beta}^\gamma ,i\in I$ constructed in the previous subsection, converges absolutely for $|t| <\epsilon$ for a sufficiently small number $\epsilon  >  0$. Let $W_i^\delta$ be the subdomain of $W_i$ consisting of all points $(w_i,z_i),|w_i|<1-\delta, |z_i| <1- \delta$ and let $U_i^\delta$ be the subdomain of $U_i$ consisting of points $(0,z_i), |z_i|<1- \delta$. We fix a positive number $\delta$ such that $\left\{ W_i^\delta | i\in I \right\}$ forms a covering of $W$ and $\left\{ U_i^\delta |i\in I  \right\}$ forms a covering of $V$.

We keep the notations in subsection \ref{nss1}. We may assume that $\left| F_{ik\mu}^\lambda (0,z) \right|< c_0$ with $c_0>1$. Then $\varphi_{i|1}, T_{i|1}^\alpha, r_{ij|1}^{\alpha\beta} , g_{i\alpha\beta | 1}^\gamma \ll A(t)$ if $b$ is sufficiently large.
Assuming the inequality
\begin{align}
\varphi_i^m(z_i, t) &\ll A(t),\,\,\, z_i \in U_i \label{nss16} \\
T_i^{\alpha m} (w_i, z_i,t) - T_{0i}^\alpha &\ll A(t), \,\,\,\,\, (w_i,z_i)\in W_i \label{nss17}\\
r_{ij}^{\alpha\beta m}(w_j,z_j,t) - r_{0ij}^{\alpha\beta} &\ll A(t)\,\,\,\,\,(w_j,z_j) \in W_{ij}  \label{nss18} \\
g_{i\alpha\beta}^{\gamma m}(w_i,z_i,t)- g_{0i}^{\alpha\beta} &\ll A(t)\,\,\,\,\, (w_i,z_i) \in W_i \label{nss19}
\end{align}
for an integer $m\geq 1$, we will estimate the coefficients of the homogeneous polynomials $\psi_{ik}(z,t), G_i^{\alpha \lambda}(z_i,t)$, $\Gamma_{ij|m+1}^\alpha$, $\Pi_{i|m+1}^{\alpha\beta}$, and $\lambda_{ijk|m+1}^\alpha$ from $(\ref{nss9})-(\ref{nss10})$.

First we estimate $\psi_{ik}(z,t)$. As in $(\ref{nss11})$, we have
\begin{align} \label{na12}
\psi_{ik}(z,t) \ll c_3 A(t),\,\,\,\,z_k\in U_k\cap U_i
\end{align}
where 
\begin{align}\label{na1}
c_3= 2 rc_0 \frac{4c_1 ra}{b}\left( \frac{2^d}{\delta} + r c_1 \right)\,\,\,\,\,\textnormal{with}\,\,\,\,\,b > \max \left\{ 2c_1r a, \frac{4c_1 ra }{\delta} \right\}
\end{align}

Next we estimate $G_i^{\alpha \lambda}(z_i,t)$. We recall from $(\ref{na2})$ that
\begin{align}
G_i^{\alpha \lambda}(z_i,t) &\equiv_{m+1} \left[ \left[ T_i^{\alpha m}(w_i,z_i,t),  w_i^\lambda- \varphi_i^\lambda(z_i,t) \right] |_{w_i= \varphi^m(z_i,t)}\right]_{m+1} \notag  \\
 &\equiv_{m+1}\left[\left[ T_i^{\alpha m}(w_i,z_i,t)- T_{0i}^\alpha, w_i^\lambda - \varphi_i^\lambda(z_i,t) \right]|_{w_i= \varphi_i^m(z_i,t)}\right]_{m+1} + \left[\left[ T_{0i}^\alpha, w_i^\lambda - \varphi_i^\lambda(z_i,t) \right]|_{w_i= \varphi^m(z_i,t)} \right]_{m+1} \label{nss13}
\end{align}
First we estimate the first term of $(\ref{nss13})$
\begin{align*}
&\left[\left[ T_i^{\alpha m}(w_i,z_i,t)- T_{0i}^\alpha, w_i^\lambda - \varphi_i^\lambda(z_i,t) \right]|_{w_i= \varphi_i^m(z_i,t)}\right]_{m+1} \\
&= \left[\left[ T_i^{\alpha m }(w_i,z_i,t)- T_{0i}^\alpha, w_i^\lambda \right]|_{w_i= \varphi_i^m(z_i,t)}\right]_{m+1} - \left[\left[ T_i^{\alpha m}(w_i,z_i,t) - T_{0i}^\alpha, \varphi_i^{\lambda m}(z_i,t) \right]|_{w_i= \varphi_i^{m}(z_i,t)}\right]_{m+1}
\end{align*}

We estimate $T_i^{\alpha \gamma m}\left(\varphi_i^m(z_i,t),z_i,t\right) - T_i^{\alpha \gamma}\left( \varphi_i^m(z_i,t),z_i \right)$ for $\gamma=1,...,r+d$. We set $ \Phi_i^{\alpha \gamma}(w_i,z_i,t):=T_i^{\alpha \gamma m}(w_i,z_i,t)- T_i^{\alpha\gamma}(w_i,z_i)$. Then $\Phi_i^{\alpha \gamma m}(w_i,z_i,t)\ll A(t)$ from $(\ref{nss17})$ and has the degree $\leq m$ in $t$. For any $\alpha, \gamma$, we expand $\Phi_i^{\alpha \gamma m}(w_i,z_i,t)$ into power series in $w_i^1,..., w_i^r$ whose coefficients are holomorphic functions of $z=(0,z_i)$ defined on $U_i$
\begin{align}\label{nss14}
 \Phi_i^{\alpha \gamma m}(w_i,z_i,t):=T_i^{\alpha \gamma m}(w_i,z_i,t)- T_i^{\alpha\gamma}(w_i,z_i) = \sum_{\mu_1,...,\mu_r\geq 0} \Phi_{i\mu_1\cdots \mu_r}^{\alpha \gamma m}(z_i,t) \left( w_i^1 \right)^{\mu_1}\cdots \left( w_i^r \right)^{\mu_r}
\end{align}
If $(w_i,z_i)\in W_i^\delta$, we have by Cauchy's integral formula
\begin{align*}
\Phi_{i\mu_1\cdots \mu_r}^{\alpha \gamma m}(z_i,t) = \left( \frac{1}{2\pi i} \right)^r \int_{\left| \xi_1- w_i^1\right|=\delta} \cdots \int_{\left| \xi_r - w_i^r\right|=\delta} \frac{ \Phi_{i\mu_1\cdots \mu_r}^{\alpha \gamma m}\left( \xi ,z_i,t \right)}{\left( \xi_1 - w_i^1 \right)^{\mu_1+1}\cdots \left( \xi_r - w_i^r \right)^{\mu_r +1}} d\xi_1 \cdots d\xi_r,
\end{align*}
so that we get
\begin{align}\label{nss15}
\Phi_{i\mu_1\cdots \mu_r}^{\alpha \gamma m}(z_i,t) \ll A(t) \frac{1}{\delta^{\mu_1+ \cdots + \mu_r}}
\end{align}
From $(\ref{nss14}),(\ref{nss15})$ and $(\ref{nss16})$, we have, assuming $\frac{a}{b\delta}<1$ (for the detail, see \cite{Kod05} p.300)
\begin{align*}
\Phi_i^{\alpha \gamma m}\left( \varphi_i^m(z_i,t), z_i, t \right) - \Phi_i^{\alpha \gamma m}(0,z_i,t)\ll A(t) \sum_{\mu_1,...,\mu_r\geq 1} \left(\frac{A(t)}{\delta}\right)^{\mu_1+ \cdots + \mu_r} \ll \frac{2^{r+1}}{\delta} A(t)^2 \ll \frac{2^{r+1} a}{\delta b} A(t)
\end{align*}
Then we have
\begin{align}\label{na6}
\left[\left[ T_i^{\alpha m}(w_i,z_i,t)- T_{0i}^\alpha, w_i^\lambda \right]|_{w_i=\varphi_i^m(z_i,t)} \right]_{m+1}&=\left[ \Phi_i^{\alpha \lambda m}\left(\varphi_i^m(z_i,t), z_i,t \right) \right]_{m+1} =\left[ \Phi_i^{\alpha \lambda m}\left(\varphi_i^m(z_i,t), z_i,t \right) - \Phi_i^{\alpha \lambda m}(0,z_i,t)\right]_{m+1} \\
&\ll \frac{2^{r+1} a}{\delta b} A(t)
\end{align}

Next we estimate (by setting $x_i=(w_i,z_i)$ and from $(\ref{na3})$)

\begin{align}
&\left[\left[ T_i^{\alpha m}(w_i,z_i,t)- T_{0i}^\alpha, \varphi_i^{\lambda m}(z_i,t) \right]|_{w_i=\varphi_i^m(z_i,t)}\right]_{m+1} = \sum_{\gamma=1}^{r+d} \left(T_i^{\alpha \gamma m}\left( \varphi_i^m(z_i,t),z_i,t \right) - T_i^{\alpha \gamma}\left(\varphi_i^m(z_i,t),z_i,t \right) \right)\frac{\partial \varphi_i^{\lambda m}(z_i,t)}{\partial x_i^\gamma} \label{na7}\\
&= \left[\sum_{\gamma=1}^{r+d} \Phi_i^{\alpha \gamma m}\left(\varphi_i^m(z_i,t),z_i,t \right)\frac{\partial \varphi_i^{\lambda m}}{\partial x_i^\gamma}\right]_{m+1} \notag \\
&\ll (r+d) \frac{A(t)}{\delta}A(t)\sum_{\mu_1,...,\mu_r \geq 0}\left( \frac{A(t)}{\delta} \right)^{\mu_1+ \cdots + \mu_r}\ll \frac{a(r+d)}{b\delta}A(t)\left( \sum_{\mu_1,..., \mu\geq 1}\left( \frac{A(t)}{\delta}\right)^{\mu_1 + \cdots + \mu_r} + 1 \right) \notag \\
&\ll \frac{a(r+d)}{b\delta}A(t) + \frac{a(r+d)}{b\delta} \frac{2^{r+1}a }{\delta b}A(t) =\left( \frac{a(r+d)}{b\delta} +\frac{2^{r+1}a^2(r+d)}{b^2 \delta^2} \right) A(t) \notag
\end{align}

We note that the estimation of the second term in $(\ref{nss13})$ follows from $(\ref{nss20})$. We keep the notations in subsection \ref{nss1}.
\begin{align}\label{na5}
\left[\left[ T_{0i}^\alpha, w_i^\lambda - \varphi_i^\lambda (z_i,t) \right]|_{w_i= \varphi_i^m(z_i,t)} \right]_{m+1} \ll e_2 A(t),\,\,\,\,z_i \in U_i^\delta
\end{align}
where $e_2=\frac{2r^2 e_1 a}{b} + \frac{2r^2 e_1 a}{\delta b}$

Then from $(\ref{na6}),(\ref{na7})$ and $(\ref{na5})$, we see that
\begin{align*}
G_i^{\alpha \lambda}(z_i,t) \ll e_3 A(t),\,\,\,\,\,z_i\in U_i^\delta
\end{align*}
where
\begin{align}\label{na13}
e_3= \frac{2^{r+1} a}{b} + \frac{a(r+d)}{b\delta} + \frac{2^{r+1}a^2(r+d)}{b^2 \delta^2} + \frac{2r^2 e_1 a}{b} + \frac{2r^2 e_1 a}{\delta b}
\end{align}

We estimate $\Gamma_{ij|m+1}^\alpha$. We recall from $(\ref{na8})$ that
\begin{align*}
\Gamma_{ij|m+1}^\alpha= \left[ T_i^{\alpha m} - \sum_{\beta=1}^p r_{ij}^{\alpha\beta m} T_j^{\beta m}\right]_{m+1} \equiv_{m+1}\left[- \sum_{\beta=1}^p \left( r_{ij}^{\alpha\beta m}- r_{0ij}^{\alpha\beta} \right)\left( T_j^{\beta m} - T_{0j}^\beta \right) \right]_{m+1} \ll p A(t)^2\ll p \frac{a}{b} A(t) 
\end{align*}

We estimate $\Pi_{i|m+1}^{\alpha\beta}$. We recall from $(\ref{na9})$ that
\begin{align}\label{na10}
\Pi_{i|m+1}^{\alpha\beta} \equiv_{m+1}\left[ \left[ T_i^{\alpha m}, T_i^{\beta m} \right] - \sum_{\gamma=1}^p g_{i\alpha\beta}^{\gamma m} T_i^{\gamma m} \right]_{m+1} \equiv_{m+1}\left[ \left[ T_i^{\alpha m} - T_{0i}^\alpha, T_i^{\beta m} - T_{0i}^\beta \right] - \sum_{\gamma=1}^p \left( g_{i\alpha\beta}^{\gamma m} - g_{0i\alpha\beta}^\gamma \right)\left( T_i^{\gamma m} - T_{0i}^\gamma \right) \right]_{m+1}
\end{align}
We estimate the first term of $(\ref{na10})$. We note that for $x_i=\left(w_i,z_i\right)$,
\begin{align*}
&\left[ T_i^{\alpha m} - T_{0i}^\alpha, T_i^{\beta m} - T_{0i}^\beta \right] =\left[\sum_{\gamma=1}^{r+d} \left(T_i^{\alpha \gamma m}(w_i,z_i,t)- T_{0i}^{\beta \gamma} \right)\frac{\partial}{\partial x_i^\gamma}, \sum_{\gamma=1}^{r+d} \left(T_i^{\beta \gamma m}(w_i,z_i,t)- T_{0i}^{\beta \gamma} \right)\frac{\partial}{\partial x_i^\gamma},  \right]\\
&= \sum_{\gamma,\eta=1}^{n+d} \left( \left(T_i^{\alpha \eta m} - T_{0i}^{\alpha \eta} \right)\frac{\partial \left( T_{i}^{\beta \gamma m}   - T_{0i}^{\beta \gamma} \right)}{\partial x_i^\eta} - \left( T_i^{\beta \eta m} - T_{0i}^{\beta \eta} \right) \frac{\partial \left( T_i^{\alpha \gamma m}- T_{0i}^{\alpha \gamma}\right)}{\partial x_i^\eta}  \right) \frac{\partial}{\partial x_i^\gamma}
\end{align*}
We note that
\begin{align*}
\frac{\partial \left( T_i^{\alpha \gamma m}- T_{0i}^{\alpha \gamma} \right)}{\partial x_i^\eta} = \frac{1}{2\pi i}\int_{\left|\xi_i- x_i \right|=\delta} \frac{T_i^{\alpha \gamma m}\left(x_i^1,..., \overbrace{\xi}^{\eta-\textnormal{th}},...,x_i^{r+d},t \right) - T_i^{\alpha \gamma}\left( x_i^1,...,\overbrace{\xi}^{\eta-\textnormal{th}}, ..., x_i^{r+d} \right)}{\left(\xi - x_i^\eta \right)^2 } d\xi \ll \frac{A(t)}{\delta},\,\,\,\,\,x_i\in W_i^\delta
\end{align*}
Then we have
\begin{align*}
\left[\left[ T_i^{\alpha m}- T_{0i}^\alpha, T_i^{\beta m} - T_{0i}^\beta \right]\right]_{m+1} \ll 2(n+d)^2A(t)\frac{A(t)}{\delta} = 2(n+d)^2\frac{a}{b\delta}A(t)
\end{align*}
and we estimate the second term of $(\ref{na10})$
\begin{align*}
\left[\sum_{\gamma=1}^p g_{i\alpha\beta}^{\gamma m} T_i^{\gamma m} \right]_{m+1}=\left[ \sum_{\gamma=1}^p \left( g_{i\alpha\beta}^{\gamma m} - g_{0i\alpha\beta}^\gamma \right)\left( T_{i}^{\gamma m} - T_{0i}^{\gamma}\right) \right]_{m+1}  \ll p A(t)^2 \ll p \frac{a}{b} A(t)
\end{align*}
Then we have
\begin{align*}
\Pi_{i|m+1}^{\alpha\beta} \ll e_4 A(t),\,\,\,\,\,\,x_i\in W_i^\delta
\end{align*}
where
\begin{align}\label{na15}
e_4 =  \frac{1}{b}\left( 2 (n+d)^2 \frac{a}{\delta} + p a \right)
\end{align}

We estimate $\lambda_{ijk|m+1}^{\alpha \gamma}$ from $(\ref{nss10})$
\begin{align*}
\lambda_{ijk|m+1}^{\alpha \gamma}=\left[ r_{ik}^{\alpha \gamma m}- \sum_{\beta=1}^p r_{ij}^{\alpha\beta m}r_{ij}^{\beta \gamma m} \right]_{m+1}=\left[- \sum_{\beta=1}^p\left( r_{ij}^{\alpha \beta m} - r_{0ij}^{\alpha\beta} \right)\left( r_{jk}^{\beta \gamma m} - r_{0jk}^{\beta \gamma} \right) \right] \ll p A(t)^2\ll p\frac{a}{b} A(t)
\end{align*}

\begin{lemma} \label{nss12}
We can choose the homogenous polynomials $\varphi_{i|m+1}(z_i,t), T_{i|m+1}^\alpha, A_{ik|m+1}^{\beta \gamma}, B_{i\alpha\beta|m+1}^\gamma$ satisfying
\begin{align*}
\psi_{ik}(z,t)&= F_{ik}(z)\varphi_{k|m+1}(z,t)- \varphi_{i|m+1}(z,t) \\
G_i^{\alpha \lambda}(z_i,t)&= \left[ T_{i|m+1}^\alpha, w_i^\lambda \right]|_{w_i=0} +\left[ V_{0i}^\alpha, \varphi_{i|m+1}^\lambda \right] - \sum_{\eta=1}^r \varphi_{i|m+1}^\eta(z_i,t) S_{i\eta}^{\alpha \lambda}(0,z_i)\\
\Pi_{i|m+1}^{\alpha\beta} &=\left[ T_{0i}^\alpha, T_{i|m+1}^\beta \right] - \left[ T_{0i}^\beta, T_{i|m+1}^\alpha \right]  - \sum_{\gamma=1}^p g_{0i\alpha\beta}^\gamma T_{i|m+1}^\gamma- \sum_{\gamma=1}^p B_{i\alpha\beta |m+1}^\gamma T_{0i}^\gamma \\
-\Gamma_{ik|m+1}^\alpha&= \sum_{\beta=1}^p r_{0ik}^{\alpha\beta} T_{k|m+1}^\beta - T_{i|m+1}^\alpha  - \sum_{\beta=1}^p A_{ik|m+1}^{\alpha\beta} T_{0k}^\beta\\
&\left(\lambda_{ijk|m+1}^{\alpha \gamma}= - A_{ik|m+1}^{\alpha \gamma} + \sum_{\beta=1}^p r_{0ij}^{\alpha\beta} A_{jk|m+1}^{\beta \gamma} + \sum_{\beta=1}^p A_{ij|m+1}^{\alpha\beta} r_{0jk}^{\beta \gamma}\right)
\end{align*}
in such a way that $\varphi_{i|m+1}(z,t), T_{i|m+1}, A_{ik|m+1}^{\alpha\beta} , B_{i\alpha\beta | m+1}^\gamma  \ll  c_4\left( c_3 + e_3 + e_4 \right) A(t)$, where $c_4$ is independent of $m$. 
\end{lemma}

\begin{proof}
For any $1$-cocycle $\left( \psi, \Gamma,  G, \Pi \right) =\left( \left\{ \psi_{ik}(z)\right\}, \left\{ T_{0i}^\alpha \mapsto \overline{\Gamma_{ik}^\alpha}, \right\},\left\{ V_{0i}^\alpha \mapsto \left(G_i^{\alpha 1}(z_i),..., G_i^{\alpha r}(z_i) \right) \right\}, \left\{ T_{0i}^\alpha\wedge T_{0i}^\beta \mapsto \overline{\Pi_i^{\alpha\beta}} \right\} \right)$, $\alpha,\beta=1,...,p$, where $\Gamma_{ik}^\alpha\in \Gamma\left( W_{ik}, \Theta_W \right)$ and $\Pi_i^{\alpha\beta}\in \Gamma\left( W_i, \Theta_W\right)$, we define the norm of $\left( \psi, \Gamma=\left\{ T_{0i}^\alpha \mapsto \overline{\Gamma_{ik}^\alpha} \right\}, \right.$ $\left. G, \Pi=\left\{ T_{0i}^\alpha \wedge T_{0i}^\beta \mapsto \overline{\Pi_i^{\alpha\beta}} \right\} \right)$ with fixed representative $\Gamma_{ik}^\alpha$ and $\Pi_i^{\alpha\beta}$  by
\begin{align*}
&\left| \left| \left(\psi, \Gamma, G, \Pi \right) \right| \right|\\
&:= \max_{i,k} \sup_{z\in U_i\cap U_k} \left| \psi_{ik}(z) \right| + \max_{i,k,\alpha} \sup_{x\in W_i\cap W_k} \left| \Gamma_{ik}^\alpha\right|+ \max_{i,\alpha, \lambda} \sup_{z_i\in U_i^\delta} \left| G_i^{\alpha \lambda} ( z_i ) \right| + \max_{i,\alpha,\beta, \gamma} \sup_{x_i\in W_i^\delta} \left|\Pi_i^{\alpha\beta} \right| + \max_{\alpha, \gamma}\sup_{x\in W_i\cap W_j\cap W_k} \left|\lambda_{ijk}^{\alpha \gamma} \right|
\end{align*}
Here $\lambda_{ijk}^{\alpha \gamma}$ is defined from $\Gamma_{ik}^\alpha$ in the following way: $\sum_{\gamma=1}^p \lambda_{ijk}^{\alpha \gamma} T_{0k}^\gamma = \Gamma_{ij}^\alpha - \Gamma_{ik}^\alpha+ \sum_{\beta=1}^p r_{0ij}^{\alpha\beta} \Gamma_{jk}^\beta$ (since $\left(\psi, \Gamma, G, \Pi \right)$ is a $1$-cocycle).

The coboundary of any $0$-cochain $\left(\varphi, Q \right)=\left(\left\{ \varphi_i(z)\right\} , \left\{ T_{0i}^\alpha\mapsto \overline{Q_i^\alpha} \right\} \right)$ where $Q_i^\alpha\in \Gamma\left(W_i, \Theta_W \right)$ is defined by $\left( \psi, \Gamma,  G, \Pi \right) =\left( \left\{ \psi_{ik}(z)\right\}, \left\{ T_{0i}^\alpha \mapsto \overline{\Gamma_{ik}^\alpha}, \right\},\left\{ T_{0i}^\alpha \mapsto \left(G_i^{\alpha 1}(z_i),..., G_i^{\alpha r}(z_i) \right) \right\}, \left\{ T_{0i}^\alpha\wedge T_{0i}^\beta \mapsto \overline{\Pi_i^{\alpha\beta}} \right\} \right)$ with fixed representative $\Gamma_{ik}^\alpha$ and $\Pi_i^{\alpha\beta}$ such that there exist $\left\{ A_{ij}^{\alpha\beta}\right\}$ and $\left\{B_{i\alpha\beta}^\gamma \right\}$ such that
\begin{align}
\psi_{ik}(z,t)&= F_{ik}(z)\varphi_{k}(z,t)- \varphi_{i}(z,t) \label{nss21} \\
G_i^{\alpha \lambda}(z_i,t)&= \left[ Q_i^\alpha, w_i^\lambda \right]|_{w_i=0} +\left[ V_{0i}^\alpha, \varphi_{i}^\lambda \right] - \sum_{\eta=1}^r \varphi_{i}^\eta(z_i,t) S_{i\eta}^{\alpha \lambda}(0,z_i)\\
\Pi_{i}^\gamma&=\left[ T_{0i}^\alpha, Q_i^\beta \right] - \left[ T_{0i}^\beta, Q_i^\alpha \right]  - \sum_{\gamma=1}^p g_{0i\alpha\beta}^\gamma Q_i^\gamma - \sum_{\gamma=1}^p B_{i\alpha\beta}^\gamma T_{0i}^\gamma \\
\Gamma_{ik}^\alpha&= \sum_{\beta=1}^p r_{0ik}^{\alpha\beta} Q_k^\beta - Q_i^\alpha  - \sum_{\beta=1}^p A_{ik}^{\alpha\beta} T_{0k}^\beta \label{nss23}
\end{align}
Our purpose is to show the existence of a constant $c_4$ having the following properties: If $\left( \psi, \Gamma, G, \Pi\right)$ with fixed representative $\Gamma_{ik}^\alpha$ and $\Pi_i^{\alpha\beta}$ is the coboundary, then we can find $\left( \left\{ \varphi_i \right\}, \left\{ Q_i^\alpha \right\}, \left\{ A_{ik}^{\alpha\beta} \right\}, \left\{ B_{i\alpha\beta}^\gamma\right\} \right)$ satisfying $(\ref{nss21})-(\ref{nss23})$ such that 
\begin{align*}
\left( \max_i \sup_{z_i \in U_i} \left| \varphi_i(z_i) \right| + \max_{ i,k, \alpha, \beta } \sup_{z\in W_i\cap W_k} \left| A_{ik}^{\alpha\beta} \right| + \max_{i, \alpha} \sup_{z_i \in W_i} \left| Q_i^\alpha \right| + \max_{i, \alpha, \beta, \gamma} \sup_{z_i \in W_i} \left| B_{i\alpha\beta}^\gamma (z_i)\right| \right) \leq  c_4\left| \left| \left( \psi, \Gamma,  G, \Pi \right)  \right|\right|
\end{align*}

For any coboundary $\left( \psi, \Gamma=\left\{ T_{0i}^\alpha \mapsto \overline{\Gamma_{ik}^\alpha} \right\}, G, \Pi=\left\{ T_{0i}^\alpha \wedge T_{0i}^\beta \mapsto \overline{\Pi_i^{\alpha\beta}} \right\} \right)$ with fixed representative $\Gamma_{ik}^\alpha$ and $\Pi_i^{\alpha\beta}$, we define
\begin{align*}
&\iota\left( \psi, \Gamma=\left\{ T_{0i}^\alpha \mapsto \overline{\Gamma_{ik}^\alpha} \right\}, G, \Pi= \left\{ T_{0i}^\alpha \wedge T_{0i}^\beta \mapsto \overline{\Pi_i^{\alpha\beta}} \right\} \right) \\
&=\inf\left( \max_i \sup_{z_i \in U_i} \left| \varphi_i(z_i) \right| + \max_{ i,k, \alpha, \beta } \sup_{z\in W_i\cap W_k} \left| A_{ik}^{\alpha\beta} \right| + \max_{i, \alpha} \sup_{z_i \in W_i} \left| Q_i^\alpha \right| + \max_{i, \alpha, \beta, \gamma} \sup_{z_i \in W_i } \left| B_{i\alpha\beta}^\gamma (z_i)\right| \right)
\end{align*}
where ``inf'' is taken with respect to all the solutions $\left(\left\{\varphi_i \right\}, \left\{Q_i^\alpha\right\}, \left\{A_{ik}^{\alpha\beta} \right\}, \left\{ B_{i\alpha\beta}^\gamma \right\}  \right)$ satisfying $(\ref{nss21})-(\ref{nss23})$.

To prove Lemma \ref{nss12}, it suffices to show the existence $c$ such that $\iota\left( \psi, \Gamma, G, \Pi \right)\leq c \left|\left| \left(\psi, \Gamma, G, \Pi \right) \right| \right|$. Assume that such a constant $c$ does not exist. Then we can find a sequence $\left(\psi', \Gamma', G', \Pi' \right), \left(\psi'', \Gamma'', G'', \Pi'' \right),\cdots,$ $\left(\psi^{(\mu)}, \Gamma^{(\mu)}, G^{(\mu)}, \Pi^{(\mu)} \right), \cdots$ such that
\begin{align*}
\iota\left( \psi^{(\mu)}, \Gamma^{(\mu)}, G^{(\mu)}, \Pi^{(\mu)}  \right) =1,\,\,\,\,\,\left|\left| \left( \psi^{(\mu)}, \Gamma^{(\mu)}, G^{(\mu)}, \Pi^{(\mu)}\right) \right|\right|  < \frac{1}{\mu}
\end{align*}
The equality $\iota\left(\psi^{(\mu)}, \Gamma^{(\mu)}, G^{(\mu)}, \Pi^{(\mu)} \right)=1$ implies that there exists $\left( \varphi^{(\mu)}, A^{(\mu)}, Q^{(\mu)}, B^{(\mu)}\right):=$ $\left(\left\{ \varphi_i^{(\mu)}\right\}, \left\{ A_{ik}^{\alpha\beta(\mu)}\right\},\right.$ $\left. \left\{ Q_i^{\alpha (\mu)}\right\}, \left\{  B_{i\alpha\beta}^{\gamma (\mu)}\right\}\right)$ with $\left| \varphi_i^{(\mu)}\right| <2, \left| A_{ik}^{\alpha\beta(\mu)} \right| <2,\left| Q_i^{\alpha(\mu)} \right|<2, \left| B_{i\alpha\beta}^{\gamma(\mu)} \right|<2 $ satisfying
\begin{align*}
\psi_{ik}^{(\mu)}(z)&= F_{ik}(z)\varphi_{k}^{(\mu)}- \varphi_{i}^{(\mu)} \\
G_i^{\alpha \lambda}(z_i)&= \left[ Q_i^{\alpha (\mu)}, w_i^\lambda \right]|_{w_i=0} +\left[ V_{0i}^\alpha, \varphi_{i}^{\lambda(\mu)} \right] - \sum_{\eta=1}^r \varphi_{i}^{\eta(\mu)}(z_i) S_{i\eta}^{\alpha \lambda}(0,z_i)\\
\Pi_{i}^{\alpha\beta(\mu)}&=\left[ T_{0i}^\alpha, Q_i^{\beta(\mu)} \right] - \left[ T_{0i}^\beta, Q_i^{\alpha (\mu)} \right]  - \sum_{\gamma=1}^p g_{0i\alpha\beta}^\gamma Q_i^{\gamma  (\mu)} - \sum_{\gamma=1}^p B_{i\alpha\beta}^{\gamma (\mu)} T_{0i}^\gamma \\
\Gamma_{ik}^{\alpha(\mu)}&= \sum_{\beta=1}^p r_{0ik}^{\alpha\beta} Q_k^{\beta(\mu)} - Q_i^{\alpha(\mu)}  - \sum_{\beta=1}^p A_{ik}^{\alpha\beta(\mu)} T_{0k}^\beta \\
\lambda_{ijk}^{\alpha \gamma(\mu)}&= - A_{ik}^{\alpha \gamma (\mu)} + \sum_{\beta=1}^p r_{0ij}^{\alpha\beta} A_{jk}^{\beta \gamma (\mu)} + \sum_{\beta=1}^p A_{ij}^{\alpha\beta (\mu)} r_{0jk}^{\beta \gamma}
\end{align*}
We take a covering $\left\{\overline{W_i^\delta} \right\}$ of $W$ and a covering $\left\{ \overline{U_i^\delta}= \overline{W_i^\delta}\cap U_i \right\}$ of $V$. Since $\left| \varphi_k^{(\mu)}\right|<2$ for $p\in U_k$ and $\left| A_{ik}^{\alpha\beta (\mu)}\right| <2$ for $x\in W_i\cap W_k$ and $\left| Q_k^\alpha \right|<2, \left| B_{k\alpha\beta}^{\gamma (\mu)}\right| <2$ for $x\in W_k$, there exists a subsequence $\left(\varphi^{(\mu_1)}, A^{(\mu_1)}, Q^{(\mu_1)}, B^{(\mu_1)} \right),\left( \varphi^{(\mu_2)}, A^{(\mu_2)}, Q^{(\mu_2)}, B^{(\mu_2)}\right), \cdots, \left( \varphi^{(\mu_v)}, A^{(\mu_v)}, Q^{(\mu_v)}, B^{(\mu_v)} \right), \cdots$ of $\left(\varphi^{(\mu)}, A^{(\mu)}, Q^{(\mu)}, B^{(\mu)} \right)$ such that $\phi_k^{(\mu_v)}$  converges absolutely and uniformly on $\overline{U_k^\delta}$ for each $k$, and $A_{ik}^{\alpha\beta(\mu_v)}$ converges absolutely and uniformly on $\overline{W_i^\delta \cap W_k}$ for each $i,k$, and $Q_k^{\alpha (\mu)}$ and $B_{i\alpha\beta}^{\gamma (\mu)}$ converge uniformly and absolutely on $\overline{W_k^\delta}$ for each $k$. On the other hand, since $\left|\left| \left( \psi^{(\mu)}, \Gamma^{(\mu)}, G^{(\mu)}, \Pi^{(\mu)} \right) \right|\right| < \frac{1}{\mu}$, we have
\begin{align}
&\left| F_{ik}(z)\varphi_{k}^{(\mu)}- \varphi_{i}^{(\mu)}\right| < \frac{1}{\mu},\,\,\,\,\,z \in U_i\cap U_k \label{nss24} \\
& \left| \left[ Q_i^{\alpha (\mu)}, w_i^\lambda \right]|_{w_i=0} +\left[ V_{0i}^\alpha, \varphi_{i}^{\lambda(\mu)} \right] - \sum_{\eta=1}^r \varphi_{i}^{\eta(\mu)}(z_i,t) S_{i\eta}^{\alpha \lambda}(0,z_i)\right| < \frac{1}{\mu}, \,\,\,\,\,z_i \in U_i^\delta \label{nss27} \\
&\left|\left[ T_{0i}^\alpha, Q_i^{\beta(\mu)} \right] - \left[ T_{0i}^\beta, Q_i^{\alpha (\mu)} \right]  - \sum_{\gamma=1}^p g_{0i\alpha\beta}^\gamma Q_i^{\gamma  (\mu)} - \sum_{\gamma=1}^p B_{i\alpha\beta}^{\gamma (\mu)} T_{0i}^\gamma \right| < \frac{1}{\mu} \,\,\,\,\, x\in W_i^\delta \label{nss28} \\
&\left| \sum_{\beta=1}^p r_{0ik}^{\alpha\beta} Q_k^{\beta(\mu)} - Q_i^{\alpha(\mu)}  - \sum_{\beta=1}^p A_{ik}^{\alpha\beta(\mu)} T_{0k}^\beta \right| < \frac{1}{\mu} \,\,\,\,\,\,x\in W_i\cap W_k \label{nss26}\\
&\left| - A_{ik}^{\alpha \gamma (\mu)} + \sum_{\beta=1}^p r_{0ij}^{\alpha\beta} A_{jk}^{\beta \gamma (\mu)} + \sum_{\beta=1}^p A_{ij}^{\alpha\beta (\mu)} r_{0jk}^{\beta \gamma}\right| < \frac{1}{\mu},\,\,\,\,\,\,x\in W_i\cap W_j \cap W_k \label{nss25}
\end{align}
Then we see that from $(\ref{nss24})$ $\phi_i^{(\mu_v)}$ converges absolutely and uniformly on $U_i$, and if $x\in W_i\cap W_k$, but $x\notin W_i^\delta \cap U_k$, then there exists $W_j^\delta$ such that $x\in W_j^\delta$, so that $x\in W_j^\delta \cap W_k$ and $x\in W_i  \cap  W_j^\delta$. Then from $(\ref{nss25})$ we see that $A_{ik}^{\alpha\gamma (\mu_v)}$ converges absolutely and uniformly on the whole $W_{ij}$, so that from $(\ref{nss26})$, $Q_i^{\alpha (\mu)}$ converges absolutely and uniformly on the whole $W_i$. Let $\varphi_i =\lim_v \varphi_i^{(\mu_v)}, A_{ik}^{\alpha \gamma}= \lim_v A_{ik}^{\alpha \gamma(\mu_v)}$, and $Q_i^\alpha= \lim_v Q_i^{\alpha (\mu_v)}$, and we define $B_{i\alpha\beta}^\gamma$ in a way that $\sum_{\gamma=1}^p B_{i\alpha\beta}^\gamma T_{0i}^\gamma= \left[ T_{0i}^\alpha, Q_i^\alpha\right] - \left[ T_{0i}^\beta, Q_i^\beta\right]- \sum_{\gamma=1}^p g_{0i\alpha\beta}^\gamma Q_i^{\gamma}$. Then from $(\ref{nss28})$, we see that $B_{i\alpha\beta}^\gamma = \lim_v B_{i\alpha\beta}^{\gamma (\mu_v)}$ for $x\in W_i^\delta$, and so by identity theorem $B_{i\alpha\beta}^\gamma = \lim_v B_{i\alpha\beta}^{\gamma(\mu_v)}$ for $x\in W_i$. From $(\ref{nss27})$, we see that by identity theorem, $\left[ Q_i^\alpha, w_i^\lambda \right]|_{w_i=0}+\left[ V_{0i}^\alpha, \varphi_i^\lambda \right] - \sum_{\eta=1}^r \varphi_i^\eta S_{i\eta}^{\alpha\lambda}(0,z_i)=0$ for $z_i\in U_i$. Then we have
\begin{align*}
\psi_{ik}^{(\mu)}(z)&= F_{ik}(z)\left(\varphi_{k}^{(\mu)}- \varphi_k\right)- \left(\varphi_{i}^{(\mu)} - \varphi_i\right) \\
G_i^{\alpha \lambda (\mu)}(z_i)&= \left[ Q_i^{\alpha (\mu)} - Q_i^\alpha, w_i^\lambda \right]|_{w_i=0} +\left[ V_{0i}^\alpha, \varphi_{i}^{\lambda(\mu)} - \varphi_i^\lambda \right] - \sum_{\eta=1}^r \left( \varphi_{i}^{\eta(\mu)} - \varphi_i^\eta\right) S_{i\eta}^{\alpha \lambda}(0,z_i)\\
\Pi_{i}^{\alpha\beta(\mu)}&=\left[ T_{0i}^\alpha, Q_i^{\beta(\mu)} - Q_i^\beta \right] - \left[ T_{0i}^\beta, Q_i^{\alpha (\mu)} - Q_i^\alpha \right]  - \sum_{\gamma=1}^p g_{0i\alpha\beta}^\gamma \left( Q_i^{\gamma  (\mu)}  - Q_i^\gamma \right) - \sum_{\gamma=1}^p \left( B_{i\alpha\beta}^{\gamma (\mu)} - B_{i\alpha\beta}^\gamma \right) T_{0i}^\gamma \\
\Gamma_{ik}^{\alpha(\mu)}&= \sum_{\beta=1}^p r_{0ik}^{\alpha\beta} \left( Q_k^{\beta(\mu)} - Q_k^\beta \right) - \left( Q_i^{\alpha(\mu)} - Q_i^\alpha \right)  - \sum_{\beta=1}^p \left( A_{ik}^{\alpha\beta(\mu)} - A_{ik}^{\alpha\beta} \right) T_{0k}^\beta \\
\lambda_{ijk}^{\alpha \gamma(\mu)}&= - \left( A_{ik}^{\alpha \gamma (\mu)} - A_{ik}^{\alpha \gamma}\right) + \sum_{\beta=1}^p r_{0ij}^{\alpha\beta} \left( A_{jk}^{\beta \gamma (\mu)}- A_{jk}^{\beta \gamma}\right) + \sum_{\beta=1}^p \left( A_{ij}^{\alpha\beta (\mu)} - A_{ij}^{\alpha\beta}\right) r_{0jk}^{\beta \gamma}
\end{align*}
This contradicts to $\iota\left( \psi^{(\mu)}, \Gamma^{(\mu)}, G^{(\mu)}, \Pi^{(\mu)} \right)=1$.

\end{proof}

From $(\ref{na1}), (\ref{na13}), (\ref{na15})$ and Lemma \ref{nss12}, by taking $b$ sufficiently large, we can choose $\varphi_{i|m+1}$, $T_{i|m+1}^\alpha,A_{ik|m+1}^{\alpha\beta}, B_{i\alpha\beta |m+1}^\gamma \ll A(t)$, and so $\varphi_i(z_i,t), T_i^\alpha, r_{ij}^{\alpha\beta}(w_i,z_i,t), g_{i\alpha\beta}^\gamma(w_i,z_i,t)$ converges for $|t|<\frac{1}{lb}$.

We denote by $\tilde{W}_i^\delta$ the subdomain of $W_i$ consisting of all points $(w_i,z_i), |w_i|<1, |z_i|<1-\delta$. Then $\left\{\tilde{W}_i^\delta \right\},i\in I$ cover $V$. Then by the argument of \cite{Kod62} p.158, we obtain the equality
\begin{align*}
\varphi_i\left( g_{ik}\left( \varphi_k(z_k,t), z_k \right), t \right)= f_{ik}\left( \varphi_k(z_k,t), z_k \right), \,\,\,\,\,\textnormal{for}\,\,\,|t|<\epsilon,\,\,\, \left( \varphi_k(z_k,t), z_k \right) \in \tilde{W}_i^\delta \cap \tilde{W}_k^\delta
\end{align*}
for a sufficiently small number $\epsilon >0$, which proves Theorem \ref{iv3}.
\end{proof}

\subsection{Maximal families: Theorem of completeness for simultaneous deformations of non-degenerate invariant complex submanifolds and foliated analytic structures on a fixed compact complex manifold}\

\begin{definition}\label{nd31}
Let $\mathcal{V} \subset \left( W\times M, \Theta_\mathcal{F} \right)$ be an extended foliated analytic family of compact non-degenerate invariant complex submanifolds of compact foliated complex manifolds $\left(W, \Theta_{\mathcal{F}_t} \right),t\in M$ with $\Theta_\mathcal{F}$ locally free, and let $t_0$ be a point in $M$. We say that $\left( \mathcal{V}, \Theta_{\mathcal{F}_\mathcal{V}}:=\Theta_\mathcal{F}|_\mathcal{V} \right)\xrightarrow{\omega} M$ is maximal at $t_0$ if, for any extended foliated analytic family $\mathcal{V}'\subset \left( W\times M', \Theta_{\mathcal{F}'}\right)\xrightarrow{\omega'} M'$ of compact non-degenerate invariant complex submanifolds of $\left( W, \Theta_{\mathcal{F}'_{t'}} \right),t'\in M'$ such that $\omega^{-1}(t_0)= \omega_i'^{-1}(t_0')$ and $\Theta_{\mathcal{F}_{t_0}}= \Theta_{\mathcal{F}'_{t_0'}},t_0'\in M'$, there exists a holomorphic map $h$ of a neighborhood $N'$ of $t_0'$ on $M'$ into $M$ which maps $t_0'$ into $t_0$ such that $\omega'^{-1}(t')=\omega^{-1}\left(h(t')\right)$ and $\Theta_{\mathcal{F}_{h(t')}}= \Theta_{\mathcal{F}'_{t'}}$ for $t'\in N'$. We note that if we set a holomorphic map $\hat{h}:\left(W\times N', \Theta_{\mathcal{F}'}|_{N'} \right)\to \left( W\times M, \Theta_{\mathcal{F}} \right)$ defined by $(w,t')\mapsto (w,h(t'))$, then $\left( \mathcal{V}', \Theta_{\mathcal{F}_{\mathcal{V}'}} \right)|_{N'}$ is the family induced from the family $\left( \mathcal{V},\Theta_{\mathcal{F}_\mathcal{V}} \right)$ by $\hat{h}|_{\mathcal{V}'|_{N'}}$ in the sense of \textnormal{Part I}, which means that $\left( \mathcal{V}, \Theta_{\mathcal{F}_\mathcal{V}}\right)\xrightarrow{\omega}  M $ is complete relative to $\left(W, \Theta_{\mathcal{F}_{t_0}} \right)$ at $t_0$.
\end{definition}

\begin{theorem}[Theorem of completeness]\label{nna10}
Let $\mathcal{V}\subset \left( W\times M_1, \Theta_{\mathcal{F}}\right)$ be an extended foliated analytic family of compact non-degenerate invariant complex submanifolds $V_t$ of $\left(W, \Theta_{\mathcal{F}_t}\right),t\in M_1$. If the characteristic map
\begin{align*}
\rho_0: T_0\left(M_1\right)\to \mathbb{H}^0\left(W, \left(V, \Theta_{\mathcal{F}_0}\right)^\bullet \right)
\end{align*}
is bijective, then the family $\mathcal{V}\subset \left(W\times M_1, \Theta_\mathcal{F}\right)$ is maximal at $t=0$.
\end{theorem}

\begin{proof}
Consider an arbitrary extended foliated analytic family $\mathcal{V}'\subset (W\times M, \Theta_{\mathcal{F}'})$ of compact non-degenerate invariant complex manifolds $V_s',s\in M'$ of $(W, \Theta_{\mathcal{F}_s'})$, where $M'=\{s=(s_1,...,s_q)\in \mathbb{C}^q ||s|<1\}$. We will construct a holomorphic map $h:s\to t= h(s)$ of a neighborhood $N'$ of $0$ in $M'$ into $M_1$ with $h(0)=0, V_s'=V_{h(s)}$ and $\Theta_{\mathcal{F}_s'}=\Theta_{\mathcal{F}_{h(s)}}$.

We keep the notations in subsection \ref{iv30}, so that the invariant complex submanifold $V_t$ of $(W, \Theta_{\mathcal{F}_t})$ is defined on each domain $W_i, i\in I$ by the equation $w_i=\varphi_i(z_i,t)$ and satisfy
\begin{align*}
\left[ T_i^\alpha(w_i,z_i,t), w_i^\lambda- \varphi_i^\lambda (z_i,t)     \right]= \sum_{\mu=1}^r \left( w_i^\mu - \varphi_i^\mu(z_i,t)  \right) S_{i\mu}^{\alpha \lambda}(w_i,z_i,t), \,\,\,\,\,\,\,\,\alpha=1,...,p
\end{align*}

We may assume that $V_s'$ is defined in each domain $W_i, i\in I$ by $w_i=\theta_i(z_i,s)$, where $\theta_i(z_i,s)$ is a vector-valued holomorphic function of $z_i$ and $s$, $|z_i|<1,|s|<1$, and $\Theta_{\mathcal{F}'}$ on $W_i\times M'$ is generated by $T_i'^1(w_i,z_i,s),..., T_i'^p(w_i,z_i,s)\in \Gamma\left(W_i\times M', \Theta_{W\times M'/M} \right)$ such that
\begin{align*}
\left[ T_i'^\alpha(w_i,z_i,t) w_i^\lambda- \theta_i^\lambda(z_i,t)\right] = \sum_{\mu=1}^r \left( w_i^\mu- \theta_i^\mu(z_i,s) \right) S_{i\mu}'^{\alpha \lambda}(w_i,z_i,t),\,\,\,\,\,\alpha=1,..., p.
\end{align*}
for some holomorphic functions $S_{i\mu}'^{\alpha \lambda}(w_i,z_i,t)$, and we have $S_{i\mu}'^{\alpha\lambda}(0,z_i,0)= S_{i \mu}^{\alpha \lambda}(0,z_i)$. Since $\Theta_{\mathcal{F}_0}=\Theta_{\mathcal{F}'_0}$, if we set $T_{0i}'^\alpha= T_i'^\alpha(w_i,z_i,0)$, then we have $T_{0i}^\alpha= \sum_{\beta=1}^p b_{0i}^{\alpha\beta} T_{0i}'^\beta$ for some $b_{0i}^{\alpha\beta}\in \Gamma\left(W_i, \mathcal{O}_W \right)$. Then $V_s'=V_{h(s)}$ and $\Theta_{\mathcal{F}_s'}= \Theta_{\mathcal{F}_{h(s)}}$ are equivalent to
\begin{align}
\theta_i(z_i,s)&= \varphi_i(z_i, h(s)) \label{iv31}\\
T_i^\alpha(w_i,z_i, h(s))&= \sum_{\beta=1}^p b_{i}^{\alpha\beta}(w_i,z_i,s) T_i'^{\beta}(w_i,z_i,s), \label{iv33}
\end{align}
for some $b_i^{\alpha\beta}(w_i, z_i, s)\in \Gamma\left( W_i\times M', \mathcal{O}_{W\times M'}\right)$. We note that $(\ref{iv33})$ implies (see Part I)
\begin{align}
\sum_{\beta=1}^p b_i^{\alpha\beta}r_{ij}'^{\beta \gamma}&=\sum_{\beta=1}^p  r_{ij}^{\alpha\beta}(h(s)) b_j^{\beta \gamma }\,\,\,\,\,\,\,\,\, i\in I \label{iv34} \\
\sum_{c,g=1}^p b_i^{\alpha c } b_i^{\beta g } g_{i c g}'^\gamma  +  &\sum_{c,=1}^p b_i^{\alpha c } T_i'^c \left( b_i^{\beta \gamma } \right)- \sum_{g=1}^p b_i^{\beta g } T_i'^g\left(b_i^{\alpha \gamma }\right) - \sum_{\eta=1}^p g_{i\alpha\beta}^\eta( h(s)) b_i^{\eta\gamma } = 0. \label{ndd15}
\end{align}

Recall Notation \ref{a12} and let us write $h(s)=h_1(s)+ h_2(s) +\cdots, \varphi_i(z_i,t)=\varphi_{i|1}(z_i,t) + \varphi_{i|2}(z_i,t) + \cdots , \theta_i(z_i,s)=\theta_{i|1}(z_i,s)+\theta_{i|2}(z_i,s)+ \cdots,  T_i^\alpha = T_{i|1}^\alpha + T_{i|2}^\alpha + \cdots , T_i'^\alpha = T_{i|1}'^\alpha + T_{i|2}'^\alpha + \cdots$, and $b_{i}^{\alpha\beta}= b_{i|1}^{\alpha\beta} + b_{i|2}^{\alpha\beta}+ \cdots $. We will construct $h(s)$ and $b_i^{\alpha\beta}(w_i,z_i,s)$ satisfying $(\ref{iv31}),(\ref{iv33}),(\ref{iv34})$ and $(\ref{ndd15})$ by solving the system of congruences by induction on $m$
\begin{align}
\theta_i(z_i,s)&\equiv_m \varphi_i\left( z_i, h^m(z) \right),\,\,\,\,\,\,\,\, i\in I, \,\,\,\,\,m=1,2,3,  \label{iv32}\\
T_i^\alpha(w_i,z_i, h^m(s))&\equiv_m \sum_{\beta=1}^p b_i^{\alpha\beta m} (w_i,z_i,s) T_i'^\beta(w_i,z_i,s), \,\,\,\,\,\,\,\,\, i\in I, \,\,\,\,\,m=1,2,3,  \label{iv35}\\
\sum_{\beta=1}^p b_i^{\alpha\beta m}r_{ij}'^{\beta \gamma}&\equiv_m \sum_{\beta=1}^p r_{ij}^{\alpha\beta}(h^m(s)) b_j^{\beta \gamma m},\,\,\,\,\,\,\,\,\, i,j\in I, \,\,\,\,\,m=1,2,3, \cdots \label{iv36} \\
\sum_{c,g=1}^p b_i^{\alpha c m} b_i^{\beta g m} g_{i c g}'^\gamma  +  &\sum_{c,=1}^p b_i^{\alpha c m} T_i'^c \left( b_i^{\beta \gamma m} \right)- \sum_{g=1}^p b_i^{\beta g m} T_i'^g\left(b_i^{\alpha \gamma m}\right) - \sum_{\eta=1}^p g_{i\alpha\beta}^\eta( h^m(s)) b_i^{\eta\gamma m} \equiv_m 0. \label{ndd16}
\end{align}
Since $\sigma_0:T_0(M_1)\to \mathbb{H}^0\left( W, \left(V, \Theta_{\mathcal{F}_0}\right)^\bullet   \right)$ is an isomorphism by hypothesis, 
\begin{align*}
\left\{ \left( \left\{ T_{0i}^\alpha \mapsto \overline{- \frac{\partial T_i^\alpha(w_i,z_i,t)}{\partial t_1}|_{t=0}} \right\} ,\left\{\frac{\partial \varphi_i(z_i,t)}{\partial t_1}|_{t=0} \right\}\right),...,\left(  \left\{ T_{0i}^\alpha \mapsto \overline{- \frac{\partial T_i^\alpha(w_i,z_i,t)}{\partial t_l}|_{t=0}} \right\} ,\left\{\frac{\partial \varphi_i(z_i,t)}{\partial t_l}|_{t=0} \right\}\right) \right\}
\end{align*}
 is a basis of $\mathbb{H}^0\left(  W,  \left( V, \Theta_{\mathcal{F}_0} \right)^\bullet \right)$. Any element $\left( \{\Pi_i, \omega_i\} \right)\in \mathbb{H}^0\left( W,  \left( V, \Theta_{\mathcal{F}_0} \right)^\bullet   \right)$ with $\Pi_i(T_{0i}^\alpha)= \overline{\Pi_i^\alpha}$ for $\Pi_i^\alpha \in \Gamma(W_i, \Theta_W)$ can be written in the form
\begin{align*}
\omega_i(z_i)= \varphi_{i|1}(z_i, u)=\sum_{\eta=1}^l \frac{\partial \varphi_i(z_i,t)}{\partial t_\eta}|_{t=0} \cdot u^\alpha,\,\,\,\,\,\,\,\,\, \Pi_i^\alpha - \left( - \sum_{\eta=1}^l \frac{\partial T_i^\alpha}{\partial t_\eta}|_{t=0} \cdot  u_\eta  \right)= \sum_{\beta=1}^p c_{i|1}^{\alpha\beta} T_{0i}'^\beta
\end{align*}
for some constant $u= \left(u^1,..., u^l \right)$ and some $c_{i|1}^{\alpha\beta}(u) \in \Gamma \left(W_i, \mathcal{O}_W \right)$. 
 
   Since $\left\{ \left( \left\{ T_{0i}'^\alpha \mapsto \overline{- T_{i|1}'^\alpha(w_i,z_i,s)} \right\}, \theta_{i|1}(z_i,s) \right) \right\}, i\in I$ represents a linear form in $s$ whose coefficients are in $\mathbb{H}^0\left( W, \left( V, \Theta_{\mathcal{F}_0} \right)^\bullet \right)$, there exists a linear vector-valued function $h^1(s)$ and holomorphic functions $b_{i|1}^{\alpha\beta}(w_i,z_i,s)$ such that $\theta_{i|1}(z_i,s)= \varphi_{i|1}\left( z_i, h_1(s) \right)$ which proves $(\ref{iv32})_1$ and
 \begin{align*}
T_i^{\alpha}\left(w_i,z_i, h^1(s)\right) &\equiv_1 T_{0i}^\alpha + \sum_{\eta=1}^l \frac{\partial T_i^\alpha}{\partial t_\eta}|_{t=0}\cdot h_1^\eta(s) \equiv_1  T_{0i}^\alpha + \sum_{\beta=1}^p b_{0i}^{\alpha\beta} \left(\sum_{\delta=1}^q \frac{\partial T_i'^\beta}{\partial s_\delta}|_{s=0}\cdot s^\delta \right) + \sum_{\beta=1}^p b_{i|1}^{\alpha \beta} T_{0i}'^\beta \\
&\equiv_1 \sum_{\beta=1}^p \left( b_{0i}^{\alpha\beta}+ b_{i|1}^{\alpha\beta} \right)\left( T_{0i}'^\beta + \sum_{\delta=1}^q  \frac{\partial T_i^\beta}{\partial s_\delta}|_{s=0} \cdot s^\delta  \right) \equiv_1 \sum_{\beta=1}^p \left( b_{0i}^{\alpha\beta} + b_{i|1}^{\alpha \beta} \right) T_i'^\beta(w_i,z_i,s)
\end{align*}
which implies $(\ref{iv35})_1$. We show $(\ref{iv36})_1$. In fact, we have
\begin{align*}
&\sum_{\beta=1}^p r_{ij}^{\alpha\beta}(h^1(s)) T_j^\beta (h^1(s)) \equiv_1 T_i^\alpha(h^1(s))\equiv_1 \sum_{\beta=1}^p b_i^{\alpha \beta 1} T_i'^\beta \equiv_1 \sum_{\beta, \gamma=1}^p b_i^{\alpha\beta 1} r_{ij}'^{\beta \gamma} T_j'^\gamma\\
& \Longrightarrow \sum_{\gamma=1}^p \left( \sum_{\beta=1}^p b_i^{\alpha\beta 1} r_{ij}'^{\beta \gamma} - r_{ij}^{\alpha\beta }(h^1(s)) b_j^{\beta \gamma 1}   \right) T_j'^\gamma \equiv_1 0 \Longrightarrow  \sum_{\gamma=1}^p \left( \sum_{\beta=1}^p b_i^{\alpha\beta 1} r_{ij}'^{\beta \gamma} - r_{ij}^{\alpha\beta }(h^1(s)) b_j^{\beta \gamma 1}   \right) T_{0j}'^\gamma \equiv_1 0\\
&\Longrightarrow \sum_{\beta=1}^p b_i^{\alpha\beta 1} r_{ij}'^{\beta \gamma} - r_{ij}^{\alpha\beta }(h^1(s)) b_j^{\beta \gamma 1}  \equiv_1 0
\end{align*}

On the other hand, we show $(\ref{ndd16})_1$. In fact,
\begin{align*}
&\sum_{\gamma, \xi=1}^p g_{i\alpha\beta}^\gamma(h^1(s)) b_i^{\gamma \xi 1} T_i'^\xi \equiv_1 \sum_{\gamma=1}^p g_{i\alpha\beta}^\gamma(h(s)) T_i^\gamma(h(s))\equiv_1 \left[ T_i^\alpha(h^1(s)), T_i^\beta(h^1(s))\right] \\
&\equiv_1 \left[\sum_{\gamma=1}^p b_i^{\alpha \gamma 1} T_i'^\gamma , \sum_{\delta=1}^p b_i^{\beta \delta 1} T_i'^\delta\right] \equiv_1 \sum_{\gamma, \delta=1}^p b_i^{\alpha \gamma 1} T_i'^\gamma\left( b_i^{\beta \delta 1}   \right) T_i'^\delta + \sum_{\gamma, \delta, \xi=1}^p b_i^{\alpha \gamma 1} b_i^{\beta \delta 1}  g_{i\gamma \delta}'^\xi T_i'^\xi - \sum_{\gamma, \delta=1}^p b_i^{\beta \delta 1} T_i'^\delta \left( b_i^{\alpha \gamma 1} \right) T_i'^\gamma \\
&\iff \sum_{\xi=1}^p\left( -  g_{i\alpha\beta}^\gamma(h^1(s)) b_i^{\gamma \xi 1} + \sum_{\gamma=1}^p b_i^{\alpha \gamma 1} T_i'^\gamma\left( b_i^{\beta \xi 1} \right)  + \sum_{\gamma, \delta=1}^p  b_i^{\alpha \gamma 1} b_i^{\beta \delta 1}  g_{i\gamma \delta}'^\xi  - \sum_{\delta=1}^p b_i^{\beta \delta 1} T_i'^\delta \left( b_i^{\alpha \xi 1} \right)   \right) T_i'^\xi \equiv_1 0\\
&\Longrightarrow \sum_{\xi=1}^p\left( -  g_{i\alpha\beta}^\gamma(h^1(s)) b_i^{\gamma \xi 1} + \sum_{\gamma=1}^p b_i^{\alpha \gamma 1} T_i'^\gamma\left( b_i^{\beta \xi 1} \right)  + \sum_{\gamma, \delta=1}^p  b_i^{\alpha \gamma 1} b_i^{\beta \delta 1}  g_{i\gamma \delta}'^\xi  - \sum_{\delta=1}^p b_i^{\beta \delta 1} T_i'^\delta \left( b_i^{\alpha \xi 1} \right)   \right) T_{0i}'^\xi \equiv_1 0\\
&\Longrightarrow  -  g_{i\alpha\beta}^\gamma(h^1(s)) b_i^{\gamma \xi 1} + \sum_{\gamma=1}^p b_i^{\alpha \gamma 1} T_i'^\gamma\left( b_i^{\beta \xi 1} \right)  + \sum_{\gamma, \delta=1}^p  b_i^{\alpha \gamma 1} b_i^{\beta \delta 1}  g_{i\gamma \delta}'^\xi  - \sum_{\delta=1}^p b_i^{\beta \delta 1} T_i'^\delta \left( b_i^{\alpha \xi 1} \right)   \equiv_1 0
\end{align*}

Now suppose that we have already constructed $h^m(s)$ and $b_i^{\alpha m}(w_i,z_i,s)$ satisfying $(\ref{iv32})_m-(\ref{ndd16})_m$. We will find $h_{m+1}(s)$ and $b_{i|m+1}^{\alpha\beta}(w_i,z_i,s)$ such that $h^{m+1}(s)= h^m(s) + h_{m+1}(s)$ and $b_i^{\alpha\beta (m+1)}= b_i^{\alpha\beta m} + b_{i|m+1}^{\alpha\beta}$ which satisfy $(\ref{iv32})_{m+1}-(\ref{ndd16})_{m+1}$. We set
\begin{align}
\omega_i(z_i,s)&:\equiv_{m+1} \theta_i(z_i,s)- \varphi_i\left( z_i, h^m(s)  \right)\\
\Pi_i^\alpha &:\equiv_{m+1}  T_i^\alpha(w_i,z_i, h^m(s))- \sum_{\beta=1}^p b_i^{\alpha \beta m} T_i'^\beta(w_i,z_i,s) \label{nna2} \\
B_{ij|m+1}^{\alpha\beta} &:\equiv_{m+1} \sum_{\beta=1}^p b_i^{\alpha\beta m}r_{ij}'^{\beta \gamma}-\sum_{\beta=1}^p r_{ij}^{\alpha\beta}(h^m(s)) b_j^{\beta \gamma m}
\end{align}
\begin{align}
G_{i|m+1}^{\alpha \beta \gamma} &:\equiv_m \sum_{c,g=1}^p b_i^{\alpha c m} b_i^{\beta g m} g_{i c g}'^\gamma + \sum_{c,=1}^p b_i^{\alpha c m} T_i'^c \left( b_i^{\beta \gamma m} \right)- \sum_{g=1}^p b_i^{\beta g m} T_i'^g\left(b_i^{\alpha \gamma m}\right) - \sum_{\eta=1}^p g_{i\alpha\beta}^\eta( h^m(s)) b_i^{\eta\gamma m}
\end{align}
We define $\Pi_i \in \Gamma\left( W_i, \mathscr{H}om_{\mathcal{O}_W}\left( \Theta_{\mathcal{F}_0}, \frac{\Theta_W}{\Theta_{\mathcal{F}_0}}  \right)  \right)$ by
\begin{align*}
\Pi_i:\Gamma\left( W_i, \Theta_{\mathcal{F}_0}  \right) &\to \Gamma\left( W_i, \frac{\Theta_W}{\Theta_{\mathcal{F}_0}}  \right) \\
       T_{0i}^\alpha &\mapsto \overline{\Pi_i^\alpha}
\end{align*}

We claim that $\left\{ \Pi_i, \omega_i(z_i,t) \right \}$ defines a $0$-cocycle in the \v Cech resolution of $\left(V, \Theta_{\mathcal{F}_0} \right)^\bullet$. In fact, we note that $\omega_i(z_i,s)=F_{ik}(z)\cdot \omega_k(z_k,s)$ for $z\in U_i\cap U_k$ (see \cite{Kod62} p.160). We note that
\begin{align*}
\Pi_i^\alpha - \sum_{\beta=1}^p r_{0ij}^{\alpha\beta} \Pi_j^\beta &\equiv_{m+1} T_i^\alpha \left( h^m(s)\right )- \sum_{\beta=1}^p b_i^{\alpha\beta m } T_i'^\beta(s) - \sum_{\beta=1}^p r_{ij}^{\alpha\beta}\left(h^m(s)\right)\left( T_j^\beta\left(h^m(s)\right)- \sum_{\gamma=1}^p b_j^{\beta \gamma m } T_j'^\gamma (s)    \right) \\
&\equiv_{m+1}  - \sum_{\beta, \gamma=1}^p b_i^{\alpha \beta m} r_{ij}'^{\beta \gamma }T_j'^\gamma(s) + \sum_{\beta, \gamma=1}^p r_{ij}^{\alpha\beta}\left(h^m(s)\right) b_j^{\beta \gamma m} T_j'^\gamma(s) \\
&\equiv_{m+1} - \sum_{\gamma=1}^p \left(   \sum_{\beta=1}^p b_i^{\alpha\beta}r_{ij}'^{\beta \gamma}- r_{ij}^{\alpha\beta} \left(h^m(s)\right) b_j^{\beta \gamma m}              \right) T_j'^\gamma(s) \equiv_{m+1}  - \sum_{\gamma=1}^p B_{ij|m+1}^{\alpha \gamma} T_{0j}'^\gamma
\end{align*}
This implies that $\delta\left( \left\{ \Pi_i , \omega_i (z_i, s) \right\} \right)=0$. We show that $D_1\left( \Pi_i \right)=0$. First we note that 
\begin{align*}
\left[\sum_{\gamma=1}^p b_i^{\alpha \gamma m} T_i'^\gamma , \sum_{\delta=1}^p b_i^{\beta \delta m} T_i'^\delta\right]& = \sum_{\gamma, \delta=1}^p b_i^{\alpha \gamma m} T_i'^\gamma\left( b_i^{\beta \delta m}   \right) T_i'^\delta + \sum_{\gamma, \delta, \xi=1}^p b_i^{\alpha \gamma m} b_i^{\beta \delta m}  g_{i\gamma \delta}'^\xi T_i'^\xi - \sum_{\gamma, \delta=1}^p b_i^{\beta \delta m} T_i'^\delta \left( b_i^{\alpha \gamma m} \right) T_i'^\gamma
\end{align*}
and
\begin{align*}
\left[\sum_{\gamma=1}^p b_i^{\alpha \gamma m} T_i'^\gamma , \sum_{\delta=1}^p b_i^{\beta \delta m} T_i'^\delta\right] &  \equiv_{m+1} \left[  T_i^\alpha(h^m(s))- \Pi_{i|m+1}^\alpha, T_i^\beta(h^m(s)) - \Pi_{i|m+1}^\beta    \right] \\
&\equiv_{m+1} - \left[ T_{0i}^\alpha, \Pi_{i|m+1}^\beta\right] + \left[ T_{0i}^\beta,  \Pi_{i|m+1}^\alpha \right] + \sum_{\gamma=1}^p g_{i\alpha\beta}^\gamma (h^m(s)) T_i'^\gamma(h^m(s))\\
&\equiv_{m+1} - \left[ T_{0i}^\alpha, \Pi_{i|m+1}^\beta\right] + \left[ T_{0i}^\beta,  \Pi_{i|m+1}^\alpha \right] + \sum_{\gamma=1}^p g_{i\alpha\beta}^\gamma (h^m(s))\left(  \Pi_{i|m+1}^\gamma + \sum_{\xi=1}^p b_i^{\gamma \xi m} T_i'^\xi    \right) \\
&\equiv_{m+1}   - \left[ T_{0i}^\alpha, \Pi_{i|m+1}^\beta\right] + \left[ T_{0i}^\beta,  \Pi_{i|m+1}^\alpha \right] + \sum_{\gamma=1}^p g_{0i\alpha\beta}^\gamma \Pi_{i|m+1}^\gamma  + \sum_{\gamma,\xi=1}^p g_{i\alpha\beta}^\gamma(h^m(s)) b_i^{\gamma \xi m} T_i'^\xi
\end{align*}

Then we have
\begin{align}\label{ndd18}
&- \left[ T_{0i}^\alpha, \Pi_{i|m+1}^\beta\right] + \left[ T_{0i}^\beta,  \Pi_{i|m+1}^\alpha \right] + \sum_{\gamma=1}^p g_{0i\alpha\beta}^\gamma \Pi_{i|m+1}^\gamma   \\
&\equiv_{m+1}  \sum_{\gamma, \xi=1}^p b_i^{\alpha \gamma m} T_i'^\gamma\left( b_i^{\beta \xi m}   \right) T_i'^\xi + \sum_{\gamma, \delta, \xi=1}^p b_i^{\alpha \gamma m} b_i^{\beta \delta m}  g_{i\gamma \delta}'^\xi T_i'^\xi - \sum_{\xi, \delta=1}^p b_i^{\beta \delta m} T_i'^\delta \left( b_i^{\alpha \xi m} \right) T_i'^\xi - \sum_{\gamma,\xi=1}^p g_{i\alpha\beta}^\gamma(h^m(s)) b_i^{\gamma \xi m} T_i'^\xi \notag \\
&\equiv_{m+1} \sum_{\xi=1}^p \left(  \sum_{\gamma=1}^p  b_i^{\alpha \gamma m} T_i'^\gamma\left( b_i^{\beta \xi m}   \right)  + \sum_{\gamma, \delta=1}^p b_i^{\alpha \gamma m} b_i^{\beta \delta m} g_{i\gamma \delta}'^\xi - \sum_{\delta=1}^p b_i^{\beta \delta m} T_i'^\delta \left( b_i^{\alpha \xi m} \right)  - \sum_{\gamma=1}^p g_{i\alpha\beta}^\gamma(h^m(s)) b_i^{\gamma \xi m}   \right) T_i'^\xi \notag \\
&\equiv_{m+1} \sum_{\xi=1}^p G_{i|m+1}^{\alpha \beta \xi} T_{0i}'^\xi \notag
\end{align}

On the other hand, we note that
\begin{align*}
&\left[ V_{0i}^\alpha, \omega_i^\lambda(z_i,s)\right]= \left[ T_{0i}^\alpha, \omega_i^\lambda(z_i,s)\right]|_{w_i=0} \equiv_{m+1} \left[ \sum_{\beta=1}^p b_i^{\alpha \beta m} T_i'^\beta, \omega_i^\lambda(z_i,s)\right]|_{w_i=\theta_i(z_i,s)}\\
&\equiv_{m+1}  \sum_{\beta=1}^p b_i^{\alpha\beta m} \left[  T_i'^\beta,  \theta_i^\lambda(z_i,s) - w_i^\lambda + w_i^\lambda - \varphi_i^\lambda \left(z_i, h^m(s) \right)      \right] |_{w_i= \theta_i(z_i,s)}\\
&\equiv_{m+1} -\left[\Pi_i^\alpha,  w_i^\lambda - \varphi_i^\lambda \left(z_i, h^m(s) \right)\right]|_{w_i= \theta_i(z_i,s)} + \left[ T_i^\alpha \left(h^m(s) \right) , w_i^\lambda - \varphi_i^\lambda \left(z_i,h^m(s) \right)\right] |_{w_i=\theta_i(z_i,s)}\\
&\equiv_{m+1}- \left[ \Pi_i^\alpha, w_i^\lambda\right]|_{w_i=0} + \left[ \sum_{\mu=1}^r \left(w_i^\mu- \varphi_i^\mu(z_i, h^m(s))    \right) S_{i\mu}^{\alpha \lambda}\left(w_i,z_i,h^m(s)\right)\right] |_{w_i=\theta_i(z_i,s)}\\
&\equiv_{m+1} - \left[ \Pi_i^\alpha, w_i^\lambda \right]|_{w_i=0} + \sum_{\mu=1}^r \left( \theta_i^\mu(z_i,s)- \varphi_i^\mu \left(z_i, h^m (s) \right) \right) S_{i\mu}^{\alpha \lambda}\left(\theta_i(z_i,s),z_i, h^m(s)\right)\\
&\equiv_{m+1} - \left[ \Pi_i^\alpha, w_i^\lambda \right]|_{w_i=0} + \sum_{\mu=1}^r \omega_i^\mu(z_i,s) S_{i\mu}^{\alpha \lambda}(0,z_i)
\end{align*}  
This implies that $E_1\left( \Pi_i, \omega_i(z_i,s) \right)=0$. This proves the claim. Hence $\left\{ \Pi, \omega_i(z_i,s) \right\}$ is a homogeneous polynomial of degree $m+1$ in $s$ with coefficients in $\mathbb{H}^0\left( W, \left( V, \Theta_{\mathcal{F}_0}\right)^\bullet \right)$, so that there exist a homogenous polynomial $h_{m+1}(s)$ of degree $m+1$ in $s$, and holomorphic functions $b_{i|m+1}^{\alpha\beta}(w_i,z_i, s)$ which is homogeneous of degree $m+1$ in $s$ such that $\omega_i(z_i,s)= \varphi_{i|1}\left( z_i, h_{m+1}(s) \right)$ and
\begin{align}\label{nna5}
\Pi_i^\alpha(w_i,z_i, s) - \left(-  \sum_{\eta=1}^l \frac{\partial T_i^\alpha(w_i,z_i,t)}{\partial t_\eta}|_{t=0} \cdot h_{m+1}^\eta (s) \right) = \sum_{\beta=1}^p b_{i|m+1}^{\alpha\beta} T_{0i}'^\beta
\end{align}
Therefore we have $\varphi_i\left( z_i, h^{m+1}(s) \right)\equiv_{m+1} \varphi_i\left( z_i, h^m(s) \right) + \omega_i ( z_i,s)\equiv_{m+1} \theta_i(z_i,s)$ which proves $(\ref{iv32})_{m+1}$. On the other hand, we have
\begin{align*}
&T_i^\alpha \left(w_i,z_i, h^m(s) \right)- \sum_{\beta=1}^p b_i^{\alpha\beta m} T_i'^\beta(w_i,z_i,s) +  \sum_{\alpha=1}^l \frac{\partial T_i^\alpha(w_i,z_i,t)}{\partial t_\alpha}|_{t=0} \cdot h_{m+1}^\alpha (s) \equiv_{m+1} \sum_{\beta=1}^p b_{i|m+1}^{\alpha\beta} T_{i}'^\beta (w_i,z_i,s) \\
&\Longrightarrow  T_i^\alpha \left(w_i, z_i, h^m(s)+h_{m+1}(s)\right) \equiv_{m+1} \sum_{\beta=1}^p \left( b_i^{\alpha\beta m} + b_{i|m+1}^{\alpha\beta}  \right) T_i'^\beta (w_i, z_i, s)
\end{align*}
which proves $(\ref{iv35})_{m+1}$. We check $(\ref{iv36})_{m+1}$. In fact, we note that
\begin{align*}
&- \sum_{\gamma=1}^p \left(   \sum_{\beta=1}^p b_i^{\alpha\beta m}r_{ij}'^{\beta \gamma}- r_{ij}^{\alpha\beta}(h^m(s)) b_j^{\beta \gamma m}              \right) T_{0j}'^\gamma\equiv_{m+1}\Pi_i^\alpha - \sum_{\beta=1}^p r_{0ij}^{\alpha\beta} \Pi_j^\beta\\
& \equiv_{m+1} \sum_{\beta=1}^p b_{i|m+1}^{\alpha\beta} T_{0i}'^\beta - \sum_{\eta=1}^l \frac{\partial T_i^\alpha(w_i,z_i,t)}{\partial t_\eta}|_{t=0}\cdot h_{m+1}^\eta (s) - \sum_{\beta=1}^p r_{0ij}^{\alpha\beta} \left( \sum_{\gamma=1}^p b_{j|m+1}^{\beta \gamma} T_{0j}'^\gamma - \sum_{\eta=1}^l \frac{\partial T_j^\beta (w_i, z_i, t)}{\partial t_\eta}|_{t=0} \cdot h_{m+1}^\eta(s)     \right)\\
&\equiv_{m+1} \sum_{\beta, \gamma=1}^p  b_{i|m+1}^{\alpha\beta} r_{0ij}'^{\beta \gamma} T_{0j}'^\gamma  - \sum_{\beta=1}^p r_{0ij}^{\alpha\beta} \frac{\partial T_j^\beta(w_j,z_j,t)}{\partial t_\eta}|_{t=0}\cdot h_{m+1}^\eta (s)  - \sum_{\eta=1}^l \sum_{\beta=1}^p  \frac{\partial r_{ij}^{\alpha\beta}(w_j,z_j,t)}{\partial t_\eta}|_{t=0} \cdot T_{0j}^\beta \cdot h_{m+1}^\eta (s)\\
&- \sum_{\beta, \gamma=1}^p r_{ij}^{\alpha\beta}(h^m(s)) b_{j|m+1}^{\beta \gamma} T_{0j}'^\gamma+ \sum_{\beta=1}^p \sum_{\eta=1}^l r_{0ij}^{\alpha\beta}\cdot \frac{\partial T_j^\beta(w_j,z_j,t)}{\partial t_\eta}|_{t=0} \cdot h_{m+1}^\eta(s) \\
&\equiv_{m+1} \sum_{\beta,\gamma=1}^p b_{i|m+1}^{\alpha\beta}  r_{ij}'^{\beta \gamma} T_{0j}'^\gamma  - \sum_{\eta=1}^l \sum_{\beta, \gamma=1}^p \frac{\partial r_{ij}^{\alpha\beta}(w_j, z_j,t)}{\partial t_\eta}|_{t=0} \cdot h_{m+1}^\eta(s)\cdot b_{0j}^{\beta \gamma} T_{0j}'^\gamma - \sum_{\beta, \gamma=1}^p r_{0ij}^{\alpha\beta}b_{j|m+1}^{\beta \gamma} T_{0j}'^\gamma\\
&\equiv_{m+1} \sum_{\beta, \gamma=1}^p b_{i|m+1}^{\alpha\beta} r_{ij}'^{\beta \gamma} T_{0j}'^\gamma - \sum_{\eta=1}^l \sum_{\beta, \gamma=1}^p \frac{\partial r_{ij}^{\alpha\beta}(w_j, z_j,t)}{\partial t_\eta}|_{t=0} \cdot h_{m+1}^\eta(s)\cdot b_{0j}^{\beta \gamma } T_{0j}'^\gamma - \sum_{\beta, \gamma=1}^p r_{0ij}^{\alpha\beta} b_{j|m+1}^{\beta \gamma} T_{0j}'^\gamma
\end{align*}
Then we have
\begin{align*}
\sum_{\beta=1}^p\left( b_i^{\alpha\beta m} + b_{i|m+1}^{\alpha\beta}\right) r_{ij}'^{\beta \gamma} \equiv_{m+1} \sum_{\beta=1}^p r_{ij}^{\alpha\beta}\left( h^m(s)+ h_{m+1}(s) \right)\left(b_j^{\beta \gamma m}+ b_{j|m+1}^{\beta \gamma   } \right) 
\end{align*}

We check $(\ref{ndd16})_{m+1}$. In fact, we note that $(\ref{ndd16})_{m+1}$ is equivalent to
\begin{align*}
&\sum_{c,g=1}^p \left(b_i^{\alpha c m} + b_{i|m+1}^{\alpha c} \right) \left( b_i^{\beta g m} + b_{i|m+1}^{\beta g}\right)g_{i c g}'^\gamma + \sum_{c=1}^p \left( b_i^{\alpha c m}  + b_{i|m+1}^{\alpha c} \right) T_i'^c \left( b_i^{\beta \gamma m} + b_{i|m+1}^{\beta \gamma} \right)\\
&- \sum_{g=1}^p \left( b_i^{\beta g m} + b_{i|m+1}^{\beta g} \right) T_i'^g\left(b_i^{\alpha \gamma m} + b_{i|m+1}^{\alpha \gamma} \right) - \sum_{\eta=1}^p g_{i\alpha\beta}^\eta( h^m(s) + h_{m+1}(s)) \left( b_i^{\eta\gamma m} + b_{i|m+1}^{\eta \gamma}\right) \equiv_{m+1} 0
\end{align*}
which is equivalent to
\begin{align}\label{ndd17}
 - G_{i|m+1}^{\alpha \beta \gamma}&= \sum_{c, g=1}^r b_{0i}^{\alpha c } b_{i|m+1}^{\beta g} g_{0icg}'^\gamma + \sum_{c,g=1}^p b_{i|m+1}^{\alpha c} b_{0i}^{\beta g} g_{0icg}'^\gamma + T_{0i}^\alpha\left( b_{i|m+1}^{\beta \gamma} \right) + \sum_{c=1}^p b_{i|m+1}^{\alpha c} T_{0i}'^c\left( b_{0i}^{\beta \gamma } \right) \\
&- T_{0i}^\beta\left( b_{i|m+1}^{\alpha \gamma}   \right) - \sum_{g=1}^p b_{i|m+1}^{\beta g} T_{0i}'^g\left( b_{0i}^{\alpha \gamma } \right) - \sum_{\eta=1}^p g_{0i\alpha\beta}^\eta b_{i|m+1}^{\eta \gamma} - \sum_{\eta=1}^p \sum_{\xi=1}^l \frac{\partial g_{i\alpha\beta}^\eta}{\partial t_\xi}|_{t=0}\cdot h_{m+1}^\xi(s) b_{0i}^{\eta \gamma} \notag
\end{align}
We have to show $(\ref{ndd17})$. In fact, from $(\ref{ndd18})$, we have
{\small{\begin{align*}
& - \sum_{\gamma=1}^p G_{i|m+1}^{\alpha \beta \gamma} T_{0i}'^\gamma=\left[ T_{0i}^\alpha, \Pi_{i|m+1}^\beta \right]- \left[ T_{0i}^\beta, \Pi_{i|m+1}^\beta \right] - \sum_{\gamma=1}^p g_{0i\alpha\beta}^\gamma \Pi_{i|m+1}^\gamma \\
&=\left[ T_{0i}^\alpha,  \sum_{\gamma=1}^p b_{i|m+1}^{\beta \gamma} T_{0i}'^\gamma  - \sum_{\eta=1}^l \frac{\partial T_i^\beta}{\partial t_\eta}|_{t=0}\cdot h_{m+1}^\eta      \right] - \left[ T_{0i}^\beta, \sum_{\gamma=1}^p b_{i|m+1}^{\alpha \gamma} T_{0i}'^\gamma - \sum_{\eta=1}^l \frac{\partial T_i^\alpha}{\partial t_\eta}|_{t=0} \cdot h_{m+1}^\eta \right] \\
&- \sum_{\gamma=1}^p g_{0i\alpha\beta}^\gamma \left(\sum_{\xi=1}^p b_{i|m+1}^{\gamma \xi} T_{0i}'^\xi- \sum_{\eta=1}^p \frac{\partial T_i^\xi}{\partial t_\eta}|_{t=0}\cdot h_{m+1}^\eta   \right)\\
&= \sum_{\gamma=1}^p T_{0i}^\alpha \left( b_{i|m+1}^{\beta \gamma} \right) T_{0i}'^\gamma + \sum_{\gamma, \xi =1}^p b_{i|m+1}^{\beta \gamma} \left[ b_{0i}^{\alpha \xi} T_{0i}'^\xi, T_{0i}'^\gamma \right] - \sum_{\eta=1}^l \left[ T_{0i}^\alpha, \frac{\partial T_i^\beta}{\partial t_\eta}|_{t=0}   \right] \cdot h_{m+1}^\eta \\
&- \sum_{\gamma=1}^p T_{0i}^\beta \left( b_{i|m+1}^{\alpha \gamma}   \right) T_{0i}'^\gamma - \sum_{\gamma, \xi =1}^p b_{i|m+1}^{\alpha \gamma}\left[ b_{0i}^{\beta \xi} T_{0i}'^\xi, T_{0i}'^\gamma   \right] + \sum_{\eta=1}^l \left[ T_{0i}^\beta, \frac{\partial T_i^\alpha}{\partial t_\eta}|_{t=0} \right] \cdot h_{m+1}^\eta - \sum_{\gamma, \xi =1}^p g_{0i\alpha\beta}^\gamma b_{i|m+1}^{\gamma \xi} T_{0i}'^\xi + \sum_{ \gamma , \eta=1}^p g_{0i\alpha\beta}^\gamma  \frac{\partial T_i^\gamma }{\partial t_\eta}|_{t=0} \cdot h_{m+1}^\eta \\
&= \sum_{\gamma=1}^p T_{0i}^\alpha \left( b_{i|m+1}^{\beta \gamma} \right) T_{0i}'^\gamma - \sum_{\gamma, \xi=1}^p b_{i|m+1}^{\beta \gamma} T_{0i}'^\gamma\left(  b_{0i}^{\alpha \xi} \right) T_{0i}'^\xi + \sum_{\gamma, \xi, \delta=1}^p b_{i|m+1}^{\beta \gamma} b_{0i}^{\alpha \xi} g_{0i\xi \gamma}'^\delta T_{0i}'^\delta  - \sum_{\eta=1}^l \sum_{\gamma=1}^p h_{m+1}^\eta \cdot \frac{\partial g_{i\alpha\beta}^\gamma}{\partial t_\eta} |_{t=0} T_{0i}^\gamma \\
&- \sum_{\gamma=1}^p T_{0i}^\beta \left( b_{i|m+1}^{\alpha \gamma}   \right) T_{0i}'^\gamma + \sum_{\gamma, \xi=1}^p b_{i|m+1}^{\alpha \gamma} T_{0i}'^\gamma \left( b_{0i}^{\beta \xi} \right) T_{0i}'^\xi - \sum_{\gamma, \xi , \delta =1}^p b_{i|m+1}^{\alpha \gamma} b_{0i}^{\beta \xi} g_{0i\xi \gamma}'^\delta T_{0i}'^\delta  - \sum_{\gamma, \xi=1}^p g_{0i\alpha\beta} b_{i|m+1}^{\gamma \xi} T_{0i}'^\xi
\end{align*}}} 
Here we note that
{\small{\begin{align*}
\left[ T_i^\alpha, T_i^\beta \right] = \sum_{\gamma=1}^p g_{i\alpha\beta}^\gamma  T_i^\gamma \Longrightarrow \left[ \frac{\partial T_i^\alpha}{\partial t_\eta}, T_i^\beta \right] + \left[ T_i^\alpha, \frac{\partial T_i^\beta}{\partial t_\eta} \right]= \sum_{\gamma=1}^p \frac{\partial g_{i\alpha\beta}^\gamma}{\partial t_\eta}  T_i^\gamma + \sum_{\gamma=1}^p g_{i\alpha\beta}^\gamma \frac{\partial T_i^\gamma}{\partial t_\eta}\\
\Longrightarrow   \left[ \frac{\partial T_i^\alpha}{\partial t_\eta}|_{t=0}, T_{0i}^\beta \right] + \left[ T_{0i}^\alpha, \frac{\partial T_i^\beta}{\partial t_\eta}|_{t=0} \right]= \sum_{\gamma=1}^p \frac{\partial g_{i\alpha\beta}^\gamma}{\partial t_\eta}|_{t=0}  T_{0i}^\gamma + \sum_{\gamma=1}^p g_{0i\alpha\beta}^\gamma \frac{\partial T_i^\gamma}{\partial t_\eta}|_{t=0}
\end{align*}}}
This completes the inductive construction of $h^{m+1}(s)$ and $b_i^{\alpha\beta (m+1)}(w_i,z_i,s)$ satisfying $(\ref{iv32})_{m+1}-(\ref{ndd16})_{m+1}$.

\subsection{Proof of convergence} \

The convergence of the power series $h(s)$ and $b_i^{\alpha\beta}(w_i,z_i,s)$ follows from similar arguments from \cite{Kod62} p.160-161. In fact, let
\begin{align*}
A_v(s)= \frac{a_v}{16b_v} \sum_{n=1}^\infty \frac{1}{n^2} b_v^n\left( s_1 + s_2 + \cdots  + s_q \right)^n,\,\,\,\,\,\,v=0,1,2
\end{align*}
where $a_v$ and $b_v$ are positive constants. We assume the inequalities
\begin{align}
\varphi_i(z_i,t) &\ll \sum_{n=1}^\infty b^n\left( t_1 + \cdots + t_l  \right)^n\\
\theta_i(z_i,s) &\ll A_0(s) \\
T_i^\alpha(w_i,z_i,t) - T_{0i}^\alpha &\ll \sum_{n=1}^\infty e^n \left( t_1+ \cdots + t_l\right) \label{nna3} \\
T_i'^\alpha(w_i,z_i,s) - T_{0i}'^\alpha&\ll A_2(s)   
\end{align}

We note that there exists a constant $c_5$ such that, if
\begin{align*}
\varphi_{i|1}\left(z_i, h_n(s) \right)\ll a(s),
\end{align*}
we have 
\begin{align*}
h_n(s) \ll c_5 a(s)
\end{align*}

We also note that there exists a constant $c_6$ such that, if
\begin{align*}
\sum_{\beta=1}^p b_{i|m+1}^{\alpha\beta} T_{0i}'^\beta \ll a(s),
\end{align*}
we have
\begin{align*}
b_{i|m+1}^{\alpha\beta} \ll c_6 a(s)
\end{align*}

We have
\begin{align*}
b_{i|1}^{\alpha\beta}(w_i,z_i,s) &\ll A_1(s),\,\,\,\,\,\,\alpha,\beta=1,...,p\\
h^1(s) &\ll A_1(s)
\end{align*}
provided that the constant $a_1$ is sufficiently large. 

Suppose that $a_1\geq a_0$ and $a_1>a_2$ and the inequalities
\begin{align*}
h^m(s)\ll A_1(s),\,\,\,\,\,\,\,\,\,b_i^{\alpha\beta m}(w_i,z_i,s) - b_{0i}^{\alpha\beta} \ll A_1(s)
\end{align*}
hold for an integer $m\geq 1$. Then first we note that we have (see \cite{Kod62} p.161)
\begin{align} \label{nna6}
h_{m+1}(s) \ll \frac{c_5\left( 2 l^2  b^2 a_1 + b_0 \right)}{b_1} A_1(s)
\end{align}

We recall from $(\ref{nna2})$ that
\begin{align}\label{nna1}
\Pi_i^\alpha = \left[ T_i^\alpha\left(w_i,z_i, h_i^m(s)\right) - \sum_{\beta=1}^p b_i^{\alpha\beta m}T_i'^\beta(w_i,z_i,s) \right]_{m+1}
\end{align}
We estimate the first term of $(\ref{nna1})$. From $(\ref{nna3})$ we have
\begin{align*}
\left[ T_i^\alpha \left(w_i,z_i, h^m(s) \right) \right]_{m+1}= \left[ T_i^\alpha\left( w_i, z_i , h^m(s) \right) - T_{0i}^\alpha \right]_{m+1} \ll \sum_{n=2}^\infty e^n l^n A_1(s)^n \ll e^2 l^2 \frac{a_1}{b_1} A_1(s)\sum_{n=0}^\infty \left( \frac{l e a_1}{b_1} \right)^n \ll 2 e^2 l^2 \frac{a_1}{b_1} A_1(s) 
\end{align*}
We estimate the second term of $(\ref{nna1})$: if we take $a_1> a_2$ and $b_1>b_2$, then
\begin{align*}
\left[ \sum_{\beta=1}^p b_i^{\alpha\beta m} T_i'^\beta (w_i,z_i,s) \right]_{m+1}= \left[ \sum_{\beta=1}^p \left( b_i^{\alpha\beta m}- b_{0i}^{\alpha\beta} \right) \left(T_i'^\beta (w_i,z_i,s)- T_{0i}'^\beta \right)  \right]_{m+1}  \ll p A_1(s) A_2(s) \ll p \frac{a_2}{a_1} A_1(s)^2 \ll p \frac{a_2}{b_1} A_1(s)
\end{align*}

Then we have
\begin{align}\label{nna8}
\Pi_i^\alpha \ll \frac{2e^2l^2 a_1+ p a_2}{b_1}A_1(s)
\end{align}

We also note that from $(\ref{nna6})$
\begin{align}\label{nna7}
\sum_{\eta=1}^l \frac{\partial T_i^\alpha(w_i,z_i,t)}{\partial t_\eta}|_{t=0}\cdot h_{m+1}^\eta(s) \ll \frac{lMc_5\left(2 l^2a_1+ b_0 \right)}{b_1} A_1(s)
\end{align}
where $M=\max_{i,\alpha} \sup_{x_i\in W_i} \left| \frac{\partial T_i^\alpha(w_i,z_i,t)}{\partial t}|_{t=0} \right|$. Then from $(\ref{nna5}), (\ref{nna8})$ and $(\ref{nna7})$ we have
\begin{align*}
\sum_{\beta=1}^p b_{i|m+1}^{\alpha\beta} T_{0i}'^\beta = \Pi_i^\alpha(w_i,z_i, s) - \left(-  \sum_{\eta=1}^l \frac{\partial T_i^\alpha(w_i,z_i,t)}{\partial t_\eta}|_{t=0} \cdot h_{m+1}^\eta (s) \right) \ll \frac{2 e^2 l^2 a_1+ pa_2 + Mlc_5\left( 2l^2a_1 + b_0 \right)}{b_1} A_1(s)
\end{align*}
Therefore we have
\begin{align}\label{nna9}
b_{i|m+1}^{\alpha\beta} \ll \frac{c_6( 2e^2l^2 a_1 + pa_2)+ Mlc_5c_6(2l^2a_1 + b_0)}{b_1} A_1(s)
\end{align}
From $(\ref{nna6})$ and $(\ref{nna9})$, by taking $b_1$ sufficiently large, we have
\begin{align*}
h_{m+1}(s)\ll A_1(s),\,\,\,\,\,\,\,\,b_{i|m+1}^{\alpha\beta} \ll A_1(s)
\end{align*}
Consequently, by induction on $m$, we obtain the inequalities $h(s) \ll A_1(s)$ and $b_i^{\alpha\beta}(w_i,z_i,s) -b_{0i}^{\alpha\beta} \ll A_1(s)$ which implies that the power series $h(s)$ and $b_i^{\alpha\beta}(w_i,z_i,s)$ converges for $|s| < \frac{1}{qb_1}$. This completes the proof of Theorem \ref{nna10}. 

\end{proof}

\section{Simultaneous deformations of compact foliated complex manifolds defined by locally free subsheaves of tangent sheaves and their non-degenerate invariant complex submanifolds}

In this section we briefly touch upon simultaneous deformations of a compact foliated complex manifold $\left(W,\Theta_{\mathcal{F}_0}\right)$ with $\Theta_{\mathcal{F}_0}$ locally free and its compact non-degenerate invariant complex submanifold $V$ of arbitrary codimension. We will study simultaneous deformations of $V\subset \left( W, \Theta_{\mathcal{F}_0} \right)$ by using a complex of sheaves $\left( V, W, \Theta_{\mathcal{F}_0} \right)^\bullet$  from $(\ref{nd30})$ which combines the leaf complex associated to $\left(W, \Theta_{\mathcal{F}_0}  \right)$ and the complex of sheaves $(\ref{ins13})$ associated with the normal bundle $\mathcal{N}_{V/W}$. The author has not yet established Theorems of existence and completeness for simultaneous deformations of $V\subset \left(W, \Theta_{\mathcal{F}_0} \right)$. We only describe infinitesimal deformations in subsection \ref{ins2}. However, in Appendix \ref{ins3}, we study simultaneous deformations over local Artin rings. We identify first-order deformations and obstructions.

\begin{definition}\label{nd5}
Let $W$ be a compact complex manifold of dimension $d+r$. We denote a point in $W$ by $w$ and a local coordinate of $w$ by $\left(w^1,..., w^{r+d}\right)$. By a completely extended foliated analytic family of compact foliated complex manifolds defined by locally free subsheaves of tangent sheaves and their non-degenerate invariant complex submanifolds, we mean an invariant complex submanifold $\mathcal{V}\subset \left( \mathcal{W} , \Theta_\mathcal{F}\right)$ of codimension $r$, where 
\begin{enumerate}
\item $\pi:\left(\mathcal{W}, \Theta_\mathcal{F}\right)\to M$ is a foliated complex analytic family in terms of tangent sheaves in the sense of \textnormal{Part I}, so that $\pi^{-1}(t)= \left(W_t, \Theta_{\mathcal{F}_t}\right)$ is a compact foliated complex manifold for each point $t\in M$ with $\Theta_{\mathcal{F}_t}$ locally free.
\item for each point $t\in M$, $V_t\times t:=\omega^{-1}(t)=\mathcal{V}\cap \pi^{-1}(t)$ is a connected compact non-degenerate invariant complex  submanifold of $\left(W_t, \Theta_{\mathcal{F}_t}\right)$ of dimension $d$, where $\omega:\mathcal{V}\to M$ is the map induced from $\pi$.
\item The exact sequence $0 \to \Theta_\mathcal{F}\to  \Theta_{\mathcal{W}/M} \to \frac{ \Theta_{\mathcal{W}/M}}{\Theta_\mathcal{F}}\to 0 $ induces the exact sequence $0 \to \Theta_{\mathcal{F}}|_{\mathcal{V}} \to \Theta_{\mathcal{W}/M}|_\mathcal{V}\to \frac{\Theta_{\mathcal{W} /M}}{\Theta_\mathcal{F}}|_\mathcal{V}\to 0$.
\item $\frac{\Theta_{\mathcal{W}/M}}{\Theta_\mathcal{F}}|_\mathcal{V}$ is flat over $M$
\item for each point $p\in \mathcal{V}$, there exist $r$ holomorphic functions $f_\alpha(w,t), \alpha=1,...,r$ defined on a neighborhood $\mathcal{U}_p$ in $\mathcal{W}$ such that $\textnormal{rank} \frac{\partial \left(f_1,...,f_r\right)}{\partial \left(w^1,...,w^{r+d}\right)}=r$, and $\mathcal{U}_p\cap \mathcal{V}$ is defined by the simultaneous equations $f_\alpha(w,t)=0,\alpha=1,...,r$, where $(w,t)$ is a local coordinate of $p\in \mathcal{U}_p$ in the complex analytic family $\left(\mathcal{W}, M, \pi \right)$ $($see \cite{Kod05} for a local description$)$
\end{enumerate}
We call $\mathcal{V}\subset \left( \mathcal{W}, \Theta_\mathcal{F}\right)$ a foliated analytic family of compact foliated complex manifolds $\left( W_t, \Theta_{\mathcal{F}_t} \right)$ and their compact non-degenerate invariant complex submanifolds $V_t, t\in M$ of $\left( W_t , \Theta_{\mathcal{F}_t}\right)$. We also call $\mathcal{V}\subset( \mathcal{W}, \Theta_\mathcal{F})$ a foliated analytic family of simultaneous deformations of a non-degenerate invariant complex submanifold $V_{t_0}$ of $\left(W_{t_0} , \Theta_{\mathcal{F}_{t_0}}\right)$ for each fixed point $t_0\in M$.
\end{definition}

\begin{remark}
Since $\mathcal{V}$ is an invariant submanifold of $\left( \mathcal{W} , \Theta_\mathcal{F}\right)$, $(2)$ and $(3)$ imply that $\Theta_\mathcal{F}|_\mathcal{V}\to \Theta_{\mathcal{V}/M}$ is injective, so that we have an exact sequence $0 \to \Theta_\mathcal{F}|_{\mathcal{V}}:=\Theta_{\mathcal{F}_\mathcal{V}} \to \Theta_{\mathcal{V}/M}\to \frac{\Theta_{\mathcal{V}/M}}{\Theta_{\mathcal{F}_\mathcal{V}}}\to 0$. $(3)$ and $(4)$ imply that for each $t\in M$, we have the exact sequence $0 \to \Theta_{\mathcal{F}}|_{V_t} \to \Theta_{\mathcal{W}/M}|_{V_t} \to \frac{\Theta_{\mathcal{W}/M} }{\Theta_{\mathcal{F}_0}}|_{V_t}\to 0$. Then $\Theta_{\mathcal{F}}|_{V_t}\to \Theta_{V_t}$ is injective, so that $ \frac{\Theta_{\mathcal{V}/M}}{\Theta_{\mathcal{F} } |_\mathcal{V}}$ is flat over $M$. This implies that $\left(\mathcal{V}, \Theta_{\mathcal{F}}|_\mathcal{V}, \omega , M \right)$ defines a foliated complex analytic family of $\left\{ \left(V_t, \Theta_{\mathcal{F}}|_{V_t}\right)|t\in M \right\}$ in the sense of \textnormal{Part I} if codimension of $\textnormal{Sing}\left(\mathcal{F}|_{V_t}\right)$ is at least $2$.
\end{remark}

\subsection{Infinitesimal deformations}\label{ins2}\

Let $M_1=\left\{ t=\left(t_1,...,t_l  \right)\in \mathbb{C}^l  ||t| < 1\right\}$. Consider a completely extended foliated analytic family $\mathcal{V}\subset \left(\mathcal{W}, \Theta_\mathcal{F} \right)$ of compact non-degenerate invariant complex submanifolds $V_t$ of $\left(W_t, \Theta_{\mathcal{F}_t} \right), t\in M_1$ of $ \left( W, \Theta_{\mathcal{F}} \right)$ as in Definition \ref{nd5}, and let $V = V_0$. We keep the notations in subsection \ref{iv1}. Let $\epsilon > 0$ be a sufficiently small positive number, and let $M_\epsilon=\left\{t= \left( t_1,..., t_l \right)\in \mathbb{C}^l | |t|<\epsilon \right\}\subset M_1$. Then for $|t| <\epsilon$, $\left(\mathcal{W}, \Theta_\mathcal{F} \right)|_{M_\epsilon}$ is covered by $\left\{W_i\times M_\epsilon \right\}$ with local coordinate $\left(w_i, z_i, t \right)=\left(w_i^1,..., w_i^r, z_i^1,..., z_i^d, t \right)$ on $W_i\times M_\epsilon$, and on $\left(W_i\times M_\epsilon\right)\cap \left( W_k \times M_\epsilon \right)$, the coordinates $\left( w_i,z_i,t \right)=\left(w_i^1,..., w_i^r, z_i^1,..., z_i^d, t  \right)$ are holomorphic functions of $w_k$ and $z_k$ and $t$: $w_i^\alpha= f_{ik}^\alpha(w_k,z_k, t ),\alpha=1,...,r,$, $z_i^\lambda=g_{ik}^\lambda(w_k,z_k,t) , \lambda=1,...,d$ and $t=t_i= t_k$. We set $f_{ik}(w_k,z_k,t):=\left( f_{ik}^1(w_k,z_k,t),..., f_{ik}^r(w_k,z_k,t) \right)$ and $g_{ik}(w_k, z_k,t)=\left( g_{ik}^1(w_k,z_k,t),..., g_{ik}^d( w_k, z_k, t) \right)$, so that we write the formula in the form $w_i= f_{ik}(w_k,z_k,t)$ and $z_i = g_{ik}(w_k, z_k,t)$, and we have $f_{ik}(0,z_k)=0$. On the other hand, $\Gamma\left( W_i\times M_\epsilon , \Theta_\mathcal{F} \right)$ is generated by $T_i^\alpha(w_i, z_i,t)\in \Gamma\left( W_i\times M_\epsilon, \Theta_{\mathcal{W}/M_1} \right)$ where $T_i^\alpha(w_i,z_i,t)$ is of the form $T_i^\alpha(w_i,z_i,t)=\sum_{\beta=1}^{r} T_i^{\alpha\beta}(w_i,z_i,t) \frac{\partial}{\partial w_i^\beta} + \sum_{\gamma=r+1}^{r+d}T_i^{\alpha \gamma}(w_i,z_i,t)\frac{\partial}{\partial z_i^\gamma},\alpha=1,...,p$ for some $T_i^{\alpha\beta}(w_i,z_i,t)$ and $T_i^{\alpha \gamma}(w_i,z_i,t)\in \Gamma\left(W_i\times M_\epsilon, \mathcal{O}_\mathcal{W} \right)$ and satisfy $T_i^\alpha(w_i, z_i,t)= \sum_{\beta=1}^p r_{ij}^{\alpha\beta}(w_i,z_i,t) T_j^\beta\left(w_j, z_j, t \right),\alpha=1,...,p$ for some $r_{ij}^{\alpha\beta}(w_i,z_i,t)\in \Gamma\left( W_i\times M_\epsilon, \mathcal{O}_\mathcal{W} \right)$, and $\left[ T_i^\alpha(w_i,z_i,t), T_i^\beta(w_i, z_i, t) \right]= \sum_{\gamma=1}^p g_{i\alpha\beta}^\gamma(w_i,z_i,t) T_i^\gamma(w_i,z_i,t)$ for some $g_{i\alpha\beta}^\gamma(w_i,z_i,t)\in \Gamma\left(  W_i \times M_\epsilon, \mathcal{O}_\mathcal{W} \right),\alpha, \beta=1,...,p$, and $\left(W, \Theta_{\mathcal{F}_0} \right)$ is described by the data $T_i^\alpha=T_i^\alpha(w_i,z_i,0)$ and $r_{ij}^{\alpha\beta}(w_i,z_i,0)$ and $g_{i\alpha\beta}^\gamma(w_i,z_i,0)$ by setting $t=0$.

On the other hand, the invariant complex submanifold $\mathcal{V}$ of $\left( \mathcal{W}, \Theta_\mathcal{F} \right)$ on $W_i\times M_\epsilon$ is defined by simultaneous equations $w_i^\lambda=\varphi_i^\lambda(z_i,t), \lambda=1,...,r$ where the $\varphi_i^\lambda(z_i,t)$ are holomorphic functions of $z_i$, $|z_i|<1$, depending holomorphically on $t$, $|t|<\epsilon$, and satisfying the boundary conditions $\varphi_i^\lambda(z_i,0)=0,\lambda=1,...,r$. By setting $\varphi_i(z_i,t)= \left(\varphi_i^1(z_i,t), ..., \varphi_i^r(z_i,t) \right)$, we write the simultaneous equation as $w_i= \varphi_i(z_i,t)$. Then we have $\varphi_i\left(g_{ik}\left(\varphi_k(z_k,t),z_k, t \right), t \right)= f_{ik}\left(\varphi_k(z_k,t), z_k, t \right)$. We set $w_{ti}^\lambda= w_i^\lambda- \varphi_i^\lambda(z_i,t),\lambda=1,...,r$, so that $\left( w_{ti}^1,...,w_{ti}^r, z_i^1,..., z_i^d, t \right)$ forms a local coordinate defined on $W_i\times M_\epsilon$. For each $t\in M_\epsilon$, we define $F_{tik}(z_t)=\left( \frac{\partial w_{ti}^\lambda}{\partial w_{tk}^\mu} (z_t)\right)_{\lambda, \mu=1,...,r}$ for $z_t\in V_t \cap \left(W_i\times t \right)\cap \left(W_k\times t \right)$ where we denote by $\left( \frac{\partial w_{ti}^\lambda}{\partial w_{tk}^\mu} \right)(z_t)$ the value of the partial derivative at a point $z_t$ on $V_t$. Then the collection $\left\{ F_{tik}(z_t)\right\}$ of $F_{tik}(z_t)$ forms a system of transition matrices defining the normal bundle $\mathcal{N}_{V_t/W_t}$. Note that $F_{0ik}(z)=F_{ik}(z)$ for $z\in U_i\cap U_k$ from $(\ref{dn1})$.

Take an arbitrary tangent vector $\frac{\partial}{\partial t}=\sum_{\rho=1}^l \gamma_\rho \frac{\partial}{\partial t_\rho}$ of $M_1$ at $t$, $| t |  <  \epsilon$. Then as in Part I, the underlying foliated  Kodaira-Spencer map of the foliated analytic family $\left(\mathcal{W}, \Theta_\mathcal{F},  \pi, M_1 \right)$ is described by 
\begin{align} 
T_t\left(M_1 \right) &\to \mathbb{H}^1\left( W_t, \Theta_{\mathcal{F}_t}^\bullet \right)  \notag \\
    \frac{\partial}{\partial t} &\mapsto \left( - T_i'^\alpha(t):=\left\{ T_i^\alpha(t) \mapsto  -  \overline{ \frac{\partial T_i^\alpha(t)}{\partial t} } \right\}         , \left\{ \theta_{ik}(t) := \sum_{\alpha=1}^r \frac{\partial f_{ik}^\alpha}{\partial t} \frac{\partial}{\partial w_i^\alpha} + \sum_{\gamma=1}^d \frac{\partial g_{ik}^\gamma}{\partial t} \frac{\partial}{\partial z_i^\gamma }\right\} \right) \label{ndd1}
\end{align}
and we let $\psi_i(z_i,t)= \frac{\partial \varphi_i(z_i,t)}{\partial t}$ for $z_t=\left(\varphi_i(z_i,t), z_i \right)$. We recall the equality $\varphi_i\left( g_{ik}(\varphi_k(z_k,t),z_k, t),t \right)=f_{ik}\left( \varphi_k(z_k,t), z_k, t \right)$, equivalently
\begin{align}\label{nd36}
\varphi_i^\lambda\left( g_{ik}^1\left( \varphi_k^1(z_k,t),..., \varphi_k^r(z_k,t), z_k, t \right),..., g_{ik}^d\left( \varphi_k^1(z_k,t),..., \varphi_k^r(z_k,t), z_k, t \right), t \right)=f_{ik}^{\lambda}\left(\varphi_k(z_k,t), z_k,t \right),\,\,\,\,\,\lambda=1,...,r
\end{align}
By taking the derivative of $(\ref{nd36})$ with respect to $t$, we get

\begin{align*}
\frac{\partial \varphi_i^\lambda}{\partial t} + \sum_{\alpha =1}^d  \sum_{\gamma=1}^r \frac{\partial \varphi_i^\lambda}{\partial z_i^\alpha} \frac{\partial g_{ik}^\alpha}{\partial w_k^\gamma} \frac{\partial \varphi_k^\gamma}{\partial t} + \sum_{\alpha=1}^d \frac{\partial \varphi_i^\lambda}{\partial z_i^\alpha} \frac{\partial g_{ik}^\beta}{\partial t} = \sum_{\gamma=1}^r \frac{\partial f_{ik}^\lambda}{\partial w_k^\gamma} \frac{\partial \varphi_k^\gamma}{\partial t} + \frac{\partial f_{ik}^\lambda}{\partial t} 
\end{align*}
which is equivalent to
\begin{align} \label{nd38}
\sum_{\gamma=1}^r \left(\frac{\partial f_{ik}^\lambda}{\partial w_k^\gamma}  - \sum_{\alpha =1}^d \frac{\partial \varphi_i^\lambda}{\partial z_i^\alpha} \frac{\partial g_{ik}^\alpha }{w_k^\gamma} \right)\cdot \frac{\partial \varphi_k^\gamma}{\partial t} - \frac{\partial \varphi_i^\lambda}{\partial t}  + \left[ \theta_{ik}, w_i^\lambda - \varphi_i^\lambda(z_i,t)  \right]|_{V_t} = 0
\end{align}

We note that we have two coordinate systems $\left(w_k^1,..., w_k^r, z_k^1,..., z_k^d, t \right)$ and $\left( w_{tk}^1,..., w_{tk}^r , z_k^1,..., z_k^d, t \right)$ on $W_k\times M_\epsilon$ where $w_{tk}^\gamma= w_k^\gamma- \varphi_k^\gamma(z_k,t)$ for $\gamma=1,...,r$. Then we have $\frac{\partial}{\partial w_{tk}^\alpha}= \frac{\partial}{\partial w_k^\alpha}$ and
\begin{align*}
F_{tik\gamma}^\lambda(z_t) & = \frac{\partial w_{ti}^\lambda}{\partial w_{tk}^\gamma}(z_t)= \frac{\partial }{\partial w_k^\gamma}\left( w_i^\lambda - \varphi_i^\lambda \left( z_i,t \right) \right)|_{V_t} = \frac{\partial}{\partial w_k^\gamma}\left( f_{ik}^\lambda(w_k, z_k,t) - \varphi_i^\lambda\left( g_{ik}\left(w_k,z_k,t\right),t  \right)\right)|_{w_k= \varphi_k(z_k,t)} \\
 &=  \frac{\partial f_{ik}^\lambda}{\partial w_k^\gamma} - \sum_{\alpha, \beta=1}^d \frac{\partial \varphi_i^\lambda}{\partial z_i^\alpha} \frac{\partial g_{ik}^\alpha}{\partial w_k^\gamma},
\end{align*}
so that we have from $(\ref{nd38})$
\begin{align}
\sum_{\gamma=1}^r F_{tik\gamma}^\lambda (z_t) \cdot \psi_k^\gamma(z_k,t) - \psi_i^\lambda(z_i,t)+ \left[ \theta_{ik}, w_{ti}^\lambda\right]_{V_t}=0
\end{align}

On the other hand, $w_i- \varphi_i(z_i,t)=0$ defines an invariant complex submanifold of $\left(W_t, \Theta_{\mathcal{F}_t} \right)$, we have
\begin{align} \label{nd35}
\left[ T_i^\alpha(w_i,z_i,t), w_i^\lambda - \varphi_i^\lambda(z_i,t)   \right]=  \sum_{\mu=1}^r \left(w_i^\mu- \varphi_i^\mu(z_i,t) \right) S_{i\mu}^{\alpha \lambda}(w_i,z_i,t),\,\,\,\,\,\,\,\,\,\alpha=1,...,p
\end{align}
for some holomorphic functions $S_{i|\mu}^{\alpha \lambda}(w_i,z_i,t)$. By taking the derivative of $(\ref{nd35})$ with respect to $t$, we get

{\Small{\begin{align*}
\left[ \frac{\partial T_i^\alpha(w_i,z_i,t)}{\partial t}, w_i^\lambda - \varphi_i^\lambda(z_i,t) \right]+\left[ T_i^\alpha(w_i,z_i, t), - \frac{\partial \varphi_i^\lambda(z_i,t)}{\partial t} \right]=  \sum_{\mu=1}^r -\frac{\partial \varphi_i^\mu(z_i,t)}{\partial t} S_{i\mu}^{\alpha \lambda}(w_i,z_i,t) + \sum_{\mu=1}^r \left( w_i^\mu - \varphi_i^\mu(z_i,t) \right)\frac{\partial S_{i\mu}^{\alpha \lambda}(w_i,z_i,t)}{\partial t}
\end{align*}}}

By restricting to $V_t$, equivalently setting $w_i- \varphi_i(z_i,t)=0$, we get
\begin{align} \label{nd39}
\left[\frac{\partial T_i^\alpha(w_i,z_i,t)}{\partial t}, w_{ti}^\lambda \right]|_{V_t} +\left[ V_{it}^\alpha, - \psi_i^\lambda(z_i,t) \right] = \sum_{\mu=1}^r - \psi_i^\mu(z_i,t) S_{i\mu}^{\alpha \lambda} (\varphi_i(z_i,t),z_i,t)
\end{align}
where $V_{it}^\alpha\in \Gamma\left( V_t \cap \left(W_i\times t\right), \Theta_{\mathcal{F}_t}|_{V_t} \right)=\Gamma\left( V_t\cap \left( W_i \times t \right), \Theta_{\mathcal{F}_{V_t}}\right)$ is the restriction of $T_i^\alpha(w_i,z_i,t)$ to $V_t$. Then from $(\ref{ndd1}), (\ref{nd38})$ and $(\ref{nd39})$, we see that $\left( \left\{  - T_i'(t)\right\} , \left\{\psi_i(z_i,t) \right\}, \left\{ \theta_{ik}(t)\right\}\right)$ defines an element of $\mathbb{H}^1\left( W_t, \left( V_t, W_t, \Theta_{\mathcal{F}_t} \right)^\bullet \right)$, so that we have the linear map
\begin{align*}
\sigma_t: T_t \left( M_1 \right)  & \to \mathbb{H}^1\left( W_t, \left( V_t, W_t, \Theta_{\mathcal{F}_t} \right)^\bullet \right) \\
 \frac{\partial}{\partial t}  & \mapsto \frac{\partial \left( V_t \subset \left( W_t , \Theta_{\mathcal{F}_t} \right) \right)}{\partial t}: = \left( \left\{ - T_i'(t) \right\}, \left\{ \psi_i(z_i,t) \right\} , \left\{ \theta_{ik}(t) \right\} \right)
\end{align*}
We call $\sigma_t$ the characteristic map.

The author has not yet established theorems of existence and completeness for simultaneous deformations of compact foliated complex manifolds defined by locally free subsheaves of tangent sheaves, and their compact non-degenerate invariant complex submanifolds, though he believes that they should be true in the light of infinitesimal simultaneous deformations in the language of functors of Artin rings as in Proposition \ref{ivs9} in Appendix \ref{ins3}.

\begin{conjecture}[Theorem of existence]
Let $V$ be a non-degnerate invariant complex submanifold of a compact foliated complex manifold $(W, \Theta_{\mathcal{F}_0})$ with $\Theta_{\mathcal{F}_0}$ locally free. If $\mathbb{H}^2 \left(W, \left(V, W ,  \Theta_{\mathcal{F}_0} \right)^\bullet\right)=0$, then there exists a completely extended foliated analytic family $\mathcal{V} \subset \left(\mathcal{W}, \Theta_\mathcal{F}\right)$ over $M_1$ such that $V=V_0\subset \left(W, \Theta_{\mathcal{F}_0}\right)$ and the characteristic map
\begin{align*}
\sigma_0: T_0 \left(M_1\right) \to \mathbb{H}^1 \left( W, \left(V, W, \Theta_{\mathcal{F}_0}\right)^\bullet   \right)\\
 \frac{\partial}{\partial t} \mapsto \left(\frac{\partial \left(V_t\subset \left( W_t ,  \Theta_{\mathcal{F}_t} \right)\right)}{\partial t} \right)_{t=0}
\end{align*}
is an isomorphism.
\end{conjecture}

We note that Definition \ref{nd31} can be extended to completely extended foliated analytic families of simultaneous deformations of compact foliated complex manifolds and their non-degenerate invariant complex submanifolds.

\begin{conjecture}[Maximal families: Theorem of completeness]
Let $\mathcal{V}\subset \left( \mathcal{W} , \Theta_{\mathcal{F}}\right)$ with $\Theta_\mathcal{F}$ locally free be a completely extended foliated analytic family of non-degenerate invariant complex submanifolds $V_t$ of compact foliated complex manifolds $\left(W_t, \Theta_{\mathcal{F}_t}\right),t\in M_1$. If the characteristic map
\begin{align*}
\rho_0: T_0(M_1)\to \mathbb{H}^1 \left(W, \left(V,  W, \Theta_{\mathcal{F}_0}\right)^\bullet \right)
\end{align*}
is bijective, then the family $\mathcal{V}\subset \left( \mathcal{W}, \Theta_\mathcal{F}\right)$ over $M_1$ is maximal at $t=0$.
\end{conjecture}

\section{Stability of compact non-degenerate invariant complex submanifolds}

We extend the definition of a fibre manifold \cite{Kod63} in the context of foliated complex analytic structures.

\begin{definition}
By a foliated complex fibre manifold, we shall mean a complex manifold $\mathcal{W}$ with a locally free sheaf $\Theta_\mathcal{F}$ on $\mathcal{W}$ together with a holomorphic map $p$ of $\mathcal{W}$ onto a complex manifold $B$ such that the rank of the Jacobian of $p$ at each point of $\mathcal{W}$ is equal to the dimension of $B$, and there is an exact sequence $0\to \Theta_\mathcal{F} \to \Theta_{\mathcal{W}/B}\to \frac{\Theta_{\mathcal{W}/B}}{\Theta_\mathcal{F}}\to 0$ with $\left[ \Theta_\mathcal{F}, \Theta_\mathcal{F} \right]\subset \Theta_\mathcal{F}$ under the Lie bracket and $\frac{\Theta_{\mathcal{W}/B}}{\Theta_\mathcal{F}}$ is flat over $B$. For any point $u\in B$, the inverse image $p^{-1}(u)=\left( W_u , \Theta_{\mathcal{F}_u} \right)$ is an invariant complex submanifold of $\left(\mathcal{W}, \Theta_\mathcal{F} \right)$ and call it the fibre of $\left(\mathcal{W}, \Theta_\mathcal{F} \right)$ over $u$. We will denote the foliated complex fibre manifold $\left( \mathcal{W}, \Theta_\mathcal{F} \right)$ by the quadruple $\left(\mathcal{W} , \Theta_\mathcal{F}, p, B \right)$ or simply by $\left(\mathcal{W}, \Theta_\mathcal{F} \right)$. We note that a foliated complex fibre manifold is a foliated complex analytic family in the sense of \textnormal{Part I} when fibres are compact. For any subdomain $N$ of $B$, we call the foliated complex fibre manifold $\left( p^{-1}(N), \Theta_\mathcal{F}|_{p^{-1}(N)}, N, p \right)$ the restriction of $\left( \mathcal{W}, \Theta_\mathcal{F} \right)$ to $N$ and denote it by $\left( \mathcal{W}, \Theta_\mathcal{F}\right)|_N$. Let $\mathcal{V}$ be an invariant complex submanifold of $\left(\mathcal{W}, \Theta_\mathcal{F} \right)|_N$ such that  $p\left( \mathcal{V} \right)= N$ and the restriction $0\to \Theta_\mathcal{F}|_{\mathcal{V}} \to \Theta_{\mathcal{W}/B}|_\mathcal{V} \to \frac{\Theta_{\mathcal{W}/B}}{\Theta_\mathcal{F}}|_{\mathcal{V}} \to 0$ is exact and $\frac{\Theta_{\mathcal{W}/B}}{\Theta_{\mathcal{F}}}|_\mathcal{V}$ is flat over $N$. We call $\mathcal{V}$ a non-degenerate invariant complex  submanifold of the foliated complex fibre manifold $\left( \mathcal{W}, \Theta_\mathcal{F} \right)|_N$ if and only if $\left( \mathcal{V}, \Theta_\mathcal{F}|_\mathcal{V}, N , p  \right)$ forms a foliated complex fibre manifold. If, moreover, each fibre $V_u=\mathcal{V}\cap W_u, u\in N$, of $\mathcal{V}$ is compact, we call $\mathcal{V}$ a non-degenerate invariant complex fibre submanifold with compact fibres of the foliated complex fibre manifolds $\left( \mathcal{W}, \Theta_\mathcal{F} \right)|_N$.
\end{definition}

We extend the definition of stability in \cite{Kod63} in the context of deformations of foliated complex analytic structures.

\begin{definition}
Let $V$ be a compact non-degenerate invariant complex submanifold of a foliated complex manifold $\left(W, \Theta_{\mathcal{F}_0} \right)$ with $\Theta_{\mathcal{F}_0}$ locally free. We call $V$ a stable non-degenerate invariant complex submanifold of $\left(W, \Theta_{\mathcal{F}_0}\right)$ if and only if, for any foliated complex fibre manifold $\left(\mathcal{W},\Theta_\mathcal{F},  B, p\right) $ such that $p^{-1}(0)=\left(W,  \Theta_{\mathcal{F}_0}\right)$ for a point $0\in B$, there exist a neighborhood $N$ of $0$ in $B$ and a non-degenerate invariant complex fibre submanifold $\mathcal{V}$ of $\left(\mathcal{W}, \Theta_\mathcal{F}\right)|_N$ with compact fibres such that $\mathcal{V}\cap \left(W, \Theta_{\mathcal{F}_0}\right)=V$.
\end{definition}

\begin{theorem}\label{nd32}
Let $V$ be a compact non-degenerate invariant complex submanifold of a foliated complex manifold $\left(W, \Theta_{\mathcal{F}_0}\right)$ with $\Theta_{\mathcal{F}_0}$ locally free. Let $\mathcal{N}_{V/W}^\bullet$ be the complex associated with the foliated module on the normal bundle $\mathcal{N}_{V/W}$ from $(\ref{ins13})$. If the first cohomology group $\mathbb{H}^1\left(V, \mathcal{N}_{V/W}^\bullet\right)$ vanishes, then $V$ is a stable invariant complex submanifold of $\left(W, \Theta_{\mathcal{F}_0}\right)$.
\end{theorem}

In order to prove Theorem \ref{nd32}, we extend the argument in \cite{Kod63} p.80-85 in the context of foliated deformations. We tried to maintain notational consistency with \cite{Kod63}. 

Let $\left(\mathcal{W}, \Theta_\mathcal{F}, B, p \right)$ be a foliated complex fibre manifold such that $p^{-1}(0)= \left(W, \Theta_{\mathcal{F}_0} \right)$ for a point $0\in B$ and let $\left(u^1,..., u^q \right)$ denote a local coordinate on $B$ with the center $0$. Considering $V\subset W \subset \mathcal{W}$ as an invariant complex submanifold of $\left(\mathcal{W}, \Theta_{\mathcal{F}}\right)$, we cover  $V$ by a finite number of coordinate neighborhood $\mathcal{U}_i$ in $\mathcal{W}$ and choose a local coordinate $(z_i, w_i, u)= \left(z_i^1,..., z_i^d, w_i^1,..., w_i^r, u^1,..., u^q \right)$ such that the simultaneous equations $w_i^1= \cdots = w_i^r =u^1 =\cdots = u^q$ define $V$. We assume that each neighborhood $\mathcal{U}_i$ is a polycylinder consisting of all points $(z_i,w_i, u), |z_i|<1, |w_i|<1, |u|<1$. On the intersection $\mathcal{U}_i\cap \mathcal{U}_k$ the local coordinates $z_i^\alpha, w_i^\lambda$ are holomorphic functions $z_k,w_k,u: z_i^\alpha= g_{ik}^\alpha(z_k, w_k, u), \alpha=1,..., d, w_i^\lambda= f_{ik}^\lambda(z_k,w_k, u), \lambda=1,...,r$. We note that $f_{ik}^\lambda(z_k, 0, 0)=0$. We set $U_k = V\cap \mathcal{U}_k$. We denote a point on $V$ by $z$ and, if $z=(z_k,0,0)\in U_k$, we call $z_k = \left(z_k^1,..., z_k^d \right)$ the local coordinate of $z$ on $U_k$. We define $a_{ik\mu}^\lambda(z)=\left( \frac{\partial f_{ik}^\lambda(z_k,w_k, u)}{\partial w_k^\mu} \right)_{w_k=u=0}$, $b_{ik\rho}^\lambda(z)=\left(\frac{\partial f_{ik}^\lambda(z_k, w_k, u)}{\partial u^\rho} \right)_{w_k=u=0}$. Then the normal bundle of $V$ in $\mathcal{W}$ is defined by the system of transition matrices $\left( \begin{matrix} a_{ik}(z) & b_{ik}(z) \\ 0 & 1_q \end{matrix} \right)$, so that we have the exact sequence $0\to \mathcal{N}_{V/W} \to \mathcal{N}_{V/\mathcal{W}} \to \bigoplus^q \mathcal{O}_V \to 0$. On the other hand, $\Theta_\mathcal{F}$ on $\mathcal{U}_i$ is generated by $T_i^1(z_i, w_i,u),..., T_i^p(z_i,w_i, u)\in \Gamma\left( \mathcal{U}_i, \Theta_{\mathcal{W}/B} \right)$ with $T_i^\alpha= \sum_{\beta=1}^p r_{ij}^{\alpha\beta} T_j^\beta$ for some $r_{ij}^{\alpha\beta}(w_i,z_i, u)\in \Gamma\left( \mathcal{U}, \mathcal{O}_{\mathcal{W}} \right)$ and $\left[ T_i^\alpha, T_i^\beta \right]= \sum_{\gamma=1}^p g_{i\alpha\beta}^\gamma T_i^\gamma$ for some $g_{i\alpha\beta}^\gamma(w_i,z_i, u) \in \Gamma\left( \mathcal{U}_i, \mathcal{O}_{\mathcal{W}} \right)$. Since $w_i^1=\cdots = w_i^r=u^1=\cdots = u^q$ defines an invariant complex submanifold of $\left(\mathcal{W}, \Theta_\mathcal{F} \right)$, $\left[T_i^\alpha, w_i^\beta     \right]= \sum_{\eta=1}^r w_i^\eta S_{i\eta} ^{\alpha\beta}(z_i, w_i, u) + \sum_{\rho=1}^q u^\rho  U_{i\rho}^{\alpha\beta}(z_i,w_i, u) $ for some $S_{i\eta}^{\alpha\beta}(z_i,w_i, u)\in \Gamma(\mathcal{U}_i, \mathcal{O}_\mathcal{W})$ and $U_{i\rho}^{\alpha\beta}(z_i, w_i, u) \in \Gamma(\mathcal{U}_i, \mathcal{O}_\mathcal{W})$, and $\left[ T_i^\alpha, u^\rho \right]=0$ for $\rho=1,...,q$. We note that when $u=0$, we have 
\begin{align*}
\left[ T_{0i}^\alpha, w_i^\beta \right]=\left[ T_i^\alpha(z_i, w_i, 0), w_i^\beta\right]= \sum_{\eta=1}^r w_i^\eta S_{i\eta}^{\alpha\beta}(z_i, w_i, 0)
\end{align*}
where $T_{0i}^\alpha:= T_i^\alpha(z_i,w_i,0)$. Then the foliated module on $\mathcal{N}_{V/W}$ 
\begin{align*}
\left\{  - , - \right\}_{\mathcal{N}_{V/W}}:\Theta_{\mathcal{F}_{V_0}}\times \mathcal{N}_{V/W} \to \mathcal{N}_{V/W}
\end{align*}
is defined by locally
\begin{align*}
\{-,-\}_{\mathcal{N}_{V/W}}:\Gamma\left(U_i, \Theta_{\mathcal{F}_{V_0}}\right) \times \bigoplus^r \Gamma \left(U_i, \mathcal{O}_V \right)&\to \bigoplus^r \Gamma\left(U_i, \mathcal{O}_V \right) \\
                                                                       \left( V_i^\alpha, \sum_{\beta=1}^r g_i^\beta e_i^\beta\right) &\mapsto \sum_{\beta=1}^r\left(\left[V_i^\alpha, g_i^\beta \right] - \sum_{\gamma=1}^r g_i^\gamma S_{i\gamma}^{\alpha\beta}(z_i, 0, 0) \right) e_i^\beta
\end{align*}
where $V_i^\alpha= T_i^\alpha(z_i,0,0)$, and the foliated module on $\mathcal{N}_{V/\mathcal{W}}$
\begin{align*}
\left\{  - , - \right\}_{\mathcal{N}_{V/\mathcal{W}}}:\Theta_{\mathcal{F}_{V_0}}\times \mathcal{N}_{V/\mathcal{W}} \to \mathcal{N}_{V/\mathcal{W}}
\end{align*}
is defined by locally
\begin{align*}
\{-,-\}_{\mathcal{N}_{V/\mathcal{W}}}:\Gamma\left(U_i, \Theta_{\mathcal{F}_{V_0}}\right) \times \bigoplus^{r+q} & \Gamma \left(U_i, \mathcal{O}_V \right)\to \bigoplus^{r+q} \Gamma \left(U_i, \mathcal{O}_V \right) \\
                                                                       \left( V_i^\alpha, \sum_{\beta=1}^{r+q} g_i^\beta e_i^\beta\right) &\mapsto \sum_{\beta=1}^{r}\left(\left[V_i^\alpha, g_i^\beta \right] - \sum_{\gamma=1}^r g_i^\gamma S_{i\gamma}^{\alpha\beta}(z_i, 0, 0) - \sum_{\eta=1}^q g_{i}^{r+\eta} U_{i\eta}^{\alpha\beta}(z_i, 0, 0) \right) e_i^\beta + \sum_{\delta=1}^q\left[V_i^\alpha, g_i^{\delta+q} \right] e_i^{\delta+ q}
\end{align*}

We note that we can extend $0\to \mathcal{N}_{V/W} \to \mathcal{N}_{V/\mathcal{W}} \to \bigoplus^r \mathcal{O}_V \to 0$ to obtain an exact sequence of complexes of sheaves\\
\begin{align} \label{ndd20}
0\to \mathcal{N}_{V/W}^\bullet \to \mathcal{N}_{V/\mathcal{W}}^\bullet \to \mathcal{Q}^\bullet \to 0 :
\end{align}
{\Small{\begin{center}
$\begin{CD}
@. \cdots @. \cdots @. \cdots\\
@. @AAA @AAA @AAA \\
0 @>>> \mathscr{H}om_{\mathcal{O}_V}\left( \bigwedge^2 \Theta_{\mathcal{F}_{V_0}}, \mathcal{N}_{V/W} \right) @>>> \mathscr{H}om_{\mathcal{O}_V}\left( \bigwedge^2 \Theta_{\mathcal{F}_{V_0}} , \mathcal{N}_{V/\mathcal{W}} \right) @>>> \bigoplus^q  \mathscr{H}om_{\mathcal{O}_V}\left( \bigwedge^2 \Theta_{\mathcal{F}_{V_0}}, \mathcal{O}_V  \right) @>>> 0 \\
@. @AAA @AAA @AAA \\
0@>>> \mathscr{H}om_{\mathcal{O}_V}\left( \Theta_{\mathcal{F}_{V_0}},  \mathcal{N}_{V/W} \right) @>>> \mathscr{H}om_{\mathcal{O}_V}\left( \Theta_{\mathcal{F}_{V_0}}, \mathcal{N}_{V/\mathcal{W}}\right)  @>>> \bigoplus^q \mathscr{H}om_{\mathcal{O}_V}\left(\Theta_{\mathcal{F}_{V_0}}, \mathcal{O}_V \right) @>>> 0 \\
@. @AAA @AAA @AAA \\
0 @>>> \mathcal{N}_{V/W} @>>> \mathcal{N}_{V/\mathcal{W}} @>>> \mathcal{Q}^0:=\bigoplus^q \mathcal{O}_V @>>> 0
\end{CD}$
\end{center}}}
where the first vertical complex $\mathcal{N}_{V/W}^\bullet$ is the complex associated with the foliated module defined by $\left\{ -,-\right\}_{\mathcal{N}_{V/W}}$, and the second vertical complex $\mathcal{N}_{V/\mathcal{W}}^\bullet$ is the complex associated with the foliated module defined by $\left\{ -, - \right\}_{\mathcal{N}_{V/\mathcal{W}}}$, and the third complex $Q^\bullet$ is the complex associated with the direct sum of the foliated module $\mathcal{O}_V$ defined by $\left\{ V, g \right\}_0=\left[ V, g \right]$ for $V\in \Theta_V ,g\in \mathcal{O}_V$ (see Part V).

Since $V$ is compact, $\mathbb{H}^0\left( V,  \mathcal{Q}^\bullet \right)= H^0\left( V, \bigoplus^q \mathcal{O}_V \right)\cong \mathbb{C}^q$, so that from the hypothesis $\mathbb{H}^1\left( V, \mathcal{N}_{V/W}^\bullet \right)=0$, and the exact sequence $(\ref{ndd20})$, we obtain an exact sequence
\begin{align} \label{ndd21}
0 \to \mathbb{H}^0\left( V, \mathcal{N}_{V/W}^\bullet \right) \to \mathbb{H}^0\left(V, \mathcal{N}_{V/\mathcal{W}}^\bullet \right) \xrightarrow{\kappa} \mathbb{C}^q \to 0
\end{align}

Note that any element of $\mathbb{H}^0\left( V, \mathcal{N}_{V/\mathcal{W}}^\bullet \right)$ is a collection $\left\{\psi_i(z) \right\}$ of vector-valued holomorphic functions 
\begin{align*}
\psi_i(z)=\left( \psi_i^1(z), ..., \psi_i^r(z), \psi^{r+1}, ..., \psi^{r+q} \right)
\end{align*}
defined respectively on $U_i$ satisfying $\psi_i^\lambda(z)=\sum_{\mu=1}^r a_{ik\mu}^\lambda \psi_k^\mu(z) + \sum_{\rho=1}^q b_{ik\rho}^\lambda(z) \psi^{r+\rho}$ and $\left[ V_i^\alpha, \psi_i^\beta(z)\right]=\sum_{\gamma=1}^r \psi_i^\gamma(z)S_{i\gamma}^{\alpha\beta}(z,0,0)+ \sum_{\eta=1}^q \psi_i^{r+\eta} U_{i\eta}^{\alpha\beta} (z,0,0), \lambda=1,...,r$ and $\kappa \psi= \left(\psi^{r+1},..., \psi^{r+q} \right)$.

Let $M_\epsilon= \left\{ t= \left(t_1,..., t_n\right) \in \mathbb{C}^n | |t| < \epsilon  \right\}$, where $\epsilon$ is a small positive number. Consider a foliated analytic family $\mathcal{V}$ of compact invariant complex submanifolds $V_t, t\in M_\epsilon$, of $(\mathcal{W}, \Theta_\mathcal{F})$ such that $\mathcal{V} \cap \left(\mathcal{W}\times t \right)=V_t\times t$. We assume that $\mathcal{V}$ is covered by the neighborhoods $\mathcal{U}_i\times M_\epsilon$. On each neighborhood $\mathcal{U}_i\times M_\epsilon$, the  invariant complex submanifold $\mathcal{V}$ is defined by simultaneous holomorphic equations of the form $w_i^\lambda=\theta_i^\lambda(z_i,t), \lambda=1,..., r, u^\rho=\theta^{r+\rho}(t), \rho=1,..., q$. For any tangent vector $\frac{\partial}{\partial t}=\sum_{v=1}^n c_v \frac{\partial}{\partial t_v}$ of $M_\epsilon$ at $t=0$, we set $\psi_i^\lambda(z)=\left( \frac{ \partial \theta_i^\lambda(z_i,t)}{\partial t} \right)_{t=0},\lambda=1,..., r, \psi^{r+\rho} =\left(  \frac{\partial \theta_i^{r+\rho}(t)}{\partial t}\right)_{t=0}, \rho=1,...,q$ and let $\psi_i(z)=\left( \psi_i^1(z),..., \psi_i^r(z), \psi_i^{r+1},..., \psi_i^{r+q} \right)$. Then the collection $\left\{ \psi_i (z)\right\}$ of $\psi_i(z)$ represents an element of $\mathbb{H}^0\left( V , \mathcal{N}_{V/ \mathcal{W}}^\bullet \right)$. With this preparation, we prove

\begin{theorem}[compare \cite{Kod63} Theorem 2] \label{ndd35}
There exists a foliated analytic family of compact invariant complex submanifolds $V_t$, where $t\in M_\epsilon$, $\epsilon > 0$, of $(\mathcal{W}, \Theta_\mathcal{F})$ such that $V_0=V$ and the characteristic map
\begin{align*}
T_0(M_t) &\to \mathbb{H}^0\left( V, \mathcal{N}_{V/\mathcal{W}}^\bullet \right) \\
 \frac{\partial}{\partial t} &\mapsto \frac{\partial V_t}{\partial t} |_{t=0}
\end{align*}
is an isomorphism provided $\mathbb{H}^1\left( V, \mathcal{N}_{V/W}^\bullet \right)$ vanishes.
\end{theorem}

\begin{proof}
Let $n=\mathbb{H}^0\left( V, \mathcal{N}_{V/\mathcal{W}}^\bullet \right)$. We can choose a base $\left\{\beta_1,..., \beta_n \right\}$ of $\mathbb{H}^0\left(V, \mathcal{N}_{V/\mathcal{W}}^\bullet \right)$ such that $\beta_v^{r+\rho}=1$ if $v=n-q+\rho$ or $\beta_v^{r+\rho}=0$ otherwise for $\rho=1,...,q$.

We shall construct on each neighborhood $\mathcal{U}_i\times M_\epsilon$ a vector-valued holomorphic function of the form
\begin{align*}
\phi_i(z_i,t)=\left( \theta_i^1(z_i,t),..., \theta_i^r(z_i,t), t_{n-q+1},..., t_n \right),\,\,\,\,\,\,\,\text{where}\,\,\,t=(t_1,..., t_n)
\end{align*}
satisfying the boundary condition
\begin{align*}
\phi_i(z_i, 0) &=0,\\
\left( \frac{\partial \phi_i(z_i,t)}{\partial t_v} \right)_{t=0} &=\beta_{vi}(z),\,\,\,v=1,..., n
\end{align*}
such that
\begin{align}
\phi_i \left(g_{ik}(z_k, \phi_k(z_k,t)),t \right)&= f_{ik}\left(z_k, \phi_k(z_k,t)\right) \label{ndd23} \\
\left[ T_i^\alpha(z_i, w_i ,u), w_i^\beta - \theta_i^\beta(z_i,t) \right]&|_{w_i^\xi=\theta_i^\xi (z,t), u^\rho=t_{n-q+\rho}}=0\,\,\,\,\,\xi=1,...,r, \rho=1,..., q.  \label{ndd24}
\end{align}

Recall Notation \ref{a12}. Then $(\ref{ndd23})$ and $(\ref{ndd24})$ are equivalent to the system of congruences
\begin{align}
\phi_i^m \left(g_{ik}(z_k, \phi_k^m(z_k,t)),t \right)&\equiv_m f_{ik}\left(z_k, \phi_k^m(z_k,t) \right),\,\,\,\,\,\,\,m=1,2,3, \cdots \label{ndd25} \\
\left[ T_i^\alpha(z_i, w_i ,u), w_i^\beta - \theta_i^{\beta m}(z_i,t) \right]&|_{w_i^{\xi } =\theta_i^{\xi m} (z,t), u^\rho=t_{n-q+\rho}}\equiv_m 0,\,\,\,\,\,\xi=1,...,r, \rho=1,..., q.  \label{ndd26}
\end{align}

As in the proof of Theorem \ref{nd6}, we will construct the formal power series
\begin{align*}
\phi_i^m(z_i,t)= \left( \theta_i^{1m}(z_i,t),..., \theta_i^{rm}(z_i,t), t_{n-q+1},..., t_n \right)
\end{align*}
satisfying $(\ref{ndd25})_m$ and $(\ref{ndd26})_m$ by induction on $m$.

We define $\phi_i^1(z_i,t)=\sum_{v=1}^n \beta_{v i}(z) t_v$. Then $(\ref{ndd25})_1$ holds. On the other hand, since we have
\begin{align}\label{ndd28}
\left[ V_i^\alpha, \beta_{vi}^\gamma (z) \right] =\sum_{\eta=1}^r \beta_{ vi}^\eta (z)S_{i\eta}^{\alpha\gamma}(z,0,0) + \sum_{\rho=1}^q \beta_{vi}^{r+\rho} U_{i\rho}^{\alpha\gamma}(z,0,0),
\end{align}
and we have
\begin{align}
\left[ T_i^\alpha(z_i,w_i, u), w_i^\gamma- \phi_i^{\gamma 1}(z_i,t)\right]= \sum_{\eta=1}^r w_i^\eta S_{i\eta}^{\alpha\gamma} (z_i, w_i, u) + \sum_{\rho=1}^q u^\rho U_{i\rho}^{\alpha \gamma} (z_i, w_i, u ) - \left[T_i^\alpha(z_i,w_i, u), \sum_{v=1}^n \beta_{v_i}^{\gamma}(z)t_v \right],
\end{align}
we see that
\begin{align*}
&\left[ T_i^\alpha(z_i,w_i, u), w_i^\gamma- \phi_i^{\gamma 1}(z_i,t)\right]|_{(w_i, u)=\phi_i^1(z_i,t)} \\
&= \sum_{\eta=1}^r \left(\sum_{v=1}^n\beta_{vi}^\eta(z)t_v\right) S_{i\eta}^{\alpha\gamma} \left( z_i, \phi_i^1(z,t) \right) + \sum_{\rho=1}^q \left( \sum_{v=1}^n \beta_{vi}^{r+ \rho} t_v \right)  U_{i\rho}^{\alpha \gamma} \left(z_i,\phi^1(z,t)\right) - \sum_{v=1}^n \left[T_i^\alpha\left( z_i , \phi_i^1(z_i,t) \right), \beta_{vi}^\gamma(z) \right] t_v\\
&\equiv_1 \sum_{v=1}^n\left(  \sum_{\eta=1}^r \beta_{vi}^\eta(z) S_{i\eta}^{\alpha\beta}(z_i, 0,0) + \sum_{\rho=1}^q \beta_{v i}^{r+\rho} U_{i\rho}^{\alpha \gamma} (z_i, 0,0)        \right) t_v  - \sum_{v=1}^n \left[V_i^\alpha, \beta_{vi}^\gamma(z) \right] t_v\\
&=0 
\end{align*}
Hence $(\ref{ndd26})_1$ holds. We note that from $(\ref{ndd28})$, $\left[ T_i^\alpha(z_i, w_i,u), w_i^\gamma - \phi_i^{\gamma 1}(z_i,t) \right]$ is of the form
\begin{align*}
\left[ T_i^\alpha(z_i, w_i,u), w_i^\gamma - \theta_i^{\gamma 1}(z_i,t) \right]&= \sum_{\eta=1}^r \left(w_i^\eta - \theta_i^{\eta 1}(z_i,t) \right) S_{i\eta}^{\alpha \gamma}(z_i,w_i, u) + \sum_{\rho=1}^q \left( u^\rho -  t_{n-q+\rho} \right) U_{i\rho}^{\alpha \gamma}(z_i, w_i, u)\\
&+ \sum_{\beta=1}^r w_i^\beta P_{i\alpha \gamma}^\beta(z_i,w_i, u, t) + \sum_{\rho=1}^q u^\rho P_{i\alpha \gamma}^{r+\rho}(z_i, w_i, u, t)
\end{align*}
where the degree of $P_{i\alpha \gamma}^\eta(z_i, w_i, u,t), \eta=1,...,r+q$ in $t$ is $1$.

Now we assume that we have already constructed $\phi_i^m(z_i,t)$ satisfying $(\ref{ndd25})_m$ and $(\ref{ndd26})_m$ such that $\left[ T_i^\alpha(z_i, w_i, u), w_i^\gamma - \theta_i^{\gamma m}(z_i, t) \right]$ is of the form
\begin{align}\label{ndd30}
\left[ T_i^\alpha(z_i, w_i,u), w_i^\gamma - \theta_i^{\gamma m}(z_i,t) \right]&= \sum_{\eta=1}^r \left(w_i^\eta - \theta_i^{\eta m}(z_i,t) \right) S_{i\eta}^{\alpha \gamma}(z_i,w_i, u) + \sum_{\rho=1}^q \left( u^\rho -  t_{n-q+\rho} \right) U_{i\rho}^{\alpha \gamma}(z_i, w_i, u) \\
&+ Q_{i\alpha \gamma}^m(z_i,t) + \sum_{\beta=1}^r w_i^\beta P_{i\alpha \gamma}^{\beta m}(z_i,w_i, u, t) + \sum_{\rho=1}^q u^\rho P_{i\alpha \gamma}^{(r+\rho)m}(z_i, w_i, u, t) \notag
\end{align}
where the degree of $P_{i\alpha\gamma}^{\eta m}(z_i, w_i, u,t), \eta=1,...,r+q$ is at least $1$ in $t$. We let
\begin{align*}
\psi_{ik}(z,t)&\equiv_{m+1} \phi_i^m(g_{ik}(z_k, \phi_k^m(z_k,t),t)- f_{ik}(z_k, \phi_k^m(z_k,t))\\ 
G_i^{\alpha \beta} (z_i, t) &\equiv_{m+1} \left[ T_i^\alpha(z_i,w_i, u), w_i^\beta - \theta_i^{\beta m} (z_i,t)     \right] |_{w_i=\theta_i^m (z_i,t), u^\rho= t_{n-q+\rho}} \,\,\,\,\,\rho=1,..., q. 
\end{align*}
We define $G_i(z_i, t)\in \Gamma\left( U_i, \mathscr{H}om_{\mathcal{O}_V}\left( \Theta_{\mathcal{F}_{V_0}}, \mathcal{N}_{V/\mathcal{W}} \right) \right)$ in the following way:
\begin{align*}
G_i (z_i,t):\Gamma\left(U_i, \Theta_{\mathcal{F}_{V_0}}\right)&\to \Gamma\left( U_i, \mathcal{N}_{V/\mathcal{W}} \right)\cong \bigoplus^{r+q} \Gamma\left( U_i, \mathcal{O}_V \right) \\
  V_{0i}^\alpha &\mapsto  \sum_{\beta=1}^r G_i^{\alpha\beta}(z_i,t) e_i^\beta=\left(G_i^{\alpha 1} (z_i,t),..., G_i^{\alpha r}(z_i,t), 0,..., 0 \right)
\end{align*}

As in the proof of Theorem \ref{nd6}, we can show that the collection $\{\psi_{ik}\}\in C^1\left(\mathcal{U}\cap V, \mathcal{N}_{V/\mathcal{W}} \right)$ and $\{ G_i(z_i,t)\} \in C^0\left( \mathcal{U}\cap V, \mathscr{H}om_{\mathcal{O}_V}\left( \Theta_{\mathcal{F}_{V_0}},  \mathcal{N}_{V/\mathcal{W}} \right) \right)$ defines a $1$-cocycle in the \v Cech resolution of $\mathcal{N}_{V/\mathcal{W}}^\bullet$. We note that $\left\{\psi_{ik} \right\}$ is also in  $C^1\left(\mathcal{U}\cap V, \mathcal{N}_{V/W} \right)$ and $ \left\{ G_i(z_i,t)\right\}$ is also in $C^0\left( \mathcal{U}\cap V, \mathscr{H}om_{\mathcal{O}_V}\left( \Theta_{\mathcal{F}_{V_0}},  \mathcal{N}_{V/W} \right) \right)$, so that they actually define an element in $\mathbb{H}^1 \left( V, \mathcal{N}_{V/W}^\bullet \right)$. Since $\mathbb{H}^1\left( V, \mathcal{N}_{V/W}^\bullet \right)=0$ by hypothesis, there exists $\left\{\chi_i(z,t)=\left( \chi_i^1(z,t), ..., \chi_i^q(z,t) \right)\right\}$ which are homogeneous polynomials of degree $m+1$ in $t_1,..., t_n$ whose coefficients are in $C^0\left( \mathcal{U}\cap V, \mathcal{N}_{V/W} \right)$ such that
\begin{align}
\psi_{ik}^\lambda(z,t)&= \sum_{\mu=1}^r a_{ik\mu}^\lambda(z)\chi_k^\mu(z,t) - \chi_i^\lambda(z,t),\,\,\,\lambda=1,...,r \\
G_i^{\alpha\gamma}(z_i,t)&= \left[ V_i^\alpha,  \chi_i^\gamma(z,t)\right] - \sum_{\eta=1}^r \chi_i^\eta(z,t) S_{i\eta}^{\alpha \gamma}(z,0,0),\,\,\,\,\,\alpha=1,...,p,\,\,\,\gamma=1,...,r \label{ndd29}
\end{align}
We define $\phi_{i|m+1}(z_i,t)=\left( \chi_i^1(z_i,t),..., \chi_i^r(z_i,t),0,...,0\right)$. Then $\phi_i^{m+1}(z_i,t)= \phi_i^m(z_i,t) + \phi_{i|m+1}(z_i,t)$ satisfy $(\ref{ndd25})_{m+1}$. On the other hand, we note that from $(\ref{ndd29})$ we can write
\begin{align*}
\left[ T_i^\alpha(z_i, w_i, u), \chi_i^\gamma(z_i,t)\right]= G_i^{\alpha \gamma}(z_i,t) + \sum_{\eta=1}^r \chi_i^\eta(z_i,t) S_{i\eta}^{\alpha \gamma}(z_i,w_i,u) + \sum_{\beta=1}^r w_i^\beta R_{i\alpha \gamma}^\beta(z_i,w_i, u,t) + \sum_{\rho=1}^q u^\rho R_{i\alpha \gamma}^{q+\rho}(z_i,w_i, u,t)
\end{align*}
where the degree of $R_{i\alpha\gamma}^\eta,\eta=1,...,r+q$ is $m+1$ in $t$. Therefore, from $(\ref{ndd30})$ we have
\begin{align}
&\left[ T_i^\alpha( z_i, w_i ,u), w_i^\gamma - \theta_i^{\gamma m}(z_i,t) - \chi_i^\gamma(z_i,t) \right] \label{ndd31} \\
&= \sum_{\eta=1}^r \left(w_i^\eta - \theta_i^{\eta m}(z_i,t) - \chi_i^\eta(z_i,t) \right) S_{i\eta}^{\alpha \gamma}(z_i,w_i, u) + \sum_{\rho=1}^q \left( u^\rho -  t_{n-q+\rho} \right) U_{i\rho}^{\alpha \gamma}(z_i, w_i, u) \notag\\
&- G_i^{\alpha \gamma}(z_i,t)+ Q_{i\alpha \gamma}^m(z_i,t) + \sum_{\beta=1}^r w_i^\beta \left( P_{i\alpha \gamma}^{\beta m}(z_i,w_i, u, t) - R_{i\alpha \gamma}^\beta(z_i,w_i,u,t)\right) + \sum_{\rho=1}^q u^\rho \left(P_{i\alpha \gamma}^{(r+\rho)m}(z_i, w_i, u, t) - R_{i\alpha \gamma}^{r+\rho}(z_i,w_i,u,t)\right) \notag
\end{align}

We note that from $(\ref{ndd30})$
\begin{align}\label{ndd32}
G_i^{\alpha \gamma}(z_i,t) \equiv_{m+1} Q_{i\alpha \gamma}^m(z_i,t) + \sum_{\beta=1}^r \theta_i^{\beta m} (z_i,t) P_{i\alpha \gamma}^\beta\left( z_i, \phi_i^m(z_i,t), t \right) + \sum_{\rho=1}^q t_{n- q + \rho} P_{i\alpha \gamma}^{(r+\rho) m}\left( z_i, \phi_i^m(z_i,t) , t \right),
\end{align}
so that we obtain, from $(\ref{ndd31})$ and $(\ref{ndd32})$
\begin{align*}
&\left[ T_i^\alpha(z_i, w_i,u), w_i^\gamma - \theta_i^{\gamma m}(z_i,t) - \chi_i^\gamma(z_i,t) \right]|_{w_i=\theta_i^m(z_i,t) + \chi_i(z_i,t), u^\rho=t_{n-1+\rho}} =0 
\end{align*}
Hence $(\ref{ndd26})_{m+1}$ holds. By subsection \ref{nss1}, the formal power series $\phi_i(z_i,t)$ converges for $|t| < \epsilon$ for sufficiently small positive number $\epsilon$. Let $M=\left\{ t= \left( t_1,..., t_n \right) \in \mathbb{C}^n | |t| < \epsilon \right\}$. Then on each neighborhood $\mathcal{U}_i\times M_\epsilon$ of $\mathcal{W}\times M_\epsilon$, the simultaneous equation $w_i^\alpha- \theta_i^\alpha(z_i,t)= u^\rho - t_{n-q+r}=0,\alpha=1,...,r, \rho=1,...,q$ defines the desired foliated analytic family $\tilde{\mathcal{V}}$ of compact invariant complex submanifolds $V_t,t\in M_\epsilon$ of $\left( \mathcal{W}, \Theta_\mathcal{F} \right)$ such that $V_0=V$. This completes the proof of Theorem \ref{ndd35}.

\end{proof}

\begin{proof}[Proof of \textnormal{Theorem \ref{nd32}}]
Let $N_\epsilon=\left\{ u =\left(u^1,..., u^q \right)\in B | |u|<\epsilon  \right\}$, where $\epsilon$ is a small positive number. Let $\tilde{\mathcal{V}} \subset \left( \mathcal{W}\times M_\epsilon , \Theta_\mathcal{F} \right)$ be the foliated analytic family of compact invariant complex submanifolds $V_t,t\in M_\epsilon$ of $\left( \mathcal{W}, \Theta_\mathcal{F} \right)$ as in the proof of Theorem \ref{ndd35}. If we define a linear map $u\to t(u)= \left( 0,...,0, u^1,..., u^q \right)$ of $N_\epsilon$ into $M_\epsilon$, then the union $\mathcal{V}:=\bigcup_u V_{t(u)}$ of the compact invariant complex submanifolds $V_{t(u)},u\in N_\epsilon$ of $\left( \mathcal{W}, \Theta_\mathcal{F} \right)$ which is defined by $w_i^\lambda= \theta_i^\lambda(z_i,0,...,0, u^1,..., u^q):=\eta_i^\lambda(z_i, u^1,..., u^q)$ on $\mathcal{U}_i$ forms a foliated complex fibre submanifold with compact fibres of the foliated complex fibre manifold $\left( \mathcal{W}, \Theta_\mathcal{F} \right)|_{N_\epsilon}$ with $\mathcal{V} \cap W= V$, so that $V$ is a stable invariant complex submanifold of $\left( W, \Theta_{\mathcal{F}_0} \right)$.

\end{proof}

As in Theorem 3 in \cite{Kod63}, by combining the exact sequence $(\ref{ndd21})$ and Theorem \ref{nd32}, we can show

\begin{theorem}
Let $\left( \mathcal{W}, \Theta_\mathcal{F}, B, p \right)$ be a foliated complex fibre manifold with $\Theta_\mathcal{F}$ locally free such that $\left( W, \Theta_{\mathcal{F}_0} \right)=p^{-1}(0)$ is the fibre of $\left( \mathcal{W}, \Theta_\mathcal{F} \right)$ over a point $0\in B$. Let $V$ be a compact non-degenerate invariant complex submanifold of $\left( W, \Theta_{\mathcal{F}_0} \right)$. Assume that $\mathbb{H}^1\left( V, \mathcal{N}_{V/W}^\bullet \right)=\mathbb{H}^0\left( V , \mathcal{N}_{V/W}^\bullet \right)=0$. Then, for a sufficiently small neighborhood $N$ of $0\in B$, there is the unique invariant fibre submanifold $\mathcal{V}$ with compact fibers of the foliated complex fibre manifold $\left( W , \Theta_\mathcal{F} \right)|_N$ such that $\mathcal{V}\cap \left( W, \Theta_{\mathcal{F}_0} \right)= V$.
\end{theorem}

\appendix

\section{Deformations of a non-degenerate invariant closed nonsingular subvariety of a foliated nonsingular variety}

Our presentation is based on \cite{Ser06}. We recall that we denote by $\bold{Art}$ the category of local artinian $k$-algebras with the residue $k$, where $k=\mathbb{C}$ (see \cite{Ser06}).

\subsection{The local invariant Hilbert functor}\

Let $X$ be a non-degenerate invariant closed nonsingular subvariety of a foliated nonsingular variety $\left(Y, T_{\mathcal{F}_0}\right)$ with $T_{\mathcal{F}_0}$ locally free such that we have the exact sequence $0\to T_{\mathcal{F}_0}|_X \to T_Y|_X \to \frac{T_Y}{T_{\mathcal{F}_0}}|_X \to 0$, so that $T_{\mathcal{F}_0}$ induces a locally free subsheaf $T_{\mathcal{F}_{X_0}}:= T_{\mathcal{F}_0}|_X$ of $T_X$ of same rank with $T_{\mathcal{F}_0}$. An infinitesimal deformation of $X$ in $\left(Y, T_{\mathcal{F}_0}\right)$ over $A \in \bold{Art}$ is a cartesian diagram of algebraic schemes
\begin{center}
$\begin{CD}
\left( X, T_{\mathcal{F}_{X_0}}\right) @>>> \mathcal{X} \subset \left(Y\times \textnormal{Spec}(A), \pi_Y^* T_{\mathcal{F}_0}\right)\\
 @VVV @VV \pi V\\
 \textnormal{Spec}(k) @>>> \textnormal{Spec}(A)
\end{CD}$
\end{center}
where $\pi_Y:Y\times \textnormal{Spec}(A)\to Y$ is the natural projection, and $\pi:\mathcal{X}\to \textnormal{Spec}(A)$ is flat over $A$ and  is induced by the restriction to the trivial foliated deformation $ \left(Y\times \textnormal{Spec}(A), \pi_Y^* T_{\mathcal{F}_0}\right) \to \textnormal{Spec}(A)$ of $\left( Y, T_{\mathcal{F}_0}\right)$ over $A$ in the sense of Part II, and $\mathcal{X}$ is a non-degenerate invariant closed subscheme of $\left(Y\times \textnormal{Spec}(A) , \pi_Y^*T_{\mathcal{F}_0}\right)$ over $A$ such that we have the exact sequence $0 \to \pi_Y^* T_{\mathcal{F}_0}|_\mathcal{X} \to T_{Y\times \textnormal{Spec}(A)/\textnormal{Spec}(A)} |_\mathcal{X} \to \frac{T_{Y\times \textnormal{Spec}(A)/\textnormal{Spec}(A)}}{\pi_Y^*T_{\mathcal{F}_0}}|_{\mathcal{X} } \to 0 $, and $\frac{T_{Y\times \textnormal{Spec}(A)/\textnormal{Spec}(A)}}{\pi_Y^*T_{\mathcal{F}_0}}|_{\mathcal{X} } $ is flat over $A$, and $\pi_Y^*T_{\mathcal{F}_0}|_{\mathcal{X}}$ induces $T_{\mathcal{F}_{X_0}}:=T_{\mathcal{F}_0}|_X$ $\mod \mathfrak{m}_A$. Then we can define a functor of Artin rings
\begin{align*}
\textnormal{FDef}_{X\subset \left( Y, T_{\mathcal{F}_0} \right)_{\textnormal{fixed}}}  : \bold{Art} &\to \textnormal{(Sets)} \\
 A&\mapsto \left\{ \textnormal{infinitesimal deformations of $X$ in $\left(Y, T_{\mathcal{F}_0} \right)$ over $A$}\right\}
\end{align*}

\begin{remark}
Since $\pi_Y^* T_{\mathcal{F}_0}|_{\mathcal{X}} \subset T_{\mathcal{X}/\textnormal{Spec}(A)} \subset T_{Y\times \textnormal{Spec}(A)/\textnormal{Spec}(A)}|_\mathcal{X}$ induces $T_{\mathcal{F}_{X_0}}\subset T_X \subset T_Y|_X$ $\mod \mathfrak{m}_A$, we see that $\frac{T_{\mathcal{X}/\textnormal{Spec}(A)}}{\pi_Y^* T_{\mathcal{F}_{0}}|_\mathcal{X}}$ is flat over $\textnormal{Spec}(A)$.
\end{remark}

\subsection{Foliated module structure on the normal bundle $\mathcal{N}_{X/Y}$ of a non-degenerate invariant closed nonsingular subvariety $X$ in a foliated nonsingular variety $(Y, T_{\mathcal{F}_0})$ with $T_{\mathcal{F}_0}$ locally free} \label{ai1}\

Let $\left(Y, T_{\mathcal{F}_0}\right)$ be a foliated nonsingular variety with $T_{\mathcal{F}_0}$ locally free of rank $p$ and $X$ be a non-degenerate invariant closed nonsingular subvariety of $\left(Y, T_{\mathcal{F}_0}\right)$ defined by a foliated ideal sheaf $\mathcal{I}$. Let $i:X\hookrightarrow Y$ be the closed embedding. Let $\left\{U_i\right\}$ be an affine open cover of $Y$ such that $I_i=\left(f_i^1,..., f_i^N \right)$ generated by $f_i^\alpha\in \Gamma\left(U_i, \mathcal{O}_Y \right),\alpha=1,...,N$, is a foliated ideal of $\Gamma\left(U_i, \mathcal{O}_Y\right)$ defining $X\cap U_i$, and $\left\{f_i^1,..., f_i^N \right\}$ is a regular sequence. Since $\left(f_i^1,..., f_i^N \right)=\left(f_j^1,..., f_j^N \right)$, we have $f_i^\alpha=\sum_{\beta=1}^N s_{ij\beta}^\alpha f_j^\beta$ for some $s_{ij\alpha}^\beta \in \Gamma\left(U_i\cap U_j, \mathcal{O}_Y\right)$. Since $I_i/I_i^2$ is free $\Gamma\left(U_i\cap X, \mathcal{O}_X\right)$-module and generated by $\left\{ f_i^\alpha + I_i^2 \right\},\alpha=1,...,N$, $\bar{s}_{ij\beta}^\alpha$ is uniquely determined, where $\bar{s}_{ij\beta}^\alpha$ is the restriction of $s_{ij\beta}^\alpha$ to $\Gamma\left(U_i\cap U_j\cap X, \mathcal{O}_X\right)$. Then the normal sheaf $\mathcal{N}_{X/Y}:=\mathscr{H}om_{\mathcal{O}_X}\left(\mathcal{I}/\mathcal{I}^2, \mathcal{O}_X \right)$ is locally described in the following way: $\textnormal{Hom}_{\Gamma\left(U_i\cap X, \mathcal{O}_X\right)}\left(I_i/I_i^2, \Gamma\left(U_i\cap X, \mathcal{O}_X \right) \right) \cong \bigoplus^N \Gamma\left(U_i\cap X, \mathcal{O}_X\right), \phi\to \left(\phi\left(\bar{f}_i^1\right),..., \phi\left(\bar{f}_i^N\right) \right)$, where $\bar{f}_i^\alpha$ is the image of $f_i^\alpha\in I_i$ in $I_i/I_i^2$, and on $U_i\cap U_j\cap X$, $\left(g_j^1,..., g_j^N \right)\in \bigoplus^N \Gamma\left(U_j\cap X, \mathcal{O}_X\right)$ is identified with $\left(g_i^1,..., g_i^N \right) \in \bigoplus^N \Gamma\left(U_i\cap X, \mathcal{O}_X\right)$ if and only if $g_i^\alpha=\sum_{\beta=1}^N \bar{s}_{ij\beta}^\alpha g_j^\beta, \alpha=1,..., N$. 

We may assume that $\Gamma\left( U_i, T_{\mathcal{F}_0} \right)$ is generated by $T_{0i}^1,..., T_{0i}^p \in \Gamma\left( U_i, T_Y \right)$ such that $T_{0i}^\alpha = \sum_{\beta=1}^p r_{0ij}^{\alpha\beta} T_{0j}^\beta$ on $U_i\cap U_j$ with $r_{0ij}^{\alpha\beta}\in \Gamma\left( U_{ij}, \mathcal{O}_Y \right)$, and $\left[ T_{0i}^\alpha, T_{0i}^\beta \right] = \sum_{\gamma=1}^p g_{0i\alpha\beta}^\gamma T_{0i}^\gamma$ with $g_{0i\alpha\beta}^\gamma \in \Gamma\left( U_i, \mathcal{O}_Y \right)$. Let $\overline{T}_{0i}^\alpha$ be the image of $T_{0i}^\alpha$ in $\Gamma\left( U_i\cap X, T_{\mathcal{F}_{X_0}} \right)\subset \Gamma\left( U_i\cap X, T_X \right)$. Then $\overline{T}_{0i}^\alpha = \sum_{\beta=1}^p \bar{r}_{0ij}^{\alpha\beta} \overline{T}_{0j}^\beta$ with $\overline{r}_{0ij}^{\alpha\beta}\in \Gamma\left( U_i\cap X, \mathcal{O}_X \right)$ which is the restriction of $r_{0ij}^{\alpha\beta}$ to $X$, and $\left[ \overline{T}_{0i}^\alpha, \overline{T}_{0i}^\beta \right]_X = \left[ T_{0i}^\alpha, T_{0i}^\beta \right]|_X =\sum_{\gamma=1}^p \bar{g}_{0i\alpha\beta}^\gamma \overline{T}_{0i}^\gamma$ with $\bar{g}_{0i\alpha\beta}^\gamma\in \Gamma\left( U_i\cap X, \mathcal{O}_X \right)$ which is the restriction of $g_{0i\alpha\beta}^\gamma$ to $X$.

On the other hand, since $\left(f_i^1,...,f_i^N\right)$ defines an invariant subvariety of $\left(Y, T_{\mathcal{F}_0}\right)$, we have $\left[T_{0i}^\alpha, f_i^\beta\right]=\sum_{\gamma=1}^N f_i^\gamma h_{i\alpha\beta}^\gamma $ for some $h_{i\alpha\beta}^\gamma\in \Gamma(U_i, \mathcal{O}_Y)$. Let $\bar{h}_{i\alpha\beta}^\gamma$ be the image of $h_{i\alpha\beta}^\gamma$ in $\Gamma\left(U_i\cap X, \mathcal{O}_X\right)$. Then we have
\begin{enumerate}
\item $\sum_{\gamma=1}^N \sum_{ \delta=1}^N s_{ij\delta}^\gamma f_j^\delta h_{i\alpha\beta}^\gamma=\sum_{\gamma=1}^p f_i^\gamma h_{i\alpha\beta}^\gamma=\left[ T_{0i}^\alpha, f_i^\beta\right]= \sum_{\gamma=1}^N \left[T_{0i}^\alpha, s_{ij\gamma}^\beta f_j^\gamma\right] = \sum_{\gamma=1}^N \left[T_{0i}^\alpha , s_{ij\gamma}^\beta \right] f_j^\gamma   +\sum_{\eta=1}^p\sum_{\gamma=1}^N  s_{ij\gamma}^\beta r_{0ij}^{\alpha \eta} \left[T_{0j}^\eta, f_j^\gamma \right]= \sum_{\gamma=1}^N \left[T_{0i}^\alpha, s_{ij\gamma}^\beta \right] f_j^\gamma + \sum_{\eta=1}^p \sum_{\gamma, \delta=1}^N s_{ij\gamma}^\beta r_{0ij}^{\alpha \eta} f_j^\delta  h_{j\eta \gamma}^\delta$. Then we have
\begin{align}
\overline{\left[T_{0i}^\alpha, s_{ij\delta}^\beta \right] } + \sum_{\eta=1}^p \sum_{\gamma=1}^N \bar{s}_{ij\gamma}^\beta\bar{ r}_{0ij}^{\alpha \eta} \bar{h}_{j\eta \gamma}^\delta - \sum_{\gamma=1}^N \bar{s}_{ij\delta}^\gamma \bar{h}_{i\alpha\beta}^\gamma=0,\,\,\,\,\,\,\,\,\delta=1,...,N. \label{ai3}
\end{align}

\item By taking $\left[T_{0i}^{\eta}, -\right]$ on $\left[T_{0i}^\alpha, f_i^\beta\right]= \sum_{\gamma=1}^p f_i^\gamma h_{i\alpha\beta}^\gamma$, we have
\begin{align*}
&\left[T_{0i}^\eta,\left[T_{0i}^\alpha, f_i^\beta\right]\right]= \left[\left[T_{0i}^\eta, T_{0i}^\alpha\right], f_i^\beta\right] +\left[T_{0i}^\alpha,\left[T_{0i}^\eta, f_i^\beta\right]\right]\\
&\iff  \left[T_{0i}^\eta, \sum_{\gamma=1}^N f_i^\gamma h_{i\alpha\beta}^\gamma \right] = \left[\sum_{\xi=1}^p g_{i\eta \alpha}^\xi T_{0i}^\xi, f_i^\beta   \right] + \left[ T_{0i}^\alpha, \sum_{\gamma=1}^N f_i^\gamma h_{i\eta \beta}^\gamma \right] \\
&\iff  \sum_{\gamma=1}^N \left[ T_{0i}^\eta, f_i^\gamma \right] h_{i\alpha\beta}^\gamma + \sum_{\gamma=1}^N f_i^\gamma \left[T_{0i}^\eta, h_{i\alpha\beta}^\gamma \right] = \sum_{\xi=1}^p g_{i\eta \alpha}^\xi \left[T_{0i}^\xi, f_i^\beta \right] + \sum_{\gamma=1}^N \left[T_{0i}^\alpha, f_i^\gamma\right] h_{i\eta \beta}^\gamma + \sum_{\gamma=1}^N f_i^\gamma \left[T_{0i}^\alpha, h_{i\eta \beta}^\gamma\right]\\
&\iff \sum_{\gamma=1}^N \sum_{\delta=1}^N f_i^\delta h_{i\eta \gamma}^\delta h_{i\alpha\beta}^\gamma + \sum_{\gamma=1}^N f_i^\gamma \left[T_{0i}^\eta, h_{i\alpha\beta}^\gamma \right] = \sum_{\xi=1}^p \sum_{\gamma=1}^N g_{i\eta \alpha}^\xi f_i^\gamma h_{i\xi \beta}^\gamma + \sum_{\gamma=1}^N \sum_{\delta=1}^N f_i^\delta h_{i\alpha\gamma}^\delta h_{i\eta \beta}^\gamma + \sum_{\gamma=1}^N f_i^\gamma \left[ T_{0i}^\alpha, h_{i\eta \beta}^\gamma \right] \\
&\iff \sum_{\gamma=1}^N f_i^\gamma \left(   \sum_{\delta=1}^N  h_{i\eta \delta}^\gamma h_{i\alpha\beta}^\delta + \left[T_{0i}^\eta, h_{i\alpha\beta}^\gamma \right] - \sum_{\xi=1}^p g_{i\eta \alpha}^\xi h_{i\xi \beta}^\gamma - \sum_{\delta=1}^N h_{i\alpha \delta}^\gamma h_{i\eta \beta}^\delta  - \left[T_{0i}^\alpha, h_{i\eta \beta}^\gamma \right]  \right)
\end{align*}
Then we have
\begin{align}
  \sum_{\delta=1}^N \bar{ h}_{i\eta \delta}^\gamma \bar{h}_{i\alpha\beta}^\delta +\left[\overline{T}_{0i}^\eta, \bar{h}_{i\alpha\beta}^\gamma \right] - \sum_{\xi=1}^p \bar{g}_{i\eta \alpha}^\xi \bar{h}_{i\xi \beta}^\gamma - \sum_{\delta=1}^N\bar{h}_{i\alpha \delta}^\gamma \bar{h}_{i\eta \beta}^\delta  - \left[\overline{T}_{0i}^\alpha, \bar{h}_{i\eta \beta}^\gamma \right] =0,\,\,\,\,\,\,\,\,\gamma=1,...,N \label{ai2}
\end{align}
\end{enumerate}

We define a foliated $\mathcal{O}_X$-module  structure on $\mathcal{N}_{X/Y}$\footnote{For foliated $\mathcal{O}_X$-modules on a foliated nonsingular variety $\left(X, T_{\mathcal{F}_0} \right)$, see Part V.}:
\begin{align*}
\{-,-\}_{\mathcal{N}_{X/Y}}: T_{\mathcal{F}_{X_0}} \times \mathcal{N}_{X/Y} \to \mathcal{N}_{X/Y}
\end{align*}
which is defined locally on $U_i\cap X$ in terms of the basis $\overline{T}_{0i}^\alpha,\alpha=1,...,p$:
\begin{align*}
\{-,-\}_{\mathcal{N}}: \Gamma\left(U_i\cap X, T_{\mathcal{F}_{X_0}}\right)\times \bigoplus^N \Gamma\left(U_i\cap X, \mathcal{O}_X\right) &\to \bigoplus^N \Gamma\left(U_i \cap X, \mathcal{O}_X\right) \\
                                                                             \left(\overline{T}_{0i}^\alpha, \left(g_i^1,..., g_i^N\right)\right) &\mapsto \left(\left[\overline{T}_{0i}^\alpha, g_i^1 \right]-\sum_{\gamma=1}^N g_i^\gamma \overline{h}_{i \alpha 1}^\gamma,       \cdots        ,\left[\overline{T}_{0i}^\alpha , g_i^N\right] - \sum_{\gamma=1}^N g_i^\gamma \overline{h}_{i\alpha N}^\gamma     \right)
\end{align*}
and then we linearly extends to $\Gamma\left(U_i \cap X , T_{\mathcal{F}_{X_0}}\right)$. Then $\left\{ -, - \right\}_\mathcal{N}$ is independent of the choice of basis ${T}_{0i}^1,..., {T}_{0i}^p$. In fact, for different basis $V_i^1,..., V_i^p$, we have $V_i^\alpha= \sum_{\beta=1}^p a_i^{\alpha \beta} T_{0i}^\beta$ for some $a_i^{\alpha\beta}\in \Gamma\left(U_i, \mathcal{O}_Y \right)$. Then $\left[V_i^\alpha, f_i^\gamma \right]=\sum_{\beta=1}^p a_i^{\alpha\beta} \left[T_{0i}^\beta, f_i^\gamma \right]= \sum_{\beta=1}^p \sum_{\eta=1}^N a_i^{\alpha \beta} f_i^\eta h_{i\beta \gamma}^\eta = \sum_{\eta=1}^N f_i^\eta \left( \sum_{\beta=1}^p a_i^{\alpha\beta} h_{i\beta\gamma}^\eta \right)$. Then we have $\left[\overline{V}_i^\alpha, g_i^\delta \right]- \sum_{\eta=1}^N g_i^\eta \left(\sum_{\beta=1}^p \bar{a}_i^{\alpha \beta} \bar{h}_{i\beta \delta}^\eta \right) = \sum_{\beta=1}^p \bar{a}_i^{\alpha\beta}\left(\left[\overline{T}_{0i}^\beta, g_i^\delta \right]- \sum_{\eta=1}^N g_i^\eta \bar{h}_{i\beta\delta}^\eta \right)$.

We claim that $\{-,-\}_{\mathcal{N}}$ is well-defined and satisfies the conditions of a foliated $\mathcal{O}_X$-module on $\mathcal{N}_{X/Y}$: first we show that $\{-,-\}_{\mathcal{N}}$ is well-defined. In other words, on $U_i\cap U_j \cap X$, the following diagram commutes:
\begin{center}
$\begin{CD}
\Gamma\left(U_i\cap X, T_{\mathcal{F}_{X_0}}\right) \times \bigoplus^N \Gamma\left(U_i\cap X, \mathcal{O}_X\right) @>\{-,-\}_{\mathcal{N}}>> \bigoplus^N \Gamma\left(U_i\cap X, \mathcal{O}_X\right)\\
@VVV @VVV\\
\Gamma\left(U_j\cap X, T_{\mathcal{F}_{X_0}}\right) \times \bigoplus^N \Gamma\left(U_j\cap X, \mathcal{O}_X\right) @>\{-,-\}_{\mathcal{N}}>> \bigoplus^N \Gamma\left(U_j\cap X, \mathcal{O}_X\right)
\end{CD}$
\end{center}
For $g_i^\xi= \sum_{\delta=1}^N \bar{s}_{ij\delta}^\xi g_j^\delta$, we have to show that
\begin{align*}
\left\{ \overline{T}_{0i}^\alpha, \left(g_j^1,..., g_j^N    \right)\right\}_{\mathcal{N}} =  \left( \left[ \overline{T}_{0i}^\alpha, g_j^1\right]- \sum_{\delta=1}^N \bar{r}_{0ij}^{\alpha \eta} g_j^\delta\bar{h}_{j\eta 1}^\delta ,..., \left[ \overline{T}_{0i}^\alpha, g_j^N\right]- \sum_{\delta=1}^N \bar{r}_{0ij}^{\alpha \eta} g_j^\delta\bar{h}_{j\eta N}^\delta      \right) 
\end{align*}
is identified with
\begin{align*}
\left\{ \overline{T}_{0i}^\alpha, \left( g_i^1,..., g_i^N \right) \right\}_\mathcal{N}= \left(\left[\overline{T}_{0i}^\alpha, \sum_{\delta=1}^N \bar{s}_{ij\delta}^1 g_j^\delta \right] - \sum_{\delta, \gamma=1}^N \bar{s}_{ij\delta}^\gamma g_j^\delta \bar{h}_{i\alpha 1}^\gamma, ... , \left[\overline{T}_{0i}^\alpha, \sum_{\delta=1}^N \bar{s}_{ij\delta}^N g_j^\delta \right] - \sum_{\delta, \gamma=1}^N \bar{s}_{ij\delta}^\gamma g_j^\delta \bar{h}_{i\alpha N}^\gamma \right)
\end{align*}
In fact, from $\textnormal{(\ref{ai3})}$ we have
\begin{align*}
\left[\overline{T}_{0i}^\alpha, \sum_{\delta=1}^N \bar{s}_{ij\delta}^\xi g_j^\delta \right] - \sum_{\delta, \gamma=1}^N \bar{s}_{ij\delta}^\gamma g_j^\delta \bar{h}_{i\alpha \xi}^\gamma& = \sum_{\delta=1}^N \bar{s}_{ij\delta}^\xi \left[\overline{T}_{0i}^\alpha,  g_j^\delta \right] + \sum_{\delta=1}^N g_j^\delta \left( \left[\overline{T}_{0i}^\alpha, \bar{s}_{ij\delta}^\xi \right] - \sum_{\gamma=1}^N \bar{s}_{ij\delta}^\gamma \bar{h}_{i\alpha \xi}^\gamma \right) \\
&= \sum_{\delta=1}^N \bar{s}_{ij\delta}^\xi \left( \left[ \overline{T}_{0i}^\alpha,  g_j^\delta \right] -  \sum_{\eta=1}^p \sum_{\gamma=1}^N \bar{r}_{0ij}^{\alpha \eta} g_j^\delta \bar{h}_{j\eta \gamma}^\delta \right)
\end{align*}

On the other hand, we note that
\begin{align*}
\left\{  \overline{T}_{0i}^\alpha, a_i \left(g_i^1,..., g_i^N\right) \right\}_{\mathcal{N}}&=\left( \left[ \overline{T}_{0i}^\alpha, a_ig_i^1\right]-\sum_{\gamma=1}^N a_ig_i^\gamma \overline{h}_{i \alpha 1}^\gamma,       \cdots        , \left[ \overline{T}_{0i}^\alpha , a_ig_i^N \right] - \sum_{\gamma=1}^Na_i g_i^\gamma \overline{h}_{i\alpha N}^\gamma     \right)\\
&= \left[ \overline{T}_{0i}^\alpha, a_i \right]\left( g_i^1,..., g_i^N   \right) + a_i \left\{ \overline{T}_{0i}^\alpha, \left(g_i^1,..., g_i^N \right)\right\}_{\mathcal{N}}
\end{align*}
Next we show the jacobi identity:
{\tiny{\begin{align}\label{ivs1}
\left\{\left[ \overline{T}_{0i}^\eta, \overline{T}_{0i}^\alpha \right], \left(g_i^1,..., g_i^N \right)\right\}_{\mathcal{N}}&= \sum_{\xi=1}^p \overline{g}_{0i\eta \alpha}^\xi\left\{ \overline{T}_{0i}^\xi,  \left(g_i^1,..., g_i^N \right) \right\}_{\mathcal{N}}= \left( \sum_{\xi=1}^p \overline{g}_{i\eta\alpha}^\xi \left[ \overline{T}_{0i}^\alpha, g_i^1 \right]-\sum_{\xi=1}^p\sum_{\gamma=1}^N \overline{g}_{i\eta \alpha}^\xi g_i^\gamma \overline{h}_{i \alpha 1}^\gamma,       \cdots        ,\sum_{\xi=1}^p \overline{g}_{i\alpha \eta}^\xi \left[ \overline{T}_{0i}^\alpha , g_i^N \right] - \sum_{\xi=1}^p\sum_{\gamma=1}^N \overline{g}_{i\alpha \eta}^\xi g_i^\gamma \overline{h}_{i\alpha N}^\gamma     \right)
\end{align}}}

and
{\tiny{\begin{align}
&\left\{ \overline{T}_{0i}^\eta, \left\{ \overline{T}_{0i}^\alpha, \left(g_i^1,..., g_i^N \right)\right\}_{\mathcal{N}}\right\}_{\mathcal{N}} = \left\{ \overline{T}_{0i}^\eta,  \left( \left[ \overline{T}_{0i}^\alpha, g_i^1\right]-\sum_{\gamma=1}^N g_i^\gamma \overline{h}_{i \alpha 1}^\gamma,       \cdots        , \left[ \overline{T}_{0i}^\alpha , g_i^N \right] - \sum_{\gamma=1}^N g_i^\gamma \overline{h}_{i\alpha N}^\gamma\right)   \right\}_{\mathcal{N}} \label{ivs2}\\
&= \left( \left[ \overline{T}_{0i}^\eta,  \left[ \overline{T}_{0i}^\alpha, g_i^1\right]-\sum_{\gamma=1}^N g_i^\gamma \overline{h}_{i \alpha 1}^\gamma     \right] - \sum_{\delta=1}^N \left( \left[\overline{T}_{0i}^\alpha, g_i^\delta\right]-\sum_{\gamma=1}^N g_i^\gamma \overline{h}_{i \alpha \delta}^\gamma \right) \overline{h}_{i\eta 1}^\delta , \cdots,     \left[ \overline{T}_{0i}^\eta,  \left[ \overline{T}_{0i}^\alpha, g_i^N\right]-\sum_{\gamma=1}^N g_i^\gamma \overline{h}_{i \alpha N}^\gamma     \right] - \sum_{\delta=1}^N \left( \left[ \overline{T}_{0i}^\alpha, g_i^\delta\right]-\sum_{\gamma=1}^N g_i^\gamma \overline{h}_{i \alpha \delta}^\gamma \right) \overline{h}_{i\eta N}^\delta         \right) \notag
\end{align}}}
and we have
{\tiny{\begin{align}
&\left\{ \overline{T}_{0i}^\alpha, \left\{ \overline{T}_{0i}^\eta, \left(g_i^1,..., g_i^N\right)\right\}_{\mathcal{N}}\right\}_{\mathcal{N}} \label{ivs3} \\
&= \left( \left[ \overline{T}_{0i}^\alpha,  \left[ \overline{T}_{0i}^\eta, g_i^1\right]-\sum_{\gamma=1}^N g_i^\gamma \overline{h}_{i \eta 1}^\gamma     \right] - \sum_{\delta=1}^N \left( \left[ \overline{T}_{0i}^\eta, g_i^\delta\right]-\sum_{\gamma=1}^N g_i^\gamma \overline{h}_{i \eta \delta}^\gamma \right) \overline{h}_{i\alpha 1}^\delta , \cdots,     \left[ \overline{T}_{0i}^\alpha,  \left[ \overline{T}_{0i}^\eta, g_i^N\right]-\sum_{\gamma=1}^N g_i^\gamma \overline{h}_{i \eta N}^\gamma     \right] - \sum_{\delta=1}^N \left( \left[ \overline{T}_{0i}^\eta, g_i^\delta\right]-\sum_{\gamma=1}^N g_i^\gamma \overline{h}_{i \eta \delta}^\gamma \right) \overline{h}_{i\alpha N}^\delta         \right) \notag
\end{align}}}
Then $\textnormal{(\ref{ivs1}),(\ref{ivs2})}$ and $\textnormal{(\ref{ivs3})}$ imply the jacobi identity. Then we have a complex of sheaves associated to the foliated $\mathcal{O}_X$-module $\left( \mathcal{N}_{X/Y}, \nabla_\mathcal{N} \right)$ on $\left( X, T_{\mathcal{F}_{X_0}} \right)$ (see Part V)
{\small{\begin{align*}
\mathcal{N}_{X/Y}^\bullet :\mathcal{N}_{X/Y} \xrightarrow{ \nabla_\mathcal{N}^0} \mathscr{H}om_{\mathcal{O}_X}\left( T_{\mathcal{F}_{X_0}}, \mathcal{N}_{X/Y} \right) \xrightarrow{\nabla_\mathcal{N}^1} \mathscr{H}om_{\mathcal{O}_X}\left( \bigwedge^2 T_{\mathcal{F}_{X_0}}, \mathcal{N}_{X/Y} \right) \xrightarrow{\nabla_\mathcal{N}^2} \mathscr{H}om_{\mathcal{O}_X}\left( \bigwedge^3 T_{\mathcal{F}_{X_0}}, \mathcal{N}_{X/Y} \right) \xrightarrow{\nabla_{\mathcal{N}}^3} \cdots
\end{align*}}}
We denote the $i$-th cohomology group of $\mathcal{N}_{X/Y}^\bullet$ by $\mathbb{H}^i\left( X, \mathcal{N}_{X/Y}^\bullet \right)$.

\begin{proposition}[compare \cite{Ser06} Proposition 3.2.1 and Proposition 3.2.6] \label{fds7}
Given a non-degenerate invariant closed nonsingular subvariety $X$ of  a foliated nonsingular variety $\left(Y, T_{\mathcal{F}_0}\right)$ with $T_{\mathcal{F}_0}$ locally free of rank $p$,
\begin{enumerate}
\item There is a natural identification 
\begin{align*}
\textnormal{FDef}_{X\subset \left( Y, T_{\mathcal{F}_0}\right)_{\textnormal{fixed}}} \left(k[\epsilon] \right) \cong \mathbb{H}^0\left(X, \mathcal{N}_{X/Y}^\bullet\right)
\end{align*}
\item Given an infinitesimal foliated deformation $\eta $ of $X$ in $\left(Y, T_{\mathcal{F}_0}\right)$ over $A\in \bold{Art}$ and a small extension $e: 0 \to (t) \to \tilde{A} \to A \to 0$, we can associate an element $o_\eta(e)\in \mathbb{H}^1\left(X, \mathcal{N}_{X/Y}^\bullet \right)$, which is zero if and only if there is a lifting of $\eta$ to $\tilde{A}$.
\end{enumerate}
\end{proposition}

\begin{proof}
Let $\mathcal{U}=\left\{U_i \right\}$ be an affine open covering of $Y$ and let $I_i=\left(f_i^1,..., f_i^N \right)$ be a foliated ideal of $\Gamma\left(U_i, \mathcal{O}_Y\right)$ defining $U_i\cap X$ such that $\left\{f_i^1,..., f_i^N\right\}$ is a regular sequence. We keep the notations in subsection \ref{ai1}.

A first-order foliated deformation of $X$ in $\left(Y, T_{\mathcal{F}_0}\right)$ is a flat family
\begin{center}
$\begin{CD}
X @>>> \mathcal{X} \subset \left( Y\times \textnormal{Spec}\left(k[\epsilon] \right), T_{\mathcal{F}_0} \right)\\
@VVV @VVV\\
\textnormal{Spec}(k) @>>> \textnormal{Spec}\left( k[\epsilon] \right)
\end{CD}$
\end{center}
where $\mathcal{X}$ is determined by a foliated ideal shef $\mathcal{I}$ generated by $\left\{f_i^\alpha +\epsilon g_i^\alpha \right\},\alpha=1,...,N$ for some $g_i^\alpha \in \Gamma\left(U_i, \mathcal{O}_Y \right)$. Let $\left(\bar{g}_i^1,..., \bar{g}_i^N \right)\in \bigoplus^N \Gamma \left(X\cap U_i, \mathcal{O}_X\right)$ be the image of $\left(g_i^1,..., g_i^N \right)\in \bigoplus^N \Gamma\left(U_i, \mathcal{O}_Y\right)$. Since $\left(f_j^1+\epsilon g_j^1,..., f_j^N + \epsilon g_j^N     \right)=\left( f_i^1+\epsilon g_i^1,..., f_i^N+\epsilon g_i^N    \right)$, we have $f_i^\alpha+\epsilon g_i^\alpha =\sum_{\beta=1}^N \left( s_{ij\beta}^\alpha + \epsilon h_{ij\beta}^\alpha \right)\left(f_j^\beta+ \epsilon g_j^\beta\right)$ for some $h_{ij\beta}^\alpha \in \Gamma\left(U_i\cap U_j, \mathcal{O}_Y\right)$, so that we have $\bar{g}_i^\alpha = \sum_{\beta=1}^N \bar{s}_{ij\beta}^\alpha \bar{g}_i^\beta$. Hence $\left\{\left( \bar{g}_i^1,..., \bar{g}_i^N\right) \right\}$ defines a global section in $H^0\left(X, \mathcal{N}_{X/Y}\right)$. On the other hand, since $\left(f_i^1+ \epsilon g_i^1,..., f_i^N+ \epsilon g_i^N \right)$ is a foliated ideal, we have $\left[ T_{0i}^\alpha, f_i^\beta+ \epsilon g_i^\beta   \right]=\sum_{\gamma=1}^N \left(f_i^\gamma + \epsilon g_i^\gamma \right)\left( h_{i\alpha\beta}^\gamma + \epsilon g_{i\alpha\beta}^\gamma \right)$ for some $g_{i\alpha\beta}^\gamma \in \Gamma(U_i, \mathcal{O}_Y)$. Then we have $\left[ \overline{T}_{0i}^\alpha, \bar{g}_i^\beta  \right]= \sum_{\gamma=1}^N \bar{g}_i^\gamma \bar{h}_{i\alpha\beta}^\gamma $, $\alpha=1,...,p, \beta=1,...,N$. Then $\nabla_\mathcal{N}^0\left( \left\{ \left(\bar{g}_i^1,..., \bar{g}_i^N \right)\right\}\right)=0$. Hence $\left\{ \left( \bar{g}_i^1,..., \bar{g}_i^N \right)\right\}\in \mathbb{H}^0\left( X ,  \mathcal{N}_{X/Y}^\bullet \right)$.

Next we identify obstructions. Consider a small extension $e:0\to (t)\to \tilde{A}\to A\to 0$ in $\bold{Art}$. Let $\eta:=\left( \mathcal{X}\subset \left( Y\times \textnormal{Spec}(A), T_{\mathcal{F}_0} \right) \right)$ be an infinitesimal foliated deformation of $X$ in $\left(Y, T_{\mathcal{F}_0}\right)$ over $\textnormal{Spec}(A)$. Then $\mathcal{X}$ is determined by a foliated ideal sheaf $\mathcal{I}_A$ generated by $\left(F_i^1,..., F_i^N \right)$ in $\Gamma\left(U_i, \mathcal{O}_Y \right)\otimes A$ such that $F_i^\alpha\equiv f_i^\alpha \otimes 1$$\mod(\mathfrak{m}_A)$ and $\left\{ F_i^1,..., F_i^N\right\}$ is a regular sequence. Since $\left(F_i^1,..., F_i^N  \right)=\left(F_j^1,..., F_j^N \right)$, we have $F_i^\alpha= \sum_{\beta=1}^N R_{ij\beta}^\alpha F_j^\beta$ for some $R_{ij\beta}^\alpha \in \Gamma\left(U_{ij}, \mathcal{O}_Y \right)\otimes A$. On the other hand, since $\left( F_i^1,..., F_i^N \right)$ is a foliated ideal, we have $\left[ T_{0i}^\alpha, F_i^\beta   \right]=\sum_{\gamma=1}^N F_i^\gamma H_{i\alpha\beta}^\gamma$ for some $H_{i\alpha\beta}^\gamma \in \Gamma\left( U_i, \mathcal{O}_Y \right)\otimes A$ which induces $h_{i\alpha\beta}^\gamma \mod \left(\mathfrak{m}_A \right)$. Let $\tilde{F}_i^\alpha \in \Gamma\left(U_i, \mathcal{O}_Y\right)\otimes \tilde{A}$ be an arbitrary lifting of $F_i^\alpha$, $\tilde{R}_{ij\beta}^\alpha\in \Gamma\left(U_{ij}, \mathcal{O}_Y \right)\otimes \tilde{A}$ be an arbitrary lifting of $R_{ij\beta}^\alpha$ which induces $s_{ij\beta}^\alpha \mod \left( \mathfrak{m}_A \right)$, and $\tilde{H}_{i\alpha\beta}^\gamma \in \Gamma\left(U_i, \mathcal{O}_Y\right)\otimes \tilde{A}$ be an arbitrary lifting of $H_{i\alpha\beta}^\gamma$. Then $\left[T_{0i}^\alpha, \tilde{F}_i^\beta    \right]- \sum_{\gamma=1}^N \tilde{F}_i^\gamma \tilde{H}_{i\alpha\beta}^\gamma= tG_i^{\alpha\beta}$ for some $G_i^{\alpha\beta}\in \Gamma\left(U_i, \mathcal{O}_Y\right)$, and $\tilde{F}_i^\alpha - \sum_{\beta=1}^N \tilde{R}_{ij\beta}^\alpha \tilde{F}_j^\beta= t B_{ij}^\alpha$ for some $B_{ij}^\alpha\in \Gamma\left( U_{ij}, \mathcal{O}_Y \right)$. We will show that $\left\{\phi_i \right\}\bigoplus \left\{ \left(-\bar{B}_{ij}^1,..., -\bar{B}_{ij}^N  \right)    \right\}\in C^0\left(\mathcal{U}\cap X, \mathscr{H}om_{\mathcal{O}_X}\left( T_{\mathcal{F}_{X_0}}, \mathcal{N}_{X/Y} \right) \right) \bigoplus C^1 \left( \mathcal{U}\cap X, \mathcal{N}_{X/Y} \right)$, where $\phi_i$ is defined by 
\begin{align}\label{nns1}
\phi_i: \Gamma\left(U_i\cap X, T_{\mathcal{F}_{X_0}}\right)&\to \Gamma \left(U_i\cap X, \mathcal{N}_{X/Y}\right)\cong \bigoplus^N \Gamma\left(U_i\cap X, \mathcal{O}_X\right)\\
                                                  \overline{T}_{0i}^\alpha &\mapsto \left( \bar{G}_i^{\alpha 1},..., \bar{G}_i^{\alpha N}     \right) \notag
\end{align}
 define a $1$-cocycle in the following \v Cech resolution of $\mathcal{N}_{X/Y}^\bullet$:
{\small{\begin{center}
$\begin{CD}
\cdots \\
@A\nabla_\mathcal{N}^2 AA \\
C^0\left(\mathcal{U}\cap X, \mathscr{H}om_{\mathcal{O}_X}\left( \bigwedge^2 T_{\mathcal{F}_{X_0}}, \mathcal{N}_{X/Y} \right) \right) @>\delta>> \cdots \\
@A\nabla_\mathcal{N}^1AA @A\nabla_\mathcal{N}^1 AA \\
C^0\left( \mathcal{U}\cap X, \mathscr{H}om_{\mathcal{O}_X}\left( T_{\mathcal{F}_{X_0}}, \mathcal{N}_{X/Y} \right)\right)   @>-\delta>> C^0\left( \mathcal{U}\cap X, \mathscr{H}om_{\mathcal{O}_X}\left( T_{\mathcal{F}_{X_0}}, \mathcal{N}_{X/Y} \right)\right) @>\delta>> \cdots     \\
@A\nabla_\mathcal{N}^0 AA @A\nabla_\mathcal{N}^0  AA @A \nabla_\mathcal{N}^0 AA \\
C^0\left(\mathcal{U}\cap X, \mathcal{N}_{X/Y} \right) @>\delta>> C^1\left( \mathcal{U}\cap X, \mathcal{N}_{X/Y}  \right) @>-\delta >>  C^2\left( \mathcal{U}\cap X, \mathcal{N}_{X/Y} \right) @>\delta>> \cdots 
\end{CD}$
\end{center}}}
First we show that $\nabla_\mathcal{N}^1\left( \left\{\phi_i \right\} \right)=0$, equivalently $\left\{\overline{T}_{0i}^\alpha , \phi_i\left(\overline{T}_{0i}^\eta \right)\right\}_\mathcal{N} -\left\{ \overline{T}_{0i}^\eta, \phi_i\left( \overline{T}_{0i}^\alpha \right) \right\}_\mathcal{N} - \phi_i\left( \left[ \overline{T}_{0i}^\alpha, \overline{T}_{0i}^\eta   \right]    \right)=0$. In other words,
\begin{align*}
&\left\{ \overline{T}_{0i}^\alpha, \sum_{\beta=1}^N \bar{G}_i^{\eta \beta} e_i^\beta  \right\}_\mathcal{N}   -\left\{ \overline{T}_{0i}^\eta, \sum_{\beta=1}^N \bar{G}_i^{\alpha \beta} e_i^\beta   \right\}_\mathcal{N} - \sum_{\beta=1}^N\sum_{\gamma=1}^p \bar{g}_{\alpha\eta}^\gamma \bar{G}_i^{\gamma \beta} e_i^\beta =0\\
&\iff \sum_{\beta=1}^N \left( \left[\overline{T}_{0i}^\alpha , \bar{G}_i^{\eta \beta} \right] - \sum_{\gamma=1}^N \bar{G}_i^{\eta \gamma} \bar{h}_{i\alpha\beta}^\gamma   - \left[ \overline{T}_{0i}^\eta, \bar{G}_i^{\alpha\beta}   \right] + \sum_{\gamma=1}^N \bar{G}_i^{\alpha \gamma} \bar{h}_{i\eta\beta}^\gamma - \sum_{\gamma=1}^p \bar{g}_{i\alpha\eta}^\gamma \bar{G}_i^{\gamma\beta}    \right) e_i^\beta =0
\end{align*}
 In fact, we note that
{\small{\begin{align*}
t\left[ T_{0i}^\eta,  G_i^{\alpha\beta} \right] &=\left[ T_{0i}^\eta, \left[ T_{0i}^\alpha, \tilde{F}_i^\beta   \right] - \sum_{\gamma=1}^N \tilde{F}_i^\gamma \tilde{H}_{i\alpha\beta}^\gamma \right] =  \left[ T_{0i}^\alpha, \left[ T_{0i}^\eta, \tilde{F}_i^\beta  \right] \right] + \left[\left[ T_{0i}^\eta, T_{0i}^\alpha    \right], \tilde{F}_i^\beta\right]-\sum_{\gamma=1}^N \left[ T_{0i}^\eta, \tilde{F}_i^\gamma  \right] \tilde{H}_{i\alpha\beta}^\gamma - \sum_{\gamma=1}^N \tilde{F}_i^\gamma \left[ T_{0i}^\eta, \tilde{H}_{i\alpha\beta}^\gamma   \right]\\
&= \left[ T_{0i}^\alpha,  t G_i^{\eta\beta}+  \sum_{\gamma=1}^N \tilde{F}_i^\gamma \tilde{H}_{i\eta \beta}^\gamma \right] + \sum_{\gamma=1}^p g_{i\eta \alpha}^\gamma \left[T_{0i}^\gamma, \tilde{F}_i^\beta \right] - \sum_{\gamma=1}^N \left(tG_i^{\eta \gamma}+ \sum_{\delta=1}^N \tilde{F}_i^\delta \tilde{H}_{i\eta \gamma}^\delta \right)\tilde{H}_{i\alpha \beta}^\gamma - \sum_{\delta=1}^N \tilde{F}_i^\delta \left[ T_{0i}^\eta, \tilde{H}_{i\alpha\beta}^\delta \right] \\
&=t\left[T_{0i}^\alpha, G_i^{\eta \beta} \right] + \sum_{\gamma=1}^N \left[ T_{0i}^\alpha, \tilde{F}_i^\gamma \right] \tilde{H}_{i\eta \beta}^\gamma + \sum_{\gamma=1}^N \tilde{F}_i^\gamma\left[T_{0i}^\alpha, \tilde{H}_{i\eta\beta}^\gamma \right] +\sum_{\gamma=1}^p g_{i\eta \alpha}^\gamma \left( tG_i^{\gamma\beta} +\sum_{\delta=1}^N\tilde{F}_i^\delta\tilde{H}_{i\gamma\beta}^\delta    \right)\\
&- t\sum_{\gamma=1}^N G_i^{\eta \gamma} h_{i\alpha \beta}^\gamma - \sum_{\gamma, \delta=1}^N \tilde{F}_i^\delta \tilde{H}_{i\eta \gamma}^\delta \tilde{H}_{i\alpha\beta}^\gamma - \sum_{\delta=1}^N \tilde{F}_i^\delta\left[ T_{0i}^\eta, \tilde{H}_{i\alpha\beta}^\delta  \right] \\
&= t\left[ T_{0i}^\alpha, G_i^{\eta \beta}  \right] + \sum_{\gamma=1}^N \left( t G_i^{\alpha \gamma}+ \sum_{\delta=1}^N \tilde{F}_i^\delta \tilde{H}_{i\alpha \gamma}^\delta   \right) \tilde{H}_{i\eta\beta}^\gamma + \sum_{\delta=1}^N \tilde{F}_i^\delta \left[ T_{0i}^\alpha, \tilde{H}_{i\eta\beta}^\delta  \right] - t\sum_{\gamma=1}^p g_{i\alpha \eta}^\gamma G_i^{\gamma \beta} -\sum_{\gamma=1}^p g_{i\alpha\eta}^\gamma \tilde{F}_i^\delta \tilde{H}_{i\gamma\beta}^\delta\\
&- t\sum_{\gamma=1}^N G_i^{\eta \gamma} h_{i\alpha \beta}^\gamma - \sum_{\gamma, \delta=1}^N \tilde{F}_i^\delta \tilde{H}_{i\eta \gamma}^\delta \tilde{H}_{i\alpha\beta}^\gamma - \sum_{\delta=1}^N \tilde{F}_i^\delta\left[ T_{0i}^\eta, \tilde{H}_{i\alpha\beta}^\delta  \right]
\end{align*}}}
Then we have
\begin{align}
&t\left( \left[ T_{0i}^\alpha,  G_i^{\eta \beta}  \right] - \sum_{\gamma=1}^N G_i^{\eta \gamma} h_{i\alpha\beta}^\gamma -\left[T_{0i}^\eta, G_i^{\alpha\beta} \right] + \sum_{\gamma=1}^N G_i^{\alpha \gamma} h_{i\eta \beta}^\gamma  - \sum_{\gamma=1}^p g_{i\alpha \eta}^\gamma G_i^{\gamma \beta} \right)\label{aab3} \\
&+\sum_{\delta=1}^N\tilde{F}_i^\delta \left( \sum_{\gamma=1}^N \tilde{H}_{i\alpha \gamma}^\delta \tilde{H}_{i\eta \beta}^\gamma  +\left[T_{0i}^\alpha, \tilde{H}_{i\eta \beta}^\delta \right] - \sum_{\gamma=1}^p g_{i\alpha \eta}^\gamma \tilde{H}_{i\gamma\beta}^\delta - \sum_{\gamma=1}^N \tilde{H}_{i\eta \gamma}^\delta \tilde{H}_{i\alpha\beta}^\gamma - \left[ T_{0i}^\eta, \tilde{H}_{i\alpha\beta}^\delta \right] \right) =0 \notag
\end{align}
We have $\sum_{\delta=1}^N{F}_i^\delta \left( \sum_{\gamma=1}^N {H}_{i\alpha \gamma}^\delta {H}_{i\eta \beta}^\gamma  +\left[T_{0i}^\alpha, {H}_{i\eta \beta}^\delta \right] - \sum_{\gamma=1}^p g_{i\alpha \eta}^\gamma {H}_{i\gamma\beta}^\delta - \sum_{\gamma=1}^N {H}_{i\eta \gamma}^\delta {H}_{i\alpha\beta}^\gamma - \left[ T_{0i}^\eta, {H}_{i\alpha\beta}^\delta \right] \right) =0$ as in $\textnormal{(\ref{ai2})}$. There is a lifting $\tilde{L}_i^\delta \in \Gamma(U_i, \mathcal{O}_Y)\otimes \tilde{A}$ of $\sum_{\gamma=1}^N {H}_{i\alpha \gamma}^\delta {H}_{i\eta \beta}^\gamma  +\left[T_{0i}^\alpha, {H}_{i\eta \beta}^\delta \right] - \sum_{\gamma=1}^p g_{i\alpha \eta}^\gamma {H}_{i\gamma\beta}^\delta - \sum_{\gamma=1}^N {H}_{i\eta \gamma}^\delta {H}_{i\alpha\beta}^\gamma - \left[ T_{0i}^\eta, {H}_{i\alpha\beta}^\delta \right]$ such that $\sum_{\delta=1}^N \tilde{F}_i^\delta \tilde{L}_i^\delta=0$. Then there is $C_i^\delta \in \Gamma\left(U_i, \mathcal{O}_Y\right)$ such that $tC_i^\delta= \left( \sum_{\gamma=1}^N \tilde{H}_{i\alpha \gamma}^\delta \tilde{H}_{i\eta \beta}^\gamma  +\left[T_{0i}^\alpha, \tilde{H}_{i\eta \beta}^\delta \right] - \sum_{\gamma=1}^p g_{0i\alpha \eta}^\gamma \tilde{H}_{i\gamma\beta}^\delta - \sum_{\gamma=1}^N \tilde{H}_{i\eta \gamma}^\delta \tilde{H}_{i\alpha\beta}^\gamma - \left[ T_{0i}^\eta, \tilde{H}_{i\alpha\beta}^\delta \right] \right)-\tilde{L}_i^\delta$. Then $\textnormal{(\ref{aab3})}$ implies that
\begin{align}\label{nns2}
t\left( \left[ T_{0i}^\alpha,  G_i^{\eta \beta}  \right] - \sum_{\gamma=1}^N G_i^{\eta \gamma} h_{i\alpha\beta}^\gamma -\left[T_{0i}^\eta, G_i^{\alpha\beta} \right] + \sum_{\gamma=1}^N G_i^{\alpha \gamma} h_{i\eta \beta}^\gamma  - \sum_{\gamma=1}^p g_{i\alpha \eta}^\gamma G_i^{\gamma \beta} \right)+\sum_{\delta=1}^N f_i^\delta t C_i^\delta=0
\end{align}
By taking $-$, i.e. restricting to $X$, we have
\begin{align*}
\left[ \overline{T}_{0i}^\alpha,  \bar{G}_i^{\eta \beta}  \right] - \sum_{\gamma=1}^N \bar{G}_i^{\eta \gamma} \bar{h}_{i\alpha\beta}^\gamma -\left[ \overline{T}_{0i}^\eta, \bar{G}_i^{\alpha\beta} \right] + \sum_{\gamma=1}^N \bar{G}_i^{\alpha \gamma} \bar{h}_{i\eta \beta}^\gamma  - \sum_{\gamma=1}^p \bar{g}_{i\alpha \eta}^\gamma \bar{G}_i^{\gamma \beta}=0
\end{align*}

Next we show that $-\delta\left(\left\{\phi_i\right\}\right) +\nabla_{\mathcal{N}}^0 \left( \left\{ -\bar{B}_{ij}^1,..., -\bar{B}_{ij}^N \right\}   \right)=0$. In fact, we note that
\begin{align*}
\left(\phi_i-\phi_j\right)\left(\overline{T}_{0i}^\alpha\right)&= \sum_{\beta=1}^N \bar{G}_i^{\alpha\beta}e_i^\beta - \sum_{\gamma=1}^p\sum_{\eta=1}^N \bar{s}_{ij}^{\alpha\gamma} \bar{G}_j^{\gamma \eta} e_j^\eta= \sum_{\beta=1}^N \left(\bar{G}_i^{\alpha\beta} - \sum_{\gamma=}^p \sum_{\eta=1}^N \bar{r}_{0ij}^{\alpha \gamma}\bar{G}_j^{\gamma\eta} \bar{s}_{ij\eta}^\beta  \right) e_i^\beta\\ 
-\nabla_{\mathcal{N}}^0\left(\sum_{\beta=1}^N \bar{B}_{ij}^\beta e_i^\beta \right)\left(\overline{T}_{0i}^\alpha \right)&= \sum_{\beta=1}^N \left( -\left[\bar{T}_{0i}^\alpha,  \bar{B}_{ij}^\beta \right] + \sum_{\gamma=1}^N \bar{B}_{ij}^\gamma \bar{h}_{i\alpha\beta}^\gamma     \right)e_i^\beta
\end{align*}
On the other hand, we note that
{\small{\begin{align*}
t\left[ T_{0i}^\alpha,  B_{ij}^\beta\right]&= \left[ T_{0i}^\alpha,  \tilde{F}_i^\beta - \sum_{\eta=1}^N \tilde{R}_{ij\eta}^\beta \tilde{F}_j^\eta   \right] = \left[T_{0i}^\alpha, \tilde{F}_i^\beta \right] - \sum_{\eta=1}^N \left[ T_{0i}^\alpha, \tilde{R}_{ij\eta}^\beta   \right] \tilde{F}_j^\eta -\sum_{\gamma=1}^p \sum_{\eta=1}^N  r_{0ij}^{\alpha\gamma} \tilde{R}_{ij\eta}^\beta \left[ T_{0j}^\gamma, \tilde{F}_j^\eta \right] \\
       &= t G_i^{\alpha\beta} +\sum_{\gamma=1}^N \tilde{F}_i^\gamma \tilde{H}_{i\alpha\beta}^\gamma - \sum_{\eta=1}^N \left[ T_{0i}^\alpha, \tilde{R}_{ij\eta}^\beta  \right] \tilde{F}_j^\eta - t\sum_{\gamma=1}^p\sum_{\eta=1}^N r_{0ij}^{\alpha \gamma} s_{ij\eta}^\beta  G_j^{\gamma\eta} -\sum_{\gamma=1}^p \sum_{\eta,\xi=1}^N r_{0ij}^{\alpha \gamma} \tilde{R}_{ij\eta}^\beta \tilde{F}_j^\xi \tilde{H}_{\gamma\eta}^\xi \\
       &= t G_i^{\alpha\beta} +\sum_{\gamma=1}^N \left( t B_{ij}^\gamma + \sum_{\eta=1}^N \tilde{R}_{ij\eta}^\gamma \tilde{F}_j^\eta  \right) \tilde{H}_{i\alpha\beta}^\gamma - \sum_{\eta=1}^N \left[ T_{0i}^\alpha, \tilde{R}_{ij\eta}^\beta  \right] \tilde{F}_j^\eta - t \sum_{\gamma=1}^p \sum_{\eta=1}^N r_{0ij}^{\alpha \gamma} s_{ij\eta}^\beta G_j^{\gamma\eta} - \sum_{\gamma=1}^p \sum_{\eta, \xi=1}^N r_{0ij}^{\alpha \gamma} \tilde{R}_{ij\eta}^\beta \tilde{F}_j^\xi \tilde{H}_{\gamma\eta}^\xi
\end{align*}}}
Then we have
{\small{\begin{align}
t\left(\left[ T_{0i}^\alpha, B_{ij}^\beta\right] - \sum_{\gamma=1}^N B_{ij}^\gamma h_{i\alpha\beta}^\gamma - G_i^{\alpha\beta}+\sum_{\gamma=1}^p \sum_{\eta=1}^N r_{0ij}^{\alpha \gamma} s_{ij\eta}^\beta G_j^{\gamma\eta} \right) + \sum_{\eta=1}^N \tilde{F}_j^\eta \left(\left[ T_{0i}^\alpha, \tilde{R}_{ij\eta}^\beta \right]  - \sum_{\gamma=1}^N \tilde{R}_{ij\eta}^\gamma \tilde{H}_{i\alpha\beta}^\gamma + \sum_{\gamma=1}^p \sum_{\xi=1}^N r_{0ij}^{\alpha \gamma} \tilde{R}_{ij\xi}^\beta \tilde{H}_{\gamma \xi}^\eta \right) =0\label{ai4}
\end{align}}}
We have $\sum_{\eta=1}^N {F}_j^\eta \left(\left[ T_{0i}^\alpha, {R}_{ij\eta}^\beta \right]  - \sum_{\gamma=1}^N {R}_{ij\eta}^\gamma {H}_{i\alpha\beta}^\gamma + \sum_{\gamma=1}^p \sum_{\xi=1}^N r_{0ij}^{\alpha \gamma} {R}_{ij\xi}^\beta {H}_{\gamma \xi}^\eta \right) =0$ as in $\textnormal{(\ref{ai3})}$. There is a lifting $\tilde{N}_{j}^\eta\in \Gamma\left(U_{ij}, \mathcal{O}_Y\right)\otimes \tilde{A}$ of $\left[ T_{0i}^\alpha, {R}_{ij\eta}^\beta \right]  - \sum_{\gamma=1}^N {R}_{ij\eta}^\gamma {H}_{i\alpha\beta}^\gamma + \sum_{\gamma=1}^p \sum_{\xi=1}^N r_{0ij}^{\alpha \gamma} {R}_{ij\xi}^\beta {H}_{\gamma \xi}^\eta$ such that $\sum_{\eta=1}^N \tilde{F}_j^\eta \tilde{N}_j^\eta=0$. Then there is a $M_j^\eta\in \Gamma(U_{ij}, \mathcal{O}_Y)$ such that 
\begin{align*}
tM_j^\eta= \left(\left[ T_{0i}^\alpha, \tilde{R}_{ij\eta}^\beta \right]  - \sum_{\gamma=1}^N \tilde{R}_{ij\eta}^\gamma \tilde{H}_{i\alpha\beta}^\gamma + \sum_{\gamma=1}^p \sum_{\xi=1}^N r_{0ij}^{\alpha \gamma} \tilde{R}_{ij\xi}^\beta \tilde{H}_{\gamma \xi}^\eta \right)- \tilde{N}_j^\eta
\end{align*}
 Then $\textnormal{(\ref{ai4})}$ implies  that
{\small{\begin{align}\label{nns5}
t\left(\left[ T_{0i}^\alpha, B_{ij}^\beta\right] - \sum_{\gamma=1}^N B_{ij}^\gamma h_{i\alpha\beta}^\gamma - G_i^{\alpha\beta}+\sum_{\gamma=1}^p \sum_{\eta=1}^N r_{0ij}^{\alpha \gamma} s_{ij\eta}^\beta G_j^{\gamma\eta} \right) + \sum_{\eta=1}^N f_j^\eta t M_j^\eta =0
\end{align}}}

Then by taking $-$, i.e. restricting to $X$, we obtain
\begin{align*}
\left[ \overline{T}_{0i}^\alpha, \bar{B}_{ij}^\beta\right] - \sum_{\gamma=1}^N \bar{B}_{ij}^\gamma \bar{h}_{i\alpha\beta}^\gamma - \bar{G}_i^{\alpha\beta}+\sum_{\gamma=1}^p \sum_{\eta=1}^N \bar{r}_{0ij}^{\alpha \gamma} \bar{s}_{ij\eta}^\beta \bar{G}_j^{\gamma\eta} = 0
\end{align*}

We show that $-\delta\left( \left\{ \left(-\bar{B}_{ij}^1,..., -\bar{B}_{ij}^N \right) \right\} \right)=0$. In fact,
\begin{align}
&t\left( \sum_{\beta=1}^N s_{ij\beta}^\alpha B_{jk}^\beta - B_{ik}^\alpha + B_{ij}^\alpha  \right) = \sum_{\beta,\gamma =1}^N \tilde{R}_{ij\beta}^\alpha  \tilde{F}_j^\beta - \sum_{\beta,\gamma=1}^N \tilde{R}_{ij\beta}^\alpha \tilde{R}_{jk\gamma}^\beta \tilde{F}_k^\gamma - \tilde{F}_i^\alpha + \sum_{\beta=1}^N \tilde{R}_{ik\beta}^\alpha \tilde{F}_k^\beta +\tilde{F}_i^\alpha - \sum_{\beta=1}^N \tilde{R}_{ij\beta}^\alpha \tilde{F}_j^\beta \label{ai5}\\
&=- \sum_{\beta, \gamma=1}^N \tilde{R}_{ij\beta}^\alpha \tilde{R}_{jk\gamma}^\beta \tilde{F}_k^\gamma + \sum_{\beta=1}^N \tilde{R}_{ik\beta}^\alpha \tilde{F}_k^\beta =\sum_{\gamma=1}^N \left( \tilde{R}_{ik\gamma}^\alpha - \sum_{\beta=1}^N \tilde{R}_{ij\beta}^\alpha \tilde{R}_{jk\gamma}^\beta  \right) \tilde{F}_k^\gamma  \notag
\end{align} 
We note that $\sum_{\gamma=1}^N \left( {R}_{ik\gamma}^\alpha - \sum_{\beta=1}^N {R}_{ij\beta}^\alpha {R}_{jk\gamma}^\beta \right) F_i^\gamma=0$, so that there is a lifting $\tilde{M}_i^{\alpha \gamma } \in \Gamma\left(U_{ijk}, \mathcal{O}_Y\right)\otimes \tilde{A}$ of ${R}_{ik\gamma}^\alpha - \sum_{\beta=1}^N {R}_{ij\beta}^\alpha {R}_{jk\gamma}^\beta$ such that $\sum_{\gamma=1}^N \tilde{M}_i^{\alpha\gamma} \tilde{F}_i^\gamma =0$. Then there is $P_{ijk}^{\alpha\gamma }\in \Gamma\left(U_i, \mathcal{O}_Y\right)$ such that $tP_{ijk}^{\alpha \gamma} =\left( \tilde{R}_{ik\gamma}^\alpha - \sum_{\beta=1}^N \tilde{R}_{ij\beta}^\alpha \tilde{R}_{jk\gamma}^\beta\right) - \tilde{M}_i^{\alpha \gamma}$. Then $\textnormal{(\ref{ai5})}$ implies that
\begin{align*}
t\left( \sum_{\beta=1}^N s_{ij\beta}^\alpha B_{jk}^\beta - B_{ik}^\alpha + B_{ij}^\alpha  \right)  = \sum_{\gamma=1}^N t P_{ijk}^{\alpha \gamma} f_k^\gamma
\end{align*}

Then by taking $-$, i.e. restricting to $X$, we obtain 
\begin{align} \label{nns6}
\sum_{\beta=1}^N \bar{s}_{ij\beta}^\alpha \bar{B}_{jk}^\beta - \bar{B}_{ik}^\alpha + \bar{B}_{ij}^\alpha  = 0.
\end{align}

Hence $\{\phi_i\}\bigoplus \left\{ \left( -\bar{B}_{ij}^1,..., -\bar{B}_{ij}^N \right)\right\}\in C^0\left(\mathcal{U}\cap X, \mathscr{H}om_{\mathcal{O}_X}\left( T_{\mathcal{F}_{X_0}}, \mathcal{N}_{X/Y} \right) \right) \bigoplus C^1\left( \mathcal{U} \cap X, \mathcal{N}_{X/Y} \right)$ define a $1$-cocycle in the above \v Cech resolution.

Now we choose another arbitrary lifting $\tilde{F}_i'^\alpha\in \Gamma\left(U_i, \mathcal{O}_Y \right)\otimes \tilde{A}$ of ${F}_i^\alpha$, another arbitrary lifting $\tilde{R}_{ij\beta}'^\alpha \in \Gamma\left(U_i\cap U_j, \mathcal{O}_Y \right)\otimes \tilde{A}$ of $R_{ij\beta}^\alpha$, and another arbitrary lifting $\tilde{H}_{i\alpha\beta}'^\gamma \in \Gamma(U_i, \mathcal{O}_Y)\otimes \tilde{A}$ of $H_{i\alpha\beta}^\gamma$. We show that the associated cohomology class $b:=\left\{ \phi_i' \right\}\bigoplus \left\{ \left( - \bar{B}_{ij}'^1,...,  - \bar{B}_{ij}'^N  \right)\right\}$ is cohomologous to $a:=\left\{   \phi_i \right\} \bigoplus \left\{ \left( -\bar{B}_{ij}^1,..., -\bar{B}_{ij}^N  \right) \right\}$. We note that $\tilde{F}_i'^\alpha= \tilde{F}_i^\alpha + t A_i^\alpha $ for some $A_i^\alpha \in \Gamma\left(U_i, \mathcal{O}_Y \right)$, $\tilde{R}_{ij\beta}'^\alpha= \tilde{R}_{ij\beta}^\alpha + t C_{ij\beta}^\alpha$ for some $C_{ij\beta}^\alpha \in \Gamma\left(U_i\cap U_j, \mathcal{O}_Y\right)$, and $\tilde{H}_{i\alpha\beta}'^\gamma = \tilde{H}_{i\alpha\beta}^\gamma + t B_{i\alpha\beta}^\gamma$ for some $B_{i\alpha\beta}^\gamma \in \Gamma\left(U_i, \mathcal{O}_Y\right)$. Then 
\begin{align*}
t\left(G_i'^{\alpha\beta} - G_i^{\alpha\beta} \right) &= \left[ T_{0i}^\alpha, \tilde{F}_i'^\beta \right]- \sum_{\gamma=1}^N \tilde{F}_i'^\gamma \tilde{H}_{i\alpha\beta}'^\gamma - \left[ T_{0i}^\alpha \tilde{F}_i^\beta \right] + \sum_{\gamma=1}^N \tilde{F}_i^\gamma \tilde{H}_{i\alpha\beta}^\gamma\\
        &= t\left[ T_{0i}^\alpha, A_i^\beta\right] - \sum_{\gamma=1}^N \left( \tilde{F}_i^\gamma + t A_i^\gamma \right)\left( \tilde{H}_{i\alpha\beta}^\gamma + t B_{i\alpha\beta}^\gamma \right) +  \sum_{\gamma=1}^N \tilde{F}_i^\gamma \tilde{H}_{i\alpha\beta}^\gamma\\
        &=t\left[ T_{0i}^\alpha, A_i^\beta \right] - t\sum_{\gamma=1}^N A_i^\gamma h_{i\alpha\beta}^\gamma - t\sum_{\gamma=1}^N f_i^\gamma B_{i\alpha\beta}^\gamma
\end{align*}
By restricting to $X$, we have $\bar{G}_i'^{\alpha\beta}- \bar{G}_i^{\alpha\beta}= \left[ \overline{T}_{0i}^\alpha , \bar{A}_i^\alpha \right] - \sum_{\gamma=1}^N \bar{A}_i^\gamma \bar{h}_{i\alpha\beta}^\gamma$.   We note that
\begin{align*}
\nabla_\mathcal{N}\left( \sum_{\beta=1}^N \bar{A}_i^\beta e_i^\beta \right) \left(\overline{T}_{0i}^\alpha \right) =\sum_{\beta=1}^N \left(\left[ \overline{T}_{0i}^\alpha, \bar{A}_i^\beta\right] - \sum_{\gamma=1}^N \bar{A}_i^\gamma \bar{h}_{i\alpha\beta}^\gamma  \right) e_i^\beta =\sum_{\beta=1}^N\left(\bar{G}_i'^{\alpha\beta} - \bar{G}_i^{\alpha\beta}\right) e_i^\beta= \left(\phi_i'-\phi_i \right)\left( \overline{T}_{0i}^\alpha\right)
\end{align*}

On the other hand, 
\begin{align}\label{nns7}
t\left(B_{ij}'^\alpha - B_{ij}^\alpha \right) = \tilde{F}_i'^\alpha - \sum_{\beta=1}^N \tilde{R}_{ij\beta}'^\alpha \tilde{F}_j'^\beta  - \tilde{F}_i^\alpha + \sum_{\beta=1}^N \tilde{R}_{ij\beta}^\alpha \tilde{F}_j^\beta = tA_i^\alpha - \sum_{\beta=1}^N s_{ij\beta}^\alpha t A_j^\beta  - \sum_{\beta=1}^N t C_{ij\beta}^\alpha f_j^\beta.
\end{align}
By restricting to $X$, we have $\bar{B}_{ij}'^\alpha-\bar{B}_{ij}^\alpha= \bar{A}_i^\alpha - \sum_{\beta=1}^N \bar{s}_{ij\beta}^\alpha \bar{A}_j^\beta$. Then $\delta\left(\left(\bar{A}_i^1,...,  \bar{A}_i^N \right) \right) =\left\{ \left( -\bar{B}_{ij}'^1+ \bar{B}_{ij}^1,..., -\bar{B}_{ij}'^N + \bar{B}_{ij}^N  \right) \right\}$. Hence $\left\{\left(\bar{A}_i^1,..., \bar{A}_i^N \right)\right\}\in C^0\left( \mathcal{U}\cap X, \mathcal{N}_{X/Y} \right)$ is mapped to $b-a$, so that $a$ is cohomologous to $b$. So given a small extension $e:0 \to (t) \to \tilde{A} \to A \to 0$ and an infinitesimal deformation $\eta$ ot $X$ in $\left( Y, T_{\mathcal{F}_0} \right)$ over $A$, we can associate an element $o_\eta(e):=$ the cohomology class of $a\in \mathbb{H}^1\left( X, \mathcal{N}_{X/Y}^\bullet \right)$. We note that $o_\eta(e)=0$ if and only if there exists a collection $\left\{\tilde{F}_i^\alpha \right\}, \left\{ \tilde{H}_{i\alpha\beta}^\gamma \right\}$ and $\left\{  \tilde{R}_{ij\beta}^\alpha \right\}$ such that the cohomology class of $\left\{\phi_i \right\}\bigoplus \left\{ \left( -\bar{B}_{ij}^1,..., -\bar{B}_{ij}^N \right)\right\}$ is $0$. This implies that there exist $\left\{ \left(-K_i^1,..., -K_i^N \right) \right\}\in C^0\left(   \mathcal{U}\cap X, \mathcal{N}_{X/Y} \right)$ such that $\delta\left( \left\{ \left(-K_i^1,..., -K_i^N  \right) \right\} \right)= \left\{ \left( -\bar{B}_{ij}^1,..., -\bar{B}_{ij}^N \right)\right\}$, and $\nabla_\mathcal{N}^0\left( -K_i^1,..., -K_i^N \right)= \phi_i$. Then we have $\bar{B}_{ij}^\alpha=  \sum_{\beta=1}^N  \bar{s}_{ij\beta}^\alpha K_j^\beta    - K_i^\alpha$.
Let $\tilde{K}_i^\alpha\in \Gamma\left(U_i, \mathcal{O}_Y \right)$ be a lifting of $K_i^\alpha$. Then we have $B_{ij}^\alpha= \sum_{\beta=1}^N s_{ij\beta}^\alpha \tilde{K}_j^\beta - \tilde{K}_i^\alpha + \sum_{\beta=1}^N f_i^\beta Q_i^{\alpha\beta}$ for some $Q_i^{\alpha\beta}\in \Gamma\left( U_i, \mathcal{O}_Y\right)$. Then we have
\begin{align}\label{nns8}
&\tilde{F}_i^\alpha - \sum_{\beta=1}^N \tilde{R}_{ij\beta}^\alpha \tilde{F}_j^\beta= tB_{ij}^\alpha = \sum_{\beta=1}^N \tilde{R}_{ij\beta}^\alpha t \tilde{K}_j^\beta - t\tilde{K}_i^\alpha + \sum_{\beta=1}^N \tilde{F}_j^\beta tQ_j^{\alpha\beta} \Longrightarrow \tilde{F}_i^\alpha + t\tilde{K}_i^\alpha=  \sum_{\beta=1}^N \left( \tilde{R}_{ij\beta}^\alpha + tQ_j^{\alpha\beta} \right)\left( \tilde{F}_j^\beta + t \tilde{K}_j^\beta \right)
\end{align}
This implies that $\left\{\left( \tilde{F}_i^1 +t \tilde{K}_i^1,..., \tilde{F}_i^N + t \tilde{K}_i^N \right)  \right\}$ defines an ideal sheaf on $ Y \times \textnormal{Spec}\left(\tilde{A} \right)$. On the other hand, we note that $ \phi_i\left( \overline{T}_{0i}^\alpha\right)=  \sum_{\beta=1}^N \bar{G}_i^{\alpha \beta} e_i^\beta$ and
\begin{align*}
\nabla_\mathcal{N}^0\left(-K_i^1,..., -K_i^N \right)\left(\overline{T}_{0i}^\alpha\right)&=\left\{ \overline{T}_{0i}^\alpha, \sum_{\beta=1}^N K_i^\beta e_i^\beta \right\}_\mathcal{N} = \sum_{\beta=1}^N \left( -\left[ \overline{T}_{0i}^\alpha, K_i^\beta \right]+ \sum_{\gamma=1}^N K_i^\gamma \bar{h}_{i\alpha\beta}^\gamma \right) e_i^\beta 
\end{align*}
Hence we have $\left[ \overline{T}_{0i}^\alpha , K_i^\beta \right]- \sum_{\gamma=1}^N K_i^\gamma \bar{h}_{i\alpha\beta}^\gamma + \bar{G}_i^{\alpha\beta}=0$, so that $\left[{T}_{0i}^\alpha, \tilde{K}_i^\beta \right]- \sum_{\gamma=1}^N \tilde{K}_i^\gamma h_{i\alpha\beta}^\gamma + {G}_i^{\alpha\beta} = \sum_{\gamma=1}^N f_i^\gamma P_i^\gamma$ for some $P_i^\gamma \in \Gamma\left( U_i, \mathcal{O}_Y \right)$. Then we have
\begin{align*}
&\left[ T_{0i}^\alpha, \tilde{F}_i^\beta\right] - \sum_{\gamma=1}^N \tilde{F}_i^\gamma \tilde{H}_{i\alpha\beta}^\gamma= t G_i^{\alpha\beta}=  -\left[ T_{0i}^\alpha, t \tilde{K}_i^\beta \right] +\sum_{\gamma=1}^N t \tilde{K}_i^\gamma \tilde{H}_{i\alpha\beta}^\gamma +\sum_{\gamma=1}^N \tilde{F}_i^\gamma tP_i^\gamma\\
&\Longrightarrow \left[ T_{0i}^\alpha, \tilde{F}_i^\beta+ t\tilde{K}_i^\beta \right] = \sum_{\gamma=1}^N \left(\tilde{F}_i^\gamma + t \tilde{K}_i^\gamma \right) \left( \tilde{H}_{i\alpha\beta}^\gamma + tP_i^\gamma    \right)
\end{align*}
This implies that $\left( \tilde{F}_i^1+ t\tilde{K}_i^1,..., \tilde{F}_i^N + t \tilde{K}_i^N \right)$ is a foliated ideal. Hence there is a lifting of $\eta$ to $\tilde{A}$. This completes the proof of Proposition \ref{fds7}.

\end{proof}

\begin{proposition}
Given a non-degenerate invariant closed nonsingular subvariety $X$ of a foliated nonsingular projective variety $\left(X, T_{\mathcal{F}_0} \right)$ with $T_{\mathcal{F}_0}$ locally free of rank $p$, the functor $\textnormal{FDef}_{X\subset \left( Y, T_{\mathcal{F}_0} \right)_{\textnormal{fixed}}}$ is pro-representable.
\end{proposition}

\begin{proof}
We check Schlessinger's criterions for $\textnormal{FDef}_{X \subset\left(Y, T_{\mathcal{F}_0} \right)_{\textnormal{fixed}}}$ (see \cite{Ser06} Theorem 2.3.2 p.56). Since $\textnormal{FDef}_{X \subset\left(Y, T_{\mathcal{F}_0} \right)_{\textnormal{fixed}}}(k)= X \subset\left(Y, T_{\mathcal{F}_0} \right)_{\textnormal{fixed}}$, $\left( \textnormal{H}_0\right)$ is satisfied. Let $\mathcal{U}=\left\{ U_i \right\}$ be an affine open covering of $Y$ and let $I_i=\left( f_i^1,..., f_i^N \right)$ be a foliated ideal of $\Gamma\left( U_i, \mathcal{O}_Y\right)$ defining $U_i\cap X$ such that $\left\{ f_i^1,..., f_i^N \right\}$ is a regular sequence. We keep the notations in subsection \ref{ai1}. Let $A'\to A$ in $\bold{Art}$ and $A''\to A$ be a small extension in $\bold{Art}$. Let $\mathcal{X}\subset\left( Y\times \textnormal{Spec}\left( A \right), T_{\mathcal{F}_0} \right)$ be an infinitesimal foliated deformation of $X$ in $\left( Y, T_{\mathcal{F}_0} \right)$ over $\textnormal{Spec}(A)$, and let $\mathcal{X}'\subset \left( Y \times \textnormal{Spec}\left( A'\right) \right)$ (resp. $\mathcal{X}''\subset \left( Y\times \textnormal{Spec}\left( A''\right), T_{\mathcal{F}_0} \right)$) be an infinitesimal foliated deformation of $X$ in $\left( Y, T_{\mathcal{F}_0} \right)$ over $A'$ (resp $A''$) which induces $\mathcal{X} \subset \left( Y \times \textnormal{Spec}(A), T_{\mathcal{F}_0}\right)$. We may assume that $\mathcal{X}\subset \left(Y\times \textnormal{Spec}(A), T_{\mathcal{F}_0} \right)$ is given by the following data: $\mathcal{I}_\mathcal{X}$ on $U_i$ is generated by a regular sequence $F_i^1,..., F_i^N\in \Gamma\left( U_i, \mathcal{O}_Y \right)\otimes A$ which induces $f_i^1,..., f_i^N$ such that $F_i'^\alpha= \sum_{\beta=1}^q S_{ij\beta}^\alpha F_j^\beta $ for some $S_{ij\beta}^\alpha\in \Gamma\left(U_i, \mathcal{O}_Y \right)\otimes A$ and $\left[ T_{0i}^\alpha, F_i^\beta \right]=\sum_{\gamma=1}^N F_i^\gamma H_{i\alpha\beta}^\gamma$ for some $H_{i\alpha\beta}^\gamma\in \Gamma\left( U_i, \mathcal{O}_Y \right)\otimes A$, and $\mathcal{I}_{\mathcal{X}'}$ on $U_i$ is generated by a regular sequence $F_i'^1,..., F_i'^N\in \Gamma\left( U_i, \mathcal{O}_Y \right)\otimes A'$ which induces $F_i^1,..., F_i^N$ such that $F_i'^\alpha= \sum_{\beta=1}^q S_{ij\beta}'^\alpha F_j'^\beta $ for some $S_{ij\beta}'^\alpha\in \Gamma\left(U_i, \mathcal{O}_Y \right)\otimes A'$ and $\left[ T_{0i}^\alpha, F_i'^\beta \right]=\sum_{\gamma=1}^N F_i'^\gamma H_{i\alpha\beta}'^\gamma $ for some $H_{i\alpha\beta}'^\gamma\in \Gamma\left( U_i, \mathcal{O}_Y \right)\otimes A'$. On the other hand, $\mathcal{I}_{\mathcal{X}''}$ on $U_i$ is generated by a regular sequence $F_i''^1,..., F_i''^N\in \Gamma\left( U_i, \mathcal{O}_Y \right)\otimes A''$ which induces $F_i^1,..., F_i^N$ such that $F_i''^\alpha= \sum_{\beta=1}^q S_{ij\beta}''^\alpha F_j''^\beta $ for some $S_{ij\beta}''^\alpha\in \Gamma\left(U_i, \mathcal{O}_Y \right)\otimes A''$ and $\left[ T_{0i}^\alpha, F_i''^\beta \right]=\sum_{\gamma=1}^N F_i''^\gamma H_{i\alpha\beta}'^\gamma $ for some $H_{i\alpha\beta}''^\gamma\in \Gamma\left( U_i, \mathcal{O}_Y \right)\otimes A''$. Then we have $\sum_{\beta=1}^N \left(\overline{S}_{ij\beta}'^\alpha - S_{ij\beta}^\alpha \right) F_j^\beta=0$ where $\overline{S}_{ij\beta}'^\alpha$ is the image of $S_{ij\beta}'^\alpha$ in $\Gamma\left(U_{ij}, \mathcal{O}_Y \right)\otimes A$. Then there exist a lifting $K_{ij\beta}'^\alpha$ of $\overline{S}_{ij\beta}'^\alpha - S_{ij\beta}^\alpha$ such that $\sum_{\beta=1}^N K_{ij\beta}'^\alpha F_j^\beta=0$. By replacing $S_{ij\beta}'^\alpha$ by $S_{ij\beta}'^\alpha- K_{ij\beta}'^\alpha$, we may assume that $S_{ij\beta}'^\alpha$ induces $S_{ij\beta}^\alpha$. On the other hand, since $\sum_{\gamma=1}^N F_i^\gamma \left( \overline{H}_{i\alpha\beta}'^\gamma - H_{i\alpha\beta}^\gamma \right)=0$ where $\overline{H}_{i\alpha\beta}'^\gamma$ is the image of $H_{i\alpha\beta}'^\gamma$ in $\Gamma\left( U_i, \mathcal{O}_Y \right)\otimes A$. there exists a lifting of $G_{i\alpha\beta}'^\gamma$ of $\overline{H}_{i\alpha\beta}'^\gamma - H_{i\alpha\beta}^\gamma$ such that $\sum_{\gamma=1}^N F_i'^\gamma G_{i\alpha\beta}'^\gamma=0$. By replacing $H_{i\alpha\beta}'^\gamma$ by $H_{i\alpha\beta}'^\gamma - G_{i\alpha\beta}'^\gamma$, we may assume that $H_{i\alpha\beta}'^\gamma$ induces $H_{i\alpha\beta}^\gamma$. Similarly we may assume that $S_{ij\beta}''^\alpha$ induces $S_{ij\beta}^\alpha$ and $H_{i\alpha\beta}''^\gamma$ induces $H_{i\alpha\beta}^\gamma$.  

Let $A^*= A'\times_A A''$. We set $F_i^{*\alpha}:=\left( F_i'^\alpha, F_i''^\alpha \right)\in \Gamma\left( U_i, \mathcal{O}_Y\right)\otimes A^*$ and $S_{ij\beta}^{* \alpha}:= \left( S_{ij\beta}'^\alpha, S_{ij\beta}''^\alpha \right)\in \Gamma\left( U_{ij}, \mathcal{O}_Y \right)\otimes A^*$ and $H_{i\alpha\beta}^{*\gamma}:=\left( H_{i\alpha\beta}'^\gamma, H_{i\alpha\beta}''^\gamma \right)\in \Gamma\left( U_i, \mathcal{O}_Y \right)\otimes A^*$. Then we have $F_i^{*\alpha}= \sum_{\beta=1}^N S_{ij\beta}^{*\alpha} F_j^{*\beta}$ and $\left[ T_{0i}^\alpha , F_i^{*\beta}\right]= \sum_{\gamma=1}^N F_i^{*\gamma} H_{i\alpha\beta}^{*\gamma}$, so that we have a deformation $\mathcal{X}^*\subset \left( Y\times \textnormal{Spec}\left( A^*\right), T_{\mathcal{F}_0} \right)$ of $X$ in $\left( Y, T_{\mathcal{F}_0}\right)$ over $A^*$ which induces $\mathcal{X}'\subset \left( Y\times \textnormal{Spec}\left( A' \right), T_{\mathcal{F}_0}\right) $ and $\mathcal{X}''\subset \left( Y\times \textnormal{Spec}\left( A'' \right), T_{\mathcal{F}_0}\right) $. Since $F_i^{*\alpha}$ is completely determined by $F_i'^\alpha$ and $F_i''^\alpha$ (we note that $\Gamma\left( U_i, \mathcal{O}_Y \right)\otimes A' \otimes A^*\cong \Gamma\left( U_i, \mathcal{O}_Y \right)\times_{\Gamma\left( U_i, \mathcal{O}_Y \right)\otimes A} \Gamma\left( U_i, \mathcal{O}_Y \right)\otimes A''$), we see that $\textnormal{FDef}_{X\subset \left( Y, T_{\mathcal{F}_0} \right)_{\textnormal{fixed}}}\left( A^* \right)\to \textnormal{FDef}_{X\subset \left( Y, T_{\mathcal{F}_0} \right)_{\textnormal{fixed}}}\left( A' \right) \times_{\textnormal{FDef}_{X\subset \left( Y, T_{\mathcal{F}_0} \right)_{\textnormal{fixed}}}\left( A \right)} \textnormal{FDef}_{X\subset \left( Y, T_{\mathcal{F}_0} \right)_{\textnormal{fixed}}}\left( A'' \right)$ is bijective. This implies that $\bar{\textnormal{H}}, \textnormal{H}_\epsilon, \textnormal{H}$ are satisfied, and $\textnormal{H}_f$ follows from Proposition \ref{fds7}. Hence $\textnormal{FDef}_{X \subset\left(Y, T_{\mathcal{F}_0} \right)_{\textnormal{fixed}}}$ is pro-representable.
\end{proof}

\subsection{Relationship between $\textnormal{FDef}_{X \subset \left(Y, T_{\mathcal{F}_0} \right)_{\textnormal{fixed}} }$ and $\textnormal{FDef}_{\left( X, T_{\mathcal{F}_{X_0}}\right)}$}\

Let $X$ be a non-degenerate invariant closed nonsingular subvariety $X$ of a foliated nonsingular variety $\left(Y, T_{\mathcal{F}_0} \right)$ with $T_{\mathcal{F}_0}$ locally free. Moreover we assume that $\left( X, T_{\mathcal{F}_{X_0}}\right)$ is a foliated nonsingular variety, in other words, $\textnormal{Sing}\left( \mathcal{F}_{X_0} \right)$ has codimension at least $2$ in $X$. Then we have a morphism of functors which sends infinitesimal deformation $\mathcal{X}\subset \left( Y\times \textnormal{Spec}(A), T_{\mathcal{F}_0} \right)$ over $A\in \bold{Art}$ to the underlying flat foliated deformation $\left( \mathcal{X}, T_{\mathcal{X}_{\mathcal{F}_0}}\right)$ over $A$ in the sens of Part II: 
\begin{align}
\Phi: \textnormal{FDef}_{X\subset (Y, T_{\mathcal{F}_0})_{\textnormal{fixed}}} \to \textnormal{FDef}_{\left(X, T_{\mathcal{F}_{X_0}} \right)}
\end{align}
where $\textnormal{FDef}_{\left( X, T_{\mathcal{F}_{X_0}}\right)}$ is the functor of Artin rings of flat foliated deformations of $\left( X, T_{\mathcal{F}_0}|_X \right)$ in terms of tangent sheaves in the sense of Part II. The relationship of two deformations functors is expressed by the following exact sequence of complexes of sheaves
{\Small{\begin{equation} \label{inn3}
\begin{CD}
@. \cdots @. \cdots @. \cdots \\
@. @AAA @AAA @AAA \\
0@>>> \mathscr{H}om_{\mathcal{O}_X}\left( \bigwedge^2 T_{\mathcal{F}_{X_0}}, \frac{T_X}{T_{\mathcal{F}_{X_0}}}  \right) @>>> \mathscr{H}om_{\mathcal{O}_X}\left( \bigwedge^2 T_{\mathcal{F}_{X_0}}, \frac{T_Y|_X}{T_{\mathcal{F}_{X_0}}} \right) @>>> \mathscr{H}om_{\mathcal{O}_X}\left( \bigwedge^2 T_{\mathcal{F}_{X_0}}, \mathcal{N}_{X/Y} \right) @>>> 0 \\
@. @AAA @AAA @AAA \\
0 @>>> \mathscr{H}om_{\mathcal{O}_X}\left( T_{\mathcal{F}_{X_0}}, \frac{T_X}{T_{\mathcal{F}_{X_0}}} \right) @>>> \mathscr{H}om_{\mathcal{O}_X}\left( T_{\mathcal{F}_{X_0}}, \frac{T_Y|_X}{ T_{\mathcal{F}_{X_0}} } \right) @>>> \mathscr{H}om_{\mathcal{O}_X}\left(T_{\mathcal{F}_{X_0}}, \mathcal{N}_{X/Y} \right) @>>> 0 \\
@. @AAA @AAA @AAA \\
0@>>> T_X @>>> T_Y|_X @>(-)\cdot >> \mathcal{N}_{X/Y} @>>> 0
\end{CD}
\end{equation}}}
We will denote the middle complex of sheaves by $T_Y|_X^\bullet$ and denote $i$-cohomology group by $\mathbb{H}^i\left( X, T_{Y}|_X^\bullet \right)$. Then we have the long exact sequence 
\begin{align}\label{ivs5}
0\to \mathbb{H}^0 \left(X, T_{\mathcal{F}_{X_0}}^\bullet \right)\to \mathbb{H}^0&\left(X, T_Y|_X^\bullet \right) \to \mathbb{H}^0\left(X, \mathcal{N}_{X/Y}^\bullet \right) \xrightarrow{\delta_0} \mathbb{H}^1\left( X, T_{\mathcal{F}_{X_0}}^\bullet \right)\\
& \to \mathbb{H}^1\left( X, T_Y|_X^\bullet \right) \to \mathbb{H}^1\left( X, \mathcal{N}_{X/Y}^\bullet  \right) \xrightarrow{\delta_1} \mathbb{H}^2\left(X, T_{\mathcal{F}_{X_0}}^\bullet \right) \to \mathbb{H}^2\left(X, T_Y|_X^\bullet \right)\to \cdots    \notag
\end{align}

We will describe the morphism of first-order deformations and obstruction map between two functors $\textnormal{FDef}_{X \subset \left( Y, T_{\mathcal{F}_0} \right)_{\textnormal{fixed}}}$ and $\textnormal{FDef}_{\left( X, T_{\mathcal{F}_{X_0}}\right)}$.

\begin{proposition}[compare \cite{Ser06} Proposition 3.2.9 p.132 and \cite{Har10} Proposition 20.2 p.132] \label{inn5}
Let $X$ be a non-degenerate invariant closed nonsingular subvariety of a foliated nonsingular projective variety $\left( Y, T_{\mathcal{F}_0} \right)$ with $T_{\mathcal{F}_0}$ locally free such that $\textnormal{Sing}\left( T_{\mathcal{F}_{X_0}} \right)$ has codimension at least $2$ in $X$. Then
\begin{enumerate}
\item $d\Phi: \mathbb{H}^0\left( X, \mathcal{N}_{X/Y}^\bullet \right)\to \mathbb{H}^1\left( X, T_{\mathcal{F}_{X_0}}^\bullet \right)$ is given by $\delta_0$ in $\textnormal{(\ref{ivs5})}$..
\item An obstruction map $\mathbb{H}^2\left( X, \mathcal{N}_{X/Y}^\bullet  \right)\to \mathbb{H}^2\left( X, T_{\mathcal{F}_{X_0}}^\bullet \right)$ for the functor $\Phi$ is given by $\delta_1$ in $\textnormal{(\ref{ivs5})}$.
\item If $\mathbb{H}^1\left( X, T_Y|_X^\bullet \right)=0$, the morphism $\Phi$ is smooth.
\item If $X$ is unobstructed in $\left( Y, T_{\mathcal{F}_0} \right)$ and $\delta_0$ is surjective, then $\Phi$ is smooth. In particular, $\left( X, T_{\mathcal{F}_{X_0}} \right)$ is unobstructed as an abstract foliated nonsingular variety.
\end{enumerate}
\end{proposition}

\begin{proof}

Let $\mathcal{X} \subset \left( Y \times \textnormal{Spec}\left(k[\epsilon] \right), T_{\mathcal{F}_0} \right)$ be a first-order foliated deformation of $X$ in $\left(Y, T_{\mathcal{F}_0} \right)$ represented by $\left\{ \left(  \bar{g}_i^1,..., \bar{g}_i^N \right) \right\}\in \mathbb{H}^0\left( X, \mathcal{N}_{X/Y}^\bullet \right)$ as in the proof of Proposition \ref{fds7}. We keep the notations in subsection \ref{ai1} and the proof of Proposition \ref{fds7}. From the exact sequence $0\to I_i/I_i^2 \to \Omega_{\Gamma\left(U_i, \mathcal{O}_Y \right)}^1\otimes \Gamma\left( U_i, \mathcal{O}_Y\right)/I_i \to \Omega_{\Gamma\left(U_i\cap X, \mathcal{O}_X\right)}^1 \to 0$, we have the surjection $\textnormal{Hom}_{\mathcal{O}_{\Gamma\left( U_i, \mathcal{O}_Y\right)}}\left( \Omega_{\Gamma\left( U_i, \mathcal{O}_Y \right)}^1, \Gamma\left(U_i\cap X, \mathcal{O}_X \right) \right)\to \textnormal{Hom}_{\Gamma\left(U_i\cap X, \mathcal{O}_X \right)}\left(I_i/I_i^2, \Gamma\left( U_i\cap X, \mathcal{O}_X \right) \right)$. So there exist $p_i\in \Gamma\left( U_i, T_Y \right)$ such that $\overline{\left[ p_i, f_i^\alpha\right]}= \bar{g}_i^\alpha$ where $\overline{\left[ p_i, f_i^\alpha \right]}$ is the image of $\left[p_i, f_i^\alpha \right]$ in $\Gamma\left( U_i\cap X, \mathcal{O}_X \right)$. Then $\overline{\left[ p_i- p_j, f_i^\alpha \right]}=\overline{\left[ p_i, f_i^\alpha \right] }- \overline{\left[ p_j, \sum_{\beta=1}^N s_{ij\beta}^\alpha f_j^\beta \right]}=\bar{g}_i^\alpha- \sum_{\beta=1}^N \bar{s}_{ij\beta}^\alpha \bar{g}_j^\alpha=0$. This implies that the restriction of $p_j-p_i \in \Gamma\left( U_{ij}, T_Y \right)$ to $X$ defines an element $p_{ij} \in \Gamma\left( U_{ij}\cap X , T_X \right)$. On the other hand, $\overline{\left[\left[ p_i, T_{0i}^\alpha \right], f_i^\beta \right]}= \overline{\left[ p_i, \left[ T_{0i}^\alpha, f_i^\beta \right] \right] - \left[ T_{0i}^\alpha, \left[ p_i, f_i^\beta \right] \right]}=\overline{\left[ p_i, \sum_{\gamma=1}^N f_i^\gamma h_{i\alpha\beta}^\gamma \right]}- \left[\overline{T}_{0i}^\alpha, \bar{g}_i^\beta \right]=\sum_{\gamma=1}^N \bar{g}_i^\gamma \bar{h}_{i\alpha\beta}^\gamma- \left[ \bar{T}_{0i}^\alpha, \bar{g}_i^\beta \right]=0$. This implies that the restriction $\left[ p, T_{0i}^\alpha \right]|_X \in \Gamma\left( U_i, T_X \right)$. Then we define an element $V_i'\in \Gamma\left(U_i\cap X, \mathscr{H}om_{\mathcal{O}_X}\left( T_{\mathcal{F}_{X_0}}, \frac{T_X}{T_{\mathcal{F}_{X_0}}} \right) \right)$ in the following way:
\begin{align*}
V_i': \Gamma\left(U_i\cap X, T_{\mathcal{F}_{X_0}} \right) &\to \Gamma\left( U_i\cap X, \frac{T_X}{T_{\mathcal{F}_{X_0}}} \right) \\
 \overline{T}_{0i}^\alpha &\mapsto -\overline{\left[  p_i ,  T_{0i}^\alpha \right]|_X}\\
\end{align*}
where $\overline{\left[ p, T_{0i}^\alpha \right]|_X}$ is the image of $\left[ p, T_{0i}^\alpha \right]|_X$ under the natural map $\Gamma\left( U_i \cap X, T_X \right)\to \Gamma\left( U_i\cap X, \frac{T_X}{T_{\mathcal{F}_{X_0}}} \right)$, and then linearly extends to $\Gamma\left( U_i \cap X, T_{\mathcal{F}_{X_0}} \right)$. Then $\left(\left\{ V_i'\right\}, \left\{ p_{ij}\right\}\right)$ defines an element of $\mathbb{H}^1\left( X, T_{\mathcal{F}_{X_0}}^\bullet \right)$, and $\left\{\left(\bar{g}_i^1,..., \bar{g}_i^N \right)\right\}$ is mapped to $\left\{ \left\{ V_i' \right\}, \left\{ p_{ij}\right\} \right\}$ under the map $\delta_0$ in $\textnormal{(\ref{ivs5})}$.

On the other hand, let us consider the underlying first-order foliated deformation of $\left(X, T_{\mathcal{F}_{X_0}} \right)$ determined by $ \mathcal{X} \subset \left( Y \times \textnormal{Spec}\left( k[\epsilon] \right) , T_{\mathcal{F}_0} \right)$. We have to show that $\left( \left\{ V_i' \right\}, \left\{ p_{ij}\right\} \right)$ corresponds to the underlying first-order foliated deformation of $\left(X, T_{\mathcal{F}_{X_0}} \right)$. In fact, we note that we have an isomorphism
\begin{align}\label{inn1}
\Gamma\left( U_i\cap X, \mathcal{O}_X \right)\otimes k[\epsilon] = \frac{ \Gamma\left(U_i, \mathcal{O}_Y\right)}{ \left( f_i^1,..., f_i^N \right)}\otimes k[\epsilon] &\xrightarrow{\textnormal{Id}+ \epsilon p_i} \frac{\Gamma\left(U_i, Y \right)\otimes k[\epsilon]}{\left(f_i^1 + \epsilon g_i, ..., f_i^N + \epsilon g_i^N \right)} \\
 \bar{a}_i + \epsilon \bar{b}_i &\mapsto \overline{\overline{a_i + \epsilon b_i + \epsilon \left[ p_i, a_i \right]}} \notag
\end{align}
This is well-defined. In fact, first we note that $\left[ p_i, f_i^\gamma\right]= g_i^\gamma + \sum_{\delta=1}^N L_i^\delta f_i^\delta$ for some $L_i^\delta\in \Gamma\left( U_i, \mathcal{O}_Y \right)$. If $a_i-a_i' ,b_i-b_i'\in \left(f_i^1,..., f_i^N \right)$, i.e. $a_i-a_i'\in \sum_{\gamma=1}^N A_i^\gamma f_i^\gamma$ for some $A_i^\gamma\in \Gamma\left( U_i, \mathcal{O}_Y \right)$ and $b_i-b_i'=\sum_{\gamma=1}^N B_i^\gamma f_i^\gamma$ for some $B_i^\gamma\in \Gamma\left( U_i, \mathcal{O}_Y \right)$, then $(a_i- a_i')+ \epsilon (b_i-b_i') + \epsilon \left[ p_i, a_i-a_i'\right]=\sum_{\gamma=1}^N \left( A_i^\gamma + \epsilon B_i^\gamma \right)f_i^\gamma +\sum_{\gamma=1}^N \epsilon \left[ p_i, A_i^\gamma \right]f_i^\gamma +  \sum_{\gamma=1}^N \epsilon A_i^\gamma\left( g_i^\gamma + \sum_{\delta=1}^N L_{i\gamma}^\delta f_i^\delta\right) = \sum_{\gamma=1}^N\left(A_i^\gamma + \epsilon \left(B_i^\gamma +\left[ p_i, A_i^\gamma \right]+\sum_{\delta=1}^N A_i^\delta L_{i\delta}^\gamma  \right)\right)\left( f_i^\gamma + \epsilon g_i^\gamma  \right)$. The inverse map is defined by
\begin{align*}
 \frac{\Gamma\left(U_i, Y \right)\otimes k[\epsilon]}{\left(f_i^1 + \epsilon g_i, ..., f_i^N + \epsilon g_i^N \right)} &\xrightarrow{\textnormal{Id} - \epsilon p_i}  \frac{ \Gamma\left(U_i, \mathcal{O}_Y\right)}{ \left( f_i^1,..., f_i^N \right)}\otimes k[\epsilon]\\
 \overline{\overline{a_i + \epsilon b_i}} &\mapsto \bar{a}_i + \epsilon \overline{ \left(b_i - \left[ p_i, a_i \right] \right)}
\end{align*}
This is also well-defined. In fact, if $(a_i-a_i')+\epsilon (b_i-b_i')=\sum_{\gamma=1}^N \left(A_i^\gamma + \epsilon B_i^\gamma\right) \left(f_i^\gamma + \epsilon g_i^\gamma \right)=\sum_{\gamma=1}^N A_i^\gamma f_i^\gamma + \epsilon \sum_{\gamma=1}^N\left( B_i^\gamma f_i^\gamma+ A_i^\gamma \left(\left[ p_i, f_i^\gamma \right] - \sum_{\delta=1}^N L_i^\delta f_i^\delta \right)\right)$, then $\bar{a}_i= \bar{a}_i'$, and $\overline{b_i- b_i'}=\overline{\left[ p_i,a_i- a_i'\right]}$. Then $\textnormal{(\ref{inn1})}$ induces
\begin{align*}
\Gamma\left( U_{ji}\cap X, \mathcal{O}_X\right)\otimes k[\epsilon] &\to \Gamma\left( U_{ij}\cap X, \mathcal{O}_X \right) \otimes k[\epsilon] \\
\bar{a}+ \epsilon \bar{b} & \mapsto \overline{ a+ \epsilon b + \epsilon \left[ p_j, a\right] - \epsilon \left[ p_i, a \right] } = \overline{ a+ \epsilon b + \epsilon \left[ p_j - p_i , a +\epsilon b  \right] }=\left(\textnormal{Id} + \epsilon p_{ij} \right)\left( \bar{a} + \epsilon \bar{b} \right)
\end{align*}

We note that we have an isomorphism
\begin{align*}
\Gamma\left( U_i\cap X, T_X \right)\otimes k[\epsilon] &\xrightarrow{\cong} \Gamma\left(U_i\cap X, T_{\mathcal{X}/k[\epsilon]} \right) \subset \Gamma\left(U_i\cap X, T_Y|_X \right)\otimes k[\epsilon]\\
\overline{V}_i +\epsilon \overline{W}_i &\mapsto \overline{V}_i +\epsilon \overline{W}_i + \epsilon \left[ p_i, V_i \right]|_X
\end{align*}
Then $\overline{T}_{0i}^\alpha \in  \Gamma\left( U_i \cap X, T_{\mathcal{X}/k[\epsilon]}\right) \subset \Gamma\left( U_i\cap X, T_Y|_X \right)$ corresponds to $\overline{T}_{0i}^\alpha - \epsilon \left[ p_i, T_{0i}^\alpha \right] |_X \in \Gamma\left( U_i \cap X, T_X \right)\otimes k[\epsilon]$. This implies that $\left( \left\{ V_i'\right\}, \left\{ p_{ij}\right\}  \right)$ corresponds to $\left( \mathcal{X}, T_{\mathcal{F}_{_0}}|_{\mathcal{X}}\right)$ as in Part II.

Next we describe the obstruction map for $\textnormal{FDef}_{X \subset \left( Y, T_{\mathcal{F}_0}\right)_{\textnormal{fixed}} } \to \textnormal{FDef}_{\left( X, T_{\mathcal{F}_{X_0}}\right) }$. We recall from the proof of Proposition \ref{fds7} that $\left(\left\{ \phi_i \right\}, \left\{\left( -\bar{B}_{ij}^1,..., -B_{ij}^N  \right) \right\} \right)\in \mathbb{H}^1\left( X, \mathcal{N}_{X/Y}^\bullet \right)$ defines an obstruction of lifting to $\tilde{A}$. We note that there exists $p_{ij}\in \Gamma\left(U_{ij}, T_Y \right)$ such that $\overline{\left[ p_{ij}, f_i^\alpha \right]}= \bar{B}_{ij}^\alpha$. Then we note that
\begin{align*}
\overline{\left[ p_{ij}- p_{ik} + p_{jk}, f_i^\alpha \right]} = \bar{B}_{ij}^\alpha - \bar{B}_{ik}^\alpha + \overline{ \left[ p_{jk}, \sum_{\beta=1}^N s_{ij\beta}^\alpha f_j^\beta \right] } = \bar{B}_{ij}^\alpha - \bar{B}_{ik}^\alpha + \sum_{\beta=1}^N  \bar{s}_{ij\beta}^\alpha \bar{B}_{jk}^\beta = 0
\end{align*}
This implies that the restriction of $p_{ij}- p_{ik} + p_{jk}$ to $X$ defines an element $g_{ijk}\in \Gamma\left(U_{ijk}, T_X \right)$.

W note that there exists $Q_i^\alpha\in \Gamma\left( U_i, T_Y \right)$ such that $ \bar{G}_i^{\alpha \beta}=\overline{\left[ Q_i^\alpha, f_i^\beta \right]}$. Then we note that

\begin{align*}
\overline{ \left[ Q_i^\alpha- \sum_{\beta=1}^p r_{0ij}^{\alpha\beta} Q_j^\beta + \left[ p_{ij}, T_{0i}^\alpha \right] , f_i^\delta \right] } =  \bar{G}_i^{\alpha \delta} - \sum_{\beta=1}^p\sum_{\eta=1}^N \bar{r}_{0ij}^{\alpha\beta} \bar{s}_{ij\eta}^\delta \bar{G}_j^{\beta \eta} + \overline{ \sum_{\gamma=1}^N \left[ p_{ij}, f_i^\gamma h_{i\alpha \delta}^\gamma \right]  } - \left[ \overline{T}_{0i}^\alpha,  \overline{B}_{ij}^\delta \right] = 0
\end{align*}
This implies that the restriction of $Q_i^\alpha- \sum_{\beta=1}^p r_{0ij}^{\alpha\beta} Q_j^\beta + \left[ p_{ij}, T_{0i}^\alpha \right]$ to $X$ defines an element $V_{ij}^\alpha \in \Gamma\left( U_{ij}\cap X , T_X \right)$. We define an element $V_{ij} \in \Gamma\left( U_{ij}\cap X, \mathscr{H}om_{\mathcal{O}_X}\left( T_{\mathcal{F}_{X_0}}, \frac{T_X}{T_{\mathcal{F}_{X_0}}} \right) \right)$ in the following way:
\begin{align*}
V_{ij}: \Gamma\left( U_{ij}\cap X, T_{\mathcal{F}_{X_0}} \right) &\to \Gamma\left( U_{ij}\cap X, \frac{T_X}{T_{\mathcal{F}_{X_0}}} \right)\\
\overline{T}_{0i}^\alpha &\mapsto \overline{V_{ij}^\alpha}
\end{align*}
and then linearly extends to $\Gamma\left( U_{ij}\cap X, T_{\mathcal{F}_{X_0}} \right)$. On the other hand, let us note that
\begin{align*}
&\overline{\left[ \left[T_{0i}^\alpha,  Q_i^{\beta} \right] - \left[ T_{0i}^\beta, Q_i^\alpha \right] - \sum_{\gamma=1}^p g_{0i\alpha\beta}^\gamma Q_i^\gamma, f_i^\delta \right]} \\
& = \overline{ \left[ T_{0i}^\alpha, \left[ Q_i^\beta, f_i^\delta \right] \right]}- \overline{\left[ Q_i^\beta, \left[ T_{0i}^\alpha, f_i^\delta \right]  \right]} - \overline{\left[ T_{0i}^\beta, \left[ Q_i^\alpha, f_i^\delta \right] \right]} + \overline{ \left[ Q_i^\alpha, \left[ T_{0i}^\beta, f_i^\delta \right] \right]} - \sum_{\gamma=1}^p \bar{g}_{0i\alpha\beta}^\gamma \overline{\left[ Q_i^\gamma, f_i^\delta \right]} \\
&= \left[ \overline{T}_{0i}^\alpha,  \bar{G}_i^{\beta \delta} \right] - \sum_{\gamma=1}^N \overline{\left[ Q_i^\beta, f_i^\gamma h_{i\alpha \delta}^\gamma \right]} - \left[ \overline{T}_{0i}^\beta,  \bar{G}_i^{\alpha \delta} \right] + \sum_{\gamma=1}^N \overline{\left[ Q_i^\alpha, f_i^\gamma h_{i\beta \delta}^\gamma \right]} - \sum_{\gamma=1}^p \bar{g}_{0i\alpha\beta}^\gamma \bar{G}_i^{\gamma \delta} = 0
\end{align*}
This implies that the restriction of $\left[T_{0i}^\alpha,  Q_i^{\beta} \right] - \left[ T_{0i}^\beta, Q_i^\alpha \right] - \sum_{\gamma=1}^p g_{0i\alpha\beta}^\gamma Q_i^\gamma$ to $X$ defines an element $R_i^{\alpha\beta}\in \Gamma\left( U_i\cap X, T_X \right)$. Let us define $R_i\in \Gamma\left( U_i\cap X, \mathscr{H}om_{\mathcal{O}_X}\left( \bigwedge^2 T_{\mathcal{F}_{X_0}}, \frac{T_X}{T_{\mathcal{F}_{X_0}}} \right) \right)$ in the following way:
\begin{align*}
R_i : \Gamma\left( U_i\cap X, \bigwedge^2 T_{\mathcal{F}_{X_0}} \right) &\to \Gamma\left( U_i\cap X, \frac{T_X}{T_{\mathcal{F}_{X_0}}} \right)\\
 \overline{T}_{0i}^\alpha \wedge \overline{T}_{0i}^\beta &\mapsto \overline{ R_i^{\alpha\beta} }
\end{align*}
and then linearly extends to $\Gamma\left( U_i \cap X, \bigwedge^2 T_{\mathcal{F}_{X_0}} \right)$. Then $\left( \left\{ - R_i \right\}, \left\{ V_{ij} \right\}, \left\{  g_{ijk} \right\} \right)$ defines an element of $\mathbb{H}^2\left( X, T_{\mathcal{F}_{X_0}}^\bullet \right)$, and $\left( \left\{ \phi_i \right\}, \left\{\left( - \bar{B}_{ij}^1,..., - \bar{B}_{ij}^N \right) \right\}\right)$ is mapped to $\left( \left\{ -R_i \right\}, \left\{ V_{ij} \right\}, \left\{ g_{ijk} \right\} \right)$ under the map $\delta_1$ in $\textnormal{(\ref{ivs5})}$.

Let $e:0\to (t) \to \tilde{A} \to A \to 0$ be a small extension in $\bold{Art}$ and  $\mathcal{X}\subset \left( Y\times \textnormal{Spec}\left( A \right), T_{\mathcal{F}_0} \right)$ be a foliated deformation of $X$ in $\left(Y, T_{\mathcal{F}_0} \right)$ over $A$. We keep the notations in the proof of Proposition \ref{fds7}. Then we have a commutative diagram
\begin{center}
$\begin{CD}
\frac{\Gamma\left( U_j, \mathcal{O}_Y \right)\otimes A}{\left( F_j^1,..., F_j^N\right)}= \Gamma\left(U_j\cap X, \mathcal{O}_{\mathcal{X}} \right)@>u_j>\cong> \Gamma\left(U_j\cap X, \mathcal{O}_X \right)\otimes A=\frac{\Gamma\left( U_j, \mathcal{O}_Y\right)}{\left(f_j^1,..., f_j^N  \right)}\otimes A \\
@V\textnormal{Id} V\cong V @VVf_{ij}:=u_i  \circ u_j^{-1} V\\
 \frac{\Gamma\left( U_i, \mathcal{O}_Y \right)\otimes A}{\left( F_i^1,..., F_i^N\right)}= \Gamma\left(U_i\cap X, \mathcal{O}_\mathcal{X}\right) @>u_i >\cong > \Gamma\left( U_i\cap X, \mathcal{O}_X\right)\otimes A =\frac{\Gamma\left( U_i, \mathcal{O}_Y\right)}{\left(f_i^1,..., f_i^N  \right)}\otimes A 
\end{CD}$
\end{center}
Let $\theta_i: \left(U_i\cap X \right)\times \textnormal{Spec}\left( A\right)\to \mathcal{X}|_{U_i\cap X}$ be a morphism over $A$ corresponding to $u_j$. Then $\theta_i^* \widehat{T}_{0i}^1,..., \theta_i^* \widehat{T}_{0i}^p$ generates $\theta_i^* \left( T_{\mathcal{F}_0}|_\mathcal{X}\right)$ where $\widehat{T}_{0i}^\alpha$ is the restriction of $T_{0i}^\alpha=T_{0i}^\alpha\otimes 1\in \Gamma\left( U_i, T_{\mathcal{F}_0}\right)\otimes A $ to $\mathcal{X}$. Let $\theta_{ij}:\left( U_i\cap X\right)\times \textnormal{Spec}(A)\to \left(U_j\cap X \right)\times \textnormal{Spec}(A)$ be a morphism corresponding to $f_{ij}=u_i\circ u_j^{-1}$. Then from $T_{0i}^\alpha = \sum_{\beta=1}^p r_{0ij}^{\alpha\beta} T_{0j}^\beta$, we have $\widehat{T}_{0i}^\alpha = \sum_{\beta=1}^p \widehat{r}_{0ij}^{\alpha\beta} \widehat{T}_{0j}^\beta$, where $\widehat{r}_{0ij}^{\alpha\beta}$ is the restriction of $r_{0ij}^{\alpha\beta}:=r_{0ij}^{\alpha\beta} \otimes 1$ to $\mathcal{X}$, so that
\begin{align*}
\theta_{ji}^*\left( \theta_i^* \widehat{T}_{0i}^\alpha \right) = \sum_{\beta=1}^p u_j\left( \widehat{r}_{0ij}^{\alpha\beta}\right) \cdot \theta_j^* \widehat{T}_{0j}^\beta
\end{align*}
and from $\left[ T_{0i}^\alpha, T_{0i}^\beta \right]= \sum_{\gamma=1}^p g_{0i\alpha\beta}^\gamma T_{0i}^\gamma$, we have $\left[ \widehat{T}_{0i}^\alpha, \widehat{T}_{0i}^\beta \right]= \sum_{\gamma=1}^p \widehat{g}_{0i\alpha\beta}^\gamma \widehat{T}_{0i}^\gamma$, where $\widehat{g}_{0i\alpha\beta}^\gamma$ is the restriction of $g_{0i\alpha\beta}^\gamma:=g_{0i\alpha\beta}^\gamma \otimes 1$ to $\mathcal{X}$, so that
\begin{align*}
\left[ \theta_i^* \widehat{T}_{0i}^\alpha, \theta_i^* \widehat{T}_{0i}^\beta \right]= \sum_{\gamma=1}^p u_i\left(\widehat{g}_{0i\alpha\beta}^\gamma \right) \theta_i^* \widehat{T}_{0i}^\gamma
\end{align*}

We note that an isomorphism $\Gamma\left(U_i, \mathcal{O}_Y \right)\otimes \tilde{A} \xrightarrow{\textnormal{Id}- t p_{ij}} \Gamma\left(U_j, \mathcal{O}_Y\right)\otimes \tilde{A}$ on $U_{ij}$ induces an isomorphism
\begin{align*}
\frac{\Gamma\left( U_i, Y\right)\otimes \tilde{A}}{\left( \tilde{F}_i^1,..., \tilde{F}_i^N \right)} \xrightarrow{\textnormal{Id} - t p_{ij}} \frac{\Gamma\left( U_j, Y\right)\otimes \tilde{A}}{\left( \tilde{F}_j^1,..., \tilde{F}_j^N \right) }\\
\end{align*}

In fact, we note that since $\left[ p_{ij}, f_i^\alpha \right]- B_{ij}^\alpha = \sum_{\beta=1}^N D_{ij}^\beta f_j^\beta$ for some $D_{ij}^\beta\in \Gamma\left(U_{ij}, \mathcal{O}_Y \right)$, we have
{\small{\begin{align*}
\left( \textnormal{Id}- t p_{ij} \right)\left(\tilde{F}_i^\alpha \right) &=\tilde{F}_i^\alpha - t \left[ p_{ij}, f_i^\alpha \right] = \sum_{\beta=1}^N \tilde{R}_{ij\beta}^\alpha \tilde{F}_j^\beta + t B_{ij}^\alpha -t\left[ p_{ij}, f_i^\alpha \right] = \sum_{\beta=1}^N \tilde{R}_{ij\beta}^\alpha \tilde{F}_j^\beta - \sum_{\beta=1}^N t D_{ij}^\beta f_j^\beta = \sum_{\beta=1}^N \left(\tilde{R}_{ij\beta}^\alpha - t D_{ij}^\beta \right) \tilde{F}_j^\beta
\end{align*}}}

We choose a lifting $\tilde{u}_i$ of $u_i$ and a lifting of $\tilde{u}_j$ of $u_j$, and choose a lifting $\tilde{f}_{ij}:= \tilde{u}_i^{-1} \circ \left( \textnormal{Id} + t p_{ij} \right) \circ \tilde{u}_j $ of $f_{ij}$ in a way that the following diagram commutes
\begin{center}
$\begin{CD}
\frac{\Gamma\left( U_j, \mathcal{O}_Y \right)\otimes \tilde{A}}{\left( \tilde{F}_j^1,..., \tilde{F}_j^N\right)}@> \tilde{u}_j>\cong> \Gamma\left(U_j\cap X, \mathcal{O}_X \right)\otimes \tilde{A}=\frac{\Gamma\left( U_j, \mathcal{O}_Y\right)}{\left(f_j^1,..., f_j^N  \right)}\otimes A \\
@V\textnormal{Id}+ t p_{ij} V\cong V @V\cong V\tilde{f}_{ij}:=\tilde{u}_i \circ \left( \textnormal{Id} + t p_{ij} \right)\circ \tilde{u}_j^{-1} V\\
\frac{\Gamma\left( U_i, \mathcal{O}_Y \right)\otimes \tilde{A}}{\left( \tilde{F}_i^1,..., \tilde{F}_i^N\right)} @>\tilde{u}_i > \cong > \Gamma\left( U_i\cap X, \mathcal{O}_X\right)\otimes \tilde{A} =\frac{\Gamma\left( U_i, \mathcal{O}_Y\right)}{\left(f_i^1,..., f_i^N  \right)}\otimes \tilde{A} 
\end{CD}$
\end{center}
Let $\tilde{\theta}_i:\left( U_i\cap X\right) \times \textnormal{Spec}\left( \tilde{A} \right) \to \textnormal{Spec}\left( \frac{\Gamma\left(U_j,\mathcal{O}_Y\right)\otimes \tilde{A}}{\left(\tilde{F}_i^1,..., \tilde{F}_i^N \right)} \right)$ be a morphism corresponding to $\tilde{u}_i$. We note that $T_{0i}^\alpha - t Q_i^\alpha \in \Gamma\left( U_i, T_ Y \right)\otimes \tilde{A}$ is invariant with respect to $\left( \tilde{F}_i^1,..., \tilde{F}_i^N \right)$. In fact, since $G_i^{\alpha\beta}= \left[ Q_i^\alpha, f_i^\beta \right] + \sum_{\gamma=1}^N f_i^\gamma E_i^\gamma$ for some $E_i^\gamma\in \Gamma\left( U_i, \mathcal{O}_Y \right)$, we see that
\begin{align*}
\left[ T_{0i}^\alpha - t Q_i^\alpha, \tilde{F}_i^\beta \right] = \sum_{\gamma=1}^N \tilde{F}_i^\gamma \tilde{H}_{i\alpha\beta}^\gamma + t G_i^{\alpha\beta} - t \left[ Q_i^\beta, f_i^\beta \right] = \sum_{\gamma=1}^N \tilde{F}_i^\gamma \tilde{H}_{i\alpha\beta}^\gamma +t \sum_{\beta=1}^N E_i^\gamma f_i^\gamma = \sum_{\gamma=1}^N \tilde{F}_i^\gamma \left( \tilde{H}_{i\alpha\beta}^\gamma + t E_i^\gamma \right)
\end{align*}
Hence $T_{0i}^\alpha - t Q_i^\alpha$ defines an element $\overline{\overline{T_{0i}^\alpha - t Q_i^\alpha}}\in \Gamma\left(U_i\cap X,  T_{\textnormal{Spec}\left(\frac{\Gamma\left(U_i, \mathcal{O}_Y \right) \otimes \tilde{A}}{\left( \tilde{F}_i^1,... , \tilde{F}_i^N \right)} \right)}\right)$. Then $\tilde{\theta}_i^*\left( \overline{\overline{T_{0i}^\alpha - t Q_i^\alpha}} \right)$ defines an element in $\Gamma\left( U_i\cap X, T_X \right)\otimes \tilde{A}$ which is a lifting of $\theta_i^* \widehat{T}_{0i}^\alpha$. Let us denote by $\overline{\overline{r}}_{0ij}$ the image of $r_{0ij}^{\alpha\beta}:=r_{0ij}^{\alpha\beta}\otimes 1\in \Gamma\left( U_{ij}, \mathcal{O}_Y \right)\otimes \tilde{A}$ in $\frac{\Gamma\left( U_{ij}, \mathcal{O}_Y\right)\otimes \tilde{A}}{\left( \tilde{F}_j^1,..., \tilde{F}_j^N \right)}$. Then $\tilde{u}_j\left( \overline{\overline{r}}_{0ij}^{\alpha\beta} \right)$ is a lifting of $u_j\left( \widehat{r}_{0ij}^{\alpha\beta} \right)$. We denote by $\overline{\overline{g}}_{0i\alpha\beta}^\gamma$ the image of $g_{0i\alpha\beta}^\gamma: = g_{0i\alpha\beta}^\gamma \otimes 1 \in \Gamma\left( U_i, \mathcal{O}_Y \right)\otimes \tilde{A}$ in $\frac{\Gamma\left( U_i, \mathcal{O}_Y \right)\otimes \tilde{A} }{\left( \tilde{F}_i^1,...,\tilde{F}_i^N \right)}$. Then $\tilde{u}_i\left( \overline{\overline{g}}_{0i\alpha\beta}^\gamma \right)$ is a lifting of $u_i\left( \widehat{g}_{0i\alpha\beta}^\gamma \right) $.

We note that 
\begin{align*}
\tilde{f}_{ij}\circ \tilde{f}_{jk}\circ \tilde{f}_{ki} &=\left(  \tilde{u}_i\circ \left(\textnormal{Id}+ t p_{ij} \right)\circ \tilde{u}_j^{-1} \right)\circ \left(  \tilde{u}_j\circ \left(\textnormal{Id}+ t p_{jk} \right)\circ \tilde{u}_k^{-1} \right)\circ \left( \tilde{u}_k\circ \left(\textnormal{Id}+ t p_{ki} \right)\circ \tilde{u}_i \right)\\
& = \tilde{u}_i\circ \left( \textnormal{Id}+ t \left( p_{ij} - p_{ik} + p_{jk} \right) \right)\circ \tilde{u}_i^{-1} = \textnormal{Id} + t g_{ijk}
\end{align*}

Since $\tilde{f}_{ji}= \tilde{u}_j\circ \left(\textnormal{Id}- tp_{ij} \right)\circ \tilde{u}_i^{-1}$, we have $\tilde{\theta}_{ji}= \tilde{\theta}_i^{-1} \circ \rho_{ij} \circ \tilde{\theta}_j$ where $\rho_{ij}:\textnormal{Spec}\left( \frac{\Gamma\left(U_j, \mathcal{O}_Y \right)\otimes \tilde{A}}{\left(\tilde{F}_j^1,..., \tilde{F}_j^N \right)} \right)\to \textnormal{Spec}\left(\frac{\Gamma\left( U_i, \mathcal{O}_Y \right)\otimes \tilde{A}}{\left(\tilde{F}_i^1,..., \tilde{F}_j^N \right)} \right)$ is the morphism defined by $\textnormal{Id} -  t p_{ij}$. Then we have
\begin{align*}
&\tilde{\theta}_{ji}^*\left( \tilde{\theta}_i^* \left( \overline{\overline{T_{0i}^\alpha - t Q_i^\alpha } }\right) \right) - \sum_{\beta=1}^p \tilde{u}_j\left( \overline{\overline{r}}_{0ij}^{\alpha\beta} \right)\cdot \tilde{\theta}_j^*  \left( \overline{\overline{T_{0j}^\beta - t Q_j^\beta } } \right) = \tilde{\theta}_j^* \rho_{ij}^* \left( \overline{\overline{T_{0i}^\alpha - t Q_i^\alpha}} \right) -  \sum_{\beta=1}^p \tilde{u}_j\left( \overline{\overline{r}}_{0ij}^{\alpha\beta} \right)\cdot \tilde{\theta}_j^*  \left( \overline{\overline{T_{0j}^\beta - t Q_j^\beta } } \right)\\
&=\tilde{\theta}_j^*\left(\rho_{ij}^*\left( \overline{ \overline{ T_{0i}^\alpha - Q_i^\alpha  } } \right)- \sum_{\beta=1}^p \overline{\overline{r}}_{0ij}^{\alpha\beta} \left( \overline{\overline{ T_{0j}^\beta - t Q_j^\beta } } \right) \right) =  \tilde{\theta}_j^*\left( \overline{\overline{ T_{0i}^\alpha - t Q_i^\alpha - \left[ p_{ij}, T_{0i}^\alpha \right] }} - \sum_{\beta=1}^p \overline{\overline{r}}_{0ij}^{\alpha\beta} \left( \overline{\overline{ T_{0j}^\beta - t Q_j^\beta } } \right)   \right) \\
&=t \left(  \overline{ \sum_{\beta=1}^p r_{0ij}^{\alpha\beta} Q_j^\beta - Q_i^\alpha - \left[ p_{ij}, T_{0i}^\alpha \right] } \right) =  - V_{ij}^\alpha
\end{align*}
and we note that
\begin{align*}
&\left[ \tilde{\theta}_i^*\left( \overline{\overline{T_{0i}^\alpha- t Q_i^\alpha}} \right), \tilde{\theta}_i^*\left(\overline{\overline{T_{0i}^\beta - t Q_i^\beta}} \right) \right]- \sum_{\gamma=1}^N \tilde{u}_i\left( \overline{\overline{g}}_{0i\alpha\beta} \right)\tilde{\theta}_i^*\left( \overline{\overline{T_{0i}^\gamma - t Q_i^\gamma}} \right)= t \left(\overline{\left[ T_{0i}^\alpha, Q_i^\beta \right] -  \left[ T_{0i}^\beta, Q_i^\beta \right]  -  \sum_{\gamma=1}^N g_{0i\alpha\beta}^\gamma Q_i^\gamma} \right) = - t R_i^{\alpha\beta}
\end{align*}

Then it follows from Part II that the obstruction of lifting of $\left( \mathcal{X}, T_{\mathcal{F}_0}|_\mathcal{X} \right)$ to $\tilde{A}$ is given by $\left( \left\{ - R_i \right\}, \left\{ V_{ij} \right\} \left\{ g_{ijk} \right\} \right)$ which is the image of $\left( \left\{ \phi_i \right\},  \left\{ \left( -\bar{B}_{ij}^1,..., \bar{B}_{ij}^N \right) \right\}  \right) $ under $\delta_1$.

$(3)$ and $(4)$ in Proposition \ref{inn5} follow from \cite{Ser06} Proposition 2.3.6 and Corollary 2.3.7 p.59. This completes the proof of Proposition \ref{inn5}.
\end{proof}

\section{Deformations of a non-degenerate invariant closed nonsingular subvariety of codimension $1$ and Foliated semi-regularity}

\subsection{Foliated divisors}[(compare \cite{Pol97} p.1426 on Poisson divisors)]\

Let $(X, T_{\mathcal{F}_0})$ be a foliated nonsingular variety with $T_{\mathcal{F}_0}$ locally free. A foliated hypersurface of $(X, T_{\mathcal{F}_0})$ is a invariant closed subvariety $Y\subset (X, T_{\mathcal{F}_0})$ of codimension $1$. A foliated divisor $D$ on $(X, T_{\mathcal{F}_0})$ is a formal linear combination $D=\sum n_i Y_i$ where $Y_i$ is an irreducible foliated hypersurface and $n_i$ are integers, and only finitely many $n_i\ne 0$. Then the set of foliated divisors on $X$ forms a group and we denote it by $\textnormal{FDiv}(X, T_{\mathcal{F}_0})$. On the other hand,  let $K_X$ be the sheaf of rational functions and $K_X^*$ the sheaf of invertible rational functions.  Let $f\in K_X^* $ be a local rational function. We say that $f$ is a foliated rational function if $\left[T_{\mathcal{F}_0}, f \right]\subset f \cdot \mathcal{O}_X$. We define $K_{(X, T_{\mathcal{F}_0})}^*$ to be the subsheaf of foliated rational functions of $K_X^*$. We note that the sheaf $\mathcal{O}_X^*$ of invertible regular functions is a subsheaf of $K_{(X, T_{\mathcal{F}_0})}^*$(note that $\frac{1}{f}\left[ T_{\mathcal{F}_0}, f \right]\subset \mathcal{O}_X)$. We note that we have a complex of sheaves
\begin{align*}
K_{(X, T_{\mathcal{F}_0})}^{*\bullet}: K_{(X, T_{\mathcal{F}_0})}^*\xrightarrow{\nabla_K} \mathscr{H}om_{\mathcal{O}_X}\left( T_{\mathcal{F}_0}, \mathcal{O}_X \right)  \xrightarrow{\nabla_0^1} \mathscr{H}om_{\mathcal{O}_X}\left( \bigwedge^2 T_{\mathcal{F}_0}, \mathcal{O}_X \right) \xrightarrow{\nabla_0^2} \cdots
\end{align*}
where $\nabla_K$ is defined by $\nabla_K(f)(T)=\left[ T, \log g\right] \in \mathcal{O}_X$. Let us consider $\mathbb{H}^0\left(X, K_{(X, T_{\mathcal{F}_0})}^{*\bullet} \right)\subset H^0\left(X, K_{(X, T_{\mathcal{F}_0})}^* \right)$. Then any element $f\in \mathbb{H}^0\left(X, K_{(X, T_{\mathcal{F}_0})}^{*\bullet} \right)$ defines a foliated divisor. In fact, let $Y\subset X$ be an irreducible hypersurface and let $x\in Y$. Suppose that $Y$ defines a irreducible germ given by $g\in \mathcal{O}_{X,x}$. Then $f=g^{\textnormal{ord}_Y(f)}\cdot h$ where $h\in \mathcal{O}_{X,x}^*$ is relative prime to $g$. Then since $[T,\log f]=0$ for $T\in T_{\mathcal{F}_0}$, so that $\left[T, \log f \right]= \textnormal{ord}_Y(f)\cdot \left[T, \log g\right] +  \left[T, \log h\right]=0$. Then $\textnormal{ord}_Y(f)[T, g]h+ g\left[ T, h \right]  =0$. This implies that if $\textnormal{ord}_Y(f)\ne 0$, then $[T, g]\subset g\cdot \mathcal{O}_{X,x}$. Hence $Y$ is a invariant hypersurface. Then for $f\in \mathbb{H}^0\left( X, K_{(X, T_{\mathcal{F}_0})}^{*\bullet} \right)$, we define the associated foliated divisor by $(f)= \sum \textnormal{ord}_Y(f)[Y] \in \textnormal{FDiv}(X)$ which we call a foliated principal divisor.

On the other hand, from $\mathcal{O}_X^*\subset K_{(X, T_{\mathcal{F}_0})}^*$, we say that  any element of $H^0\left( X, K_{(X, T_{\mathcal{F}_0})}^* /\mathcal{O}_X^* \right)$ is a foliated Cartier divisor. A foliated Cartier divisor can be described by giving an open cover $\{U_i \}$ of $X$ and for each $i$ an element $f_i\in \Gamma\left( U_i, K_{(X, T_{\mathcal{F}_0})}^* \right)$, i.e. $\left[T_{\mathcal{F}_0}, f_i \right] \subset f_i \cdot \mathcal{O}_X$ such that for each $i,j$ $\frac{f_i}{f_j}\in \mathcal{O}_X^*$. Then we have a natural isomorphism $H^0\left(X, K_{(X, T_{\mathcal{F}_0})}^* /   \mathcal{O}_X^* \right)\cong \textnormal{FDiv}(X, T_{\mathcal{F}_0})$

Consider the following exact sequence of complex of sheaves $0\to \mathcal{O}_X^{*\bullet}\to  K_{(X, T_{\mathcal{F}_0})}^{*\bullet} \to K_{(X, T_{\mathcal{F}_0})}^*/\mathcal{O}_X^*\to 0$:
\begin{center}
$\begin{CD}
@. \cdots @. \cdots @. \cdots \\
@. @A\nabla_0^2 AA @A \nabla_0^2 AA @AAA \\
0@>>> \mathscr{H}om_{\mathcal{O}_X}\left( \bigwedge^2 T_{\mathcal{F}_0}, \mathcal{O}_X\right) @>>> \mathscr{H}om_{\mathcal{O}_X}\left( \bigwedge^2 T_{\mathcal{F}_0}, \mathcal{O}_X \right) @>>> 0 @>>> 0  \\
@. @A\nabla_0^1 AA @A \nabla_0^1  AA @AAA \\
0@>>> \mathscr{H}om_{\mathcal{O}_X}\left( T_{\mathcal{F}_0}, \mathcal{O}_X \right) @>>> \mathscr{H}om_{\mathcal{O}_X}\left( T_{\mathcal{F}_0}, \mathcal{O}_X \right) @>>> 0 @>>> 0 \\
@. @A\nabla_0^0 \circ \log AA @A\nabla_K AA @AAA \\
0@>>> \mathcal{O}_X^* @>>> K_{(X,T_{\mathcal{F}_0})}^* @>>>  K_{(X, T_{\mathcal{F}_0})}^*/\mathcal{O}_X^* @>>> 0
\end{CD}$
\end{center}

This gives an exact sequence
\begin{align}
\mathbb{H}^0\left(X, K_{(X, T_{\mathcal{F}_0})}^*  \right)\to H^0(X, K_{(X, T_{\mathcal{F}_0})}^* / \mathcal{O}_X^* )\to \mathbb{H}^1 (X, \mathcal{O}_X^{*\bullet}) \to  \mathbb{H}^1(X, K_{(X, T_{\mathcal{F}_0})}^{*\bullet}) \to H^1\left( X, K_{(X, T_{\mathcal{F}_0})}^*/ \mathcal{O}_X^* \right)
\end{align}

We shall say that the image of $\mathbb{H}^0\left( X, K_{(X, T_{\mathcal{F}_0})}^*\right) \to H^0\left( X, K_{(X, T_{\mathcal{F}_0})}^* /\mathcal{O}_X^* \right)$ is the foliated principal Cartier divisors. We note that foliated principal divisors corresponds to foliated Cariter divisors. We say that two foliated divisors $D,D'$ are called foliated-linearly equivalent if $D-D'$ is a foliated principal divisor.

There exists a natural group homomorphism $\textnormal{FDiv}(X, T_{\mathcal{F}_0})\to \textnormal{Pic}_k(X, T_{\mathcal{F}_0})$ defined in the following way: let a foliated divisor $D$ correspond to an element $f\in H^0\left(X, K_{(X, T_{\mathcal{F}_0})}^* / \mathcal{O}_X^*  \right)$ which is given by $f_i\in \Gamma\left( U_i, K_{(X, T_{\mathcal{F}_0})}^* \right)$ with $\left[ T_{\mathcal{F}_0}, f_i \right]\subset f_i\cdot \mathcal{O}_X$ and $\frac{f_i}{f_j}\in \mathcal{O}_X^*$ for an open covering $\mathcal{U}=\{U_i\}$ of $X$. Then we define the associated foliated invertible sheaf $\left( \mathcal{O}_X(D), \nabla_{\mathcal{O}_X(D)} \right)$ to be $\left( \{\phi_i\},\left\{ f_{ij}:=\frac{f_i}{f_j}\right\} \right)\in C^0\left( \mathcal{U}, \mathscr{H}om_{\mathcal{O}_X}\left( T_{\mathcal{F}_0}, \mathcal{O}_X \right) \right)\bigoplus C^1\left( \mathcal{U}, \mathcal{O}_X^* \right)$ where $\phi_i(T )= \left[ T , \log f_i \right]$ for $T\in \Gamma(U_i, T_{\mathcal{F}_0})$ (see Part V). The description is given by the above exact sequence $H^0\left( X, K_{(X, T_{\mathcal{F}_0})}^*/ \mathcal{O}_X^* \right)\to \mathbb{H}^1\left( X, \mathcal{O}_X^{*\bullet} \right)$. We note that any foliated principal divisor induces the same foliated invertible sheaf $(\mathcal{O}_X,\nabla_0^0)$, and two foliated-linearly equivalent divisors defines the foliated invertible sheaves up to isomorphisms. We also note that  from the complex of sheaves $K_{(X, T_{\mathcal{F}_0})}^{*\bullet}$, there is an exact sequence
\begin{align*}
0\to H^1\left(X, \textnormal{ker}\left(\nabla_{K} \right) \right)  \to \mathbb{H}^1\left( X, K_{(X, T_{\mathcal{F}_0})}^{*\bullet} \right) \to H^1\left( X,  \textnormal{ker}\left(\nabla_0^1 \right) /\textnormal{im}\left( \nabla_K   \right) \right) \to H^2\left( X, \textnormal{ker}\left( \nabla_K \right) \right)
\end{align*}

\subsection{Foliated linear systems}\

Let $(X, T_{\mathcal{F}_0})$ be a foliated nonsingular projective variety with $T_{\mathcal{F}_0}$ locally free, and let $(L, \nabla_L)$ be a foliated invertible sheaf on $(X, T_{\mathcal{F}_0})$. We recall that we have a complex of sheaves (see Part V):
\begin{align*}
L^\bullet: L\xrightarrow{\nabla_L^0} \mathscr{H}om_{\mathcal{O}_X}\left( T_{\mathcal{F}_0}, \mathcal{O}_X \right) \xrightarrow{\nabla_L^1} \mathscr{H}om_{\mathcal{O}_X}\left( \bigwedge^2 T_{\mathcal{F}_0}, \mathcal{O}_X \right) \xrightarrow{\nabla_L^2}  \cdots
\end{align*}
Then $s\ne 0 \in \mathbb{H}^0\left( X, L^\bullet\right)$ defines an effective foliated divisor $\textnormal{div}(s)$ in the following way: let $(L, \nabla_L)$ be represented by $\left( \{\phi_i\}, \{f_{ij}\} \right)$ for an open covering $\{U_i\}$. Then $s$ is represented by $\left\{ s_i, U_i\right\}$ such that $s_i= f_{ij}s_j$ with $[T, s_i] - s_i\phi_i(T)=0$ for $T \in T_{\mathcal{F}_0}$, so that $\left\{ s_i, U_i \right\} $ defines an effective foliated Cartier divisor.

\begin{proposition}[compare \cite{Har77}]
Let $(X, T_{\mathcal{F}_0})$ be a foliated nonsingular projective variety. Let $D_0$ be a foliated divisor on $(X, T_{\mathcal{F}_0})$ and $(L, \nabla_L)=\left( \mathcal{O}_X(D_0 ) , \nabla_{\mathcal{O}_X(D_0)} \right)$ be the foliated invertible sheaf corresponding to $D_0$. 
\begin{enumerate}
\item for each nonzero $s\in \mathbb{H}^0\left( X, L^\bullet \right)$, $\textnormal{div}(s)$ is a foliated effective divisor foliated linearly equivalent to $D_0$.
\item every foliated effective divisor foliated-linearly equivalent to $D_0$ is $\textnormal{div}(s)$ for some $s\in \mathbb{H}^0\left( X, L^\bullet \right)$.
\item  $\textnormal{div}(s)=\textnormal{div}(s')$ for two sections $s, s' \in \mathbb{H}^0\left( X, L^\bullet \right)$ if and only if $s'=\lambda s$ for some $\lambda \in k^*$.
\end{enumerate}

\begin{proof}
Let $D_0$ be represented by $\{f_i, U_i\}$ where $f_i\in \Gamma\left(U_i , K_{(X, T_{\mathcal{F}_0})}^* \right)$ with $[T, f_i] \subset f_i\cdot \mathcal{O}_X$ for $T\in T_{\mathcal{F}_0}$. Then $(L, \nabla_L)$ is represented by $\left( \left\{\phi_i \right\}, \left\{ f_{ij}=\frac{f_i}{f_j}\right\} \right)$ wehre $\phi_i(T_i)=\left[T_i, \log f_i\right]$ for $T_i\in \Gamma(U_i, T_{\mathcal{F}_0})$. Let $s = \{s_i \} \ne 0 \in \mathbb{H}^0\left(X, L^\bullet \right)$ with $s_i= f_{ij}s_j= \frac{f_i}{f_j}s_j$ and $[T_i, s_i]=s_i[T, \log f_i]$ for $T_i\in \Gamma(U_i, T_{\mathcal{F}_0})$. Then we claim that $g= \left\{\frac{s_i}{f_i}= \frac{s_j}{f_j} \right\} \in \mathbb{H}^0\left(X,  K_{(X, T_{\mathcal{F}_0})}^* \right) $. In fact, $[T, \log g]=\left[T,  \log \frac{s_i}{f_i}\right]=\left[ T, \log s_i\right] - \left[ T, \log f_i \right]=0 $. This proves (1). Let $D= D_0+ (f)$ be effective for some $f \in \mathbb{H}^0\left( X, K_{(X, T_{\mathcal{F}_0})}^{*\bullet} \right)$ where $[T, \log f]=0$ for $T\in T_{\mathcal{F}_0}$. Then $D$ is represented by $\left\{ s_i=f_if, U_i \right\}$ with $s_i\in \Gamma\left( U_i, \mathcal{O}_X \right)$  and $\left[ T, \log f_if\right]=\left[T, \log f_i \right]$ for $T\in T_{\mathcal{F}_0}$. Then $s_i= f_i f= \frac{f_i}{f_j} f_j f = f_{ij}s_j$ and $[T, s_i]=[ T, f_i f ]= [T, f_i] f= [T, \log f_i] s_i$. Hence $\{s_i\} \in \mathbb{H}^0 \left( X, L^\bullet \right)$. This proves (2). Let $s,s'\in \mathbb{H}^0\left( X, L^\bullet \right)$ be represented by $s_i=f_{ij}s_j, [T, s_i]- s_i[T, \log f_i]=0$, and $s_i'=f_{ij}s_j', [T, s_i'] - s_i' [T, \log f_i]=0 $ for $T\in T_{\mathcal{F}_0}$. Then $\textnormal{div}(s)=\textnormal{div}(s')$ if and only if $g= \left\{ \frac{s_i}{s_i'} \right\} \in \Gamma\left( X , \mathcal{O}_X^*\right)\cong k^*$. This proves (3).
\end{proof}

\end{proposition}

\begin{definition}[compare \cite{Har77}]
A foliated complete linear system on a foliated nonsingular projective variety is defined as the set $($maybe empty$)$ of all foliated effective divisors foliated linearly equivalent to some given foliated divisor $D_0$. It is denote by $\left| \left( D_0, T_{\mathcal{F}_0}|_{D_0} \right) \right|$. Then we have $\left| \left(D_0, T_{\mathcal{F}_0}|_{D_0} \right) \right| \cong  \left(\mathbb{H}^0(X, L^\bullet)-\{0\}\right)/k^*$.
\end{definition}

\begin{remark}[compare \cite{Ser06} p.127]\label{fds3}

Let $X$ be a smooth foliated Cartier divisor on a foliated nonsingular projective variety $\left(Y, T_{\mathcal{F}_0}\right)$ with $T_{\mathcal{F}_0}$ locally free such that $0\to T_{\mathcal{F}_0}|_X \to T_Y|_X \to \frac{T_Y}{T_{\mathcal{F}_0}}|_X\to 0$ is exact. Then we have an exact sequence of complexes of sheaves $0 \to \mathcal{O}_Y^\bullet \to \mathcal{O}_Y(X)^\bullet \to \mathcal{N}_{X/Y}^\bullet \to 0$ $:$

{\small{\begin{center}
$\begin{CD}
@. \cdots @. \cdots @. \cdots \\
@. @AAA @AAA @AAA \\
0@>>> \mathscr{H}om_{\mathcal{O}_Y}\left( \bigwedge^2 T_{\mathcal{F}_0}, \mathcal{O}_Y \right) @>>> \mathscr{H}om_{\mathcal{O}_X} \left( \bigwedge^2 T_{\mathcal{F}_0} , \mathcal{O}_Y(X)\right) @>>> \mathscr{H}om_{\mathcal{O}_D}\left( \bigwedge^2 T_{\mathcal{F}_0}|_X, \mathcal{N}_{X/Y} \right) @>>> 0 \\
@. @AAA @AAA @AAA \\
0@>>> \mathscr{H}om_{\mathcal{O}_Y}\left( T_{\mathcal{F}_0}, \mathcal{O}_Y \right) @>>> \mathscr{H}om_{\mathcal{O}_X} \left( T_{\mathcal{F}_0} , \mathcal{O}_Y(X)\right) @>>> \mathscr{H}om_{\mathcal{O}_D}\left( T_{\mathcal{F}_0}|_X, \mathcal{N}_{X/Y} \right) @>>> 0 \\
@. @AAA @AAA @AAA \\
0 @>>> \mathcal{O}_Y @>>> \mathcal{O}_Y(X) @>>> \mathcal{N}_{X/Y} @>>> 0
\end{CD}$
\end{center}}}

which induces the long exact sequence
{\small{\begin{align*}
0\to \mathbb{H}^0\left(Y, \mathcal{O}_Y^\bullet \right) \to  \mathbb{H}^0\left(X, \mathcal{O}_Y(X)^\bullet \right) \xrightarrow{\chi} \mathbb{H}^0\left( X, \mathcal{N}_{X/Y}^\bullet \right) \to \mathbb{H}^1\left(Y, \mathcal{O}_Y^\bullet  \right) \to \mathbb{H}^1\left(Y, \mathcal{O}_Y(X)^\bullet \right) \to \mathbb{H}^1\left( X, \mathcal{N}_{X/Y}^\bullet \right) \to \mathbb{H}^2\left(Y, \mathcal{O}_Y \right)\to \cdots
\end{align*}}}
We call $\chi$ the characteristic map of the foliated linear system $\left| \left(X, T_{\mathcal{F}_0}|_X \right)\right|$. We show that $\textnormal{Im}(\chi)\cong \mathbb{H}^0(Y, \mathcal{O}_Y(X)^\bullet)/ \mathbb{H}^0(Y, \mathcal{O}_Y^\bullet)$ is identified with the tangent space to the foliated linear system $\left| \left(X, T_{\mathcal{F}_0}|_X\right) \right|$. In fact, let $X$ be defined by a system of foliated local equations $\{f_i\}$ with $f_i\in \Gamma(U_i, \mathcal{O}_Y)$ such that $[T_{\mathcal{F}_0}, f_i]\subset (f_i) $ with respect to an affine covering $\{U_i\}$ of $Y$. Let $\Gamma\left( Y, T_{\mathcal{F}_0} \right)$ be generated by $T_{0i}^1,..., T_{0i}^p\in \Gamma\left(Y, T_Y \right)$ with $T_{0i}^\alpha= \sum_{\beta=1}^q r_{0ij}^{\alpha\beta} T_{0j}^\beta,\alpha=1,...,p$.  We define $\phi_i\in \Gamma(U_i, \mathscr{H}om_{\mathcal{O}_X}\left(T_{\mathcal{F}_0}, \mathcal{O}_Y \right) )$ by $\phi_i(T_{0i}^\alpha)=[T_{0i}^\alpha, \log f_i],\alpha=1,...,p$, and $f_{ij}:=\frac{f_i}{f_j}\in \Gamma(U_i\cap U_j, \mathcal{O}_Y^*)$ for all $i,j$. Then $\left( \{\phi_i\}, \{f_{ij}\}\right)$ defines the foliated line bundle $\left(\mathcal{O}_Y(X), \nabla_{\mathcal{O}_Y(X)}\right)$. A first-order deformation of $X$ in $\left(Y, T_{\mathcal{F}_0}\right)$ is a foliated Cartier divisor $\mathcal{X}\subset (Y\times \textnormal{Spec}(k[\epsilon]), T_{\mathcal{F}_0})$ which is determined by a system $\{F_i= f_i+ \epsilon g_i\}, g_i\in \Gamma(U_i, \mathcal{O}_Y)$ with $g_{ij}\in \Gamma(U_i\cap U_j, \mathcal{O}_Y)$ and $b_i^\alpha \in \Gamma(U_i, \mathcal{O}_Y)$ such that $F_{ij}:= f_{ij}+ \epsilon g_{ij}\in \Gamma\left(U_i\cap U_j, \mathcal{O}_{Y\times \textnormal{Spec}(k[\epsilon])}^* \right)$ and
\begin{align*}
f_i+\epsilon g_i &= \left( f_{ij}+ \epsilon g_{ij}\right)\left( f_j + \epsilon g_j \right)\iff g_i= f_{ij}g_j+ g_{ij}f_j\\
\left[T_{0i}^\alpha, F_i\right]&= \left[T_{0i}^\alpha, f_i+\epsilon g_i \right]= \left(\left[ T_{0i}^\alpha, \log f_i \right] + \epsilon b_i^\alpha\right) (f_i+\epsilon g_i)= [ T_{0i}^\alpha, f_i ] +\epsilon(\left[ T_{0i}^\alpha, \log f_i \right]  g_i+ b_i^\alpha f_i) \\
& \iff [T_{0i}^\alpha, g_i] = \left[ T_{0i}^\alpha, \log f_i \right]  g_i + b_i^\alpha f_i
\end{align*}
This shows that the system $\left\{\bar{g}_i= g_i \mod \mathcal{I}_X \right\}$  defines a section of $\mathbb{H}^0\left(X, \mathcal{N}_{X/Y}^\bullet \right)$, and show that $\{\bar{g}_i\}\in  \textnormal{Im}(\chi)$  if and only if $g_i=f_{ij}g_j$ and $[T_{0i}^\alpha, g_i]=[T_{0i}^\alpha, \log f_i]g_i$, i.e. $F_{ij}=f_{ij}, b_i^\alpha=0$, so that $X$ deforms inside the foliated linear system $|(X, T_{\mathcal{F}_0}|_X)|$.

\end{remark}

\subsection{Foliated semi-regularity}

Let $(L, \nabla_L)$ be a foliated invertible sheaf on a foliated nonsingular variety $(X, T_{\mathcal{F}_0})$ with $T_{\mathcal{F}_0}$ locally free.  Let us recall the complex of sheave associated to $(L, \nabla_L)$
\begin{align*}
L^\bullet : L\xrightarrow{\nabla_L:=\nabla_L^0 } \mathscr{H}om_{\mathcal{O}_X}(T_{\mathcal{F}_0}, L) \xrightarrow{\nabla_L^1} \mathscr{H}om_{\mathcal{O}_X}\left(  \bigwedge^2  T_{\mathcal{F}_0}, L \right) \xrightarrow{\nabla_L^2} \mathscr{H}om_{\mathcal{O}_X}\left( \bigwedge^3 T_{\mathcal{F}_0}, L \right) \xrightarrow{\nabla_L^3} \cdots
\end{align*}
Let $s\in \mathbb{H}^0(X, L^\bullet)$ and assume that $D=\textnormal{div}(s)\subset (X, T_{\mathcal{F}_0})$ is smooth. Moreover we assume that the smooth divisor $D=\textnormal{div}(s)\subset X$ preserves exactness $0\to T_{\mathcal{F}_0}|_D \to T_X|_D \to \frac{T_X}{T_{\mathcal{F}_0}}|_D \to 0$, so that $T_{\mathcal{F}_{D_0}}:=T_{\mathcal{F}_0}|_D \subset T_D$ has the same dimension with $T_{\mathcal{F}_0}$. Then  we have a morphism of functors of Artin rings:
\begin{align}\label{fds5}
\bold{a}_{(D, T_{\mathcal{F}_{D_0}})}: \textnormal{Def}_{D\subset (X, T_{\mathcal{F}_0})_{\textnormal{fixed}}}\to \textnormal{Def}_{(L, \nabla_L)}
\end{align}
associating to a deformation of $D$ in $(X, T_{\mathcal{F}_0})$ over $A\in \bold{Art}$, given by a foliated effective Cartier divisor $\mathcal{D}\subset \left(X\times \textnormal{Spec}(A), T_{\mathcal{F}_0} \right)$, the associated foliated invertible sheaf $\left( \mathcal{O}_{X\times \textnormal{Spec}(A)}(\mathcal{D}), \nabla_{\mathcal{O}_{X\times \textnormal{Spec}(A)}\left( \mathcal{D}\right)}  \right) \in \textnormal{Def}_{(L, \nabla_L)}(A)$. We call $\bold{a}_{(D , T_{\mathcal{F}_{D_0}})}$ the foliated Abel-Jacobi morphism of $D\subset (X, T_{\mathcal{F}_0})$. Let us consider the following exact sequence $0\to \mathcal{O}_X^\bullet \xrightarrow{s} L^\bullet \to L_D^\bullet \to 0$ where
{\small{\begin{equation}\label{cs1}
\begin{CD}
@. \cdots @. \cdots @. \cdots\\ 
@. @A\nabla_0^3AA @A\nabla_L^3 AA @AAA \\
0@>>> \mathscr{H}om_{\mathcal{O}_X} \left(\bigwedge^3 T_{\mathcal{F}_0}, \mathcal{O}_X \right)@>s >> \mathscr{H}om_{\mathcal{O}_X}\left( \bigwedge^3 T_{\mathcal{F}_0}, L \right) @>>> \mathscr{H}om_{\mathcal{O}_X}\left( \bigwedge^3 T_{\mathcal{F}_0}|_D, L_D \right) @>>> 0\\
@. @A\nabla_0^2AA @A\nabla_L^2AA @AAA \\
0@>>> \mathscr{H}om_{\mathcal{O}_X}\left( \bigwedge^2 T_{\mathcal{F}_0}, \mathcal{O}_X \right) @>s>> \mathscr{H}om_{\mathcal{O}_X}\left( \bigwedge^2 T_{\mathcal{F}_0}, L  \right) @>>> \mathscr{H}om_{\mathcal{O}_X}\left( \bigwedge^2 T_{\mathcal{F}_0}|_D, L_D \right) @>>> 0  \\
@. @A\nabla_0^1AA @A\nabla_L^1 AA @AAA \\
0@>>> \mathscr{H}om_{\mathcal{O}_X}\left( T_{\mathcal{F}_0}, \mathcal{O}_X \right) @>s>> \mathscr{H}om_{\mathcal{O}_X}\left(T_{\mathcal{F}_0}, L \right) @>>>  \mathscr{H}om_{\mathcal{O}_D}(T_{\mathcal{F}_0}|_D, L_D) @>>> 0  \\
@. @A\nabla_0^0 AA @A\nabla_L^0 AA @AAA \\
0@>>> \mathcal{O}_X @>s>> L @>>> L_D @>>> 0
\end{CD}
\end{equation}}}
This induces the long exact sequence
\begin{align}
0\to  \mathbb{H}^0(X, \mathcal{O}_X^\bullet) \to \mathbb{H}^0(X, L^\bullet) \to \mathbb{H}^0(D, L_D^\bullet) \xrightarrow{\delta_0}  \mathbb{H}^1(X, \mathcal{O}_X^\bullet) \to \mathbb{H}^1(X, L^\bullet) \to \mathbb{H}^1(D, L_D^\bullet) \xrightarrow{\delta_1} \mathbb{H}^2(X, \mathcal{O}_X^\bullet)\to \cdots
\end{align}
Then $\delta_0$ represents the morphism of tangent space for (\ref{fds5}): $\textnormal{FDef}_{D\subset (X, T_{\mathcal{F}_0})_{\textnormal{fixed}}}(k[\epsilon])\to \textnormal{Def}_{(L, \nabla_L)}(k[\epsilon])$ and $\delta_1$ represents the obstruction map for $\textnormal{(\ref{fds5})}$, where $\textnormal{Def}_{(L, \nabla_L)}$ is the function of Artin rings of deformations of a foliated invertible sheaf $(L, \nabla_L)$  under the trivial foliated deformation of $\left(X, T_{\mathcal{F}_0}\right)$ (see Part V).

\begin{proposition}[compare \cite{Ser06} p.143]\label{fds1}
In the above situation $\delta_0$ is the differential of $\bold{a}_{(D, T_{\mathcal{F}_{D_0}})}$ and $\delta_1$ is an obstruction map for $\bold{a}_{(D, T_{\mathcal{F}_{D_0}})}$.
\end{proposition}

\begin{proof}
 Let $\mathcal{U}=\{U_i\}$ be an affine open covering of $X$ such that $\Gamma(U_i, T_{\mathcal{F}_0})$ is generated by $T_{0i}^1,..., T_{0i}^p\in \Gamma(U_i, T_X)$ with $T_{0i}^\alpha= \sum_{\beta=1}^q r_{0ij}^{\alpha\beta} T_{0j}^\beta$ for $r_{0ij}^{\alpha\beta}\in \Gamma(U_{ij}, \mathcal{O}_X),\alpha,\beta=1,...,p$, and $\left(L, \nabla_L\right)$ be represented by $\left( \left\{\phi_i\right\}, \{f_{ij}\} \right)\in C^0\left(\mathcal{U}, \mathscr{H}om_{\mathcal{O}_X}\left( T_{\mathcal{F}_0}, \mathcal{O}_X \right) \right)\bigoplus C^1\left( \mathcal{U}, \mathcal{O}_X^* \right)$. We set $\phi_i(T_{0i}^\alpha)= g_i^\alpha \in \Gamma\left( U_i, \mathcal{O}_X \right)$. Let $D$ be defined by $\{s_i\}, s_i\in \Gamma(U_i, \mathcal{O}_X)$ such that $s_i= f_{ij}s_j$ and $\left[T_{0i}^\alpha, s_i\right] = s_i g_i^\alpha,\alpha=1,...p$.  A first-order deformation $\mathcal{D}\subset \left(X\times \textnormal{Spec}(k[\epsilon]), T_{\mathcal{F}_0} \right)$ is defined by local equations $s_i+ \epsilon t_i=0$ with $s_i+ \epsilon t_i =(f_{ij}+ \epsilon g_{ij})(s_j+\epsilon t_j)$ for some $g_{ij}\in \Gamma\left(U_{ij}, \mathcal{O}_X \right)$ and $\left[T_{0i}^\alpha, s_i+ \epsilon t_i\right]=(s_i+ \epsilon t_i)\left(g_i^\alpha + \epsilon h_i^\alpha \right)$ for some $h_i^\alpha\in \Gamma(U_i, \mathcal{O}_X),\alpha=1,...,p$. Then
\begin{align}\label{fds6}
t_i= f_{ij} t_j+ \frac{g_{ij}}{f_{ij}}s_i,\,\,\,\,\,\,\,\,\,\,\,\,\, \left[T_{0i}^\alpha , t_i \right]= t_i g_i^\alpha+ s_i h_i^\alpha \,\,\,\,\,\textnormal{for}\,\,\,\alpha=1,...,p
\end{align}
This shows that $\bar{t}=\{\bar{t}_i\}\in \mathbb{H}^0\left( D,  L|_D^\bullet \right)$, where $\bar{t}_i$ is the restriction of $t_i$ to $D$. On the other hand, we define $\psi_i\in \Gamma\left(U_i, \mathscr{H}om_{\mathcal{O}_X}\left( T_{\mathcal{F}_0}, \mathcal{O}_X \right) \right)$ by $\psi_i(T_{0i}^\alpha)= h_i^\alpha,\alpha=1,...,p$. Then $\textnormal{(\ref{fds6})}$ implies that $\delta_0(\bar{t})$ is represented by the $1$-cocycle $\left(\left\{  \psi_i \right\},\left\{  \frac{g_{ij}}{f_{ij}}\right\}\right)$ of $\mathcal{O}_X^\bullet$, which defines $\bold{a}_{(X, T_{\mathcal{F}_0})}(\mathcal{D})\in \mathbb{H}^1(X, \mathcal{O}_X^\bullet)$ (see Part V).

Next we show that $\delta_1$ is an obstruction map. Given a small extension $0\to (t) \to \tilde{A} \to A \to 0$, consider a deformation $\mathcal{D}\subset X\times \textnormal{Spec}(A)$ of $D$ over $A$. Then $D$ is defined by local equations $S_i\in \Gamma(U_i, \mathcal{O}_X)\otimes A$  for the above affine open covering $\mathcal{U}=\{U_i\}$ of $X$ such that $S_i= F_{ij} S_j$ with $F_{ij}\in \Gamma(U_{ij}, \mathcal{O}_{X\times \textnormal{Spec}(A)}^*)$ and $\left[T_{0i}^\alpha, S_i\right] = S_i G_i^\alpha$ for some $G_i^\alpha \in \Gamma(U_i, \mathcal{O}_X)\otimes A,\alpha=1,...,p$. In order to see if there is a lifting to $\tilde{A}$, let $\tilde{S}_i\in \Gamma(U_i, \mathcal{O}_X)\otimes \tilde{A}$ be an arbitrary lifting of $S_i$, $\tilde{F}_{ij}$ be an arbitrary lifting of $\tilde{F}_{ij}\in \Gamma\left( U_{ij}, \mathcal{O}_{X\times \textnormal{Spec}(\tilde{A})}^* \right)$ of $F_{ij}$ and, $\tilde{G}_i^\alpha \in \Gamma(U_i, \mathcal{O}_X)\otimes \tilde{A}$ be an arbitrary lifting of $G_i^\alpha, \alpha=1,...,p$. Then $ \tilde{S}_i- \tilde{F}_{ij}\tilde{S}_j= t B_{ij}$ for some $B_{ij}\in \Gamma(U_{ij}, \mathcal{O}_X)$, and  $[T_{0i}^\alpha, \tilde{S}_i]- \tilde{S}_i \tilde{G}_i^\alpha= t H_i^\alpha$ for some $H_i^\alpha \in \Gamma(U_i, \mathcal{O}_X)$. We define $\phi_i\in \Gamma\left( U_i  ,  \mathscr{H}om_{\mathcal{O}_X}\left( T_{\mathcal{F}_0} , L \right)\right)$ by $\phi_i\left( T_{0i}^\alpha \right)=   H_i^\alpha$ and consider ${B}_{ij}\in \Gamma\left(U_{ij}, L\right)$. Then $\left(\{\bar{\phi}_i\}, \left\{\bar{B}_{ij} \right\}  \right)$ defines a $1$-cocycle of $L_D^\bullet$ (see Proposition \ref{fds7}). In fact, we directly show this since we need to find  the image of $\delta_1 \left(\{\bar{\phi}_i \}, \{\bar{B}_{ij}\} \right)$. We note that
\begin{align*}
t \phi_i(T_{0i}^\alpha)- tf_{ij}\phi_j(T_{0i}^\alpha) &= tH_i^\alpha - t f_{ij} \sum_{\beta=1}^p r_{0ij}^{\alpha\beta} H_j^\beta= \left[ T_{0i}^\alpha, \tilde{S}_i^\alpha  \right] - \tilde{S}_i\tilde{G}_i^\alpha - \tilde{F}_{ij}\sum_{\beta=1}^p r_{0ij}^{\alpha\beta}\left(\left[ T_{0j}^\beta, \tilde{S}_j^\beta \right] - \tilde{S}_j \tilde{G}_j^\beta \right)\\
 &= \left[ T_{0i}^\alpha,  \tilde{F}_{ij}\tilde{S}_j + t B_{ij} \right]- \left(\tilde{F}_{ij} \tilde{S}_j + t B_{ij} \right) \tilde{G}_i^\alpha- \tilde{F}_{ij}\left[ T_{0i}^\alpha,\tilde{S}_j \right] + \tilde{F}_{ij} \tilde{S}_j \sum_{\beta=1}^p r_{0ij}^{\alpha\beta} \tilde{G}_j^\beta \\
 &= \left[ T_{0i}^\alpha,  \tilde{F}_{ij} \right] \tilde{S}_j + t\left[ T_{0i}^\alpha, B_{ij} \right] - t B_{ij} g_i^\alpha- \tilde{F}_{ij} \tilde{S}_j \tilde{G}_i^\alpha + \tilde{F}_{ij} \tilde{S}_j \sum_{\beta=1}^p  r_{0ij}^{\alpha\beta} \tilde{G}_j^\beta\\
 & =  t \left[ T_{0i}^\alpha,  B_{ij} \right]- t B_{ij} g_i^\alpha + \tilde{F}_{ij} \tilde{S}_j  \left( \left[ T_{0i}^\alpha , \log \tilde{F}_{ij} \right] - \tilde{G}_i^\alpha + \sum_{\beta=1}^p r_{0ij}^{\alpha\beta} \tilde{G}_j^\beta \right)
\end{align*}
We note that $\left[ T_{0i}^\alpha , \log \tilde{F}_{ij} \right] - \tilde{G}_i^\alpha + \sum_{\beta=1}^p r_{0ij}^{\alpha\beta} \tilde{G}_j^\beta =  t Q_{ij}^\alpha $ for some $Q_{ij}^\alpha \in \Gamma\left( U_{ij}, \mathcal{O}_X \right)$, so that
\begin{align*}
 -\phi_i(T_{0i}^\alpha)+ f_{ij} \phi_j(T_{0i}^\alpha) + \left[ T_{0i}^\alpha,  B_{ij}\right] -  B_{ij} g_i^\alpha = - s_i Q_{ij} 
\end{align*}
and we note that
{\Small{\begin{align*}
&t\nabla_{L}(\phi_i) \left(T_{0i}^\alpha \wedge T_i^\beta\right) = t\left\{ T_{0i}^\alpha,   H_i^\beta \right\}_L - t\left\{ T_{0i}^\beta,   H_i^\alpha \right\}_L -  \sum_{\gamma=1}^p  g_{0i\alpha\beta}^\gamma t H_i^\gamma \\
 &=  \left[ T_{0i}^\alpha,  t H_i^\beta \right] - t g_i^\alpha H_i^\beta - t \left[ T_{0i}^\beta, t H_i^\alpha \right] + t g_i^\beta H_i^\alpha - \sum_{\gamma=1}^p g_{0i\alpha\beta}^\gamma t H_i^\gamma\\
 &= \left[ T_{0i}^\alpha, \left[ T_{0i}^\beta, \tilde{S}_i\right]- \tilde{S}_i \tilde{G}_i^\beta \right] - \tilde{G}_i^\alpha\left( \left[ T_{0i}^\beta, \tilde{S}_i  \right]-  \tilde{S}_i\tilde{G}_i^\beta   \right) - \left[ T_{0i}^\beta, \left[ T_{0i}^\alpha,  \tilde{S}_i \right]- \tilde{S}_i \tilde{G}_i^\alpha \right] +  \tilde{G}_i^\beta \left(\left[ T_{0i}^\alpha,  \tilde{S}_i  \right] - \tilde{S}_i \tilde{G}_i^\alpha  \right) - \sum_{\gamma=1}^p g_{0i\alpha\beta}^\gamma \left( \left[ T_{0i}^\gamma,  \tilde{S}_i \right] - \tilde{S}_i \tilde{G}_i^\gamma  \right)\\
 &= - \tilde{S}_i \left[ T_{0i}^\alpha,  \tilde{G}_i^\beta \right] + \tilde{S}_i \left[ T_{0i}^\beta, \tilde{G}_i^\alpha  \right]  + \tilde{S}_i \sum_{\gamma=1}^p g_{0i\alpha\beta}^\gamma \tilde{G}_i^\gamma = s_i\left( - t S_i^{\alpha\beta}   \right)
\end{align*} }}
where $\left[ T_{0i}^\alpha,  \tilde{G}_i^\beta \right] - \left[ T_{0i}^\beta, \tilde{G}_i^\alpha \right] + \sum_{\gamma=1}^p g_{0i\alpha\beta}^\gamma \tilde{G}_i^\gamma = t S_i^{\alpha\beta}$ for some $S_i^{\alpha\beta}\in \Gamma\left(U_i, \mathcal{O}_X \right)$.

We note that since $\tilde{F}_{ij}\tilde{F}_{jk}\tilde{F}_{ik}^{-1}= 1+ t h_{ijk}$ for some $h_{ijk}\in \Gamma \left( U_{ijk}, \mathcal{O}_X \right)$. Then $\tilde{F}_{ij} \tilde{F}_{jk} = \tilde{F}_{ik} + t f_{ik} h_{ijk}$. Then we have
\begin{align*}
t B_{ij} - t B_{ik} +  t f_{ij} B_{jk} = \tilde{S}_i- \tilde{F}_{ij} \tilde{S}_j - \tilde{S}_i + \tilde{F}_{ik} \tilde{S}_k + \tilde{F}_{ij} \left( \tilde{S}_j - \tilde{F}_{jk} \tilde{S}_k  \right) = \left( \tilde{F}_{ik}- \tilde{F}_{ij} \tilde{F}_{jk} \right) \tilde{S}_k= - t f_{ik} h_{ijk} s_k= - t h_{ijk} s_i
\end{align*}
This implies that $\left( \{\bar{\phi_i}\}, \left\{ \bar{B}_{ij} \right\}  \right)$ is a $1$-cocycle in the following \v Cech resolution of $L_D^\bullet$:
\begin{center}
$\begin{CD}
\cdots \\
@A\nabla_{L_D} AA \\
C^0\left( \mathcal{U}\cap D, \mathscr{H}om_{\mathcal{O}_D} \left( T_{\mathcal{F}_{D_0}}, L_D \right) \right) @>\delta >> \cdots \\
@A\nabla_{L_D} AA @A \nabla_{L_D} AA\\
C^0\left(\mathcal{U}\cap D , L_D \right) @>-\delta >> C^1\left(\mathcal{U}\cap D , L_D \right) @>\delta >> \cdots
\end{CD}$
\end{center}
and we see that $\delta_1\left( \{\bar{\phi}_i\}, \{\bar{B}_{ij}\} \right)$ is represented by $\left( \{-S_i\}, \{- Q_{ij}\}, \{- h_{ijk}\} \right)$ which is the obstruction of a lifting of $\left( \mathcal{O}_{X\times \textnormal{Spec}(A)}(\mathcal{D}), \nabla_{\mathcal{O}_{X\times \textnormal{Spec}(A)}(\mathcal{D})} \right)$ to $\tilde{A}$ (see Part V).

\end{proof}

\begin{corollary}\label{inn2}
Under the assumption of \textnormal{Proposition} $\textnormal{\ref{fds1}}$ $:$
\begin{enumerate}
\item If $\mathbb{H}^1 \left( X, L^\bullet  \right)  =0$, then $\bold{a}_{\left(D, T_{\mathcal{F}_{D_0}}\right)}$ is smooth.
\item If the natural map $\mathbb{H}^1\left( X, L^\bullet \right) \to \mathbb{H}^1\left( D, L_D^\bullet \right)$ is zero, then $\textnormal{FDef}_{D\subset (X, T_{\mathcal{F}_0})_{\textnormal{fixed}}}$ is less obstructed that $\textnormal{Def}_{(L, \nabla_L)}$. If, moreover $\textnormal{Def}_{(L, \nabla_L)}$ is smooth, then $\textnormal{FDef}_{D\subset \left(X, T_{\mathcal{F}_0}\right)_{\textnormal{fixed}}}$ is smooth. 
\end{enumerate}
\end{corollary}

\begin{remark}
Since $\textnormal{Def}_{(L, \nabla_L)}$ is smooth for $\textnormal{char}(k)=0$  \textnormal{(see Part V)}, if $\mathbb{H}^1\left(X , L^\bullet \right)\to \mathbb{H}^1\left(D , L|_D^\bullet \right)$ is the zero map,  $\textnormal{FDef}_{D\subset \left(X, T_{\mathcal{F}_0}\right)_{\textnormal{fixed}}}$ is smooth.
\end{remark}

\begin{remark}[foliated semi-regularity]\label{fds2}
Let $(X, T_{\mathcal{F}_0})$ be a foliated nonsingular projective variety.  A smooth foliated Cariter divisor $D$ on $X$ with the exact sequence $ 0\to T_{\mathcal{F}_0}|_D\to T_X|_D \to \frac{T_X}{T_{\mathcal{F}_0}}|_D\to 0$ is called foliated semi-regular if the natural map
\begin{align*}
\mathbb{H}^1(X, \mathcal{O}_X(D)^\bullet) \to\mathbb{H}^1(D, \mathcal{O}_D(D)^\bullet)
\end{align*}
is zero. If $D$ is foliated semi-regular, then $\textnormal{FDef}_{D\subset ( X, T_{\mathcal{F}_0})_{\textnormal{fixed}}}$ is smooth by \textnormal{Corollary} $\textnormal{\ref{inn2}}$, so that $D\subset (X, T_{\mathcal{F}_0})$ is unobstructed. 
\end{remark}

\begin{remark}[compare \cite{Ser06} Remark 3.3.8 (ii) p.144]
In view of \textnormal{Proposition} $\textnormal{\ref{fds1}}$, the cohomology sequence from $0\to \mathcal{O}_X^\bullet \xrightarrow{s} L \to L_D\to 0$ $\textnormal{(\ref{cs1})}$ can be interpreted as a sequence of tangent spaces and differentials as follows:
\begin{center}
$\begin{CD}
0 @>>> \frac{\mathbb{H}^0\left(X, L^\bullet \right)}{\langle s \rangle } @>>> \mathbb{H}^0\left( X, L_D^\bullet \right) @>>> \mathbb{H}^1\left(X, \mathcal{O}_X^\bullet \right)\\
@. @| @| @| \\
0 @>>> T_{\left(D, T_{\mathcal{F}_{D_0}} \right)} \left| \left( D, T_{\mathcal{F}_{D_0}} \right) \right| @>>> \textnormal{FDef}_{D\subset (X, T_{\mathcal{F}_0})_{\textnormal{fixed}}} @>>> \textnormal{Def}_{(L, \nabla_L)}
\end{CD}$
\end{center}
where we used the identification of $\frac{\mathbb{H}^0\left( X, L^\bullet \right)}{ \langle  s \rangle }$ with the tangent space to the foliated linear system $\left| \left( D , T_{\mathcal{F}_{D_0}}\right) \right|$ at $\left(D, T_{\mathcal{F}_{D_0}} \right)$ in \textnormal{Remark} $\textnormal{\ref{fds3}}$.
\end{remark}

\section{Simultaneous deformations of a non-degenerate invariant closed nonsingular subvariety and a singular foliation on a fixed nonsingular variety}

Let $X$ be a non-degenerate invariant closed nonsingular subvariety of a foliated nonsingular variety $\left(Y, T_{\mathcal{F}_0}\right)$ with $T_{\mathcal{F}_0}$ locally free such that we have the exact sequence $0\to T_{\mathcal{F}_0}|_X \to T_Y|_X \to \frac{T_Y}{T_{\mathcal{F}_0}}|_X \to 0$, so that $T_{\mathcal{F}_0}$ induces a locally free subsheaf $T_{\mathcal{F}_{X_0}}:= T_{\mathcal{F}_0}|_X$ of $T_X$ of same rank with $T_{\mathcal{F}_0}$. An infinitesimal (simultaneous) deformation of $X$ in $\left(Y, T_{\mathcal{F}_0}\right)$ and $T_{\mathcal{F}_0}$ with $Y$ fixed over $A \in \bold{Art}$ is a cartesian diagram of algebraic schemes
\begin{center}
$\begin{CD}
\left( X, T_{\mathcal{F}_{X_0}}\right) @>>> \mathcal{X} \subset \left(Y\times \textnormal{Spec}(A), T_{\mathcal{F}}\right)\\
 @VVV @VV \pi V\\
 \textnormal{Spec}(k) @>>> \textnormal{Spec}(A)
\end{CD}$
\end{center}
where the canonical projection $\left(Y\times \textnormal{Spec}(A), T_{\mathcal{F}}\right) \to \textnormal{Spec}(A)$ is an infinitesimal foliated deformation of $\left( Y, T_{\mathcal{F}_0}\right)$ with $Y$ fixed over $A$ in the sense of Part II, and $\pi:\mathcal{X}\to \textnormal{Spec}(A)$ is flat over $A$ and $\pi$ is induced by the restriction of $\left( Y \times \textnormal{Spec}(A), T_\mathcal{F} \right)$ to $\mathcal{X}$, and $\mathcal{X}$ is a non-degenerate invariant closed subscheme of $\left( Y\times \textnormal{Spec}(A), T_\mathcal{F} \right)$ over $A$ such that we have the exact sequence $0 \to T_{\mathcal{F}_{\mathcal{X}}}:=T_\mathcal{F}|_\mathcal{X}\to  T_{Y\times \textnormal{Spec}(A)/\textnormal{Spec}(A)}|_\mathcal{X}\to \frac{T_{Y\times \textnormal{Spec}(A)/\textnormal{Spec}(A)}}{T_\mathcal{F}}|_\mathcal{X}\to 0$ and $\frac{T_{Y\times \textnormal{Spec}(A)/\textnormal{Spec}(A)}}{T_\mathcal{F} }|_\mathcal{X} $ is flat over $A$, and $T_{\mathcal{F}}|_{\mathcal{X}}$ induces $T_{\mathcal{F}_{X_0}}:=T_{\mathcal{F}_0}|_X$ $\mod \mathfrak{m}_A$. Then we can define a functor of Artin rings
\begin{align*}
\textnormal{FDef}_{X\subset\left( Y_{\textnormal{fixed}}, T_{\mathcal{F}_0} \right)} : \bold{Art} &\to \textnormal{(Sets)}\\
 A &\mapsto \left\{\textnormal{infinitesimal deformations of $X\subset \left( Y, T_{\mathcal{F}_0}\right)$ and $T_{\mathcal{F}_0}$ with $Y$ fixed over $A$} \right\}
\end{align*}

\begin{remark}
Since $T_\mathcal{F}|_{\mathcal{X}} \subset T_{\mathcal{X}/\textnormal{Spec}(A)} \subset T_{Y\times \textnormal{Spec}(A)/\textnormal{Spec}(A)}|_\mathcal{X}$ induces $T_{\mathcal{F}_{X_0}}\subset T_X \subset T_Y|_X$ $\mod \mathfrak{m}_A$, we see that $T_{\mathcal{X}/\textnormal{Spec}(A)}/T_{\mathcal{F}_{\mathcal{X}}}$ is flat over $\textnormal{Spec}(A)$.
\end{remark}

We shall define a complex of sheaves controlling simultaneous deformations of a non-degenerate invariant closed nonsingular subvariety $X$ and a singular foliation $T_{\mathcal{F}_0}$ with $T_{\mathcal{F}_0}$ locally free on a fixed nonsingular variety $Y$. Let $i: X \hookrightarrow Y$ be the embedding. We note that we have an exact sequence of complexes of sheaves
{\small{\begin{equation} \label{ivs6}
\begin{CD}
@. \cdots @. \cdots @. \cdots \\
@. @AAA @AD_3AA @A\nabla_\mathcal{N}^3 AA \\
0 @>>> \mathcal{K}^3 @>>> \mathscr{H}om_{\mathcal{O}_Y}\left( \bigwedge^3 T_{\mathcal{F}_0}, \frac{T_Y}{T_{\mathcal{F}_0}}\right)@>q>> i_*\left(\mathscr{H}om_{\mathcal{O}_X}\left(\bigwedge^3 T_{\mathcal{F}_{X_0}}, \mathcal{N}_{X/Y}  \right) \right) @>>> 0 \\
@. @AAA @AD_2AA @A\nabla_\mathcal{N}^2 AA \\
0 @>>> \mathcal{K}^2 @>>> \mathscr{H}om_{\mathcal{O}_Y}\left(\bigwedge^2 T_{\mathcal{F}_0}, \frac{T_Y}{T_{\mathcal{F}_0}} \right) @>q>> i_*\left( \mathscr{H}om_{\mathcal{O}_X}\left( \bigwedge^2 T_{\mathcal{F}_{X_0}}, \mathcal{N}_{X/Y} \right) \right) @>>> 0 \\
@. @AAA @AD_1AA @A\nabla_\mathcal{N}^1 AA \\
0@>>> \mathcal{K}^1 @>>> \mathscr{H}om_{\mathcal{O}_X}\left( T_{\mathcal{F}_0}, \frac{T_Y}{T_{\mathcal{F}_0}}\right) @>q>> i_*\left(\mathscr{H}om_{\mathcal{O}_X}\left( T_{\mathcal{F}_{X_0}}, \mathcal{N}_{X/Y} \right) \right) @>>> 0 \\
@. @AAA @AD_0 AA @A\nabla_\mathcal{N}^0AA \\
0 @>>> \mathcal{K}^0 @>>> T_Y @>- q>> i_*\mathcal{N}_{X/Y} @>>> 0
\end{CD}
\end{equation}}}
where the left complex of sheaves $\mathcal{K}^\bullet$ is $\textnormal{ker}\left( T_{\mathcal{F}_0}^\bullet \to i_* \left( \mathcal{N}_{X/Y}^\bullet \right) \right)$ and the middle complex of sheaves is the leaf complex for $\left( Y , T_{\mathcal{F}_{X_0}} \right)$. From $\textnormal{(\ref{ivs6})}$ we define a complex of sheaves 
{\small{\begin{align}
(X, Y, T_{\mathcal{F}_0})^\bullet : T_Y \xrightarrow{E_0} \mathscr{H}om_{\mathcal{O}_Y} \left(T_{\mathcal{F}_0}, \frac{T_Y}{T_{\mathcal{F}_0}}\right)\bigoplus i_*\mathcal{N}_{X/Y} \xrightarrow{E_1}  \mathscr{H}om_{\mathcal{O}_Y}\left( \bigwedge^2 T_{\mathcal{F}_0}, \frac{T_Y}{T_{\mathcal{F}_0}}\right) \bigoplus i_*\left( \mathscr{H}om_{\mathcal{O}_X}\left( T_{\mathcal{F}_{X_0}}, \mathcal{N}_{X/Y} \right) \right) \label{iaa2} \\
\xrightarrow{E_2} \mathscr{H}om_{\mathcal{O}_Y}\left(\bigwedge^3 T_{\mathcal{F}_0}, \frac{T_Y}{T_{\mathcal{F}_0}} \right) \bigoplus i_*\left( \mathscr{H}om_{\mathcal{O}_X}\left(\bigwedge^3 T_{\mathcal{F}_{X_0}}, \mathcal{N}_{X/Y}\right) \right) \xrightarrow{E_3} \cdots \notag
\end{align}}}
which is locally defined in the following way: we keep the notations in subsection \ref{ai1}. First we define $E_0$
{\small{\begin{align*}
\Gamma(U_i, T_Y) &\xrightarrow{E_0}  \Gamma\left(U_i, \mathscr{H}om_{\mathcal{O}_Y}\left( T_{\mathcal{F}_0}, \frac{T_Y}{T_{\mathcal{F}_0}} \right) \right) \bigoplus \Gamma\left(U_i\cap X, \mathcal{N}_{X/Y}\right) \cong \mathscr{H}om_{\mathcal{O}_Y}\left( T_{\mathcal{F}_0}, \frac{T_Y}{T_{\mathcal{F}_0}} \right)\bigoplus \left(\bigoplus^N \Gamma\left(U_i\cap X, \mathcal{O}_X  \right) \right)\\
T_i &\mapsto \left(D_0 \left(T_i\right), \left( \overline{\left[T_i , f_i^1\right]},..., \overline{ \left[T_i, f_i^N \right] }\right) \right)
\end{align*}}}
and for $r\geq 1$, we define
{\Small{\begin{align*}
&\Gamma\left(U_i, \mathscr{H}om_{\mathcal{O}_Y}\left( \bigwedge^r T_{\mathcal{F}_0}, \frac{T_Y}{T_{\mathcal{F}_0}} \right) \right) \bigoplus \Gamma\left(U_i\cap X, \mathscr{H}om_{\mathcal{O}_X} \left(\bigwedge^{r-1} T_{\mathcal{F}_{X_0}}, \mathcal{N}_{X/Y} \right)\right) \\
& \cong  \Gamma\left(U_i, \mathscr{H}om_{\mathcal{O}_Y}\left( \bigwedge^r T_{\mathcal{F}_0}, \frac{T_Y}{T_{\mathcal{F}_0}} \right) \right) \bigoplus \Gamma\left(U_i\cap X, \bigoplus^N \mathscr{H}om_{\mathcal{O}_X} \left(\bigwedge^{r-1} T_{\mathcal{F}_{X_0}}, \mathcal{O}_X \right)\right)\\
&\xrightarrow{E_r} \Gamma\left(U_i, \mathscr{H}om_{\mathcal{O}_Y}\left( \bigwedge^{r+1} T_{\mathcal{F}_0}, \frac{T_Y}{T_{\mathcal{F}_0}} \right) \right) \bigoplus \Gamma\left(U_i\cap X, \mathscr{H}om_{\mathcal{O}_X} \left(\bigwedge^{r} T_{\mathcal{F}_{X_0}}, \mathcal{N}_{X/Y} \right)\right) \\
& \cong  \Gamma\left(U_i, \mathscr{H}om_{\mathcal{O}_Y}\left( \bigwedge^{r+1} T_{\mathcal{F}_0}, \frac{T_Y}{T_{\mathcal{F}_0}} \right) \right) \bigoplus \Gamma\left(U_i\cap X, \bigoplus^N \mathscr{H}om_{\mathcal{O}_X} \left(\bigwedge^{r} T_{\mathcal{F}_{X_0}}, \mathcal{O}_X \right)\right)\\
&  \left(\phi_i, \psi_i\right) \mapsto \left(D_r \left(\phi_i\right),  \left\{\overline{V_i}  \mapsto  \left( (-1)^{r-1} \overline{\left[\phi_i\left(V_i\right) , f_i^1\right]},..., (-1)^{r-1} \overline{ \left[\phi_i\left(V_i\right), f_i^N \right]}   \right) + \nabla_\mathcal{N}^{r-1}\left(\psi_i\right)\left(\overline{V_i}\right) \right\} \right)
\end{align*}}}
where $V_i\in \Gamma\left(U_i, \bigwedge^{r-1} T_{\mathcal{F}_0}\right)$. We will denote the $i$-th cohomology group of $\left(X, Y, T_{\mathcal{F}_0}\right)^\bullet$ by $\mathbb{H}^i\left(Y, \left(X, Y, T_{\mathcal{F}_0}\right)^\bullet\right)$. We also note that from $\textnormal{(\ref{ivs6})}$, $\mathbb{H}^i \left(Y, \left(X,Y, T_{\mathcal{F}_0}\right)^\bullet \right) \cong \mathbb{H}^i \left(X, \mathcal{K}^\bullet\right)$, where $\mathbb{H}^i \left(Y, \mathcal{K}^\bullet \right)$ is the $i$-th cohomology group of $\mathcal{K}^\bullet: \mathcal{K}^0\to \mathcal{K}^1\to \mathcal{K}^2\to \cdots$.

In the next subsection we will show that the complex of sheaves $(X, Y, T_{\mathcal{F}_0})^\bullet$ will control simultaneous deformations of $X\subset (Y, T_{\mathcal{F}_0})$. In this subsection we will show that the truncated complex of sheaves induced from $(X, Y, T_{\mathcal{F}_0})^\bullet$ which we denote by $\left(X, T_{\mathcal{F}_0}\right)^\bullet$:
{\small{\begin{align*}
\left(X,T_{\mathcal{F}_0}\right)^\bullet : \mathscr{H}om_{\mathcal{O}_Y} \left(T_{\mathcal{F}_0}, \frac{T_Y}{T_{\mathcal{F}_0}}\right)\bigoplus i_*\mathcal{N}_{X/Y} \xrightarrow{E_1}  \mathscr{H}om_{\mathcal{O}_Y}\left( \bigwedge^2 T_{\mathcal{F}_0}, \frac{T_Y}{T_{\mathcal{F}_0}}\right) \bigoplus i_*\left( \mathscr{H}om_{\mathcal{O}_X}\left( T_{\mathcal{F}_{X_0}}, \mathcal{N}_{X/Y} \right) \right) \\
\xrightarrow{E_2} \mathscr{H}om_{\mathcal{O}_Y}\left(\bigwedge^3 T_{\mathcal{F}_0}, \frac{T_Y}{T_{\mathcal{F}_0}} \right) \bigoplus i_*\left( \mathscr{H}om_{\mathcal{O}_X}\left(\bigwedge^3 T_{\mathcal{F}_{X_0}}, \mathcal{N}_{X/Y}\right) \right) \xrightarrow{E_3} \cdots
\end{align*}}}
controls deformations of $\left(X, T_{\mathcal{F}_0}\right)$ with $Y$ fixed.

\begin{proposition}\label{ai6}
Given a non-degenerate invariant closed nonsingular subvariety $X$ of a foliated nonsingular variety $\left(Y, T_{\mathcal{F}_0}\right)$ with $T_{\mathcal{F}_0}$ locally free of rank $p$,
\begin{enumerate}
\item There is a natural identification
\begin{align*}
\textnormal{FDef}_{X\subset \left( Y_{\textnormal{fixed}}, T_{\mathcal{F}_0} \right)} \left( k[\epsilon] \right) \cong \mathbb{H}^0\left(Y, \left(X, T_{\mathcal{F}_0} \right)^\bullet \right)
\end{align*} 
\item Given an infinitesimal foliated deformation $\eta$ of $X\subset \left( Y, T_{\mathcal{F}_0} \right)$ over $A\in \bold{Art}$ and a small extension $e:0\to (t)\to \tilde{A} \to A\to 0$, we can associate an element $o_e(\eta)\in \mathbb{H}^1\left(Y, \left( X, T_{\mathcal{F}_0} \right)^\bullet \right)$, which is zero if and only if there is a lifting of $\eta$ to $\tilde{A}$.
\end{enumerate}
\end{proposition}

\begin{proof}

Let $\mathcal{U}= \left\{U_i \right\}$ be an affine open covering of $Y$ and $I_i=\left(f_i^1,..., f_i^N \right)$ be a foliated ideal of $\Gamma\left(U_i, \mathcal{O}_Y\right)$ defining $U_i\cap X$ such that $\left\{ f_i^1,.., f_i^N \right\}$ is a regular sequence. We keep the notations in subsection \ref{ai1}.

A first-order simultaneous deformations of $X$ in $\left(Y, T_{\mathcal{F}_0}\right)$ with $Y$ fixed over $k[\epsilon]$  fixed is a flat family
\begin{center}
$\begin{CD}
X \subset (Y, T_{\mathcal{F}_0}) @>>> \mathcal{X} \subset (Y\times \textnormal{Spec}(k[\epsilon], T_{\mathcal{F}})\\
@VVV @VVV\\
\textnormal{Spec}(k) @>>> \textnormal{Spec}(k[\epsilon])
\end{CD}$
\end{center}
where $\mathcal{X}$ is determined by a foliated ideal $\mathcal{I}$ generated by  $\left\{ f_i^\alpha + \epsilon g_i^\alpha \right\},\alpha=1,..., N$ for some $g_i^\alpha \in \Gamma(U_i, \mathcal{O}_Y)$. As in the proof of Proposition \ref{fds7}, $\left\{\left(\bar{g}_i^1,..., \bar{g}_i^N \right)\right\}$ defines a global section in $H^0(X, \mathcal{N}_{X/Y})$.  On the other hand since $\left(f_i^1+ \epsilon g_i^1, ..., f_i^N + \epsilon g_i^N \right)$ is a foliated ideal, and $\Gamma(U_i, T_\mathcal{F})$ on $U_i$ is generated by $T_{0i}^\alpha + \epsilon T_i'^\alpha, \alpha=1,...,q$, we have $\left[T_{0i}^\alpha + \epsilon T_i'^\alpha,  f_i^\beta + \epsilon g_i^\beta   \right]= \sum_{\gamma=1}^p \left(f_i^\gamma + \epsilon g_i^\gamma \right) \left(h_{i\alpha\beta}^\gamma + \epsilon g_{i\alpha\beta}^\gamma \right)$ for some $g_{i\alpha\beta}^\gamma\in \Gamma(U_i, \mathcal{O}_Y)$. Then we have $\left[T_{0i}^\alpha, g_i^\beta \right]+ \left[T_i'^\alpha,  f_i^\beta \right]=\sum_{\gamma=1}^p g_i^\gamma h_{i\alpha\beta}^\gamma + \sum_{\gamma=1}^p f_i^\gamma g_{i\alpha\beta}^\gamma$, so that
\begin{align} \label{nns10}
\overline{\left[T_{i}'^\alpha, f_i^\beta \right] } +\left[\overline{T}_{0i}^\alpha, \bar{g}_i^\beta \right] - \sum_{\gamma=1}^p \bar{g}_i^\gamma \bar{h}_{i\alpha\beta}^\gamma=0
\end{align}
Then $\left( \left\{\overline{T_i'}:=\left\{T_{0i}^\alpha\mapsto \overline{T}_i'^\alpha  \right\} \right\}, \left\{ \left(\bar{g}_i^1,..., \bar{g}_i^N \right) \right\}  \right)\in C^0\left( \mathcal{U}, \mathscr{H}om_{\mathcal{O}_Y}\left(T_{\mathcal{F}_0}, \frac{T_Y}{T_{\mathcal{F}_0}} \right)  \right) \bigoplus C^0 \left( \mathcal{U}\cap X, \mathcal{N}_{X/Y} \right)$ defines a global section in $\mathbb{H}^0\left(Y, (X, T_{\mathcal{F}_0})^\bullet \right)$ in the following \v Cech resolution of $(X, T_{\mathcal{F}_0})^\bullet$:
{\Small{\begin{center}
$\begin{CD}
\cdots \\
@AE_2AA \\
C^0\left(\mathcal{U}, \left(\bigwedge^2 T_{\mathcal{F}_0}^* \otimes \frac{T_Y}{T_{\mathcal{F}_0}} \right) \bigoplus i_*\left( T_{\mathcal{F}_{X_0}}^*\otimes \mathcal{N}_{X/Y} \right) \right) @>-\delta >> \cdots \\
@AE_1AA  @AE_1AA \\
C^0\left(\mathcal{U}, \left(T_{\mathcal{F}_0}^*\otimes \frac{T_Y}{T_{\mathcal{F}_0}}\right) \bigoplus i_*\mathcal{N}_{X/Y} \right) @>\delta>> C^1\left(\mathcal{U}, \left(T_{\mathcal{F}_0}^*\otimes \frac{T_Y}{T_{\mathcal{F}_0}}\right) \bigoplus i_*\mathcal{N}_{X/Y}  \right) @>-\delta>>  \cdots
\end{CD}$
\end{center}}}

Next we identify obstructions. Consider a small extension $e:0\to (t) \to \tilde{A} \to A \to 0$. Let $\eta:=\left( \mathcal{X}\subset \left(Y\times \textnormal{Spec}(A), T_\mathcal{F} \right) \right)$ be an infinitesimal simultaneous deformation of $X$ in $\left(Y, T_{\mathcal{F}_0}\right)$ with $Y$ fixed over $A$. Then $\mathcal{X}$ is determined by a foliated ideal sheaf $\mathcal{I}_A$ locally generated by $\left( F_i^1,..., F_i^N \right)$ in $\Gamma(U_i, \mathcal{O}_Y)\otimes A$ such that $F_i^\alpha \equiv f_i^\alpha \otimes 1 \mod \mathfrak{m}_A$, and $\left\{F_i^1,..., F_i^N \right\}$ is a regular sequence. Since $\left( F_i^1,..., F_i^N \right)=\left(F_j^1,..., F_j^N \right)$, we have $F_i^\alpha = \sum_{\beta=1}^N R_{ij\beta}^\alpha F_j^\beta$ for some $R_{ij\beta}^\alpha \in \Gamma\left(U_i\cap U_j, \mathcal{O}_Y\right)\otimes A$ which induces $s_{ij\beta}^\alpha \mod \mathfrak{m}_A$. On the other hand, $T_\mathcal{F}$ on $U_i$ is generated by $T_i^1,..., T_i^p\in \Gamma\left(U_i, T_X\right)\otimes A$ which induces $T_{0i}^\alpha,\alpha=1,..., p, \mod \mathfrak{m}_A$ such that $T_i^\alpha=\sum_{\beta=1}^p r_{ij}^{\alpha\beta} T_j^\beta$ for some $r_{ij}^{\alpha\beta}\in \Gamma\left( U_{ij}, \mathcal{O}_Y \right)\otimes A$ which induces $r_{0ij}^{\alpha\beta}$, and $\left[T_i^\alpha, T_i^\beta \right]= \sum_{\gamma=1}^p g_{i\alpha\beta}^\gamma T_i^\gamma$ for some $g_{i\alpha\beta}^\gamma \in \Gamma(U_i, \mathcal{O}_Y)\otimes A$ which induces $g_{0i\alpha\beta}^\gamma$. Since $\left(F_i^1,..., F_i^N \right)$ is a foliated ideal, we have $\left[ T_i^\alpha, F_i^\beta \right]=\sum_{\gamma=1}^N F_i^\gamma H_{i\alpha\beta}^\gamma$ for some $H_{i\alpha\beta}^\gamma \in \Gamma(U_i, \mathcal{O}_Y)\otimes A$ which induces $h_{i\alpha\beta}^\gamma$. Let $\tilde{F}_i^\alpha \in \Gamma(U_i, \mathcal{O}_Y)\otimes \tilde{A}$ be an arbitrary lifting of $F_i^\alpha$, $\tilde{R}_{ij\beta}^\alpha\in \Gamma(U_{ij}, \mathcal{O}_Y)\otimes \tilde{A}$ be an arbitrary lifting of $R_{ij\beta}^\alpha$, $\tilde{H}_{i\alpha\beta}^\gamma \in \Gamma(U_i, \mathcal{O}_Y)\otimes \tilde{A}$ be an arbitrary lifting of $H_{i\alpha\beta}^\gamma$, and $\tilde{T}_i^\alpha\in \Gamma(U_i, T_Y)\otimes \tilde{A}$ be an arbitrary lifting of $T_i^\alpha,\alpha=1,...,p$, and $\tilde{r}_{ij}^{\alpha\beta}\in \Gamma(U_{ij}, Y)\otimes \tilde{A}$ be an arbitrary lifting of $r_{ij}^{\alpha\beta}$, and $\tilde{g}_{i\alpha\beta}^\gamma\in \Gamma(U_i, \mathcal{O}_Y)\otimes \tilde{A}$ be an arbitrary lifting of $g_{i\alpha\beta}^\gamma$. Then $\left[\tilde{T}_i^\alpha, \tilde{F}_i^\beta \right]- \sum_{\gamma=1}^N \tilde{F}_i^\gamma \tilde{H}_{i\alpha\beta}^\gamma=t G_i^{\alpha\beta}\in \Gamma(U_i, \mathcal{O}_Y)$ for some $G_i^{\alpha\beta}\in \Gamma(U_i, \mathcal{O}_Y)$, and $\tilde{F}_i^\alpha- \sum_{\beta=1}^N \tilde{R}_{ij\beta}^\alpha \tilde{F}_j^\beta= t B_{ij}^\alpha$ for some $B_{ij}^\alpha \in \Gamma(U_{ij}, \mathcal{O}_Y)$. Then we define $\phi_i\in \Gamma\left(U_i\cap X,  \mathscr{H}om_{\mathcal{O}_X}\left( T_{\mathcal{F}_{X_0}}, \mathcal{N}_{X/Y} \right) \right)$ as in $\textnormal{(\ref{nns1})}$ and $\left(\overline{B}_{ij}^1,..., \overline{B}_{ij}^N \right)\in \Gamma\left( U_{ij}\cap X, \mathcal{N}_{X/Y} \right)\cong \bigoplus^N \Gamma\left(U_{ij} \cap X , \mathcal{O}_X \right)$. On the other hand, $\tilde{T}_i^\alpha - \sum_{\beta=1}^p \tilde{r}_{ij}^{\alpha\beta} \tilde{T}_j^\beta= tW_{ij}^\alpha$ for some $W_{ij}^\alpha\in \Gamma(U_{ij}, T_X)$ and $\left[\tilde{T}_i^\alpha, \tilde{T}_i^\beta \right] - \sum_{\gamma=1}^p \tilde{g}_{i\alpha\beta}^\gamma \tilde{T}_i^\gamma= tP_i^{\alpha\beta}$ for some $P_i^{\alpha\beta}\in \Gamma\left(U_i, T_Y \right)$. We define $W_{ij}:\Gamma\left(U_{ij}, T_{\mathcal{F}_0}\right)\to \Gamma\left(U_{ij}, \frac{T_Y}{T_{\mathcal{F}_0}}\right), T_{0i}^\alpha \mapsto \overline{W_{ij}^\alpha}$, and $P_i:\Gamma\left(U_i, \bigwedge^2 T_{\mathcal{F}_0} \right) \to \Gamma\left(U_i, \frac{T_X}{T_{\mathcal{F}_0} } \right), T_{0i}^\alpha \wedge T_{0i}^\beta \mapsto \overline{P_i^{\alpha\beta}}$. We will show that $\left\{ \left(P_i, \phi_i \right)\right\} \bigoplus \left\{\left(-W_{ij}  \right), \left( -\overline{B}_{ij}^1,..., -\overline{B}_{ij}^N \right) \right\}$ defines a $1$-cocycle in the above \v Cech resolution of $\left( X, Y , T_{\mathcal{F}_0} \right)^\bullet$. We note that we have shown in Part II that $D_2\left( P_i \right)=0, -\delta(\{P_i\})+D_1\left(\left\{-W_{ij}\right\}\right)=0$, and $-\delta\left(\left\{ - W_{ij} \right\} \right)=0$.

 First we show that $E_2\left(\left\{ \left( P_i, \phi_i \right) \right\} \right)=0$. In fact, we note that
{\small{\begin{align*}
t\left[ \tilde{T}_{i}^\eta,  G_i^{\alpha\beta} \right] &=\left[ \tilde{T}_{i}^\eta, \left[ \tilde{T}_{i}^\alpha, \tilde{F}_i^\beta   \right] - \sum_{\gamma=1}^N \tilde{F}_i^\gamma \tilde{H}_{i\alpha\beta}^\gamma \right] =  \left[ \tilde{T}_{i}^\alpha, \left[ \tilde{T}_{i}^\eta, \tilde{F}_i^\beta  \right] \right] + \left[\left[ \tilde{T}_{i}^\eta, \tilde{T}_{i}^\alpha    \right], \tilde{F}_i^\beta\right]-\sum_{\gamma=1}^N \left[ \tilde{T}_{i}^\eta, \tilde{F}_i^\gamma  \right] \tilde{H}_{i\alpha\beta}^\gamma - \sum_{\gamma=1}^N \tilde{F}_i^\gamma \left[ \tilde{T}_{i}^\eta, \tilde{H}_{i\alpha\beta}^\gamma   \right]\\
&= \left[ \tilde{T}_{i}^\alpha,  t G_i^{\eta\beta}+  \sum_{\gamma=1}^N \tilde{F}_i^\gamma \tilde{H}_{i\eta \beta}^\gamma \right]+t \left[ P_i^{\eta \alpha}, f_i^\beta \right] + \sum_{\gamma=1}^p \tilde{g}_{i\eta \alpha}^\gamma \left[\tilde{T}_{i}^\gamma, \tilde{F}_i^\beta \right] - \sum_{\gamma=1}^N \left(tG_i^{\eta \gamma}+ \sum_{\delta=1}^N \tilde{F}_i^\delta \tilde{H}_{i\eta \gamma}^\delta \right)\tilde{H}_{i\alpha \beta}^\gamma - \sum_{\delta=1}^N \tilde{F}_i^\delta \left[ \tilde{T}_{i}^\eta, \tilde{H}_{i\alpha\beta}^\delta \right] \\
&=t\left[T_{0i}^\alpha, G_i^{\eta \beta} \right] + \sum_{\gamma=1}^N \left[ \tilde{T}_{i}^\alpha, \tilde{F}_i^\gamma \right] \tilde{H}_{i\eta \beta}^\gamma + \sum_{\gamma=1}^N \tilde{F}_i^\gamma\left[ \tilde{T}_{i}^\alpha, \tilde{H}_{i\eta\beta}^\gamma \right] + t \left[ P_i^{\eta\alpha}, f_i^\beta \right] +\sum_{\gamma=1}^p \tilde{g}_{i\eta \alpha}^\gamma \left( tG_i^{\gamma\beta} +\sum_{\delta=1}^N\tilde{F}_i^\delta\tilde{H}_{i\gamma\beta}^\delta    \right)\\
&- t\sum_{\gamma=1}^N G_i^{\eta \gamma} h_{i\alpha \beta}^\gamma - \sum_{\gamma, \delta=1}^N \tilde{F}_i^\delta \tilde{H}_{i\eta \gamma}^\delta \tilde{H}_{i\alpha\beta}^\gamma - \sum_{\delta=1}^N \tilde{F}_i^\delta\left[ \tilde{T}_{i}^\eta, \tilde{H}_{i\alpha\beta}^\delta  \right] \\
&= t\left[ T_{0i}^\alpha, G_i^{\eta \beta}  \right] + \sum_{\gamma=1}^N \left( t G_i^{\alpha \gamma}+ \sum_{\delta=1}^N \tilde{F}_i^\delta \tilde{H}_{i\alpha \gamma}^\delta   \right) \tilde{H}_{i\eta\beta}^\gamma + \sum_{\delta=1}^N \tilde{F}_i^\delta \left[ T_{0i}^\alpha, \tilde{H}_{i\eta\beta}^\delta  \right]+t \left[P_i^{\eta\alpha}, f_i^\beta \right] - t\sum_{\gamma=1}^p g_{i\alpha \eta}^\gamma G_i^{\gamma \beta} -\sum_{\gamma=1}^p \tilde{g}_{i\alpha\eta}^\gamma \tilde{F}_i^\delta \tilde{H}_{i\gamma\beta}^\delta\\
&- t\sum_{\gamma=1}^N G_i^{\eta \gamma} h_{i\alpha \beta}^\gamma - \sum_{\gamma, \delta=1}^N \tilde{F}_i^\delta \tilde{H}_{i\eta \gamma}^\delta \tilde{H}_{i\alpha\beta}^\gamma - \sum_{\delta=1}^N \tilde{F}_i^\delta\left[ \tilde{T}_{i}^\eta, \tilde{H}_{i\alpha\beta}^\delta  \right]
\end{align*}}}
Then we have
\begin{align}
&t\left( -\left[ P_i^{\alpha \eta} , f_i^\beta \right]+ \left[ T_{0i}^\alpha,  G_i^{\eta \beta}  \right] - \sum_{\gamma=1}^N G_i^{\eta \gamma} h_{i\alpha\beta}^\gamma -\left[T_{0i}^\eta, G_i^{\alpha\beta} \right] + \sum_{\gamma=1}^N G_i^{\alpha \gamma} h_{i\eta \beta}^\gamma  - \sum_{\gamma=1}^p g_{i\alpha \eta}^\gamma G_i^{\gamma \beta} \right)\label{ab3} \\
&+\sum_{\delta=1}^N\tilde{F}_i^\delta \left( \sum_{\gamma=1}^N \tilde{H}_{i\alpha \gamma}^\delta \tilde{H}_{i\eta \beta}^\gamma  +\left[\tilde{T}_{i}^\alpha, \tilde{H}_{i\eta \beta}^\delta \right] - \sum_{\gamma=1}^p g_{i\alpha \eta}^\gamma \tilde{H}_{i\gamma\beta}^\delta - \sum_{\gamma=1}^N \tilde{H}_{i\eta \gamma}^\delta \tilde{H}_{i\alpha\beta}^\gamma - \left[ \tilde{T}_{i}^\eta, \tilde{H}_{i\alpha\beta}^\delta \right] \right) =0 \notag
\end{align}
As in the same argument with $\textnormal{(\ref{nns2})}$, we have
\begin{align*}
t\left( - \left[ P_i^{\alpha \eta}, f_i^\beta \right] +\left[ T_{0i}^\alpha,  G_i^{\eta \beta}  \right] - \sum_{\gamma=1}^N G_i^{\eta \gamma} h_{i\alpha\beta}^\gamma -\left[T_{0i}^\eta, G_i^{\alpha\beta} \right] + \sum_{\gamma=1}^N G_i^{\alpha \gamma} h_{i\eta \beta}^\gamma  - \sum_{\gamma=1}^p g_{i\alpha \eta}^\gamma G_i^{\gamma \beta} \right)+\sum_{\delta=1}^N f_i^\delta t C_i^\delta=0
\end{align*}
for some $C_i^\delta \in \Gamma\left( U_i, \mathcal{O}_Y \right)$. By taking $-$, i.e. restricting to $X$, we have
\begin{align*}
- \overline{\left[ P_i^{\alpha\eta}, f_i^\beta \right] } +\left[ \overline{T}_{0i}^\alpha,  \bar{G}_i^{\eta \beta}  \right] - \sum_{\gamma=1}^N \bar{G}_i^{\eta \gamma} \bar{h}_{i\alpha\beta}^\gamma -\left[ \overline{T}_{0i}^\eta, \bar{G}_i^{\alpha\beta} \right] + \sum_{\gamma=1}^N \bar{G}_i^{\alpha \gamma} \bar{h}_{i\eta \beta}^\gamma  - \sum_{\gamma=1}^p \bar{g}_{i\alpha \eta}^\gamma \bar{G}_i^{\gamma \beta}=0
\end{align*}
This implies $E_2\left(\left\{ \left( P_i, \phi_i \right) \right\} \right)=0$. Next we show that $-\delta\left(\left\{\left( P_i, \phi_i \right) \right\} \right) + E_1\left( \left\{\left(- W_{ij}, \left( - \bar{B}_{ij}^1,..., \bar{B}_{ij}^N \right) \right) \right\} \right)=0$. In fact, we note that

{\small{\begin{align*}
&t\left[ T_{0i}^\alpha, B_{ij}^\beta \right]  = \left[ \tilde{T}_i^\alpha, \tilde{F}_i^\beta- \sum_{\eta=1}^N \tilde{R}_{ij\eta}^\beta \tilde{F}_j^\eta   \right] =\left[\tilde{T}_i^\alpha, \tilde{F}_i^\beta  \right] - \sum_{\eta=1}^N \left[\tilde{T}_i^\alpha,  \tilde{R}_{ij\eta}^\beta \right]\tilde{F}_j^\eta -\sum_{\eta=1}^N \tilde{R}_{ij\eta}^\beta\left[ t W_{ij}^\alpha + \sum_{\gamma=1}^p \tilde{r}_{ij}^{\alpha \gamma} \tilde{T}_j^\gamma  , \tilde{F}_j^\eta   \right] \\
 &= t G_i^{\alpha\beta} + \sum_{\gamma=1}^p\tilde{F}_i^\gamma \tilde{H}_{i\alpha\beta}^\gamma - \sum_{\eta=1}^N \left[\tilde{T}_i^\alpha, \tilde{R}_{ij\eta}^\beta \right] \tilde{F}_j^\eta - t\sum_{\eta=1}^N s_{ij\eta}^\beta \left[ W_{ij}^\alpha, f_j^\eta\right] - \sum_{\eta=1}^N \sum_{\gamma=1}^p \tilde{R}_{ij\eta}^\beta \tilde{r}_{ij}^{\alpha \gamma}\left( tG_j^{\gamma\eta} + \sum_{\xi=1}^N \tilde{F}_j^\xi \tilde{H}_{j\gamma \eta}^\xi   \right)\\
 &= t G_i^{\alpha\beta} + \sum_{\gamma=1}^N \left( tB_{ij}^\gamma + \sum_{\eta=1}^N \tilde{R}_{ij\eta}^\gamma \tilde{F}_j^\eta \right)\tilde{H}_{i\alpha\beta}^\gamma  - \sum_{\eta=1}^N \left[ \tilde{T}_i^\alpha, \tilde{R}_{ij\eta}^\beta \right] \tilde{F}_j^\eta - t\sum_{\eta=1}^N s_{ij\eta}^\beta \left[W_{ij}^\alpha, f_j^\eta \right] - t\sum_{\eta=1}^N \sum_{\gamma=1}^p s_{ij\eta}^\beta r_{0ij}^{\alpha \gamma} G_j^{\gamma \eta} - \sum_{\xi,\eta=1}^N \sum_{\gamma=1}^p \tilde{R}_{ij\xi}^\beta \tilde{r}_{ij}^{\alpha \gamma} \tilde{F}_j^\eta \tilde{H}_{j\gamma \xi}^\eta
\end{align*}}}
Then we have
{\small{\begin{align}\label{ai4}
&t\left(\sum_{\eta=1}^N s_{ij\eta}^\beta\left[ W_{ij}^\alpha, f_j^\eta \right]+\left[ T_{0i}^\alpha, B_{ij}^\beta\right] - \sum_{\gamma=1}^N B_{ij}^\gamma h_{i\alpha\beta}^\gamma - G_i^{\alpha\beta}+\sum_{\gamma=1}^p \sum_{\eta=1}^N r_{0ij}^{\alpha \gamma} s_{ij\eta}^\beta G_j^{\gamma\eta} \right) \\
&+ \sum_{\eta=1}^N \tilde{F}_j^\eta \left(\left[ \tilde{T}_{i}^\alpha, \tilde{R}_{ij\eta}^\beta \right]  - \sum_{\gamma=1}^N \tilde{R}_{ij\eta}^\gamma \tilde{H}_{i\alpha\beta}^\gamma + \sum_{\gamma=1}^p \sum_{\xi=1}^N \tilde{r}_{ij}^{\alpha \gamma} \tilde{R}_{ij\xi}^\beta \tilde{H}_{\gamma \xi}^\eta \right) =0 \notag
\end{align}}}
As in the same argument with $\textnormal{(\ref{nns5})}$, we have
{\small{\begin{align}
t\left( \sum_{\eta=1}^N s_{ij\eta}^\beta \left[ W_{ij}^\alpha , f_j^\eta \right] + \left[ T_{0i}^\alpha, B_{ij}^\beta\right] - \sum_{\gamma=1}^N B_{ij}^\gamma h_{i\alpha\beta}^\gamma - G_i^{\alpha\beta}+\sum_{\gamma=1}^p \sum_{\eta=1}^N r_{0ij}^{\alpha \gamma} s_{ij\eta}^\beta G_j^{\gamma\eta} \right) + \sum_{\eta=1}^N f_j^\eta t M_j^\eta =0
\end{align}}}
for some $M_j^{\eta}\in \Gamma\left( U_{ij}, \mathcal{O}_Y \right)$. Then by taking $-$, i.e. restricting to $X$, we obtain
\begin{align*}
\overline{\left[ W_{ij}^\alpha, f_i^\beta \right]} + \left[ \overline{T}_{0i}^\alpha, \bar{B}_{ij}^\beta\right] - \sum_{\gamma=1}^N \bar{B}_{ij}^\gamma \bar{h}_{i\alpha\beta}^\gamma - \bar{G}_i^{\alpha\beta}+\sum_{\gamma=1}^p \sum_{\eta=1}^N \bar{r}_{0ij}^{\alpha \gamma} \bar{s}_{ij\eta}^\beta \bar{G}_j^{\gamma\eta} = 0
\end{align*}
This implies that $-\delta\left(\left\{\left( P_i, \phi_i \right) \right\} \right) + E_1\left( \left\{\left(- W_{ij}, \left( - \bar{B}_{ij}^1,..., \bar{B}_{ij}^N \right) \right) \right\} \right)=0$.

We note that $-\delta\left( \left\{-\bar{B}_{ij}^1,..., -\bar{B}_{ij}^N \right\} \right)=0$ follows from $\textnormal{(\ref{nns6})}$ in the proof of Proposition \ref{fds7}. This proves the claim.

Now we choose another arbitrary lifting $\tilde{F}_i'^\alpha \in \Gamma\left( U_i , \mathcal{O}_Y \right)\otimes \tilde{A}$, another arbitrary lifting $\tilde{R}_{ij\beta}'^\alpha\in \Gamma\left( U_{ij}, \mathcal{O}_Y \right)\otimes \tilde{A}$ of $R_{ij\beta}^\alpha$, and another arbitrary lifting $\tilde{H}_{i\alpha\beta}'^\gamma\in \Gamma\left( U_i, \mathcal{O}_Y \right)\otimes \tilde{A}$ of $H_{i\alpha\beta}^\gamma$. On the other hand, we choose another arbitrary lifting $\tilde{T}_i'^\alpha \in \Gamma \left( U_i, T_X \right)\otimes \tilde{A}$ of $T_i^\alpha$, another arbitrary lifting $\tilde{r}_{ij}'^{\alpha\beta} \in \Gamma\left( U_{ij}, \mathcal{O}_Y \right)\otimes \tilde{A}$ of $r_{ij}^{\alpha\beta}$, and another arbitrary lifting $\tilde{g}_{i\alpha\beta}'^\gamma \in \Gamma\left( U_i, \mathcal{O}_Y \right)\otimes \tilde{A}$ of $\tilde{g}_{i\alpha\beta}^\gamma$. We show that the associated cohomology class $b:= \left\{ \left( P_i', \phi_i' \right) \right\} \bigoplus \left\{ \left( - W_{ij}'\right), \left(-\overline{B}_{ij}'^1,..., -\overline{B}_{ij}'^N  \right) \right\}$ is cohomologous to $a:= \left\{ \left( P_i, \phi_i \right) \right\} \bigoplus \left\{ \left( -W_{ij} \right) , \left( - \overline{B}_{ij}^1,..., - \overline{B}_{ij}^N \right) \right\}$. We note that $\tilde{F}_i'^\alpha= \tilde{F}_i^\alpha + t A_i^\alpha$ for some $A_i^\alpha\in\Gamma\left( U_i, \mathcal{O}_Y \right)$, $\tilde{R}_{ij\beta}'^\alpha=\tilde{R}_{ij\beta}^\alpha +t C_{ij\beta}^\alpha$ for some $C_{ij\beta}^\alpha \in \Gamma\left(U_i\cap U_j, \mathcal{O}_Y \right)$, and $\tilde{H}_{i\alpha\beta}'^\gamma= \tilde{H}_{i\alpha\beta}^\gamma + t B_{i\alpha\beta}^\gamma$ for some $B_{i\alpha\beta}^\gamma \in \Gamma\left( U_i, \mathcal{O}_Y \right)$. On the other hand, $\tilde{T}_i'^\alpha= \tilde{T}_i^\alpha + t Y_i^\alpha $ for some $Y_i^\alpha \in \Gamma\left( U_i, T_Y \right)$, $\tilde{r}_{ij}'^{\alpha\beta} =\tilde{r}_{ij}^{\alpha\beta}+ t s_{ij}^{\alpha\beta}$ for some $s_{ij}^{\alpha\beta}\in \Gamma\left( U_{ij}, \mathcal{O}_Y \right)$, and $\tilde{g}_{i\alpha\beta}'^\gamma = \tilde{g}_{i\alpha\beta}^\gamma + t e_{i\alpha\beta}^\gamma$ for some $e_{i\alpha\beta}^\gamma \in \Gamma\left( U_i, \mathcal{O}_Y \right)$. We define $Y_i\in \Gamma\left( U_i, \mathscr{H}om_{\mathcal{O}_Y}\left( T_{\mathcal{F}_0}, \frac{T_Y}{T_{\mathcal{F}_0}} \right) \right)$ by $Y_i:\Gamma\left( U_i, T_{\mathcal{F}_0} \right)\to \Gamma\left( U_i, \frac{T_Y}{T_{\mathcal{F}_0}} \right), T_{0i}^\alpha \mapsto \overline{Y_i^\alpha}$. Then we have shown in Part II that $D_1\left( \left\{ Y_i \right\}\right)=\left\{ P_i' - P_i \right\}$ and $\delta\left( \left\{ Y_i \right\} \right)=\left\{- W_{ij}'-\left(- W_{ij} \right) \right\}$. On the other hand, we note that
\begin{align*}
t\left(G_i'^{\alpha\beta} - G_i^{\alpha\beta} \right) &= \left[ \tilde{T}_{i}'^\alpha, \tilde{F}_i'^\beta \right]- \sum_{\gamma=1}^N \tilde{F}_i'^\gamma \tilde{H}_{i\alpha\beta}'^\gamma - \left[ \tilde{T}_{i}^\alpha \tilde{F}_i^\beta \right] + \sum_{\gamma=1}^N \tilde{F}_i^\gamma \tilde{H}_{i\alpha\beta}^\gamma\\
        &= \left[ \tilde{T}_{i}^\alpha + t Y_i^\alpha , \tilde{F}_i^\beta + t A_i^\beta\right] - \sum_{\gamma=1}^N \left( \tilde{F}_i^\gamma + t A_i^\gamma \right)\left( \tilde{H}_{i\alpha\beta}^\gamma + t B_{i\alpha\beta}^\gamma \right) - \left[ \tilde{T}_i^\alpha, \tilde{F}_i^\beta \right] +  \sum_{\gamma=1}^N \tilde{F}_i^\gamma \tilde{H}_{i\alpha\beta}^\gamma\\
        &=t\left[ Y_i^\alpha, f_i^\beta \right] + t\left[ T_{0i}^\alpha, A_i^\beta \right] - t\sum_{\gamma=1}^N A_i^\gamma h_{i\alpha\beta}^\gamma - t\sum_{\gamma=1}^N f_i^\gamma B_{i\alpha\beta}^\gamma
\end{align*}

By restricting to $X$, we have
\begin{align}\label{nns16}
\bar{G}_i'^{\alpha\beta}- \bar{G}_i^{\alpha\beta}=  \overline{\left[ Y_i^\alpha , f_i^\beta \right]} + \left[ \overline{T}_{0i}^\alpha , \bar{A}_i^\alpha \right] - \sum_{\gamma=1}^N \bar{A}_i^\gamma \bar{h}_{i\alpha\beta}^\gamma
\end{align}
 This implies that $E_1\left(\left\{Y_i \right\},\left\{ \left(\bar{A}_i^1,..., \bar{A}_I^N \right) \right\} \right)=\left(\left\{ P_i' - P_i \right\}, \left\{ \phi_i' - \phi_i \right\} \right)$. As in $\textnormal{(\ref{nns7})}$ we have $\delta\left(\left(\bar{A}_i^1,...,  \bar{A}_i^N \right) \right) = \left\{ -\bar{B}_{ij}'^1+ \bar{B}_{ij}^1\right.$ $\left. ,..., -\bar{B}_{ij}'^N + \bar{B}_{ij}^N  \right\}$. Hence $\left\{ Y_i\right\}\bigoplus \left\{\left(\bar{A}_i^1,..., \bar{A}_i^N \right)\right\}\in C^0\left( \mathcal{U}, \mathscr{H}om_{\mathcal{O}_Y}\left( T_{\mathcal{F}_0} , \frac{T_Y}{T_{\mathcal{F}_0}} \right)\right) \bigoplus C^0\left( \mathcal{U}\cap X, \mathcal{N}_{X/Y} \right)$ is mapped to $b-a$, so that $a$ is cohomologous to $b$. So given a small extension $e:0\to (t) \to \tilde{A} \to A \to 0$ and an infinitesimal simultaneous deformation of $X$ in $\left( Y, T_{\mathcal{F}_0} \right)$ with $Y$ fixed over $A$, we can associate an element $o_\eta(e):=$ the cohomology class of $a\in \mathbb{H}^1\left( Y, \left( X, T_{\mathcal{F}_0} \right)^\bullet \right)$. 
 
 We note that $o_\eta(e)=0$ if and only if there exists a collection $\left\{ \tilde{F}_i^\alpha \right\}, \left\{\tilde{H}_{i\alpha\beta}^\gamma \right\}, \left\{ \tilde{R}_{ij\beta}^\alpha \right\},\left\{ \tilde{T}_i^\alpha \right\}, \left\{ \tilde{r}_{ij}^{\alpha\beta}\right\}$ and $\left\{ \tilde{g}_{i\alpha\beta}^\gamma \right\}$ such that the associated cohomology class of $\left\{\left( P_i, \phi_i \right) \right\} \bigoplus \left\{ \left( - W_{ij} \right) ,\left(-\overline{B}_{ij}^1,..., -\overline{B}_{ij}^N \right) \right\}$ is $0$. This implies that there exist $\left\{ \left( -K_i^1,..., -K_i^N \right) \right\} \in C^0\left( \mathcal{U}\cap X, \mathcal{N}_{X/Y} \right)$ and $\left\{ X_i \right\} \in C^0\left( \mathcal{U} , \mathscr{H}om_{\mathcal{O}_Y}\left(  T_{\mathcal{F}_0}, \frac{T_Y}{T_{\mathcal{F}_0}} \right) \right)$ where $X_i:\Gamma\left( U_i, T_{\mathcal{F}_0} \right)\to \Gamma\left( U_i , \frac{T_X}{ T_{\mathcal{F}_0}} \right)$ with $X_i^\alpha \in \Gamma\left( U_i, T_X \right)$ such that $X_j- X_i= - W_{ij}$ and $D_1\left(X_i \right)= P_i$, and $\delta\left(\left\{ \left( - K_i^1,..., - K_i^N \right) \right\}\right)=\left\{ \left( - \bar{B}_{ij}^1,..., - \bar{B}_{ij}^N \right) \right\}$ and $E_1\left(\left\{ X_i \right\} , \left\{\left(- K_i^1,..., - K_i^N \right) \right\}\right)=\left\{\left( P_i, \phi_i \right) \right\}$. Then as in Part II, we have $ \tilde{T}_i^\alpha - tX_i^\alpha  = \sum_{\beta=1}^p \left(\tilde{r}_{ij}^{\alpha\beta}- tv_{ij}^{\alpha\beta} \right)\left(\tilde{T}_j^\beta - t X_j^\beta \right)$ for some $v_{ij}^{\alpha\beta}\in \Gamma\left( U_{ij}, \mathcal{O}_Y \right)$ and $\left[ \tilde{T}_i^\alpha- t X_i^\alpha, \tilde{T}_i^\beta - t X_i^\beta \right] - \sum_{\gamma=1}^p\left( \tilde{g}_{i\alpha\beta}^\gamma + t l_{i\alpha\beta}^\gamma  \right)\left(\tilde{T}_i^\gamma - t X_i^\gamma \right)$ for some $l_{i\alpha\beta}^\gamma \in \Gamma\left(U_i, \mathcal{O}_Y \right)$. On the other hand, as in $\textnormal{(\ref{nns8})}$, we have $\tilde{F}_i^\alpha - \sum_{\beta=1}^N \tilde{R}_{ij\beta}^\alpha \tilde{F}_j^\beta =  \sum_{\beta=1}^N \left( \tilde{R}_{ij\beta}^\alpha + tQ_j^{\alpha\beta} \right)\left( \tilde{F}_j^\beta + t \tilde{K}_j^\beta \right)$. This implies that $\left\{\left( \tilde{F}_i^1 +t \tilde{K}_i^1,..., \tilde{F}_i^N + t \tilde{K}_i^N \right)  \right\}$ defines an ideal sheaf on $Y \times \textnormal{Spec}\left(\tilde{A} \right)$. We note that we have $\overline{-\left[ X_i^\alpha, f_i^\beta \right]} + \left[ \overline{T}_{0i}^\alpha , K_i^\beta \right]- \sum_{\gamma=1}^N K_i^\gamma \bar{h}_{i\alpha\beta}^\gamma + \bar{G}_i^{\alpha\beta}=0$, so that $-\left[ X_i^\alpha, f_i^\beta \right] + \left[{T}_{0i}^\alpha, \tilde{K}_i^\beta \right]- \sum_{\gamma=1}^N \tilde{K}_i^\gamma h_{i\alpha\beta}^\gamma + {G}_i^{\alpha\beta} = \sum_{\gamma=1}^N f_i^\gamma P_i^\gamma$ for some $P_i^\gamma \in \Gamma\left( U_i, \mathcal{O}_Y \right)$. Then we have
\begin{align}
&\left[ \tilde{T}_{i}^\alpha, \tilde{F}_i^\beta\right] - \sum_{\gamma=1}^N \tilde{F}_i^\gamma \tilde{H}_{i\alpha\beta}^\gamma= t G_i^{\alpha\beta}= \left[ t X_i^\alpha, \tilde{F}_i^\beta\right]  -\left[ \tilde{T}_{i}^\alpha, t \tilde{K}_i^\beta \right] +\sum_{\gamma=1}^N t \tilde{K}_i^\gamma \tilde{H}_{i\alpha\beta}^\gamma +\sum_{\gamma=1}^N \tilde{F}_i^\gamma tP_i^\gamma \notag \\
&\Longrightarrow \left[ \tilde{T}_{i}^\alpha - tX_i^\alpha, \tilde{F}_i^\beta+ t\tilde{K}_i^\beta \right] = \sum_{\gamma=1}^N \left(\tilde{F}_i^\gamma + t \tilde{K}_i^\gamma \right) \left( \tilde{H}_{i\alpha\beta}^\gamma + tP_i^\gamma    \right) \label{nns18}
\end{align}
This implies that $\left( \tilde{F}_i^1+ t\tilde{K}_i^1,..., \tilde{F}_i^N + t \tilde{K}_i^N \right)$ is a foliated ideal. Hence there is a lifting of $\eta$ to $\tilde{A}$. This completes the proof of Proposition \ref{ai6}.

\end{proof}

\subsection{Relationship between $\textnormal{FDef}_{X\subset ( Y, T_{\mathcal{F}_0})_{\textnormal{fixed}}}, \textnormal{FDef}_{X \subset \left( Y_{\textnormal{fixed}}, T_{\mathcal{F}_0}\right)}$, and $\textnormal{FDef}_{T_{\mathcal{F}_0}}$ }\

Let $X$ be a non-degenerate invariant closed nonsingular subvariety of a foliated nonsingular variety $\left( Y, T_{\mathcal{F}_0} \right)$ with $T_{\mathcal{F}_0}$ locally free. Then we have the natural morphisms of functors
\begin{align*}
\textnormal{FDef}_{X\subset ( Y, T_{\mathcal{F}_0})_{\textnormal{fixed}}}  \to \textnormal{FDef}_{X \subset \left( Y_{\textnormal{fixed}}, T_{\mathcal{F}_0}\right)} \to \textnormal{FDef}_{T_{\mathcal{F}_0}}
\end{align*}
where $\textnormal{FDef}_{T_{\mathcal{F}_0}}$ is the functor of Artin rings of foliated deformations of $\left( Y, T_{\mathcal{F}_0} \right)$ with $Y$ fixed (see Part II). The relationship between $\textnormal{FDef}_{X\subset ( Y, T_{\mathcal{F}_0})_{\textnormal{fixed}}}, \textnormal{FDef}_{X \subset \left( Y_{\textnormal{fixed}}, T_{\mathcal{F}_0}\right)}$ and $ \textnormal{FDef}_{T_{\mathcal{F}_0}}$ is expressed by the following exact sequence
{\small{\begin{center}
$\begin{CD}
@. \cdots @. \cdots @. \cdots \\
@. @AAA @AAA @AAA \\
0@>>> i_*\left(\bigwedge^2 T_{\mathcal{F}_{X_0}}^*\otimes \mathcal{N}_{X/Y} \right) @>>> \left(\bigwedge^3 T_{\mathcal{F}_0}\otimes\frac{T_Y}{T_{\mathcal{F}_0}} \right)\bigoplus i_*\left( \bigwedge^2 T_{\mathcal{F}_0}^*\otimes \mathcal{N}_{X/Y} \right) @>>> \bigwedge^3 T_{\mathcal{F}_0}^*\otimes \frac{T_Y}{T_{\mathcal{F}_0}} @>>> 0 \\
@. @AAA @AAA @AAA \\
0@>>> i_*\left(T_{\mathcal{F}_{X_0}}^*\otimes \mathcal{N}_{X/Y}  \right) @>>> \left(\bigwedge^2 T_{\mathcal{F}_0}^*\otimes \frac{T_Y}{T_{\mathcal{F}_0}}\right) \bigoplus i_*\left(T_{\mathcal{F}_{X_0}}^*\otimes \mathcal{N}_{X/Y}  \right) @>>> \bigwedge^2 T_{\mathcal{F}_0}^*\otimes \frac{T_Y}{T_{\mathcal{F}_0}} @>>> 0\\
@. @AAA @AAA @AAA \\
0@>>> i_* \mathcal{N}_{X/Y} @>>> \left(T_{\mathcal{F}_0}^*\otimes\frac{T_Y}{T_{\mathcal{F}_0}}\right)\bigoplus i_* \mathcal{N}_{X/Y} @>>> T_{\mathcal{F}_0}^*\otimes \frac{T_Y}{T_{\mathcal{F}_0}} @>>> 0 
\end{CD}$
\end{center}}}

This induces the long exact sequence
{\small{\begin{align} \label{f2}
0 &\to \mathbb{H}^0(X , \mathcal{N}_{X/Y}^\bullet) \to \mathbb{H}^0\left(Y, (X, T_{\mathcal{F}_0})^\bullet \right) \to \mathbb{H}^0\left( Y, \mathscr{H}om_{\mathcal{O}_Y}\left( T_{\mathcal{F}_0}, \frac{T_Y}{T_{\mathcal{F}_0}}\right)^\bullet \right) \to \mathbb{H}^1\left( X, \mathcal{N}_{X/Y}^\bullet \right) \to \mathbb{H}^1\left( Y, (X, T_{\mathcal{F}_0})^\bullet \right)\\
&\to \mathbb{H}^1\left(Y, \mathscr{H}om_{\mathcal{O}_Y}\left( T_{\mathcal{F}_0}, \frac{T_Y}{T_{\mathcal{F}_0}}\right)^\bullet \right) \to \mathbb{H}^2\left(X, \mathcal{N}_{X/Y}^\bullet \right) \to \mathbb{H}^2\left( Y, \left( X, Y, T_{\mathcal{F}_0} \right)^\bullet \right) \to \mathbb{H}^2\left( Y, \mathscr{H}om_{\mathcal{O}_Y}\left( T_{\mathcal{F}_0}, \frac{T_Y}{T_{\mathcal{F}_0}} \right)^\bullet \right) \to \cdots
\end{align}}}

Then we have
\begin{proposition}
Let $X$ be a non-degenerate invariant closed nonsingular subvariety of a foliated nonsingular variety $\left(Y, T_{\mathcal{F}_0} \right)$ with $T_{\mathcal{F}_0}$ locally free. 
\begin{enumerate}
\item $ \mathbb{H}^0(X , \mathcal{N}_{X/Y}^\bullet) \to \mathbb{H}^0\left(Y, (X, T_{\mathcal{F}_0})^\bullet \right) \to \mathbb{H}^0\left( Y, \mathscr{H}om_{\mathcal{O}_Y}\left( T_{\mathcal{F}_0}, \frac{T_Y}{T_{\mathcal{F}_0}}\right)^\bullet \right)$ in $(\textnormal{\ref{f2}})$ induces morphisms of first-order deformations 
\begin{align*}
\textnormal{FDef}_{X\subset\left(Y, T_{\mathcal{F}_0} \right)_{\textnormal{fixed}}} \left(k[\epsilon] \right) \to \textnormal{FDef}_{X \subset \left( Y_{\textnormal{fixed}}, T_{\mathcal{F}_0} \right)}\left( k[\epsilon] \right) \to \textnormal{FDef}_{ T_{\mathcal{F}_0} }\left( k[\epsilon]\right)
\end{align*}
\item $ \mathbb{H}^1(X , \mathcal{N}_{X/Y}^\bullet) \to \mathbb{H}^1\left(Y, (X, T_{\mathcal{F}_0})^\bullet \right) \to \mathbb{H}^1\left( Y, \mathscr{H}om_{\mathcal{O}_Y}\left( T_{\mathcal{F}_0}, \frac{T_Y}{T_{\mathcal{F}_0}}\right)^\bullet \right)$ in $(\textnormal{\ref{f2}})$ represents the obstruction maps for $\textnormal{FDef}_{X\subset\left(Y, T_{\mathcal{F}_0} \right)_{\textnormal{fixed}}} \to \textnormal{FDef}_{X \subset \left( Y_{\textnormal{fixed}}, T_{\mathcal{F}_0} \right)} \to \textnormal{FDef}_{ T_{\mathcal{F}_0} }$.
\end{enumerate}
\end{proposition}

Next we describe the relationship between $\textnormal{FDef}_{\left(Y_{\textnormal{fixed}}, T_{\mathcal{F}_0} \right)}$ and $\textnormal{FDef}_{\left( X, T_{\mathcal{F}_{X_0}} \right)}$. First we note that we have a morphism of complexes of sheaves by restriction
{\small{\begin{center}
$\begin{CD}
T_Y @>>> \mathscr{H}om_{\mathcal{O}_Y}\left(T_{\mathcal{F}_0}, \frac{T_Y}{T_{\mathcal{F}_0}}\right) @>D_1>>  \mathscr{H}om_{\mathcal{O}_Y} \left( \bigwedge^2 T_{\mathcal{F}_0}, \frac{T_Y}{T_{\mathcal{F}_0}} \right) @>D_2>>  \mathscr{H}om_{\mathcal{O}_Y}\left( \bigwedge^3 T_{\mathcal{F}_0}, \frac{T_Y}{T_{\mathcal{F}_0}} \right) @>D_3>> \\
@VVV @VVV @VVV @VVV \\
T_Y|_X @>>> \mathscr{H}om_{\mathcal{O}_X}\left(T_{\mathcal{F}_{X_0}}, \frac{T_Y|_X}{T_{\mathcal{F}_{X_0}}}\right) @>D_1|_X>>  \mathscr{H}om_{\mathcal{O}_X} \left( \bigwedge^2 T_{\mathcal{F}_{X_0}}, \frac{T_Y|_X}{T_{\mathcal{F}_{X_0}}} \right) @>D_2|_X>>  \mathscr{H}om_{\mathcal{O}_X}\left( \bigwedge^3 T_{\mathcal{F}_{X_0}}, \frac{T_Y|_X}{T_{\mathcal{F}_{X_0}}} \right) @>D_3|_X>>
\end{CD}$
\end{center}}}
This induces a complex of sheaves
\begin{align}\label{f9}
\mathcal{D}^\bullet :T_Y \xrightarrow{d_0} \mathscr{H}om_{\mathcal{O}_Y}\left( T_{\mathcal{F}_0}, \frac{T_Y}{T_{\mathcal{F}_0}}\right) \bigoplus i_* \left(T_Y|_X \right) \to \mathscr{H}om_{\mathcal{O}_Y}\left( \bigwedge^2 T_{\mathcal{F}_0}, \frac{T_Y}{T_{\mathcal{F}_0}} \right) \bigoplus i_* \mathscr{H}om_{\mathcal{O}_X}\left( T_{\mathcal{F}_{X_0}}, \frac{T_Y|_X}{T_{\mathcal{F}_{X_0}}} \right) \\
\to \mathscr{H}om_{\mathcal{O}_Y}\left( \bigwedge^3 T_{\mathcal{F}_0}, \frac{T_Y}{T_{\mathcal{F}_0}} \right) \bigoplus i_* \mathscr{H}om_{\mathcal{O}_X}\left( \bigwedge^2  T_{\mathcal{F}_{X_0}}, \frac{T_Y|_X}{T_{\mathcal{F}_{X_0}}} \right) \to \cdots \notag
\end{align} 
We will denote the $i$-th cohomology group of $\mathcal{D}^{\bullet}$ by $\mathbb{H}^i\left( Y, \mathcal{D}^{\bullet} \right)$. Then we have an exact sequence of complexes of sheaves.

Let us denote the following complex of sheaves by $\mathcal{D}^{\bullet \geq 1}$ induced from $\mathcal{D}^\bullet$
\begin{align*}
\mathcal{D}^{\bullet \geq 1}: \mathscr{H}om_{\mathcal{O}_Y}\left( T_{\mathcal{F}_0}, \frac{T_Y}{T_{\mathcal{F}_0}}\right) \bigoplus i_* \left(T_Y|_X \right) \to \mathscr{H}om_{\mathcal{O}_Y}\left( \bigwedge^2 T_{\mathcal{F}_0}, \frac{T_Y}{T_{\mathcal{F}_0}} \right) \bigoplus i_* \mathscr{H}om_{\mathcal{O}_X}\left( T_{\mathcal{F}_{X_0}}, \frac{T_Y|_X}{T_{\mathcal{F}_{X_0}}} \right)  \\
\to \mathscr{H}om_{\mathcal{O}_Y}\left( \bigwedge^3 T_{\mathcal{F}_0}, \frac{T_Y}{T_{\mathcal{F}_0}} \right) \bigoplus i_* \mathscr{H}om_{\mathcal{O}_X}\left( \bigwedge^2  T_{\mathcal{F}_{X_0}}, \frac{T_Y|_X}{T_{\mathcal{F}_{X_0}}} \right) \to \cdots \notag
\end{align*}
We will denote the $i$-th cohomology group of $\mathcal{D}^{\bullet \geq 1}$ by $\mathbb{H}^i\left( Y, \mathcal{D}^{\bullet \geq 1} \right)$. Then we have an exact sequence of complexes of sheaves

{\tiny{\begin{center}
$\begin{CD}
@. \cdots @. \cdots @. \cdots \\
@. @AD_{X_2}AA @AAA @AAA \\
0 @>>> \bigwedge^2 T_{\mathcal{F}_{X_0}}^* \otimes \frac{T_X}{T_{\mathcal{F}_{X_0}}} @>>> \left( \bigwedge^3 T_{\mathcal{F}_{0}}^* \otimes \frac{T_Y}{T_{\mathcal{F}_0}} \right) \bigoplus  i_*\left( \bigwedge^2 T_{\mathcal{F}_{X_0}}^*\otimes \frac{T_Y|_X}{T_{\mathcal{F}_{X_0}}} \right) @>>> \left( \bigwedge^3 T_{\mathcal{F}_0}^*\otimes \frac{T_Y}{T_{\mathcal{F}_0}} \right) \bigoplus  i_*\left(\bigwedge^2 T_{\mathcal{F}_{X_0}}^*\otimes \mathcal{N}_{X/Y} \right) @>>> 0 \\
@. @AD_{X_1}AA @AAA @AAA \\
0@>>> T_{\mathcal{F}_{X_0}}^*\otimes \frac{T_X}{T_{\mathcal{F}_{X_0}}} @>>> \left( \bigwedge^2 T_{\mathcal{F}_0 }^*\otimes \frac{T_Y}{T_{\mathcal{F}_{0}}} \right) \bigoplus i_*\left( T_{\mathcal{F}_{X_0}}^*\otimes \frac{T_Y|_X}{T_{\mathcal{F}_{X_0}}} \right) @>>> \left( \bigwedge^2 T_{\mathcal{F}_0}^*\otimes \frac{T_Y}{T_{\mathcal{F}_0}} \right) \bigoplus i_*\left( T_{\mathcal{F}_{X_0}}^*\otimes \mathcal{N}_{X/Y}    \right) @>>> 0 \\
@. @AD_{X_0}AA @AAA @AAA \\
0 @>>> T_X @>>>   \left(T_{\mathcal{F}_0}^*\otimes\frac{T_Y}{T_{\mathcal{F}_0}}\right)\bigoplus i_*\left(T_Y|_X\right) @>>> \left(T_{\mathcal{F}_0}^*\otimes\frac{T_Y}{T_{\mathcal{F}_0}}\right)\bigoplus i_* \mathcal{N}_{X/Y}  @>>> 0 
\end{CD}$
\end{center}}}

This induces the long exact sequence
{\small{\begin{align}\label{f1}
0\to \mathbb{H}^0\left( X, T_{\mathcal{F}_{X_0}}^\bullet \right) \to \mathbb{H}^0\left( Y, \mathcal{D}^{\bullet \geq 1}\right) \to  \mathbb{H}^0\left(Y, \left( X, T_{\mathcal{F}_0}\right)^\bullet \right) \xrightarrow{\delta_0}  \mathbb{H}^1\left( X, T_{\mathcal{F}_{X_0}}^\bullet \right) \to \mathbb{H}^1\left( Y, \mathcal{D}^{\bullet \geq 1}\right) \\
 \to  \mathbb{H}^1\left(Y, \left( X, T_{\mathcal{F}_0}\right)^\bullet \right) \xrightarrow{\delta_1}  \mathbb{H}^2\left( X, T_{\mathcal{F}_{X_0}}^\bullet \right) \to \mathbb{H}^2\left( Y, \mathcal{D}^{\bullet \geq 1}\right) \to  \mathbb{H}^2 \left(Y, \left( X, T_{\mathcal{F}_0}\right)^\bullet \right)\to \cdots \notag
\end{align}}}

\begin{proposition} \label{inn6}
Let $X$ be a non-degenerate invariant closed nonsingular subvariety of a foliated nonsingular projective variety $\left(Y, T_{\mathcal{F}_0} \right)$ with $T_{\mathcal{F}_0}$ locally free. Let $\Phi: \textnormal{FDef}_{X\subset \left(Y_{\textnormal{fixed}}, T_{\mathcal{F}_0}\right)}\to \textnormal{FDef}_{\left( X, T_{\mathcal{F}_{X_0}}\right)}$ be the natural morphism of functors by forgetting $Y$. Then 
\begin{enumerate}
\item $\delta_0: \mathbb{H}^0\left(Y, \left( X, T_{\mathcal{F}_0} \right)^\bullet \right) \to \mathbb{H}^1\left(X, T_{\mathcal{F}_{X_0}}^\bullet  \right)$ in $\textnormal{(\ref{f1})}$ defines a morphism of first-order deformations $d\Phi:\textnormal{FDef}_{X\subset\left(Y_{\textnormal{fixed}}, T_{\mathcal{F}_0} \right)}\left( k[\epsilon]\right)\to  \textnormal{FDef}_{\left(X, T_{\mathcal{F}_{X_0}} \right)}\left( k[\epsilon] \right)$.
\item $\delta_1: \mathbb{H}^1\left( Y, \left( X, T_{\mathcal{F}_0}\right)^\bullet \right) \to \mathbb{H}^2\left( X, T_{\mathcal{F}_{X_0}}^\bullet \right)$ defines the obstruction map for $\Phi$.
\item If $\mathbb{H}^1\left( Y , \mathcal{D}^{\bullet \geq 1} \right) =0$, then $\Phi$ is smooth.
\item If $\textnormal{FDef}_{X\subset \left( Y_{\textnormal{fixed}}, T_{\mathcal{F}_0} \right)}$ is unobstructed, and $\delta_0$ is surjective, then $\Phi$ is smooth and $\textnormal{FDef}_{\left(X , T_{\mathcal{F}_{X_0}} \right)}$ is unobstructed.
\end{enumerate}

\end{proposition}

\begin{proof}
Let $\mathcal{X} \subset \left( Y\times \textnormal{Spec}\left( k[\epsilon] \right), T_\mathcal{F} \right)$ be a first-order simultaneous foliated deformation of $X\subset \left(  Y, T_{\mathcal{F}_0} \right)$ with $Y$ fixed which is represented by $\left( \left\{ \overline{T}_i'\right\}, \left\{ \left( \bar{g}_i^1,..., \bar{g}_i^N \right) \right\} \right)\in \mathbb{H}^0\left( X, \left( X, T_{\mathcal{F}_0} \right)^\bullet \right)$ as in the proof of Proposition \ref{ai6}. We keep the notations in subsection \ref{ai1} and the proof of Proposition \ref{ai6}. There exists $q_i\in \Gamma\left(U_i, T_Y \right)$ such that $\overline{\left[ q_i, f_i^\alpha \right]}= \bar{g}_i^\alpha$. Then we note that $\overline{\left[ q_i- q_j, f_i^\alpha\right]}=0$, so that the restriction of $q_j- q_i\in \Gamma\left( U_i, T_Y \right)$ to $X$ defines an element $q_{ij}\in \Gamma\left(U_{ij}\cap X, T_X \right)$. On the other hand, $\overline{ \left[\left[ q_i, T_{0i}^\alpha\right] - T_i'^\alpha, f_i^\beta \right] }=0$, so that the restriction $\left( \left[ q_i, T_{0i}\right] - T_i'^\alpha \right)|_X$ to $X$ lies in $\Gamma\left( U_i\cap X, T_X \right)$. Then we define $V_i':\Gamma\left(U_i\cap X, T_{\mathcal{F}_{X_0}} \right)\to \Gamma\left(U_i\cap X, \frac{T_X}{T_{\mathcal{F}_{X_0}}} \right)$ by $\overline{T}_{0i}^\alpha \mapsto \overline{\left(T_i'^\alpha - \left[ q_i, T_{0i}^\alpha \right] \right)|_X}$. Then we see that $\left( \left\{ V_i'\right\}, \left\{ q_{ij}\right\} \right)$ defines an element of $\mathbb{H}^1\left( X, T_{\mathcal{F}_{X_0}}^\bullet \right)$, and $\left( \left\{ \overline{T_i'} \right\} , \left\{\left( \bar{g}_i^1,..., \bar{g}_i^N \right) \right\} \right)$ is mapped to $\left( \left\{ V_i' \right\}, \left\{ q_{ij} \right\} \right)$ under the map $\delta_0$ in $\textnormal{(\ref{f1})}$. On the other hand, let us consider the underlying first-order foliated deformation of $\left( X, T_{\mathcal{F}_{X_0}} \right)$ determined by $\mathcal{X} \subset \left( Y\times \textnormal{Spec}\left( k[\epsilon]\right), T_\mathcal{F}  \right)$. We note that we have a commutative diagram
\begin{center}
$\begin{CD}
\Gamma\left(U_j\cap X, \mathcal{O}_X\right)\otimes k[\epsilon] @>\textnormal{Id}+ \epsilon q_j>> \frac{\Gamma\left(U_j, \mathcal{O}_Y\right)\otimes k[\epsilon]}{\left(f_j^1 + \epsilon g_j^1,..., f_j^N + \epsilon g_j^N \right)} \\
@V\textnormal{Id}+\epsilon\left( q_j- q_i \right)VV @VV\textnormal{Id}V\\
\Gamma\left(U_i\cap X, \mathcal{O}_X\right)\otimes k[\epsilon] @>\textnormal{Id} + \epsilon q_i >> \frac{\Gamma\left(U_i, \mathcal{O}_Y\right)\otimes k[\epsilon]}{\left(f_i^1 + \epsilon g_i^1,..., f_i^N + \epsilon g_i^N \right)} 
\end{CD}$
\end{center}
Let $\widehat{T_{0i}^\alpha + \epsilon T_i'^\alpha}$ be the restriction of $T_{0i}^\alpha + \epsilon T_i'^\alpha$ to $\mathcal{X}$. Then $\widehat{T_{0i}^\alpha + \epsilon T_i'^\alpha} \in \textnormal{Der}_{k[\epsilon]}\left( \frac{\Gamma\left( U_i, \mathcal{O}_Y\right)\otimes k[\epsilon]}{\left( f_i^1 + \epsilon g_i^1,..., f_i^N + \epsilon g_i^N \right)},  \frac{\Gamma\left( U_i, \mathcal{O}_Y\right)\otimes k[\epsilon]}{\left( f_i^1 + \epsilon g_i^1,..., f_i^N + \epsilon g_i^N \right)}\right)$ corresponds to $\overline{T}_{0i}^\alpha + \epsilon \left(\overline{T_i'^\alpha - \left[ q_i, T_{0i}^\alpha \right]}\right)\in \Gamma\left(U_i\cap X, T_X\right)\otimes k[\epsilon]$. This implies that $\left( \left\{ V_i'\right\}, \left\{ q_{ij}\right\} \right)$ corresponds to $\left( \mathcal{X}, T_{\mathcal{F}}|_{\mathcal{X}} \right)$ as in Part II.

Next we describe the obstruction map for $\textnormal{FDef}_{X\subset \left( Y_{\textnormal{fixed}}, T_{\mathcal{F}_0} \right)} \to \textnormal{FDef}_{\left( X, T_{\mathcal{F}_{X_0}} \right)}$. We recall from the proof of Proposition \ref{ai6} that $\left( \left\{\left(P_i  , \phi_i \right) \right\}, \left\{\left(- W_{ij}, \left(- \overline{B}_{ij}^1,..., - \overline{B}_{ij}^N \right) \right) \right\}  \right)$ defines an obstruction of lifting to $\tilde{A}$. We note that there exist $p_{ij} \in \Gamma\left( U_{ij}, T_Y \right)$ such that $\overline{\left[ p_{ij}, f_i^\alpha \right]}=  -\overline{B}_{ij}^\alpha$. Then we note that $\overline{\left[ \left(-p_{ij} +p_{ik} - p_{jk}\right), f_i^\alpha \right]}=0$. This implies that the restriction of $-p_{ij} + p_{ik} - p_{jk} $ to $X$ defines an element $g_{ijk}\in \Gamma\left(U_{ijk}, T_X \right)$. We note that there exists $Q_i^\alpha \in \Gamma\left(U_i, T_Y \right)$ such that $\overline{\left[Q_i^\alpha, f_i^\beta \right]} = \overline{G}_i^{\alpha\beta}$. Then $\overline{\left[ Q_i^\alpha - \sum_{\beta=1}^p r_{0ij}^{\alpha\beta} Q_j^\beta + \left[ - p_{ij}, T_{0i}^\alpha \right] - W_{ij}^\alpha  , f_i^\delta \right]  } =0$. This implies that $V_{ij}^\alpha: = \overline{ Q_i^\alpha- \sum_{\beta=1}^p r_{0ij}^{\alpha\beta} Q_j^\beta -\left[ p_{ij}, T_{0i}^\alpha \right] - W_{ij}^\alpha } \in \Gamma\left( U_{ij} \cap X , T_X \right)$. We define $\overline{V}_{ij}: \Gamma\left(U_{ij}\cap X, T_{\mathcal{F}_{X_0}} \right) \to \Gamma\left( U_{ij}\cap X, \frac{T_X}{T_{\mathcal{F}_{X_0}}} \right)$ by $\overline{T}_{0i}^\alpha \mapsto \overline{V_{ij}^\alpha}$. 

On the other hand, we have $\overline{\left[- P_i^{\alpha\beta} +\left[ T_{0i}^\alpha, Q_i^\beta \right] - \left[ T_{0i}^\beta, Q_i^\alpha \right] - \sum_{\gamma=1}^p g_{0i\alpha\beta}^\gamma Q_i^\gamma, f_i^\delta \right]}=0$. This implies that $Z_i^{\alpha\beta}:= \overline{ P_i^{\alpha\beta} -\left[ T_{0i}^\alpha, Q_i^\beta \right] + \left[ T_{0i}^\beta, Q_i^\alpha \right] +\sum_{\gamma=1}^p g_{0i\alpha\beta}^\gamma Q_i^\gamma} \in \Gamma\left( U_i \cap X, T_X \right)$. We define $\overline{Z}_i : \Gamma\left( U_i\cap X, \bigwedge^2 T_{\mathcal{F}_{X_0}}\right) \to \Gamma\left(  U_i, \frac{T_X}{T_{\mathcal{F}_{X_0}} }\right)$ by $\overline{T}_{0i}^\alpha\wedge \overline{T}_{0i}^\beta  \mapsto \overline{Z}_i^{\alpha\beta}$.  Then $\left( \left\{ \overline{Z}_i \right\}, \left\{ \overline{V}_{ij} \right\}, \left\{ g_{ijk} \right\} \right)$ defines an element of $\mathbb{H}^2\left( X, T_{\mathcal{F}_{X_0}}^\bullet \right)$, and under the coboundary map $\mathbb{H}^1\left(Y, \left( X, T_{\mathcal{F}_0} \right)^\bullet \right)\xrightarrow{\delta_1} \mathbb{H}^1\left( X, T_{\mathcal{F}_{X_0}}^\bullet \right)$ from $\textnormal{(\ref{f1})}$ , we have the correspondence
\begin{align}\label{iac1}
\left( \left\{\left( P_i, \phi_i \right) \right\} , \left\{ \left( - W_{ij}, \left( - \overline{B}_{ij}^1,..., - \overline{B}_{ij}^N \right) \right) \right\}\right) \mapsto \left( \left\{ \overline{Z}_i \right\}, \left\{ \overline{V}_{ij} \right\}, \left\{ g_{ijk} \right\} \right)
\end{align}

Let $e: 0 \to (t) \to \tilde{A} \to A \to 0$ be a small extension in $\bold{Art}$ and $\mathcal{X} \subset \left( Y\times \textnormal{Spec}\left( k[\epsilon] \right), T_\mathcal{F} \right)$ be a simultaneous foliated deformation of $X\subset \left( Y, T_{\mathcal{F}_0} \right)$ with $Y$ fixed over $A$. Then we show that the correspondence $\textnormal{(\ref{iac1})}$ represents the obstruction map, i.e. $\left( \left\{ \overline{Z}_i \right\} , \left\{ \overline{ V} _{ij} \right\}, \left\{ g_{ijk} \right\} \right)$ represents an obstruction of lifting of the underlying foliated deformation of $\left( X, T_{\mathcal{F}_{X_0}} \right)$ to $\tilde{A}$. We keep the notations in the proof of Proposition \ref{ai6}. Then we have a commutative diagram
\begin{center}
$\begin{CD}
\frac{\Gamma\left( U_j, \mathcal{O}_Y \right)\otimes A}{\left( F_j^1,..., F_j^N\right)}@>u_j>\cong> \Gamma\left(U_j\cap X, \mathcal{O}_X \right)\otimes A=\frac{\Gamma\left( U_j, \mathcal{O}_Y\right)}{\left(f_j^1,..., f_j^N  \right)}\otimes A \\
@V\textnormal{Id}V V @VVg_{ij}:= u_i  \circ  u_j^{-1} V\\
 \frac{\Gamma\left( U_i, \mathcal{O}_Y \right)\otimes A}{\left( F_i^1,..., F_i^N\right)} @>u_i >\cong > \Gamma\left( U_i\cap X, \mathcal{O}_X\right)\otimes A =\frac{\Gamma\left( U_i, \mathcal{O}_Y\right)}{\left(f_i^1,..., f_i^N  \right)}\otimes A 
\end{CD}$
\end{center}
Let $\sigma_i: \left(U_i\cap X \right)\times \textnormal{Spec}\left( A\right)\to \textnormal{Spec}\left( \frac{\Gamma\left(U_i, \mathcal{O}_Y \right)\otimes A}{\left(F_i^1,..., F_i^N \right)} \right)$ be a morphism over $A$ corresponding to $u_i$. Then $\sigma_i^* \widehat{T}_{i}^1,..., \sigma_i^* \widehat{T}_{i}^p$ generates $\sigma_i^* \left( T_{\mathcal{F}}|_\mathcal{X}\right)$ where $\widehat{T}_{i}^\alpha$ is the restriction of $T_{i}^\alpha\in \Gamma\left(U_i, T_Y \right)\otimes A$ to $\mathcal{X}$. Let $\sigma_{ij}:\left(U_i\cap X \right)\times \textnormal{Spec}(A) \to \left( U_j \cap X \right) \times \textnormal{Spec}(A)$ be a morphism corresponding to $g_{ij}$. Then from $T_i^\alpha= \sum_{\beta=1}^p r_{ij}^{\alpha\beta} T_j^\beta$, we have $\widehat{T}_i^\alpha = \sum_{\beta=1}^p \widehat{r}_{ij}^{\alpha\beta} \widehat{T}_j^\beta$, where $\widehat{r}_{ij}^{\alpha\beta}$ is the restriction of $r_{ij}^{\alpha\beta}$ to $\mathcal{X}$, so that $\sigma_{ji}^*\left( \sigma_i^* \widehat{T}_{i}^\alpha \right) = \sum_{\beta=1}^p u_j\left( \widehat{r}_{ij}^{\alpha\beta}\right) \cdot \sigma_j^* \widehat{T}_{j}^\beta$, and from $\left[ T_i^\alpha, T_i^\beta \right]=\sum_{\gamma=1}^p g_{i\alpha\beta}^\gamma T_i^\gamma$, we have $\left[ \widehat{T}_i^\alpha, \widehat{T}_i^\beta \right]= \sum_{\gamma=1}^p \widehat{g}_{i\alpha\beta}^\gamma \widehat{T}_i^\gamma$, where $\widehat{g}_{i\alpha\beta}^\gamma$ is the restriction of $g_{i\alpha\beta}^\gamma$ to $\mathcal{X}$, so that $\left[\sigma_i^* \widehat{T}_i^\alpha, \sigma_i^* \widehat{T}_i^\beta \right]= \sum_{\gamma=1}^p u_i\left(\widehat{g}_{i\alpha\beta}^\gamma \right) \sigma_i^* \widehat{T}_i^\gamma$.

We note that we have an isomorphism $\frac{\Gamma\left(U_j, \mathcal{O}_Y \right)\otimes \tilde{A}}{\left( \tilde{F}_j^1,..., \tilde{F}_j^N \right)} \xrightarrow{\textnormal{Id} - t p_{ij}}  \frac{\Gamma\left(U_i, \mathcal{O}_Y\right) \otimes \tilde{A} }{\left(\tilde{F}_i^1,..., \tilde{F}_i^N \right)}$, and $\tilde{T}_{i}^\alpha - t Q_i^\alpha $ is invariant with respect to $\left( \tilde{F}_i^1, ..., \tilde{F}_i^N \right)$, so that $\tilde{T}_i^\alpha -t Q_i^\alpha$ defines an element $\overline{\overline{\tilde{T}_i^\alpha - t Q_i^\alpha}} \in \Gamma\left( U_i\cap X, T_{\textnormal{Spec}\left(\frac{\Gamma\left(U_i, \mathcal{O}_Y\right)\otimes \tilde{A}}{\left( \tilde{F}_i^1,..., \tilde{F}_i^N \right)} \right)} \right)$.

On the other hand, we choose a lifting $\tilde{u}_i$ of $u_i$ and choose a lifting $\tilde{g}_{ij}:=\tilde{u}_i \circ \left( \textnormal{Id}-  t p_{ij} \right)\circ \tilde{u}_j^{-1}$ of $g_{ij}$ in a way that the following diagram commutes
\begin{center}
$\begin{CD}
\frac{\Gamma\left( U_j, \mathcal{O}_Y \right)\otimes A}{\left( \tilde{F}_j^1,..., \tilde{F}_j^N\right)}@> \tilde{u}_j>\cong> \Gamma\left(U_j\cap X, \mathcal{O}_X \right)\otimes A=\frac{\Gamma\left( U_j, \mathcal{O}_Y\right)}{\left(f_j^1,..., f_j^N  \right)}\otimes A \\
@V \textnormal{Id} - t p_{ij} V\cong V @VV\tilde{g}_{ij}:=\tilde{u}_i \circ \left( \textnormal{Id}- t p_{ij} \right)\circ \tilde{u}_j^{-1} V\\
\frac{\Gamma\left( U_i, \mathcal{O}_Y \right)\otimes \tilde{A}}{\left( \tilde{F}_i^1,..., \tilde{F}_i^N\right)} @>\tilde{u}_i > \cong > \Gamma\left( U_i\cap X, \mathcal{O}_X\right)\otimes A =\frac{\Gamma\left( U_i, \mathcal{O}_Y\right)}{\left(f_i^1,..., f_i^N  \right)}\otimes \tilde{A} 
\end{CD}$
\end{center}
We note that $\tilde{\sigma}_i^*\left( \overline{\overline{T_{0i}^\alpha -t Q_i^\alpha}} \right)$ defines an element in $\Gamma\left(U_i\cap X, T_X \right)\otimes \tilde{A}$ which is a lifting of $\sigma_i^*\left(\widehat{T}_i^\alpha \right)$. Let us denote by $\overline{\overline{r}}_{ij}^{\alpha\beta}$ the image of $\tilde{r}_{ij}^{\alpha\beta}\in \Gamma\left(U_{ij}, \mathcal{O}_Y \right)\otimes \tilde{A}$ in $\frac{\Gamma\left(U_i, \mathcal{O}_Y \right)\otimes \tilde{A}}{\left(\tilde{F}_i^1,..., \tilde{F}_i^N \right)}$. Then $\tilde{u}_j\left( \overline{\overline{r}}_{ij}^{\alpha\beta} \right)$ is a lifting of $u_j\left( \widehat{r}_{ij}^{\alpha\beta} \right)$. We denote by $\overline{\overline{g}}_{i\alpha\beta}^\gamma$ the image of $\tilde{g}_{i\alpha\beta}^\gamma\in \Gamma\left( U_i, \mathcal{O}_Y \right) \otimes \tilde{A}$ in $\frac{\Gamma\left(U_i, \mathcal{O}_Y \right)\otimes \tilde{A}}{\left( \tilde{F}_i^1 , ... , \tilde{F}_i^N \right) }$. Then $\tilde{u}_i\left( \overline{\overline{g}}_{i\alpha\beta}^\gamma \right)$ is a lifting of $u_i\left( \widehat{g}_{i\alpha\beta}^\gamma \right)$. Then $\tilde{g}_{ij}\circ \tilde{g}_{jk}\circ \tilde{g}_{ki} = \textnormal{Id}+ t g_{ijk}$, and $\left[\tilde{\sigma}_i^*\left( \overline{\overline{\tilde{T}_{i}^\alpha - t Q_i^\alpha}} \right) , \tilde{\sigma}_i^* \left( \overline{\overline{ \tilde{T}_i^\beta - t Q_i^\beta}} \right) \right] - \sum_{\gamma=1}^N \tilde{u}_i\left( \overline{\overline{{g}}}_{i\alpha\beta}^\gamma \right) \tilde{\sigma}_i^* \left( \overline{\overline{\tilde{T}_i^\gamma - t Q_i^\gamma} } \right)=t Z_i^{\alpha\beta}$. Since $\tilde{g}_{ji}= \tilde{u}_j \circ \left( \textnormal{Id}+ t p_{ij} \right)\circ \tilde{u}_i^{-1}$, we have $\tilde{\sigma}_{ji}= \tilde{\sigma}_i^{-1}\circ \rho_{ij}\circ \tilde{\sigma}_j$ where $\rho_{ij}: \textnormal{Spec}\left( \frac{\Gamma\left(U_j, \mathcal{O}_Y \right)\otimes \tilde{A}}{\left( \tilde{F}_j^1,..., \tilde{F}_j^N \right) } \right)\to \textnormal{Spec}\left( \frac{\Gamma\left( U_i, \mathcal{O}_Y \right)\otimes \tilde{A}}{\left( \tilde{F}_i^1,..., \tilde{F}_i^N \right) } \right)$ is the morphism defined by $\textnormal{Id} + t p_{ij}$. Then we have $\tilde{\sigma}_{ji}^*\left( \tilde{\sigma}_i^* \left( \overline{\overline{\tilde{T}_i^\alpha - t Q_i^\alpha}} \right) \right) - \sum_{\beta=1}^p \tilde{u}_j\left( \overline{\overline{r}}_{ij}^{\alpha\beta} \right) \cdot \tilde{\sigma}_j^*\left( \overline{\overline{\tilde{T}_j^\beta - t Q_j^\beta } } \right) = - t V_{ij}^\alpha$. Hence it follows from Part II that the obstruction lifting of $\left( \mathcal{X}, T_\mathcal{F}|_\mathcal{X} \right)$ to $\tilde{A}$ is given by $\left( \left\{ \overline{Z}_i \right\}, \left\{ \overline{V}_{ij}\right\}, \left\{ g_{ijk}\right\} \right)$ which is the image of $\left( \left\{\left( P_i, \phi_i \right) \right\}, \left\{ \left( - W_{ij} , \left( - \bar{B}_{ij}^1,..., - \bar{B}_{ij}^N \right)\right) \right\} \right)$ under $\delta_1$.

$(3)$ and $(4)$ in Proposition \ref{inn6} follow from \cite{Ser06} Proposition 2.3.6 and Corollary 2.3.7 p.59. This completes the proof of Proposition \ref{inn6}.

\end{proof}

\section{Simultaneous deformations of a non-degenerate invariant closed nonsingular subvariety and a foliated nonsingular variety} \label{as}

\subsection{Deformations of an embedding of a closed nonsingular subvariety into a nonsingular variety}\

According to \cite{Ser06} p.176-178, simultaneous deformations of a nonsingular variety $Y$ and its closed nonsingular subvariety $X$ is governed by $T_Y\langle X \rangle$, where $T_Y\langle X\rangle $ is the sheaf of germs of tangent vectors of $Y$ which are tangent to $X$, i.e. the inverse image of $T_X\subset T_Y|_X$ under the natural restriction $T_Y\to T_Y|_X$, so that $H^1\left(Y, T_Y\langle X \rangle\right)$ represents infinitesimal deformations and $H^2\left(Y, T_Y\langle X\rangle\right)$ represents the obstructions for simultaneous deformations of $X\subset Y$ (see \cite{Ser06} p.178 Theorem 3.4.17). On the other hand, let us consider the following complex of sheaves:
\begin{align*}
\mathcal{S}^\bullet:T_Y \xrightarrow{p} i_*(\mathcal{N}_{X/Y})\to 0 \to 0\to \cdots
\end{align*}
where $i:X\hookrightarrow Y$ is the embedding, $p$ is the natural map,  $\mathcal{S}^0=T_Y$ and $\mathcal{S}^1=i_*(\mathcal{N}_{X/Y})$ and $\mathcal{S}^i=0$ for $i\geq 2$. We will denote the $i$-th hypercohomology group by $\mathbb{H}^i(Y, \mathcal{S}^\bullet)$. Then from the exact sequence on $Y$
\begin{align}
0\to T_Y\langle X\rangle \to T_Y\xrightarrow{p} i_*(\mathcal{N}_{X/Y})\to 0,
\end{align}
 we see that $\mathbb{H}^i\left(Y, \mathcal{S}^\bullet\right)\cong H^i\left(Y, T_Y\langle X\rangle \right)$. Since $\mathcal{S}^\bullet$ shows explicitly deformations of a nonsingular variety $Y$ (represented by the component $T_Y$ of $\mathcal{S}^\bullet$) and deformations of a closed nonsingular subvariety $X$ of $Y$ (represented by the component $\mathcal{N}_{X/Y}$ of $\mathcal{S}^\bullet$) component-wise, it is easier to interpret simultaneous deformations of $X\subset Y$ by using the complex $S^\bullet$ instead of $T_Y\langle X\rangle$. It is worthwhile to treat simultaneous deformations of $X\subset Y$  by using $\mathcal{S}^\bullet$ in the separate section since our arguments here will be used in simultaneous deformations of a foliated nonsingular variety $\left( Y, T_{\mathcal{F}_0} \right)$ with $T_{\mathcal{F}_0}$ locally free and a non-degenerate invariant closed nonsingular subvariety $X$ of $\left( Y, T_{\mathcal{F}_0} \right)$.

 We recall that we have a functor of Artin rings (see \cite{Ser06} p.176)
\begin{align*}
 \textnormal{Def}_{X\subset Y} : \bold{Art} &\to \left(\textnormal{Sets} \right) \\
                  A &\mapsto  \left\{ \textnormal{infinitesimal simultaneous deformations of $X\subset Y$ over $A$}  \right\}/\textnormal{isomorphisms}
\end{align*}

\begin{proposition}\label{sim1}
Given a closed nonsingular subvariety $X$ of a nonsingular variety $Y$, 
\begin{enumerate}
\item There is a natural identification
\begin{align*}
\textnormal{Def}_{X\subset Y}\left( k[\epsilon] \right) \cong \mathbb{H}^1\left( Y, \mathcal{S}^\bullet \right)
\end{align*}
\item Given an infinitesimal simultaneous deformation $\eta$ of $X\subset Y$ over $A \in \bold{Art}$ and a small extension $e:  0 \to (t)\to \tilde{A} \to A$, we can associate an element $o_\eta(e)\in \mathbb{H}^2\left( Y, \mathcal{S}^\bullet \right)$, which is zero if and only if there is a lifting of $\eta$ to $\tilde{A}$.
\end{enumerate}
\end{proposition}

\begin{proof}
Let $\mathcal{U}=\left\{U_i\right\}$ be an affine open covering of $Y$ and let $I_i=\left(f_i^1,..., f_i^N \right)$ be an ideal of $\Gamma\left(U_i, \mathcal{O}_Y\right)$ defining $U_i\cap X$ such that $\left\{f_i^1,..., f_i^N\right\}$ is a regular sequence. We keep the notations in subsection \ref{ai1}.

A first-order simultaneous deformation of $X\subset Y$ over $k[\epsilon]$ consists of a flat deformation $\mathcal{Y}$ of $Y$ over $k[\epsilon]$ and a closed subscheme of $\mathcal{X}$ of $\mathcal{Y}$ over $k[\epsilon]$ such that $\mathcal{X}$ is a flat deformation of $X$ over $k[\epsilon]$. Then for each $i$ we have an isomorphism $\theta_i:   U_i\times \textnormal{Spec}\left(k[\epsilon] \right) \to \mathcal{Y}|_{U_i} $, and for each $i,j$, $\theta_{ij}:= \theta_j^{-1} \theta_i: U_{ij}\times \textnormal{Spec}\left( k[\epsilon] \right) \to U_{ij} \times \textnormal{Spec}\left( k[\epsilon] \right)$ is an isomorphism inducing the identity on $U_{ij}$ by modulo $\epsilon$. Then $\theta_{ij}$ corresponds to $\textnormal{Id}+ \epsilon p_{ij}: \Gamma\left(U_{ij}, \mathcal{O}_Y \right) \otimes k[\epsilon] \to \Gamma\left( U_{ij}, \mathcal{O}_Y \right)\otimes k[\epsilon]$ for some $p_{ij}\in \Gamma\left(U_{ij}, T_Y \right)$ with $p_{ij} - p_{ik} + p_{jk}=0$ (see \cite{Ser06}). On the other hand, $\mathcal{X}$ is determined by an ideal sheaf $\mathcal{I}$ locally generated by $\left\{ f_i^\alpha + \epsilon g_i^\alpha \right\},\alpha=1,...,N$ for some $g_i^\alpha \in \Gamma\left(U_i, \mathcal{O}_Y \right)$. Let $\left( \bar{g}_i^1,..., \bar{g}_i^N \right)\in \bigoplus^N \Gamma\left( X\cap U_i, \mathcal{O}_X \right)$ be the image of $\left( g_i^1,..., g_i^N \right) \in \bigoplus^N \Gamma\left(U_i, \mathcal{O}_Y \right)$. Then on $U_{ij}$, we have $f_i^\alpha +\epsilon g_i^\alpha=  \sum_{\beta=1}^N \left( s_{ij\beta}^\alpha + \epsilon h_{ij\beta}^\alpha  \right)\left( f_j^\beta+ \epsilon \left[ p_{ij}, f_j^\beta \right] + \epsilon g_j^\alpha \right)$ for some $h_{ij\beta}^\alpha \in \Gamma\left( U_i\cap U_j, \mathcal{O}_Y \right)$, so that we have 
\begin{align} \label{nns9}
\bar{g}_i^\alpha= \sum_{\beta=1}^N \overline{s}_{ij\beta}^\alpha \bar{g}_j^\beta + \overline{s_{ij\beta}^\alpha \left[ p_{ij}, f_j^\beta \right]}= \sum_{\beta=1}^N \overline{s}_{ij\beta}^\alpha \bar{g}_j^\beta+ \overline{\left[p_{ij}, f_i^\alpha \right]}
\end{align}
 Then we see that $\left( \left\{\left(\bar{g}_i^1,..., \bar{g}_i^N \right)\right\}, \left\{p_{ij} \right\}\right)\in C^0\left(\mathcal{U}\cap X, \mathcal{N}_{X/Y} \right)\bigoplus C^1\left( \mathcal{U}, T_Y \right)$ defines a $1$-cocycle in the following \v Cech resolution of $\mathcal{S}^\bullet$:
\begin{center}
$\begin{CD}
0 @>>> 0 \\
@AAA @AAA \\
C^0\left( \mathcal{U}\cap X, \mathcal{N}_{X/Y} \right) @>\delta>> C^1\left( \mathcal{U}\cap X, \mathcal{N}_{X/Y} \right) @>- \delta>> \cdots \\
@AAA  @AAA  @AAA \\
C^0 \left( \mathcal{U}, T_Y \right) @>-\delta>> C^1\left( \mathcal{U}, T_Y \right) @>\delta>> C^2\left( \mathcal{U}, T_Y \right) @>-\delta>> \cdots
\end{CD}$
\end{center}
We show that for two equivalent first-order simultaneous deformations of $X\subset Y$, the associated $1$- cocycles are equivalent. Let $\mathcal{X}'\subset \mathcal{Y}'$ be another deformation of $X\subset Y$ over $k[\epsilon]$ which induces $\left( \left\{ \left(\bar{g}_i'^1,..., \bar{g}_i'^N \right) \right\} , \left\{ p_{ij}' \right\} \right)$ and $\Phi:\mathcal{Y} \to \mathcal{Y}'$ is a isomorphism inducing the identity on $X$ such that the restriction $\Phi|_{\mathcal{X}} :\mathcal{X}\to \mathcal{X}'$ is an isomorphism. Then there is an isomorphism $\alpha_i$ on $U_i\times \textnormal{Spec}\left( k[\epsilon] \right)$ given by
\begin{align}\label{nns11}
\alpha_i: U_i\times \textnormal{Spec}\left( k[\epsilon] \right) \xrightarrow{\theta_i} \mathcal{Y}|_{U_i} \xrightarrow{\Phi|_{U_i}} \mathcal{Y}'|_{U_i} \xrightarrow{\theta_i'^{-1}} U_i \times \textnormal{Spec}\left( k[\epsilon] \right)
\end{align}
which corresponds to $1+\epsilon a_i:\Gamma\left( U_i, \mathcal{O}_Y \right) \to \Gamma\left(U_i, \mathcal{O}_Y \right)$ for some $a_i\in \Gamma\left( U_i, T_Y \right)$ such that $f_i^\alpha + \epsilon g_i'^\alpha + \epsilon\left[ a_i, f_i^\alpha \right] = \sum_{\beta=1}^p \left(\delta_\alpha^\beta + \epsilon e_i^{\alpha\beta} \right)\left( f_i^\beta + \epsilon g_j^\beta \right)$ for some $e_i^{\alpha \beta}\in \Gamma\left( U_i, \mathcal{O}_Y \right)$. Then we have $\overline{g}_i'^\alpha + \overline{\left[ a_i, f_i^\alpha \right]}=  \overline{g}_i^\alpha$ and $a_i- a_j= p_{ij}- p_{ij}'$ (see \cite{Ser06}). This implies that $\left(\left\{\left(\bar{g}_i^1,..., \bar{g}_i^N \right) \right\}, \left\{ p_{ij} \right\} \right)$ and $\left( \left\{ \bar{g}_i'^1,..., \bar{g}_i'^N \right\}, \left\{ p_{ij}' \right\} \right)$ are cohomologous.

We define an inverse map. Given an element in $\mathbb{H}^1\left(  Y  ,  \mathcal{S}^\bullet \right)$, we represent the element by a \v Cech $1$-cocycle $\left( \left\{ \left(\bar{g}_i^1,..., \bar{g}_i^N \right) \right\}, \left\{p_{ij} \right\} \right)$ for an affine open covering $\mathcal{U}=\left\{ U_i \right\}$ of $Y$ satisfying $p_{ij}- p_{ik} + p_{jk}=0$ and $\bar{g}_i^\alpha= \sum_{\beta=1}^N \bar{s}_{ij\beta}^\alpha \bar{g}_j^\beta + \overline{\left[ p_{ij}, f_i^\alpha \right]}$. Then we have $g_i^\alpha - \sum_{\beta=1}^N s_{ij\beta}^\alpha g_j^\beta - \sum_{\beta=1}^N s_{ij\beta}^\alpha\left[ p_{ij}, f_j^\beta \right]= \sum_{\beta=1}^N h_{ij\beta}^\alpha f_j^\beta$ for some $h_{ij\beta}^\alpha \in \Gamma\left( U_{ij}, \mathcal{O}_Y \right)$, so that $f_i^\alpha+ \epsilon g_i^\alpha= \sum_{\beta=1}^N\left( s_{ij\beta}^\alpha + \epsilon h_{ij\beta}^\alpha \right)\left( f_j^\beta + \epsilon \left[ p_{ij}, f_j^\beta \right]+ \epsilon g_j^\beta\right)$. This implies that we obtain a first-order simultaneous deformation of $X\subset Y$.

Next we identify obstructions. Let $e: 0 \to (t) \to  \tilde{A} \to A \to 0$ be a small extension in $\bold{Art}$ and $\eta:=\left(\mathcal{X} \subset \mathcal{Y} \right)$ be a simultaneous deformation of $X\subset Y$ over $A$. Let $\mathcal{U}=\left\{ U_i \right\}$ be an affine covering of $Y$ such that we have isomorphisms $\theta_i: U_i\times \textnormal{Spec}\left( A \right) \to \mathcal{Y}|_{U_i}$, and $\theta_{ij}:=\theta_j^{-1} \theta_i: U_{ij}\times \textnormal{Spec}\left( A \right) \to  U_{ij} \times \textnormal{Spec}\left( k[\epsilon] \right)$ is an isomorphism with $\theta_{jk}\theta_{ij}= \theta_{ik}$ on $U_{ijk}\times \textnormal{Spec}(A)$ which corresponds to the ring homomorphism $f_{ij}:\Gamma\left( U_{ij}, \mathcal{O}_Y\right)\otimes A \to \Gamma\left( U_{ij}, \mathcal{O}_Y \right)\otimes A$ with $f_{ij}f_{jk}= f_{ik}$. On the other hand, $\mathcal{X}$ is determined by a ideal sheaf $\mathcal{I}_A$ locally generated by $\left(F_i^1,..., F_i^N \right)$ in $\Gamma\left( U_i, \mathcal{O}_Y \right)\otimes A$ such that $F_i^\alpha$ induces $f_i^\alpha$, and $\left\{ F_i^1,..., F_i^N\right\}$ is a regular sequence. Since $\left(F_i^1,..., F_i^N \right)=\left( f_{ij}\left( F_j^1 \right),..., f_{ij}\left(F_j^N \right) \right)$, we have $F_i^\alpha= \sum_{\beta=1}^N R_{ij\beta}^\alpha f_{ij}\left( F_j^\beta \right)$ for some $R_{ij\beta}^\alpha \in \Gamma\left( U_{ij}, \mathcal{O}_Y \right)\otimes A$ which induces $s_{ij\beta}^\alpha$. In order to see if there exists a lifting of $\mathcal{X} \subset \mathcal{Y}$ to $\tilde{A}$, we choose arbitrary automorphism $\left\{ \tilde{f}_{ij}:\Gamma\left(U_{ij}, \mathcal{O}_Y \right) \otimes \tilde{A} \to \Gamma\left( U_{ij}, \mathcal{O}_Y \right)\otimes \tilde{A} \right\}$ which restricts to $f_{ij}$, and arbitrary lifting $\tilde{F}_i^\alpha \in \Gamma\left( U_i, \mathcal{O}_Y \right)\otimes \tilde{A}$ of $F_i^\alpha$ and arbitrary lifting $\tilde{R}_{ij\beta}^\alpha \in \Gamma\left( U_{ij}, \mathcal{O}_Y \right)\otimes \tilde{A}$ of $R_{ij\beta}^\alpha$ Then we have $\tilde{f}_{ij} \tilde{f}_{jk} \tilde{f}_{ki}= \textnormal{Id} + t d_{ijk}$ for some $d_{ijk}\in \Gamma\left( U_{ijk}, T_X \right)$ with $\delta\left(\left\{ d_{ijk} \right\} \right)=0$, and $\tilde{F}_i^\alpha - \sum_{\beta=1}^N \tilde{R}_{ij\beta}^\alpha\tilde{f}_{ij}\left( \tilde{F}_j^\beta \right)= t B_{ij}^\alpha$ for some $B_{ij}^\alpha \in \Gamma\left( U_{ij}, \mathcal{O}_Y \right)$. We claim that $\left(\left\{\left( -\bar{B}_{ij}^1,..., -\bar{B}_{ij}^N \right) \right\} , \left\{ d_{ijk} \right\}   \right) \in C^0\left( \mathcal{U} \cap X, \mathcal{N}_{X/Y} \right) \bigoplus C^2\left( \mathcal{U}, T_Y \right)$ defines a $1$-cocycle in the above \v Cech resolution of $\mathcal{S}^\bullet$. In fact, we note that since $\tilde{f}_{ij}\tilde{f}_{jk}=\tilde{f}_{ik} + t d_{ijk}$, we have
\begin{align*}
&t\left( \sum_{\beta=1}^N s_{ij\beta}^\alpha B_{jk}^\beta- B_{ik}^\alpha + B_{ij}^\alpha \right) \\
& = \sum_{\beta,\gamma=1}^N \tilde{R}_{ij\beta}^\alpha \tilde{f}_{ij}\left(\tilde{F}_j^\beta \right) - \sum_{\beta, \gamma=1}^N \tilde{R}_{ij\beta}^\alpha \tilde{f}_{ij}\left(\tilde{R}_{jk\gamma}^\beta\right) \cdot \tilde{f}_{ij} \tilde{f}_{jk}\left( \tilde{F}_k^\gamma \right) - \tilde{F}_i^\alpha + \sum_{\beta=1}^N \tilde{R}_{ik\beta}^\alpha \tilde{f}_{ik}\left( \tilde{F}_k^\beta \right) + \tilde{F}_i^\alpha -  \sum_{\beta=1}^N \tilde{R}_{ij\beta}^\alpha \tilde{f}_{ij}\left( \tilde{F}_j^\beta \right)\\
&= - \sum_{\beta, \gamma=1}^N \tilde{R}_{ij\beta}^\alpha\tilde{f}_{ij}\left( \tilde{R}_{jk\gamma}^\beta \right)\cdot \left( \tilde{f}_{ik} + t d_{ijk} \right) \left(  \tilde{F}_k^\gamma \right) + \sum_{\beta=1}^N \tilde{R}_{ik\beta}^\alpha \tilde{f}_{ik}\left( \tilde{F}_k^\beta \right) \\
& = \sum_{\gamma=1}^N \left( \tilde{R}_{ik\gamma}^\alpha - \sum_{\beta=1}^N \tilde{R}_{ij\beta}^\alpha \tilde{f}_{ij}\left( \tilde{R}_{jk\gamma}^\beta \right)\right) \tilde{f}_{ik}\left( \tilde{F}_k^\gamma \right) - t \sum_{\beta, \gamma=1}^N s_{ij\beta}^\alpha s_{jk\gamma}^\beta \left[ d_{ijk}, f_k^\gamma \right] \\
&= \sum_{\gamma=1}^N \left( \tilde{R}_{ik\gamma}^\alpha - \sum_{\beta=1}^N \tilde{R}_{ij\beta}^\alpha \tilde{f}_{ij}\left( \tilde{R}_{jk\gamma}^\beta \right)\right) \tilde{f}_{ik}\left( \tilde{F}_k^\gamma \right) - t \left[ d_{ijk}, f_i^\alpha \right] + t \sum_{\beta, \gamma=1}^N \left[ d_{ijk}, s_{ij\beta}^\alpha s_{jk\gamma}^\beta \right] f_k^\gamma
\end{align*}
We note that since $\sum_{\gamma=1}^N \left( R_{ik\gamma}^\alpha - \sum_{\beta=1}^N R_{ij\beta}^\alpha f_{ij}\left( R_{jk\gamma}^\beta \right)\right) f_{ik}\left(F_k^\gamma \right)=0$, there is a lifting $M_{ijk}^{\alpha \gamma}\in \Gamma\left( U_{ijk}, \mathcal{O}_Y\right)\otimes \tilde{A}$ of $R_{ik\gamma}^\alpha - \sum_{\beta=1}^N R_{ij\beta}^\alpha f_{ij}\left( R_{jk\gamma}^\beta \right)$ such that $\sum_{\gamma=1}^N \tilde{M}_{ijk}^{\alpha \gamma}\tilde{f}_{ik}\left(\tilde{F}_k^\gamma \right)=0$. Then there exists $P_{ijk}^{\alpha \gamma}\in \Gamma\left( U_{ijk}, \mathcal{O}_Y \right)$ such that $t P_{ijk}^{\alpha \gamma}= \left( \tilde{R}_{ik\gamma}^\alpha - \sum_{\beta=1}^N \tilde{R}_{ij\beta}^\alpha \tilde{f}_{ij}\left( \tilde{R}_{jk\gamma}^\beta \right) \right) - \tilde{M}_{ijk}^{\alpha \gamma}$. Then we have
\begin{align}\label{sim3}
t\left( \sum_{\beta=1}^N s_{ij\beta}^\alpha B_{jk}^\beta- B_{ik}^\alpha + B_{ij}^\alpha \right)= t\sum_{\gamma=1}^N P_{ijk}^{\alpha \gamma} f_j^\gamma  - t \left[ d_{ijk}, f_i^\alpha \right] + t \sum_{\beta, \gamma=1}^N \left[ d_{ijk}, s_{ij\beta}^\alpha s_{jk\gamma}^\beta \right] f_k^\gamma
\end{align}
Then by taking $-$ on $\textnormal{(\ref{sim3})}$, i.e. restricting to $X$, we obtain
\begin{align}\label{nns14}
\sum_{\beta=1}^N \bar{s}_{ij\beta}^\alpha \bar{B}_{jk}^\beta - \bar{B}_{ik}^\alpha + \bar{B}_{ij}^\alpha + \overline{\left[ d_{ijk}, f_i^\alpha \right] }= 0
\end{align}
This proves the claim. Now we choose another arbitrary automorphism $\tilde{f}_{ij}':\Gamma\left( U_{ij}, \mathcal{O}_Y\right)\otimes \tilde{A}\to \Gamma\left( U_{ij} , \mathcal{O}_Y \right)\otimes \tilde{A}$ which restricts to $f_{ij}$ and another arbitrary lifting $\tilde{F}_i'^\alpha \in \Gamma\left( U_i, \mathcal{O}_Y \right)\otimes \tilde{A}$ of $F_i^\alpha$ and another arbitrary lifting $\tilde{R}_{ij\beta}'^\alpha\in \Gamma\left( U_{ij}, \mathcal{O}_Y \right)\otimes \tilde{A}$ of $R_{ij\beta}^\alpha$. We show that the associated cohomology class $b:=\left(\left\{\left(-\bar{B}_{ij}'^1,..., -\bar{B}_{ij}'^N \right) \right\}, \left\{ d_{ijk}' \right\} \right)$ is cohomologous to $a:=\left(\left\{ \left(  - \bar{B}_i^1,..., - \bar{B}_i^N \right) \right\}, \left\{ d_{ijk}\right\} \right)$. In fact, we note that $\tilde{F}_i'^\alpha= \tilde{F}_i^\alpha + t A_i^\alpha$ for some $A_i^\alpha \in \Gamma\left(U_i, \mathcal{O}_Y \right)$, $\tilde{R}_{ij\beta}'^\alpha= \tilde{R}_{ij\beta}^\alpha + t C_{ij\beta}^\alpha$ for some $C_{ij\beta}^\alpha \in \Gamma\left( U_{ij}, \mathcal{O}_Y \right)$, and $\tilde{f}_{ij}'= \tilde{f}_{ij} + t p_{ij}$ for some $p_{ij}\in \Gamma\left(  U_{ij}, T_Y \right)$. Then $\delta\left( \left\{ p_{ij}\right\} \right)=\left\{ d_{ijk}'- d_{ijk}\right\}$ (see \cite{Ser06}) and we have
\begin{align}\label{sim2}
t\left( B_{ij}'^\alpha - B_{ij}^\alpha \right) &= \tilde{F}_i'^\alpha - \sum_{\beta=1}^N \tilde{R}_{ij\beta}'^\alpha \tilde{f}_{ij}'\left(\tilde{F}_j'^\beta \right) - \tilde{F}_i^\alpha + \sum_{\beta=1}^N \tilde{R}_{ij\beta}^\alpha \tilde{f}_{ij}\left( \tilde{F}_j^\beta \right)  \\
&= \tilde{F}_i^\alpha  + t A_i^\alpha - \sum_{\beta=1}^N \left( \tilde{R}_{ij\beta}^\alpha + t C_{ij\beta}^\alpha \right)\cdot \left(\tilde{f}_{ij} + t p_{ij} \right)\left( \tilde{F}_j^\beta + t A_j^\beta \right)  - \tilde{F}_i^\alpha + \sum_{\beta=1}^N \tilde{R}_{ij\beta}^\alpha \tilde{f}_{ij}\left( \tilde{F}_j^\beta \right) \notag \\
&= t A_i^\alpha - t\sum_{\beta=1}^N s_{ij\beta}^\alpha A_j^\beta - t \sum_{\beta=1}^N s_{ij\beta}^\alpha\left[ p_{ij}, f_j^\beta \right] - t \sum_{\beta=1}^N C_{ij\beta}^\alpha f_j^\beta   \notag
\end{align}
Then by taking $-$ on $\textnormal{(\ref{sim2})}$, we obtain
\begin{align}\label{nns15}
-\bar{B}_{ij}'^\alpha - \left(- \bar{B}_{ij}^\alpha\right)= - \bar{A}_i^\alpha + \sum_{\beta=1}^N \bar{s}_{ij\beta}^\alpha \bar{A}_j^\beta + \overline{\left[ p_{ij}, f_i^\alpha \right]}
\end{align}
This proves that $a$ is cohomologous to $b$. So given a small extension $e: 0 \to (t) \to \tilde{A} \to A \to 0$ and an infinitesimal simultaneous deformation $\eta$ of $X\subset Y$  over $A$, we can associate an element $o_\eta(e):=$ the cohomology class of $a\in \mathbb{H}^2 \left( Y, \mathcal{S}^\bullet \right)$. We note that $o_\eta(e)=0$ if and only if there exists $\left( \left\{ \left(- K_i^1,..., - K_i^N \right) \right\}, \left\{ d_{ij} \right\} \right)\in C^0\left( \mathcal{U}\cap X, \mathcal{N}_{X/Y} \right)\bigoplus C^1\left( \mathcal{U}, T_Y \right)$ such that $d_{ij}- d_{jk} + d_{ik}= d_{ijk}$ and $\delta\left( \left\{\left( - K_i^1,..., -K_i^N \right) \right\} \right)=\left\{\left(-\bar{B}_{ij}^1,..., -\bar{B}_{ij}^N \right) \right\}$, so that
\begin{align*}
\bar{B}_{ij}^\alpha = \sum_{\beta=1}^N \bar{s}_{ij\beta}^\alpha K_j^\beta - K_i^\alpha -\overline{\left[ d_{ij}, f_i^\alpha \right]}
\end{align*}

Then we have $\left( \tilde{f}_{ij}- t d_{ij}\right)\left( \tilde{f}_{jk}- t d_{jk}\right)= \tilde{f}_{ik} - t d_{ik}$ and by letting $\tilde{K}_i^\alpha\in\Gamma\left( U_i, \mathcal{O}_Y \right)\otimes \tilde{A}$ be a lifting of $K_i^\alpha$, we have
\begin{align*}
B_{ij}^\alpha = \sum_{\beta=1}^N s_{ij\beta}^\alpha \tilde{K}_j^\beta - \tilde{K}_i^\alpha -  \sum_{\beta=1}^N s_{ij\beta}^\alpha \left[ d_{ij}, f_j^\beta \right] + \sum_{\beta=1}^N Q_{ij\beta}^\alpha f_j^\beta \,\,\,\,\,\,\,\,\textnormal{for some}\,\,\, Q_{ij\beta}^\alpha \in \Gamma\left ( U_{ij}, \mathcal{O}_Y \right)
\end{align*}
Then we have
\begin{align}
&\tilde{F}_i^\alpha - \sum_{\beta=1}^N \tilde{R}_{ij\beta}^\alpha \tilde{f}_{ij}\left(\tilde{F}_j^\beta \right) = t B_{ij}^\alpha  = \sum_{\beta=1}^N \tilde{R}_{ij\beta}^\alpha t \tilde{K}_j^\beta - t \tilde{K}_i^\alpha - \sum_{\beta=1}^N \tilde{R}_{ij\beta}^\alpha \left[td_{ij}, \tilde{F}_j^\beta \right] + \sum_{\beta=1}^N t Q_{ij\beta}^\alpha  \tilde{f}_{ij}\left(\tilde{F}_j^\beta\right) \notag \\
&\Longrightarrow \tilde{F}_i^\alpha + t \tilde{K}_i^\alpha= \sum_{\beta=1}^N \left( \tilde{R}_{ij\beta}^\alpha + t Q_{ij\beta}^\alpha \right)\left( \tilde{f}_{ij} - t d_{ij}  \right) \left( \tilde{F}_j^\beta + t \tilde{K}_j^\beta \right) \label{nns17}
\end{align}
Hence a lifting of $\eta$ to $\tilde{A}$ exists. This completes the proof of Proposition \ref{sim1}.

\end{proof}

\subsection{Simultaneous deformations of a non-degenerate invariant closed nonsingular subvariety and a foliated nonsingular variety defined by a locally free subsheaf of the tangent sheaf}\label{ins3}\

Let $X$ be a non-degenerate invariant closed nonsingular subvariety of a foliated nonsingular variety $\left(Y, T_{\mathcal{F}_0}\right)$ with $T_{\mathcal{F}_0}$ locally free such that we have the exact sequence $0\to T_{\mathcal{F}_0}|_X \to T_Y|_X \to \frac{T_Y}{T_{\mathcal{F}_0}}|_X \to 0$, so that $T_{\mathcal{F}_0}$ induces a locally free subsheaf $T_{\mathcal{F}_{X_0}}:= T_{\mathcal{F}_0}|_X$ of $T_X$ of same rank with $T_{\mathcal{F}_0}$. An infinitesimal (simultaneous) deformation of $X\subset \left(Y, T_{\mathcal{F}_0}\right)$ over $A \in \bold{Art}$ is a cartesian diagram of algebraic schemes
\begin{center}
$\begin{CD}
\left( X, T_{\mathcal{F}_{X_0}}\right) \subset \left( Y, T_{\mathcal{F}_0} \right) @>>> \mathcal{X} \subset \left(\mathcal{Y}, T_{\mathcal{F}}\right)\\
 @VVV @VV \pi V\\
 \textnormal{Spec}(k) @>>> \textnormal{Spec}(A)
\end{CD}$
\end{center}
where $\pi:\left(\mathcal{Y}, T_{\mathcal{F}}\right) \to \textnormal{Spec}(A)$ is an infinitesimal foliated deformation of $\left( Y, T_{\mathcal{F}_0}\right)$ over $A$ in terms of tangent sheaves in the sense of Part II, and $\pi|_\mathcal{X}:\mathcal{X}\to \textnormal{Spec}(A)$ is flat over $A$, and $\mathcal{X}$ is a non-degenerate invariant closed subscheme of $\left( \mathcal{Y},  T_\mathcal{F} \right)$ over $A$ such that we have the exact sequence $0 \to T_{\mathcal{F}_{\mathcal{X}}}:=T_\mathcal{F}|_\mathcal{X}\to  T_{\mathcal{Y}/\textnormal{Spec}(A)}|_\mathcal{X}\to \frac{T_{\mathcal{Y}/\textnormal{Spec}(A)}}{T_\mathcal{F}}|_\mathcal{X}\to 0$ and $\frac{T_{\mathcal{Y}/\textnormal{Spec}(A)}}{T_\mathcal{F} }|_\mathcal{X} $ is flat over $A$, and $T_{\mathcal{F}}|_{\mathcal{X}}$ induces $T_{\mathcal{F}_{X_0}}=T_{\mathcal{F}_0}|_X \mod \mathfrak{m}_A$. Two infinitesimal deformations $\mathcal{X} \subset \left( \mathcal{Y}, T_{\mathcal{F}} \right)$ and $\mathcal{X}'\subset \left( \mathcal{Y}' , T_{\mathcal{F}'} \right)$ of $X\subset \left( Y, T_{\mathcal{F}_0}\right)$ over $A$ are isomorphic if there is an isomorphism $\phi:\mathcal{Y} \to \mathcal{Y}'$ over $A$ with $\phi^* T_{\mathcal{F}'}= T_\mathcal{F}$ and $\phi\left(\mathcal{X}\right)= \mathcal{X}'$, which induces the identity on $X\subset \left(Y, T_{\mathcal{F}_0} \right)$. Then we can define a functor of Artin rings
\begin{align*}
\textnormal{FDef}_{X\subset \left(Y, T_{\mathcal{F}_0} \right)} : \bold{Art}&\to \textnormal{(Sets)} \\
                                         A &\mapsto \left\{\textnormal{infinitesimal deformations of $X\subset \left( Y, T_{\mathcal{F}_0}\right)$ over $A$} \right\}/\textnormal{isomorphisms}
\end{align*}

\begin{remark}
Since $T_{\mathcal{F}_{\mathcal{X}}} \subset T_{\mathcal{X}/\textnormal{Spec}(A)} \subset T_{\mathcal{Y}/\textnormal{Spec}(A)}|_\mathcal{X}$ induces $T_{\mathcal{F}_{X_0}}\subset T_X \subset T_Y|_X$ $\mod \mathfrak{m}_A$, we see that $T_{\mathcal{X}/\textnormal{Spec}(A)}/T_{\mathcal{F}_{\mathcal{X}}}$ is flat over $\textnormal{Spec}(A)$.
\end{remark}

We recall the complex of sheaves $\left(X, Y, T_{\mathcal{F}_0} \right)^\bullet$ from $\textnormal{(\ref{iaa2})}$. We will show that $\left( X, Y, T_{\mathcal{F}_0} \right)^\bullet$ controls simultaneous deformations of $X\subset \left(Y, T_{\mathcal{F}_0} \right)$.

\begin{proposition}\label{ivs9}
Given a non-degenerate invariant closed nonsingular subvariety $X$ of a foliated nonsingular variety $\left(Y, T_{\mathcal{F}_0}\right)$ with $T_{\mathcal{F}_0}$ locally free,
\begin{enumerate}
\item There is a natural identification
\begin{align*}
\textnormal{FDef}_{X\subset \left(Y, T_{\mathcal{F}_0}\right)}\left(k[\epsilon] \right) \cong \mathbb{H}^1\left( Y, \left(X, Y, T_{\mathcal{F}_0} \right)^\bullet  \right)
\end{align*}
\item Given an infinitesimal simultaneous deformation $\eta$ of $X\subset \left( Y, T_{\mathcal{F}_0} \right)$ over $A\in \bold{Art}$ and a small extension $e: 0 \to (t) \to \tilde{A} \to A \to 0$, we can associate an element $o_\xi(e)\in \mathbb{H}^2\left( Y, \left(X, Y, T_{\mathcal{F}_0}\right)^\bullet \right)$, which is zero if and only if there is a lifting of $\eta$ to $\tilde{A}$.
\end{enumerate}
\end{proposition}

\begin{proof}
Let $\mathcal{U}= \left\{U_i \right\}$ be an affine open covering of $Y$ and let $I_i= \left(f_i^1,..., f_i^N\right)$ be a foliated ideal of $\Gamma\left(U_i, \mathcal{O}_Y\right)$ defining $U_i\cap X$ such that $\left\{f_i^1,..., f_i^N \right\}$ is a regular sequence. We keep the notations in subsection \ref{ai1}.

A first-order simultaneous deformation of $X\subset \left(Y, T_{\mathcal{F}_0}\right)$ over $k[\epsilon]$ is a flat family
\begin{center}
$\begin{CD}
X \subset \left(Y, T_{\mathcal{F}_0}\right) @>>> \mathcal{X} \subset \left(\mathcal{Y}, T_{\mathcal{F}} \right) \\
@VVV @VVV \\
\textnormal{Spec}(k) @>>> \textnormal{Spec}\left(k[\epsilon]\right)
\end{CD}$
\end{center}
where $\left(\mathcal{Y}, T_{\mathcal{F}}\right)$ is a flat foliated deformation of $\left(Y, T_{\mathcal{F}_0}\right)$ over $k[\epsilon]$, and $\mathcal{X}$ is determined by a foliated ideal sheaf $\mathcal{I}$ of $(\mathcal{Y}, T_{\mathcal{F}})$. We recall in Part II that $\mathcal{Y}$ is covered by $\{U_i\}$ such that $\theta_i: \left( U_i\times \textnormal{Spec}\\\left(k[\epsilon] \right) , T_{\mathcal{F}_i}\right) \to \left(\mathcal{Y}|_{U_i}, T_\mathcal{F}|_{U_i} \right)$ with $T_{\mathcal{F}_i}:=\theta_i^* T_{\mathcal{F}}|_{U_i}$ is a foliated isomorphism, and $T_{\mathcal{F}_i}$ is generated by $T_{0i}^\alpha + \epsilon T_i'^\alpha,\alpha=1,..., p$, where $T_i'^\alpha \in \Gamma\left(U_i, T_Y\right)$. For all $i$, $\theta_{ij}:=\theta_j^{-1}\theta_i$ corresponds to $p_{ij}\in \Gamma\left(U_{ij}, T_X\right)$. Let $\overline{T_i'}:\Gamma\left(U_i, T_{\mathcal{F}_0}\right)\to \Gamma\left(U_i, \frac{T_X}{T_{\mathcal{F}_0}}\right), T_{0i}^\alpha \mapsto \overline{T_i'^\alpha}$. Then we have shown in Part II that $D_1\left( \left\{T_i' \right\}\right)=0$, $\delta\left( \left\{T_i' \right\}\right)+ D_0\left( \left\{p_{ij} \right\}\right)=0$ and $\delta\left( \left\{p_{ij} \right\}\right)=0$. On the other hand, $\mathcal{X}$ is determined by a foliated ideal sheaf $\mathcal{I}$ locally generated by $\left\{f_i^1+ \epsilon g_i^\alpha \right\},\alpha=1,...,N$ for some $g_i^\alpha \in \Gamma\left( U_i, \mathcal{O}_Y \right)$, so that as in $\textnormal{(\ref{nns9})}$, we have
\begin{align*}
\bar{g}_i^\alpha = \sum_{\beta=1}^N \overline{s}_{ij\beta}^\alpha \bar{g}_j^\beta+ \overline{\left[p_{ij}, f_i^\alpha \right]}
\end{align*}
On the other hand, since $\left( f_i^1 + \epsilon g_i^1,..., f_i^N + \epsilon g_i^N \right)$ is a foliated ideal, as in $\textnormal{(\ref{nns10})}$, we have
\begin{align*}
\overline{\left[T_{i}'^\alpha, f_i^\beta \right] } +\left[\overline{T}_{0i}^\alpha, \bar{g}_i^\beta \right] - \sum_{\gamma=1}^p \bar{g}_i^\gamma \bar{h}_{i\alpha\beta}^\gamma=0
\end{align*}
Then $\left( \left\{ \overline{T_i'} \right\}, \left\{ \left(\bar{g}_i^1,..., \bar{g}_i^N \right) \right\} , \left\{ p_{ij}\right\} \right)\in C^0\left( \mathcal{U}, \mathscr{H}om_{\mathcal{O}_Y}\left(T_{\mathcal{F}_0}, \frac{T_Y}{T_{\mathcal{F}_0}} \right)  \right) \bigoplus C^0 \left( \mathcal{U}\cap X, \mathcal{N}_{X/Y} \right) \bigoplus C^1\left( \mathcal{U}, T_Y \right)$ defines a $1$-cocycle in the following \v Cech resolution of $\left( X , Y , T_{\mathcal{F}_0} \right)^\bullet$:
{\Small{\begin{center}
$\begin{CD}
\cdots \\
@AE_2AA \\
C^0\left(\mathcal{U}, \left(\bigwedge^2 T_{\mathcal{F}_0}^* \otimes \frac{T_Y}{T_{\mathcal{F}_0}} \right) \bigoplus i_*\left( T_{\mathcal{F}_{X_0}}^*\otimes \mathcal{N}_{X/Y} \right) \right) @>-\delta >> \cdots \\
@AE_1AA  @AE_1AA \\
C^0\left(\mathcal{U}, \left(T_{\mathcal{F}_0}^*\otimes \frac{T_Y}{T_{\mathcal{F}_0}}\right) \bigoplus i_*\mathcal{N}_{X/Y} \right) @>\delta>> C^1\left(\mathcal{U}, \left(T_{\mathcal{F}_0}^*\otimes \frac{T_Y}{T_{\mathcal{F}_0}}\right) \bigoplus i_*\mathcal{N}_{X/Y}  \right) @>-\delta>>  \cdots\\
@AE_0 AA @AE_0AA @AE_0AA \\
C^0\left(\mathcal{U}, T_Y \right) @>-\delta >> C^1\left(\mathcal{U}, T_Y \right) @>\delta>> C^2 \left(\mathcal{U}, T_Y \right) @>-\delta >> \cdots 
\end{CD}$
\end{center}}}

We show that for two equivalent first-order simultaneous foliated deformations of $X\subset \left( Y, T_{\mathcal{F}_0}\right)$, the associated $1$-cocycles are equivalent. Let $\mathcal{X}'\subset \left( \mathcal{Y}', T_{\mathcal{F}'} \right)$ be another simultaneous foliated deformation of $X \subset \left( Y , T_{\mathcal{F}_0} \right)$ over $k[\epsilon]$ which induces $\left( \left\{ \overline{T_i''}  \right\}, \left\{ \left(\bar{g}_i'^1,..., \bar{g}_i'^N \right) \right\} , \left\{ p_{ij}' \right\} \right)$ and $\Phi:\left( \mathcal{Y}, T_{\mathcal{F}} \right)\to \left( \mathcal{Y}', T_{\mathcal{F}'} \right)$ is a foliated isomorphism with $\Phi\left(\mathcal{X} \right)=\mathcal{X}'$ inducing the identity on $X\subset \left( Y, T_{\mathcal{F}_0} \right)$. Let $\alpha_i$ in $\textnormal{(\ref{nns11})}$ correspond to $1+ \epsilon a_i$ for $a_i\in \Gamma\left( U_i, T_Y \right)$ as in the proof of Proposition \ref{sim1}. Then as in Part II, we have $\left[ a_i, T_{0i}^\alpha\right]= T_i'^\alpha - T_i''^\alpha - \sum_{\beta=1}^p b_i^{\alpha\beta} T_{0i}^\beta$ for some $b_i^{\alpha\beta}\in \Gamma\left( U_{i} , \mathcal{O}_Y \right)$, and as in the proof of Proposition \ref{sim1}, we have $\bar{g}_i'^\alpha+ \overline{\left[ a_i, f_i^\alpha \right]}= \bar{g}_i^\alpha$ and $a_i- a_j= p_{ij}- p_{ij}'$. This implies that $\left( \left\{ \overline{T_i' } \right\}, \left\{\left(\bar{g}_i^1,..., \bar{g}_i^N \right) \right\}, \left\{ p_{ij} \right\} \right)$ and $\left( \left\{ \overline{T_i''} \right\}, \left\{ \left(\bar{g}_i'^1,..., \bar{g}_i'^N\right) \right\}, \left\{ p_{ij}' \right\} \right)$ are cohomologous.

We define an inverse map. Given an element in $\mathbb{H}^1\left( Y, \left( X, Y, T_{\mathcal{F}_0} \right)^\bullet \right)$. We represent the element by a \v Cech $1$-cocycle $\left( \left\{ \overline{T_i'} \right\}, \left\{ \left(\bar{g}_i^1,..., \bar{g}_i^N \right) \right\} , \left\{ p_{ij}\right\} \right)$ for an affine open covering $\mathcal{U}=\left\{ U_i \right\}$ of $Y$ satisfying the conditions given in Part II and in the proof of Proposition \ref{sim1}. Then by reversing the process, we obtain a first-order simultaneous foliated deformation of $X\subset \left( Y,  T_{\mathcal{F}_0} \right)$.

Next we identify obstructions. Let $e: 0 \to (t) \to  \tilde{A} \to A \to 0$ be a small extension in $\bold{Art}$ and $\eta:=\left(\mathcal{X} \subset \left( \mathcal{Y}, T_\mathcal{F} \right) \right)$ be a simultaneous foliated deformation of $X\subset \left( Y, T_{\mathcal{F}_0}\right)$ over $A$. Let $\mathcal{U}=\{U_i\}$ be an affine covering of $Y$ such that we have foliated isomorphisms $\theta_i: (U_i\times \textnormal{Spec}(A), T_{\mathcal{F}_i})\to (\mathcal{X}|_{U_i}, T_\mathcal{F}|_{U_i} )$, where $T_{\mathcal{F}_i}\subset T_X|_{U_i}\otimes A$ is the induced foliation on $U_i\times \textnormal{Spec}(A)$ from $T_\mathcal{F}$ via $\theta_i$. Let $\Gamma(U_i, T_{\mathcal{F}_i})\subset \Gamma(U_i, T_X)\otimes A$ be generated by $T_i^\alpha,\alpha=1,...,p$ which induces $T_{0i}^\alpha$ modulo $\mathfrak{m}_A$ with $\left[T_i^\alpha, T_i^\beta\right]=\sum_{\gamma=1}^p g_{i\alpha\beta}^\gamma T_i^\gamma$ for some $g_{i\alpha\beta}^\gamma \in\Gamma\left( U_i, \mathcal{O}_X \right)\otimes A$ which induces $\left[ T_{0i}^\alpha, T_{0i}^\beta \right]= \sum_{\gamma=1}^p g_{0i\alpha\beta}^\gamma T_{0i}^\gamma$ modulo $\mathfrak{m}_A$, and $\theta_{ij}:=\theta_j^{-1}\theta_i: \left(U_{ij}\times \textnormal{Spec}(A), T_{\mathcal{F}_i}\right)\to \left(U_{ij}\times \textnormal{Spec}(A), T_{\mathcal{F}_j}\right)$ is a foliated isomorphism with $\theta_{jk}\theta_{ij}=\theta_{ik}$ on $U_{ijk}\times \textnormal{Spec}(A)$ and $\theta_{ij}^*\left(T_{\mathcal{F}_j}\right)=T_{\mathcal{F}_i}$ and $\theta_{ji}^* \left(T_i^\alpha \right)=\sum_{\beta=1}^p r_{ij}^{\alpha\beta} T_j^\beta$ for some $r_{ij}^{\alpha\beta}\in \Gamma\left(U_{ij},\mathcal{O}_X\right)\otimes A$, which induces $T_{0i}^\alpha= \sum_{\beta=1}^p r_{0ij}^{\alpha\beta} T_{0j}^\beta$ modulo $\mathfrak{m}_A$. We let $f_{ij}:\left(\Gamma\left( U_{ij}, \mathcal{O}_X \right)\otimes A, T_{\mathcal{F}_j} \right) \to \left( \Gamma\left( U_{ij}, \mathcal{O}_X \right)\otimes A,  T_{\mathcal{F}_i} \right)$ be the ring homomorphism corresponding to $\theta_{ij}$. Then we have $f_{ij}f_{jk}=f_{ik}$. On the other hand, $\mathcal{X}$ is determined by an ideal sheaf $\mathcal{I}_A$ locally generated by $\left(F_i^1,..., F_i^N \right)$ in $\Gamma\left( U_i, \mathcal{O}_Y \right)\otimes A$ such that $F_i^\alpha$ induces $f_i^\alpha$, and $\left\{ F_i^1,..., F_i^N\right\}$ is a regular sequence. Since $\left(F_i^1,..., F_i^N \right)=\left( f_{ij}\left( F_j^1 \right),..., f_{ij}\left(F_j^N \right) \right)$, we have $F_i^\alpha= \sum_{\beta=1}^N R_{ij\beta}^\alpha f_{ij}\left( F_j^\beta \right)$ for some $R_{ij\beta}^\alpha \in \Gamma\left( U_{ij}, \mathcal{O}_Y \right)\otimes A$ which induces $s_{ij\beta}^\alpha$. Since $\left(F_i^1,..., F_i^N \right)$ is a foliated ideal, we have $\left[ T_i^\alpha, F_i^\beta \right]= \sum_{\gamma=1}^N F_i^\gamma H_{i\alpha\beta}^\gamma$ for some $H_{i\alpha\beta}^\gamma \in \Gamma\left( U_i, \mathcal{O}_Y \right)$ which induces $h_{i\alpha\beta}^\gamma$. Then we note that
\begin{align*}
\left[ T_i^\alpha, F_i^\beta \right]&=\left[ T_i^\alpha, \sum_{\gamma=1}^N R_{ij\gamma}^\beta f_{ij}\left(F_j^\gamma\right) \right]= \sum_{\gamma=1}^N \left[ T_i^\alpha , R_{ij\gamma}^\beta \right] f_{ij}\left( F_j^\gamma \right) + \sum_{\gamma=1}^N R_{ij\gamma}^\beta f_{ij}\left(\left[ \theta_{ji}^* T_i^\alpha, F_j^\gamma \right] \right) \\
&=  \sum_{\gamma=1}^N \left[ T_i^\alpha , R_{ij\gamma}^\beta \right] f_{ij}\left( F_j^\gamma \right)  + \sum_{\gamma=1}^N \sum_{\eta=1}^p R_{ij\gamma}^\beta f_{ij}\left( r_{ij}^{\alpha\eta} \right)f_{ij}\left( \left[ T_j^\eta, F_j^\gamma \right] \right) \\
&= \sum_{\gamma=1}^N \left[ T_i^\alpha , R_{ij\gamma}^\beta \right] f_{ij}\left( F_j^\gamma \right)  + \sum_{\gamma,\delta=1}^N \sum_{\eta=1}^p R_{ij\gamma}^\beta f_{ij}\left( r_{ij}^{\alpha\eta} \right)f_{ij}\left( F_j^\delta\right) f_{ij}\left( H_{j\eta \gamma}^\delta \right)\\
\left[ T_i^\alpha, F_i^\beta \right] &= \sum_{\gamma=1}^p F_i^\gamma H_{i\alpha\beta}^\gamma = \sum_{\gamma, \delta=1}^N R_{ij\delta}^\gamma f_{ij}\left(F_j^\delta \right) H_{i\alpha\beta}^\gamma
\end{align*}
Then we have
\begin{align}\label{nns13}
\sum_{\delta=1}^N f_{ij}\left(F_j^\delta\right) \left( \left[ T_i^\alpha, R_{ij\delta}^\beta \right] + \sum_{\eta=1}^p \sum_{\eta=1}^N R_{ij\gamma}^\beta f_{ij}\left( r_{ij}^{\alpha \eta} \right) f_{ij}\left( H_{j\eta \gamma}^\delta \right) - \sum_{\gamma=1}^N R_{ij\delta}^\gamma H_{i\alpha\beta}^\gamma  \right)=0
\end{align}

In order to see if there exists a lifting of $\mathcal{X} \subset \left( \mathcal{Y}, T_\mathcal{F} \right)$ to $\tilde{A}$, we choose arbitrary automorphism $\left\{\tilde{\theta}_{ij} \right\}$ which restricts to $\theta_{ij}$ on $U_{ij}\times \textnormal{Spec}(A)$. Then $\tilde{\theta}_{ijk}=\tilde{\theta}_{ki}\tilde{\theta}_{jk}\tilde{\theta}_{ij}$ corresponds to $d_{ijk}\in \Gamma\left( U_{ijk}. T_X\right)$ with $\delta\left( d_{ijk} \right)=0$. Let $\tilde{F}_i^\alpha \in \Gamma\left(U_i, \mathcal{O}_Y \right)\otimes \tilde{A}$ be an arbitrary lifting of $F_i^\alpha$, $\tilde{R}_{ij\beta}^\alpha\in \Gamma\left(U_{ij}, \mathcal{O}_Y\right)\otimes \tilde{A}$ be an arbitrary lifting of $R_{ij\beta}^\alpha$, $\tilde{H}_{i\alpha\beta}^\gamma \in \Gamma\left(U_i, \mathcal{O}_Y\right)\otimes \tilde{A}$ be an arbitrary lifting of $H_{i\alpha\beta}^\gamma$, and $\tilde{T}_i^\alpha\in \Gamma\left(U_i, T_Y\right)\otimes \tilde{A}$ be an arbitrary lifting of $T_i^\alpha,\alpha=1,...,p$, and $\tilde{r}_{ij}^{\alpha\beta}\in \Gamma(U_{ij}, Y)\otimes \tilde{A}$ be an arbitrary lifting of $r_{ij}^{\alpha\beta}$, and $\tilde{g}_{i\alpha\beta}^\gamma\in \Gamma\left(U_i, \mathcal{O}_Y\right)\otimes \tilde{A}$ be an arbitrary lifting of $g_{i\alpha\beta}^\gamma$. Then $\left[\tilde{T}_i^\alpha, \tilde{F}_i^\beta \right]- \sum_{\gamma=1}^N \tilde{F}_i^\gamma \tilde{H}_{i\alpha\beta}^\gamma=t G_i^{\alpha\beta}\in \Gamma\left(U_i, \mathcal{O}_Y\right)$ for some $G_i^{\alpha\beta}\in \Gamma\left(U_i, \mathcal{O}_Y\right)$, and $\tilde{F}_i^\alpha  - \sum_{\beta=1}^N \tilde{R}_{ij\beta}^\alpha \tilde{f}_{ij}\left(\tilde{F}_j^\beta\right)= t B_{ij}^\alpha$ for some $B_{ij}^\alpha \in \Gamma\left(U_{ij}, \mathcal{O}_Y\right)$. On the other hand, $\tilde{\theta}_{ji}^* \tilde{T}_i^\alpha - \sum_{\beta=1}^p \tilde{r}_{ij}^{\alpha\beta} \tilde{T}_j^\beta= tW_{ij}^\alpha$ for some $W_{ij}^\alpha\in \Gamma(U_{ij}, T_X)$ and $\left[\tilde{T}_i^\alpha, \tilde{T}_i^\beta \right] - \sum_{\gamma=1}^p \tilde{g}_{i\alpha\beta}^\gamma \tilde{T}_i^\gamma= tP_i^{\alpha\beta}$ for some $P_i^{\alpha\beta}\in \Gamma\left(U_i, T_X\right)$. We define $W_{ij}:\Gamma\left(U_{ij}, T_{\mathcal{F}_0}\right)\to \Gamma\left(U_{ij}, \frac{T_Y}{T_{\mathcal{F}_0}} \right), T_{0i}^\alpha \mapsto \overline{W_{ij}^\alpha}$, and $P_i:\Gamma\left(U_i, \bigwedge^2 T_{\mathcal{F}_0} \right) \to \Gamma\left(U_i, \frac{T_X}{T_{\mathcal{F}_0}} \right), T_{0i}^\alpha \wedge T_{0i}^\beta \mapsto \overline{P_i^{\alpha\beta}}$, and we define $\phi_i\in \Gamma\left( U_i, \mathscr{H}om_{\mathcal{O}_X}\left( T_{\mathcal{F}_{X_0}}, \mathcal{N}_{X/Y} \right) \right)$ by
\begin{align*}
\phi_i: \Gamma\left( U_i\cap X, T_{\mathcal{F}_{X_0}} \right)&\to \Gamma\left( U_i\cap X, \mathcal{N}_{X/Y} \right)\cong \bigoplus^N \Gamma\left( U_i\cap X, \mathcal{O}_X \right) \\
             \overline{T}_{0i}^\alpha &\mapsto \left( \overline{G}_i^{\alpha 1},\cdots, \overline{G}_i^{\alpha N} \right)
\end{align*}
and then linearly extends to $\Gamma\left( U_i \cap X, T_{\mathcal{F}_{X_0}} \right)$, and we consider $\left(-\overline{B}_{ij}^1,..., -\overline{B}_{ij}^N \right)\in \bigoplus^N \Gamma\left(U_{ij}\cap X, \mathcal{O}_X \right)\cong \Gamma\left( U_{ij}\cap X, \mathcal{N}_{X/Y} \right)$.

 We claim that $\left\{ \left(P_i, \phi_i \right) \right\} \bigoplus \left\{ \left(-W_{ij}  , \left(-\overline{B}_{ij}^1,..., -\overline{B}_{ij}^N \right) \right) \right\} \bigoplus \left\{ d_{ijk} \right\}$ defines a $2$-cocycle in the above \v Cech resolution of $\left( X, Y, T_{\mathcal{F}_0} \right)^\bullet$. We have shown in Part II that $D_2(P_i)=0, -\delta\left( \left\{ P_i \right\} \right) + D_1 \left( \left\{ - W_{ij}\right\} \right)=0$ and $-\delta\left(\left\{ - W_{ij}\right\} \right)+ D_0\left( d_{ijk} \right)=0$, and $-\delta\left( d_{ijk} \right)=0$, and we have $E_2\left( \left\{\left( P_i, \phi_i \right) \right\} \right)=0$ as in the proof of Proposition \ref{ai6}. We show that $-\delta\left( \left\{\left( P_i, \phi_i \right) \right\} \right)+ E_1 \left( \left\{ - W_{ij}, \left( - \bar{B}_{ij}^1,..., - \bar{B}_{ij}^N \right) \right\} \right)=0$. In fact, we note that

 {\Small{\begin{align*}
&t\left[ T_{0i}^\alpha, B_{ij}^\beta \right]  = \left[ \tilde{T}_i^\alpha, \tilde{F}_i^\beta- \sum_{\eta=1}^N \tilde{R}_{ij\eta}^\beta \tilde{f}_{ij}\left( \tilde{F}_j^\eta\right)   \right] =\left[\tilde{T}_i^\alpha, \tilde{F}_i^\beta  \right] - \sum_{\eta=1}^N \left[\tilde{T}_i^\alpha,  \tilde{R}_{ij\eta}^\beta \right]\tilde{f}_{ij}\left(\tilde{F}_j^\eta \right) -\sum_{\eta=1}^N \tilde{R}_{ij\eta}^\beta \tilde{f}_{ij}\left( \left[ \tilde{\theta}_{ji}^* \tilde{T}_i^\alpha, \tilde{F}_j^\eta  \right] \right) \\
 &= t G_i^{\alpha\beta} + \sum_{\gamma=1}^p\tilde{F}_i^\gamma \tilde{H}_{i\alpha\beta}^\gamma - \sum_{\eta=1}^N \left[\tilde{T}_i^\alpha, \tilde{R}_{ij\eta}^\beta \right] \tilde{f}_{ij}\left(\tilde{F}_j^\eta \right) - \sum_{\eta=1}^N \tilde{R}_{ij\eta}^\beta \tilde{f}_{ij}\left(\left[ tW_{ij}^\alpha + \sum_{\gamma=1}^p \tilde{r}_{ij}^{\alpha\gamma} \tilde{T}_j^\gamma , \tilde
 {F}_j^\eta \right] \right)\\
 &= t G_i^{\alpha\beta} + \sum_{\gamma=1}^p\tilde{F}_i^\gamma \tilde{H}_{i\alpha\beta}^\gamma - \sum_{\eta=1}^N \left[\tilde{T}_i^\alpha, \tilde{R}_{ij\eta}^\beta \right] \tilde{f}_{ij}\left(\tilde{F}_j^\eta \right) - t\sum_{\eta=1}^N s_{ij\eta}^\beta \left[ W_{ij}^\alpha, f_j^\eta\right] - \sum_{\eta=1}^N \sum_{\gamma=1}^p \tilde{R}_{ij\eta}^\beta \tilde{f}_{ij} \left( \tilde{r}_{ij}^{\alpha \gamma} \right) \cdot \tilde{f}_{ij} \left( tG_j^{\gamma\eta} + \sum_{\xi=1}^N \tilde{F}_j^\xi \tilde{H}_{j\gamma \eta}^\xi   \right)\\
 &= t G_i^{\alpha\beta} + \sum_{\gamma=1}^N \left( tB_{ij}^\gamma + \sum_{\eta=1}^N \tilde{R}_{ij\eta}^\gamma \tilde{f}_{ij}\left( \tilde{F}_j^\eta \right) \right)\tilde{H}_{i\alpha\beta}^\gamma  - \sum_{\eta=1}^N \left[ \tilde{T}_i^\alpha, \tilde{R}_{ij\eta}^\beta \right] \tilde{f}_{ij}\left( \tilde{F}_j^\eta \right) - t\sum_{\eta=1}^N s_{ij\eta}^\beta \left[W_{ij}^\alpha, f_j^\eta \right] - t\sum_{\eta=1}^N \sum_{\gamma=1}^p s_{ij\eta}^\beta r_{0ij}^{\alpha \gamma} G_j^{\gamma \eta}\\
 &- \sum_{\xi,\eta=1}^N \sum_{\gamma=1}^p \tilde{R}_{ij\xi}^\beta \tilde{f}_{ij}\left( \tilde{r}_{ij}^{\alpha \gamma} \right) \tilde{f}_{ij}\left(\tilde{F}_j^\eta\right) \tilde{f}_{ij}\left( \tilde{H}_{j\gamma \xi}^\eta \right)
\end{align*}}}
Then we have
{\small{\begin{align}\label{nns12}
&t\left(\sum_{\eta=1}^N s_{ij\eta}^\beta\left[ W_{ij}^\alpha, f_j^\eta \right]+\left[ T_{0i}^\alpha, B_{ij}^\beta\right] - \sum_{\gamma=1}^N B_{ij}^\gamma h_{i\alpha\beta}^\gamma - G_i^{\alpha\beta}+\sum_{\gamma=1}^p \sum_{\eta=1}^N r_{0ij}^{\alpha \gamma} s_{ij\eta}^\beta G_j^{\gamma\eta} \right) \\
&+ \sum_{\eta=1}^N \tilde{f}_{ij}\left( \tilde{F}_j^\eta \right) \left(\left[ \tilde{T}_{i}^\alpha, \tilde{R}_{ij\eta}^\beta \right]  - \sum_{\gamma=1}^N \tilde{R}_{ij\eta}^\gamma \tilde{H}_{i\alpha\beta}^\gamma + \sum_{\gamma=1}^p \sum_{\xi=1}^N \tilde{f}_{ij}\left(\tilde{r}_{ij}^{\alpha \gamma} \right) \tilde{R}_{ij\xi}^\beta  \tilde{f}_{ij} \left( \tilde{H}_{\gamma \xi}^\eta \right) \right) =0 \notag
\end{align}}}
From $\textnormal{(\ref{nns13})}$ we see that there is a lifting $\tilde{N}_j^\eta \in \Gamma\left( U_{ij}, \mathcal{O}_Y\right)\otimes \tilde{A}$ of $\left[ {T}_{i}^\alpha, {R}_{ij\eta}^\beta \right]  - \sum_{\gamma=1}^N {R}_{ij\eta}^\gamma {H}_{i\alpha\beta}^\gamma + \sum_{\gamma=1}^p \sum_{\xi=1}^N {f}_{ij}\left({r}_{ij}^{\alpha \gamma} \right) {R}_{ij\xi}^\beta  {f}_{ij} \left( {H}_{\gamma \xi}^\eta \right)$ such that $\sum_{\eta=1}^N \tilde{f}_{ij}\left( \tilde{F}_j^\eta \right)\tilde{N}_j^\eta=0$. Then there is a $M_j^\eta\in \Gamma\left(U_{ij}, \mathcal{O}_Y \right)$ such that
\begin{align*}
t M_j^\eta = \left(\left[ \tilde{T}_{i}^\alpha, \tilde{R}_{ij\eta}^\beta \right]  - \sum_{\gamma=1}^N \tilde{R}_{ij\eta}^\gamma \tilde{H}_{i\alpha\beta}^\gamma + \sum_{\gamma=1}^p \sum_{\xi=1}^N \tilde{f}_{ij}\left(\tilde{r}_{ij}^{\alpha \gamma} \right) \tilde{R}_{ij\xi}^\beta  \tilde{f}_{ij} \left( \tilde{H}_{\gamma \xi}^\eta \right) \right) - \tilde{N}_j^\eta
\end{align*}
Then $\textnormal{(\ref{nns12})}$ implies that
\begin{align*}
t\left(\sum_{\eta=1}^N s_{ij\eta}^\beta\left[ W_{ij}^\alpha, f_j^\eta \right]+\left[ T_{0i}^\alpha, B_{ij}^\beta\right] - \sum_{\gamma=1}^N B_{ij}^\gamma h_{i\alpha\beta}^\gamma - G_i^{\alpha\beta}+\sum_{\gamma=1}^p \sum_{\eta=1}^N r_{0ij}^{\alpha \gamma} s_{ij\eta}^\beta G_j^{\gamma\eta} \right)  + \sum_{\eta=1}^N f_j^\eta t M_j^\eta =0
\end{align*}
Then by taking $-$, i.e. restricting to $X$, we obtain
\begin{align*}
\overline{\left[ W_{ij}^\alpha, f_i^\beta\right]} + \left[ \overline{T}_{0i}^\alpha, \bar{B}_{ij}^\beta\right] - \sum_{\gamma=1}^N \bar{B}_{ij}^\gamma \bar{h}_{i\alpha\beta}^\gamma - \bar{G}_i^{\alpha\beta}+\sum_{\gamma=1}^p \sum_{\eta=1}^N \bar{r}_{0ij}^{\alpha \gamma} \bar{s}_{ij\eta}^\beta \bar{G}_j^{\gamma\eta} = 0
\end{align*}
Hence we have $-\delta\left( \left\{\left( P_i, \phi_i \right) \right\} \right)+ E_1 \left( \left\{ - W_{ij}, \left( - \bar{B}_{ij}^1,..., - \bar{B}_{ij}^N \right) \right\} \right)=0$.

It remains to show that $-\delta\left( \left\{ - W_{ij}, \left( - \bar{B}_{ij}^1,..., - \bar{B}_{ij}^N \right) \right\} \right) + E_0\left( \left\{ d_{ijk} \right\} \right)=0$ which follows from $\textnormal{(\ref{nns14})}$. This proves the claim.

 We show that for another lifting $\tilde{\theta}_{ij}'$ of $\theta_{ij}$, and another lifting $\tilde{T}_i'^\alpha$ of $T_i^\alpha$, another lifting $\tilde{r}_{ij}'^{\alpha\beta}$ of $r_{ij}^{\alpha\beta}$, another lifting $\tilde{g}_{i\alpha\beta}'^\gamma$ of $g_{i\alpha\beta}^\gamma$, and another lifting $\tilde{F}_i'^\alpha$ of $F_i^\alpha$, another lifting $\tilde{R}_{ij\beta}'^\alpha$ of $R_{ij\beta}^\alpha$, and another lifting $\tilde{H}_{i\alpha\beta}'^\gamma$ of $H_{i\alpha\beta}^\gamma$, we show that the associated cohomology class $b:= \left\{ \left(P_i', \phi_i' \right) \right\} \bigoplus \left\{ \left(-W_{ij}'  , \left(-\overline{B}_{ij}'^1,..., -\overline{B}_{ij}'^N \right) \right) \right\} \bigoplus \left\{ d_{ijk}' \right\}$ is cohomologous to $a:=\left\{ \left(P_i, \phi_i \right) \right\} \bigoplus \left\{ \left(-W_{ij}  , \left(-\overline{B}_{ij}^1,..., -\overline{B}_{ij}^N \right) \right) \right\} \bigoplus \left\{ d_{ijk} \right\}$. We note that $\tilde{F}_i'^\alpha= \tilde{F}_i^\alpha + t A_i^\alpha$ for some $A_i^\alpha \in \Gamma\left( U_i, \mathcal{O}_Y \right)$, $\tilde{R}_{ij\beta}'^\alpha=\tilde{R}_{ij\beta}^\alpha +t C_{ij\beta}^\alpha$ for some $C_{ij\beta}^\alpha \in \Gamma\left(U_i\cap U_j, \mathcal{O}_Y \right)$, and $\tilde{H}_{i\alpha\beta}'^\gamma= \tilde{H}_{i\alpha\beta}^\gamma + t B_{i\alpha\beta}^\gamma$ for some $B_{i\alpha\beta}^\gamma \in \Gamma\left( U_i, \mathcal{O}_Y \right)$. On the other hand, $\tilde{f}_{ij}'= \tilde{f}_{ij} + t p_{ij}$ for some $p_{ij} \in \Gamma\left( U_{ij}, T_Y \right)$, $\tilde{T}_i'^\alpha= \tilde{T}_i^\alpha + t Y_i^\alpha $ for some $Y_i^\alpha \in \Gamma\left( U_i, T_Y \right)$, $\tilde{r}_{ij}'^{\alpha\beta} =\tilde{r}_{ij}^{\alpha\beta}+ t s_{ij}^{\alpha\beta}$ for some $s_{ij}^{\alpha\beta}\in \Gamma\left( U_{ij}, \mathcal{O}_Y \right)$, and $\tilde{g}_{i\alpha\beta}'^\gamma = \tilde{g}_{i\alpha\beta}^\gamma + t e_{i\alpha\beta}^\gamma$ for some $e_{i\alpha\beta}^\gamma \in \Gamma\left( U_i, \mathcal{O}_Y \right)$. We define $Y_i\in \Gamma\left( U_i, \mathscr{H}om_{\mathcal{O}_Y}\left( T_{\mathcal{F}_0}, \frac{T_Y}{T_{\mathcal{F}_0}} \right) \right)$ by $Y_i:\Gamma\left( U_i, T_{\mathcal{F}_0} \right)\to \Gamma\left( U_i, \frac{T_Y}{T_{\mathcal{F}_0}} \right), T_{0i}^\alpha \mapsto \overline{Y_i^\alpha}$. Then we have shown in Part II that $D_1\left( \left\{ Y_i \right\}\right)=\left\{ P_i' - P_i \right\}$ and $\delta\left( \left\{ Y_i \right\} \right)+ D_0\left(\left\{ p_{ij}\right\} \right)=\left\{- W_{ij}'-\left(- W_{ij} \right) \right\}$, and $\delta\left(  \left\{ p_{ij} \right\} \right)= \left\{ d_{ijk}' - d_{ijk} \right\}$, and so from $\textnormal{(\ref{nns16})}$ and $\textnormal{(\ref{nns15})}$, we see that $a$ is cohomologous to $b$. So given a small extension $e: 0 \to (t) \to \tilde{A} \to A \to 0$ and an infinitesimal simultaneous foliated deformation $\eta$ of $X\subset \left( Y, T_{\mathcal{F}_0} \right)$ over $A$, we can associate an element $o_\eta(e):=$ the cohomology class of $a \in \mathbb{H}^0\left( Y,  \left( X, Y ,  T_{\mathcal{F}_0} \right)^\bullet \right)$. We note that $o_\eta(e)=0$ if and only if there exists a collection $\left(\left\{ X_i\right\}, \left\{ \left(- K_i^1,..., - K_i^N \right)\right\}, \left\{d_{ij} \right\} \right)\in C^0\left( \mathcal{U}, \mathscr{H}om_{\mathcal{O}_Y}\left( T_{\mathcal{F}_0}, \frac{T_Y}{T_{\mathcal{F}_0}} \right) \right)\bigoplus C^0\left( \mathcal{U} \cap X, \mathcal{N}_{X/Y} \right)\bigoplus C^1\left( \mathcal{U}, T_Y \right)$, where $X_i:\Gamma\left( U_i, T_{\mathcal{F}_0} \right) \to \Gamma\left( U_i, \frac{T_X}{T_{\mathcal{F}_0}}  \right)$, $T_{0i}^\alpha \mapsto \overline{X_i^\alpha}$ such that $E_1\left( \left\{ X_i\right\}, \left\{ \left( - K_i^1, ..., - K_i^N \right)\right\} \right)=\left\{ \left( P_i, \phi_i \right) \right\}$, $\delta\left( \left\{ X_i \right\}, \left\{ \left( - K_i^1,...,  - K_i^N \right) \right\}  \right) + E_0\left( \left\{ d_{ij} \right\} \right) $ $=\left\{ \left(- W_{ij} ,  \left( - \bar{B}_{ij}^1,..., - \bar{B}_{ij}^N \right) \right) \right\}$, and $\delta\left( \left\{ d_{ij} \right\} \right)= \left\{ d_{ijk} \right\}$, in particular, $D_1(X_i)= P_i$ and $X_j- X_i + D_0\left( d_{ij} \right)= - W_{ij}, d_{ij}- d_{ik} + d_{jk}= d_{ijk}$. Let $\Phi_{ij}: U_{ij}\times \textnormal{Spec}\left(\tilde{A}\right) \to U_{ij} \times \textnormal{Spec}\left( \tilde{A}\right)$ be an isomorphism corresponding to $\tilde{f}_{ij} - t d_{ij}$. We have shown in Part II that we have $\Phi_{jk}\Phi_{ij} = \Phi_{ik}$, $\Phi_{ji}^*\left( \tilde{T}_i^\alpha- tX_i^\alpha \right) = \sum_{\beta=1}^p \left(\tilde{r}_{ij}^{\alpha\beta}- tv_{ij}^{\alpha\beta} \right)\left(\tilde{T}_j^\beta - t X_j^\beta \right)$ for some $v_{ij}^{\alpha\beta} \in \Gamma\left( U_{ij}, \mathcal{O}_Y \right)$, and $\left[ \tilde{T}_i^\alpha- t X_i^\alpha, \tilde{T}_i^\beta - t X_i^\beta \right] - \sum_{\gamma=1}^p\left( \tilde{g}_{i\alpha\beta}^\gamma + t l_{i\alpha\beta}^\gamma  \right) \left(\tilde{T}_i^\gamma - t X_i^\gamma \right)$ for some $l_{i\alpha\beta}^\gamma \in \Gamma\left(U_i, \mathcal{O}_Y \right)$. On the other hand, from $\textnormal{(\ref{nns17})}$ and $\textnormal{(\ref{nns18})}$, we see that $\left\{\left(\tilde{F}_i^1+ t \tilde{K}_i^1,..., \tilde{F}_i^N + t \tilde{K}_i^N \right)\right\}$ defines a foliated ideal sheaf. Hence a lifting of $\eta$ to $\tilde{A}$ exists. This completes the proof of Proposition \ref{ivs9}.

\end{proof}

\begin{definition}
Let $X$ be a non-degenerate invariant closed nonsingular subvariety of a foliated nonsingular projective variety $\left( Y, T_{\mathcal{F}_0}\right)$ with $T_{\mathcal{F}_0}$ locally free. $X\subset \left( Y, T_{\mathcal{F}_0} \right)$ is called rigid in simultaneous foliated deformations if every infinitesimal foliated deformation $\mathcal{X} \subset \left( \mathcal{Y}, T_\mathcal{F} \right)$ of $X\subset \left( Y, T_{\mathcal{F}_0} \right)$ over $A$ is trivial for every $A$ in $\bold{Art}$, in other words, there exists a foliated isomorphism $g:\left( \mathcal{Y}, T_\mathcal{F} \right) \xrightarrow{\cong} \left( Y\times \textnormal{Spec}\left( A \right), T_{\mathcal{F}_0}\right)$ such that $g\left( \mathcal{X} \right) = X\times \textnormal{Spec}(A)$.
\end{definition}

\begin{proposition}\label{iaa6}
Let $X$ be a non-degenerate invariant closed nonsingular subvariety of a foliated nonsingular projective variety $\left( Y, T_{\mathcal{F}_0}\right)$ with $T_{\mathcal{F}_0}$ locally free. $X\subset \left( Y, T_{\mathcal{F}_0} \right)$ is rigid in simultaneous foliated deformations if and only if $\mathbb{H}^1\left( Y, \left( X, Y, T_{\mathcal{F}_0} \right)^\bullet \right)=0$.
\end{proposition}

\begin{proof}
Assume that $X \subset \left(Y, T_{\mathcal{F}_0} \right)$ is rigid in simultaneous foliated deformations. Since any infinitesimal foliated deformation (in particular, any first-order simultaneous foliated deformation) is trivial, we have $\mathbb{H}^1\left( Y, \left( X, Y, T_{\mathcal{F}_0}\right)^\bullet \right)=0$ by Proposition \ref{ivs9}. Assume that $\mathbb{H}^1\left( Y, \left( X, Y, T_{\mathcal{F}_0} \right)^\bullet \right)=0$. First we claim that given an infinitesimal simultaneous foliated deformation $\eta$ of $X \subset \left( Y, T_{\mathcal{F}_0} \right)$ over $A\in \bold{Art}$ and a small extension $0\to (t)\to \tilde{A} \to A \to 0$, any two liftings $\xi, \xi'$ of $\eta$ to $\tilde{A}$ are equivalent. Let $\mathcal{U}=\left\{ U_i \right\}$ be an affine open covering of $Y$ such that $\xi=\left( \mathcal{X} \subset \left(\mathcal{Y} , T_\mathcal{F} \right) \right)$ is represented by the following data: we have foliated isomorphisms $\theta_i:\left( U_i \times \textnormal{Spec}\left(\tilde{A} \right), T_{\mathcal{F}_i}  \right)\to \left( \mathcal{X}|_{ U_i}, T_{\mathcal{F}}|_{U_i} \right)$ where $T_{\mathcal{F}_i}$ is the foliated structure on $U_i\times \textnormal{Spec}\left( \tilde{A} \right)$ induced from $T_{\mathcal{F}}$ via $\theta_i$ and $\Gamma\left( U_i, T_{\mathcal{F}_i} \right)$ is generated by $T_i^1,..., T_i^p\in \Gamma\left( U_i, T_X\right)\otimes \tilde{A}$ with $\left[ T_i^\alpha, T_i^\beta \right] = \sum_{\gamma=1}^p g_{i\alpha\beta}^\gamma T_i^\gamma$ for $g_{i\alpha\beta}^\gamma \in \Gamma\left( U_i, \mathcal{O}_Y \right)\otimes \tilde{A}$, and letting $\theta_{ij}=\theta_j^{-1}\theta_i$, we have foliated isomorphisms $\theta_{ij}:\left(U_{ij}\times \textnormal{Spec}\left( \tilde{A} \right), T_{\mathcal{F}_i} \right)\to \left( U_{ij}\times \textnormal{Spec}\left( \tilde{A} \right), T_{\mathcal{F}_j} \right)$ such that $\theta_{ji}^* T_i^\alpha= \sum_{\beta=1}^p r_{ij}^{\alpha\beta} T_j^\beta$ for $r_{ij}^{\alpha\beta}\in \Gamma\left( U_{ij}, \mathcal{O}_Y \right)\otimes \tilde{A}$, and $\mathcal{X}$ is determined by a foliated ideal $\mathcal{I}_\mathcal{X}|_{U_i}$ generated by $\left( F_i^1,..., F_i^N\right)$ in $\Gamma\left( U_i, \mathcal{O}_Y \right)\otimes A$ such that $F_i^\alpha = \sum_{\beta=1}^N R_{ij\beta}^\alpha f_{ij}\left( F_j^\beta \right)$ for $R_{ij\beta}^\alpha \in \Gamma\left( U_{ij}, \mathcal{O}_Y \right) \otimes \tilde{A}$, and $\left[ T_i^\alpha, F_i^\beta \right]= \sum_{\gamma=1}^N F_i^\gamma H_{i\alpha\beta}^\gamma$ for $H_{i\alpha\beta}^\gamma \in \Gamma\left( U_i , \mathcal{O}_Y \right)\otimes \tilde{A}$, and on the other hand $\xi'=\left( \mathcal{X}'\subset \left(\mathcal{Y}', T_{\mathcal{F}'} \right)\right)$ is represented by the following data: similarly $\theta_i', \theta_{ij}'=\theta_j'^{-1}\theta_i'$ and $\left\{ T_{\mathcal{F}_i'}\right\}, T_i'^\alpha, g_{i\alpha\beta}'^\gamma ,  r_{ij}'^{\alpha\beta}, F_i'^\alpha, R_{ij\beta}'^\alpha, H_{i\alpha\beta}'^\gamma$. We may assume that $T_i^\alpha$ and $T_i'^\alpha$ induces same element in $\Gamma\left( U_i, T_Y \right)\otimes A$, $F_i^\alpha$ and $F_i'^\alpha$ induces same element in $\Gamma\left(U_i, \mathcal{O}_Y \right)\otimes A$. Let $f_{ij}: \left(\Gamma\left( U_{ij}, \mathcal{O}_Y \right) \otimes \tilde{A}, T_{\mathcal{F}_j} \right) \to \left( \Gamma\left( U_{ij}, \mathcal{O}_Y \right) \otimes \tilde{A}, T_{\mathcal{F}_i}\right)$ be the ring homomorphism corresponding to $\theta_{ij}$ and similarly $f_{ij}'$ corresponding to $\theta_{ij}'$. Since $\xi, \xi'$ induces $\eta$ over $A$, we have $f_{ij}'= f_{ij} + t p_{ij}$ for some $p_{ij} \in \Gamma\left( U_{ij}, T_Y \right)$ and $T_i'^\alpha=  T_i^\alpha  + t V_i^\alpha$ for some $V_i^\alpha \in \Gamma\left(U_i, T_Y \right), \alpha=1,...,p$, and $r_{ij}'^{\alpha\beta}= r_{ij}^{\alpha\beta} +t a_{ij}^{\alpha\beta}$ for some $a_{ij}^{\alpha\beta}\in \Gamma\left(U_{ij}, \mathcal{O}_Y \right)$, and $g_{i\alpha\beta}'^\gamma= g_{i\alpha\beta}'^\gamma + t b_{i\alpha\beta}^\gamma$ for some $b_{i\alpha\beta}^\gamma \in \Gamma\left( U_i, \mathcal{O}_Y \right)$, and $F_i'^\alpha = F_i^\alpha + t G_i^\alpha$ for some $G_i^\alpha \in \Gamma\left( U_i, \mathcal{O}_Y \right)$ and $R_{ij\beta}^\alpha = R_{ij\beta}^\alpha + t S_{ij\beta}^\alpha$ for $S_{ij\beta}^\alpha\in \Gamma\left( U_{ij}, \mathcal{O}_Y\right)$ and $H_{i\alpha\beta}'^\gamma= H_{i\alpha\beta}^\gamma + t Q_{i\alpha\beta}^\gamma$ for $Q_{i\alpha\beta}^\gamma \in \Gamma\left( U_i, \mathcal{O}_Y \right)$. We define $\overline{V_i}\in \Gamma\left( U_i, \mathscr{H}om_{\mathcal{O}_Y}\left( T_{\mathcal{F}_0}, \frac{T_Y}{T_{\mathcal{F}_0}} \right) \right)$ by $\overline{V_i}: \Gamma\left( U_i, T_{\mathcal{F}_0} \right) \to \Gamma\left( U_i, \frac{T_Y}{T_{\mathcal{F}_0}} \right), T_{0i}^\alpha \mapsto \overline{ V_i^\alpha}$. Then we claim that $\left(\left\{\overline{V_i}\right\}, \left\{ \left(\overline{G}_i^1,..., \overline{G}_i^N \right) \right\},\left\{ p_{ij}\right\} \right) \in C^0\left(\mathcal{U}, \mathscr{H}om_{\mathcal{O}_Y}  \left( T_{\mathcal{F}_0}, \frac{T_Y}{T_{\mathcal{F}_0}} \right) \right) \bigoplus C^0\left( \mathcal{U}\cap X,  \mathcal{N}_{X/Y} \right) \bigoplus C^1\left( \mathcal{U}, T_Y \right)$ defines a $1$-cocycle in the \v Cech resolution of $\left( X, Y, T_{\mathcal{F}_0} \right)^\bullet$. In fact, we have $\delta\left( \left\{ p_{ij}\right\} \right\}=0$ and $D_1\left( \overline{V_i}\right)=0$ and $\delta\left( \left\{ \overline{V_i} \right\} \right) + D_0\left( \left\{ p_{ij} \right\} \right)=0$ (see Part II). On the other hand,
\begin{align*}
F_i^\alpha+ t G_i^\alpha & =F_i'^\alpha= \sum_{\beta=1}^N R_{ij\beta}'^\alpha f_{ij}'\left( F_i'^\beta  \right) = \sum_{\beta=1}^N \left( R_{ij\beta}^\alpha + t S_{ij\beta}^\alpha \right)\cdot \left( f_{ij} + t p_{ij} \right)\left( F_j^\beta + t G_j^\beta \right) \\
   &=\sum_{\beta=1}^N R_{ij\beta}^\alpha f_{ij}\left( F_j^\beta \right) + t\sum_{\beta=1}^N s_{ij\beta}^\alpha G_j^\beta + t \sum_{\beta=1}^N  S_{ij\beta}^\alpha f_j^\beta + t \sum_{\beta=1}^N s_{ij\beta}^\alpha \left[ p_{ij}, f_j^\beta \right] \\
\end{align*}
This implies that $\sum_{\beta=1}^N \bar{s}_{ij\beta}^\alpha \overline{G}_j^\beta - \overline{G}_i^\alpha + \overline{ \left[ p_{ij}, f_j^\alpha \right] } = 0 $, and we have
\begin{align*}
\left[ T_i'^\alpha, F_i'^\beta\right] &=  \sum_{\gamma=1}^N F_i'^\gamma H_{i\alpha\beta}'^\gamma = \sum_{\gamma=1}^N \left(F_i^\gamma + t G_i^\gamma \right)\left( H_{i\alpha\beta}^\gamma + t Q_{i\alpha\beta}^\gamma \right) = \sum_{\gamma=1}^N F_i^\gamma H_{i\alpha\beta}^\gamma + t \sum_{\gamma=1}^N G_i^\gamma h_{i\alpha\beta}^\gamma + t \sum_{\gamma=1}^N f_i^\gamma Q_{i\alpha\beta}^\gamma \\
\left[ T_i'^\alpha, F_i'^\beta \right] & = \left[ T_i^\alpha + t V_i^\alpha, F_i^\beta + t G_i^\beta \right]= \left[ T_i^\alpha, F_i^\beta \right] + t \left[ T_{0i}^\alpha, G_i^\beta \right] + t \left[ V_i^\alpha, f_i^\beta\right]
\end{align*}
This implies that $\left[ \overline{T}_{0i}^\alpha, \overline{G}_i^\beta \right] - \sum_{\gamma=1}^N \overline{G}_i^\gamma \bar{h}_{i\alpha\beta}^\gamma + \overline{\left[ V_i^\alpha, f_i^\beta \right]}=0$. This proves the claim. Since $\mathbb{H}^1\left( Y, \left(  X, Y, T_{\mathcal{F}_0}\right)^\bullet \right)=0$, there exists $\left\{ a_i \right\}\in C^0\left( \mathcal{U}, T_Y \right)$ such that $a_i-a_j= p_{ij}$ and $\left[ a_i, T_{0i}^\alpha \right]- V_i^\alpha = \sum_{\beta=1}^p c_i^{\alpha\beta} T_{0i}^\beta $ for some $c_i^{\alpha\beta}\in \Gamma\left(  U_i, \mathcal{O}_X \right)$ and $\left[ a_i, f_i^\alpha \right] = G_i^\alpha + \sum_{\beta=1}^N e_i^{\alpha\beta} f_i^\beta$ for some $e_i^{\alpha\beta}\in \Gamma\left( U_i, T_Y \right)$. Now we explicitly construct a foliated isomorphism $\left(\mathcal{X} \subset \left( \mathcal{Y}, T_\mathcal{F} \right) \right) \cong \left(\mathcal{X}'\subset\left( \mathcal{Y}', T_{\mathcal{F}'} \right)\right)$. We note that $\textnormal{Id}- t a_i:\left(\Gamma\left( U_i, \mathcal{O}_X\right)\otimes \tilde{A} , T_{\mathcal{F}_i'} \right) \to \left( \Gamma\left( U_i, \mathcal{O}_X \right)\otimes \tilde{A}, T_{\mathcal{F}_i} \right)$ is a foliated isomorphism, and $\left( \textnormal{Id} - ta_i \right)\circ f_{ij}'= f_{ij}\circ \left(\textnormal{Id}- t a_j \right)$, so that $\left\{ \textnormal{Id} - ta_i \right\}$ glues together to give a foliated isomorphism $\left( \mathcal{Y}, T_{\mathcal{F}} \right)\cong \left( \mathcal{Y}', T_{\mathcal{F}'} \right)$ (see Part II). On the other hand, we note that $\sum_{\beta=1}^N \left(\delta_\alpha^\beta + t e_i^{\alpha\beta} \right)\left(\textnormal{Id}- t a_i\right)\left( F_i'^\beta\right)= \sum_{\beta=1}^N \left(\delta_\alpha^\beta + t e_i^{\alpha\beta} \right)\left(\textnormal{Id}- t a_i\right)\left( F_i^\beta +t G_i^\beta\right)= F_i^\alpha$. This implies that $\mathcal{Y}\cong \mathcal{Y}'$ induces $\mathcal{X}\cong \mathcal{X}'$. Hence we have $\left(\mathcal{X} \subset \left( \mathcal{Y}, T_\mathcal{F} \right) \right) \cong \left(\mathcal{X}'\subset\left( \mathcal{Y}', T_{\mathcal{F}'} \right)\right)$.

Now we prove if $\mathbb{H}^1\left( Y, \left( X, Y, T_{\mathcal{F}_0} \right)^\bullet \right)=0$, then $X\subset \left( Y, T_{\mathcal{F}_0} \right)$ is rigid in simultaneous foliated deformations. We prove by induction on the dimension of $A\in \bold{Art}$. Assume that any infinitesimal simultaneous foliated deformation of $X \subset \left( Y, T_{\mathcal{F}_0} \right)$ over $A$ with $\dim_k A \leq n-1$ is trivial. Let $\xi$ be an infinitesimal simultaneous foliated deformation of $X\subset \left(Y, T_{\mathcal{F}_0} \right)$ over $A$ with $\dim_k A =n$ such that $\mathfrak{m}^{p-1}\ne 0$ and $\mathfrak{m}^p=0$. Choose an element $t\ne 0 \in \mathfrak{m}^{p-1}$. Then $0\to (t)\to A \to A/(t)\to 0$ is a small extension and $\dim_k A/(t)\leq n-1$. Hence the induced simultaneous foliated deformation $\overline{\xi}$ over $A/(t)$ from $\xi$ is trivial by induction hypothesis. Since $\xi$ is a lifting of $\overline{\xi}$ and the trivial foliated deformation over $A$ is also a lifting of $\overline{\xi}$, $\xi$ is trivial since we have at most one lifting of $\overline{\xi}$. This completes the proof of Proposition \ref{iaa6}.
\end{proof}

\begin{lemma}\label{iaa5}
Let $X$ be a non-degenerate invariant closed nonsingular subvariety of a foliated nonsingular projective variety $\left( Y, T_{\mathcal{F}_0}\right)$ with $T_{\mathcal{F}_0}$ locally free.  Assume that $\mathbb{H}^0\left( Y, \left( X, Y, T_{\mathcal{F}_0} \right)^\bullet \right)=0$. Then for any infinitesimal simultaneous deformation $\mathcal{X} \subset \left( Y, T_{\mathcal{F}_0} \right)$ of $X\subset \left( X, T_{\mathcal{F}_0} \right)$ over $A \in \bold{Art}$, 
\begin{align*}
\textnormal{Aut}\left(\frac{ \mathcal{X} \subset \left(\mathcal{Y}, T_\mathcal{F} \right)}{X\subset \left(Y, T_{\mathcal{F}_0} \right)} \right)=\textnormal{Id}
\end{align*}
where $\textnormal{Aut}\left(\frac{ \mathcal{X} \subset \left(\mathcal{Y}, T_\mathcal{F} \right)}{X\subset \left(Y, T_{\mathcal{F}_0} \right)} \right):=$ the set of foliated automorphisms of $\mathcal{X}\subset \left( \mathcal{Y}, T_{\mathcal{F}} \right)$ restricting to the identity on $X\subset \left( Y, T_{\mathcal{F}_0} \right)$ 
\end{lemma}

\begin{proof}
We prove by the induction on the dimension of $A$. Let $\dim_k A =1$. Then $A=k$. So there is nothing to prove. Let's assume that Lemma \ref{iaa5} holds for $A$ with $\dim_k A\leq n-1$. Let $\dim_k A =n$ and $X\subset \left( Y , T_{\mathcal{F}_0} \right)$ be an infinitesimal simultaneous deformation of $X\subset\left( Y, T_{\mathcal{F}_0} \right)$ over $A$. Assume that the maximal ideal of $A$ satisfies $\mathfrak{m}^{p-1}\ne 0$ and $\mathfrak{m}^p=0$. Choose $t\ne 0\in \mathfrak{m}^{p-1}$. Then $A/(t)\in \bold{Art}$ with $\dim_k A/(t)\leq n-1$ and $0\to (t) \to A \to A/(t)\to 0$ is a small extension. Now let $g:\left(\mathcal{Y}, T_\mathcal{F} \right)\to \left(\mathcal{Y} , T_\mathcal{F} \right)$ over $A$ be a foliated automorphism with $g^* T_\mathcal{F}=T_\mathcal{F}$ and $g\left( \mathcal{X}\right)= \mathcal{X}$ restricting to the identity on $X\subset \left( Y , T_{\mathcal{F}_0} \right)$. We keep the notations in subsection \ref{ai1} describing $X\subset \left( Y, T_{\mathcal{F}_0}\right)$ and notations in the proof of Proposition \ref{ivs9} describing $\mathcal{X} \subset \left( \mathcal{Y}, T_\mathcal{F} \right)$ over $A$. Then $g$ is described by the data $\left\{g_i\right\}$ where $g_i:\left(\Gamma\left( U_i, \mathcal{O}_Y \right)\otimes A, T_{\mathcal{F}_i} \right)\to \left(\Gamma \left( U_i, T_Y \right)\otimes A, T_{\mathcal{F}_i} \right)$ which is a foliated isomorphism such that $g_i\circ f_{ij}=f_{ij}\circ g_j$ and $F_i^\alpha= \sum_{\beta=1}^N C_{i\alpha}^\beta \cdot g_i\left(F_i^\beta \right)$ for some $C_{i\alpha}^\beta  \in \Gamma\left( U_i, \mathcal{O}_Y\right)\otimes A$. By the induction hypothesis, $g_i$ induces the identity on $\Gamma\left(U_i, \mathcal{O}_Y \right)\otimes A/(t)$. Then $g_i$ is of the form $g_i=\textnormal{Id}+ td_i$ such that $d_i\in \Gamma\left(U_i, T_Y \right)$ with $d_i=d_j$ and $T_i^\alpha + t \left[ d_i, T_{0i}^\alpha \right]=\sum_{\beta=1}^p p_i^{\alpha\beta} T_i^\beta$ for some $p_i^{\alpha\beta}\in \Gamma\left(U_i, \mathcal{O}_Y \right)\otimes A$ and $F_i^\alpha= \sum_{\beta=1}^N C_{i\alpha}^\beta F_i^\beta + t \left[ d_i, f_i^\beta \right]$. On the other hand, we note that by tensoring $0\to (t)\to A \to A/(t)\to 0$ with $T_\mathcal{F}$, we have the exact sequence $0\to t T_{\mathcal{F}_0} \to T_\mathcal{F} \to T_\mathcal{F}\otimes A/(t)\to 0$ ($T_\mathcal{F}$ is locally free and $\mathcal{X}$ is flat over $A$). Then since $T_i^\alpha- \sum_{\beta=1}^p p_i^{\alpha\beta} T_i^\beta$ induces $0$ in $\Gamma\left(U_i, T_\mathcal{F}\right)\otimes A/(t)$, we can write $T_i^\alpha - \sum_{\beta=1}^p p_i^{\alpha\beta} T_i^\beta =t W_i^\alpha$ for some $W_i^\alpha \in \Gamma\left( U_i, T_{\mathcal{F}_0} \right)$. This implies that $\left[ d_i, T_{0i}^\alpha \right] \in \Gamma\left(U_i, T_{\mathcal{F}_0} \right)$, and $t\left[ d_i, f_i^\beta\right]= F_i^\alpha - \sum_{\beta=1}^N C_{i\alpha}^\beta F_i^\beta$ implies that $\overline{\left[ d_i,f_i^\alpha \right]}=0$. Hence $d:=\left\{d_i \right\}\in \mathbb{H}^0\left( Y, \left( X, Y, T_{\mathcal{F}_0} \right)^\bullet \right)$. Since $\mathbb{H}^0\left( Y, \left( X , Y ,  T_{\mathcal{F}_0} \right)^\bullet \right)= 0$, we have $d=0$, so that $g= \textnormal{Id}$.

\end{proof}

\begin{proposition}\label{ivs8}
Let $X$ be a non-degenerate invariant closed nonsingular subvariety of a foliated nonsingular variety $\left( Y, T_{\mathcal{F}_0}\right)$ with $T_{\mathcal{F}_0}$ locally free and $e:0\to (t) \to \tilde{A} \xrightarrow{\mu} A \to 0 $ be a small extension in $\bold{Art}$. Let $p:=\textnormal{FDef}_{X\subset \left( Y, T_{\mathcal{F}_0} \right)}(\mu):  \textnormal{FDef}_{X\subset \left( Y, T_{\mathcal{F}_0} \right)}\left( \tilde{A} \right) \to \textnormal{FDef}_{X\subset \left(Y, T_{\mathcal{F}_0} \right)}\left( A \right) $. Then given $\xi=\left( \mathcal{X} \subset \left( \mathcal{Y}, T_\mathcal{F} \right) \right)\in \textnormal{FDef}_{X\subset \left( Y, T_{\mathcal{F}_0}\right)}(A)$, there is a transitive action of $\mathbb{H}^1\left(Y, \left( X, Y, T_{\mathcal{F}_0} \right)^\bullet \right)$ on $p^{-1}(\xi)$. Moreover if we have $\mathbb{H}^0\left( Y, \left( X, Y, T_{\mathcal{F}_0} \right)^\bullet \right)=0$, the action is free. 
\end{proposition}

\begin{proof}
We will define a map $G:\mathbb{H}^1\left( Y, \left( X, Y, T_{\mathcal{F}_0} \right)^\bullet \right)\times p^{-1}\left( \xi \right)\to p^{-1}\left( \xi \right)$ which is a group action of $\mathbb{H}^1\left( Y , \left( X, Y, T_{\mathcal{F}_0} \right)^\bullet \right)$ acting on $p^{-1}\left( \xi \right)$. We keep the notations in subsection \ref{ai1} describing $X\subset \left( Y, T_{\mathcal{F}_0} \right)$ in terms of an affine open covering $\mathcal{U}=\left\{ U_i \right\}$ of $Y$. Let $\tilde{\xi}=\left( \tilde{\mathcal{X}}\subset \left( \tilde{Y}, T_{\tilde{\mathcal{F}}} \right) \right) \in p^{-1}\left( \xi \right)$ over $\tilde{A}$. We may assume that $\tilde{\xi}$ is described in terms of the covering $\mathcal{U}$ as follows: $\tilde{\theta}_i:\left( U_i\times \textnormal{Spec}(A),  T_{\tilde{\mathcal{F}}_i}\right)\cong \left(\tilde{\mathcal{Y}}|_{U_i}, T_{\tilde{\mathcal{F}}}|_{U_i} \right)$ is a foliated isomorphism such that $\Gamma\left( U_i, T_{\tilde{\mathcal{F}}_i}\right)$ is generated by $\tilde{T}_i^1,..., \tilde{T}_i^p\in \Gamma\left( U_i, T_Y\right)\otimes \tilde{A}$ which induces $T_{0i}^1,..., T_{0i}^p$, and $\tilde{\theta}_{ji}^* \tilde{T}_i^\alpha= \sum_{\beta=1}^p \tilde{r}_{ij}^{\alpha\beta} \tilde{T}_j^\beta$ where $\tilde{\theta}_{ij}=\tilde{\theta}_j^{-1}\tilde{\theta}_i$ and $\tilde{r}_{ij}^{\alpha\beta}$ induces $r_{0ij}^{\alpha\beta}$, and $\left[ \tilde{T}_i^\alpha, \tilde{T}_i^\beta \right]= \sum_{\gamma=1}^p \tilde{g}_{i\alpha\beta}^\gamma \tilde{T}_i^\gamma$ where $\tilde{g}_{i\alpha\beta}^\gamma$ induces $g_{0i\alpha\beta}^\gamma$.  Let $\tilde{\theta}_{ij}$  correspond to a foliated isomorphism $\tilde{f}_{ij}:\Gamma\left( \Gamma\left( U_i, \mathcal{O}_Y \right)\otimes \tilde{A}, T_{\tilde{\mathcal{F}}_j} \right)\to  \left( \Gamma\left(U_{ij}, \mathcal{O}_Y \right)\otimes \tilde{A} , T_{\tilde{\mathcal{F}}_i} \right)$. On the other hand, $\tilde{\mathcal{X}}$ is determined by a foliated ideal $\mathcal{I}_{\tilde{\mathcal{X}}}|_{U_i}$ generated by $\left(\tilde{F}_i^1,..., \tilde{F}_i^N \right)$ in $\Gamma\left(U_i, \mathcal{O}_Y \right) \otimes \tilde{A}$ such that $\tilde{F}_i^\alpha$ induces $f_i^\alpha$, and $\tilde{F}_i^\alpha= \sum_{\beta=1}^N \tilde{R}_{ij\beta}^\alpha \tilde{f}_{ij}\left( \tilde{F}_j^\beta \right)$ such that $\tilde{R}_{ij\beta}^\alpha\in \Gamma\left( U_{ij}, \mathcal{O}_Y \right)\otimes \tilde{A}$ induces $s_{ij\beta}^\alpha$, and $\left[ \tilde{T}_i^\alpha, \tilde{F}_i^\beta \right]=\sum_{\gamma=1}^N \tilde{F}_i^\gamma \tilde{H}_{i\alpha \beta}^\gamma$ such that $\tilde{H}_{i\alpha\beta}^\gamma \in \Gamma\left( U_i, \mathcal{O}_Y \right) \otimes \tilde{A}$ induces $h_{i\alpha \beta}^\gamma$.\footnote{We can choose such $\tilde{H}_{i\alpha\beta}^\gamma$ inducing $h_{i\alpha\beta}^\gamma$. In fact, let $\tilde{H}_{i\alpha\beta}^\gamma$ induce $\tilde{h}_{i\alpha\beta}^\gamma$. Then $\sum_{\gamma=1}^N f_i^\gamma\left( \tilde{h}_{i\alpha\beta}^\gamma - h_{i\alpha\beta}^\gamma \right)=0$. So there is a lifting $M_{i\alpha\beta}^\gamma \in \Gamma\left( U_i, \mathcal{O}_Y \right)\otimes \tilde{A}$ such that $M_{i\alpha\beta}^\gamma$ induces $\tilde{h}_{i\alpha\beta}^\gamma-  h_{i\alpha\beta}^\gamma$ and $\sum_{\gamma=1}^N \tilde{F}_i^\gamma M_{i\alpha\beta}^\gamma=0$. Then we replace $\tilde{H}_{i\alpha\beta}^\gamma$ by $\tilde{H}_{i\alpha\beta}^\gamma - M_{i\alpha\beta}^\gamma$.} Let $\left( \left\{ \overline{ T_i' } \right\}, \left\{\left( \bar{g}_i^1,..., \bar{g}_i^N \right) \right\} \left\{ p_{ij}\right\} \right)\in \mathbb{H}^1\left( Y , \left( X, Y, T_{\mathcal{F}_0}\right)^\bullet \right)$ corresponding to a first-order simultaneous foliated deformation as in the proof of Proposition \ref{ivs9}. We keep the notation in the proof of Proposition \ref{ivs9}. Then $\left\{\tilde{f}_{ij}+ t p_{ij}:\Gamma\left(U_{ij}, \mathcal{O}_X\right)\otimes \tilde{A} \to \Gamma\left(U_{ij}, \mathcal{O}_X\right)\otimes \tilde{A} \right\} $ which corresponds to isomorphisms $\tilde{\theta}_{ij}': U_{ij}\times \textnormal{Spec}\left(\tilde{A} \right)\to U_{ij}\times \textnormal{Spec}\left(\tilde{A}\right)$ satisfies the gluing condition, and since $\tilde{\theta}_{ji}'^*\left( \tilde{T}_i^\alpha + t T_i'^\alpha \right)= \tilde{\theta}_{ji}^*\left( \tilde{T}_i^\alpha \right) +t T_i'^\alpha - t\left[ p_{ij}, T_{0i}^\alpha \right]=\sum_{\beta=1}^p \tilde{r}_{ij}^{\alpha\beta} \tilde{T}_j^\beta +t\sum_{\beta=1}^p r_{0ij}^{\alpha\beta} T_j'^\beta + t \sum_{\beta=1}^p b_{ij}^{\alpha\beta} T_{0j}^\beta = \sum_{\beta=1}^p \left( \tilde{r}_{ij}^{\alpha\beta} + t b_{ij}^{\alpha\beta} \right)\left( \tilde{T}_j^\beta+ t T_j'^\beta \right)$, $\tilde{\theta}_{ij}'$ is a foliated isomorphism, and $\left[\tilde{T}_i^\alpha+ tT_i'^\alpha, \tilde{T}_i^\beta + t T_i'^\beta \right]=\sum_{\gamma=1}^p \tilde{g}_{i\alpha\beta}^\gamma \tilde{T}_i^\gamma + t\sum_{\gamma=1}^p g_{0i\alpha\beta}^\gamma T_i'^\gamma + t\sum_{\gamma=1}^p c_{i\alpha\beta}^\gamma T_{0i}^\gamma= \sum_{\gamma=1}^p \left(\tilde{g}_{i\alpha\beta}^\gamma + t c_{i\alpha\beta}^\gamma \right) \left( \tilde{T}_i^\gamma + t T_i'^\gamma \right)$. On the other hand, we have
{\small{\begin{align*}
&- \left(\tilde{F}_i^\alpha +t g_i^\alpha \right)+ \sum_{\beta=1}^N \left(\tilde{R}_{ij\beta}^\alpha+ t \left(s_{ij\beta}'^\alpha + \left[ p_{ij}, s_{ij\beta}^\alpha \right]  \right)\right) \cdot \left(\tilde{f}_{ij} + t  p_{ij} \right)\left(\tilde{F}_j^\beta + t g_j^\beta \right) \\
& = t \left( - g_i^\alpha+ \sum_{\beta=1}^N s_{ij\beta}^\alpha \left[ p_{ij}, f_j^\beta \right] + \sum_{\beta=1}^N s_{ij\beta}'^\alpha f_j^\beta + \sum_{\beta=1}^N \left[ p_{ij}, s_{ij\beta}^\alpha \right] f_j^\beta + \sum_{\beta=1}^N s_{ij\beta}^\alpha g_j^\beta  \right)= t \left( - g_i^\alpha + \left[ p_{ij}, f_i^\alpha \right] + \sum_{\beta=1}^N s_{ij\beta}'^\alpha f_j^\beta + \sum_{\beta=1}^N s_{ij\beta}^\alpha g_j^\beta  \right)=0
\end{align*}}}
and we have
{\small{\begin{align*}
\left[\tilde{T}_i^\alpha + t T_i'^\alpha, \tilde{F}_i^\beta +t g_i^\beta \right] - \sum_{\gamma=1}^N \left(  \tilde{F}_i^\gamma + t g_i^\gamma \right)\cdot \left( \tilde{H}_{i\alpha\beta}^\gamma + t l_{i\alpha\beta}^\gamma  \right) = t \left( \left[ T_{0i}^\alpha, g_i^\beta \right] + \left[ T_i'^\alpha, f_i^\beta \right] - \sum_{\gamma=1}^N f_i^\gamma l_{i\alpha\beta}^\gamma - \sum_{\gamma=1}^N g_i^\gamma h_{i\alpha\beta}^\gamma  \right)= 0
\end{align*}}}
Hence we have an infinitesimal simultaneous deformation $\tilde{\xi}'=\left(  \tilde{\mathcal{X}}' \subset \left( \tilde{\mathcal{Y}}' , T_{\tilde{\mathcal{F}}'}  \right) \right)$ of $X \subset\left( Y, T_{\mathcal{F}_0} \right)$ over $\tilde{A}$ which induces $\xi=\left(\mathcal{X} \subset \left( \mathcal{Y}, T_{\mathcal{F}} \right) \right)$, so that $\tilde{\xi}'$ lies in $p^{-1}(\xi)$. Then we define a map $G$ by
\begin{align*}
G: \mathbb{H}^1\left( Y, \left( X, Y, T_{\mathcal{F}_0} \right)^\bullet \right) \times p^{-1}(\xi) &\to p^{-1}(\xi) \\
 \left( \left\{ \overline{T_i'} \right\}, \left\{ \left( \bar{g}_i^1,..., \bar{g}_i^N \right) \right\} , \left\{ p_{ij}\right\} \right) \times \tilde{\xi} &\mapsto \tilde{\xi}'
\end{align*}
$G$ is well-defined. In fact, let $\beta:=\left( \left\{\overline{T_i''} \right\}, \left\{ \left( \bar{g}_i'^1,..., \bar{g}_i'^N \right) \right\}, \left\{ p_{ij}'\right\} \right)$ represent the same cohomology class with $\alpha:=\left( \left\{\overline{T_i'} \right\}, \left\{ \left( \bar{g}_i^1,..., \bar{g}_i^N \right) \right\}, \left\{ p_{ij} \right\} \right)$. Then we have to show that $\tilde{\xi}' =\left( \tilde{\mathcal{X}}'\subset \left( \tilde{\mathcal{Y}}', T_{\tilde{\mathcal{F}}'} \right) \right)$ defined by $\alpha$ is equivalent to $\tilde{\xi}'' = \left( \tilde{\mathcal{X}}''\subset \left( \tilde{\mathcal{Y}}'', T_{\tilde{\mathcal{F}}''} \right) \right)$ defined by $\beta$. In fact, there exists $\left\{ a_i \right\} \in C^0\left( \mathcal{U}, T_Y \right)$ such that $a_i- a_j= p_{ij}- p_{ij}'$ and $\left[ a_i, T_{0i}^\alpha \right] = T_i'^\alpha - T_i''^\alpha - \sum_{\beta=1}^p b_i^{\alpha\beta} T_{0i}^\beta$ for $b_i^{\alpha\beta}\in \Gamma\left( U_i, \mathcal{O}_Y \right)$, and $\overline{\left[ a_i, f_i^\alpha \right]} =\bar{g}_i^\alpha - \bar{g}_i'^\alpha$, so $\left[ a_i, f_i^\alpha \right] = g_i^\alpha - g_i'^\alpha + \sum_{\beta=1}^N c_{i\alpha}^\beta f_i^\beta$ for $c_{i\alpha}^\beta \in \Gamma\left( U_i, \mathcal{O}_Y \right)$. We note that $\textnormal{Id}- t a_i: \left( \Gamma\left( U_i, \mathcal{O}_X \right)\otimes \tilde{A},  T_{\tilde{\mathcal{F}}_i'} \right)\to \left( \Gamma\left( U_i, \mathcal{O}_X\right)\otimes \tilde{A} , T_{\tilde{\mathcal{F}}_i''}\right)$ is a foliated isomorphism (see Part II), and  $\left( \tilde{f}_{ij} + tp_{ij}' \right)\circ \left( \textnormal{Id}- t a_j \right) = \left(\textnormal{Id}- t a_i \right)\circ \left( \tilde{f}_{ij} + t p_{ij}\right)$, so that $\left\{\textnormal{Id} - t a_i \right\}$ glues together to give a foliated isomorphism between $\left( \tilde{\mathcal{Y}}', T_{\tilde{\mathcal{F}}'} \right)$ and $\left( \tilde{\mathcal{Y}}'', T_{\tilde{\mathcal{F}}''}\right)$. On the other hand, we have
\begin{align*}
\tilde{F}_i^\alpha + t g_i'^\alpha  - \sum_{\beta=1}^N \left(\delta_\alpha^\beta + t c_{i\alpha\beta}^\beta \right)  \cdot\left( \textnormal{Id} - t a_i \right)\left( \tilde{F}_i^\beta +t g_i^\beta \right) = t \left( g_i'^\alpha - g_i^\alpha + \left[ a_i, f_i^\alpha \right] - \sum_{\beta=1}^N c_{i\alpha}^\beta f_i^\beta \right) = 0
\end{align*}
Hence $\tilde{\xi}'$ is equivalent to $\tilde{\xi}''$.

Next we show that the group action $\mathbb{H}^1\left( Y , \left( X, Y, T_{\mathcal{F}_0} \right)^\bullet \right) \times p^{-1}(\xi)\to p^{-1}(\xi)$ is transitive. In fact, let $\tilde{\xi}\in p^{-1}\left( \xi\right)$ be a lifting of $\xi$ as above. Choose arbitrary lifting $\eta=\left( \tilde{\mathcal{X}}' \subset \left( \tilde{\mathcal{Y}}' , T_{\tilde{\mathcal{F}}'} \right) \right)\in p^{-1}\left( \xi \right)$ of $\xi$. We have to find $\left( \left\{\overline{T_i'}\right\}, \left\{ \left( \bar{g}_i^1,..., \bar{g}_i^N \right) \right\},  \left\{ p_{ij}\right\} \right)\in \mathbb{H}^1\left(Y , \left( X, Y,  T_{\mathcal{F}_0}\right)^\bullet  \right)$ such that $\left( \left( \left\{ \overline{T_i'}\right\}, \left\{\left( \bar{g}_i^1,... \bar{g}_i^N  \right) \right\} \left\{ p_{ij} \right\} \right), \tilde{\xi} \right)$ is mapped to $\eta$ under the action $G$. Let $\eta$ consist of the data: $f_{ij}':\left( \Gamma\left( U_{ij}, \mathcal{O}_Y \right)\otimes \tilde{A}, T_{\tilde{\mathcal{F}}_j'} \right)\to \left(  \Gamma\left( U_{ij}, \mathcal{O}_Y \right)\otimes \tilde{A}, T_{\tilde{\mathcal{F}}_i'} \right)$ such that $\tilde{f}_{ij}'$ and $\tilde{f}_{ij}$ induces the same homomorphism in $\xi$,  and $\Gamma\left( U_i, T_{\tilde{\mathcal{F}}_i'} \right)$ is generated by $\tilde{T}_i'^\alpha\in \Gamma\left( U_i, T_Y\right)\otimes \tilde{A},\alpha=1,...,p$ such that $\tilde{T}_i'^\alpha$ and $\tilde{T}_i^\alpha$ induce the same element in $\xi$, and $\tilde{\mathcal{X}}' $ is determined by a foliated ideal $\mathcal{I}_{\tilde{\mathcal{X}} ' }|_{U_i}$ generated by $\left(\tilde{F}_i'^1,..., \tilde{F}_i'^N \right)$ in $\Gamma\left( U_i, \mathcal{O}_Y \right)\otimes \tilde{A}$ such that $\tilde{F}_i^\alpha$ and $\tilde{F}_i'^\alpha$ induce the same element in $\xi$. Since $\tilde{\xi}$ and $\eta$ induce $\xi$, we have $\tilde{f}_{ij}'= \tilde{f}_{ij}+t p_{ij}$ and $\tilde{T}_i'^\alpha= \tilde{T}_i^\alpha + t V_i^\alpha$ and $\tilde{F}_i'^\alpha= \tilde{F}_i^\alpha +t G_i^\alpha$. We define $\overline{V_i}:\Gamma\left( U_i, T_{\mathcal{F}_0} \right)\to \Gamma\left( U_i, \frac{T_X}{T_{\mathcal{F}_0}} \right)$ by $T_{0i}^\alpha \mapsto \overline{V_i^\alpha}$. Then as in the same argument in the proof of Proposition \ref{iaa6}, $\left( \left\{ \overline{V_i} \right\} , \left\{ \left( \overline{G}_i^1,..., \overline{G}_i^N \right) \right\} , \left\{ p_{ij} \right\} \right)$ defines a $1$-cocycle of the \v Cech resolution of $\left( X, Y, T_{\mathcal{F}_0}\right)^\bullet$.

Now assume that $\mathbb{H}^0\left( Y , \left( X, Y, T_{\mathcal{F}_0}\right)^\bullet \right)=0$. We claim that the group action $G$ is free. Assume that for given $v=\left( \left\{ \overline{T_i'} \right\}, \left\{ \left( \bar{G}_i^1,..., \bar{G}_i^N \right) \right\}, \left\{ p_{ij} \right\} \right) \in \mathbb{H}^1\left( Y ,  \left( X, Y, T_{\mathcal{F}_0}\right)^\bullet \right)$ and $\tilde{\xi}\in p^{-1}(\xi)$, we have $G\left( v, \tilde{\xi}\right)=\tilde{\xi}$. We have to show that $v=0\in \mathbb{H}^1\left( Y , \left( X, Y , T_{\mathcal{F}_0}\right)^\bullet \right)$. Let $\tilde{\xi}$ and $\tilde{\xi}'=G\left( v, \tilde{\xi}\right)$ as above. Then $\tilde{\xi}'=G\left( v, \tilde{\xi} \right)=\tilde{\xi}$ implies that we have foliated isomorphisms $g_i: \left(\Gamma\left( U_i, \mathcal{O}_Y \right)\otimes \tilde{A} , T_{\tilde{\mathcal{F}}_i} \right) \to \left(\Gamma\left( U_i, \mathcal{O}_Y \right)\otimes \tilde{A}, T_{\tilde{\mathcal{F}}_i'}  \right)$ such that $g_i \circ f_{ij}= \left( f_{ij} + t p_{ij}\right)\circ g_j$, and $\tilde{F}_i'^\alpha = \sum_{\beta=1}^N S_{i\alpha}^\beta \cdot g_i\left( \tilde{F}_i^\beta \right)$ for $S_{i\alpha}^\beta \in \Gamma\left( U_i, \mathcal{O}_Y \right)\otimes \tilde{A}$. Since $\left\{ g_i\right\}$ induces a foliated automorphism on $\xi=\left(  \mathcal{X} \subset \left(  \mathcal{Y}, T_\mathcal{F} \right) \right)$ by modulo $(t)$, which is necessarily the identity by Lemma \ref{iaa5}, $g_i$ is of the form $\textnormal{Id}+ t q_i$ for some $q_i\in \Gamma\left( U_i, T_Y \right)$. Then we have $\tilde{F}_i'^\alpha= \sum_{\beta=1}^N S_{i\alpha}^\beta \tilde{F}_i^\beta + \sum_{\beta=1}^N t S_{i\alpha}^\beta \left[ q_i, f_i^\beta\right]$. By modulo $(t)$, we have $F_i^\alpha= \sum_{\beta=1}^N \overline{S}_{i\alpha}^\beta F_i^\beta$. Then $\sum_{\beta=1}^N \left( \overline{S}_{i\alpha}^\beta -  \delta_\alpha^\beta \right ) F_i^\beta=0$, so that there is a lifting $M_{i\alpha\beta}^\beta \in \Gamma\left( U_i, \mathcal{O}_Y \right)\otimes \tilde{A}$ of $\overline{S}_{i\alpha}^\beta - \delta_\alpha^\beta$ such that $\sum_{\beta=1}^N M_{i\alpha}^\beta \tilde{F}_i^\beta =0$. Then $S_{i\alpha}^\beta - \delta_\alpha^\beta - M_{i\alpha}^\beta = t B_{i\alpha}^\beta$ for some $B_{i\alpha}^\beta \in \Gamma\left(U_i, \mathcal{O}_Y \right)$. Then $\left[ q_i, T_{0i}^\alpha \right]= T_i'^\alpha + \sum_{\beta=1}^p b_i^{\alpha\beta} T_{0i}^\beta$ for some $b_i^{\alpha\beta}\in \Gamma\left( U_i, \mathcal{O}_Y \right)$ and $q_i- q_j= p_{ij}$ (see Part II), and since $\tilde{F}_i^\alpha+ t G_i^\alpha= \sum_{\beta=1}^N \left( M_{i\alpha}^\beta +  \delta_\alpha^\beta +  t B_{i\alpha}^\beta \right) \cdot \left( \textnormal{Id} + t q_i \right)\left( \tilde{F}_i^\beta \right)$, we have $\overline{G}_i^\alpha = \overline{ \left[ q_i, f_i^\alpha \right] } $. This implies $v=0 \in \mathbb{H}^1\left( Y, \left( X , Y , T_{\mathcal{F}_0} \right)^\bullet \right)$. This completes the proof of Proposition \ref{ivs8}.

\end{proof}

\begin{proposition}\label{ivs7}
Let $X$ be a non-degenerate invariant closed nonsingular subvariety of a foliated nonsingular projective variety $\left( Y, T_{\mathcal{F}_0}\right)$ with $T_{\mathcal{F}_0}$ locally free. Then $\textnormal{FDef}_{X\subset \left( Y, T_{\mathcal{F}_0}\right)}$ has a semiuniversal formal element in the sense of \cite{Ser06} or a miniversal family in the sense of \cite{Har10}.
\end{proposition}

\begin{proof}
We check Schlessinger's criterion for $\textnormal{FDef}_{X \subset \left( Y, T_{\mathcal{F}_0} \right)}$ (see \cite{Har10} Theorem 16.2 p.113). We keep the notations in subsection \ref{ai1} for describing $X\subset \left( Y, T_{\mathcal{F}_0}\right)$ in terms of an affine open covering of $\mathcal{U}=\left\{ U_i \right\}$ of $Y$. $\textnormal{FDef}_{X\subset \left( Y, T_{\mathcal{F}_0} \right)}(k) = \left\{ X \subset \left( Y, T_{\mathcal{F}_0} \right) \right\}$, so $(\textnormal{H}_0)$ is satisfied. Let $A'\to A$ in $\bold{Art}$ and $A''\to A$ be a small extension in $\bold{Art}$. Let $\mathcal{X}\subset \left( \mathcal{Y}, T_\mathcal{F}\right)$ be a simultaneous deformation of $X\subset \left(Y, T_{\mathcal{F}_0} \right)$ over $A$, and $\mathcal{X}'\subset \left( \mathcal{Y}' , T_{\mathcal{F}'} \right)$ be a simultaneous deformation of $X\subset \left( Y, T_{\mathcal{F}_0} \right)$ over $A'$ which induces $\mathcal{X}\subset \left( \mathcal{Y}, T_\mathcal{F} \right)$, and $\mathcal{X}''\subset \left( \mathcal{Y}'' , T_{\mathcal{F}''} \right)$ be a simultaneous deformation of $X\subset \left( Y, T_{\mathcal{F}_0} \right)$ over $A''$ which induces $\mathcal{X}\subset \left( \mathcal{Y}, T_\mathcal{F} \right)$. We may assume that $\mathcal{X}\subset \left( \mathcal{Y}, T_\mathcal{F} \right)$ is given by the following data: we have the foliated isomorphism $\theta_i:\left( U_i\times \textnormal{Spec}\left( A \right), T_{\mathcal{F}_i} \right)\to \left( \mathcal{Y}|_{U_i}, T_{\mathcal{F}}|_{U_i} \right)$ inducing the identity on $\left(Y, T_{\mathcal{F}_0} \right)$ such that $\Gamma\left(U_i, T_{\mathcal{F}_i} \right)$ is generated by $T_i^\alpha  \in \Gamma\left( U_i, T_Y\right)\otimes A$ which induces $T_{0i}^\alpha,\alpha=1,...,p$, and  by letting $f_{ij}:\left(\Gamma\left(U_{ij}, \mathcal{O}_Y \right)\otimes A, T_{\mathcal{F}_j}\right) \to \left(\Gamma\left( U_{ij}, \mathcal{O}_X \right)\otimes A, T_{\mathcal{F}_i}\right) $ be the ring homomorphism corresponding to $\theta_{ij}:=\theta_j^{-1}\theta_i$, we have $f_{ik}= f_{ij} f_{jk}$ and $\theta_{ji}^*\left(T_i^\alpha \right)= \sum_{\beta=1}^p r_{ij}^{\alpha\beta} T_j^\beta$ with $r_{ij}^{\alpha\beta}\in \Gamma\left(U_{ij}, \mathcal{O}_Y \right)\otimes A$ which induces $r_{0ij}^{\alpha\beta}$, and $\left[ T_i^\alpha, T_i^\beta \right]=\sum_{\beta=1}^p g_{i\alpha\beta}^\gamma T_i^\gamma$ for some $g_{i\alpha\beta}^\gamma\in \Gamma\left( U_i, \mathcal{O}_Y  \right)\otimes A$ which induces $g_{0i\alpha\beta}^\gamma,\alpha,\beta=1,...p$, and the subscheme $\theta_i^{-1}\left(\mathcal{X}|_{U_i}\right)\subset U_i\times \textnormal{Spec}(A)$ is defined by the ideal generated by a regular sequence $F_i^1,..., F_i^N\in \Gamma\left(U_i, \mathcal{O}_Y\right)\otimes A$ such that $F_i^\alpha= \sum_{\beta=1}^N S_{ij\beta}^\alpha f_{ij}\left(F_j^\beta \right)$ for some $S_{ij\beta}^\alpha \in \Gamma\left( U_{ij}, \mathcal{O}_Y\right)\otimes A$ and $\left[ T_i^\alpha, F_i^\beta \right]=\sum_{\gamma=1}^N F_i^\gamma H_{i\alpha\beta}^\gamma$ for some $H_{i\alpha\beta}^\gamma \in \Gamma\left(U_i, Y \right)\otimes A$. On the other hand, we may assume that $\left( \mathcal{Y}', T_{\mathcal{F}'} \right)$ is given by the following data: we have the foliated isomorphism $\theta_i':\left( U_i\times \textnormal{Spec}\left( A' \right) , T_{\mathcal{F}_i'}\right)\to \left( \mathcal{Y}'|_{U_i}, T_{\mathcal{F}'}|_{U_i} \right)$ which induces $\theta_i$ such that $\Gamma\left(U_i, T_{\mathcal{F}_i'} \right)$ is generated by $T_i'^\alpha\in \Gamma\left( U_i, T_Y\right)\otimes A',\alpha=1,...,p$ which induces $T_i^\alpha$, and by letting $f_{ij}' :\left(\Gamma\left(U_{ij}, \mathcal{O}_Y \right)\otimes A', T_{\mathcal{F}_j'}\right) \to \left(\Gamma\left( U_{ij}, \mathcal{O}_Y \right)\otimes A, T_{\mathcal{F}_i'}\right) $ be the ring homomorphism corresponding to $\theta_{ij}':=\theta_j'^{-1}\theta_i'$, we have $f_{ik}'= f_{ij}' f_{jk}'$ and $\theta_{ji}'^*\left(T_i'^\alpha \right)= \sum_{\beta=1}^p r_{ij}'^{\alpha\beta} T_j'^\beta$ with $r_{ij}'^{\alpha\beta}\in \Gamma\left(U_{ij}, \mathcal{O}_Y \right)\otimes A'$ which induces $r_{ij}^{\alpha\beta}$, and $\left[ T_i'^\alpha, T_i'^\beta \right]=\sum_{\beta=1}^p g_{i\alpha\beta}'^\gamma T_i'^\gamma$ for some $g_{i\alpha\beta}'^\gamma\in \Gamma\left( U_i, \mathcal{O}_Y \right)\otimes A'$ which induces $g_{i\alpha\beta}^\gamma,\alpha,\beta=1,...p$, and the subscheme $\theta_i'^{-1}\left(\mathcal{X}|_{U_i}\right)\subset U_i\times \textnormal{Spec}\left(A'\right)$ is defined by the ideal generated by a regular sequence $F_i'^1,..., F_i'^N\in \Gamma\left(U_i, \mathcal{O}_Y\right)\otimes A'$ which induces $F_i^1,..., F_i^N$ such that $F_i'^\alpha= \sum_{\beta=1}^N S_{ij\beta}'^\alpha f_{ij}'\left(F_j'^\beta \right)$ for some $S_{ij\beta}'^\alpha \in \Gamma\left( U_{ij}, \mathcal{O}_Y\right)\otimes A'$ and $\left[ T_i'^\alpha, F_i'^\beta \right]=\sum_{\gamma=1}^N F_i'^\gamma H_{i\alpha\beta}'^\gamma$ for some $H_{i\alpha\beta}'^\gamma \in \Gamma\left(U_i, Y \right)\otimes A'$, and we may assume similarly for $\mathcal{X}''\subset \left( \mathcal{Y}'', T_{\mathcal{F}''} \right)$ (i.e. $\theta_i''$ induces $\theta_i$, and $T_i''^\alpha$ induces $T_i^\alpha$, and $r_{ij}''^{\alpha\beta}$ induces $r_{ij}^{\alpha\beta}$ and $g_{i\alpha\beta}''^\gamma$ induces $g_{i \alpha\beta}^\gamma$, and $F_i'^\alpha$ induces $F_i^\alpha$). 

Let $A^*=A'\times_A A''$. We define $\mathcal{Y}^*$ to be the fibered sum of sheaves of rings $\mathcal{O}_{\mathcal{Y}^*}= \mathcal{O}_{\mathcal{Y}'}\times_{\mathcal{O}_\mathcal{Y}} \mathcal{O}_{\mathcal{Y}''}$ which can be described in terms of the covering $\left\{ U_i \right\}$ as follows: $\Gamma\left( U_i, \mathcal{O}_{\mathcal{Y}^*} \right)=\Gamma\left(U_i, \mathcal{O}_{\mathcal{Y}'} \right)\times_{\Gamma\left( U_i, \mathcal{O}_\mathcal{Y} \right)} \Gamma\left( U_i, \mathcal{O}_{\mathcal{Y}''} \right)\cong \left( \Gamma\left( U_i, \mathcal{O}_Y \right)\otimes A'\right)\times_{\Gamma\left( U_i, \mathcal{O}_Y \right)\otimes A} \left(\Gamma\left( U_i, \mathcal{O}_Y  \right)\otimes A'' \right)=\Gamma\left( U_i , \mathcal{O}_Y \right)\otimes A^*$ and $f_{ij}^*=\left( f_{ij}', f_{ij}'' \right):\left(  \Gamma\left( U_{ij}, \mathcal{O}_Y \right)\otimes A'  \right) \times_{\Gamma\left( U_{ij} , \mathcal{O}_Y \right)\otimes A} \left( \Gamma\left( U_{ij}, \mathcal{O}_Y \right) \otimes A'' \right) \to \left(  \Gamma\left( U_{ij}, \mathcal{O}_Y \right)\otimes A'  \right) \times_{\Gamma\left( U_{ij} , \mathcal{O}_Y \right)\otimes A} \left( \Gamma\left( U_{ij}, \mathcal{O}_Y \right) \otimes A'' \right)$ induces $\theta_{ij}^*:U_{ij}\times \textnormal{Spec}\left( A^* \right) \to U_{ij}\times \textnormal{Spec}\left(A^*\right)$ with $f_{ik}^*=f_{ij}^* f_{jk}^*$. Then $\mathcal{Y}^*$ is flat over $A^*$. On the other hand, the fibered sum $T_{\mathcal{F}_i^*} := T_{\mathcal{F}_i'} \times_{T_{\mathcal{F}_i}} T_{\mathcal{F}_i''}$ is generated by $T_i^{* \alpha}:=\left( T_i'^\alpha, T_i''^\alpha \right)\in \left(\Gamma\left( U_i, T_Y \right)\otimes A' \right) \times_{\Gamma\left(U_i, T_Y \right)\otimes A}  \left( \Gamma\left( U_i, T_Y \right)\otimes A'' \right)=\Gamma\left( U_i,T_Y\right)\otimes A^*$. Setting $r_{ij}^{*\alpha\beta}:=\left( r_{ij}'^{\alpha\beta}, r_{ij}''^{\alpha\beta} \right)$, we have $\left( \theta_{ji}^*\right)^*\left( T_i^{*\alpha} \right)= \sum_{\beta=1}^p r_{ij}^{*\alpha\beta} T_j^{*\beta}$ and the integrability condition holds: by setting $g_{i\alpha\beta}^{*\gamma}:= \left( g_{i\alpha\beta}'^\gamma, g_{i\alpha\beta}''^\gamma \right)\in \Gamma\left( U_i, \mathcal{O}_Y \right)\otimes A^*$, we have $\left[ T_i^{*\alpha}, T_i^{*\beta} \right] = \sum_{\gamma=1}^p g_{i\alpha\beta}^{*\gamma} T_i^{*\gamma}$. Then $\left\{ T_{\mathcal{F}_i^*} \right\}$ defines a locally free subsheaf $T_{\mathcal{F}^*}$ of $T_{\mathcal{X}^*/A^*}$. Since $T_{\mathcal{F}^*}\hookrightarrow T_{\mathcal{X}^*/A^*}$ induces an injection $T_{\mathcal{F}_0} \hookrightarrow T_X $, we see that $\frac{T_{\mathcal{X}^*/A^*}}{T_{\mathcal{F}^*}}$ is flat over $A^*$. On the other hand, We set $F_i^{*\alpha}=\left(  F_i'^\alpha, F_i''^\alpha\right) \in \Gamma\left( U_i, \mathcal{O}_Y \right)\otimes A^*$. Since $\sum_{\beta=1}^N \left( \overline{S}_{ij\beta}'^\alpha - S_{ij\beta}^\alpha \right) f_{ij}\left(F_j^\beta \right)=0$ where $\bar{S}_{ij\beta}'^\alpha$ is the image of $S_{ij\beta}'^\alpha$ in $\Gamma\left( U_{ij}, \mathcal{O}_Y \right)\otimes A$, there exists a lifting $K_{ij\beta}'^\alpha$ of $\overline{S}_{ij\beta}'^\alpha- S_{ij\beta}^\alpha$ such that $\sum_{\beta=1}^N K_{ij\beta}'^\alpha f_{ij}'\left(F_j'^\beta \right)=0$. By replacing $S_{ij\beta}'^\alpha$ by $S_{ij\beta}'^\alpha- K_{ij\beta}'^\alpha$, we may assume that $S_{ij\beta}'^\alpha$ induces $S_{ij\beta}^\alpha$ and similarly $S_{ij\beta}''^\alpha$ induces $S_{ij\beta}^\alpha$.  We set $S_{ij\beta}^{*\alpha}=\left(S_{ij\beta}'^\alpha, S_{ij\beta}''^\alpha \right)$. Then we have $F_i^{*\alpha}=\left(F_i'^\alpha, F_i''^\alpha \right)= \left( \sum_{\beta=1}^N S_{ij\beta}'^\alpha f_{ij}'\left(F_j'^\beta \right), \sum_{\beta=1}^N S_{ij\beta}''^\alpha f_{ij}''\left(F_j'^\beta \right) \right)= \sum_{\beta=1}^N S_{ij\beta}^{*\alpha} F_j^{* \beta}$. Hence $\left\{ F_i^{*1},.., F_i^{*N}\right\}$ defines a closed subscheme $\mathcal{X}^*$ of $\mathcal{Y}^*$. Next we show that $\mathcal{X}^*$ is invariant with respect to $T_{\mathcal{F}^*}$. In fact, since $\left[T_i'^\alpha , F_i'^\beta \right]= \sum_{\gamma=1}^N F_i'^\gamma H_{i\alpha\beta}'^\gamma $ for some $H_{i\alpha\beta}'^\gamma\in \Gamma\left( U_i, \mathcal{O}_Y \right)\otimes A'$ which induces $\left[ T_i^\alpha, F_i^\beta \right] = \sum_{\gamma=1}^N F_i^\gamma \overline{H}_{i\alpha \gamma}'^\gamma$ for $\overline{H}_{i\alpha\beta}'^\gamma\in \Gamma\left(U_i, \mathcal{O}_Y \right)\otimes A$ which is the image of $H_{i\alpha\beta}'^\gamma$. Then we have $\sum_{\gamma=1}^N, F_i^\gamma\left(\overline{H}_{i\alpha \gamma}'^\gamma - H_{i\alpha \beta}^\gamma \right)=0$. Then there is a lifting $G_{i\alpha\beta}'^\gamma\in \Gamma\left( U_i, \mathcal{O}_Y \right)\otimes A'$ of $\overline{H}_{i\alpha \gamma}'^\gamma - H_{i\alpha \beta}^\gamma$ such that $\sum_{\gamma=1}^N F_i'^\gamma G_{i\alpha \beta}'^\gamma =0$. Then we have $\left[ T_i'^\alpha, F_i'^\beta \right]= \sum_{\gamma=1}^N F_i'^\gamma \left( H_{i\alpha \beta}'^\gamma - G_{i\alpha\beta}'^\gamma  \right)$ and $H_{i\alpha\beta}'^\gamma - G_{i\alpha\beta}'^\gamma$ is a lifting of $H_{i\alpha\beta}^\gamma$. Hence we may assume that $\left[T_i'^\alpha, F_i'^\beta \right]=\sum_{\gamma=1}^N F_i'^\gamma H_{i\alpha\beta}'^\gamma$ and $H_{i\alpha\beta}'^\gamma$ is a lifting of $H_{i\alpha\beta}^\gamma$. Similarly we may assume that $\left[ T_i''^\alpha, F_i''^\beta \right]=\sum_{\gamma=1}^N F_i''^\gamma H_{i\alpha\beta}''^\gamma$ and $H_{i\alpha\beta}''^\gamma $ is a lifting of $H_{i\alpha\beta}^\gamma$. Then we set $H_{i\alpha\beta}^{*\gamma}= \left( H_{i\alpha\beta}'^\gamma, H_{i\alpha\beta}''^\gamma \right)$. Then we see that
\begin{align*}
\left[ T_i^{*\alpha}, F_i^{* \beta}\right]= \left[ \left( T_i'^\alpha, T_i'^\beta \right), \left(F_i'^\beta, F_i''^\beta \right) \right]= \left( \sum_{\gamma=1}^N F_i'^\gamma H_{i\alpha\beta}'^\gamma, \sum_{\gamma=1}^N F_i''^\gamma H_{i\alpha\beta}''^\gamma \right) = \sum_{\gamma=1}^N F_i^{* \gamma} H_{i\alpha\beta}^{* \gamma}
\end{align*}
This implies that $\mathcal{X}^*$ is invariant with respect to $T_{\mathcal{F}^*}$. So $(\textnormal{H}_1)$ is satisfied.  $(\textnormal{H}_3)$ follows from Proposition \ref{ivs9}. It remains to show $(\textnormal{H}_2)$. Let $A=k$ and $A''= k[\epsilon]$ and $\mathcal{X}^* \subset \left( \mathcal{Y}^* ,  T_{\mathcal{F}^*} \right)$ as above. Let $\mathcal{Z}\subset \left( \mathcal{W} , T_\mathcal{G}\right)$ be another simultaneous deformation of $X\subset \left( Y, T_{\mathcal{F}_0} \right)$ over $A^*$ which induces $\mathcal{X}'\subset \left( \mathcal{Y}', T_{\mathcal{F}'} \right)$ and $\mathcal{X}'' \subset\left( \mathcal{Y}'', T_{\mathcal{F}''} \right)$. Since $\textnormal{FDef}_{\left( Y, T_{\mathcal{F}_0}\right)}$ satisfies $(\textnormal{H}_2)$ from Part II, we may assume that $\left(\mathcal{W}, T_{\mathcal{G}} \right)=\left( \mathcal{Y}^*, T_{\mathcal{F}^*} \right)$. Let $\mathcal{I}_\mathcal{Z}$ on $U_i$ be generated by a regular sequence $G_i^1,..., G_i^N\in \Gamma\left( U_i, \mathcal{O}_Y \right)\otimes A^*$. Then $\left( G_i^1,..., G_i^N \right)$ induces $\left( G_i'^1,..., G_i'^N\right)=\left( F_i'^1, ..., F_i'^N\right)$ where $G_i'^\alpha$ is the image of $G_i^\alpha$, and $\left( G_i''^1,..., G_i''^N\right)=\left( F_i''^1,..., F_i''^N \right)$ where $G_i''^\alpha$ is the image of $G_i^\alpha$. Hence we may write $G_i'^\alpha= \sum_{\beta=1}^N F_i'^\beta S_{i\alpha}'^\beta $ for some $S_{i\alpha}^\beta \in \Gamma\left( U_i, \mathcal{O}_Y \right)\otimes A'$ and $G_i''^\alpha=\sum_{\beta=1}^N F_i''^\beta S_{i\alpha}''^\beta$ for some $S_{i\alpha}''^\beta \in \Gamma\left( U_i, \mathcal{O}_Y \right)\otimes A''$. By the same argument above, we may assume that $S_{i\alpha}'^\beta$ and $S_{i\alpha}''^\beta$ induce the same element in $\Gamma\left( U_i, \mathcal{O}_Y \right)\otimes A$. We set $S_{i\alpha}^{*\beta}= \left( S_{i\alpha}'^\beta, S_{i\alpha}''^\beta \right)$. Then $G_i^\alpha - \sum_{\beta=1}^N F_i^{*\beta} S_{i\alpha}^{*\beta}$ induces $0$ in $\Gamma\left( U_i, \mathcal{O}_Y \right)\otimes A'$ and $\Gamma\left(U_i, \mathcal{O}_Y \right)\otimes A''$. Since $\Gamma\left( U_i, \mathcal{O}_Y\right)\otimes A^*\cong \Gamma\left( U_i, \mathcal{O}_Y \right)\otimes A' \times_{\Gamma\left( U_i, \mathcal{O}_Y \right)} \Gamma\left( U_i, \mathcal{O}_Y \right)\otimes k[\epsilon]$, we have $G_i^\alpha = \sum_{\beta=1}^N F_i^{*\beta} S_{i\alpha}^{*\beta}$. This implies that $\mathcal{Z}= \mathcal{X}^*$. This completes the proof of Proposition \ref{ivs7}.

\end{proof}

\begin{proposition}
Let $X$ be a non-degenerate invariant closed nonsingular closed subvariety of a foliated nonsingular projective variety $\left( Y, T_{\mathcal{F}_0}\right)$ with $T_{\mathcal{F}_0}$ locally free, and $\mathbb{H}^0\left( Y, \left(X, Y, T_{\mathcal{F}_0} \right)^\bullet \right)=0$. Then the functor $\textnormal{FDef}_{X \subset \left( Y, T_{\mathcal{F}_0} \right)}$ is pro-representable.
\end{proposition}

\begin{proof}
We check Schlessinger's criterion for $\textnormal{FDef}_{X \subset \left( Y, T_{\mathcal{F}_0} \right)}$ (see \cite{Har10} Theorem 16.2 p.113). $(\textnormal{H}_0),(\textnormal{H}_1),(\textnormal{H}_2)$ and $(\textnormal{H}_3)$ follow from Proposition \ref{ivs7} and $(\textnormal{H}_4)$ follows from Proposition \ref{ivs8}.
\end{proof}

\subsection{Relationship between $\textnormal{FDef}_{X\subset \left( Y, T_{\mathcal{F}_0} \right)}$ and $\textnormal{Def}_{X\subset Y}$}\

We note that deformations of an embedding $X\subset Y$ is controlled by the complex of sheaves $\mathcal{S}^\bullet: T_Y \to i_* \mathcal{N}_{X/Y}$ as in Proposition \ref{sim1}. Recall that $\textnormal{Def}_{X\subset Y}$ is the functor of Artin rings of infinitesimal deformations of a closed embedding $X\subset Y$. Then we have a morphism of deformation functors (by forgetting)
\begin{align*}
\textnormal{FDef}_{X\subset (Y, T_{\mathcal{F}_0})}\to \textnormal{Def}_{X\subset Y}
\end{align*}

We describe the relationship of infinitesimal deformations and obstructions between $\textnormal{FDef}_{X\subset (Y, T_{\mathcal{F}_0})}$ and  $\textnormal{Def}_{X\subset Y}$. We have the exact sequence of complexes of sheaves 
{\Small{\begin{center}
$\begin{CD}
@. \cdots @. \cdots @. \cdots \\
@. @AAA @AAA @AAA \\
0@>>> \left( \bigwedge^3 T_{\mathcal{F}_0}^* \otimes \frac{T_Y}{T_{\mathcal{F}_0}}\right) \bigoplus i_*\left(\bigwedge^2 T_{\mathcal{F}_{X_0}}^*\otimes \mathcal{N}_{X/Y} \right) @>>>  \left( \bigwedge^3 T_{\mathcal{F}_0}^* \otimes \frac{T_Y}{T_{\mathcal{F}_0}}\right) \bigoplus i_*\left(\bigwedge^2 T_{\mathcal{F}_{X_0}}^*\otimes \mathcal{N}_{X/Y} \right)@>>> 0 @>>> 0\\
@. @AAA @AAA @AAA \\
0 @>>> \left(\bigwedge^2 T_{\mathcal{F}_0}^*\otimes \frac{T_Y}{T_{\mathcal{F}_0}} \right) \bigoplus i_*\left( T_{\mathcal{F}_{X_0}}^* \otimes \mathcal{N}_{X/Y}\right)@>>> \left(\bigwedge^2 T_{\mathcal{F}_0}^* \otimes \frac{T_Y}{T_{\mathcal{F}_0}} \right) \bigoplus i_* \left( T_{\mathcal{F}_{X_0}}^*\otimes \mathcal{N}_{X/Y} \right) @>>> 0 @>>> 0 \\
@. @AAA @AAA @AAA \\
0@>>>  T_{\mathcal{F}_0}^*\otimes \frac{T_Y}{T_{\mathcal{F}_0}}    @>>>   \left( T_{\mathcal{F}_0}^*\otimes \frac{T_Y}{T_{\mathcal{F}_0} }\right) \bigoplus          i_* \mathcal{N}_{X/Y} @>>> i_* \mathcal{N}_{X/Y} @>>> 0 \\
@. @AAA @AAA @AAA \\
0 @>>> 0 @>>> T_Y @>>> T_Y @>>> 0 
\end{CD}$
\end{center}}}
We will denote the left complex of sheaves by $\mathcal{B}^\bullet$:
{\Tiny{\begin{align}\label{f4}
\mathscr{H}om_{\mathcal{O}_Y}\left(T_{\mathcal{F}_0}, \frac{T_X}{T_{\mathcal{F}_0}} \right) \to \mathscr{H}om_{\mathcal{O}_Y}\left(\bigwedge^2 T_{\mathcal{F}_0}, \frac{T_Y}{T_{\mathcal{F}_0}} \right) \bigoplus i_*\left( \mathscr{H}om_{\mathcal{O}_X}\left( T_{\mathcal{F}_{X_0}}, \mathcal{N}_{X/Y} \right)  \right) \to \mathscr{H}om_{\mathcal{O}_Y} \left(\bigwedge^3 T_{\mathcal{F}_0}, \frac{T_Y}{T_{\mathcal{F}_0}} \right)\bigoplus i_*\left(\mathscr{H}om_{\mathcal{O}_X}\left(\bigwedge^2 T_{\mathcal{F}_{X_0}}, \mathcal{N}_{X/Y} \right) \right)  \to \cdots
\end{align}}}
and denote the $i$-th cohomology group of $\mathcal{B}^\bullet$ by $\mathbb{H}^i\left( Y, \mathcal{B}^\bullet \right)$. Then the above exact sequence induces
\begin{align} \label{f5}
0\to \mathbb{H}^0\left( Y, \left( X, Y, T_{\mathcal{F}_0} \right)^\bullet \right) \to \mathbb{H}^0\left( Y , \mathcal{S}^\bullet \right) \to \mathbb{H}^0\left( Y, \mathcal{B}^\bullet \right) \to \mathbb{H}^1\left( Y, \left( X, Y, T_{\mathcal{F}_0} \right)^\bullet \right) \xrightarrow{\delta_0} \mathbb{H}^1\left( Y , \mathcal{S}^\bullet \right) \to \mathbb{H}^1\left( Y, \mathcal{B}^\bullet \right) \\
\to \mathbb{H}^2\left( Y, \left( X, Y, T_{\mathcal{F}_0} \right)^\bullet \right) \xrightarrow{\delta_1} \mathbb{H}^2\left( Y , \mathcal{S}^\bullet \right) \to \mathbb{H}^2\left( Y, \mathcal{B}^\bullet \right) \to \cdots \notag
\end{align}

Then we have
\begin{proposition}
Let $X$ be a non-degenerate invariant closed nonsingular subvariety of a foliated nonsingular projective variety $\left( Y , T_{\mathcal{F}_0} \right)$ with $T_{\mathcal{F}_0}$ locally free. Then
\begin{enumerate}
\item $\delta_0$ in $\textnormal{(\ref{f5})}$ represents the morphism of first-order deformations: $\textnormal{FDef}_{X \subset \left(Y, T_{\mathcal{F}_0} \right)}\left(k[\epsilon] \right) \to \textnormal{Def}_{X\subset Y} \left( k [ \epsilon ] \right) $.
\item $\delta_1$ in $\textnormal{(\ref{f5})}$ represents the obstruction map between $\textnormal{FDef}_{X\subset \left(Y, T_{\mathcal{F}_0} \right)}$ and $\textnormal{Def}_{X \subset Y}$.
\item If $\mathbb{H}^1\left( Y, \mathcal{B}^\bullet \right)=0$, then $\textnormal{FDef}_{X\subset\left(Y, T_{\mathcal{F}_0} \right)}\to \textnormal{Def}_{ X \subset Y}$ is smooth.
\end{enumerate}
\end{proposition}

The complex of sheaves $\mathcal{B}^\bullet$ in $\textnormal{(\ref{f4})}$ can be interpreted as the complex of sheaves controlling deformations of the foliation $T_{\mathcal{F}_0}$ with $X$ and $Y$ fixed in a way that  for $A\in \bold{Art}$, $X\times_k \textnormal{Spec}(A)$ is an invariant subvariety of $(Y\times_k \textnormal{Spec}(A), T_\mathcal{F})$ where $T_\mathcal{F}$ is a subsheaf  of $T_{Y \times_k \textnormal{Spec}(A)/\textnormal{Spec}(A)}$ which induces $T_{\mathcal{F}_0}$ such that $\frac{T_{Y\times_k \textnormal{Spec}(A)/\textnormal{Spec}(A)}}{T_{\mathcal{F}}}$ is flat over $A$. We denote the deformation functor by $\textnormal{FDef}_{X_{\textnormal{fixed}}\subset (Y_{\textnormal{fixed}}, T_{\mathcal{F}_0})}$. Then we have a morphism of deformation functors
\begin{align*}
\textnormal{FDef}_{X_{\textnormal{fixed}}\subset (Y_{\textnormal{fixed}}, T_{\mathcal{F}_0})}\to \textnormal{FDef}_{T_{\mathcal{F}_0}}
\end{align*}

We note that we have an exact sequence of complexes of sheaves
\begin{align*}
0\to \mathcal{A}^\bullet \to \mathcal{B}^\bullet \to \mathscr{H}om_{\mathcal{O}_Y}\left( T_{\mathcal{F}_0}, \frac{T_Y}{T_{\mathcal{F}_0}} \right)^\bullet \to 0:
\end{align*}
{\Small{\begin{center}
$\begin{CD}
@. \cdots @. \cdots @. \cdots\\
@. @AAA @AAA @AAA \\
0 @>>> \bigwedge^2 T_{\mathcal{F}_{X_0}}^*\otimes \mathcal{N}_{X/Y} @>>> \left( \bigwedge^3 T_{\mathcal{F}_0}^*\otimes \frac{T_Y}{T_{\mathcal{F}_0}} \right) \bigoplus i_* \left(\bigwedge^2 T_{\mathcal{F}_{X_0}}\otimes \mathcal{N}_{X/Y} \right) @>>> \bigwedge^3 T_{\mathcal{F}_0}^*\otimes \frac{T_Y}{T_{\mathcal{F}_0}} @>>> 0 \\
@. @AAA @AAA @AAA \\
0@>>> T_{\mathcal{F}_{X_0}}^*\otimes \mathcal{N}_{X/Y} @>>>  \left( \bigwedge^2 T_{\mathcal{F}_0}^*\otimes \frac{T_Y}{T_{\mathcal{F}_0}} \right) \bigoplus i_* \left( T_{\mathcal{F}_{X_0}}^*\otimes \mathcal{N}_{X/Y}\right) @>>> \bigwedge^2 T_{\mathcal{F}_0}^*\otimes  \frac{T_Y}{T_{\mathcal{F}_0}} @>>> 0 \\
@. @AAA @AAA @AAA \\
0 @>>> 0 @>>> \mathscr{H}om_{\mathcal{O}_Y}\left( T_{\mathcal{F}_0}, \frac{T_Y}{T_{\mathcal{F}_0}} \right) @>>> \mathscr{H}om_{\mathcal{O}_Y}\left( T_{\mathcal{F}_0}, \frac{T_Y}{T_{\mathcal{F}_0}} \right) @>>> 0
\end{CD}$
\end{center}}}
which induces the long exact sequence
{\Small{\begin{align*}
0 \to \mathbb{H}^0 (Y, \mathcal{B}^\bullet) \xrightarrow{\alpha} \mathbb{H}^0\left(Y, \mathscr{H}om_{\mathcal{O}_Y}\left(T_{\mathcal{F}_0}, \frac{T_Y}{T_{\mathcal{F}_0}} \right)^\bullet \right) \to \mathbb{H}^1(X, \mathcal{A}^\bullet)\to \mathbb{H}^1 (Y, \mathcal{B}^\bullet) \xrightarrow{\beta} \mathbb{H}^1\left(Y, \mathscr{H}om_{\mathcal{O}_Y}\left(T_{\mathcal{F}_0}, \frac{T_Y}{T_{\mathcal{F}_0}} \right)^\bullet \right)  \to \cdots 
\end{align*}}}
Here $\alpha$ is the morphism $\textnormal{FDef}_{X_{\textnormal{fixed}}\subset (Y_{\textnormal{fixed}}\subset T_{\mathcal{F}_0})}(k[\epsilon])\to \textnormal{FDef}_{ T_{\mathcal{F}_0}}(k[\epsilon])$ of first-order deformations and $\beta$ is the obstruction map.

\section{Stability and costability}

Let $X$ be a non-degenerate invariant closed nonsingular subvariety of a foliated nonsingular projective variety $\left( Y, T_{\mathcal{F}_0} \right)$ with $T_{\mathcal{F}_0}$ locally free. Then we have a natural morphism of deformation functors by forgetting $X$
\begin{align}\label{f6}
\Phi : \textnormal{FDef}_{X \subset \left( Y, T_{\mathcal{F}_0} \right)}\to \textnormal{FDef}_{\left(Y, T_{\mathcal{F}_0} \right)}
\end{align}
where $\textnormal{FDef}_{\left(Y, T_{\mathcal{F}_0} \right)}$ is the functor of flat foliated deformations of $\left( Y, T_{\mathcal{F}_0} \right)$ (see Part II), and another natural morphism of deformation functors by forgetting $Y$
\begin{align}\label{f7}
\Psi: \textnormal{FDef}_{X\subset \left( Y, T_{\mathcal{F}_0} \right)} \to \textnormal{FDef}_{\left(X, T_{\mathcal{F}_{X_0}} \right)}
\end{align}
where $\textnormal{FDef}_{\left(X, T_{\mathcal{F}_{X_0}} \right)}$ is the functor of flat foliated deformations of $\left( X, T_{\mathcal{F}_{X_0}} \right)$ (see Part II).

\begin{definition}
Let $X$ be a non-degenerate invariant closed nonsingular subvariety of a foliated nonsingular projective variety $\left( Y, T_{\mathcal{F}_0} \right)$ with $T_{\mathcal{F}_0}$ locally free. $X$ is called stable in $\left( Y, T_{\mathcal{F}_0} \right)$ if the morphism of deformation functors $\Phi$ in $\textnormal{(\ref{f6})}$ is smooth, and $X$ is called costable in $\left(Y, T_{\mathcal{F}_0} \right)$ if the morphism of deformation functors $\Psi$ in $\textnormal{(\ref{f7})}$ is smooth.
\end{definition}

The relationship between $\textnormal{FDef}_{X \subset \left(Y, T_{\mathcal{F}_0} \right)_{\textnormal{fixed}} } , \textnormal{FDef}_{X \subset \left( Y , T_{\mathcal{F}_0} \right)}$ and $\textnormal{FDef}_{ \left( Y, T_{\mathcal{F}_0} \right) }$ are expressed in the following exact sequence 
\begin{center}
$\begin{CD}
@. \cdots @. \cdots @. \cdots \\
@. @AAA @AAA @AAA \\
0@>>> i_*\left(\bigwedge^2 T_{\mathcal{F}_{X_0}}^*\otimes \mathcal{N}_{X/Y} \right) @>>> \left(\bigwedge^3 T_{\mathcal{F}_0}\otimes\frac{T_Y}{T_{\mathcal{F}_0}} \right)\bigoplus i_*\left( \bigwedge^2 T_{\mathcal{F}_0}^*\otimes \mathcal{N}_{X/Y} \right) @>>> \bigwedge^3 T_{\mathcal{F}_0}^*\otimes \frac{T_Y}{T_{\mathcal{F}_0}} @>>> 0 \\
@. @AAA @AAA @AAA \\
0@>>> i_*\left(T_{\mathcal{F}_{X_0}}^*\otimes \mathcal{N}_{X/Y}  \right) @>>> \left(\bigwedge^2 T_{\mathcal{F}_0}^*\otimes \frac{T_Y}{T_{\mathcal{F}_0}}\right) \bigoplus i_*\left(T_{\mathcal{F}_{X_0}}^*\otimes \mathcal{N}_{X/Y}  \right) @>>> \bigwedge^2 T_{\mathcal{F}_0}^*\otimes \frac{T_Y}{T_{\mathcal{F}_0}} @>>> 0\\
@. @AAA @AAA @AAA \\
0@>>> i_* \mathcal{N}_{X/Y} @>>> \left(T_{\mathcal{F}_0}^*\otimes\frac{T_Y}{T_{\mathcal{F}_0}}\right)\bigoplus i_* \mathcal{N}_{X/Y} @>>> T_{\mathcal{F}_0}^*\otimes \frac{T_Y}{T_{\mathcal{F}_0}} @>>> 0 \\
@. @AAA @AAA @AAA \\
0 @>>> 0 @>>> T_Y @>>> T_Y @>>> 0
\end{CD}$
\end{center}
This induces the long exact sequence
\begin{align}\label{f8}
0\to \mathbb{H}^0\left(Y, \left( X, Y, T_{\mathcal{F}_0}\right)^\bullet \right) \to \mathbb{H}^0 (Y, T_{\mathcal{F}_0}^\bullet) \to \mathbb{H}^0(X, \mathcal{N}_{X/Y}^\bullet) \to \mathbb{H}^1\left(Y, (X, Y, T_{\mathcal{F}_0})^\bullet \right) \to \mathbb{H}^1(Y, T_{\mathcal{F}_0}^\bullet) \to \mathbb{H}^1(X, \mathcal{N}_{X/Y}^\bullet)\\
\to \mathbb{H}^2\left( Y, (X, Y, T_{\mathcal{F}_0})^\bullet \right) \to \mathbb{H}^2(Y, T_{\mathcal{F}_0}^\bullet) \to \mathbb{H}^2(X, \mathcal{N}_{X/Y}^\bullet) \to \cdots \notag
\end{align}

Then we have
\begin{proposition}[compare \cite{Ser06} Proposition 3.4.23 (i) p.181]
Let $X$ be a non-degenerate invariant closed nonsingular subvariety of a foliated nonsingular projective variety $\left( Y, T_{\mathcal{F}_0} \right)$ with $T_{\mathcal{F}_0}$ locally free. Then
\begin{enumerate}
\item $\mathbb{H}^0\left(X, \mathcal{N}_{X/Y}^\bullet\right) \to \mathbb{H}^1\left(Y, (X, Y, T_{\mathcal{F}_0})^\bullet \right) \to \mathbb{H}^1\left(Y, T_{\mathcal{F}_0}^\bullet\right)$ in $\textnormal{(\ref{f8})}$ represents the morphisms of first-order deformations 
\begin{align*}
\textnormal{FDef}_{X\subset \left(Y, T_{\mathcal{F}_0}\right)_{\textnormal{fixed}}} \left(k[\epsilon]\right) \to \textnormal{FDef}_{X\subset \left(Y, T_{\mathcal{F}_0}\right)}\left(k[\epsilon]\right)  \to  \textnormal{FDef}_{(Y, T_{\mathcal{F}_0})} \left( k[\epsilon]\right)
\end{align*}
\item $\mathbb{H}^1(X, \mathcal{N}_{X/Y}^\bullet) \to \mathbb{H}^2\left(Y, (X, Y, T_{\mathcal{F}_0})^\bullet \right) \to \mathbb{H}^2(Y, T_{\mathcal{F}_0}^\bullet)$ in $\textnormal{(\ref{f8})}$ represents the obstruction maps for $\textnormal{Def}_{X\subset (Y, T_{\mathcal{F}_0})_{\textnormal{fixed}}}\to \textnormal{FDef}_{X\subset (Y, T_{\mathcal{F}_0})}  \to  \textnormal{FDef}_{(Y, T_{\mathcal{F}_0})}$.
\item If $\mathbb{H}^1\left( X, \mathcal{N}_{X/Y}^\bullet \right)= 0$, then $\Phi$ is smooth, i.e. $X$ is stable in $\left( Y, T_{\mathcal{F}_0} \right)$.
\end{enumerate}
\end{proposition}

We note that we have an exact sequence of complexes of sheaves
{\tiny{\begin{center}
$\begin{CD}
@. \cdots @. \cdots @. \cdots \\
@. @AD_{X_2}AA @AAA @AAA \\
0 @>>> \bigwedge^2 T_{\mathcal{F}_{X_0}}^* \otimes \frac{T_X}{T_{\mathcal{F}_{X_0}}} @>>> \left( \bigwedge^3 T_{\mathcal{F}_{0}}^* \otimes \frac{T_Y}{T_{\mathcal{F}_0}} \right) \bigoplus  i_*\left( \bigwedge^2 T_{\mathcal{F}_{X_0}}^*\otimes \frac{T_Y|_X}{T_{\mathcal{F}_{X_0}}} \right) @>>> \left( \bigwedge^3 T_{\mathcal{F}_0}^*\otimes \frac{T_Y}{T_{\mathcal{F}_0}} \right) \bigoplus  i_*\left(\bigwedge^2 T_{\mathcal{F}_{X_0}}^*\otimes \mathcal{N}_{X/Y} \right) @>>> 0 \\
@. @AD_{X_1}AA @AAA @AAA \\
0@>>> T_{\mathcal{F}_{X_0}}^*\otimes \frac{T_X}{T_{\mathcal{F}_{X_0}}} @>>> \left( \bigwedge^2 T_{\mathcal{F}_0 }^*\otimes \frac{T_Y}{T_{\mathcal{F}_{0}}} \right) \bigoplus i_*\left( T_{\mathcal{F}_{X_0}}^*\otimes \frac{T_Y|_X}{T_{\mathcal{F}_{X_0}}} \right) @>>> \left( \bigwedge^2 T_{\mathcal{F}_0}^*\otimes \frac{T_Y}{T_{\mathcal{F}_0}} \right) \bigoplus i_*\left( T_{\mathcal{F}_{X_0}}^*\otimes \mathcal{N}_{X/Y}    \right) @>>> 0 \\
@. @AD_{X_0}AA @AAA @AAA \\
0 @>>> T_X @>>>   \left(T_{\mathcal{F}_0}^*\otimes\frac{T_Y}{T_{\mathcal{F}_0}}\right)\bigoplus i_*\left(T_Y|_X\right) @>>> \left(T_{\mathcal{F}_0}^*\otimes\frac{T_Y}{T_{\mathcal{F}_0}}\right)\bigoplus i_* \mathcal{N}_{X/Y}  @>>> 0  \\
@. @AAA @AAA @AAA \\
0 @>>> 0 @>>> T_Y @>>> T_Y @>>> 0
\end{CD}$
\end{center}}}

The middle complex of sheaves is $\mathcal{D}^\bullet$ from $\textnormal{(\ref{f9})}$. Then the above exact sequence of complexes of sheaves induces
\begin{align} \label{f3}
0\to \mathbb{H}^0\left(Y, \mathcal{D}^\bullet\right) \to \mathbb{H}^0\left(Y, \left(X, Y, T_{\mathcal{F}_0}\right)^\bullet\right) \to \mathbb{H}^0\left(X, T_{\mathcal{F}_{X_0}}^\bullet \right) \to \mathbb{H}^1\left(Y, \mathcal{D}^\bullet\right) \to \mathbb{H}^1\left(Y , \left(X, Y, T_{\mathcal{F}_0}\right)^\bullet  \right) \xrightarrow{\delta_0} \mathbb{H}^1\left(X, T_{\mathcal{F}_{X_0}}^\bullet\right)\\
\to \mathbb{H}^2\left(Y, \mathcal{D}^\bullet \right) \to \mathbb{H}^2\left( Y, \left(X, Y, T_{\mathcal{F}_0} \right)^\bullet \right) \xrightarrow{\delta_1} \mathbb{H}^2\left( X, T_{\mathcal{F}_{X_0}}^\bullet \right) \to \cdots \notag
\end{align}

\begin{proposition} \label{inn7}
Let $X$ be a non-degnerate invariant closed nonsingular subvariety of a foliated nonsingular projective variety $\left(Y, T_{\mathcal{F}_0} \right)$ with $T_{\mathcal{F}_0}$ locally free. Then 
\begin{enumerate}
\item $\delta_0$ in $\textnormal{(\ref{f3})}$ induces the morphism of first-order deformations between 
\begin{align*}
\textnormal{FDef}_{X\subset \left(Y, T_{\mathcal{F}_0}\right)}\left(k[\epsilon]\right)= \mathbb{H}^1\left(Y, \left(X, Y, T_{\mathcal{F}_0}\right)^\bullet\right)\to \textnormal{FDef}_{\left(X, T_{\mathcal{F}_{X_0}}\right)}\left(k[\epsilon] \right) = \mathbb{H}^1\left( X, T_{\mathcal{F}_{X_0}}^\bullet \right)
\end{align*}
\item If $\delta_1$ in $\textnormal{(\ref{f3})}$ represents the obstruction map between $\textnormal{FDef}_{X \subset \left(Y, T_{\mathcal{F}_0} \right)}$ and $\textnormal{FDef}_{\left( X, T_{\mathcal{F}_{X_0}}\right)}$.
\item If $\mathbb{H}^2\left( Y, \mathcal{D}^\bullet \right)=0$, then $\Psi$ is smooth, i.e. $X$ is costable in $\left(Y, T_{\mathcal{F}_0} \right)$.
\item If $\textnormal{FDef}_{X\subset \left( Y, T_{\mathcal{F}_0} \right)}$ is unobstructed, and $\delta_0$ is surjective, then $\Psi$ is smooth and $\left( X, T_{\mathcal{F}_{X_0}} \right)$ is unobstruced.
\end{enumerate}

\end{proposition}

\begin{proof}
Let $\mathcal{X}\subset \left( \mathcal{Y}, T_\mathcal{F} \right)$ be a first-order simultaneous foliated deformation of $X\subset \left(Y, T_{\mathcal{F}_0} \right)$ over $k[\epsilon]$ represented by $\left(\left\{ \overline{T_i'}\right\} , \left\{\left( \bar{g}_i^1,..., \bar{g}_i^N \right) \right\} , \left\{ p_{ij}\right\} \right) \in \mathbb{H}^1\left( Y, \left( X, Y, T_{\mathcal{F}_0} \right)^\bullet \right)$ as in the proof of Proposition \ref{ivs8}. We keep the notations in subsection \ref{ai1} and the proof of Proposition \ref{ivs8}. There exists $q_i\in \Gamma\left( U_i,  T_Y\right)$ such that $\overline{\left[ q_i, f_i^\alpha \right]}= \bar{g}_i^\alpha$. Then we note that
\begin{align*}
\overline{\left[ q_i- q_j - p_{ij}, f_i^\alpha \right]}= \overline{\left[ q_i, f_i^\alpha \right]} - \overline{\left[ q_j, \sum_{\beta=1}^N s_{ij\beta}^\alpha f_j^\beta \right]} - \overline{ \left[ p_{ij}, f_i^\alpha \right] } = \bar{g}_i^\alpha - \sum_{\beta=1}^N \bar{s}_{ij\beta}^\alpha \bar{g}_j^\beta - \overline{\left[ p_{ij}, f_i^\alpha \right]}=0
\end{align*} 
This implies that the restriction of $-q_i+q_j+ p_{ij}\in \Gamma\left(U_i, T_X \right)$ to $X$ defines an element $q_{ij}\in \Gamma\left(U_{ij}\cap X, T_X \right)$. On the other hand, we note that
\begin{align*}
\overline{\left[ \left[ q_i, T_{0i}^\alpha \right] - T_i'^\alpha, f_i^\beta \right]} = \overline{\left[ q_i,\left[ T_{0i}^\alpha, f_i^\beta \right] \right] - \left[ T_{0i}^\alpha, \left[ q_i, f_i^\beta \right] \right] - \left[ T_i'^\alpha, f_i^\beta \right]} = \overline{\left[ q_i, \sum_{\gamma=1}^N f_i^\gamma h_{i\alpha\beta}^\gamma \right] } - \left[ \overline{T}_{0i}^\alpha,  \bar{g}_i^\beta \right] - \overline{\left[ T_i'^\alpha, f_i^\beta \right]}=0
\end{align*}
This implies that the restriction $\left(\left[q_i, T_{0i}^\alpha \right]- T_i'^\alpha \right) |_X$ to $X$ lies in  $\Gamma\left(U_i\cap X, T_X \right)$. Then we define an element $V_i'\in \Gamma\left( U_i\cap X, \mathscr{H}om_{\mathcal{O}_X}\left( T_{\mathcal{F}_{X_0}}, \frac{T_X}{ T_{\mathcal{F}_{X_0}}} \right) \right)$ in the following way:
\begin{align*}
V_i':\Gamma\left( U_i \cap X, T_{\mathcal{F}_{X_0}} \right) &\to \Gamma\left( U_i\cap X, \frac{T_X}{T_{\mathcal{F}_{X_0}}} \right) \\
\overline{T}_{0i}^\alpha &\mapsto \overline{\left( T_i'^\alpha - \left[ q_i, T_{0i}^\alpha \right] \right)|_X}
\end{align*}
where $\overline{\left( T_i'^\alpha -  \left[ q_i, T_{0i}^\alpha \right] \right)|_X}$ is the image of $\left(T_i'^\alpha -  \left[ q_i, T_{0i}^\alpha \right] \right)|_X$ under the natural map $\Gamma\left( U_i\cap X, T_{\mathcal{F}_{X_0}} \right)\to \Gamma\left( U_i\cap X, \frac{T_X}{T_{\mathcal{F}_{X_0}}} \right)$, and then linearly extends to $\Gamma\left( U_i\cap X, T_{\mathcal{F}_{X_0}}\right)$. Then we see that $\left( \left\{ V_i'\right\}, \left\{ q_{ij}\right\} \right)$ defines an element of $\mathbb{H}^1\left( X, T_{\mathcal{F}_{X_0}}^\bullet \right)$, and $\left(\left\{ \overline{T_i'} \right\}, \left\{ \left( \bar{g}_i^1,..., \bar{g}_i^N \right)\right\}, \left\{ p_{ij} \right\} \right)$ is mapped to $\left( \left\{ V_i'\right\},\left\{ q_{ij}\right\} \right)$ under the map $\delta_0$ in $\textnormal{(\ref{f3})}$.

On the other hand, let us consider the underlying first-order foliated deformation of $\left( X, T_{\mathcal{F}_{X_0}} \right)$ determined by $\mathcal{X} \subset \left( \mathcal{Y}, T_\mathcal{F} \right)$. We have to show that $\left( \left\{ V_i' \right\}, \left\{ q_{ij} \right\} \right)$ corresponds to the underlying first-order deformation of $\left( X, T_{\mathcal{F}_{X_0}}\right)$. We note that we have a commutative diagram

\begin{center}
$\begin{CD}
\Gamma\left(U_j\cap X, \mathcal{O}_X\right)\otimes k[\epsilon] @>\textnormal{Id}+ \epsilon q_j>> \frac{\Gamma\left(U_j, \mathcal{O}_Y\right)\otimes k[\epsilon]}{\left(f_j^1 + \epsilon g_j^1,..., f_j^N + \epsilon g_j^N \right)} \\
@V\textnormal{Id}+\epsilon\left( q_j- q_i + p_{ij} \right)VV @VV\textnormal{Id}+ t p_{ij}V\\
\Gamma\left(U_i\cap X, \mathcal{O}_X\right)\otimes k[\epsilon] @>\textnormal{Id} + \epsilon q_i >> \frac{\Gamma\left(U_i, \mathcal{O}_Y\right)\otimes k[\epsilon]}{\left(f_i^1 + \epsilon g_i^1,..., f_i^N + \epsilon g_i^N \right)} 
\end{CD}$
\end{center}

Let $\widehat{T_{0i}^\alpha + \epsilon T_i'^\alpha}$ be the restriction of $T_{0i}^\alpha + \epsilon T_i'^\alpha$ to $\mathcal{X}$. Then $\widehat{T_{0i}^\alpha + \epsilon T_i'^\alpha} \in \textnormal{Der}_{k[\epsilon]}\left( \frac{\Gamma\left( U_i, \mathcal{O}_Y\right)\otimes k[\epsilon]}{\left( f_i^1 + \epsilon g_i^1,..., f_i^N + \epsilon g_i^N \right)},  \frac{\Gamma\left( U_i, \mathcal{O}_Y\right)\otimes k[\epsilon]}{\left( f_i^1 + \epsilon g_i^1,..., f_i^N + \epsilon g_i^N \right)}\right)$ corresponds to $\overline{T}_{0i}^\alpha + \epsilon \left(\overline{T_i'^\alpha - \left[ q_i, T_{0i}^\alpha \right]}\right)\in \Gamma\left(U_i\cap X, T_X\right)\otimes k[\epsilon]$. This implies that $\left( \left\{ V_i'\right\}, \left\{ q_{ij}\right\} \right)$ corresponds to $\left( \mathcal{X}, T_{\mathcal{F}}|_{\mathcal{X}} \right)$ as in Part II.

Next we describe the obstruction map for $\textnormal{FDef}_{X\subset \left( Y, T_{\mathcal{F}_0} \right)} \to \textnormal{FDef}_{\left( X, T_{\mathcal{F}_{X_0}} \right)}$. We recall from the proof of Proposition \ref{ivs8} that $\left( \left\{\left(P_i  , \phi_i \right) \right\}, \left\{\left(- W_{ij}, \left(- \overline{B}_{ij}^1,..., - \overline{B}_{ij}^N \right) \right) \right\} , \left\{ \tilde{d}_{ijk}\right\} \right)$ defines an obstruction of lifting to $\tilde{A}$. We note that there exist $p_{ij} \in \Gamma\left( U_{ij}, T_Y \right)$ such that $\overline{\left[ p_{ij}, f_i^\alpha \right]}=  -\overline{B}_{ij}^\alpha$. Then we note that
\begin{align*}
\overline{\left[ \left(-p_{ij} +p_{ik} - p_{jk}\right)+ \tilde{d}_{ijk}, f_i^\alpha \right]}=  \overline{B}_{ij}^\alpha - \overline{B}_{ik}^\alpha + \overline{\left[ p_{jk}, \sum_{\beta=1}^N s_{ij\beta}^\alpha f_j^\beta \right]}+ \overline{\left[ \tilde{d}_{ijk}, f_i^\alpha \right]}= 0
\end{align*}
This implies that the restriction of $-p_{ij} + p_{ik} - p_{jk} + \tilde{d}_{ijk}$ to $X$ defines an element $g_{ijk}\in \Gamma\left(U_{ijk} \cap X , T_X \right)$.

We note that there exists $Q_i^\alpha \in \Gamma\left(U_i, T_Y \right)$ such that $\overline{\left[Q_i^\alpha, f_i^\beta \right]} = \overline{G}_i^{\alpha\beta}$. Then
{\small{\begin{align*}
&\overline{\left[ Q_i^\alpha - \sum_{\beta=1}^p r_{0ij}^{\alpha\beta} Q_j^\beta + \left[ - p_{ij}, T_{0i}^\alpha \right] - W_{ij}^\alpha  , f_i^\delta \right]  } = \overline{G}_i^{\alpha \delta} - \sum_{\beta=1}^p r_{0ij}^{\alpha\beta} \overline{\left[ Q_j^\beta, \sum_{\gamma=1}^N  s_{ij\gamma}^\delta f_j^\gamma \right]} + \overline{\left[ - p_{ij}, \sum_{\gamma=1}^N f_i^\gamma h_{i\alpha\delta}^\gamma\right] + \left[ T_{0i}^\alpha, \left[ p_{ij}, f_i^\delta \right]\right] - \left[ W_{ij}^\alpha, f_i^\delta \right]} \\
&= \overline{G}_i^{\alpha \delta} - \sum_{\beta=1}^p \bar{r}_{0ij}^{\alpha\beta} \left(\sum_{\gamma=1}^N  \bar{s}_{ij\gamma}^\delta \overline{G}_j^{\beta \gamma} \right) +\sum_{\gamma=1}^N \overline{B} _{ij}^\gamma \bar{h}_{i\alpha \delta}^\gamma - \left[ \overline{T}_{0i}^\alpha, B_{ij}^{\delta}\right] - \overline{ \left[ W_{ij}, f_i^\delta \right]} =0
\end{align*}}}
This implies that $V_{ij}^\alpha: = \overline{ Q_i^\alpha- \sum_{\beta=1}^p r_{0ij}^{\alpha\beta} Q_j^\beta -\left[ p_{ij}, T_{0i}^\alpha \right] - W_{ij}^\alpha } \in \Gamma\left( U_{ij} \cap X , T_X \right)$. Let us define
\begin{align*}
\overline{V}_{ij}: \Gamma\left(U_{ij}\cap X, T_{\mathcal{F}_{X_0}} \right) &\to \Gamma\left( U_{ij}\cap X, \frac{T_X}{T_{\mathcal{F}_{X_0}}} \right) \\
 \overline{T}_{0i}^\alpha &\mapsto \overline{V_{ij}^\alpha}
\end{align*}
and then linearly extends to $\Gamma\left( U_{ij} \cap X , T_{\mathcal{F}_{X_0}} \right)$. On the other hand, we note that
\begin{align*}
&\overline{\left[- P_i^{\alpha\beta} +\left[ T_{0i}^\alpha, Q_i^\beta \right] - \left[ T_{0i}^\beta, Q_i^\alpha \right] - \sum_{\gamma=1}^p g_{0i\alpha\beta}^\gamma Q_i^\gamma, f_i^\delta \right]}\\
&= -\overline{\left[ P_i^{\alpha\beta}, f_i^\delta \right]} + \left[ \overline{T}_{0i}^\alpha, \overline{G}_i^{\beta \delta} \right] - \sum_{\gamma=1}^N \bar{h}_{i\alpha\delta}^\gamma \overline{G}_i^{\beta \gamma}  -  \left[ \overline{T}_{0i}^\beta, \overline{G}_i^{\alpha \delta} \right] + \sum_{\gamma=1}^N \bar{h}_{i\beta\delta}^\gamma \overline{G}_i^{\alpha \gamma} - \sum_{\gamma=1}^p \bar{g}_{0i\alpha\beta}^\gamma \overline{G}_i^{\gamma \delta} =0
\end{align*}
This implies that $Z_i^{\alpha\beta}:= \overline{ P_i^{\alpha\beta} -\left[ T_{0i}^\alpha, Q_i^\beta \right] + \left[ T_{0i}^\beta, Q_i^\alpha \right] +\sum_{\gamma=1}^p g_{0i\alpha\beta}^\gamma Q_i^\gamma} \in \Gamma\left( U_i \cap X, T_X \right)$. Let us define
\begin{align*}
\overline{Z}_i : \Gamma\left( U_i\cap X, \bigwedge^2 T_{\mathcal{F}_{X_0}}\right) &\to \Gamma\left(  U_i, \frac{T_X}{T_{\mathcal{F}_{X_0}} }\right) \\
 \overline{T}_{0i}^\alpha\wedge \overline{T}_{0i}^\beta & \mapsto \overline{Z}_i^{\alpha\beta}
\end{align*}
and then linearly extends to $\Gamma\left( U_i \cap X , \bigwedge^2 T_{\mathcal{F}_{X_0}} \right)$. Then $\left( \left\{ \overline{Z}_i \right\}, \left\{ \overline{V}_{ij} \right\}, \left\{ g_{ijk} \right\} \right)$ defines an element of $\mathbb{H}^2\left( X, T_{\mathcal{F}_{X_0}}^\bullet \right)$, and under the coboundary map $\mathbb{H}^1\left(Y, \left( X, Y, T_{\mathcal{F}_0} \right)^\bullet \right)\xrightarrow{\delta_1} \mathbb{H}^1\left( X, T_{\mathcal{F}_{X_0}}^\bullet \right)$ from $\textnormal{(\ref{f3})}$ , we have the correspondence
\begin{align}\label{iaa3}
\left( \left\{\left( P_i, \phi_i \right) \right\} , \left\{ \left( - W_{ij}, \left( - \overline{B}_{ij}^1,..., - \overline{B}_{ij}^N \right) \right) \right\}, \left\{ \tilde{d}_{ijk} \right\} \right) \mapsto \left( \left\{ \overline{Z}_i \right\}, \left\{ \overline{V}_{ij} \right\}, \left\{ g_{ijk} \right\} \right)
\end{align}

Let $e: 0 \to (t) \to \tilde{A} \to A \to 0$ be a small extension in $\bold{Art}$ and $\mathcal{X} \subset \left( \mathcal{Y}, T_\mathcal{F} \right)$ be a simultaneous foliated deformation of $X\subset \left( Y, T_{\mathcal{F}_0} \right)$ over $A$. Then we show that the correspondence $\textnormal{(\ref{iaa3})}$ represents the obstruction map, i.e. $\left( \left\{ \overline{Z}_i \right\} , \left\{ \overline{ V} _{ij} \right\}, \left\{ g_{ijk} \right\} \right)$ represents an obstruction of lifting of the underlying foliated deformation of $\left( X, T_{\mathcal{F}_{X_0}} \right)$ to $\tilde{A}$. We keep the notations in the proof of Proposition \ref{ivs8}. Then we have a commutative diagram
\begin{center}
$\begin{CD}
\frac{\Gamma\left( U_j, \mathcal{O}_Y \right)\otimes A}{\left( F_j^1,..., F_j^N\right)}@>u_j>\cong> \Gamma\left(U_j\cap X, \mathcal{O}_X \right)\otimes A=\frac{\Gamma\left( U_j, \mathcal{O}_Y\right)}{\left(f_j^1,..., f_j^N  \right)}\otimes A \\
@Vf_{ij}V\cong V @VVg_{ij}:= u_i \circ f_{ij} \circ  u_j^{-1} V\\
 \frac{\Gamma\left( U_i, \mathcal{O}_Y \right)\otimes A}{\left( F_i^1,..., F_i^N\right)} @>u_i >\cong > \Gamma\left( U_i\cap X, \mathcal{O}_X\right)\otimes A =\frac{\Gamma\left( U_i, \mathcal{O}_Y\right)}{\left(f_i^1,..., f_i^N  \right)}\otimes A 
\end{CD}$
\end{center}
such that $f_{ij}:\Gamma\left(U_j, \mathcal{O}_Y\right)\otimes A \to \Gamma\left(U_i, \mathcal{O}_Y \right)\otimes A$ and $\left( F_i^1,... , F_i^N \right)=\left( f_{ij}\left( F_j^1\right),..., f_{ij}\left( F_j^N\right) \right)$, i.e. $F_i^\alpha= \sum_{\beta=1}^N R_{ij\beta}^\alpha f_{ij}\left( F_j^\beta \right)$. We note that since $X$ is nonsingular, local deformation $\textnormal{Spec}\left(\frac{\Gamma\left(U_j, \mathcal{O}_Y\right)\otimes A}{\left(F_i^1,..., F_i^N \right)}\right)$ of an affine open set $X\cap U_i$ over $A$ is trivial, so that we have a $A$-isomorphism $u_i: \frac{\Gamma\left(U_i, \mathcal{O}_Y\right)\otimes A}{\left(F_i^1,..., F_i^N \right)}\to \frac{\Gamma\left(U_i, \mathcal{O}_Y \right)}{\left( f_i^1,.., f_i^N \right)}\otimes A$. Let $\sigma_i: \left(U_i\cap X \right)\times \textnormal{Spec}\left( A\right)\to \textnormal{Spec}\left( \frac{\Gamma\left(U_i, \mathcal{O}_Y \right)\otimes A}{\left(F_i^1,..., F_i^N \right)} \right)$ be the morphism over $A$ corresponding to $u_i$. Then $\sigma_i^* \widehat{T}_{i}^1,..., \sigma_i^* \widehat{T}_{i}^p$ generates $\sigma_i^* \left( T_{\mathcal{F}}|_\mathcal{X}\right)$ where $\widehat{T}_{i}^\alpha$ is the restriction of $T_{i}^\alpha\in \Gamma\left(U_i, T_Y \right)\otimes A$ to $\mathcal{X}$. Let $\sigma_{ij}:\left(U_i\cap X \right)\times \textnormal{Spec}(A) \to \left( U_j \cap X \right) \times \textnormal{Spec}(A)$ be a morphism corresponding to $g_{ij}$. Then from $T_i^\alpha= \sum_{\beta=1}^p r_{ij}^{\alpha\beta} T_j^\beta$, we have $\widehat{T}_i^\alpha = \sum_{\beta=1}^p \widehat{r}_{ij}^{\alpha\beta} \widehat{T}_j^\beta$, where $\widehat{r}_{ij}^{\alpha\beta}$ is the restriction of $r_{ij}^{\alpha\beta}$ to $\mathcal{X}$, so that
\begin{align*}
\sigma_{ji}^*\left( \sigma_i^* \widehat{T}_{i}^\alpha \right) = \sum_{\beta=1}^p u_j\left( \widehat{r}_{ij}^{\alpha\beta}\right) \cdot \sigma_j^* \widehat{T}_{j}^\beta
\end{align*}
and from $\left[ T_i^\alpha, T_i^\beta \right]=\sum_{\gamma=1}^p g_{i\alpha\beta}^\gamma T_i^\gamma$, we have $\left[ \widehat{T}_i^\alpha, \widehat{T}_i^\beta \right]= \sum_{\gamma=1}^p \widehat{g}_{i\alpha\beta}^\gamma \widehat{T}_i^\gamma$, where $\widehat{g}_{i\alpha\beta}^\gamma$ is the restriction of $g_{i\alpha\beta}^\gamma$ to $\mathcal{X}$, so that
\begin{align*}
\left[\sigma_i^* \widehat{T}_i^\alpha, \sigma_i^* \widehat{T}_i^\beta \right]= \sum_{\gamma=1}^p u_i\left(\widehat{g}_{i\alpha\beta}^\gamma \right) \sigma_i^* \widehat{T}_i^\gamma
\end{align*}

We note that an isomorphism $\Gamma\left(U_i, \mathcal{O}_Y\right)\otimes \tilde{A} \xrightarrow{\tilde{f}_{ij}- t p_{ij} } \Gamma\left(U_j, \mathcal{O}_Y\right)\otimes \tilde{A}$ induces an isomorphism
\begin{align*}
\frac{\Gamma\left(U_j, \mathcal{O}_Y \right)\otimes \tilde{A}}{\left( \tilde{F}_j^1,..., \tilde{F}_j^N \right)} \xrightarrow{\tilde{f}_{ij} - t p_{ij}}  \frac{\Gamma\left(U_i, \mathcal{O}_Y\right) \otimes \tilde{A} }{\left(\tilde{F}_i^1,..., \tilde{F}_i^N \right)}
\end{align*}

In fact, we note that we have $\left[ p_{ij}, f_i^\alpha \right]+ B_{ij}^\alpha= \sum_{\beta=1}^N D_{ij}^\beta f_j^\beta$ for some $D_{ij}^\beta \in \Gamma\left( U_{ij}, \mathcal{O}_Y \right)$. Then

{\small{\begin{align*}
\sum_{\beta=1}^N \left(\tilde{R}_{ij\beta}^\alpha + t D_{ij}^\beta - t \left[ p_{ij}, s_{ij\beta}^\alpha \right] \right) \cdot \left(\tilde{f}_{ij} - t p_{ij}  \right)\left(\tilde{F}_j^\beta \right) = \tilde{F}_i^\alpha - t B_{ij}^\alpha -  t\sum_{\beta=1}^N s_{ij\beta}^\alpha \left[ p_{ij}, f_j^\beta \right] + t \sum_{\beta=1}^N D_{ij}^\beta f_j^\beta - t \sum_{\beta=1}^N \left[ p_{ij}, s_{ij\beta}^\alpha \right] f_j^\beta =\tilde{F}_i^\alpha
\end{align*}}}

We note that $\tilde{T}_{i}^\alpha - t Q_i^\alpha $ is invariant with respect to $\left( \tilde{F}_i^1, ..., \tilde{F}_i^N \right)$. In fact, since $\overline{\left[ Q_i^\alpha, f_i^\beta \right]} = \overline{G}_i^{\alpha\beta}$, we have $\left[ Q_i^\alpha, f_i^\beta \right]= G_i^{\alpha\beta} + \sum_{\gamma=1}^N E_{i\alpha\beta}^\gamma f_i^\gamma$ for some $E_{i\alpha\beta}^\gamma \in \Gamma\left(U_i, \mathcal{O}_Y \right)$. Then we have

\begin{align*}
\left[ \tilde{T}_i^\alpha - t Q_i^\alpha, \tilde{F}_i^\beta \right] = \sum_{\gamma=1}^N \tilde{F}_i^\gamma \tilde{H}_{i\alpha\beta}^\gamma + t G_i^{\alpha\beta} - t G_i^{\alpha\beta} -t \sum_{\beta=1}^N E_{i\alpha\beta}^\gamma f_i^\gamma = \sum_{\gamma=1}^N \tilde{F}_i^\gamma \left( \tilde{H}_{i\alpha\beta}^\gamma - t E_{i\alpha\beta}^\gamma \right)
\end{align*}
Hence $\tilde{T}_i^\alpha -t Q_i^\alpha$ defines an element $\overline{\overline{\tilde{T}_i^\alpha - t Q_i^\alpha}} \in \Gamma\left( U_i\cap X, T_{\textnormal{Spec}\left(\frac{\Gamma\left(U_i, \mathcal{O}_Y\right)\otimes \tilde{A}}{\left( \tilde{F}_i^1,..., \tilde{F}_i^N \right)} \right)} \right)$.

On the other hand, we choose a lifting $\tilde{u}_i$ of $u_i$ and choose a lifting $\tilde{g}_{ij}:=\tilde{u}_i \circ \left( \tilde{f}_{ij}-  t p_{ij} \right)\circ \tilde{u}_j^{-1}$ of $g_{ij}$ in a way that the following diagram commutes
\begin{center}
$\begin{CD}
\frac{\Gamma\left( U_j, \mathcal{O}_Y \right)\otimes A}{\left( \tilde{F}_j^1,..., \tilde{F}_j^N\right)}@> \tilde{u}_j>\cong> \Gamma\left(U_j\cap X, \mathcal{O}_X \right)\otimes A=\frac{\Gamma\left( U_j, \mathcal{O}_Y\right)}{\left(f_j^1,..., f_j^N  \right)}\otimes A \\
@V \tilde{f}_{ij} - t p_{ij} V\cong V @VV\tilde{g}_{ij}:=\tilde{u}_i \circ \left( \tilde{f}_{ij}- t p_{ij} \right)\circ \tilde{u}_j^{-1} V\\
\frac{\Gamma\left( U_i, \mathcal{O}_Y \right)\otimes \tilde{A}}{\left( \tilde{F}_i^1,..., \tilde{F}_i^N\right)} @>\tilde{u}_i > \cong > \Gamma\left( U_i\cap X, \mathcal{O}_X\right)\otimes A =\frac{\Gamma\left( U_i, \mathcal{O}_Y\right)}{\left(f_i^1,..., f_i^N  \right)}\otimes \tilde{A} 
\end{CD}$
\end{center}

We note that we can choose a lifting $\tilde{u}_i$ of $u_i$ as an isomorphism. In fact, we have a commutative diagram
\begin{center}
$\begin{CD}
@. @. \frac{\Gamma\left(U_i, \mathcal{O}_Y\right)}{\left( f_i^1,..., f_i^N \right)}\otimes \tilde{A} @>>> \frac{\Gamma\left(U_i, \mathcal{O}_Y\right)}{\left(f_i^1,..., f_i^N \right)}\otimes A \\
@. @. @Va_iVV @VVu_i^{-1}V\\
0 @>>> (t)\otimes \frac{\Gamma\left(U_i, \mathcal{O}_Y \right)}{\left( f_i^1,..., f_i^N \right)}\cong t\cdot\Gamma\left( U_i\cap \mathcal{O}_X \right) @>>> \frac{\Gamma\left(U_i, \mathcal{O}_Y \right)\otimes \tilde{A}}{\left( \tilde{F}_i^1,..., \tilde{F}_i^N \right)} @>>>  \frac{\Gamma\left( U_i, \mathcal{O}_Y \right)\otimes A}{\left( F_i^1,..., F_i^N \right)} @>>> 0
\end{CD}$
\end{center}
The exact sequence in the first row is an extension of $\tilde{A}$-algebras. Since $\frac{\Gamma\left(U_i, \mathcal{O}_Y \right)}{\left(f_i^1,..., f_i^N \right)}\otimes \tilde{A}$ is smooth over $\tilde{A}$, there exists $\tilde{A}$-homomorphism $a_i:\frac{\Gamma\left( U_i, \mathcal{O}_Y \right)}{\left( f_i^1, ..., f_i^N\right)}\otimes \tilde{A} \to \frac{\Gamma\left( U_i, \mathcal{O}_Y\right)\otimes \tilde{A}}{\left( \tilde{F}_i^1,..., \tilde{F}_i^N \right)}$ such that the above right diagram commutes by \cite{Ser06} p.298 Theorem C.9. Since $\frac{\Gamma\left( U_i, \mathcal{O}_Y \right)}{\left( f_i^1, ..., f_i^N\right)}\otimes \tilde{A}$ and $\frac{\Gamma\left( U_i, \mathcal{O}_Y\right)\otimes \tilde{A}}{\left( \tilde{F}_i^1,..., \tilde{F}_i^N \right)}$ are flat over $\tilde{A}$ by \cite{Ser06} p.277 Example A.12, and induces the identity modulo $\mathfrak{m}_{\tilde{A}}$, $a_i$ is necessarily an isomorphism by \cite{Har10} p.34 Exercise 4.2. Then we set $\tilde{u}_i:= a_i^{-1}$. Let $\tilde{\sigma}_i: \left( U_i\cap X, \right)\times \textnormal{Spec}\left( \tilde{A} \right)\to \textnormal{Spec}\left( \frac{\Gamma\left(U_i,\mathcal{O}_Y \right)\otimes \tilde{A}}{\left( \tilde{F}_i^1,..., \tilde{F}_i^N \right)} \right)$ be the morphism corresponding to $\tilde{u}_i$.

We note that $\tilde{\sigma}_i^*\left( \overline{\overline{T_{0i}^\alpha -t Q_i^\alpha}} \right)$ defines an element in $\Gamma\left(U_i\cap X, T_X \right)\otimes \tilde{A}$ which is a lifting of $\sigma_i^*\left(\widehat{T}_i^\alpha \right)$. Let us denote by $\overline{\overline{r}}_{ij}^{\alpha\beta}$ the image of $\tilde{r}_{ij}^{\alpha\beta}\in \Gamma\left(U_{ij}, \mathcal{O}_Y \right)\otimes \tilde{A}$ in $\frac{\Gamma\left(U_i, \mathcal{O}_Y \right)\otimes \tilde{A}}{\left(\tilde{F}_i^1,..., \tilde{F}_i^N \right)}$. Then $\tilde{u}_j\left( \overline{\overline{r}}_{ij}^{\alpha\beta} \right)$ is a lifting of $u_j\left( \widehat{r}_{ij}^{\alpha\beta} \right)$. We denote by $\overline{\overline{g}}_{i\alpha\beta}^\gamma$ the image of $\tilde{g}_{i\alpha\beta}^\gamma\in \Gamma\left( U_i, \mathcal{O}_Y \right) \otimes \tilde{A}$ in $\frac{\Gamma\left(U_i, \mathcal{O}_Y \right)\otimes \tilde{A}}{\left( \tilde{F}_i^1 , ... , \tilde{F}_i^N \right) }$. Then $\tilde{u}_i\left( \overline{\overline{g}}_{i\alpha\beta}^\gamma \right)$ is a lifting of $u_i\left( \widehat{g}_{i\alpha\beta}^\gamma \right)$.

We note that
\begin{align*}
\tilde{g}_{ij}\circ \tilde{g}_{jk}\circ \tilde{g}_{ki} & =\tilde{u}_i\circ \left( \tilde{f}_{ij} - t p_{ij} \right)\circ \left( \tilde{f}_{jk} - tp_{jk} \right) \circ \left( \tilde{f}_{ki} + t p_{ik} \right) \circ \tilde{u}_i^{-1} = \tilde{u}_i\circ \left( \textnormal{Id} + t \tilde{d}_{ijk} - t \left( p_{ij} - p_{ik} + p_{jk} \right) \right) \circ \tilde{u}_i^{-1} \\
&= \textnormal{Id} +t g_{ijk}
\end{align*}
and we note that
{\small{\begin{align*}
&\left[\tilde{\sigma}_i^*\left( \overline{\overline{\tilde{T}_{i}^\alpha - t Q_i^\alpha}} \right) , \tilde{\sigma}_i^* \left( \overline{\overline{ \tilde{T}_i^\beta - t Q_i^\beta}} \right) \right] - \sum_{\gamma=1}^N \tilde{u}_i\left( \overline{\overline{{g}}}_{i\alpha\beta}^\gamma \right) \tilde{\sigma}_i^* \left( \overline{\overline{\tilde{T}_i^\gamma - t Q_i^\gamma} } \right)\\
&=\tilde{\sigma}_i^*\left( \overline{\overline{\left[ \tilde{T}_i^\alpha - t Q_i^\alpha , \tilde{T}_i^\beta - t Q_i^\beta \right] - t \sum_{\gamma=1}^N \tilde{g}_{i\alpha\beta}^\gamma \left( \tilde{T}_i^\gamma - t Q_i^\gamma \right)}}\right) = \overline{ tP_i^{\alpha\beta} - t \left[ T_{0i}^\alpha,  Q_i^\beta \right] + t\left[ T_{0i}^\beta, Q_i^\alpha \right] +  t\sum_{\gamma=1}^N g_{0i\alpha\beta}^\gamma Q_i^\gamma } = t  Z_i^{\alpha\beta}
\end{align*}}}

Since $\tilde{g}_{ji}= \tilde{u}_j \circ \left( \tilde{f}_{ji}+ t p_{ij} \right)\circ \tilde{u}_i^{-1}$, we have $\tilde{\sigma}_{ji}= \tilde{\sigma}_i^{-1}\circ \rho_{ij}\circ \tilde{\sigma}_j$ where $\rho_{ij}: \textnormal{Spec}\left( \frac{\Gamma\left(U_j, \mathcal{O}_Y \right)\otimes \tilde{A}}{\left( \tilde{F}_j^1,..., \tilde{F}_j^N \right) } \right)\to \textnormal{Spec}\left( \frac{\Gamma\left( U_i, \mathcal{O}_Y \right)\otimes \tilde{A}}{\left( \tilde{F}_i^1,..., \tilde{F}_i^N \right) } \right)$ is the morphism defined by $\tilde{f}_{ji} + t p_{ij}$. Then we have
\begin{align*}
&\tilde{\sigma}_{ji}^*\left( \tilde{\sigma}_i^* \left( \overline{\overline{\tilde{T}_i^\alpha - t Q_i^\alpha}} \right) \right) - \sum_{\beta=1}^p \tilde{u}_j\left( \overline{\overline{r}}_{ij}^{\alpha\beta} \right) \cdot \tilde{\sigma}_j^*\left( \overline{\overline{\tilde{T}_j^\beta - t Q_j^\beta } } \right) = \tilde{\sigma}_j^* \rho_{ij}^* \left( \overline{\overline{\tilde{T}_i^\alpha - t Q_i^\alpha}}  \right) - \sum_{\beta=1}^p \tilde{u}_j\left( \overline{\overline{r}}_{ij}^{\alpha\beta} \right) \cdot \tilde{\sigma}_j^*\left( \overline{\overline{\tilde{T}_j^\beta - t Q_j^\beta } } \right)  \\
&= \tilde{\sigma}_j^* \left( \rho_{ij}^*\left( \overline{\overline{\tilde{T}_i^\alpha - t Q_i^\alpha}} \right) - \sum_{\beta=1}^p \overline{\overline{r}}_{ij}^{\alpha\beta} \left( \overline{ \overline{ \tilde{T}_j^\beta - t Q_j^\beta } } \right)\right) = \tilde{\sigma}_j^*\left( \overline{\overline{ \tilde{f}_{ji}^* \tilde{T}_i^\alpha - t Q_i^\alpha + t\left[ p_{ij}, T_{0i}^\alpha \right] - \sum_{\beta=1}^p \tilde{r}_{ij}^{\alpha\beta} \tilde{T}_j^\beta + t \sum_{\beta=1}^p r_{0ij}^{\alpha\beta} Q_j^\beta }} \right)  \\
& = t \overline{\left[ p_{ij}, T_{0i}^\alpha \right]  - tQ_i^\alpha + t W_{ij}^\alpha + t \sum_{\beta=1}^p r_{0ij}^{\alpha\beta} Q_j^\beta }= - t V_{ij}^\alpha
\end{align*}

Then it follows from Part II that the obstruction of lifting of $\left( \mathcal{X}, T_\mathcal{F}|_\mathcal{X} \right)$ to $\tilde{A}$ is given by $\left( \left\{ \overline{Z}_i \right\}, \left\{ \overline{V}_{ij}\right\}, \left\{ g_{ijk}\right\} \right)$ which is the image of $\left( \left\{\left( P_i, \phi_i \right) \right\}, \left\{ \left( - W_{ij} , \left( - \bar{B}_{ij}^1,..., - \bar{B}_{ij}^N \right)\right) \right\} , \left\{ d_{ijk} \right\} \right)$ under $\delta_1$. 

$(3)$ and $(4)$ in Proposition \ref{inn7} follow from \cite{Ser06} Proposition 2.3.6 and Corollary 2.3.7 p.59. This completes the proof of Proposition \ref{inn7}.

\end{proof}

We also note that
\begin{proposition}[compare \cite{Ser06} Proposition 3.4.23 (iii) p.181]
Let $X$ be a non-degenerate invariant closed nonsingular subvariety of a foliated nonsingular projective variety $\left( Y , T_{\mathcal{F}_0} \right)$ with $T_{\mathcal{F}_0}$ locally free. If $X$ is stable and costable in $\left( Y, T_{\mathcal{F}_0} \right)$, then $\left( X , T_{\mathcal{F}_{X_0}} \right)$ is unobstructed if and only if $\left( Y , T_{\mathcal{F}_0}  \right)$ is unobstructed.
\end{proposition}

We describe another condition for the costabilty of $X$ in $\left( Y, T_{\mathcal{F}_0} \right)$. We note that from the exact sequence $\textnormal{(\ref{inn3})}$, we have
\begin{align*}
\mathbb{H}^i\left( X, T_{\mathcal{F}_{X_0}}^\bullet \right) \cong \mathbb{H}^i\left(X, \mathcal{C}^\bullet \right)
\end{align*}
where $\mathcal{C}^\bullet$ is defined by
{\Small{\begin{align*}
\mathcal{C}^\bullet: T_Y|_X\to  \mathscr{H}om_{\mathcal{O}_X}\left(T_{\mathcal{F}_{X_0}}, \frac{T_Y |_X}{T_{\mathcal{F}_{X_0}}} \right) \bigoplus \mathcal{N}_{X/Y} \to \mathscr{H}om_{\mathcal{O}_X}\left(\bigwedge^2 T_{\mathcal{F}_{X_0}}, \frac{T_Y |_X}{T_{\mathcal{F}_{X_0}}} \right) \bigoplus  \mathscr{H}om_{\mathcal{O}_X}\left( T_{\mathcal{F}_{X_0}}, \mathcal{N}_{X/Y} \right) \\
 \to \mathscr{H}om_{\mathcal{O}_X}\left(\bigwedge^3 T_{\mathcal{F}_{X_0}}, \frac{T_Y |_X}{T_{\mathcal{F}_{X_0}}} \right) \bigoplus  \mathscr{H}om_{\mathcal{O}_X}\left( \bigwedge^2 T_{\mathcal{F}_{X_0}}, \mathcal{N}_{X/Y} \right) \to \cdots 
\end{align*}}}

Set the complex of sheaves $\mathcal{J}^\bullet:=\textnormal{ker}\left(\left(X, Y, T_{\mathcal{F}_0} \right)^\bullet, \mathcal{C}^\bullet \right)$ on $Y$:
{\Tiny{\begin{center}
$\begin{CD}
@. \cdots @. \cdots @. \cdots \\
@. @AAA @AAA @AAA \\
0@>>>\mathcal{J}^3 @>>> \mathscr{H}om_{\mathcal{O}_Y}\left(\bigwedge^3 T_{\mathcal{F}_0}, \frac{T_Y}{T_{\mathcal{F}_0}}\right) \bigoplus  i_* \mathscr{H}om_{\mathcal{O}_X}\left( \bigwedge^2 T_{\mathcal{F}_{X_0}},\mathcal{N}_{X/Y}\right) @>>> \mathscr{H}om_{\mathcal{O}_X}\left(\bigwedge^3 T_{\mathcal{F}_{X_0}}, \frac{T_Y |_X}{T_{\mathcal{F}_{X_0}}} \right) \bigoplus  \mathscr{H}om_{\mathcal{O}_X}\left( \bigwedge^2 T_{\mathcal{F}_{X_0}}, \mathcal{N}_{X/Y} \right)  \\
@. @AAA @AAA @AAA \\
0@>>>\mathcal{J}^1 @>>> \mathscr{H}om_{\mathcal{O}_Y}\left( \bigwedge^2 T_{\mathcal{F}_0}, \frac{T_Y}{T_{\mathcal{F}_0}}\right) \bigoplus  i_* \mathscr{H}om_{\mathcal{O}_X}\left( T_{\mathcal{F}_{X_0}},\mathcal{N}_{X/Y}\right) @>>> \mathscr{H}om_{\mathcal{O}_X}\left(\bigwedge^2 T_{\mathcal{F}_{X_0}}, \frac{T_Y |_X}{T_{\mathcal{F}_{X_0}}} \right) \bigoplus  \mathscr{H}om_{\mathcal{O}_X}\left( T_{\mathcal{F}_{X_0}}, \mathcal{N}_{X/Y} \right) \\
@. @AAA @AAA @AAA \\
0@>>>\mathcal{J}^1 @>>> \mathscr{H}om_{\mathcal{O}_Y}\left( T_{\mathcal{F}_0}, \frac{T_Y}{T_{\mathcal{F}_0}}\right) \bigoplus i_*\mathcal{N}_{X/Y}@>>> \mathscr{H}om_{\mathcal{O}_X}\left(T_{\mathcal{F}_{X_0}}, \frac{T_Y |_X}{T_{\mathcal{F}_{X_0}}} \right) \bigoplus \mathcal{N}_{X/Y}  \\
@. @AAA @AAA @AAA \\
0 @>>> \mathcal{I}_X T_Y @>>> T_Y @>>> T_Y|_X 
\end{CD}$
\end{center}}}
This induces the long exact sequence
\begin{align*}
0 &\to \mathbb{H}^0\left(Y, \mathcal{J}^\bullet \right) \to \mathbb{H}^0\left(Y, \left(X, Y, T_{\mathcal{F}_0} \right)^\bullet \right) \to \mathbb{H}^0\left(X, \mathcal{C}^\bullet \right)\cong \mathbb{H}^0\left(X, T_{\mathcal{F}_0}^\bullet \right)\\
&\to \mathbb{H}^1\left(Y, \mathcal{J}^\bullet \right) \to \mathbb{H}^1\left(Y, \left(X, Y, T_{\mathcal{F}_0} \right)^\bullet \right) \to \mathbb{H}^1\left(X, \mathcal{C}^\bullet \right)\cong \mathbb{H}^1\left(X, T_{\mathcal{F}_0}^\bullet \right)\\
&\to \mathbb{H}^2\left(Y, \mathcal{J}^\bullet \right) \to \mathbb{H}^2\left(Y, \left(X, Y, T_{\mathcal{F}_0} \right)^\bullet \right) \to \mathbb{H}^2\left(X, \mathcal{C}^\bullet \right)\cong \mathbb{H}^2\left(X, T_{\mathcal{F}_0}^\bullet \right)\to \cdots\\
\end{align*}

Since the ideal sheaf $\mathcal{I}_X$ defining $X$ is a foliated ideal, the foliated module $\frac{T_Y}{T_{\mathcal{F}_0}}$ induces a foliated module structure on $\mathcal{I}_X\otimes \frac{T_Y }{T_{\mathcal{F}_0}}$, so that we have a complex of sheaves
{\small{\begin{align*}
\mathcal{I}_X T_Y^\bullet :\mathcal{I}_X T_Y \to \mathscr{H}om_{\mathcal{O}_Y}\left(T_{\mathcal{F}_0}, \mathcal{I}_X \otimes  \frac{T_Y}{T_{\mathcal{F}_0}} \right)\xrightarrow{D_1^I}  \mathscr{H}om_{\mathcal{O}_Y}\left( \bigwedge^2 T_{\mathcal{F}_0},  \mathcal{I}_Y \otimes \frac{T_Y}{T_{\mathcal{F}_0}} \right) \xrightarrow{D_2^I} \mathscr{H}om_{\mathcal{O}_Y}\left( \bigwedge^3 T_{\mathcal{F}_0}, \mathcal{I}_X \otimes \frac{T_Y}{T_{\mathcal{F}_0}} \right) \xrightarrow{D_3^I} \cdots
\end{align*}}}
where $\mathcal{I}_XT_Y\to \mathscr{H}om_{\mathcal{O}_Y}\left(T_{\mathcal{F}_0}, \mathcal{I}_X\otimes \frac{T_Y}{T_{\mathcal{F}_0}} \right)$ is induced from composition of the natural projection $\mathcal{I}_XT_Y \to \mathcal{I}_X\otimes \frac{T_Y}{T_{\mathcal{F}_0}}$ and $-D_0^I:\mathscr{H}om_{\mathcal{O}_Y}\left(T_{\mathcal{F}_0}, \mathcal{I}_X\otimes \frac{T_Y}{T_{\mathcal{F}_0}} \right)$. We note that we have an exact sequence of complexes of sheaves
{\Small{\begin{center}
$\begin{CD}
@. \cdots @. \cdots @. \cdots \\
@. @AAA @AAA @AAA \\
0@>>> \mathcal{R}^2 @>>> \mathscr{H}om_{\mathcal{O}_X}\left( \bigwedge^2 T_{\mathcal{F}_0}, \mathcal{I}_X\otimes \frac{T_Y}{T_{\mathcal{F}_0}} \right) @>>> \mathcal{J}^2 @>>> 0 \\
@. @AAA @AAA @AAA \\ 
0 @>>> \mathcal{R}^1 @>>> \mathscr{H}om_{\mathcal{O}_X}\left( T_{\mathcal{F}_0}, \mathcal{I}_X\otimes \frac{T_Y}{T_{\mathcal{F}_0}} \right) @>>> \mathcal{J}^1 @>>> 0 \\
@. @AAA @AAA @AAA \\
0 @>>> 0 @>>> \mathcal{I}_X T_ Y @>>> \mathcal{I}_X T_Y @>>> 0 
\end{CD}$
\end{center}}}
The complex of sheaves $\mathcal{R}^\bullet:=\textnormal{ker}\left(\mathcal{I}_XT_Y^\bullet \to \mathcal{J}^\bullet \right)$ is supported on $S=\textnormal{Sing}\left( \mathcal{F}_0 \right)$ and also supported on $X$ (since $\mathcal{I}_X=\mathcal{O}_Y$ is free on $Y-X$). So if $S\cap X =\emptyset$, i.e. $T_{\mathcal{F}_{X_0}}$ defines a regular foliation, then $\mathcal{I}_XT_Y^\bullet = \mathcal{J}^\bullet$.

\begin{proposition}[compare \cite{Ser06} Proposition 3.4.23 (ii) p.181]
Let $X$ be a closed non-degenerate invariant nonsingular subvariety of a foliated nonsingular projective variety $\left( Y, T_{\mathcal{F}_0} \right)$ with $T_{\mathcal{F}_0}$ locally free. If $\mathbb{H}^2\left( Y, \mathcal{J}^\bullet \right)=0$, then $\Psi$ is smooth, i.e. $X$ is costable in $\left(Y, T_{\mathcal{F}_0} \right)$. If $T_{\mathcal{F}_{X_0}}$ is regular and $\mathbb{H}^2\left( Y, \mathcal{I}_X T_Y^\bullet\right)=0$, then $\Psi$ is smooth.

\end{proposition}

\bibliographystyle{amsalpha}
\bibliography{References-Rev9}

\end{document}